\documentclass[11pt,a4paper]{article}
\usepackage[T1]{fontenc}
\usepackage[utf8]{inputenc}
\usepackage{lmodern,amsmath,amssymb,amsthm,mathtools}
\usepackage[margin=25mm,headheight=14pt]{geometry}
\usepackage{etoolbox}
\usepackage{microtype,booktabs,array,longtable,xcolor,caption,needspace,hyperref,fancyhdr}
\ifdefined\MakeLinkTarget
  \newcommand{\BOProofTarget}[1]{\MakeLinkTarget*{#1}}
\else
  \newcommand{\BOProofTarget}[1]{\raisebox{\baselineskip}[0pt][0pt]{\hypertarget{#1}{}}}
\fi
\hypersetup{colorlinks=true,linkcolor=blue!40!black,citecolor=blue!40!black,
urlcolor=blue!40!black,bookmarksdepth=3,bookmarksnumbered=true,
pdfauthor={Guan Huang},
pdfkeywords={Benjamin–Ono equation, KAM theory, invariant tori, almost periodic solutions},
pdftitle={Infinite-dimensional invariant tori for generalized Benjamin–Ono equations on the circle}}
\makeatletter
\renewcommand*\l@subsection{\@dottedtocline{2}{1.5em}{3.3em}}
\let\BOtocpart\l@part
\let\BOtocsection\l@section
\renewcommand*\l@part[2]{\Needspace{2\baselineskip}\BOtocpart{#1}{#2}}
\renewcommand*\l@section[2]{\Needspace{3\baselineskip}\BOtocsection{#1}{#2}}
\patchcmd{\BOtocsection}{1.0em}{0.25em}{}{\errmessage{Section spacing patch failed}}
\patchcmd{\BOtocpart}{2.25em}{0.55em}{}{\errmessage{Part spacing patch failed}}
\makeatother
\numberwithin{equation}{section}
\newtheorem{theorem}{Theorem}[section]
\newtheorem{proposition}[theorem]{Proposition}
\newtheorem{lemma}[theorem]{Lemma}
\newtheorem{corollary}[theorem]{Corollary}
\theoremstyle{definition}\newtheorem{definition}[theorem]{Definition}

\theoremstyle{remark}\newtheorem{remark}[theorem]{Remark}
\newcommand{\T}{\mathbb T}\newcommand{\N}{\mathbb N}
\newcommand{\Z}{\mathbb Z}\newcommand{\C}{\mathbb C}
\newcommand{\R}{\mathbb R}
\newcommand{\Id}{\operatorname{Id}}\newcommand{\av}[1]{\left\langle#1\right\rangle}
\newcommand{\norm}[1]{\left\|#1\right\|}\newcommand{\abs}[1]{\left|#1\right|}
\newcommand{\Lip}{\operatorname{Lip}}
\newcommand{\cA}{\mathcal A}\newcommand{\cW}{\mathcal W}
\newcommand{\osc}{\mathrm{osc}}

\newcommand{\evM}{\operatorname{ev}_M}
\begin{document}
\thispagestyle{plain}
\begin{center}
{\LARGE\bfseries Infinite-dimensional invariant tori\\[5pt]
for generalized Benjamin--Ono equations on the circle}\\[9pt]
{\large Guan Huang}\\[4pt]
\end{center}
\begin{abstract}
We construct infinite-dimensional invariant tori for the generalized
Benjamin--Ono equation
$u_\tau=\partial_x\bigl(|D|u-u^2+\varepsilon f'(u)\bigr)$
on the circle. Here $f$ is real analytic near zero, $f(u)=a_4u^4/4+O(u^5)$,
and $\varepsilon$ is fixed with $\varepsilon a_4\ne0$.
For $s>5/2$, every neighborhood of zero in the mean-zero space
$H^s_0(\mathbb T)$ contains a continuous family of such tori. The compact
label set $E\subset[1,2]^{\mathbb N}$ has positive
product Lebesgue measure. On each torus the flow is topologically conjugate
to a translation flow on $\mathbb T^{\mathbb N}$ with rationally independent
frequencies. Thus it is uniquely ergodic with dense orbits.
The solutions are uniformly almost periodic in $H^s$.

At each KAM stage we add a high mode $j$ of squared amplitude $r$.
Let $\bar\nu_j(r)$ be its frequency after removing the common transport
and averaging over the preceding angles. With the preceding labels fixed,
the quartic term gives $|\bar\nu_j'(0)|\asymp j$ along the momentum
constraint for large $j$. For the old tangential and remaining normal
modes, the corresponding derivatives of the mean reduced frequencies
at zero remain uniformly bounded over the finite approximations used at that stage.
Together with Lipschitz estimates in the labels, these bounds make
the enlarged vector of mean reduced tangential frequencies a system
of bi-Lipschitz coordinates on the retained set.

More generally, for any non-affine real-analytic flux $g$ on an open
interval $I$, the equation $u_\tau=\partial_x\bigl(|D|u+g(u)\bigr)$
admits such a family in every $H^s$-neighborhood of each constant
state $m_0\in I$. All tori in the family have the same spatial mean,
which may differ from $m_0$.
\end{abstract}

\begingroup\small
\par
\endgroup

\setcounter{tocdepth}{2}
\begingroup
\linespread{0.86}\small\setlength{\parskip}{0pt}
\pdfbookmark[1]{Contents}{bo-contents}
\tableofcontents
\endgroup

\clearpage

\section{Introduction and main result}
\label{sec:main}

For the integrable Benjamin--Ono (BO) equation on the circle, the
isospectral set of a real mean-zero $L^2$ potential is homeomorphic to a product
of circles, one for each positive Birkhoff action
\cite[arXiv version, Corollary~8.1]{GK}. A Hamiltonian perturbation
need not preserve these actions. Can the perturbed equation still admit
arbitrarily small invariant tori on which every orbit is dense and has
infinitely many rationally independent frequencies?

For real-valued $u$ of mean zero on
$\mathbb T=\mathbb R/(2\pi\mathbb Z)$, we consider
\begin{equation}\label{eq:main-bo}
 u_\tau=\partial_x\bigl(|D|u-u^2+\varepsilon f'(u)\bigr),
 \qquad f(u)=\frac{a_4}{4}u^4+O(u^5),\qquad
 \lambda:=\varepsilon a_4\ne0.
\end{equation}
The periodic half-Laplacian $|D|=(-\partial_x^2)^{1/2}$ acts on the
Fourier modes $e_n(x)=e^{inx}$ by $|D|e_n=|n|e_n$ for $n\in\mathbb Z$.
Equivalently, $|D|=\mathcal H\partial_x$, where the periodic Hilbert
transform $\mathcal H$ has symbol $-i\operatorname{sgn}(n)$.
The function $f$ is real analytic on an open real interval $I_f$
containing zero, and the real coupling $\varepsilon$ is fixed.
For every $s>5/2$, we construct such tori for \eqref{eq:main-bo}
arbitrarily close to zero in the mean-zero Sobolev space $H^s_0$.
We index them by a compact set $E\subset[1,2]^{\mathbb N}$ of positive
product measure. The momenta of these tori form a set of positive
Lebesgue measure (Remark~\ref{rem:distinct-momenta}). We do not claim
that distinct labels give distinct tori.

The Hamiltonian, with normalized spatial average, is
\[
 H(u)=\frac12\langle u|D|u\rangle
          -\frac13\langle u^3\rangle+\varepsilon\langle f(u)\rangle,
 \qquad \langle v\rangle=\frac1{2\pi}\int_{\mathbb T}v(x)\,dx.
\]
The Poisson operator is $\partial_x$. Spatial translation invariance
of $H$ forces the Fourier indices in each monomial to sum to zero.
The corresponding momentum condition \eqref{eq:csinv-momentum} restricts
the modes in the homological equations of Section~\ref{sec:csinv}.
The perturbation adds $\varepsilon f'(u)=\lambda u^3+O(u^4)$ to the flux.
For either sign of $\lambda$, we use the quartic term in $H$ to control
how the averaged reduced frequency of a new mode changes with its squared
amplitude (Subsection~\ref{subsec:proof-structure}).

Explicit $x$-dependence can break translation invariance. A density
$F(u,u_x)$ preserves it but can raise the differential order. For instance,
$u_x^2/2$ contributes $-u_{xxx}$, whereas $f(u)$ contributes $f''(u)u_x$.

\subsection{Invariant tori and their dynamics}

Equip $[1,2]^{\mathbb N}$ and $\mathbb T^{\mathbb N}$ with their product
topologies. Let $\mu$ be the product Lebesgue probability measure on
$[1,2]^{\mathbb N}$. We use \emph{embedding} in the topological sense.
By compactness, every continuous injection of $\mathbb T^{\mathbb N}$
into $H^s$ is an embedding.
A real sequence $\nu$ is rationally independent if $\sum_j k_j\nu_j\ne0$
for every nonzero finitely supported integer sequence $k$.

\begin{theorem}[Infinite-dimensional invariant tori for a fixed perturbation of BO]
\label{thm:main}\label{thm:outer-main}
Let $I_f$ be an open interval containing zero and let
$f:I_f\to\mathbb R$ be real analytic with
$f(u)=\tfrac{a_4}{4}u^4+O(u^5)$ as $u\to0$.
Fix $\varepsilon\in\mathbb R$ with $\varepsilon a_4\ne0$. For every
$s>5/2$, every $r_*>0$, and every positive sequence $b_m\downarrow0$,
one can choose positive integers $j_1<j_2<\cdots$ with $j_m\ge 2^m$
and scales $0<a^{(m)}\le b_m$. For these choices there is a compact
set $E\subset[1,2]^{\mathbb N}$ with $\mu(E)>0$.
For $p=(p_m)_{m\ge1}\in E$, the reference squared amplitude of mode
$j_m$ in the polar chart \eqref{eq:prep-polar} at stage $m$ is
$\rho_m=(a^{(m)})^2p_m$.
There exist a jointly continuous map
\[
 K:E\times\mathbb T^{\mathbb N}\longrightarrow
                 H^s_0(\mathbb T;\mathbb R)
\]
and a frequency map $\nu:E\to\mathbb R^{\mathbb N}$ with continuous
coordinates such that
\begin{enumerate}
\item $\sup_{p\in E,\theta\in\mathbb T^{\mathbb N}}
\|K(p,\theta)\|_{H^s}<r_*$, and $K(p,\cdot)$ is an
embedding for every $p\in E$.
\item Each $\nu(p)$ is rationally independent. For $p\in E$ and $\theta\in\mathbb T^{\mathbb N}$,
$u(\tau)=K(p,\theta+\nu(p)\tau)$ is the unique $I_f$-valued solution of
\eqref{eq:main-bo} in $C^0(\mathbb R;H^s_0)\cap C^1(\mathbb R;H^{s-2}_0)$
with $u(0)=K(p,\theta)$. For every $\tau\in\mathbb R$ it satisfies
\begin{equation}\label{eq:main-integral}
 K(p,\theta+\nu(p)\tau)-K(p,\theta)
 =\int_0^\tau
 \partial_x\bigl(|D|u(\sigma)-u(\sigma)^2
                       +\varepsilon f'(u(\sigma))\bigr)\,d\sigma
 \quad\hbox{in }H^{s-2}_0.
\end{equation}
\item Every such trajectory is uniformly almost periodic in $H^s$ and
dense in $K(p,\mathbb T^{\mathbb N})$. No such trajectory has the form
$u(\tau)=Q(\phi+\tau\beta)$ with $d<\infty$, $\phi\in\mathbb T^d$,
$\beta\in\mathbb R^d$ and $Q:\mathbb T^d\to H^s$ continuous.
The flow on each embedded torus is uniquely ergodic.
\end{enumerate}
\end{theorem}

The parameter $p_m$ fixes the reference action $\rho_m/j_m$ in the chart
that introduces mode $j_m$.
The \hyperlink{proof-main}{proof of Theorem~\ref*{thm:main}} concludes
in Subsection~\ref{sec:outer-assembly}.

\subsection{Dynamics near constant equilibria}

Let $I$ be an open interval and let $g:I\to\mathbb R$ be real analytic.
We consider the equation
\begin{equation}\label{eq:general-bo}
 u_\tau=\partial_x\bigl(|D|u+g(u)\bigr).
\end{equation}
The spatial mean $m$ is conserved. For $m\in I$ write $H^s_m=m+H^s_0$.

\begin{corollary}[Infinite-dimensional invariant tori near constant equilibria]
\label{cor:general-analytic}
Fix $s>5/2$.

\emph{If $g$ is non-affine,} then for every $m_0\in I$ and $r_*>0$
there exist a mean $m\in I$, a compact set $E\subset[1,2]^{\mathbb N}$
of action labels with $\mu(E)>0$, a jointly continuous map
$K:E\times\mathbb T^{\mathbb N}\to H^s_m$, and a frequency map
$\nu:E\to\mathbb R^{\mathbb N}$ with continuous coordinates.
Each $K(p,\cdot)$ is an embedding, and
\[
 \sup_{p,\theta}\|K(p,\theta)-m_0\|_{H^s}<r_*.
\]
The common mean $m$ may differ from $m_0$. One may take $m=m_0$ if
$g''(m_0)g'''(m_0)\ne0$ or if $g$ is a polynomial of degree two.

Each $\nu(p)$ is rationally independent. For $p\in E$ and
$\theta\in\mathbb T^{\mathbb N}$,
$u(\tau)=K(p,\theta+\nu(p)\tau)$ is the unique $I$-valued solution of
\eqref{eq:general-bo} in $C^0(\mathbb R;H^s_m)\cap C^1(\mathbb R;H^{s-2})$
with $u(0)=K(p,\theta)$. The conclusions of
Theorem~\ref{thm:main}(3) hold on each torus.

\emph{If $g(u)=bu+c$,} every global $I$-valued $H^s$ solution has the form
$u(\tau)=U(\tau,b\tau)$ for some continuous $U:\mathbb T^2\to H^s$.
Thus \eqref{eq:general-bo} has no embedded infinite product torus on which
the flow is topologically conjugate to a translation flow with
rationally independent frequencies.
\end{corollary}

When $g''(m)g'''(m)\ne0$, rescaling $u-m$ and passing to a moving frame
give \eqref{eq:main-bo} with a nonzero quartic coefficient
(Lemma~\ref{lem:mean-normalization}). Returning to the original frame
adds $g'(m)j$ to the frequencies on the ambient torus, where $j$ lists
the chosen sites. This can change the integer relations, so we apply
the shift before selecting a subtorus (Proposition~\ref{prop:mean-drift}).

If $g'''\not\equiv0$, the zeros of $g''g'''$ are isolated by analyticity.
Thus in the \hyperlink{proof-general-analytic}{proof of Corollary~\ref*{cor:general-analytic}}
we can apply Theorem~\ref{thm:mean-fixed} at means arbitrarily close to $m_0$.
Propositions~\ref{prop:mean-quadratic} and~\ref{prop:mean-affine} treat the
quadratic and affine cases, respectively.

\subsection{Relation to existing results}

\paragraph{Invariant tori for BO and its perturbations.}
BO has explicit finite-phase solutions \cite{DK,SI}.
Every real $L^2$ solution is almost periodic in time
\cite[arXiv version, Theorem~2 and Remark~1.2(i)]{GK}.
Even with all Birkhoff actions positive, two basic frequencies may suffice
\cite[Theorem~6 and Remark~11]{GKTperiodic}. No finite set of frequencies
suffices for our solutions (Theorem~\ref{thm:main}(3)).

For each finite $J\subset\mathbb N$, Liu--Yuan \cite[Theorem~8.2]{LY}
obtain quasiperiodic solutions with frequencies near $(j^2)_{j\in J}$
for sufficiently small Hamiltonian perturbations of BO with bounded
analytic gradient. The perturbing vector field loses one derivative.
The smallness threshold may depend on $J$. Our passage to the limit also
requires estimates comparing embeddings as $J$ grows (Subsection~\ref{sec:outer-embedding}).

Baldi \cite[Theorem~1.2 and Remark~1.3(i)]{Baldi} constructs
time-periodic solutions of reversible BO-type equations with leading
nonlinearity $\partial_x(u^3)$. The leading profiles of these solutions
can contain arbitrarily many spatial modes. Yan \cite{Yan} obtains
two-frequency solutions for the nonlinearity $u^4u_x=\partial_x(u^5/5)$.
For this flux, $g''(m)g'''(m)\ne0$ at every $m\ne0$, so
Corollary~\ref{cor:general-analytic} gives tori with infinitely many
rationally independent frequencies at each such mean.
Mi--Zhang \cite{MZ} obtain quasiperiodic solutions for BO with external
forcing $\partial_x F(\omega\tau,x,u)$.

\paragraph{BO coordinates and long-time estimates.}
At a real finite-gap potential, Kappeler--Montalto \cite{KM} show that
the leading factors in columns $n$ and $-n$ of the inverse Birkhoff
differential are reciprocals for $n$ above the last open gap.
In scaled coordinates, G\'erard--Kappeler--Topalov
\cite[Corollary~C.1(ii)]{GKTgauge} show that for each fixed real
$u\in H^s_0$, $s>3/2$, the inverses of the Birkhoff and gauge differentials
differ by an operator gaining one derivative (Subsection~\ref{sec:initial-bootstrap}).
Theorem~\ref{thm:actual-initialization}(1) gives a uniform estimate on
a small complex $\ell^1$ ball. After subtracting the projected leading
term from each column $j$ and multiplying the remainder by $|j|$,
we obtain uniformly bounded absolute row and column sums.

Bambusi--G\'erard \cite[Theorem~2.2]{BGBO} prove exponentially long
stability of the actions near states with precisely the first $N$ gaps
open. Their perturbing vector field maps a neighborhood of these states
in $H^{1/2}_0$ into $H^{1/2}_0$. The perturbing vector field
in \eqref{eq:main-bo} loses one derivative.

For generalized BO with a local Hamiltonian density analytic near zero
and a nonzero quartic coefficient, Bernier--Gr\'ebert
\cite[arXiv version, Theorem~1, (3)--(8)]{BGgBO} obtain
$\|u(\tau)\|_{\dot H^s}\le 2\delta$ for $|\tau|\le\delta^{-R}$,
where $\delta=\|u(0)\|_{\dot H^s}$. For each $R>0$ and $s>s_0(R)$,
this holds on an open set asymptotically dense near zero in $H^s_0$.
In their random Fourier action model the rescaled data belong to this
set with probability tending to one as the amplitude tends to zero.

In a nontrivial zero-momentum combination of their quartic frequency
corrections, let $K$ be the largest index with nonzero net multiplicity.
In the coefficient of the action at $K$, the cubic BO Hamiltonian
contributes zero and the local quartic term contributes a nonzero amount
\cite[arXiv version, Theorem~2, (23), and Remark~4.4, (73)]{BGgBO}.
Here we need uniform control of the frequency variation over the finite
approximations of a completed torus (Subsection~\ref{subsec:proof-structure}).

\paragraph{Tori for other Hamiltonian PDEs.}
Theorem~\ref{thm:main} uses product measure on action labels for a fixed equation.
Kuksin--P\"oschel \cite{KP96} constructed finite-dimensional KAM tori for
the nonlinear Schr\"odinger equation (NLS) with Dirichlet conditions.
By varying a potential, Bourgain \cite{Bou96} obtained almost-periodic
solutions for a nonlinear wave equation and P\"oschel \cite{Poschel}
for NLS. P\"oschel iterated a KAM theorem for finite-dimensional tori.

With Fourier multipliers as parameters, Bourgain \cite{Bou05} and
Geng--Hong \cite{GH} constructed full-dimensional tori for periodic NLS
and a fifth-order KdV-type equation, respectively.
Biasco--Massetti--Procesi \cite{BMPtori} treat finite- and infinite-dimensional
NLS tori with external parameters. For almost every Fourier multiplier they
also construct weak almost-periodic solutions of finite Sobolev regularity
\cite[Theorem~1]{BMPweak}.

For derivative NLS, Wu--Yuan \cite[Theorem~1.4]{WYDNLS} obtain a
full-dimensional torus for a set of convolution potentials of positive
product measure. For quintic NLS, Cong \cite{Cong} chooses the convolution
potential to construct a full-dimensional torus.
Biasco--Corsi--Gentile--Procesi \cite[Theorem~2.3]{BCGP} obtain a set of
convolution potentials of asymptotically full measure as the coupling
tends to zero. For each retained potential, the corresponding set of
Gevrey initial data also has asymptotically full measure.

\paragraph{Successive enlargement and prescribed sites.}
For periodic NLS with nonlinearity $h(|u|^2)u$ and no external parameters,
Bernier--Gr\'ebert--Robert \cite[Theorem~1.6(iii),(v)]{BGR} add one
tangential mode at a time. They assume
$h$ is real entire, $h(0)=0$, $h'(0)\ne0$, and
$|h(z)|\le C\exp(C\sqrt{|z|})$ for all $z\in\mathbb C$.
In the initial action domain their retained set has asymptotically full
measure as the amplitude tends to zero. Each corresponding finite-dimensional
torus is a Hausdorff limit of nonresonant infinite-dimensional tori.
For the successive action parameters they retain a set of positive
product measure \cite[Lemmas~9.11 and~9.16]{BGR}.
When one independent resonance remains, we follow their construction
\cite[Proposition~9.17]{BGR} and fix one integer combination of the angles
(Subsection~\ref{sec:outer-resonance}). They also discuss varying the frequencies
through initial data for perturbed KdV and BO \cite[Section~1.2]{BGR}.

For periodic NLS with $h$ analytic near zero, $h(0)=0$ and $h'(0)\ne0$, Bernier--Procesi
\cite[Theorem~2.4, Corollary~2.5 and Lemmas~6.9--6.10]{BP} control the
dependence of all frequencies on the amplitudes and construct tori for any
prescribed infinite set of tangential sites, including $\mathbb Z$.

For the perturbed modified KdV (mKdV) equation $u_\tau=-u_{xxx}+\partial_x(2u^3+u^5)$,
Wu--Yuan \cite[Theorem~1.1 and Section~1.4]{WYMKDV} allow any prescribed
infinite $S\subset\mathbb N$ with $\sum_{j\in S}j^{-1}<\infty$.
For $s\ge2$, sufficiently small $\delta>0$ and $0<\vartheta<1$, they choose an action
box in which a set of relative product measure at least $1-\vartheta$
gives tori with rationally independent frequencies and $H^{s+4}$ norm
at most $\delta$ along every orbit. In Theorem~\ref{thm:main} we prescribe
bounds $b_m$ on the scales $a^{(m)}$ and choose the sites successively.
Since $j_m\ge2^m$, we have $\sum_m j_m^{-1}\le1$.

Wu--Yuan use momentum conservation to cancel the common transport in the
divisors. Adjacent gaps grow quadratically for mKdV. For BO the gap
$(j+1)^2-j^2=2j+1$ grows like the multiplier of $\partial_x$.
In the off-diagonal quadratic homological equation we truncate the
angular Fourier series of the right-hand side. Removing the angular
dependence of the diagonal by a phase change can introduce higher modes
but preserves $j\cdot k=n-m$ for $n\ne m$. Thus we impose \eqref{eq:csinv-full-cut}
for every such $k$. Proposition~\ref{prop:csinv-critical} uses the gap
and momentum conservation to bound the normal component of the
generating vector field on a narrower angular strip.

\subsection{Proof structure and the order of choices}
\label{subsec:proof-structure}

We start with an invariant circle (Lemma~\ref{lem:canonical-seed}).
At stage $m$ we have an invariant torus $K_m(p,\cdot):\mathbb T^m\to H^s_0$
for each $p$ in a compact set $E_m\subset[1,2]^m$ (Table~\ref{tab:proof-dependencies}).
After $N\ge0$ inner steps we have an approximation $K_{m,N}$ and a
bi-Lipschitz chart $\omega_N$ of reduced frequencies on $E_m$.
We choose the next site and its amplitude scale before fixing $N$.
We index the new inner iteration by $\nu$.

Two errors tend to zero as $N\to\infty$. The physical embedding and
frequency errors are bounded by $\eta_N$. The \emph{Taylor defect}
consists of the terms of weight at most two in the Hamiltonian remainder,
with weight two for the action displacements $y$ and parameter $\alpha$
and one for the normal variables. Its norm on fixed domains is at most
$\delta_N$ (Lemma~\ref{lem:cs-fixed-defect}).

For the bounded part of the Hamiltonian we control the sum of the
component norms uniformly in $N$. For $N\ge N_{\rm in}$ the finite changes of variables
have common complex domains. Their analytic bounds, the bi-Lipschitz
bounds for $\omega_N$ and the bounds for the normal frequency corrections
and their primitives are uniform at this stage. We call these indices
\emph{eligible} (Definition~\ref{def:cs-stage}, items~3--5).

Fix the tolerances for relative measure loss and changes in the embedding
and inherited physical frequencies. Fix the inherited threshold and set
$\gamma_t=\bar\gamma\langle t\rangle^{-A_0}$ for nonzero charges,
with $A_0>2$ and $\langle t\rangle=1+|t|$.
For each $t>j_m$ and eligible $N$, let $E_{t,N}\subseteq E_m$ consist
of the labels passing both zero-amplitude tests
(Theorem~\ref{thm:uniform-actual-feedback}). The inherited test includes
$t$ among the normal sites. The second excludes $t$ from those sites
and treats each charge $\ell=a_+-a_-$ with $0<|\ell|\le6$ separately.

For $p\in E_{t,N}$ we remove the defect and normalize at fixed $\alpha$.
Averaging over the new phase retains only equal powers of $w_t,w_{-t}$,
giving an analytic function of $r=w_tw_{-t}$ near zero. On the real
slice $r$ is the squared amplitude and $r/t$ the canonical action.

We recover physical frequencies on the momentum graph $\alpha=M$.
With the old actions fixed at their centers and the other normals zero,
$M=r$, so differentiation along the graph acts by
$\partial_r+\partial_\alpha$. Subtracting the common transport velocity
times each spatial index gives the reduced frequencies
(Lemma~\ref{lem:ph-physical-reduced}). At fixed $p$, averaging the reduced
frequency $\nu_{t,N}^{\rm red}$ over the old angles $\theta$ gives
\begin{equation}\label{eq:cs-physical-slope-summary}
 d_{t,N}(p):=\left.\frac{d}{dr}\langle\nu_{t,N}^{\rm red}\rangle_\theta\right|_{r=0}
   =\mu_N(p)t+O_{\rm old}(1),\qquad
 \mu_N(p)=-\frac{\varepsilon}{2}
       \big\langle f^{(4)}(u_{{\rm old},N})\big\rangle_{x,\theta}.
\end{equation}
Here $u_{{\rm old},N}=K_{m,N}(p,\theta)$ and $\mu_N$ is defined on $E_m$.
At zero background $\mu_N=-3\lambda$. Since $K_m$ is small and
$K_{m,N}\to K_m$ uniformly in $H^s$, we can increase $N_{\rm in}$
independently of $t$ to ensure $|\mu_N|\ge3|\lambda|/2$ on $E_m$
(Remark~\ref{rem:uniform-mu}). For large $t$ and eligible $N$, the
remainder and the other averaged reduced frequency slopes at zero
are uniformly bounded on each $E_{t,N}$. Thus $|d_{t,N}|\asymp t$
(Theorems~\ref{thm:prepared-feedback} and~\ref{thm:uniform-actual-feedback}).

Choose $t$ sufficiently large and fix the preparation bounds and the
thresholds for entry and iteration. Choose the amplitude scale $a$,
then one eligible $N$ with sufficiently small $\delta_N,\eta_N$.
We impose both preparation tests at this $N$ alone
(Theorem~\ref{thm:cs-enlargement} and Table~\ref{tab:enlargement-order}).

After Cartesian preparation we restore the defect composed with the
preparation map. In the polar chart \eqref{eq:prep-polar}, $r=\rho+tY_t$
with new action displacement $Y_t$ and $\rho=a^2p_{\rm new}$, $1\le p_{\rm new}\le2$.
After the projection \eqref{eq:iter-mass-projection} and averaging, but
before the entry shears, the reduced frequency slopes differ from their
values at zero with the defect removed by $O_t(\rho+\delta_N)$
(Lemma~\ref{lem:cs-fixed-defect} and Subsection~\ref{subsec:cs-chart-closure}).

For the measure estimate we vary $\eta=\omega_N(p)$ at fixed $\rho$
(Lemma~\ref{lem:cs-uniform-exclusion}). To invert the enlarged frequency
map on $\omega_N(E_{t,N})\times[a^2,2a^2]$ we also vary $\rho$ at fixed
$\eta$. In the first comparison the old components are a small Lipschitz
perturbation of $\eta$. In the second the new component is monotone with
slope of magnitude comparable to $t$. The old components are uniformly Lipschitz in $\rho$ and the new one in $\eta$. Hence for $t$ large and $2a^2+\delta_N$ sufficiently small
at that site the map is bi-Lipschitz onto its image. In the scaled metric
\eqref{eq:restart-parameter-norm} the inverse bound \eqref{eq:cs-normalized-inverse} depends on $a$.

We apply the scalar entry test, perform the two shears and apply the full
signed test. Since exclusions can destroy the product structure, we compare
retained pairs directly. The entry tests and iteration leave
$E_{m+1}\subseteq E_{t,N}\times[1,2]$. Infinite labels with every prefix
in the corresponding $E_m$ form $E_\infty$. Summable relative losses,
each less than one, give $\mu(E_\infty)>0$ (Theorem~\ref{thm:outer-product}).

Evaluated on the first $m$ labels and angles, $K_m$ converges uniformly
in $H^s$ on $E_\infty\times\mathbb T^{\mathbb N}$ by summability of the
changes. Each physical frequency coordinate also converges uniformly.
By compactness and injectivity, angles at distance $d_m\ge2^{-m}$ have
images at least $\sigma_m>0$ apart, uniformly on $E_m$
(Subsection~\ref{sec:outer-embedding}). Keeping the total subsequent displacement
of each point below $\sigma_m/2$ preserves injectivity
(Lemma~\ref{lem:outer-separation}). The integrated equations pass to
the limit in $H^{s-2}_0$ (Theorem~\ref{thm:outer-integral} and
Corollary~\ref{cor:outer-bo-flow}).

The limiting rotation may still satisfy an integer relation.
At stage $m$ the common transport cancels from $k\cdot\nu^{(m)}$ if
$k\cdot j=0$, where $j=(j_1,\ldots,j_m)$. For such $k\in\mathbb Z^m$
with $0<|k|_1\le m$, subsequent stages preserve at least half the positive
lower bound for $|k\cdot\nu^{(m)}|$. This eventually covers every nonzero
finitely supported integer vector of zero spatial charge
(Lemma~\ref{lem:outer-locks}). Thus the charge $k\mapsto\sum_i k_i j_i$ embeds the
resonance group of $\nu^\infty(p)$ into $\mathbb Z$, so the group has rank at most one.

On a compact subset $E\subseteq E_\infty$ of positive measure the group
is constant (Corollary~\ref{cor:outer-common-type}). If it is trivial,
take $\nu(p)=\nu^\infty(p)$ for $p\in E$. Otherwise a primitive vector $k_*$ generates it.
One unimodular change of finitely many angles $\phi=A\theta$ with first row
$k_*$ gives $A\nu^\infty(p)=(0,\nu(p))$ for all $p\in E$.
Fixing $\phi_1=0$ leaves the rationally independent frequencies of
Theorem~\ref{thm:main}.

\begin{center}\begin{minipage}{\linewidth}\centering\small
\captionof{table}{Principal results used in the proof of
Theorem~\ref{thm:main}.}\label{tab:proof-dependencies}
\begin{tabular}{>{\raggedright\arraybackslash}p{0.177\linewidth}
                >{\raggedright\arraybackslash}p{0.253\linewidth}
                >{\raggedright\arraybackslash}p{0.48\linewidth}}
\toprule
Step & Principal results & Use in the proof\\
\midrule
BO coordinates & Thm.~\ref{thm:actual-initialization},
Prop.~\ref{prop:coord-one-loss}
& The leading factors at $\pm n$ are reciprocal.
The perturbing field loses one derivative.\\[3pt]
Hessian estimates & Thms.~\ref{thm:actual-scalar} and~\ref{thm:seed-balanced},
Props.~\ref{prop:history-frame-composition}--\ref{prop:history-bo-quartic}
& Compute balanced derivatives and control normalized
diagonal remainders after composition.\\[3pt]
Homological equations & Props.~\ref{prop:csinv-critical} and~\ref{prop:csinv-arithmetic}
& One momentum constraint governs both the equations
and the measure estimates.\\[3pt]
Finite preparation & Thms.~\ref{thm:gen-flow}, \ref{thm:gen-dispersion-history}
and~\ref{thm:prep-finite}
& At fixed $t$, normalize terms of total weights 3 to 6
and weight at most two in $(y,w)$
\eqref{eq:prep-grading}--\eqref{eq:prep-jet-range}.\\[3pt]
Frequency variation & Thm.~\ref{thm:prepared-feedback}
& For small backgrounds the new slope has magnitude
comparable to $t$. The others remain bounded.\\[3pt]
Inner iteration & Prop.~\ref{prop:iter-positive-strip}, Thm.~\ref{thm:restart-nonlinear},
Lemmas~\ref{lem:cs-majorants} and~\ref{lem:iter-batch-primitives}
& Retain a positive strip width, sum the errors and
bound the strong norms and diagonal primitives.\\[3pt]
Physical reconstruction & Lemmas~\ref{lem:cs-physical-reconstruction}--\ref{lem:cs-physical-inverse},
Prop.~\ref{prop:cs-physical-comparison}
& Compare the physical embeddings and inherited frequencies
as each mode is added.\\[3pt]
Uniformity in $N$ & Lemma~\ref{lem:uniform-companions},
Prop.~\ref{prop:uniform-labelled-history}, Thm.~\ref{thm:uniform-actual-feedback}
& Uniform slope estimates on each $E_{t,N}$ allow us to choose
the site and scale before the stopping index.\\[3pt]
First torus and enlargement & Lemma~\ref{lem:canonical-seed},
Thm.~\ref{thm:cs-enlargement}
& Bound the loss of measure and changes in the
embedding and inherited frequencies.\\[3pt]
Iteration for BO & Thm.~\ref{thm:actual-realization}
& Verify the hypotheses of Theorem~\ref{thm:outer-closure} for BO.\\[3pt]
Passage to the limit & Thm.~\ref{thm:outer-product}, Cor.~\ref{cor:outer-common-type},
Thm.~\ref{thm:outer-closure}
& Obtain tori with rationally independent frequencies
on a set of positive product measure.\\
\bottomrule
\end{tabular}
\end{minipage}\end{center}

\Needspace{25\baselineskip}
\subsection{Notation and conventions}

\emph{Actions.} Let $S=\{j_1,\ldots,j_d\}$ be the tangential sites, with angles $\theta$ and
canonical action displacements $y$. Write $j=(j_1,\ldots,j_d)$.
For $n>0$ outside $S$, the normal coordinates $w_n,w_{-n}$ are
independent on complex domains. Write $r_n=w_nw_{-n}$.
The canonical action is $r_n/n$. On the real slice
$w_{-n}=\overline{w_n}$, so $r_n=|w_n|^2$ is the squared amplitude.
In Section~\ref{sec:reduced-feedback}, $r=r_t$.
In Sections~\ref{sec:ordinary-correction}--\ref{sec:cs-majorants},
$r$ is the normal radius. Our conventions are $X_GF=\{F,G\}$, $\{w_n,w_{-n}\}=in$ and $\{\theta_i,y_j\}=\delta_{ij}$.

\emph{Frozen bracket.} The centered momentum $M=j\cdot y+\sum_{n>0,\,n\notin S}r_n$
generates spatial translations. Holding $\alpha$ fixed gives $\{\alpha,F\}=0$.
The \emph{central derivative} $H_\alpha$ is taken at fixed phase variables.
Subtracting its angular mean $c$ at $y=w=\alpha=0$ gives the
\emph{centered derivative} $Z=H_\alpha-c$. On the graph $\alpha=M$,
Lemma~\ref{lem:cs-physical-reconstruction} recovers the physical flow of $F$
by integrating $F_\alpha$ along the frozen trajectory and translating by the resulting phase.

\emph{Selected site.} For $w_t^{a_+}w_{-t}^{a_-}$, the charge $\ell=a_+-a_-$ contributes
$t\ell$ to momentum and, for angle-independent frequencies,
$\ell\nu_t$ to the divisor in \eqref{eq:csinv-D}, where
$\nu_t$ is the frequency of site $t$ in the quadratic Hamiltonian.
In \eqref{eq:cs-physical-slope-summary}, $\nu_{t,N}^{\rm red}$ is its reduced
frequency after preparation. In \eqref{eq:prep-polar}, $\ell$ becomes
the Fourier index of the new angle $\phi$. For the two weights see \eqref{eq:prep-grading}--\eqref{eq:prep-jet-range}.

\emph{Frequencies.} After $N$ inner steps at stage $m$ the approximate
physical frequency vector is $\nu_N=\omega_N+c_Nj$, where $\omega_N$ is the reduced frequency vector
and $c_N$ the translation speed. As $N\to\infty$, $\nu_N\to\nu^{(m)}$
uniformly on $E_m$ (Definition~\ref{def:cs-stage}). As $m\to\infty$,
$\nu_i^{(m)}(p_1,\ldots,p_m)\to\nu_i^\infty(p)$ uniformly on $E_\infty$
for each fixed $i$ (Lemma~\ref{lem:outer-locks}).

\emph{Parameters.} At zero action, Theorem~\ref{thm:uniform-actual-feedback}
uses $\eta=\omega_N(p)$ as coordinates for the labels.
The approximation error is bounded by $\eta_N$. The inner iteration uses the metric
$|\eta-\eta'|_\infty+|\rho-\rho'|/a^2$ of \eqref{eq:restart-parameter-norm}.
Unless specified, $C_{\rm old}$ may depend on the stage, tolerances
and threshold schedules, and $C_t$ also on the homological estimates at $t$.
Both are independent of $a$. The estimate for restoring the defect
in Subsection~\ref{subsec:cs-chart-closure} is uniform in eligible $N$ on each $E_{t,N}$.


\clearpage
\part{Nonlinear Fourier coordinates}
\section{High-frequency estimates for the BO Birkhoff map}
\label{sec:wiener-birkhoff}

In scaled Birkhoff coordinates $v=F(u)$, the unperturbed BO Hamiltonian
depends only on the actions. Write $\Psi=F^{-1}$. The perturbation is
$\varepsilon P(v)$, where $P(v)=\langle f(\Psi(v))\rangle$.
To estimate how the frequency of each new mode varies with its squared
amplitude, we need bounds on the derivatives of $P$ that are uniform
in the mode index.

Let $u=\Psi(v)$ with $\sum_{j\ne0}|v_j|<r$ for sufficiently small $r$.
The leading terms of $d\Psi(v)e_n$ and $d\Psi(v)e_{-n}$ are pointwise
reciprocals. The errors in these columns
and the mixed derivative $d^2\Psi(v)[e_n,e_{-n}]$ are $O(n^{-1})$
in the Wiener norm by \eqref{eq:main-initial-columns}--\eqref{eq:main-initial-jets}.
The chain rule therefore gives
\[
 \partial_{v_{-n}}\partial_{v_n}P(v)
    =\langle f''(u)\rangle+O(n^{-1}),
\]
uniformly for such $v$ as $n\to\infty$.

For $t\ge1$ set $r_t=v_tv_{-t}$ and $a_f(v)=\langle f''(u)\rangle$.
Write $\overline P_t$ and $\overline{a_f}_{\,t}$ for the respective averages
of $P$ and $a_f$ under
$v_{\pm t}\mapsto e^{\pm i\phi}v_{\pm t}$ with all other coordinates fixed.
At $v_{\pm t}=0$,
\[
 \partial_{r_t}^2\overline P_t
 =\tfrac12\langle f^{(4)}(u)\rangle+O(t^{-1}),\qquad
 \partial_{r_t}\overline{a_f}_{\,t}
 =\langle f^{(4)}(u)\rangle+O(t^{-1}).
\]
Subtracting the common transport term $\varepsilon t\,\overline{a_f}_{\,t}$
from $\varepsilon t\,\partial_{r_t}\overline P_t$ and differentiating
in $r_t$ gives the contribution of $\varepsilon P$ to the reduced frequency
slope in the original Birkhoff coordinates. For fixed $\varepsilon$ this is
$-\tfrac{\varepsilon t}{2}\langle f^{(4)}(u)\rangle+O(1)$. See \eqref{eq:seed-fourth-jets} and the single-mode
calculation following \eqref{eq:seed-defect}.

\subsection{Scaled Birkhoff coordinates}
\label{sec:initial-scope}

For a Fourier series $w=\sum_{j\in\Z}w_j e_j$, we use the norms
\[
 \|w\|_{\cA_s}=\sum_{j\in\Z}(1+|j|)^s|w_j|,\qquad
 \|w\|_{\cW_\beta}=\sum_{j\in\Z}e^{\beta|j|}|w_j|,
 \qquad s\in\R,\quad\beta\ge0.
\]
Thus $\cA_0=\cW_0$ is the Wiener algebra of absolutely convergent
Fourier series. We write $\cW_{\beta,0}$ for the mean-zero
subspace $\{w\in\cW_\beta:w_0=0\}$. For both potentials and scaled
coordinates we use the complex balls
\[
 B_\beta(r)=\{v\in\cW_{\beta,0}:\|v\|_{\cW_\beta}<r\},
 \qquad \beta\ge0,\quad r>0.
\]

We identify sequences indexed by the nonzero integers with mean-zero
Fourier series and write $e_j$ for both the $j$th coordinate vector and
the corresponding Fourier mode. In norms of products we include the
constant mode. For these sequences set
$\|v\|_{h^p}^2=\sum_{j\ne0}|j|^{2p}|v_j|^2$.

\paragraph*{Scaling and phase convention.}
Let $\Phi$ denote the canonical BO Birkhoff map. For real $u$, write
$\Phi(u)=(z_n(u))_{n\ge1}$. For $s>-1/2$, G\'erard, Kappeler and Topalov
\cite[arXiv version, Theorem~1.1 and Remark~1.3]{GKT} proved that
\[
 \Phi\colon H^s_0(\mathbb T;\mathbb R)\longrightarrow
 \left\{(z_n)_{n\ge1}\in\C^{\N}:
        \sum_{n\ge1}n^{2s+1}|z_n|^2<\infty\right\}
\]
is a real-analytic diffeomorphism. Here the target is viewed as a real
Hilbert space. We represent it by signed sequences, setting
$z_{-n}=\overline{z_n}$ for $n\ge1$. In its complexification,
$z_n$ and $z_{-n}$ vary independently. With these signed coordinates,
$\Phi$ is biholomorphic between neighborhoods of zero in the complexified
Sobolev and sequence spaces.

The scaling $v_{\pm n}=\sqrt n\,z_{\pm n}$ identifies the target with
$\{v\in h^s:v_{-n}=\overline{v_n},\,n\ge1\}$. Write $F(u)=v$ and
$\Psi=F^{-1}$. With the phase normalization of Kappeler and
Montalto \cite[arXiv version, (1.13)--(1.14)]{KM}, the differentials at
zero are $dF(0)=-\mathcal F$ and $d\Psi(0)=-\mathcal F^{-1}$,
where $\mathcal F h=(h_j)_{j\ne0}$ is the Fourier transform.

\paragraph*{Poisson bracket.}
For sufficiently regular mean-zero gradients with respect to the
bilinear pairing $(a,b)\mapsto\av{ab}$, we use the Gardner bracket
\[
 \{A,B\}=\av{(\nabla A)\partial_x(\nabla B)},\qquad X_H A=\{A,H\}.
\]
With this choice of sign, opposite to that in
\cite[arXiv version, display before Proposition~4.1]{GKT}, the scaled
coordinates satisfy $\{v_n,v_{-n}\}=in$ for $n>0$.

\paragraph*{Hamiltonian and momentum.}
For $n\ge1$ set $r_n=v_nv_{-n}$. The $n$th Birkhoff action is $I_n=r_n/n$.
Write $H_{\mathrm{BO}}$ for the unperturbed part of $H$, obtained by
setting $\varepsilon=0$. For smooth data, the BO action formula
\cite[arXiv version, Proposition~8.1]{GK} and the momentum trace formula
\cite[arXiv version, (1.12) and Theorem~A.1(i)]{KM} give
\begin{equation}\label{eq:coord-exact-bo}
 \begin{aligned}
 H_{\mathrm{BO}}(\Psi(v))
   &=h_2(v)+B_4(v)
     =\sum_{n\ge1}n r_n-\sum_{n,k\ge1}\frac{r_nr_k}{\max(n,k)},\\
 \frac12\langle\Psi(v)^2\rangle
   &=\sum_{n\ge1}nI_n=\sum_{n\ge1}r_n.
 \end{aligned}
\end{equation}
Here $h_2$ and $B_4$ are the quadratic and quartic terms.
For $h=h((r_n)_{n\ge1})$, $\dot v_n=in(\partial_{r_n}h)v_n$ for $n>0$.
Thus the momentum generates translations $v_n\mapsto e^{in\sigma}v_n$.

On the real subspace $r_n=|v_n|^2$, so
$h_2(v)=\tfrac12\|v\|_{h^{1/2}}^2$ and its form domain is $h^{1/2}$.
The quartic term defines a continuous polynomial on $\cA_0$ with
$|B_4(v)|\le\|v\|_{\cA_0}^4$.

\paragraph*{Matrix norms.}
The operator $D=-i\partial_x$ satisfies $De_j=je_j$.
We use its inverse on the nonzero Fourier modes,
$D^{-1}e_j=j^{-1}e_j$ for $j\ne0$, and set $D^{-1}e_0=0$.
Let $J$ denote the row and column index set. For the Birkhoff
differential take $J=\Z\setminus\{0\}$. For each Hessian block the
two mode signs are fixed, and $J=\{1,2,\ldots\}$ indexes the mode
magnitudes. The two-sided Schur norm of an infinite matrix
$A=(A_{ij})_{i,j\in J}$ is
\begin{equation}\label{eq:coord-schur}
 \|A\|_{\mathfrak S}
 =\max\left\{\sup_{i\in J}\sum_{j\in J}|A_{ij}|,
             \sup_{j\in J}\sum_{i\in J}|A_{ij}|\right\}.
\end{equation}
Write $\mathfrak S$ for the matrices of finite norm \eqref{eq:coord-schur}.
On Hessian blocks, multiplication by $D_+=\operatorname{diag}(n)_{n\ge1}$
on the left weights rows and on the right weights columns. For $\rho\ge0$, set
\begin{equation}\label{eq:seed-ideal}
 \|A\|_\rho=\bigl\|(e^{\rho|n-m|}A_{nm})_{n,m\ge1}\bigr\|_{\mathfrak S},
 \qquad
 \|R\|_{\mathcal I_\rho}=\|D_+R\|_\rho+\|RD_+\|_\rho .
\end{equation}
Let $\mathcal I_\rho$ be the space of blocks for which the last norm is finite.

Parts (1) and (2) of the following theorem concern the inverse Birkhoff
map. Parts (3) and (4) estimate the derivatives of $P$ and the Hessian of $B_4$.

\begin{theorem}[Derivative estimates for the inverse Birkhoff map and the perturbation]
\label{thm:actual-initialization}
There is a radius $r_{\mathrm B}>0$, independent of $f$ and $\varepsilon$
in \eqref{eq:main-bo}, such that (1) and (2) hold on $B_0(r)$ for every
$0<r<r_{\mathrm B}$. For each density $f$ analytic near zero there is
a radius $0<r_f\le r_{\mathrm B}$ such that, for every $0<r<r_f$,
(3) holds on $B_0(r)$ and (4) holds on the domains specified there.
We choose $r_f$ so that $\|\Psi(v)\|_{\cW_\beta}$
is less than the radius of convergence of $f$ for all $\beta\ge0$
and $v\in B_\beta(r_f)$.

\begin{enumerate}
\item Set $G(v)=-\exp(D^{-1}\Psi(v))$. The profile $G$ and its pointwise
reciprocal $G^{-1}$ are bounded holomorphic maps into $\cA_1$.
For $n\ge1$, $j\ne0$ and $\sigma=\pm1$,
\begin{align}
 d\Psi(v)e_{\pm n}&=G(v)^{\pm1}e_{\pm n}+E_{\pm n}(v),\notag\\
 \sup_{n\ge1} n\|E_{\pm n}(v)\|_{\cA_0}&\le C,
 \qquad \|d(G^\sigma)(v)[e_j]\|_{\cA_0}\le C/|j|.
 \label{eq:main-initial-columns}
\end{align}
The leading term in \eqref{eq:main-initial-columns} need not have mean
zero. Let $P_0$ remove the constant Fourier coefficient and set
$T_v e_{\pm n}=P_0(G(v)^{\pm1}e_{\pm n})$.
Then $(d\Psi(v)-T_v)D$, initially defined on mean-zero trigonometric
polynomials, extends to a bounded operator on $\cW_{0,0}$ with columns
$jP_0E_j(v)$ and uniformly bounded Schur norm \eqref{eq:coord-schur}.
These bounds also hold for every fixed order of differentiation
with respect to $v$ on $B_0(r')$ for $0<r'<r$.

\item For each integer $q\ge2$, all $n,m\in\Z\setminus\{0\}$ and
all $h_3,\ldots,h_q\in\cW_{0,0}$,
\begin{equation}\label{eq:main-initial-jets}
 \|d^q\Psi(v)[e_n,e_m,h_3,\ldots,h_q]\|_{\cA_0}
 \le C_q\left(|n|^{-1}+|m|^{-1}\right)
          \prod_{a=3}^q\|h_a\|_{\cA_0}.
\end{equation}
Here $C_q$ may depend on $r$. One large index alone does not
ensure decay in \eqref{eq:main-initial-jets}
(Remark~\ref{rem:coord-sharp-input}).

\item Let $u=\Psi(v)$, $P(v)=\av{f(u)}$, $c(v,x)=f''(u(x))$ and
$a_f(v)=\av{c(v,\cdot)}$. The sequence of normalized diagonal remainders
\[
 d_n(v)=n\bigl(d^2P(v)[e_n,e_{-n}]-a_f(v)\bigr),\qquad n\ge1,
\]
defines a bounded holomorphic map into $\ell^\infty$.
For each integer $q\ge1$, let $n_1,\ldots,n_{2q}$ consist of $q$ positive
and $q$ negative indices, with repetitions allowed. Their sum need
not vanish. Then
$d^{2q}P(v)[e_{n_1},\ldots,e_{n_{2q}}]$ differs from the Fourier
coefficient of $f^{(2q)}(u)$ at $-\sum_j n_j$ by at most
$C_{q,f,r}/\min_j|n_j|$.
Both remainder estimates hold for derivatives of each fixed order in
$v$ on smaller balls, with constants depending also on the order
and the smaller radius.

\item For $v\in B_0(r)$, define the remainder
$\mathcal R_P(v)=(R_{nm}(v))_{n,m\ge1}$ in the mixed Hessian block of $P$ by
\begin{equation}\label{eq:main-scalar-symbol}
 R_{nm}(v):=\partial_{v_{-n}}\partial_{v_m}P(v)
              -\widehat{c(v,\cdot)}(n-m).
\end{equation}
Here $\widehat c(k)=\langle c e_{-k}\rangle$ is the $k$th spatial Fourier
coefficient of $c=c(v,\cdot)$. The matrix $(\widehat c(n-m))_{n,m\ge1}$
is the Toeplitz part of the mixed Hessian, with symbol $c$.
On the diagonal, $d_n(v)=nR_{nn}(v)$.
For $0\le\rho<\beta$, $\mathcal R_P$ and the two same-sign Hessian
blocks are bounded holomorphic maps from $B_\beta(r)$ into $\mathcal I_\rho$.
The sum of their $\mathcal I_\rho$ norms is at most
$C_{f,r}(1+(\beta-\rho)^{-1})$.
For the BO quartic $B_4$ no loss of width is needed. The mixed Hessian
block has zero principal Toeplitz symbol and all four blocks belong
to $\mathcal I_\rho$ for $v\in\cW_{\rho,0}$ and $\rho\ge0$.
\end{enumerate}
\end{theorem}

Proposition~\ref{prop:forward-wiener} in Subsection~\ref{sec:spectral}
gives the forward estimate used in Subsection~\ref{sec:initial-bootstrap}
to prove (1) and (2). In Subsection~\ref{sec:scalar-seed},
Proposition~\ref{prop:seed-diagonal-family} and Theorem~\ref{thm:seed-balanced}
give (3), while Theorem~\ref{thm:actual-scalar} and
\eqref{eq:seed-BO-hessian}--\eqref{eq:seed-BO-ideal} give (4).

\subsection{Spectral comparison with the gauge approximation}
\label{sec:spectral}

Let $\Pi_\pm$ project onto the strictly positive and negative modes,
respectively. Set
\[
 g=\exp(D^{-1}u),\qquad F_0(u)=-\Pi_+(ug^{-1})-\Pi_-(ug).
\]
Thus $G(v)=-g(\Psi(v))$ in Theorem~\ref{thm:actual-initialization}(1).
For real $u$ and $n\ge1$, $(F_0(u))_n=\sqrt n\,(\Phi_0(u))_n$, where
$\Phi_0$ is the approximation to $\Phi$ given by Tao's gauge transform
\cite[Theorem~1.6 and (28)]{GKTgauge}. For $s\ge0$, $F-F_0$
is real analytic from $H^s_0(\mathbb T;\mathbb R)$ to $h^{s+\tau(s)}$
\cite[(16) and Corollary~C.1(i)]{GKTgauge}. The gain is
$\tau(s)=s+1/2$ for $0\le s<1/2$ and $\tau(s)=1$ for $s>1/2$.
At $s=1/2$ one may take any $\tau(1/2)=1-\delta$ with $0<\delta<1$.
On a small mean-zero $\cA_0$ ball, Proposition~\ref{prop:forward-wiener}
proves that $F-F_0$ is holomorphic into $\cA_1$ and that
$D(dF-dF_0)$ satisfies a uniform two-sided Schur bound.

We first use translation equivariance to control the Taylor series of $F$
and $\Psi$ in the Wiener algebra. The spectral argument then bounds
$|n|(F-F_0)_n$ uniformly on a common complex ball. This alone does not
imply summability. We use Cauchy's estimate and polarization to bound the
Taylor coefficients and apply translation equivariance again to sum the modes.

\subsubsection{Taylor coefficients and translation equivariance}
\label{sec:forward-taylor-coefficients}

Under the Fourier identification of Subsection~\ref{sec:initial-scope},
$F$ and $\Psi$ are analytic near zero in $L^2_0$.
Canonicity \cite{GKT,KM} and \eqref{eq:coord-exact-bo} imply that $F$
commutes with translations on smooth real data. By density and
holomorphic continuation, this holds near zero in complex $L^2_0$
and hence also for $\Psi$. The formula for $F_0$ gives the same property
since $D^{-1}$ and the Fourier projections commute with translations
and translations preserve products. For $B\in\{F,\Psi\}$ and $d\ge1$, write
$T_d=\mathrm{d}^dB(0)/d!$ for its symmetric Taylor coefficient of degree $d$.
If $n=j_1+\cdots+j_d\ne0$, translation equivariance gives
\[
 T_d[e_{j_1},\ldots,e_{j_d}]=t_d(j_1,\ldots,j_d)e_n .
\]
For $n=0$ the left-hand side vanishes since $B$ takes mean-zero values.
Cauchy's estimate on a complex $L^2_0$ ball and polarization give
$|t_d(j_1,\ldots,j_d)|\le C_0C_1^d$. Summing against the absolute
values of the input Fourier coefficients gives convergence in $\cA_0$
on a fixed small mean-zero ball.

Differentiate in direction $e_k$ and fix $j_2,\ldots,j_d$.
Since $n=k+j_2+\cdots+j_d$, each column $k$ allows at most one
output $n$ and each row $n$ at most one input $k$.
Under the Fourier identification, $dB(0)=-\Id$ for both maps.
Summing the terms of degree $d\ge2$ in the Taylor
expansion of $B$ after differentiation gives
\[
 \|dB(w)-dB(0)\|_{\mathfrak S}
 \le \sum_{d\ge2} d C_0 C_1^d\|w\|_{\cA_0}^{d-1}
 \le C\|w\|_{\cA_0}
\]
for $\|w\|_{\cA_0}$ sufficiently small. The series converges in
the Schur norm \eqref{eq:coord-schur}, so $dB$ is holomorphic with
values in $\mathfrak S$, a Banach algebra under matrix multiplication.

\begin{lemma}[Polynomial and exponential weights]
\label{lem:coord-weighted-majorants}
There exists $r>0$ such that the following holds for both $B=F$ and
$B=\Psi$. For every $p\ge0$ and $w\in B_0(r)\cap h^p$, the Taylor
series for $B(w)$ converges in $h^p$. For mean-zero
$h\in h^p\cap\mathcal A_0$ we have
\begin{align}
 \|B(w)\|_{h^p}&\le C_p\|w\|_{h^p},\notag\\
 \|dB(w)h\|_{h^p}
 &\le C_p\bigl(\|h\|_{h^p}
                +\|w\|_{h^p}\|h\|_{\mathcal A_0}\bigr).
 \label{eq:coord-polynomial-tame}
\end{align}
The same conclusions hold with $h^p$ replaced by $\cA_p$ for
$w\in B_0(r)\cap\cA_p$ and mean-zero $h\in\cA_p$. For every $\beta\ge0$,
$B$ is holomorphic from $B_\beta(r)$ into $\cW_{\beta,0}$ and
$\|B(w)\|_{\cW_\beta}\le K\|w\|_{\cW_\beta}$ with $K$ independent of $\beta$.
\end{lemma}

\begin{proof}
For $p\ge0$,
\[
 \langle j_1+\cdots+j_d\rangle^p
 \le d^{(p-1)_+}\sum_{\ell=1}^d\langle j_\ell\rangle^p,
 \qquad \langle j\rangle=1+|j|.
\]
Young's convolution inequality gives, up to the fixed equivalence
between $\langle j\rangle^p$ and $|j|^p$ on nonzero modes,
\[
 \|T_d(v_1,\ldots,v_d)\|_{h^p}
 \le C_pC_0C_1^d d^{(p-1)_+}
       \sum_{\ell=1}^d\|v_\ell\|_{h^p}
                     \prod_{k\ne\ell}\|v_k\|_{\mathcal A_0}.
\]
The $\cA_p$ estimate follows by $\ell^1$ convolution. Take $C_0,C_1$
common to $F$ and $\Psi$, and choose $r>0$ so that $B_0(r)$ lies in
their common domain and $C_1r<1$. For each fixed $p$,
the factors polynomial in $d$ are summable against $(C_1r)^d$,
also after differentiation. This gives \eqref{eq:coord-polynomial-tame}
on the same ball for every $p$, with constants $C_p$. For the exponential
weights, $e^{\beta|j_1+\cdots+j_d|}\le\prod_\ell e^{\beta|j_\ell|}$, so
the series converges in $\cW_{\beta,0}$ on $B_\beta(r)$ with
$K=\sum_{d\ge1} C_0C_1^d r^{d-1}=C_0C_1/(1-C_1r)$.
\end{proof}

\subsubsection{Eigenfunctions and their phases}

Write $M_bh=bh$, and let $\Pi_{\ge0}$ and $\Pi_{<-n}$ project onto the
Fourier modes $j\ge0$ and $j<-n$, respectively. For real $u\in B_0(r)$,
the Lax operator $L_u=D-\Pi_{\ge0}M_u$ on $L^2_+=\Pi_{\ge0}L^2$
has domain $H^1_+=\Pi_{\ge0}H^1$.
Denote its eigenvalues and canonically normalized eigenfunctions by
$\lambda_n,f_n$ ($n\ge0$) \cite[Section~1]{GKTgauge}.
For $n\ge1$, put $\gamma_n=\lambda_n-\lambda_{n-1}-1$.
On a sufficiently small complex ball $B_0(r)$ we have
\begin{equation}\label{eq:spectral-gap}
 \gamma_n=\frac{F_nF_{-n}}n\quad(n\ge1),
 \qquad \delta_n:=n-\lambda_n=\sum_{k>n}\gamma_k\quad(n\ge0).
\end{equation}
For real $u$, the first identity follows from
$F_{\pm n}=\sqrt n\,z_{\pm n}$ and \cite[revised author version, (21)]{GKTgauge}.
It extends to $B_0(r)$ by holomorphy of the gap map near zero in
complex $L^2_0$ \cite[arXiv version, Theorem~3 with $s=0$]{GKTspectrum}.
The second holds there by \cite[arXiv version, Corollary~6(ii)]{GKTspectrum}.
Since $k\ge n+1$ in the tail and
$\|F(u)\|_{\cA_0}\le Cr$ on $B_0(r)$, we have
$|\delta_n|\le (n+1)^{-1}\sum_{k>n}|F_kF_{-k}|\le Cr^2/(n+1)$ for $n\ge0$.

The functions $g,g^{-1}$ belong to $\cA_1$ and $Dg=ug$.
For real $u\in B_0(r)$ and $n\ge1$, put
$w_n=e^{-inx}f_n\in H^1\subset\cA_0$.
From the eigenvalue equation for $f_n=e_nw_n$ \cite[(57)]{GKTgauge}
and $Dg^{-1}=-ug^{-1}$ we obtain
\[
 D(g^{-1}w_n)=-g^{-1}\bigl(\delta_n w_n+\Pi_{<-n}(uw_n)\bigr).
\]
Since $D^{-1}Dh=h-\av{h}$, applying $D^{-1}$ and multiplying by $g$ gives
$(\Id+K_n+K'_n)w_n=c_ng$, where $c_n=\av{g^{-1}w_n}$.
Following \cite[Lemma~2.5]{GKTgauge}, we define the two operators on
the complex ball by
\[
 K_n=M_gD^{-1}M_{g^{-1}}\Pi_{<-n}M_u,
 \qquad K'_n=\delta_n M_gD^{-1}M_{g^{-1}}.
\]
Multiplication by an $\cA_1$ function is bounded on $\cA_{-1}$ since
$\langle j\rangle/\langle j+k\rangle\le\langle k\rangle$.
The norms of $\Pi_{<-n}:\cA_0\to\cA_{-1}$ and
$D^{-1}:\cA_{-1}\to\cA_0$ are at most $1/n$ and $2$, respectively. Hence
\begin{equation}\label{eq:Kn-wiener}
 \|K_n\|_{\cA_0\to\cA_0}
 +\|K'_n\|_{\cA_0\to\cA_0}\le C(r+r^2)/n.
\end{equation}
Choose $r>0$ so that $C(r+r^2)<1/2$ in \eqref{eq:Kn-wiener}.
For every $n\ge1$ the Neumann series gives
$\|(\Id+K_n+K'_n)^{-1}\|_{\cA_0\to\cA_0}\le2$. Thus
\[
 q_n=(\Id+K_n+K'_n)^{-1}g
\]
is holomorphic on the same complex mean-zero ball for every $n\ge1$ and satisfies
\begin{equation}\label{eq:qn-center}
 q_n=g+\xi_n,\qquad \|\xi_n\|_{\cA_0}\le Cr/n,
 \qquad \av{g^{-1}q_n}=1.
\end{equation}
The last equality follows by applying the mean to the defining
equation after multiplication by $g^{-1}$.

For real $u$, invertibility now gives $w_n=c_nq_n$.
Since $w_n$ has unit norm in $L^2$,
$c_n\ne0$, and $e_nq_n$ spans the eigenspace of $\lambda_n$.

To continue $\|q_n\|_{L^2}^2$ holomorphically from real potentials,
we conjugate both argument and value. Write $\mathcal Ru=\overline u$, so
$(\mathcal Ru)_j=\overline{u_{-j}}$ in Fourier coordinates.
For a holomorphic map $H$ with values in $\cA_0$, set
$H^\star(u)=\mathcal R(H(\mathcal R u))$. For a scalar-valued
function $b$, set $b^\star(u)=\overline{b(\mathcal R u)}$.
Both reflections preserve holomorphy and reduce to complex conjugation
on real potentials.
In particular $g^\star=g^{-1}$ since
$\mathcal R D^{-1}\mathcal R=-D^{-1}$. On the complex ball put
\[
 s_n=\av{q_nq_n^\star},\qquad h_n=q_n/s_n^{1/2}.
\]
By \eqref{eq:qn-center},
$\langle g^{-1}\xi_n\rangle=\langle g\xi_n^\star\rangle=0$.
Hence $s_n=1+\av{\xi_n\xi_n^\star}=1+O(r^2/n^2)$ for $n\ge1$.
Taking the square root near one gives $h_n=g+O_{\cA_0}(r/n)$.

We use the normalized $L^2$ inner product
$\langle a,b\rangle=\av{a\overline b}$, linear in its first argument.
For real $u$, $s_n=\|q_n\|_{L^2}^2$, so $\|h_n\|_{L^2}=1$.
On the complex ball, $s_n^\star=s_n$ and the same vanishing averages
give, for $n\ge2$,
\[
 \beta_n:=\av{h_nh_{n-1}^\star}
 =\frac{1+\av{\xi_n\xi_{n-1}^\star}}{s_n^{1/2}s_{n-1}^{1/2}}
 =1+O(r^2/n^2).
\]
For real $u$, $\beta_n=\langle e_nh_n,e_1e_{n-1}h_{n-1}\rangle$.
We choose phases $\eta_n$ so that the corresponding overlaps for
$e_n\eta_nh_n$ are positive. This determines only the ratios
$\eta_n/\eta_{n-1}$. Since $h_n\to g$, we require $\eta_n\to1$ to
match the canonical limit $e^{-inx}f_n\to g$.

On the complex ball the square root near one gives
$b_n=(\beta_n^\star/\beta_n)^{1/2}=1+O(r^2/n^2)$ for every $n\ge2$.
Thus $\eta_n=\prod_{k>n}b_k^{-1}$ converges normally for $n\ge1$,
with $\eta_n=1+O(r^2/n)$ and $\eta_n/\eta_{n-1}=b_n$ for $n\ge2$.

For real $u$, $\overline{\beta_n}/|\beta_n|$ is a square root of
$\beta_n^\star/\beta_n$ and lies near one since $\beta_n=1+O(r^2/n^2)$.
Thus $b_n=\overline{\beta_n}/|\beta_n|$ for $n\ge2$ and $|\eta_n|=1$ for $n\ge1$. The unit eigenfunction
$\widetilde f_n=e_n\eta_nh_n$ satisfies
\[
 \langle\widetilde f_n,e_1\widetilde f_{n-1}\rangle
 =\eta_n\overline{\eta_{n-1}}\,\beta_n=b_n\beta_n=|\beta_n|>0,
 \qquad n\ge2.
\]
Write $\widetilde f_n=\alpha_n f_n$ with $|\alpha_n|=1$.
The canonical overlap $\langle f_n,e_1 f_{n-1}\rangle$ is also
positive \cite[(19)]{GKTgauge}, so $\alpha_n\overline{\alpha_{n-1}}=1$
for $n\ge2$. Thus $\alpha_n$ is constant for $n\ge1$.
Since $\eta_nh_n\to g$ in $L^2$ and $e^{-inx}f_n\to g$ in $H^1$
\cite[arXiv version, Proposition~9(ii) with $s=0$]{GKTspectrum},
this constant equals one.

On the common complex ball, $e_n\eta_nh_n$ therefore gives a holomorphic
continuation of $f_n$. From $h_n=g+O_{\cA_0}(r/n)$ and
$\eta_n=1+O(r^2/n)$ we obtain
\begin{equation}\label{eq:canonical-eigen-wiener}
 \|e^{-inx}f_n-g\|_{\cA_0}\le C/n,
 \qquad n\ge1.
\end{equation}
The remainder $H_n(u)=g(u)-e^{-inx}f_n(u)$ is holomorphic into $\cA_0$.

\subsubsection{Spectral normalization and summation over Fourier modes}

For real $u$ and $n\ge1$, the Birkhoff coordinate is
$z_n=\langle1,f_n\rangle/\sqrt{\kappa_n}$, where $\kappa_n>0$ is the
spectral normalization factor \cite[(20)--(22)]{GKTgauge}.
On a small complex $L^2_0$ ball, and hence on our $\cA_0$ ball,
the product and trace formulas \cite[arXiv version, Corollary~6(ii),(iv)]{GKTspectrum} give
\[
 n\kappa_n=\frac{n}{\lambda_n-\lambda_0}
 \prod_{\substack{p\ge1\\p\ne n}}
       \left(1-\frac{\gamma_p}{\lambda_p-\lambda_n}\right),
 \qquad \lambda_n-\lambda_0=n+\sum_{k=1}^n\gamma_k.
\]
By \eqref{eq:spectral-gap}, $\sum_p|\gamma_p|\le\sum_p|F_pF_{-p}|\le Cr^2$.
For small $r$ this gives $|\lambda_p-\lambda_n|\ge |p-n|/2$ for $p\ne n$.
We estimate the logarithms of the prefactor and the individual
factors in the product separately, using the branch near one.
\[
 \left|\log\frac{n}{\lambda_n-\lambda_0}\right|
 \le \frac{C}{n}\sum_{p\le n}|\gamma_p|,
 \qquad
 \sum_{p\ne n}\left|\log\left(1-\frac{\gamma_p}{\lambda_p-\lambda_n}\right)\right|
 \le \frac{C}{n}\sum_p|F_pF_{-p}|.
\]
The second inequality uses $n/(p|p-n|)\le 1/p+1/|p-n|\le2$ for distinct
positive integers $p,n$. Both bounds are $O(r^2/n)$, so the square roots
near one give
\begin{equation}\label{eq:kappa-wiener}
 n\kappa_n=1+O(n^{-1}),\qquad
 (n\kappa_n)^{\pm1/2}=1+O(n^{-1}).
\end{equation}
The estimates in \eqref{eq:kappa-wiener} are uniform on the complex ball,
and all three functions are holomorphic there. For real potentials in
bounded subsets of $H^s_0$, $s\ge0$, these estimates also follow from
\cite[Lemma~2.1]{GKTgauge}.

For $n>0$, set $\widetilde F_n=n\av{f_n^\star}$. For real $u$,
$(F_0)_n=-\langle u,e_ng\rangle$ and
$\widetilde F_n=n\langle1,f_n\rangle$. Since $e_nH_n=e_ng-f_n$ and
$\lambda_n\langle1,f_n\rangle=-\langle u,f_n\rangle$ by the Lax equation,
\[
 \widehat{uH_n^\star}(n)=\langle u,e_ng-f_n\rangle
 =-(F_0)_n+\frac{\lambda_n}{n}\widetilde F_n.
\]
Together with $F_n=\sqrt n\,z_n$ and $\delta_n=n-\lambda_n$, this gives,
for $n\ge1$,
\begin{align}
 F_n&=(n\kappa_n)^{-1/2}\widetilde F_n,\notag\\
 \widetilde F_n-(F_0)_n
 &=\frac{\delta_n}{n}\widetilde F_n+\widehat{uH_n^\star}(n).
 \label{eq:forward-error-identity}
\end{align}
Both identities extend holomorphically to the complex ball.
By \eqref{eq:forward-error-identity},
\[
 n(F-F_0)_n
 =\bigl[n((n\kappa_n)^{-1/2}-1)+\delta_n\bigr]\widetilde F_n
   +n\widehat{uH_n^\star}(n).
\]
The coefficient of $\widetilde F_n$ is uniformly bounded by \eqref{eq:spectral-gap} and
\eqref{eq:kappa-wiener}. Since $\|F(u)\|_{\cA_0}\le Cr$,
$\widetilde F_n=(n\kappa_n)^{1/2}F_n$ is uniformly bounded as well.
By \eqref{eq:canonical-eigen-wiener},
$n|\widehat{uH_n^\star}(n)|\le n\|u\|_{\cA_0}\|H_n^\star\|_{\cA_0}\le Cr$.
For $n>0$ the reflected coordinate satisfies
$(F-F_0)_{-n}(u)=\overline{(F-F_0)_n(\mathcal R u)}$.
Thus the holomorphic functions $|n|(F-F_0)_n$ are uniformly bounded
for all $n\ne0$ on one complex mean-zero $\cA_0$ ball.

Let $t_d^\Delta(j_1,\ldots,j_d)$ denote the coefficient of
$\mathrm{d}^d(F-F_0)(0)[e_{j_1},\ldots,e_{j_d}]/d!$ at
$n=\sum j_i\ne0$, the only possible output by translation equivariance.
Cauchy's estimate and polarization at zero for $|n|(F-F_0)_n$ give
\[
 |n|\,|t_d^\Delta(j_1,\ldots,j_d)|\le C_0C_1^d.
\]

\begin{proposition}[One-derivative gain for $F-F_0$]
\label{prop:forward-wiener}
For sufficiently small $r_0>0$, the map
$F-F_0:B_0(r_0)\to\cA_1$ is holomorphic. For every $u\in B_0(r_0)$,
the Taylor series of $F-F_0$ at zero satisfies
\[
 \sum_{d\ge2}\ \sum_{\substack{j_1,\ldots,j_d\ne0\\ n=j_1+\cdots+j_d\ne0}}
 (1+|n|)\,|t_d^\Delta(j_1,\ldots,j_d)|\prod_{\ell=1}^d |u_{j_\ell}|<\infty.
\]
If $R(u)=dF(u)-dF_0(u)$, then
\begin{equation}\label{eq:forward-schur}
 u\longmapsto D\circ R(u)\in\mathfrak S
\end{equation}
is bounded and holomorphic, with
$\sup_{u\in B_0(r)}\|D\circ R(u)\|_{\mathfrak S}\le Cr$
for all sufficiently small $r>0$. For every $q\ge1$ and $0<r'<r_0$,
the $q$th derivative of this map with respect to $u$ is bounded on
$B_0(r')$ in the multilinear operator norm with values in $\mathfrak S$.
The bound depends on $q$ and $r_0-r'$.
\end{proposition}

\begin{proof}
Since $F(0)=F_0(0)=0$ and $dF(0)=dF_0(0)=-\mathcal F$,
the series for $F-F_0$ starts at degree two.
For $n\ne0$, $1+|n|\le2|n|$, so the inner sum at degree $d$ is at most
$2C_0C_1^d\|u\|_{\cA_0}^d$. This proves absolute convergence in $\cA_1$
for sufficiently small $r_0$.

Fix $j_2,\ldots,j_d$ and set $S=j_2+\cdots+j_d$. As in
\S\ref{sec:forward-taylor-coefficients}, $n=j+S$ leaves at most one
entry per row and column. In $D\circ(dF-dF_0)$ the output multiplier
$n$ cancels the $1/|n|$ decay in the absolute coefficient bound.
On $B_0(r)$ each Schur sum is thus bounded by
$\sum_{d\ge2}dC_0C_1^d r^{d-1}=O(r)$.
The series converges in the Schur norm, and Cauchy's estimates
on smaller balls give the derivative bounds.
\end{proof}

Since the series starts at degree two, the weighted convolution
estimate in the proof of Lemma~\ref{lem:coord-weighted-majorants}
applied to $|n|t_d^\Delta$ gives
\[
 \|(F-F_0)(u)\|_{h^{p+1}}
 \le C_p\|u\|_{\mathcal A_0}\|u\|_{h^p}
\]
for each fixed $p\ge0$ on a smaller $\mathcal A_0$ ball intersected with $h^p$.

\subsection{The inverse Birkhoff differential}
\label{sec:initial-bootstrap}

For $R(u)=dF(u)-dF_0(u)$, Proposition~\ref{prop:forward-wiener}
bounds $DR$ in the Schur norm. To estimate the columns of $d\Psi(v)$
we need a bound for $RD$, with the weight on the input.
On $\cW_{0,0}$ the multiplier $D$ has domain
$\operatorname{Dom}D=\cA_1\cap\cW_{0,0}$, with the mean-zero
trigonometric polynomials as a core. A Schur bound for $R(u)D$
refers to its bounded extension from $\operatorname{Dom}D$.

For fixed real $u\in H^s_0$, $s>3/2$, G\'erard--Kappeler--Topalov
\cite[Corollary~C.1(ii)]{GKTgauge} show that in scaled coordinates
$(dF(u))^{-1}-(dF_0(u))^{-1}$ extends to a bounded operator from
the real subspace of $h^{s-1}$ to $H^s_0$. At real finite-gap potentials
Kappeler--Montalto \cite[arXiv version, Theorem~2.1, (2.9)--(2.10),
and Corollary~2.1]{KM} obtain the leading profiles in
\eqref{eq:main-initial-columns} for $n$ above the last open gap,
with locally uniform remainder bounds for a fixed set of open gaps.

Here we combine the Poisson identity \eqref{eq:boot-canonical} with
the gauge defect estimate \eqref{eq:boot-defect} to bound $RD$.
At $u=\Psi(v)$ we shall prove the inverse formula
\eqref{eq:boot-exact-inverse}, which gives
\[
 (d\Psi(v)-T_v)D=-(R(u)D)^\natural,
\]
where $T_v$ is the operator in Theorem~\ref{thm:actual-initialization}(1)
and $\natural$ denotes transposition for the pairing $\av{hk}$. Thus
$\|(d\Psi(v)-T_v)e_j\|_{\cA_0}\le C/|j|$ for $j\ne0$, uniformly
for $v$ in a sufficiently small complex ball $B_0(r)$.

\subsubsection{The forward differential and the Poisson identity}

We take transposes with respect to $\av{hk}=\sum_{j\ne0}h_jk_{-j}$,
without complex conjugation. For a matrix $M$ on the signed nonzero
indices,
\[
 (M^\natural)_{ij}=M_{-j,-i},\qquad
 \|M^\natural\|_{\mathfrak S}=\|M\|_{\mathfrak S}.
\]
Indeed, reflection and transposition exchange the row and column sums
in \eqref{eq:coord-schur}. On Fourier modes, $D^\natural=-D$ and
$\Pi_+^\natural=\Pi_-$. On the full space $\cA_0$, multiplication
by $b\in\cA_0$ is its own transpose. On the mean-zero subspace
$\cW_{0,0}$, the compressed operator $h\mapsto P_0(bh)$ is likewise
its own transpose.

For $F$ and its gauge approximation $F_0$ from
Subsection~\ref{sec:spectral}, set
\begin{equation}\label{eq:boot-forward-input}
 L=dF(u),\qquad Q=dF_0(u),\qquad R=L-Q,\qquad A=D\circ R .
\end{equation}
By \S\ref{sec:forward-taylor-coefficients} and
Proposition~\ref{prop:forward-wiener}, $L$ and $A$ are holomorphic
with values in $\mathfrak S$ and satisfy
$\|L+I\|_{\mathfrak S}+\|A\|_{\mathfrak S}\le Cr$ on every
sufficiently small ball $B_0(r)$.
Since $R=D^{-1}A$ and $\|D^{-1}\|_{\mathfrak S}=1$, both $R$ and
$Q=L-R$ are holomorphic in the same norm, and
$\|R\|_{\mathfrak S}+\|Q+I\|_{\mathfrak S}\le C'r$.
Taking $r$ smaller if necessary gives
\begin{equation}\label{eq:boot-small}
 \sup_{u\in B_0(r)}\big(2\|Q(u)+I\|_{\mathfrak S}
                   +\|R(u)\|_{\mathfrak S}\big)<\frac12.
\end{equation}

Let $T_\sigma h(x)=h(x+\sigma)$ for real $\sigma$. Differentiating the
translation identities for $F$ and $F_0$ and using $DT_\sigma=T_\sigma D$
gives
\[
 M(T_\sigma u)=T_\sigma M(u)T_{-\sigma},\qquad M\in\{L,Q,R,A\}.
\]

At a smooth real potential $u$, canonicity
\cite[arXiv version, Theorem~1(B2)]{GK} and the scaling in
Subsection~\ref{sec:initial-scope} give
$\{F_j,F_{-k}\}=\mathrm i j\delta_{jk}$ for $j,k\ne0$.
Since $\partial_x=\mathrm iD$, the left side equals
$\mathrm i(LDL^\natural)_{jk}$. Thus, in pairings against mean-zero
trigonometric polynomials,
\begin{equation}\label{eq:boot-canonical}
 L D L^\natural=D.
\end{equation}
In \S\ref{sec:forward-input-upgrade} we first extend
\eqref{eq:boot-canonical} to tests in $\operatorname{Dom}D$ for real
potentials of finite Fourier support. We then use analytic continuation
in the sine and cosine coefficients of $u$ on the same Fourier subspace.

\subsubsection{A Schur norm bound for the gauge defect}

We estimate the error $QDQ^\natural-D$ in \eqref{eq:boot-canonical}
with $L$ replaced by $Q$. Fix a small ball $B_0(r)$.
Since $D^{-1}:\cA_0\to\cA_1$ is bounded and $\cA_1$ is a Banach algebra,
$g^{\pm1}=\exp(\pm D^{-1}u)$ are bounded holomorphic functions of
$u\in B_0(r)$ with values in $\cA_1$. Set
\[
 T=-\Pi_+M_{g^{-1}}-\Pi_-M_g,\qquad
 B=\Pi_+M_{ug^{-1}}-\Pi_-M_{ug},\qquad K=BD^{-1}.
\]
Differentiating the gauge formula gives $Q=T+K$. On $\operatorname{Dom}D$
the identities $Dg^{\pm1}=\pm ug^{\pm1}$ give $[D,T]=B$, so
\begin{equation}\label{eq:boot-gauge-exact}
 Q=D T D^{-1}.
\end{equation}
The Schur bounds for multiplication and projection give
$\|T\|_{\mathfrak S}\le c$ and
$\|B\|_{\mathfrak S}+\|K\|_{\mathfrak S}\le c\|u\|_{\cA_0}$.
On $\operatorname{Dom}D$ we have $KD=B$. Transposing $K=BD^{-1}$
gives $K^\natural=-D^{-1}B^\natural$, so $K^\natural$ maps
$\cW_{0,0}$ into $\operatorname{Dom}D$ and $DK^\natural=-B^\natural$
on all of $\cW_{0,0}$.

The transpose
\[
 T^\natural=-P_0(M_g\Pi_+ + M_{g^{-1}}\Pi_-)
\]
preserves $\operatorname{Dom}D$ because multiplication by $g^{\pm1}$
and Fourier projection preserve $\cA_1$. At $u=\Psi(v)$ this transpose
is the operator $T_v$ of Theorem~\ref{thm:actual-initialization}(1).
Thus $QDQ^\natural-D$ is defined on $\operatorname{Dom}D$.
Applying $DP_0=D$ and the product
rule $DM_b=M_bD+M_{Db}$ on the full space $\cA_1$ before projecting,
we obtain
\begin{align*}
 TDT^\natural-D={}&
 \Pi_+M_u\Pi_+-\Pi_-M_u\Pi_-\\
 &+\Pi_+M_{g^{-2}}D\Pi_- -\Pi_+M_{ug^{-2}}\Pi_-\\
 &+\Pi_-M_{g^2}D\Pi_+ +\Pi_-M_{ug^2}\Pi_+.
\end{align*}
In the two blocks $\Pi_\pm M_b D\Pi_\mp$, the entry in row $m$ and
column $j$ is $j b_{m-j}$ for $m$ and $j$ of the indicated signs.
Then $|j|\le |m-j|$, and the indices $m-j$ are distinct with either
$m$ or $j$ fixed. Hence both the absolute row sums and the absolute
column sums are bounded by $\sum_k |k|\,|b_k|$. For $b=g^{\pm2}$,
\[
 \sum_k |k|\,|b_k|=\|Db\|_{\cA_0}
 =2\|ub\|_{\cA_0}\le c\|u\|_{\cA_0}.
\]
The remaining multiplication terms in $TDT^\natural-D$ obey the same
bound. Expanding $Q=T+K$ on $\operatorname{Dom}D$ now gives
\[
 QDQ^\natural-D=(TDT^\natural-D)-TB^\natural+BT^\natural+BK^\natural .
\]
The two terms containing $T$ and $B$ are $O(\|u\|_{\cA_0})$ in
$\mathfrak S$, and $BK^\natural$ is $O(\|u\|_{\cA_0}^2)$. Since
$\operatorname{Dom}D$ is dense, the defect has a unique bounded
extension to $\cW_{0,0}$, which satisfies
\begin{equation}\label{eq:boot-defect}
 C(u):=QDQ^\natural-D\in\mathfrak S,\qquad
 \|C(u)\|_{\mathfrak S}\le C_*\|u\|_{\cA_0}
 \quad (u\in B_0(r)).
\end{equation}
The block estimate makes $b\mapsto\Pi_\pm M_bD\Pi_\mp$ bounded
from $\cA_1$ to $\mathfrak S$. Each term of the expansion therefore
depends holomorphically on $u$ in the Schur norm.

\subsubsection{From row weights to column weights}
\label{sec:forward-input-upgrade}

\emph{Construction of $X$.}
Choose $r>0$ so that \eqref{eq:boot-small} and \eqref{eq:boot-defect}
hold on $B_0(r)$. In this argument $P$ denotes the operator $Q+I$.
Suppose for now that $RD$ extends to $Y\in\mathfrak S$ and that
\eqref{eq:boot-canonical} holds on $\operatorname{Dom}D$.
Then $R=YD^{-1}$ gives $DR^\natural=-Y^\natural$.
Expanding $LDL^\natural-D$ with $L=Q+R$ gives
$0=C-QY^\natural+YQ^\natural+YR^\natural$. Substituting $Q=P-I$ yields
\begin{equation}\label{eq:boot-fixed-algebra}
 Y-Y^\natural=C-PY^\natural+Y(P^\natural+R^\natural).
\end{equation}

Since $A=DR$, we have $Y_{ij}=(j/i)A_{ij}$. For $|j|\le|i|$ the
ratio has magnitude at most one. For $|j|>|i|$ we instead control
the transposed entry $Y^\natural_{ij}=(i/j)A^\natural_{ij}$ and use
\eqref{eq:boot-fixed-algebra} to recover $Y_{ij}$.
Let $\mathcal U$ retain the entries with $|j|>|i|$ and set the others
to zero. Define
\[
 \mathcal E(A)_{ij}=
 \begin{cases}
 (j/i)A_{ij},&|j|\le|i|,\\
 (i/j)A^\natural_{ij},&|j|>|i|.
 \end{cases}
\]
Each ratio has magnitude at most one on its indicated set, so
$\|\mathcal E(A)\|_{\mathfrak S}\le2\|A\|_{\mathfrak S}$.
For each $u\in B_0(r)$, without assuming that $RD$ has a bounded
extension, we seek $X\in\mathfrak S$ satisfying
\begin{equation}\label{eq:boot-contraction}
 X=\mathcal E(A)+
 \mathcal U\{C-PX^\natural+X(P^\natural+R^\natural)\}.
\end{equation}
Deleting entries cannot increase the Schur norm. By
\eqref{eq:boot-small}, the linear part in $X$ has norm at most
$2\|P\|_{\mathfrak S}+\|R\|_{\mathfrak S}<1/2$. The Neumann series
for \eqref{eq:boot-contraction} gives a unique solution $X(u)\in\mathfrak S$,
holomorphic on $B_0(r)$, with
\begin{equation}\label{eq:boot-bound}
 \|X\|_{\mathfrak S}
 \le \frac{2\|DR\|_{\mathfrak S}+\|C\|_{\mathfrak S}}
 {1-2\|P\|_{\mathfrak S}-\|R\|_{\mathfrak S}}.
\end{equation}
Its derivatives of each fixed order are bounded on smaller balls by
Cauchy's estimate.

\emph{Identification with $RD$.}
First take $u\in B_0(r')$, $0<r'<r$, supported in $|j|\le T_*$.
We use $\|Du\|_{\cA_0}\le T_*\|u\|_{\cA_0}$ only to identify $X(u)$
with $RD$ on $\operatorname{Dom}D$.
For $M=R$ and $M=L^\natural$, translation covariance gives
$M(T_\sigma u)_{kj}=e^{\mathrm i(k-j)\sigma}M(u)_{kj}$,
since $T_\sigma^\natural=T_{-\sigma}$.
Differentiating at $\sigma=0$ and using
$\partial_\sigma T_\sigma u|_{\sigma=0}=\mathrm iDu$ gives
\[
 \big(dM(u)[Du]\big)_{kj}=(k-j)M(u)_{kj}.
\]
On this fixed Fourier subspace $u\mapsto Du$ is bounded, so
$dM(u)[Du]$ is holomorphic in the Schur norm.

For $M=R$ this gives $Y=A-dR(u)[Du]\in\mathfrak S$, which agrees
with $RD$ on trigonometric polynomials and hence on $\operatorname{Dom}D$
by graph-norm density.

For $M=L^\natural$ and polynomial $h$, the sequence
$(k(Mh)_k)_{k\ne0}$ gives the Fourier coefficients of
$MDh+dM(u)[Du]h\in\cW_{0,0}$. Hence $Mh\in\operatorname{Dom}D$ and
$DMh=MDh+dM(u)[Du]h$. Closedness of $D$ extends this identity to
all $h\in\operatorname{Dom}D$. Consequently
$LDL^\natural=LL^\natural D+L\,d(L^\natural)(u)[Du]$ depends
holomorphically on $u$ in the fixed Fourier subspace as an operator from
$\operatorname{Dom}D$ with its graph norm to $\cW_{0,0}$.
For real $u$ in this subspace, \eqref{eq:boot-canonical} holds on polynomial tests
and hence on $\operatorname{Dom}D$. Analytic continuation in the sine and
cosine coefficients extends the identity to the complex subspace in
$B_0(r')$. Thus $Y$ satisfies \eqref{eq:boot-fixed-algebra}
and, by its entries, \eqref{eq:boot-contraction}. Uniqueness in
\eqref{eq:boot-contraction} gives $Y=X(u)$ and hence
\eqref{eq:boot-bound} for $Y$ independently of $T_*$.

Approximating any $u\in B_0(r')$ by its Fourier
truncations in $\cA_0$ gives $X(u)_{ij}=jR(u)_{ij}$ by entrywise
continuity. Hence $X(u)h=R(u)Dh$ for polynomial $h$,
and graph-norm density extends this equality to $\operatorname{Dom}D$.
For $R=dF(u)-dF_0(u)$, estimates \eqref{eq:forward-schur},
\eqref{eq:boot-defect}, and \eqref{eq:boot-bound} now give
\begin{equation}\label{eq:boot-two-forward}
 DR,\ RD\in\mathfrak S,\qquad
 \|RD\|_{\mathfrak S}\le4\|DR\|_{\mathfrak S}+2\|C(u)\|_{\mathfrak S}
 \le c\|u\|_{\cA_0}.
\end{equation}
Both operators depend holomorphically on $u\in B_0(r')$.

\subsubsection{The inverse differential and its high-frequency columns}

Choose $r_u>0$ small enough for both \eqref{eq:boot-two-forward} and
Lemma~\ref{lem:coord-weighted-majorants}. For $u\in B_0(r_u)$ put
$X=RD$ and $H=T^\natural-X^\natural D^{-1}$. By
\eqref{eq:boot-gauge-exact}, $D^{-1}Q=TD^{-1}$, and $R=XD^{-1}$.
Transposing these bounded identities gives
$Q^\natural D^{-1}=D^{-1}T^\natural$ and $R^\natural=-D^{-1}X^\natural$.
Thus
\[
 L^\natural D^{-1}=D^{-1}T^\natural-D^{-1}X^\natural D^{-1}=D^{-1}H.
\]
For $u$ of finite Fourier support, \eqref{eq:boot-canonical} applied to
$D^{-1}h$ gives $LHh=LDL^\natural D^{-1}h=h$ for every $h\in\cW_{0,0}$.
Since both $L$ and $H$ depend continuously on $u$ in the Schur norm,
the bounded operator identity $LH=I$ extends to all of $B_0(r_u)$.
By \eqref{eq:boot-small}, $\|L+I\|_{\mathfrak S}<1/2$, so $H=L^{-1}$.

Since $\Psi(0)=0$, choose $r_{\mathrm B}>0$ by continuity so that
$\Psi(B_0(r_{\mathrm B}))\subset B_0(r_u)$. For $v\in B_0(r_{\mathrm B})$ evaluate
$L,T,X$ at $u=\Psi(v)$. Differentiating $F\circ\Psi=\Id$ gives
\begin{equation}\label{eq:boot-exact-inverse}
 \boxed{\quad d\Psi(v)=T^\natural-X^\natural D^{-1},\qquad X=RD.\quad}
\end{equation}
Set $G(v)=-g(u)$. For $\sigma=\pm1$, the profiles
$G(v)^\sigma=-g(u)^\sigma$ are bounded holomorphic maps into $\cA_1$.
Since $T^\natural=T_v$, \eqref{eq:boot-exact-inverse} gives for $n\ge1$
\begin{equation}\label{eq:boot-columns}
 \begin{aligned}
 d\Psi(v)e_{\sigma n}
   &=G(v)^\sigma e_{\sigma n}+E_{\sigma n}(v),\\
 nE_{\sigma n}(v)
   &=n(g^\sigma)_{-\sigma n}\,e_0-\sigma X^\natural e_{\sigma n}.
 \end{aligned}
\end{equation}
Here $e_0=1$. The constant term in $E_{\sigma n}$ cancels the mean of
$G^\sigma e_{\sigma n}$. Projecting onto the mean-zero subspace gives
$(d\Psi(v)-T_v)e_j=P_0E_j(v)=-X^\natural e_j/j$ for $j\ne0$.
Since $\|g^{\pm1}-1\|_{\cA_1}\le c\|u\|_{\cA_0}$,
\eqref{eq:boot-two-forward} gives
\[
 \sup_{j\ne0}|j|\,\|E_j(v)\|_{\cA_0}
   +\|(d\Psi(v)-T_v)D\|_{\mathfrak S}\le c\|\Psi(v)\|_{\cA_0}.
\]
The inequalities $\sup_{j\ne0}|j|\,|b_{-j}|\le\|b\|_{\cA_1}$ and
$\sup_{j\ne0}\|Me_j\|_{\cA_0}\le\|M\|_{\mathfrak S}$ give bounded
linear maps $b\mapsto(jb_{-j})_j$ and $M\mapsto(Me_j)_j$.
Thus \eqref{eq:boot-columns} gives a bounded
holomorphic map $v\mapsto(|j|E_j(v))_{j\ne0}$ from $B_0(r_{\mathrm B})$ to
$\ell^\infty(\Z\setminus\{0\};\cA_0)$.

For $j\ne0$ and $\sigma=\pm1$, differentiating $G^\sigma$ and using
$D^{-1}d\Psi(v)=L^\natural D^{-1}$ gives
\begin{equation}\label{eq:boot-profile-derivative}
 \begin{aligned}
 d(G^\sigma)(v)[e_j]
    &=\sigma G(v)^\sigma D^{-1}d\Psi(v)[e_j]
      =\frac{\sigma}{j}G(v)^\sigma L^\natural e_j,\\
 \|dG(v)[e_j]\|_{\cA_0}+\|d(G^{-1})(v)[e_j]\|_{\cA_0}
    &\le \frac{C}{|j|}.
 \end{aligned}
\end{equation}
Indeed, $\|L^\natural e_j\|_{\cA_0}=\sum_{k\ne0}|L_{-j,k}|$
is bounded by $\|L\|_{\mathfrak S}$.

\subsubsection{Higher derivatives in two Fourier directions}

Given $0<r<r_{\mathrm B}$, choose $r<r_1<\rho<r_{\mathrm B}$.
On $B_0(\rho)$ the projected remainder
$(d\Psi(v)-T_v)D=-X(\Psi(v))^\natural$ is bounded and holomorphic in
$\mathfrak S$. By \eqref{eq:boot-columns} and \eqref{eq:boot-profile-derivative},
both $(|j|E_j(v))_{j\ne0}$ and $(j\,d(G^\sigma)(v)[e_j])_{j\ne0}$,
$\sigma=\pm1$, are bounded and holomorphic in
$\ell^\infty(\Z\setminus\{0\};\cA_0)$. Indeed, taking columns and
multiplying by $G^\sigma$ are bounded operations.
Cauchy's estimate for these families and for $G^{\pm1}$ in $\cA_1$
gives the bounds for derivatives with respect to $v$ in
Theorem~\ref{thm:actual-initialization}(1).

For nonzero integers $n,k$, differentiating \eqref{eq:boot-columns} gives
\[
 d^2\Psi(v)[e_n,e_k]
 =d(G^{\operatorname{sgn}n})(v)[e_k]e_n+dE_n(v)[e_k].
\]
The profile derivative contributes $O(1/|k|)$ by
\eqref{eq:boot-profile-derivative}, since multiplication by $e_n$ preserves the $\cA_0$ norm. The column error retains its $1/|n|$ decay.
Indeed, for $M=\sup_{v\in B_0(\rho),\,j\ne0}|j|\|E_j(v)\|_{\cA_0}$,
Cauchy's estimate bounds the second term by $M/((\rho-r_1)|n|)$ on $B_0(r_1)$. Thus
\begin{equation}\label{eq:boot-two-jet}
 \|d^2\Psi(v)[e_n,e_k]\|_{\mathcal A_0}
       \le C\left(\frac1{|n|}+\frac1{|k|}\right).
\end{equation}
For $q\ge2$, apply Cauchy's estimate to $v\mapsto d^2\Psi(v)[e_n,e_k]$
on $B_0(r_1)$. For $v\in B_0(r)$ and $h_3,\ldots,h_q\in\cW_{0,0}$ this gives
\begin{equation}\label{eq:boot-higher-jet}
 \|d^q\Psi(v)[e_n,e_k,h_3,\ldots,h_q]\|_{\mathcal A_0}
 \le C_q\left(\frac1{|n|}+\frac1{|k|}\right)
                         \prod_{j=3}^q\|h_j\|_{\mathcal A_0}.
\end{equation}
The constant depends on the order and the chosen radii and is uniform
in $n,k$. This proves Theorem~\ref{thm:actual-initialization}(2),
which Subsection~\ref{sec:scalar-seed} applies to the scalar Hamiltonian.
By symmetry of $d^4\Psi$ we can choose $e_m,e_{-m}$ as the two
distinguished directions if $|m|\ge|t|$ and $e_t,e_{-t}$ otherwise.
Thus
\[
 \|d^4\Psi(v)[e_m,e_{-m},e_t,e_{-t}]\|_{\mathcal A_0}
       \le\frac{C}{\max(|m|,|t|)}\qquad(m,t\ne0).
\]

For a Lipschitz parametrization $v(p)\in B_0(r)$, keep all input
directions fixed. Integrating the order-$(q+1)$ estimate along the
segment from $v(p)$ to $v(p')$ bounds the difference of the two
evaluations by the right-hand side of \eqref{eq:boot-higher-jet} with
$C_q$ replaced by $C_{q+1}\|v(p)-v(p')\|_{\cA_0}$.
If a holomorphic parametrization maps a parameter ball into $B_0(r)$,
Cauchy's estimate gives the same frequency factor for each fixed
parameter derivative on every smaller concentric parameter ball.

\begin{remark}[Sharpness of the frequency weights]
\label{rem:coord-sharp-input}
For $\Delta(v)=d\Psi(v)-T_v$, the matrix $(j\Delta_{kj}(v))_{k,j\ne0}$
is uniformly bounded in $\mathfrak S$ on $B_0(r)$, $0<r<r_{\mathrm B}$,
whereas $(k\Delta_{kj}(v))_{k,j\ne0}$ has no uniform Schur bound there.

For positive $n,N$, the quadratic part of the BO conjugacy gives
\begin{equation}\label{eq:coord-exact-quadratic-jet}
 d^2\Psi(0)[e_n,e_N]
 =\left(\frac1n+\frac1N\right)e_{n+N},
 \qquad dE_n(0)[e_N]=\frac1n e_{n+N}.
\end{equation}
Let $b_{n,N}$ be the symmetric kernel of the quadratic part of $\Psi$
in the ordered convolution sum. The Birkhoff field has no quadratic
term, and the physical quadratic term at $n+N$ is $-i(n+N)(v*v)_{n+N}$.
With $\omega_j=j|j|$, the degree-two conjugacy equation gives
$(\omega_{n+N}-\omega_n-\omega_N)b_{n,N}=n+N$.
The divisor is $2nN$, so the coefficient in the second differential is
$2b_{n,N}=1/n+1/N$, also when $n=N$. Differentiating the leading profile gives
$dG(0)[e_N]e_n=N^{-1}e_{n+N}$.

Fix $0<|a|<r$ and take $v=ae_N$ in the complex ball $B_0(r)$. By translation covariance,
the degree-$k$ term of $E_n(ae_N)$ has frequency $n+kN$. Only the
linear term contributes at $n+N$. Since $P_0$ preserves this mode,
\[
 \big[(d\Psi(ae_N)-T_{ae_N})e_n\big]_{n+N}
 =\big[P_0E_n(ae_N)\big]_{n+N}=\frac{a}{n}.
\]
An output weight multiplies this entry by $n+N$. For $n=1$ its magnitude
tends to infinity as $N\to\infty$, while $\|ae_N\|_{\cA_0}=|a|$ stays fixed.

Equation~\eqref{eq:coord-exact-quadratic-jet} also gives
$d^2\Psi(0)[e_n,e_1]=(1+1/n)e_{n+1}$, which rules out
uniform decay in \eqref{eq:boot-two-jet} when only one input is high.
Finally, the $1/n$ decay of $dG(0)[e_n]$ in $\cA_0$ does not persist
in $\cA_1$, since $dG(0)[e_n]=e_n/n$ has $\cA_1$ norm $(1+n)/n$.
\end{remark}

\section{Local Hamiltonians under changes of coordinates}
\label{sec:local-hamiltonians}

For small $v$, the mixed Hessian of $P(v)=\langle f(\Psi(v))\rangle$ has a Toeplitz part
with symbol $c=f''(\Psi(v))$. On the diagonal the normal equation
multiplies $\langle c\rangle+R_{nn}$ by $\mathrm i n$, so we need
$nR_{nn}$ in \eqref{eq:main-scalar-symbol} to remain bounded even at
zero spatial width. Section~\ref{sec:csinv} uses the Toeplitz part
in the off-diagonal homological equation.

Subsection~\ref{sec:scalar-seed} proves parts (3) and (4) of
Theorem~\ref{thm:actual-initialization}. Subsection~\ref{sec:finite-history-diagonal}
estimates the normalized diagonal remainder after finitely many changes
of coordinates for the slope calculation in \eqref{eq:cs-physical-slope-summary}.

\subsection{Local Hamiltonians in Birkhoff coordinates}
\label{sec:scalar-seed}

We measure $f''(\Psi(v))$ in $\mathcal W_\beta$, including its constant
Fourier coefficient. Write $v^\sigma=(v_{\sigma n})_{n\ge1}$
for $\sigma\in\{+,-\}$. The $(n,m)$ entry of $P_{v^\sigma v^{\sigma'}}$
is $\partial_{v_{\sigma n}}\partial_{v_{\sigma' m}}P$ for $n,m\ge1$.
For a full Hessian we sum each norm in \eqref{eq:seed-ideal} over
the four ordered pairs of signs.

\subsubsection{Entrywise and weighted Hessian estimates}

\begin{theorem}[Hessian of a local Hamiltonian]
\label{thm:actual-scalar}
Let $f$ be real analytic near zero and
\[
 P(v)=\langle f(\Psi(v))\rangle,\qquad
 u=\Psi(v),\qquad c(v,x)=f''(u(x)).
\]
There is an $r>0$ such that $P$ is holomorphic on $B_0(r)$.
For every $\beta\ge0$, the mean-zero gradient
$\nabla_{\rm loc}P=\sum_{j\ne0}(\partial_{v_{-j}}P)e_j$ and the
symbol $c$ are bounded holomorphic maps from $B_\beta(r)$ to
$\mathcal W_\beta$, with bounds independent of $\beta$. This gradient
represents $dP$ under the bilinear pairing of Subsection~\ref{sec:initial-scope}.

\emph{Entrywise estimates.}
For $v\in B_\beta(r)$, $\beta\ge0$, and $n,m\ge1$, the mixed Hessian block has entries
\begin{equation}
 A_{nm}(v):=
 \partial_{v_{-n}}\partial_{v_m}P(v)
 =\widehat c(n-m)+R_{nm}(v),\qquad
 |R_{nm}(v)|\le C\left(\frac1n+\frac1m\right)
                         e^{-\beta|n-m|}.
 \label{eq:seed-entry}
\end{equation}
For either same-sign block,
\begin{equation}
 |\partial_{v_{\pm n}}\partial_{v_{\pm m}}P(v)|
 \le C e^{-\beta(n+m)}.
 \label{eq:seed-samesign-entry}
\end{equation}
By symmetry $P_{v^+v^-}=(P_{v^-v^+})^{\mathsf T}$, and transposition
preserves both norms in \eqref{eq:seed-ideal}.

\emph{Weighted matrix estimates.}
Set $T_c=(\widehat c(n-m))_{n,m\ge1}$ and $\mathcal R_P=(R_{nm})_{n,m\ge1}$.
The identity below holds for $\beta\ge0$ and the estimate for $0\le\rho<\beta$.
\begin{equation}
 P_{v^-v^+}=T_c+\mathcal R_P,\qquad
 \|\mathcal R_P\|_{\mathcal I_\rho}
 +\|P_{v^+v^+}\|_{\mathcal I_\rho}
 +\|P_{v^-v^-}\|_{\mathcal I_\rho}
 \le C\left[1+(\beta-\rho)^{-1}\right].
 \label{eq:seed-scalar}
\end{equation}
In \eqref{eq:seed-entry}--\eqref{eq:seed-scalar}, $C$ depends only on
$f$ and $r$. For $0\le\rho<\beta$, the three matrices in the
inequality are holomorphic maps from $B_\beta(r)$ into $\mathcal I_\rho$.

On $B_\beta(r')$, $0<r'<r$, the symbol, gradient and Hessian estimates
hold in the same ranges of widths after $q\ge1$ differentiations along
$h_1,\ldots,h_q\in\mathcal W_{\beta,0}$. In \eqref{eq:seed-entry}
differentiate both the Toeplitz part and $R_{nm}$. The factor $1/n+1/m$
applies to the differentiated remainder. Each bound is multiplied by
\[
 \frac{C_q}{(r-r')^q}\prod_{j=1}^q\|h_j\|_{\mathcal W_\beta}.
\]
Let $U$ denote the symbol, the gradient or, for $0\le\rho<\beta$,
the mixed remainder or either same-sign block.
Use the operator norm of $dU$ from $\mathcal W_{\beta,0}$ to the
indicated target space.
For a Lipschitz family $v(p)$ in $B_\beta(r')$,
$\operatorname{Lip}(U\circ v)\le
\sup_{w\in B_\beta(r')}\|dU(w)\|\operatorname{Lip}(v)$.
If $v$ maps a parameter ball $D$ holomorphically into $B_\beta(r')$,
then $\|d^q(U\circ v)(p)\|\le C_q\delta^{-q}\sup_D\|U\circ v\|$
whenever $p\in D$ and $\operatorname{dist}(p,\partial D)\ge\delta>0$.
\end{theorem}

\begin{proof}
By Lemma~\ref{lem:coord-weighted-majorants},
$\|\Psi(v)\|_{\mathcal W_\beta}\le K\|v\|_{\mathcal W_\beta}$ on
$B_\beta(R)$ with $K$ independent of $\beta\ge0$, for $R<r_{\mathrm B}$
sufficiently small. Choose $R$ so that $KR$ is less than the radius
of convergence of $f$ at zero. The power series for $f$ and $f''$
then converge uniformly in $\mathcal W_\beta$ on these images, giving
bounded holomorphic maps $P$ and $c$.

Write $G_\pm=G^{\pm1}$. On $B_0(R/2)$,
\eqref{eq:boot-columns} gives $d\Psi(v)e_{\pm n}=G_\pm e_{\pm n}+E_{\pm n}$
with $\|E_{\pm n}\|_{\mathcal A_0}\le C/n$ for $n\ge1$.
By \eqref{eq:boot-two-jet}, the mixed second derivative of $\Psi$
in directions $e_{-n},e_m$ is $O_{\mathcal A_0}(1/n+1/m)$.
The Hessian chain rule gives
\[
 d^2P[e_{-n},e_m]
 =\langle f''(u)\,d\Psi e_{-n}\,d\Psi e_m\rangle
  +\langle f'(u)\,d^2\Psi[e_{-n},e_m]\rangle.
\]
The product $G_-G_+e_{m-n}=e_{m-n}$ of the two leading columns
contributes $\widehat{f''(u)}(n-m)$ to the first average. All other
terms are $O(1/n+1/m)$. Thus for $0<r<R/2$,
\begin{equation}
 |R_{nm}(v)|\le C(1/n+1/m)
 \qquad v\in B_0(r).
 \label{eq:seed-unweighted-entry}
\end{equation}
Cauchy's estimate for $P$ on $B_0(R)$ bounds the same-sign Hessian
entries uniformly on $B_0(R/2)$.

Let $B$ be $P$, the quotient $R_{nm}/(1/n+1/m)$
or a same-sign Hessian entry. By Cauchy's estimate on $B_0(R/2)$
and polarization, the Taylor coefficients $\mathrm{d}^dB(0)/d!$
evaluated on $e_{j_1},\ldots,e_{j_d}$ are bounded by $C_0C_1^d$
uniformly in all indices. Put $S=\sum_{a=1}^d j_a$.
Since $P$ is translation invariant and $c$ equivariant, translation
by $\tau$ multiplies the mixed entry, $\widehat c(n-m)$ and their
difference by $e^{\mathrm i(n-m)\tau}$. Hence the Taylor coefficients
of the Hessian entries and the mixed remainder vanish unless
\[
 S=n-m \quad\text{in the mixed block},\qquad
 S=-\sigma(n+m) \quad\text{for the inputs }e_{\sigma n},e_{\sigma m}.
\]
Choose $0<r<R/2$ with $C_1r<1$. Since $|S|\le\sum_a|j_a|$, summing
the Taylor series on $B_\beta(r)$ gives \eqref{eq:seed-entry}
and \eqref{eq:seed-samesign-entry}.

For fixed $j_1,\ldots,j_d$, the only possible column in row $n$ is
$m=n-S$ in the mixed block and $m=-\sigma S-n$ in a same-sign block.
Likewise each column admits at most one row. In the mixed block,
$\max(n,m)(1/n+1/m)\le 2+|n-m|=2+|S|$. For a same-sign entry the index weight is at most
$n+m=|S|$. In both cases $|n-m|\le|S|$, so the remaining weight in
the Schur sum satisfies
\[
 (2+|S|)e^{\rho|n-m|-\beta\sum_a|j_a|}
 \le (2+|S|)e^{-(\beta-\rho)|S|}
 \le 2+\frac{1}{e(\beta-\rho)}.
\]
Summing over $j_1,\ldots,j_d$ bounds the degree-$d$ contribution to each
$\mathcal I_\rho$ norm by $C(1+(\beta-\rho)^{-1})C_1^d\|v\|_{\mathcal W_\beta}^d$.
The same estimate with a product of input norms bounds the polarized
coefficient. The series thus converges in $\mathcal I_\rho$, proving
\eqref{eq:seed-scalar} and holomorphy.

Let $P_q$ be the homogeneous term of degree $q$ in $P$.
By translation invariance $P_1=0$. For $q\ge2$, a tuple
$(j_1,\ldots,j_{q-1})$ contributes to $\partial_{v_{-j}}P_q$
only if $j=j_1+\cdots+j_{q-1}\ne0$. Since
$e^{\beta|j|}\le\prod_a e^{\beta|j_a|}$, summing over the inputs gives
\[
 \|\nabla_{\rm loc}P_q(v)\|_{\mathcal W_\beta}
 \le q C_0 C_1^q\|v\|_{\mathcal W_\beta}^{q-1}.
\]
Thus $\sum_q\nabla_{\rm loc}P_q$ converges uniformly on $B_\beta(r)$ for every $\beta\ge0$.

For $v\in B_\beta(r')$ and $0\ne h\in\mathcal W_{\beta,0}$, apply Cauchy's
estimate to $U$ and to the entries in \eqref{eq:seed-entry}--\eqref{eq:seed-samesign-entry}
along $v+zh$ for $|z|<(r-r')/\|h\|_{\mathcal W_\beta}$ and polarize.
Integration along line segments gives the Lipschitz bound.
Apply Cauchy's estimate to $U\circ v$ on the parameter ball.
Taking $r_f\le r$ proves Theorem~\ref{thm:actual-initialization}(4)
for $P$. We treat the BO quartic separately below.
\end{proof}

\begin{remark}[Entrywise estimate and sharpness of the width loss]
\label{rem:seed-width-loss}
For $0\le b<\beta$, using $\max(n,m)(1/n+1/m)\le2+|n-m|$
in \eqref{eq:seed-entry} gives
\[
 |R_{nm}(v)|\le
 \frac{C_{\beta-b}e^{-b|n-m|}}{\max(n,m)}.
\]
If $f(u)=O(u^4)$, the symbol and gradient vanish to orders at least
two and three, respectively. Thus
\[
 \|c(v)\|_{\mathcal W_\beta}\le C\|v\|_{\mathcal W_\beta}^2,\qquad
 \|\nabla_{\mathrm{loc}}P(v)\|_{\mathcal W_\beta}
 \le C\|v\|_{\mathcal W_\beta}^3 .
\]

The loss of width in \eqref{eq:seed-scalar} is sharp.
Suppose $f(u)=a_4u^4/4+O(u^5)$ with $a_4\ne0$.
Fix $\beta>0$ and a radius $r$ as in Theorem~\ref{thm:actual-scalar}.
The supremum of $\|P_{v^+v^+}(v)\|_{\mathcal I_\rho}$ over the complex
ball $B_\beta(r)$ grows like $(\beta-\rho)^{-1}$ as $\rho\uparrow\beta$. To see this, fix $0<|a|<r$. For integers $L\ge2$ put
$v_L=a e^{-\beta L}e_{-L}$ and $N=2L-1$, so that
$\|v_L\|_{\mathcal W_\beta}=|a|$. By translation invariance, a Taylor
term of degree $d$ in $P$ contributes to $d^2P(v_L)[e_N,e_1]$ only if
$(d-2)L=N+1$. Thus only the quartic term contributes. Since
$d\Psi(0)=-\Id$ under the Fourier identification, this term is $a_4\langle v^4\rangle/4$ and the
entry is exactly $3a_4a^2e^{-2\beta L}$. Weighting the $(N,1)$ entry
of $D_+P_{v^+v^+}(v_L)$ by $e^{\rho(N-1)}$ gives
\[
 \|P_{v^+v^+}(v_L)\|_{\mathcal I_\rho}
 \ge 3|a_4|\,|a|^2 e^{-(\beta+\rho)}N e^{-(\beta-\rho)N}.
\]
Taking odd $N$ of order $(\beta-\rho)^{-1}$ as $\rho\uparrow\beta$
gives a lower bound of the same order as the upper bound in
\eqref{eq:seed-scalar}. At
$\rho=\beta$ the displayed lower bound grows linearly in $N$, ruling out a
uniform bound on $B_\beta(r)$. For $f(u)=u^4/4$ and $\beta=0$,
Proposition~\ref{prop:seed-domain-obstruction} treats balls with
arbitrary centers.
\end{remark}

\subsubsection{The normalized diagonal remainder}

On the diagonal, \eqref{eq:seed-unweighted-entry} absorbs the factor
$n$ even at zero spatial width.

\begin{proposition}[Uniform bounds for the diagonal remainder and its derivatives]
\label{prop:seed-diagonal-family}
Let $f$ be real analytic near zero and let $P$ and $r$ be as in
Theorem~\ref{thm:actual-scalar}. With
$a_f(v)=\langle f''(\Psi(v))\rangle$, we have
\begin{equation}
 d_n(v)
 =n\bigl(d^2P(v)[e_n,e_{-n}]-a_f(v)\bigr)=nR_{nn}(v),
 \qquad n\ge1.
 \label{eq:seed-diagonal-family}
\end{equation}
The map $v\mapsto(d_n(v))_{n\ge1}$ is bounded and holomorphic
from $B_0(r)$ to $\ell^\infty$. For $0<r'<r$, $v\in B_0(r')$,
every integer $q\ge0$ and all $h_1,\ldots,h_q\in\mathcal W_{0,0}$,
\begin{equation}
 \sup_{n\ge1}|d^q(d_n)(v)[h_1,\ldots,h_q]|
 \le C_{q,f,r,r'}\prod_{\nu=1}^q\|h_\nu\|_{\mathcal A_0}.
 \label{eq:seed-diagonal-jets}
\end{equation}
In particular, since $\|e_{\pm t}\|_{\mathcal A_0}=1$,
\[
 \sup_{n,t\ge1}|d^2(d_n)(v)[e_t,e_{-t}]|\le C_{2,f,r,r'}.
\]
\end{proposition}

\begin{proof}
By symmetry of $d^2P$ and the identity $\widehat c(0)=a_f$,
\eqref{eq:seed-entry} gives $d_n=nR_{nn}$.
Setting $m=n$ in \eqref{eq:seed-unweighted-entry} gives
$|d_n(v)|\le 2C$ on $B_0(r)$, uniformly in $n$.
Each $d_n$ is holomorphic. At $v\in B_0(r')$, Cauchy's estimate
along the line $v+zh$ bounds the degree-$k$ Taylor term in $h$ by
$2C(\|h\|_{\mathcal A_0}/(r-r'))^k$. Polarization gives
\eqref{eq:seed-diagonal-jets}, and the Taylor series converges in
$\ell^\infty$ for $\|h\|_{\mathcal A_0}<r-r'$. This proves holomorphy.
\end{proof}

\subsubsection{Balanced Fourier derivatives and phase averaging}

A tuple of nonzero Fourier indices is \emph{balanced} if it contains
equally many positive and negative indices. The leading profiles
cancel even when the indices do not sum to zero, as in $(2,-1)$.

\begin{theorem}[Derivatives in balanced Fourier directions]
\label{thm:seed-balanced}
Let $f$ be real analytic near zero, $P(v)=\langle f(\Psi(v))\rangle$
and $0<r<r_f$, with $r_f$ as in Theorem~\ref{thm:actual-initialization}.
Fix an integer $q\ge1$. For a balanced tuple
$\boldsymbol n=(n_1,\ldots,n_{2q})$ of nonzero integers, put
$M=\min_\nu|n_\nu|$ and $\Sigma=\sum_\nu n_\nu$. On $B_0(r)$,
\begin{equation}
 d^{2q}P(v)[e_{n_1},\ldots,e_{n_{2q}}]
 =\left\langle f^{(2q)}(\Psi(v))e^{i\Sigma x}\right\rangle
   +E_{\boldsymbol n}(v),\qquad
 |E_{\boldsymbol n}(v)|\le C_{q,f,r}M^{-1}.
 \label{eq:seed-balanced}
\end{equation}
The bound is uniform over all such tuples, including repeated indices.
For $0<r'<r$, $v\in B_0(r')$, $k\ge1$ and
$h_1,\ldots,h_k\in\mathcal W_{0,0}$,
\[
 |d^k E_{\boldsymbol n}(v)[h_1,\ldots,h_k]|
 \le \frac{C_{q,k,f,r}}{M(r-r')^k}
       \prod_{j=1}^k\|h_j\|_{\mathcal A_0}.
\]
\end{theorem}

\begin{proof}
Apply the Fa\`a di Bruno formula to $\langle f(\Psi(v))\rangle$.
For the partition into singletons, the principal terms of the columns
in \eqref{eq:boot-columns} have product $G^qG^{-q}e^{i\Sigma x}
=e^{i\Sigma x}$. Each term containing a column remainder is
$O(M^{-1})$. Every other partition contains a block of size at least
two. Apply \eqref{eq:boot-higher-jet} to the derivative of $\Psi$ in
that block, taking any two of its Fourier modes as distinguished inputs.
The remaining modes have unit $\mathcal A_0$ norm, so this block is
$O(M^{-1})$. The other factors, including
$f^{(\ell)}(\Psi(v))$ for $1\le\ell\le 2q$, are bounded in $\mathcal A_0$
on $B_0(r)$. Summing over the partitions proves
\eqref{eq:seed-balanced}. Applying Cauchy's estimate with margin $r-r'$
and polarizing gives the derivative bound for the holomorphic remainder.
\end{proof}

Write $c_4(v)=\langle f^{(4)}(\Psi(v))\rangle$ and
$L_j=\partial_{v_j}\partial_{v_{-j}}$ for $j\ge1$.
For $m,t\ge1$, \eqref{eq:seed-balanced} with $q=2$ gives
\begin{align}
 L_t^2P(v)&=c_4(v)+O(t^{-1}),\notag\\
 L_mL_tP(v)&=c_4(v)+O\bigl(\min(m,t)^{-1}\bigr).
 \label{eq:seed-fourth-jets}
\end{align}

\emph{Averaging over two phases.}
For distinct $m,t$, average $P$ over the independent rotations
$v_{\pm j}\mapsto e^{\pm i\phi_j}v_{\pm j}$, $j=m,t$.
Only equal powers of $v_j$ and $v_{-j}$ survive at each site, so
$\overline P$ depends on these pairs through $r_j=v_jv_{-j}$.
At a point $v$ with
$v_{\pm m}=v_{\pm t}=0$, set $H_{ij}=\partial_{r_i}\partial_{r_j}\overline P$
for $i,j\in\{m,t\}$. The coefficient of $r_t^2$ is $L_t^2P(v)/(2!2!)$,
so $H_{tt}=L_t^2P(v)/2$. The coefficient of $r_mr_t$ is
$H_{mt}=L_mL_tP(v)$. Thus \eqref{eq:seed-fourth-jets} gives
\begin{equation}
 \begin{aligned}
 H_{tt}&=\tfrac12 c_4(v)+O(t^{-1}),\\
 H_{mt}&=c_4(v)+O\bigl(\min(m,t)^{-1}\bigr),\\
 H_{tt}-H_{mt}&=-\tfrac12 c_4(v)+O\bigl(\min(m,t)^{-1}\bigr).
 \end{aligned}
 \label{eq:seed-defect}
\end{equation}
For $f(u)=u^4/4$, the quartic term at the origin is
$\langle v^4\rangle/4$. Restricted to the modes $\pm m,\pm t$, its
phase average is $\tfrac32(r_t^2+r_m^2)+6r_tr_m$, giving $H_{tt}=3$ and $H_{mt}=6$ at the origin.

\emph{Subtracting the transport term.}
To keep the error bounded after multiplication by $t$ in
Section~\ref{sec:reduced-feedback}, we need $O(t^{-1})$ precision.
For fixed $m$ and $t>m$, \eqref{eq:seed-defect} gives only $O(m^{-1})$.
Average over the phase of $t$ alone. At $v_{\pm t}=0$ we subtract the
first $r_t$-derivative of the average of $a_f$, namely $L_t a_f(v)$,
from $\partial_{r_t}^2\overline P_t=L_t^2P(v)/2$.
Applying $L_t$ to \eqref{eq:seed-diagonal-family} at $n=t$
before setting $v_{\pm t}=0$ gives
\[
 \tfrac12 L_t^2P(v)-L_t a_f(v)
 =-\tfrac12 L_t a_f(v)+\tfrac12 L_t R_{tt}(v)
 =-\tfrac12 c_4(v)+O(t^{-1}).
\]
Indeed, $R_{tt}=d_t/t$, so \eqref{eq:seed-diagonal-jets}
gives $L_t R_{tt}=O(t^{-1})$, and
Proposition~\ref{prop:seed-diagonal-family} applied to the density $f''$
gives $L_t a_f=c_4+O(t^{-1})$ on a common smaller ball $B_0(R)$.

Suppose $f(u)=a_4u^4/4+O(u^5)$ near zero. For $v\in B_0(R)$,
$u=\Psi(v)$ has mean zero and $\|u\|_{\mathcal A_0}\le CR$.
Taking the spatial mean of
$f^{(4)}(u)=6a_4+f^{(5)}(0)u+O_f(u^2)$ gives
\[
 c_4(v)=6a_4+O_f(R^2).
\]

\emph{The coefficient at a fixed stage.}
If $a_4\ne0$, choose $R$ small enough that $|c_4(v)-6a_4|\le3|a_4|$
throughout $B_0(R)$. Fix a chart from the preceding stage and a label $p$. Let
$u_{\mathrm{old}}(p,\theta,x)$ be the physical field at zero action
displacements and zero normal variables. Assume
$F(u_{\mathrm{old}})\in B_0(R)$ for all real $\theta$.
Spatial translations depending on $\theta$ preserve $c_4(F(u_{\mathrm{old}}))$.
Multiplying its mean over $\theta$ by $-\varepsilon/2$ gives
\begin{equation}\label{eq:coord-mu-star}
 \mu_*(p)=-\frac{\varepsilon}{2}
 \left\langle f^{(4)}\bigl(u_{\mathrm{old}}(p,\theta,x)\bigr)
 \right\rangle_{x,\theta}
 =-3\varepsilon a_4+O_f(|\varepsilon|R^2).
\end{equation}
For $\varepsilon a_4\ne0$, the choice of $R$ gives
$|\mu_*(p)+3\varepsilon a_4|\le 3|\varepsilon a_4|/2$, and both
$|\mu_*(p)|$ and $|\varepsilon c_4(v)/2|$ are at least
$3|\varepsilon a_4|/2$.

Under the hypotheses of Theorem~\ref{thm:prepared-feedback},
$\mu_*(p)$ is the leading coefficient of the reduced frequency slope
in the fixed chart. For the chart at the $N$th approximation,
\eqref{eq:coord-mu-star} gives $\mu_N(p)$ in
\eqref{eq:cs-physical-slope-summary}.

\subsubsection{The BO quartic and the nonlinear Hamiltonian}

The symmetric quartic sum in \eqref{eq:coord-exact-bo} converges
absolutely on $\mathcal A_0$. Differentiation in $v_{-n}$ gives two
equal terms. In the mixed block, differentiating the resulting
factor $v_n$ in $v_m$ gives the Kronecker delta. Thus
\begin{align}
 \partial_{v_{-n}}\partial_{v_m}B_4
 &=-2\delta_{nm}
    \sum_{k\ge1}\frac{r_k}{\max(n,k)}
   -\frac{2v_nv_{-m}}{\max(n,m)},\notag\\
 \partial_{v_n}\partial_{v_m}B_4
 &=-\frac{2v_{-n}v_{-m}}{\max(n,m)}.
 \label{eq:seed-BO-hessian}
\end{align}
For $v\in\mathcal W_{\beta,0}$, the product terms in
\eqref{eq:seed-BO-hessian} and its sign-reversed formulas are bounded by
$2\|v\|_{\mathcal W_\beta}^2 e^{-\beta(n+m)}/\max(n,m)$.
The term proportional to $\delta_{nm}$ is bounded by $2\sum_k|r_k|/n$.
Thus $B_4$ satisfies \eqref{eq:seed-entry}--\eqref{eq:seed-samesign-entry}
with zero principal symbol.

For $B_4$ we can sum the rows and columns without losing spatial width
by retaining the individual Fourier coefficients. Fix $\rho\ge0$ and
$v\in\mathcal W_{\rho,0}$. Since $|n-m|\le n+m$,
each product term, after multiplication by either $n e^{\rho|n-m|}$ or
$m e^{\rho|n-m|}$, has absolute value at most
\[
 2\bigl(e^{\rho n}|v_{\sigma n}|\bigr)
  \bigl(e^{\rho m}|v_{\tau m}|\bigr),
\]
where $\sigma,\tau$ are the signs of the indices of the two factors
of $v$. Each row sum and each column sum is therefore at most
$2\|v\|_{\mathcal W_\rho}^2$.
For the diagonal term either weight gives a bound of $2\sum_k|r_k|$.
Summing over the four Hessian blocks gives, with $C$ independent of $\rho$,
\begin{equation}
 \|B_4''\|_{\mathcal I_\rho}
 \le C\|v\|_{\mathcal W_\rho}^2.
 \label{eq:seed-BO-ideal}
\end{equation}
The map $v\mapsto(b_n(v))_{n\ge1}$ from $\mathcal W_{0,0}$
to $\ell^\infty$ is continuous and quadratic, with
\[
 b_n(v):=n\partial_{v_{-n}}\partial_{v_n}B_4(v)
 =-2\sum_k\frac{n r_k}{\max(n,k)}-2r_n.
\]
In particular, $\partial_{v_t}\partial_{v_{-t}}b_n
=-2n/\max(n,t)-2\delta_{nt}$ has absolute value at most four.

For $j\ne0$, the gradient of $B_4$ has coefficient
\[
 \partial_{v_{-j}}B_4=-2v_j\sum_{k\ge1}\frac{r_k}{\max(|j|,k)}.
\]
The gradient is a continuous cubic polynomial into $\mathcal W_\beta$
with norm at most $2\|v\|_{\mathcal W_\beta}\sum_k|r_k|$.
Set
\begin{equation}
 Q=B_4+\varepsilon P.
 \label{eq:seed-complete-Q}
\end{equation}
Take $r$ as in Theorem~\ref{thm:actual-scalar} and $f$ as in
\eqref{eq:main-bo}. For smooth real $v\in B_0(r)$, \eqref{eq:coord-exact-bo}
gives $H(\Psi(v))-h_2(v)=Q(v)$. Formula \eqref{eq:seed-complete-Q} extends
this difference holomorphically to $B_0(r)$. By the preceding bounds,
$\nabla_{\rm loc}Q\colon B_\beta(r)\to\mathcal W_\beta$ is holomorphic
and uniformly bounded for $\beta\ge0$. Estimates
\eqref{eq:seed-entry}--\eqref{eq:seed-samesign-entry} hold with symbol
$c_Q=\varepsilon f''(\Psi(v))$. For $0\le\rho<\beta$, the mixed
remainder and both same-sign blocks are holomorphic in $\mathcal I_\rho$
since the $B_4$ terms are quadratic. By \eqref{eq:seed-scalar} and
\eqref{eq:seed-BO-ideal} the sum of their norms is at most $C_{f,r}(1+|\varepsilon|)[1+(\beta-\rho)^{-1}]$.

On the unweighted ball $B_0(r)$, \eqref{eq:seed-diagonal-family}
gives the normalized diagonal remainder of $Q$ as
\[
 n\bigl(\partial_{v_{-n}}\partial_{v_n}Q-\langle c_Q\rangle_x\bigr)
   =b_n+\varepsilon d_n.
\]
Since $(b_n)_{n\ge1}$ is quadratic, Proposition~\ref{prop:seed-diagonal-family}
gives \eqref{eq:seed-diagonal-jets} for this remainder on smaller balls
with constant $C_{q,f,r,r'}(1+|\varepsilon|)$.

For $f(u)=u^4/4$, the momentum identity in \eqref{eq:coord-exact-bo} gives
\[
 \langle c_Q(v)\rangle=3\varepsilon\langle\Psi(v)^2\rangle
 =6\varepsilon\sum_{n\ge1}r_n.
\]
The momentum identity extends from smooth
real data to the real ball by density, and then to $B_0(r)$ by
holomorphic uniqueness.

\begin{proposition}[Sobolev estimates for the Hamiltonian vector fields]
\label{prop:coord-one-loss}
Let $p>1/2$ and let $f$ be real analytic near zero. On a sufficiently
small complex ball in $h^p$, the Hamiltonian vector fields $X_P$ and
$X_{B_4}$ are bounded holomorphic maps into $h^{p-1}$ and $h^p$,
respectively. Thus $X_Q$ takes values in $h^{p-1}$ for each fixed
$\varepsilon$. If $f(u)=O(u^4)$, then
\begin{equation}\label{eq:coord-one-loss}
 \|X_Q(v)\|_{h^{p-1}}
 \le C_{p,f}(1+|\varepsilon|)\|v\|_{h^p}^3.
\end{equation}
Derivatives of each fixed order are bounded on smaller balls in the
corresponding multilinear operator norms. If $p>3/2$, these assertions
also hold with $p$ replaced by $p-1$. In particular, $X_Q$ maps a
sufficiently small ball in $h^{p-1}$ into $h^{p-2}$.
\end{proposition}

\begin{proof}
Since $\sum_{j\ne0}|j|^{-2p}<\infty$, Cauchy--Schwarz gives
$h^p\hookrightarrow\mathcal W_{0,0}$. By Subsection~\ref{sec:initial-scope},
$\Psi$ maps a small $h^p$ ball holomorphically into $H^p_0$.
At $u=\Psi(v)$ we use $dF(u)\colon H^{p-1}_0\to h^{p-1}$,
which is defined near zero since $p-1>-1/2$. The physical perturbing
field is $\partial_x f'(u)$. Since $H^p$ is a Banach algebra
under pointwise multiplication for $p>1/2$, analytic composition gives
\[
 u\longmapsto\partial_x f'(u):H^p_0\longrightarrow H^{p-1}_0
\]
holomorphically on a small ball. On smooth real data, canonicity gives
\begin{equation}\label{eq:coord-field-conjugacy}
 X_P(v)=dF(\Psi(v))\big[\partial_x f'(\Psi(v))\big].
\end{equation}
The right side is bounded and holomorphic with values in $h^{p-1}$
on a sufficiently small complex $h^p$ ball. For each $j\ne0$, its
$j$th component agrees with $ij\,\partial_{v_{-j}}P$ on smooth real
data, hence by density on the real ball. Both scalar functions are
holomorphic, so uniqueness on the real slice gives equality on the
complex ball. These coordinate identities establish
\eqref{eq:coord-field-conjugacy} there. If $f(u)=O(u^4)$, then
$\|\partial_x f'(u)\|_{H^{p-1}}\le C\|u\|_{H^p}^3$.
Since $\|\Psi(v)\|_{H^p}\le C\|v\|_{h^p}$ and $dF(u)$ is locally bounded
from $H^{p-1}_0$ to $h^{p-1}$, we get
$\|X_P(v)\|_{h^{p-1}}\le C\|v\|_{h^p}^3$.

For $j\ne0$, the gradient formula for $B_4$ gives
\[
 (X_{B_4}(v))_j
 =-2ij v_j\sum_{k\ge1}\frac{r_k}{\max(|j|,k)}.
\]
Since $|j|/\max(|j|,k)\le1$ and $2\sum_k|r_k|\le\|v\|_{h^0}^2$,
we obtain $\|X_{B_4}(v)\|_{h^p}\le\|v\|_{h^p}\|v\|_{h^0}^2$.
The formula defines a continuous homogeneous cubic polynomial, hence
a holomorphic map. Now $X_Q=X_{B_4}+\varepsilon X_P$ gives
\eqref{eq:coord-one-loss}. Cauchy estimates yield
all fixed derivatives. Repeating the argument at index $p-1$
requires $p-1>1/2$, as stated.
\end{proof}

In \eqref{eq:ordinary-match-pullback}, $\Phi$ is a partial flow of a
KAM generator. The evaluation point $\Phi(z)$ has normal component
in $h^p$. The field evaluated there has normal component in $h^{p-1}$,
and $(D_z\Phi(z))^{-1}$ acts on this vector.
See Lemmas~\ref{lem:prepared-two-scale} and~\ref{lem:prepared-one-loss-pullback}.

\subsubsection{Differentiation in one Birkhoff coordinate}

Let $Q$ be as in \eqref{eq:seed-complete-Q}. For $s=\pm t$ with $t\ge1$,
we estimate $Q_s=\partial_{v_s}Q$ in terms of $t$.
Differentiating the mixed Hessian decomposition gives
\[
 (Q_s)_{v^-v^+}
 =T_{\partial_{v_s}c_Q}
   +\partial_{v_s}\bigl(Q_{v^-v^+}-T_{c_Q}\bigr).
\]
Write $c_P=c=f''(\Psi(v))$, so $c_Q=\varepsilon c_P$.
The mixed Hessian of $Q_s$ has symbol
$\partial_{v_s}c_Q=\varepsilon f^{(3)}(\Psi(v))\,d\Psi(v)[e_s]$.
The mean-zero gradient of $Q_s$ is
$\nabla_{\rm loc}Q_s=\partial_{v_s}\nabla_{\rm loc}Q$.

Let $r$ be as in Theorem~\ref{thm:actual-scalar} and $0<\eta<r$.
For $\beta\ge0$ and $v\in B_\beta(r-\eta)$, the line $v+ze_s$ stays in
$B_\beta(r)$ for $|z|<\eta e^{-\beta t}$, since
$\|e_s\|_{\mathcal W_\beta}=e^{\beta t}$. Cauchy's estimate thus
bounds the $\mathcal W_\beta$ norms of the symbol and
gradient of $Q_s$ by $C_{f,r,\varepsilon}e^{\beta t}/\eta$.
For $0\le\rho<\beta$, applying the same estimate to the mixed
remainder and the two same-sign blocks of $Q$, using
\eqref{eq:seed-scalar} and \eqref{eq:seed-BO-ideal}, bounds the
sum of the corresponding $\mathcal I_\rho$ norms for $Q_s$ by
\[
 C_{f,r,\varepsilon}\bigl(1+(\beta-\rho)^{-1}\bigr)
                 \frac{e^{\beta t}}{\eta}.
\]
For the spatial translation $T_\sigma$, we have $T_\sigma e_s=e^{is\sigma}e_s$.
Differentiating $Q(T_\sigma v)=Q(v)$ in direction $e_s$ gives
$Q_s(T_\sigma v)=e^{-is\sigma}Q_s(v)$ for real $\sigma$.

For $f(u)=u^4/4$ we have $c_P(v)=3\Psi(v)^2$.
For fixed $\beta>0$, choose $b$ independently of $t$ with
$0<|b|e^\beta<r-\eta$, so $be_1$ lies in the complex ball $B_\beta(r-\eta)$.
By translation equivariance, the degree-$d$ Taylor term of $c_P$,
differentiated at $be_1$ in direction $e_t$, has output index
$t+d-1$. Only the quadratic term contributes at $t+1$. Under Fourier
identification $d\Psi(0)e_j=-e_j$, so this term is $3v^2$ and
\[
 \bigl(dc_P(be_1)[e_t]\bigr)_{t+1}=6b,\qquad
 \|dc_P(be_1)[e_t]\|_{\mathcal W_\beta}\ge6|b|e^{\beta(t+1)}.
\]
Thus $e^{\beta t}$ is sharp for the derivative of $c_P$ along the
unnormalized direction $e_t$ at fixed $\beta>0$. For $c_Q=\varepsilon c_P$
multiply the lower bound by $|\varepsilon|$.

For the uniform remainder in \eqref{eq:cs-physical-slope-summary},
Section~\ref{sec:reduced-feedback} uses the unweighted estimates of
Proposition~\ref{prop:history-local-diagonal} for $f$ and $f''$.

\subsubsection{Failure of a uniform \texorpdfstring{$\mathcal I_0$}{I0} bound on unweighted balls}

Remark~\ref{rem:seed-width-loss} uses $B_\beta(r)$ with $\beta>0$, centered at zero. For the pure quartic the obstruction at width zero holds for every center.

\begin{proposition}
\label{prop:seed-domain-obstruction}
Let $f(u)=u^4/4$, $P(v)=\langle f(\Psi(v))\rangle$, and $0<r<r_f$,
with $r_f$ as in Theorem~\ref{thm:actual-initialization}.
On any open ball $B(v_0,R)\subset B_0(r)$ of positive radius in the complex
space $\mathcal W_{0,0}$, neither $P_{v^+v^+}$ nor $P_{v^-v^-}$ admits
a uniform $\mathcal I_0$ bound.
\end{proposition}

\begin{proof}
Suppose $\|P_{v^+v^+}(v)\|_{\mathcal I_0}\le C$ on $B(v_0,R)$.
For $N\ge1$ the function
$A_N(z)=d^2P(v_0+ze_{-N})[e_N,e_N]$ is holomorphic for $|z|<R$,
since $\|e_{-N}\|_{\mathcal A_0}=1$. Each of the two terms in
\eqref{eq:seed-ideal} is at least $N|A_N(z)|$, so $|A_N(z)|\le C/(2N)$.
Cauchy's estimate on $|z|=R/2$ gives $|A_N''(0)|\le 4C/(NR^2)$.
On the other hand, applying \eqref{eq:seed-balanced} to the balanced
tuple $(-N,-N,N,N)$ gives
\[
 A_N''(0)=d^4P(v_0)[e_{-N},e_{-N},e_N,e_N]=6+O_r(N^{-1}),
\]
since $f^{(4)}=6$. Letting $N\to\infty$ gives a contradiction.
Reversing the four signs proves the assertion for $P_{v^-v^-}$.
\end{proof}

At $v_N=ae_{-N}$, $0<|a|<r$, a Taylor term of degree $d$ contributes
to $d^2P(v_N)[e_N,e_N]$ only if $2N=(d-2)N$ by translation invariance.
The quartic alone gives $3a^2$.
Thus $\|P_{v^+v^+}(v_N)\|_{\mathcal I_0}\ge6N|a|^2$, while
$\|v_N\|_{\mathcal W_\beta}=|a|e^{\beta N}$ for $\beta>0$.
On the same unweighted ball, \eqref{eq:seed-unweighted-entry} gives
$n|R_{nn}|\le2C$ for the mixed diagonal.

\subsection{Diagonal Hessian estimates for finite compositions}
\label{sec:finite-history-diagonal}

Fix a stage with label space $(P,d_P)$. For $p\in P$, let $\chi=\chi_p$
map the current variables to the original scaled Birkhoff coordinates
by composing the preceding coordinate changes. Write $w$ for the normal
variables and $\mathcal N$ for the remaining positive normal sites.
When present, $\alpha$ is held fixed in phase derivatives, and
$\partial_\alpha$ is taken at fixed phase variables.

Here $Q$ denotes any scalar Hamiltonian term in the current variables.
Define its limiting diagonal and normalized diagonal remainder by
\[
 a_Q=\lim_{\substack{n\to\infty\\ n\in\mathcal N}}Q''[e_{-n},e_n],
 \qquad d_n(Q)=n\bigl(Q''[e_{-n},e_n]-a_Q\bigr)
\]
when the limit exists. For $Q=P_f=\langle f(\Psi(v))\rangle_x$
in the original coordinates this gives \eqref{eq:seed-diagonal-family}.
Since $\dot w_n=in\,\partial_{w_{-n}}Q$,
the contribution of $Q$ to the $n$th diagonal coefficient of the
linearized normal equation is $in a_Q+i\,d_n(Q)$.
For a mixed Hessian with symbol $c_Q$ and diagonal error $O(n^{-1})$,
$a_Q=\langle c_Q\rangle_x$.

Under the hypotheses of Propositions~\ref{prop:history-local-diagonal}
and~\ref{prop:history-bo-quartic}, the limiting diagonals of
$\varepsilon P_f\circ\chi$ and $B_4\circ\chi$ are
$\varepsilon\langle f''(\Psi\circ\chi)\rangle_x$ and zero, respectively.
In each case $(d_n(Q))_{n\in\mathcal N}$ is bounded and holomorphic
with values in $\ell^\infty(\mathcal N)$.

Fix the incoming chart and a positive margin before choosing $t$.
Since $\|e_{\pm t}\|_{\mathcal A_0}=1$, Cauchy's estimate on the smaller
domain bounds $D^2d_n(Q)[e_t,e_{-t}]$ uniformly in $n,t\in\mathcal N$,
including $n=t$. At each stage Section~\ref{sec:uniform-enlargement}
gives common bounds and domains for eligible stopping indices $N$.

Write $\|\cdot\|_{\mathcal D}$ for the supremum norm on a common complex
product domain $\mathcal D$, including a disk for $\alpha$ when present.
For product targets take the maximum of
the finite component norm at the fixed target scales and the normal
$\mathcal A_0$ norm, as in Section~\ref{sec:nonlinear-frame}.
For $(B_p)_{p\in P}$ and $\kappa>0$, set
\[
 \|B\|^\kappa=\sup_{p\in P}\|B_p\|_{\mathcal D}
 +\kappa\sup_{p\ne p'}\frac{\|B_p-B_{p'}\|_{\mathcal D}}{d_P(p,p')}.
\]
Compare labels at the same point of $\mathcal D$, including $\alpha$
when present. For the angular components choose lifts
$\theta\mapsto L\theta+u_p$ with the same linear part $L$ for all labels.
Apply both terms of the norm to the periodic displacement $u_p$.
Assume that each coordinate change and each partial composition is
bounded in this norm. Their images must lie in a common smaller
target domain with a positive margin for all labels.

\subsubsection{Reciprocal profiles after a coordinate change}

\begin{proposition}[The inverse Birkhoff map after a coordinate change]
\label{prop:history-frame-composition}
Let $\chi$ map a fixed product domain $\mathcal D$ in the finite variables
and the $\mathcal A_0$ normal coordinates holomorphically into the space
of mean-zero scaled Birkhoff coordinates. Assume
$\sup_{z\in\mathcal D}\|\chi(z)\|_{\mathcal A_0}\le R<r_{\mathrm B}$,
with $r_{\mathrm B}$ as in Theorem~\ref{thm:actual-initialization}.
Here $P_0$ removes only the constant mode, since the target of $\chi$
contains all nonzero modes. Suppose that $G_\chi$ and its
reciprocal are bounded holomorphic $\mathcal A_1$-valued profiles and
that, for $n\in\mathcal N$,
\[
 \begin{aligned}
 D\chi[e_{\pm n}]&=P_0(G_\chi^{\pm1}e_{\pm n})
                       +O_{\mathcal A_0}(n^{-1}),\\
 DG_\chi[e_{\pm n}]&=O_{\mathcal A_0}(n^{-1}),\qquad
 D^2\chi[e_n,e_{-n}]=O_{\mathcal A_0}(n^{-1}).
 \end{aligned}
\]
Put $\Xi=\Psi\circ\chi$ and $G_\Xi=(G\circ\chi)G_\chi$, with $G$ from
\eqref{eq:boot-columns}. On $\mathcal D$, for $n\in\mathcal N$ and $\sigma=\pm1$,
\[
 D\Xi[e_{\sigma n}]=G_\Xi^\sigma e_{\sigma n}+E_{\sigma n},
 \qquad \sup_{n,\sigma} n\|E_{\sigma n}\|_{\mathcal A_0}<\infty .
\]
The profiles $G_\Xi^{\pm1}$ are bounded and holomorphic in $\mathcal A_1$.
Both $DG_\Xi[e_{\sigma n}]$ and $D^2\Xi[e_n,e_{-n}]$ are
$O_{\mathcal A_0}(n^{-1})$ there.

On smaller product domains, the normal derivatives of $\chi$ and $\Xi$
satisfy \eqref{eq:boot-higher-jet} for all signed normal indices, also
after any fixed number of derivatives in the finite variables.

For a family $(\chi_p)_{p\in P}$, assume $\|\chi\|^\kappa<\infty$
and the same radius bound for every $p$. If the $\mathcal A_1$ bounds
on $G_\chi^{\pm1}$ and the estimates for the column errors of $\chi$,
$DG_\chi[e_{\pm n}]$ and $D^2\chi[e_n,e_{-n}]$ hold in $\|\cdot\|^\kappa$,
all conclusions hold in that norm.
\end{proposition}

\begin{proof}
For $\sigma=\pm1$ write $g_\sigma=G_\chi^\sigma$. In
$P_0(g_\sigma e_{\sigma n})$ the coefficient $(g_\sigma)_k$ occurs
at $j=\sigma n+k$ unless $j=0$. For $|k|\le n/2$, $j$ has sign
$\sigma$ and $|j|\ge n/2$. On applying $d\Psi(\chi)$, the column
errors in \eqref{eq:boot-columns} sum to at most
$2C\|g_\sigma\|_{\mathcal A_0}/n$. For the remaining nonzero modes use
the uniform operator bound for $d\Psi$ and
$\sum_{|k|>n/2}|(g_\sigma)_k|\le2\|g_\sigma\|_{\mathcal A_1}/n$.
Multiplication by $G(\chi)^\sigma$ is bounded on $\mathcal A_0$,
so restoring this tail in the leading product costs $O(n^{-1})$,
including the constant mode removed by $P_0$.
Thus
$D\Xi[e_{\sigma n}]=G_\Xi^\sigma e_{\sigma n}+O_{\mathcal A_0}(n^{-1})$.
The same split in \eqref{eq:boot-profile-derivative}, followed by the
product rule for $(G\circ\chi)G_\chi$, bounds $DG_\Xi[e_{\sigma n}]$.

For the paired derivative, the chain rule gives
\[
 D^2\Xi[e_n,e_{-n}]
 =d^2\Psi(\chi)[D\chi e_n,D\chi e_{-n}]
    +d\Psi(\chi)D^2\chi[e_n,e_{-n}].
\]
The last term is $O(n^{-1})$ by hypothesis. In the first term,
\eqref{eq:boot-two-jet} bounds the contribution of the two principal
columns by $C/n$, since
\[
 \sum_{i\ne0}\frac{|(g_\sigma)_{i-\sigma n}|}{|i|}
 \le \frac{\|g_\sigma\|_{\mathcal A_1}}{n},
 \qquad n\le |i|(1+|i-\sigma n|).
\]
The uniform bound on $d^2\Psi$ controls the terms with a column error.

Write $E_j^\Psi$ for the error in \eqref{eq:boot-columns}. For two labels
$p,p'$ and $z\in\mathcal D$, the segment joining $v=\chi_p(z)$ and
$v'=\chi_{p'}(z)$ lies in the closed ball of radius $R$.
For $R<\rho<r_{\mathrm B}$, Cauchy's estimate for $|j|E_j^\Psi$
on $B_0(\rho)$ gives
\[
 \sup_{j\ne0}|j|\,\|E_j^\Psi(v)-E_j^\Psi(v')\|_{\mathcal A_0}
 \le C_{R,\rho}\|v-v'\|_{\mathcal A_0}.
\]
The profiles $G^{\pm1}$ are bounded and holomorphic into $\mathcal A_1$
on $B_0(\rho)$, so Cauchy's estimate also gives
$\|G^{\pm1}(v)-G^{\pm1}(v')\|_{\mathcal A_1}
\le C_{R,\rho}\|v-v'\|_{\mathcal A_0}$.
By \eqref{eq:boot-profile-derivative}--\eqref{eq:boot-two-jet} the same
argument applies to $|j|\,dG[e_j]$ and
$d^2\Psi[e_i,e_j]/(|i|^{-1}+|j|^{-1})$ in $\mathcal A_0$.
Varying one factor at a time before summing gives the bounds in $\|\cdot\|^\kappa$.

On a smaller source domain, differentiate a column of $\chi$ or $\Xi$ in
direction $e_m$. The profile derivative contributes $O(|m|^{-1})$,
also for the reciprocal profile by the product rule. Cauchy's estimate
for the column error gives $O(n^{-1})$. Further Cauchy estimates on
smaller domains give \eqref{eq:boot-higher-jet} and the finite-variable
derivatives, also for differences between labels.
\end{proof}

\emph{Balanced derivatives after composition.}
Let $f$ be analytic near zero and let $\chi$ satisfy the hypotheses of
Proposition~\ref{prop:history-frame-composition} with $R<r_f$ as in
Theorem~\ref{thm:actual-initialization}. Fix an integer $q\ge1$ and a balanced tuple
$(n_1,\ldots,n_{2q})$ of signed normal indices, allowing repetitions.
With $\Sigma=\sum_j n_j$ and $M=\min_j|n_j|$, on each smaller domain we have
\[
 D^{2q}\langle f(\Xi)\rangle[e_{n_1},\ldots,e_{n_{2q}}]
 =\langle f^{(2q)}(\Xi)e^{i\Sigma x}\rangle+O(M^{-1}).
\]
Indeed, the proof of Theorem~\ref{thm:seed-balanced} applies to $\Xi$.
The leading profiles cancel since $G_\Xi^qG_\Xi^{-q}=1$. Each column
error is $O(M^{-1})$, and \eqref{eq:boot-higher-jet} gives the same
bound for each block of size at least two. The constant is uniform in
the indices for fixed $q$, $f$, coordinate changes and domain margin.

\emph{Use in preparation and iteration.}
For a Cartesian preparation flow $\Phi$ with profile $G$,
\eqref{eq:gen-flow-frame}--\eqref{eq:gen-flow-pairs} of Theorem~\ref{thm:gen-flow}
give, on a smaller domain,
$D\Phi[e_{\pm n}]=(0,P_{\rm nor}(G^{\pm1}e_{\pm n}))+O(n^{-1})$
and $D^2\Phi[e_n,e_{-n}]=O(n^{-1})$ in the full target norm,
with $DG[e_{\pm n}]=O_{\mathcal A_0}(n^{-1})$.
Here $P_{\rm nor}$ projects onto the target normal modes.
Proposition~\ref{prop:frame-coordinate} propagates the bounds through the inner
iteration, and Proposition~\ref{prop:history-frame-composition} transfers
them to $\Xi=\Psi\circ\chi$. Under the hypotheses of
Proposition~\ref{prop:global-scalar-pullback}, \eqref{eq:seed-unweighted-entry}
persists under pullback with the composed symbol.

\subsubsection{Diagonal remainders for the local term and the BO quartic}

We use the paired estimate of Proposition~\ref{prop:history-frame-composition}
to bound both normalized remainders on $\mathcal D$ and their derivatives
on smaller domains.

\begin{proposition}[The local term]
\label{prop:history-local-diagonal}
Let $f$ be analytic near zero and let $\chi$ satisfy the hypotheses of
Proposition~\ref{prop:history-frame-composition} with $R<r_f$.
Set $\Xi=\Psi\circ\chi$ and $P_f(v)=\langle f(\Psi(v))\rangle_x$.
The limiting diagonal of $P_f\circ\chi$ is
$a_f\circ\chi=\langle f''(\Xi)\rangle_x$. The sequence
\[
 d_n^f=d_n(P_f\circ\chi)
 =n\bigl((P_f\circ\chi)''[e_n,e_{-n}]-a_f\circ\chi\bigr),\qquad n\in\mathcal N,
\]
defines a bounded holomorphic map from $\mathcal D$ to $\ell^\infty(\mathcal N)$.
Under the family hypotheses of Proposition~\ref{prop:history-frame-composition},
the bound also holds in $\|\cdot\|^\kappa$.
On smaller product domains with a positive margin,
the bounds hold for all fixed derivatives in finite variables and
unit normal directions. In particular,
$D^2d_n^f[e_t,e_{-t}]$ is bounded uniformly in $n,t\in\mathcal N$,
including $n=t$, and $\partial_\alpha d_n^f$ is bounded uniformly in $n$
when the central parameter $\alpha$ is present.
\end{proposition}

\begin{proof}
Write $C_\pm=G_\Xi^{\pm1}e_{\pm n}$,
$E_\pm=D\Xi[e_{\pm n}]-C_\pm$, and $H_n=D^2\Xi[e_n,e_{-n}]$.
Proposition~\ref{prop:history-frame-composition} bounds
$C_\pm$, $nE_\pm$ and $nH_n$ in $\mathcal A_0$ on the source,
also in $\|\cdot\|^\kappa$ for families. Since $C_+C_-=1$, the Hessian
chain rule gives
\[
 d_n^f=\big\langle f''(\Xi)
     \big((nE_+)C_-+D\Xi[e_n](nE_-)\big)
          + f'(\Xi)nH_n\big\rangle_x .
\]
For $j=1,2$, the map $v\mapsto f^{(j)}(\Psi(v))$ is bounded and holomorphic
with values in $\mathcal A_0$ on $B_0(\rho)$ for $R<\rho<r_f$.
It is therefore Lipschitz on the radius-$R$ ball. Composing with $\chi_p$
bounds $f^{(j)}(\Xi)$ in $\|\cdot\|^\kappa$. Hence the products above
are bounded in this norm uniformly in $n$.
The Taylor series argument of Proposition~\ref{prop:seed-diagonal-family}
gives $\ell^\infty$-valued holomorphy. Cauchy's formula on smaller
product domains bounds the derivatives of the entries and their label differences.
\end{proof}

\begin{proposition}[The BO quartic]
\label{prop:history-bo-quartic}
Let $B_4$ be the quartic in \eqref{eq:coord-exact-bo}, and let $\chi$
satisfy the hypotheses of Proposition~\ref{prop:history-frame-composition}.
The limiting diagonal of $B_4\circ\chi$ is zero. On $\mathcal D$ the
sequence $d_n^{(4)}=n(B_4\circ\chi)''[e_n,e_{-n}]$, $n\in\mathcal N$,
defines a bounded holomorphic map into $\ell^\infty(\mathcal N)$.
Under the family hypotheses of Proposition~\ref{prop:history-frame-composition},
this bound also holds in $\|\cdot\|^\kappa$.
On smaller product domains with a positive margin, the derivative
bounds of Proposition~\ref{prop:history-local-diagonal} hold.
\end{proposition}

\begin{proof}
Write $H_{ij}=B_4''(\chi)[e_i,e_j]$ for $i,j\ne0$. By
\eqref{eq:seed-BO-hessian}, $|H_{ij}|\le C_R/\max(|i|,|j|)$,
including the term with $j=-i$. Set $g=G_\chi$ and $h=G_\chi^{-1}$.
For the two projected columns use $n/\max(|i|,|j|)\le n/|i|\le
1+|i-n|$ to obtain
\[
 n\sum_{i,j\ne0}|H_{ij}g_{i-n}h_{j+n}|
 \le C_R\|g\|_{\mathcal A_1}\|h\|_{\mathcal A_0}.
\]
The bounds for $B_4'$ and $B_4''$ control terms containing a column
error or $D^2\chi[e_n,e_{-n}]$. Each is $O(n^{-1})$ before normalization.
By \eqref{eq:seed-BO-hessian}, the quadratic forms
$v\mapsto\max(|i|,|j|)B_4''(v)[e_i,e_j]$ are uniformly bounded on the
target ball. Polarization gives a Lipschitz bound independent of
$i,j$, so the estimates hold for weighted label differences. Holomorphy
and the derivative bounds follow as in Proposition~\ref{prop:history-local-diagonal}.
\end{proof}

\paragraph*{The momentum constraint.}
For restriction to the physical momentum graph, see Lemma~\ref{lem:ph-physical-reduced}.

\begin{proposition}[The diagonal remainder at fixed $\alpha$]
\label{prop:history-mass-residual}
Let $j$ list the preceding tangential sites, $y$ the centered tangential
actions and $\alpha$ the central parameter, independent of the phase variables. Put
\[
 \mathcal Q=\alpha-j\cdot y-\sum_{n\in\mathcal N}w_nw_{-n}.
\]
Suppose $Q$ has limiting diagonal $a_Q$ and $b$ is holomorphic in
the finite variables and $\alpha$, independently of the remaining normals.
Then $d_n(Q+\mathcal Q b)=d_n(Q)$ for every $n\in\mathcal N$.
Once the pair at $t$ is treated as finite, $b$ may depend on that pair
and the identity holds for $n\in\mathcal N\setminus\{t\}$. Wherever
$d_n(Q)$ is differentiable, the identity can be differentiated in the
selected variables at fixed $\alpha$, or in $\alpha$ at fixed phase variables.
\end{proposition}

\begin{proof}
At fixed $\alpha$ the mixed Hessian of $\mathcal Q b$ at remaining
indices $n,m$ is $-b\delta_{nm}$. Both $Q''[e_{-n},e_n]$ and its limit
thus shift by $-b$, which cancels in $d_n$. When $t$ is selected,
$-w_tw_{-t}$ is a finite-variable term in $\mathcal Q$ and the same
calculation applies for $n\ne t$.
\end{proof}

After composition $b$ may depend on the remaining normals.
The example before Lemma~\ref{lem:ph-transported-quotient} shows
how this dependence can prevent cancellation off the momentum graph.


\clearpage
\part{Homological equations and finite preparation}
\section{Homological equations and measure estimates}
\label{sec:csinv}

Section~\ref{sec:local-hamiltonians} decomposes the mixed Hessian
of the local Hamiltonian into a Toeplitz part and a remainder.
For a mixed term \(w_{-n}w_m\) with \(n,m>0\) and \(n\ne m\),
the inverse of the homological operator must compensate for the
factor \(n\) in \(\dot w_n=in\,\partial_{w_{-n}}F\).
After the polar substitution \eqref{eq:prep-polar}, replacing
\(L_{nm}^{-1}\) in \eqref{eq:csinv-coeff-sign} by its leading multiplier
\(1/(n^2-m^2)\) gives
\[
 -\frac{n}{n^2-m^2}=-\frac{1}{2(n-m)}-\frac{1}{2(n+m)}.
\]
The first term depends only on \(n-m\). Applied to the angular
truncation of the symbol, it gives the principal Toeplitz part of
the generating field.
Proposition~\ref{prop:csinv-critical} estimates the remainder and
Proposition~\ref{prop:csinv-closure} controls the flow and the change
in the normal diagonal. Subsection~\ref{subsec:csinv-measure} uses
\eqref{eq:csinv-momentum} to estimate the measure excluded by the
nonresonance conditions.

\subsection{Bracket, momentum, and scalar gauge}
\label{subsec:csinv-gauge}

Let $j$ list the $d$ old tangential sites in $S$
and let $(\theta,y)$ be the corresponding angle--action variables.
For the selected site $t\notin S$, put $\mathcal N=\N\setminus(S\cup\{t\})$.
With $\alpha$ fixed, the Poisson bracket is
\[
 \{F,G\}=F_\theta\cdot G_y-F_y\cdot G_\theta
 +i\sum_{n\in\{t\}\cup\mathcal N}n
 \bigl(F_{w_n}G_{w_{-n}}-F_{w_{-n}}G_{w_n}\bigr).
\]
Thus $X_G F=\{F,G\}$, $\dot\theta=G_y$, and
$\{w_n,w_{-n}\}=in$. Write $u=w_t$ and $v=w_{-t}$. The factor
$u^pv^q$ has charge $\ell=p-q$ at $t$ and contributes $\ell t$
to the momentum. We take $\omega$ independent of $\theta$ and allow
$\nu_t$ and $\Omega_n$ to depend on $\theta$. With
\[
 N=\omega\cdot y+\frac{\nu_t}{t}uv
       +\sum_{n\in\mathcal N}\frac{\Omega_n}{n}w_nw_{-n},
 \qquad
 M=j\cdot y+uv+\sum_{n\in\mathcal N}w_nw_{-n},
\]
we compute the bracket first on finitely supported normal data. The monomial
\[
 F=e^{ik\cdot\theta}u^pv^q\prod_{a=1}^{q_0}w_{\sigma_a n_a},
 \qquad n_a\in\mathcal N,\quad \sigma_a\in\{-1,1\},
\]
has momentum zero precisely when
\begin{equation}\label{eq:csinv-momentum}
 j\cdot k+\ell t+\sum_a\sigma_a n_a=0.
\end{equation}
Write $\mathcal C_c(j)=\{k\in\mathbb Z^d:j\cdot k=c\}$. The allowed
indices lie in $\mathcal C_c(j)$ with $c=-\ell t-\sum_a\sigma_a n_a$.
Every nonempty $\mathcal C_c(j)$ is a coset of $\mathcal C_0(j)$.
An angular coefficient has spatial charge $c$ if its Fourier support lies
in $\mathcal C_c(j)$. Zero spatial charge restricts the support
to $j\cdot k=0$. Zero angular mean removes the mode $k=0$.
If the frequencies are angle independent, $\{N,F\}=-iD_k F$, where
\begin{equation}\label{eq:csinv-D}
 D_k=k\cdot\omega+\ell\nu_t+\sum_a\sigma_a\Omega_{n_a}.
\end{equation}
For the mixed monomial \(Q=u^pv^qw_{-n}w_m\), the signs of
the two remaining normal factors are \(-1\) and \(+1\), respectively.
If \(h(\theta)Q\) has momentum zero, the Fourier indices of \(h\)
satisfy \(j\cdot k+\ell t=n-m\). For angle-dependent normal frequencies,
\[
 \{N,hQ\}=i(\mathcal L_{nm,\ell}h)Q,\qquad
 \mathcal L_{nm,\ell}
 =i\omega\cdot\partial_\theta+\Omega_n-\Omega_m-\ell\nu_t.
\]
A generator depending on \(y\) also contributes \(N_\theta\cdot F_y\)
to the bracket, as computed after \eqref{eq:prep-homological}.

Assume that the oscillatory parts of the frequencies have bounded
analytic primitives \(\beta_n,\beta_t\) on the angular strip, real
on real angles, with zero angular mean and zero spatial charge.
Bars denote angular means. Thus
\[
 \Omega_n=\overline\Omega_n+\omega\cdot\partial_\theta\beta_n,
 \qquad
 \nu_t=\overline\nu_t+\omega\cdot\partial_\theta\beta_t.
\]
To remove the angular dependence from the mixed equation, put
\[
 \Lambda=\overline\Omega_n-\overline\Omega_m-\ell\overline\nu_t,
 \quad \beta=\beta_n-\beta_m-\ell\beta_t,
 \quad U=e^{i\beta}.
\]
Applying \(\mathcal L_{nm,\ell}\) to \(Uh\) and using
\(i\omega\cdot\partial_\theta U=-(\omega\cdot\partial_\theta\beta)U\)
gives the operator identity
\begin{equation}\label{eq:csinv-gauge}
 \mathcal L_{nm,\ell}U
       =U(i\omega\cdot\partial_\theta+\Lambda).
\end{equation}
Write $D_k^{\rm av}=k\cdot\omega+\ell\bar\nu_t+
\sum_a\sigma_a\bar\Omega_{n_a}$ for \eqref{eq:csinv-D} evaluated
at the angular means. For \(Q\) the multiplier on mode \(k\) after
conjugation is \(\Lambda-k\cdot\omega=-D_k^{\rm av}\).

\begin{lemma}[Scalar inverse with a large-gap expansion]
\label{lem:csinv-scalar}
Fix an angular strip of width $s$ and a real parameter set $P$ with metric
$d_P$. Write $\langle k\rangle=1+|k|_1$. For an angular coefficient use the Wiener norm
$\|a\|_s=\sum_k e^{s|k|_1}|\widehat a(k)|$ and set
$\|a\|_s^\kappa=\sup_P\|a\|_s+
\kappa\operatorname{Lip}_{d_P}(a;\|\cdot\|_s)$, with fixed $\kappa>0$.
Assume that the source $p$ satisfies
$\|p\|_s^\kappa<\infty$ and has Fourier support in a fixed coset
$\mathcal C_c(j)$ throughout $P$. Let
\[
 L=i\omega\cdot\partial_\theta+\lambda+\mu(\theta),
 \qquad \lambda=\lambda_0+\widetilde\lambda,\qquad
 \mu=\omega\cdot\partial_\theta\beta,
\]
where $\omega,\lambda$ are real on the parameter set and
$\lambda_0$ is parameter independent. Assume fixed bounds for
$\sup|\omega|_\infty$, $\operatorname{Lip}_{d_P}\omega$,
$\sup|\widetilde\lambda|$, $\operatorname{Lip}_{d_P}\widetilde\lambda$,
$\|\mu\|_s^\kappa$, and $\|\beta\|_s^\kappa$, independent of
$\lambda_0$. Choose $\beta$ real on real angles and of zero angular mean. Both
$\mu$ and $\beta$ have zero spatial charge.

Multiplication by $e^{\pm i\beta}$ preserves the coset but can enlarge
the Fourier support. For a fixed exponent $\tau$ and $0<\gamma\le1$, suppose
\[
 |\lambda-k\cdot\omega|\ge\gamma\langle k\rangle^{-\tau}
\]
for every \(k\in\mathcal C_c(j)\), even when \(\widehat p(k)=0\),
subject to the following exception.

If \(\lambda\equiv0\) on \(P\) and \(c=0\), omit \(k=0\).
In this case the kernel on \(\mathcal C_0(j)\) at each parameter
is spanned by \(e^{i\beta}\). The equation
\(Lf=p\) is solvable precisely when
\(\langle e^{-i\beta}p\rangle_\theta=0\), and the condition
\(\langle e^{-i\beta}f\rangle_\theta=0\) selects a unique solution.

Write \(L^{-1}p\) for the unique solution on the prescribed coset,
using the normalized solution for compatible \(p\) in the exceptional
case. In both cases, for \(0<\delta<s/3\),
\(\|L^{-1}p\|_{s-\delta}^\kappa\le T_\delta\|p\|_s^\kappa\).
If $\lambda_*:=\inf_P|\lambda|\ge1$, then
\begin{align}
 \|L^{-1}p\|_{s-\delta}^\kappa
   &\le\frac{T_\delta}{1+\lambda_*}\|p\|_s^\kappa,
                                      \label{eq:csinv-decay}\\
 \|L^{-1}p-\lambda^{-1}p\|_{s-2\delta}^\kappa
   &\le\frac{T_\delta'}{\lambda_*^2}\|p\|_s^\kappa.
 \label{eq:csinv-expansion}
\end{align}
For fixed $\tau,\kappa$, the constants $T_\delta,T_\delta'$ are bounded
by $Ce^{C\|\beta\|_s^\kappa}$ times a polynomial in $1+\delta^{-1}$,
$\gamma^{-1}$ and the stated bounds on $\omega,\widetilde\lambda,\mu$.
They are independent of $\lambda_0$ and $c$.
The bounds for the reciprocal divisor and its weighted Lipschitz
seminorm contain the factors \(\gamma^{-1}\) and \(\kappa\gamma^{-2}\),
respectively. No relation between \(\kappa\) and \(\gamma\) is required.
\end{lemma}

\begin{proof}
By \eqref{eq:csinv-gauge},
$L^{-1}=e^{i\beta}(i\omega\cdot\partial_\theta+\lambda)^{-1}e^{-i\beta}$.
The gauges shift indices only by elements of $\mathcal C_0(j)$.
In the exceptional case we invert on zero-mean functions after conjugation.
For the modes on which we invert, write
$r_k=(\lambda-k\cdot\omega)^{-1}$ and
$L_\lambda=\operatorname{Lip}_{d_P}\widetilde\lambda$,
$L_\omega=\operatorname{Lip}_{d_P}\omega$. The nonresonance condition
gives
\[
 |r_k|\le\gamma^{-1}\langle k\rangle^\tau,\qquad
 \operatorname{Lip}_{d_P}r_k
 \le\gamma^{-2}\langle k\rangle^{2\tau}
                      (L_\lambda+|k|_1L_\omega).
\]
The second bound follows by taking differences of reciprocals
at any two points of $P$. Narrowing the strip absorbs the powers
of $\langle k\rangle$.
Multiplication by the two gauges contributes at most a factor
$Ce^{C\|\beta\|_s^\kappa}$, including parameter differences.
This proves the basic inverse estimate directly on $P$.

Suppose \(\lambda_*\ge1\) and put \(W=\max(1,\sup_P|\omega|_\infty)\).
For \(|k|_1\le\lambda_*/(2W)\), the divisor has magnitude at least
\(\lambda_*/2\) throughout \(P\). Hence
\[
 |r_k|\le\frac{2}{\lambda_*},\qquad
 \kappa\operatorname{Lip}_{d_P}r_k
 \le\frac{4\kappa}{\lambda_*^2}(L_\lambda+|k|_1 L_\omega).
\]
Both bounds are \(O(\lambda_*^{-1})\) in this range. On the remaining
modes,
\[
 e^{-\delta|k|_1}\le
 e^{-\delta\lambda_*/(4W)}e^{-\delta|k|_1/2}.
\]
The first factor is bounded by \(4W/(\delta\lambda_*)\), and the
second absorbs the powers of $\langle k\rangle$ in the bounds for
$r_k$ and its parameter differences on the entire coset. Multiplying by the two gauges
gives \eqref{eq:csinv-decay}, since \(1+\lambda_*\le2\lambda_*\).

For the expansion use the exact identity
\[
 L^{-1}p-\lambda^{-1}p
 =-\lambda^{-1}L^{-1}(i\omega\cdot\partial_\theta+\mu)p,
 \qquad
 \|\lambda^{-1}\|^\kappa
 \le\lambda_*^{-1}+\kappa L_\lambda\lambda_*^{-2}.
\]
The factor $\lambda^{-1}$ supplies one inverse power of $\lambda_*$.
For the second, bound $(i\omega\cdot\partial_\theta+\mu)p$ at width
$s-\delta$ by Cauchy's estimate and apply \eqref{eq:csinv-decay} there
with loss $\delta/2$, which is admissible since $\delta/2<(s-\delta)/3$.
Restricting from width $s-3\delta/2$ to $s-2\delta$ gives
\eqref{eq:csinv-expansion}, including its parameter differences,
with constants independent of $\lambda_0$.
\end{proof}

\begin{lemma}[Nonresonance conditions for the coefficient equations]
\label{lem:csinv-signed-family}
In Cartesian coordinates \(k,j,\omega\) refer to the old angles
and \(\ell=p-q\) is the charge at \(t\). After the polar substitution
\eqref{eq:prep-polar}, \(k=(k_{\rm old},\ell)\), \(j=(j_{\rm old},t)\)
and \(\omega\) is the current frequency vector for all angles.
In each case assume the bounds of Lemma~\ref{lem:csinv-scalar}
on \(\omega\) and write
\[
 \Omega_n=n^2+g_n(\theta),\qquad
 g_n-\bar g_n=\omega\cdot\partial_\theta\beta_n,\qquad
 \langle\beta_n\rangle_\theta=0.
\]
Here \(g_n,\beta_n\) are real on real angles, have zero spatial charge,
and have uniformly bounded \(\|\cdot\|_s^\kappa\) norms.

In the divisor test, cancel opposite signs at the same index.
A repeated index with the same sign counts twice.
Let \(q_0\le2\) count the remaining normal factors.
For \(w_nw_{-n}\) the test reduces to the scalar one, with divisor
\(k\cdot\omega+\ell\bar\nu_t\) in Cartesian coordinates and
\(k\cdot\omega\) after the polar substitution. Both normal forms
retain the full coefficient of \(w_nw_{-n}\).

\emph{In Cartesian coordinates.}
Assign weight two to \(y,\alpha\) and one to \(u,v,w\).
At each total weight from three to six, \(\mathcal J_{\rm rem}\) keeps
the terms of weight at most two in \((y,w)\), treating \(u,v,\alpha\)
as coefficients (see \eqref{eq:prep-grading}--\eqref{eq:prep-jet-range}).
For example, \(\alpha w_n\) and \(y_iw_n\) both have total weight three.
Their weights in \((y,w)\) are one and three, so
\(\mathcal J_{\rm rem}\) keeps only the first.
On the range of \(\mathcal J_{\rm rem}\), the projection \(\mathcal P\)
retains the full normal diagonal and the angular means of scalar and \(y\)-linear
terms with \(\ell=0\).

For each coefficient to be eliminated through total weight six
(\(|\ell|\le6,\ q_0\le2\)), assume that every \(k\) in its momentum
coset satisfies
\[
 \left|k\cdot\omega+\ell\bar\nu_t+
           \sum_{a=1}^{q_0}\sigma_a\bar\Omega_{n_a}\right|
 \ge\gamma(\ell)\langle k\rangle^{-\tau_0}
 \quad\text{when}\quad
 j\cdot k+\ell t+\sum_{a=1}^{q_0}\sigma_a n_a=0.
\]
For scalar and \(y\)-linear terms with \(\ell=0\), omit \(k=0\),
subtract the source mean and take the zero-mean solution.
Use \(\gamma(0)=\gamma_{\rm old}\) and \(\gamma(\ell)=\gamma_t\)
for \(0<|\ell|\le6\), both in \((0,1]\).
The coefficient equations involve only the remaining normal sites
\(\mathcal N\). For \(\ell=0\) the inherited test of
Corollary~\ref{cor:csinv-inherited-cut} also includes \(t\).
Assume that \(\nu_t-t^2\) and a primitive \(\beta_t\), both real
on real angles, satisfy the same analytic and parameter bounds, with
\(\nu_t-\bar\nu_t=\omega\cdot\partial_\theta\beta_t\) and
\(\beta_t\) of zero angular mean and zero spatial charge.
The scalar inverse applies on each shifted coset.

\emph{After the polar substitution.}
Omit \(k=0\) precisely when \(q_0=0\).
For \(0<\gamma\le1\) require
\begin{equation}\label{eq:csinv-signed-family}
 \left|k\cdot\omega+\sum_{a=1}^{q_0}
                    \sigma_a(n_a^2+\bar g_{n_a})\right|
 \ge\gamma\langle k\rangle^{-\tau},
 \qquad j\cdot k+\sum_{a=1}^{q_0}\sigma_a n_a=0,
\end{equation}
for all remaining compatible \(k\). Lemma~\ref{lem:csinv-scalar}
solves the remaining linear and quadratic normal equations.
Scalar and \(y\)-linear sources of zero spatial charge and zero angular
mean admit solutions of zero angular mean.

In both coordinate systems Lemma~\ref{lem:csinv-scalar} gives the
weighted Wiener bounds for the solution of each coefficient equation
at \(s-\delta\) and, for \(\lambda_*\ge1\), the expansion at
\(s-2\delta\), where \(0<\delta<s/3\).
\end{lemma}

\begin{proof}
In Cartesian coordinates the signed coefficient operator is
$L=i\omega\cdot\partial_\theta-\ell\nu_t-\sum_a\sigma_a\Omega_{n_a}$,
with $\beta=-\ell\beta_t-\sum_a\sigma_a\beta_{n_a}$ and
$\lambda_0=-\ell t^2-\sum_a\sigma_a n_a^2$ in Lemma~\ref{lem:csinv-scalar}.
After the polar substitution $\ell$ enters the angular index and
the separate terms in $\ell$ drop out of $L,\beta,\lambda_0$.
The gauges $e^{\pm i\beta}$ preserve the coset. With
$B=\sup_n\|\beta_n\|_s^\kappa$, their norms are at most
$\exp(q_0B+|\ell|\,\|\beta_t\|_s^\kappa)$ in Cartesian coordinates
and $e^{q_0B}$ after the polar substitution. The divisor is
$-D_k^{\rm av}$, so the respective bounds give the required inverses
by Lemma~\ref{lem:csinv-scalar}.

For scalar and \(y\)-linear terms, \(iLF=-P\) reduces to
\(\omega\cdot\partial_\theta F=P\) after the polar substitution
or when \(\ell=0\) in Cartesian coordinates. For zero-mean \(P\),
\(\widehat F(0)=0\) and \(\widehat F(k)=\widehat P(k)/(i\,k\cdot\omega)\)
for \(0\ne k\in\mathcal C_0(j)\) give the normalized solution.

In the rotated Cartesian Hamiltonian \(N_2\) of \eqref{eq:prep-baseline},
\(\nu_t\) is independent of \(\theta\), so we may take \(\beta_t=0\).
For scalar and \(y\)-linear terms with \(\ell\ne0\) this gives
\(\widehat F(k)=\widehat P(k)/[i(k\cdot\omega+\ell\nu_t)]\)
on \(j\cdot k=-\ell t\). The term \((N_2)_\theta\cdot F_y\)
then contributes only to the remaining normal diagonal.
\end{proof}

In the enlarged coordinates the \(y\)-linear generator induces an angle
map \(\Theta\) whose cotangent lift replaces \(g_n\) by \(g_n\circ\Theta\)
(see Table~\ref{tab:split-step}).

\subsection{The off-diagonal quadratic homological equation}

Consider mixed terms \(w_{-n}w_m\) with \(n\ne m\).
Liu--Yuan \cite[\S2.1, (2.6)--(2.7)]{LY} treat an angle-dependent
equation for two normal modes. For the Hamiltonian derivative wave equation,
Berti--Biasco--Procesi \cite[Proposition~5.1]{BBP} show that their
truncated homological equation preserves the quasi-T\"oplitz class.
Here we isolate the Toeplitz part of the normal field and estimate
the remainder.

Let \(j\) list the finite tangential set \(\mathcal F\subset\mathbb N\)
in the order of the angles. After \eqref{eq:prep-polar},
\(\mathcal F=S\cup\{t\}\) and \(k\) includes the new component \(\ell\).
On \(\mathcal N=\mathbb N\setminus\mathcal F\) let
\(D=\operatorname{diag}(n)\) be the restriction of \(D_+\)
in \eqref{eq:seed-ideal}. For each entry take the weighted Wiener norm
\(\|\cdot\|=\|\cdot\|_s^\kappa\) of Lemma~\ref{lem:csinv-scalar},
including parameter differences. For \(\rho\ge0\) put
\[
 |A|_\rho=\max\left\{
 \sup_m\sum_n e^{\rho|n-m|}\|A_{nm}\|,
 \sup_n\sum_m e^{\rho|n-m|}\|A_{nm}\|\right\},
\]
\[
 |A|_\rho^\sharp=\max_{r=-1,0,1}|D^rAD^{-r}|_\rho,
 \qquad |R|_{\mathcal I_\rho}=|DR|_\rho+|RD|_\rho.
\]
By the Schur test, \(|A|_\rho^\sharp\) bounds the operator norms
of \(A\) on \(h^0\) and \(h^1\).
The ideal norm \(|\cdot|_{\mathcal I_\rho}\) controls the weighted
row and column sums after multiplication by either normal index.
For \(a(\theta,x)=\sum_{d\in\mathbb Z}a_d(\theta)e^{idx}\) put
$|a|_{\rho,1}=\sum_d e^{\rho|d|}(1+|d|)\|a_d\|$.
Let \(T_a\) be the compression of the Laurent matrix
\((a_{n-m})_{n,m\in\mathbb Z}\) to \(\mathcal N\).
We write
$Q_A=\sum_{n,m\in\mathcal N}w_{-n}A_{nm}(\theta)w_m$.
The projection \(\Pi_K\) acts only on the angles, retaining Fourier
indices \(|k|_1\le K\). The star denotes the Hermitian
transpose on real angles and parameters.

\begin{proposition}[Toeplitz decomposition of the generating vector field]
\label{prop:csinv-critical}
Suppose
\[
 N=\omega\cdot y+\sum_{n\in\mathcal N}
          \left(n+\frac{g_n(\theta)}n\right)w_nw_{-n},
 \qquad A=T_a+R_A=A^*,\quad A_{nn}=a_0=0,
\]
and let \(\epsilon,S\ge0\) bound the size of the source and the
ideal norm of its remainder, respectively, so that
\[
 |A|_\rho^\sharp+|a|_{\rho,1}\le\epsilon,
 \qquad |R_A|_{\mathcal I_\rho}\le S.
\]
Assume that the angular Fourier supports of \(A_{nm}\) and \(a_d\)
lie in \(\mathcal C_{n-m}(j)\) and \(\mathcal C_d(j)\), respectively.
Let \(g_n,\beta_n\) be analytic, real on real angles and of zero
spatial charge, with
\[
 g_n-\bar g_n=\omega\cdot\partial_\theta\beta_n,\qquad
 \langle\beta_n\rangle_\theta=0,\qquad
 \sup_n(\|g_n\|_s^\kappa+\|\beta_n\|_s^\kappa)<\infty.
\]
Put \(G=\sup_n\|g_n\|_s^\kappa\). Assume the bounds of
Lemma~\ref{lem:csinv-scalar} on the real vector \(\omega\).
Fix \(0<\gamma\le1\). For each \(n\ne m\) in \(\mathcal N\), assume that every
\(k\in\mathcal C_{n-m}(j)\), including those with \(|k|_1>K\), satisfies
\begin{equation}\label{eq:csinv-full-cut}
 |n^2-m^2+\overline g_n-\overline g_m-k\cdot\omega|
 \ge\gamma\langle k\rangle^{-\tau},
 \qquad j\cdot k=n-m,\quad n\ne m.
\end{equation}
For \(R=\Pi_K Q_A\), the equation \(\{N,F\}=-R\) has a unique solution
among real quadratic Hamiltonians \(F=Q_B\) with \(B_{nn}=0\) and
the prescribed momentum support.
The bracket identity holds on finitely supported normal data and extends
as a quadratic-form identity to $h^{1/2}$.
For $0<\delta<s/3$, evaluate the output norms at angular width
$s-2\delta$ and spatial weight $\rho$. The normal field matrix $V=iDB$
satisfies
\begin{align}
 |V|_\rho^\sharp&\le T\epsilon=:q,\notag\\
 V=T_b+E,\qquad b_d&=-\frac{(\Pi_Ka)_d}{2d}\quad(d\ne0),
 \qquad b_0=0,\qquad T_b^*=-T_b,\label{eq:csinv-V}\\
 |b|_{\rho,1}&\le C\epsilon,\qquad
 |E|_{\mathcal I_\rho}\le \tfrac12 S+T\epsilon,\qquad
 |B|_{\mathcal I_\rho}\le Cq.\notag
\end{align}
For fixed scalar inverse bounds from Lemma~\ref{lem:csinv-scalar},
\(T\) is independent of \(K,j,S\) and has at most polynomial
additional dependence on \(1+G\).
\end{proposition}

\begin{proof}
Set $B_{nn}=0$ and $p_{nm}=(\Pi_KA)_{nm}$. For $d=n-m\ne0$ put
\[
 L_{nm}=i\omega\cdot\partial_\theta+\Lambda_{nm}+\mu_{nm},
 \quad \Lambda_{nm}=n^2-m^2+\overline g_n-\overline g_m,
 \quad \mu_{nm}=g_n-g_m-\overline g_n+\overline g_m.
\]
The coefficient equation is $iL_{nm}B_{nm}=-p_{nm}$, so
\begin{equation}\label{eq:csinv-coeff-sign}
 B_{nm}=iL_{nm}^{-1}p_{nm},
 \qquad V_{nm}=-nL_{nm}^{-1}p_{nm}.
\end{equation}
If \(p_{nm}\ne0\), some \(k\) satisfies \(j\cdot k=n-m\) and
\(|k|_1\le K\). Hence \(|n-m|\le |j|_\infty K\).
The gauge \(e^{i(\beta_n-\beta_m)}\) can introduce higher angular
modes, all in the same coset. Outside this band of normal indices
the source vanishes, so the solution vanishes by uniqueness.

Write \(h=n+m\), \(\Delta=\bar g_n-\bar g_m\) and
\(\Lambda=dh+\Delta\). We first prove the entrywise estimate
\[
 \left\|V_{nm}+\frac{p_{nm}}{2d}\right\|_{s-2\delta}^\kappa
       \le \frac{T}{h}\|p_{nm}\|_s^\kappa,\qquad d\ne0.
\]
If \(h|d|\ge4(1+G)\), then \(\inf|\Lambda|\ge h|d|/2\).
The error in replacing \(n/\Lambda\) by \(1/(2d)\) satisfies
\[
 H_{nm}:=\frac{n}{\Lambda}-\frac1{2d}
       =\frac{d^2-\Delta}{2d\Lambda},\qquad
 h\sup|H_{nm}|\le 1+\frac{2G}{d^2}.
\]
At two parameters \(\eta,\eta'\), the difference of \(H_{nm}\) equals
\(n(\Delta(\eta')-\Delta(\eta))/(\Lambda(\eta)\Lambda(\eta'))\).
Since \(\kappa\operatorname{Lip}\Delta\le2G\) and \(n\le h\),
\(h\kappa\operatorname{Lip} H_{nm}\le8G/d^2\).
By \eqref{eq:csinv-coeff-sign},
\[
 V_{nm}+\frac{p_{nm}}{2d}
 =-H_{nm}p_{nm}
   -n\bigl(L_{nm}^{-1}p_{nm}-p_{nm}/\Lambda\bigr).
\]
Estimate \eqref{eq:csinv-expansion} controls the second term since
\(hn/(\inf|\Lambda|)^2\le4/d^2\). This proves the entrywise bound
for large gaps. If \(h|d|<4(1+G)\), then \(n\le h<4(1+G)\).
The basic inverse estimate of Lemma~\ref{lem:csinv-scalar} bounds
\(h\|V_{nm}\|_{s-2\delta}^\kappa\) by
\(hnT_\delta\|p_{nm}\|_s^\kappa\). Since \(h/(2|d|)\) is also
bounded in terms of \(G\), the same entrywise estimate follows.

In particular \(\|V_{nm}\|_{s-2\delta}^\kappa\le
T\|p_{nm}\|_s^\kappa\) after increasing \(T\). Multiplying by
\((n/m)^r\) for \(r=-1,0,1\) and summing the weighted rows and
columns gives \(|V|_\rho^\sharp\le T\epsilon\).
For the symbol in \eqref{eq:csinv-V},
\(|b|_{\rho,1}\le |a|_{\rho,1}/2\). The off-diagonal entries of
\(E=V-T_b\) are
\[
 E_{nm}=\left(V_{nm}+\frac{p_{nm}}{2d}\right)
          -\frac{(\Pi_KR_A)_{nm}}{2d}.
\]
Since \(n,m\le h\) and \(\Pi_K\) is contractive, the first term has
\(\mathcal I_\rho\) norm at most \(T\epsilon\) after increasing \(T\)
for the two weights. The second has norm at most \(S/2\) since \(|d|\ge1\).
The diagonal entries vanish. Finally \(DB=-iV\) and
\(BD=-iD^{-1}VD\) give \(|B|_{\mathcal I_\rho}\le 2q\).

On real angles \(p_{mn}=\overline{p_{nm}}\) and
\(L_{mn}\overline u=-\overline{L_{nm}u}\). Scalar uniqueness in
\eqref{eq:csinv-coeff-sign} therefore gives \(B_{mn}=\overline{B_{nm}}\).

For fixed \(d\), both \(m\) and \(m+d\) belong to \(\mathcal N\)
for all sufficiently large \(m\), since \(\mathcal F\) is finite. The bound
\(\|(R_A)_{m+d,m}\|\le Se^{-\rho|d|}/m\) gives
\((R_A)_{m+d,m}\to0\) as \(m\to\infty\). Thus \(A=A^*\) implies
\(a_{-d}=\overline{a_d}\), and the symmetric cutoff gives
\(b_{-d}=-\overline{b_d}\), so \(T_b^*=-T_b\).

The bound on \(|V|_\rho^\sharp\) controls \(V\) and its conjugate block on \(h^0\)
and \(h^1\), hence on \(h^{1/2}\) by interpolation. The normal part
of the bracket is therefore a continuous quadratic form on the
dispersion form domain \(h^{1/2}\). For the angular part, the basic
estimate of Lemma~\ref{lem:csinv-scalar} applied to
\eqref{eq:csinv-coeff-sign} gives a Schur
bound for \(B\) at width \(s-\delta\). Cauchy's estimate at
\(s-2\delta\) gives a Schur bound for
\(\omega\cdot\partial_\theta B\) as well. The bracket identity on
finitely supported normal data now extends to \(h^{1/2}\) by density.
\end{proof}

\subsection{Compressed Toeplitz products and the quadratic flow}

Matrices of finite \(|\cdot|_\rho^\sharp\) norm form a Banach algebra
under matrix multiplication, with \(\mathcal I_\rho\) as a two-sided
ideal. Indeed,
\[
 |AR|_{\mathcal I_\rho}\le
 |DAD^{-1}|_\rho |DR|_\rho+|A|_\rho |RD|_\rho
 \le |A|_\rho^\sharp |R|_{\mathcal I_\rho},
\]
and similarly for \(RA\) using \(D^{-1}AD\).
Since \(\max(n/m,m/n)\le1+|n-m|\), summing the weighted rows and
columns gives \(|T_f|_\rho^\sharp\le |f|_{\rho,1}\).
For products of compressed Toeplitz matrices we have
\begin{equation}\label{eq:csinv-toeplitz-product}
 |T_fT_h-T_{fh}|_{\mathcal I_\rho}
       \le C_{\mathcal F}|f|_{\rho,1}|h|_{\rho,1},
 \qquad C_{\mathcal F}\le C(1+\max(\mathcal F\cup\{0\})).
\end{equation}
Consequently, for scalar symbols,
\begin{equation}\label{eq:csinv-holes}
 |[T_a,T_b]|_{\mathcal I_\rho}
       \le C_{\mathcal F}|a|_{\rho,1}|b|_{\rho,1},
\end{equation}
after increasing \(C_{\mathcal F}\) if necessary.

To prove \eqref{eq:csinv-toeplitz-product}, compare the compressed
product with the full Laurent convolution.
\[
 (T_fT_h-T_{fh})_{nm}
   =-\sum_{r\in\mathbb Z\setminus\mathcal N}
                     f_{n-r}h_{r-m},\qquad n,m\in\mathcal N.
\]
For \(r\le0\), \(n\le|n-r|\) and \(m\le|r-m|\). For an omitted
tangential index \(r\in\mathcal F\), use
$n\le\max\mathcal F+|n-r|$ and
$m\le\max\mathcal F+|r-m|$.
Using
\(e^{\rho|n-m|}\le e^{\rho|n-r|}e^{\rho|r-m|}\),
we can now extend the sum of absolute values to all \(r\in\mathbb Z\).
The first Fourier moments bound the resulting convolution in both
Schur sums, with a single factor \(1+\max(\mathcal F\cup\{0\})\)
for either index. This proves \eqref{eq:csinv-toeplitz-product},
including parameter differences.
Since \(ab=ba\), applying \eqref{eq:csinv-toeplitz-product} to both
differences in \([T_a,T_b]=(T_aT_b-T_{ab})-(T_bT_a-T_{ba})\) gives
\eqref{eq:csinv-holes}.

In Proposition~\ref{prop:csinv-closure}, \(|V|_\rho^\sharp\) controls
the normal flow and \(|V-T_b|_{\mathcal I_\rho}\) controls the
contribution of the field remainder to the diagonal increment.

\begin{proposition}[Estimates for one quadratic transformation]
\label{prop:csinv-closure}
Under the hypotheses of Proposition~\ref{prop:csinv-critical}, take an
unweighted $\ell^2$ normal ball of radius $r$ and input angular width
\(s\). Fix \(0<\delta<s\) and put \(\delta_{\rm C}=\delta/3\).
Set \(q=T^{\rm quad}_{\delta_{\rm C}}\epsilon\) using the constant
\(T\ge1\) of Proposition~\ref{prop:csinv-critical} with loss
\(\delta_{\rm C}\). This gives \(F\) at width \(s-2\delta_{\rm C}\),
leaving \(\delta_{\rm C}\) for angular differentiation.
Assume \(q\le1\) and reserve normal and action margins
of at least \(Cqr\) and \(Cqr^2/\delta_{\rm C}\), respectively.
For \(0\le\tau\le1\), \(\Phi_F^\tau\) is defined on the smaller
domain. In signed indices its positive and negative normal blocks
differ from the compressed Toeplitz matrices with symbols \(e^{\tau b}\)
and \(e^{-\tau b}\), respectively, by remainders of \(\mathcal I_\rho\)
norm at most \(Ce^{Cq}(S+q)\). For normal data in the dispersion form domain
$h^{1/2}$, the transformed Hamiltonian satisfies
$(N+Q_A)\circ\Phi_F=N^++Q_{A^+}$, where $N^+$ replaces $g_n$ by
$g_n^+$ and $A^+_{nn}=0$ at every angle. The difference
$(N+Q_A)\circ\Phi_F-N$ extends to the smaller $\ell^2$ normal ball
as the bounded quadratic form $(N^+-N)+Q_{A^+}$.
On a strip of width $0<s'\le s-\delta$ set $h=e^{-K\delta}$,
$a^+=(I-\Pi_K)a$,
$\epsilon^+=|A^+|_\rho^\sharp+|a^+|_{\rho,1}$ and
$S^+=|A^+-T_{a^+}|_{\mathcal I_\rho}$. Then
\begin{align}
 \epsilon^+&\le Ch\epsilon+Ce^{Cq}\epsilon q,\notag\\
 S^+&\le ChS+Ce^{Cq}(\epsilon S+\epsilon q),\label{eq:csinv-recur}\\
 \sup_n\|g_n^+-g_n\|_{s'}^\kappa
       &\le Ce^{Cq}(\epsilon S+\epsilon q).\notag
\end{align}
In the flow remainder bound and in \eqref{eq:csinv-recur}, \(C\) may depend
on \(C_{\mathcal F}\) from \eqref{eq:csinv-toeplitz-product}--\eqref{eq:csinv-holes}.
\end{proposition}

\begin{proof}
\emph{Quadratic bracket.}
On real angles we have
\[
 \{Q_A,Q_B\}=Q_{C_{A,B}},\qquad
 C_{A,B}=i(ADB-BDA)=AV+V^*A.
\]
With $V=T_b+E$ and $T_b^*=-T_b$,
\[
 C_{A,B}=[T_a,T_b]+[R_A,T_b]+AE+E^*A.
\]
Using \(AV+V^*A\) for the first estimate and the commutator expansion
for the second, we obtain
\[
 |C_{A,B}|_\rho^\sharp\le C\epsilon q,\qquad
 |C_{A,B}|_{\mathcal I_\rho}\le C(\epsilon S+\epsilon q).
\]
Indeed, \eqref{eq:csinv-holes} bounds the first commutator, and
\(|b|_{\rho,1}\le C\epsilon\) bounds the second by \(C\epsilon S\).
For \(AE\) and \(E^*A\), the ideal property combines \(|A|_\rho^\sharp\)
with the bound on \(E\) in \eqref{eq:csinv-V}.

\emph{Normal flow and displacements.}
The pure quadratic flow fixes $\theta$, so its positive normal
propagator is $U_\tau=e^{\tau V}$. Put $Z_\tau=U_\tau-T_{e^{\tau b}}$.
Since $T_1=I$ on $\mathcal N$,
\[
 \dot Z_\tau=VZ_\tau+ET_{e^{\tau b}}+
                (T_bT_{e^{\tau b}}-T_{b e^{\tau b}}),\qquad Z_0=0.
\]
For $0\le\tau\le1$ the algebra estimates for the norms
$|\cdot|_{\rho,1}$ and $|\cdot|_\rho^\sharp$ give
$|e^{\tau b}|_{\rho,1},\,|U_\tau|_\rho^\sharp\le e^{Cq}$.
The ideal property and \eqref{eq:csinv-toeplitz-product} bound the
two forcing terms together by $Ce^{Cq}(S+q)$ in $\mathcal I_\rho$.
Duhamel's formula gives the same bound for $Z_\tau$.
In signed indices the conjugate block has principal coefficient
$\overline{b_{-d}}=-b_d$ on real angles, hence profile $e^{-\tau b}$.

For \(0\le q\le1\), \(\|U_\tau-I\|_{\ell^2\to\ell^2}\le e^{Cq}-1\le C' q\),
so the normal displacement is at most $Cqr$. The action equation
$\dot y_i=-Q_{\partial_{\theta_i}B}$ and Cauchy's estimate in the
angle variables applied to $|B|_{\mathcal I_\rho}\le Cq$ give a
displacement of at most
$Cqr^2/\delta_{\rm C}$.

\emph{Transformed Hamiltonian.}
For initial normal data in \(h^1\), the bound on \(|U_\tau|_\rho^\sharp\)
keeps the flow in \(h^1\). When we differentiate
\([N+Q_A-(1-\tau)R]\circ\Phi_F^\tau\), the explicit derivative
of \(-(1-\tau)R\) gives \(R\), which cancels \(\{N,F\}=-R\).
Integration gives
\[
 (N+Q_A)\circ\Phi_F
 =N+Q_A-R+
 \int_0^1\{Q_A-(1-\tau)R,F\}\circ\Phi_F^\tau\,d\tau.
\]
Write $Q_J$ for the integral. The multiplier
$I-(1-\tau)\Pi_K$ in its source is $\tau$ for $|k|_1\le K$
and $1$ on the tail. It preserves the bounds on $A$, its
symbol and its remainder. Each bracket therefore satisfies the two
bounds proved for \(C_{A,B}\). On real angles its pullback
has matrix $U_\tau^* C_\tau U_\tau$, where $C_\tau$ is the bracket
matrix. On the complex strip the left factor is $U_\tau(\bar\theta)^*$.
The bounds on both outer factors in $|\cdot|_\rho^\sharp$ give
\(\lvert U_\tau(\bar\theta)^* C_\tau U_\tau(\theta)\rvert_{\mathcal I_\rho}
\le e^{Cq}\lvert C_\tau\rvert_{\mathcal I_\rho}\), and likewise in
$|\cdot|_\rho^\sharp$.
Thus \(J\in\mathcal I_\rho\). Along each fixed diagonal its entries
tend to zero, so only the Fourier tail contributes to \(a^+\).
Since $A_{nn}=0$,
\[
 g_n^+-g_n=nJ_{nn},\qquad
 A^+=(I-\Pi_K)A+J-\operatorname{diag}J .
\]
Hence \(\sup_n n\|J_{nn}\|\le |J|_{\mathcal I_\rho}\), and
\(A^+-T_{a^+}=(I-\Pi_K)R_A+J-\operatorname{diag}J\).
Deleting the diagonal can only decrease the weighted row and column sums. Passing
from \(s\) to \(s'\) on the untouched tail gains \(e^{-K\delta}\)
before summation, giving \(h\epsilon\) and \(hS\) in
\eqref{eq:csinv-recur}. The bound on $|U_\tau|_\rho^\sharp$ controls its action
on $h^{1/2}$ since $(n/m)^{1/2}\le 1+n/m$. The Hamiltonian identity
therefore extends by density to the form domain. The bounds on $A^+$
and $g_n^+-g_n$ give the asserted extension of the difference to $\ell^2$.
\end{proof}

Matrix products preserve the momentum constraint, so \(J_{nn}\)
has zero spatial charge. If \eqref{eq:csinv-signed-family} holds
with \(q_0=0\) and \(k\ne0\), we can therefore recover zero-mean
primitives of \(g_n^+-\overline{g_n^+}\) on a smaller strip.

Lemma~\ref{lem:prepared-two-scale} gives the bandwidth dependence of
the flow bounds on \(h^p,h^{p-1}\) and bounds the quadratic action
form on \(h^{p-1}\) for \(p>1/2\).

\subsubsection{The full quadratic equation in signed indices}
\label{subsubsec:signed-normal-indices}

\BOProofTarget{signed-normal-indices}\emph{Signed extension of Proposition~\ref{prop:csinv-closure}.}
Under the hypotheses below, the flow remainder bound and the nonlinear
and diagonal estimates in \eqref{eq:csinv-recur} hold also in the presence
of same-sign monomials. There is no separate Cartesian charge at \(t\).
We use the truncated source at width \(s\) for the generator and the
full source at \(0<s'\le s-\delta\) for the Lie integral. We estimate
the Fourier tail from width \(s'+\delta\) or directly at \(s'\).

Retain the full coefficient of each \(w_nw_{-n}\) in \(N\). Write the
remaining real quadratic source as \(\tfrac12 w^{\mathsf T}Hw\), with
\(H^{\mathsf T}=H\). On \(\pm\mathcal N\) set \(A_{\rm s}=\mathsf JH\),
where \(\mathsf J e_i=e_{-i}\). Thus \((A_{\rm s})_{ih}=H_{-i,h}\)
corresponds to \(w_{-i}w_h\). The two diagonal blocks (\(ih>0\))
represent mixed terms and the off-diagonal blocks (\(ih<0\)) represent
same-sign terms. In the latter case \(|i-h|=|i|+|h|\).
Use the weights \(e^{\rho|i-h|}\) and \(D_{ii}=|i|\) in the matrix norms.
Let \(T_a^{\rm s}\) have entries \(a_{i-h}\)
for \(ih>0\) and zero elsewhere.

\emph{Generator.}
At width \(s\), impose the momentum, primitive and nonresonance
conditions of Proposition~\ref{prop:csinv-critical} and
Lemma~\ref{lem:csinv-signed-family}, including repeated same-sign
indices. Assume
\(|\Pi_K A_{\rm s}|_\rho^\sharp+|\Pi_K a|_{\rho,1}\le\epsilon\)
and that the restriction of \(\Pi_K(A_{\rm s}-T_a^{\rm s})\) to
\(ih>0\) has \(\mathcal I_\rho\) norm at most \(S\).
With \(\delta_{\rm C}=\delta/3\), set
\(q=T^{\rm quad}_{\delta_{\rm C}}\epsilon\), increasing the constant
to cover both signs. For the flow assume \(q\le1\) and the domain
margins of Proposition~\ref{prop:csinv-closure}.

Let \(B_F\) be the symmetric Hessian of the quadratic generator.
Its normal field has matrix
\(\mathfrak V_{rh}=\mathrm i r(B_F)_{-r,h}\) for \(r,h\in\pm\mathcal N\).
The Poisson bracket supplies the signed factor \(r\), while
the norm uses \(|r|\).

For a same-sign pair with absolute indices \(n,m\), put \(L=n^2+m^2\).
If \(L\ge4(1+G)\), the absolute mean gap is at least \(L/2\).
In the ideal norm of the field, the factors on the Hessian entry
of the generator are \(n^2\) and \(nm\). Both are at most \(L\), so
\eqref{eq:csinv-decay} absorbs them. For \(L<4(1+G)\) use the basic
scalar estimate. Summation of the weighted rows and columns bounds
the off-diagonal blocks of the field in \(\mathcal I_\rho\) by
\(T^{\rm quad}_{\delta_{\rm C}}\epsilon\), including \(n=m\), with the same
dependence on the scalar data as in Proposition~\ref{prop:csinv-critical}.
After \eqref{eq:prep-polar}, momentum forces \(n+m\le |j|_\infty K\)
for nonzero same-sign entries of the generator.

The mixed blocks of \(\mathfrak V\) have principal symbols \(b,-b\).
Since the same-sign blocks belong to \(\mathcal I_\rho\), the Duhamel
argument above applies to \(\mathfrak U_\tau=e^{\tau\mathfrak V}\).
After subtraction of the Toeplitz blocks with symbols
\(e^{\tau b},e^{-\tau b}\), the remainder has \(\mathcal I_\rho\)
norm at most \(Ce^{Cq}(S+q)\), where \(C\) may depend on \(C_{\mathcal F}\).

\emph{Lie integral.}
At width \(s'\), assume that the full source satisfies
\[
 |A_{\rm s}|_\rho^\sharp+|a|_{\rho,1}\le\epsilon,\qquad
 |A_{\rm s}-T_a^{\rm s}|_{\mathcal I_\rho}\le S .
\]
Differentiating \(\tfrac12 w^{\mathsf T}Hw\) along
\(\dot w=\mathfrak Vw\) gives a bracket with Hessian
\(\mathfrak V^{\mathsf T}H+H\mathfrak V\). Since \(\mathsf J^2=I\),
its reflected Hessian is
\(\check V A_{\rm s}+A_{\rm s}\mathfrak V\), where
\(\check V=\mathsf J\mathfrak V^{\mathsf T}\mathsf J\) uses the
ordinary transpose without complex conjugation.
Since \(\check V_{ih}=\mathfrak V_{-h,-i}\), the reflected transpose
interchanges the diagonal blocks and preserves the difference \(i-h\).
Reflection preserves the weights, and transposition exchanges
the two Schur sums and the exponents \(r,-r\) in \(|\cdot|_\rho^\sharp\).
The principal symbols of \(\check V\) are therefore \(-b,b\).
The principal products form a Toeplitz commutator in each diagonal
block, with opposite signs in the two blocks.
By reflection, \eqref{eq:csinv-holes} applies on either half-line.
In \(\mathcal I_\rho\), products of the source remainder with a principal
field are bounded by \(C\epsilon S\) since \(|b|_{\rho,1}\le C\epsilon\).
Those of the full source with a field remainder are bounded by
\(C\epsilon(S+q)\). These bounds also hold for the source multiplier
\(I-(1-\tau)\Pi_K\) in the integral. For the pullback one has
\[
 \mathsf J(\mathfrak U_\tau^{\mathsf T}H\mathfrak U_\tau)
 =(\mathsf J\mathfrak U_\tau^{\mathsf T}\mathsf J)(\mathsf JH)\mathfrak U_\tau .
\]
The bounds on the two outer factors in \(|\cdot|_\rho^\sharp\) give
the nonlinear and diagonal bounds in \eqref{eq:csinv-recur}.

\emph{Fourier tail.}
Bounds on the full source, symbol and remainder at \(s'+\delta\)
give \(h\epsilon,hS\) at \(s'\), since each mode \(|k|_1>K\) gains
\(h=e^{-K\delta}\). If the tail is estimated directly at \(s'\),
use that bound in place of the exponential tail estimates.

\paragraph*{Momentum in Cartesian and polar coordinates.}
A normal pair contributes \(P=\sigma_1n+\sigma_2m\).
In Cartesian coordinates \(j\cdot k=-\ell t-P\). For equal signs,
\(|k|_1\le K\) and \(|\ell|\le6\) imply \(n+m\le |j|_\infty K+6t\).
Without a cutoff,
\[
 e^{-\delta|k|_1}\le
 \exp\!\left(-\frac{\delta}{J}|\ell t+P|\right),
 \qquad J=\max(1,|j|_\infty),
\]
where \(|j|_\infty=0\) for the empty set. After \eqref{eq:prep-polar},
use the enlarged \(j\) in \(J\) and the full index \(k\).
Then \(j\cdot k=-P\), so \(|P|\) replaces \(|\ell t+P|\).

\subsection{Measure of the excluded parameter sets}
\label{subsec:csinv-measure}

Let \(j\) list the nonzero old spatial indices and set
\(S=\{|j_1|,\ldots,|j_d|\}\), \(t\in\mathbb N\setminus S\).
Throughout this subsection \(k\in\mathbb Z^d\) denotes the old Fourier
index. The charge \(\ell\) is bounded in preparation and unrestricted
at entry and in the inner iteration, where \((k,\ell)\) is the full index.
We first treat \(k=0\) and prove transversality for \(k\ne0\).
For unrestricted \(\ell\) we count potentially resonant configurations
at fixed \(k\). For bounded \(\ell\) we obtain a sharper measure estimate
by summing over one coordinate of \(k\) in each dyadic block.

Let $\Pi\subset\mathbb R^d$ be a bounded rectangle with positive side lengths,
$d\ge1$, and let $I$ be an interval of finite positive length.
Write $(\eta,\rho)$ for the parameters in a measurable set
$\mathcal P\subset\Pi\times I$. In the application $\rho\in I$ is
the reference squared amplitude. Write $D=D_k^{\rm av}$ for
\eqref{eq:csinv-D} at the angular means, dropping the bars on
$\nu_t,\Omega_n$. The frequencies are real and jointly measurable
on $\mathcal P$. Write
\[
 \nu_t=t^2+b_t,\qquad \Omega_n=n^2+b_n,\qquad
 \omega=\eta+e,\qquad
 |b_t|,\ \sup_n|b_n|\le B_0,\quad |\omega|_\infty\le W_\Pi .
\]
On each fixed-$\rho$ slice of $\mathcal P$, assume
$\operatorname{Lip}_\eta b_t,\sup_n\operatorname{Lip}_\eta b_n\le L$
and $\operatorname{Lip}_\eta e\le\delta_0$, with the $\ell^\infty$ norm
on the old coordinates and on $e$.

For fixed \(k\) consider tuples satisfying \eqref{eq:csinv-momentum}
with at most two normal factors, \(n_a\in\mathbb N\setminus(S\cup\{t\})\).
Cancel opposite signs at the same index in both momentum and frequency.
Let \(q\) count the remaining factors with multiplicity. Omit
\((k,\ell,q)=(0,0,0)\) and count each resulting tuple with \(q=0\) once.
A configuration is potentially resonant if \(|D|\le1\) somewhere on \(\mathcal P\).
Let \(\mathcal N(k)\) count these configurations.

For \(k\ne0\) choose \(i=i(k)\) with \(|k_i|=|k|_\infty\).
We estimate the signed difference quotient
\[
 \operatorname{sgn}(k_i)
 \frac{D(\eta,\rho)-D(\eta',\rho)}{\eta_i-\eta_i'}
\]
for any two distinct points of \(\mathcal P\) on a line parallel
to the \(\eta_i\)-axis.

\begin{proposition}[Resonance estimates for bounded and unrestricted charges]
\label{prop:csinv-arithmetic}
For each family below let \(\mathcal B\subset\mathcal P\) be the
union of the bands \(|D|<\gamma\langle k\rangle^{-\tau}\)
over the preceding tuples, with \(0<\gamma\le1\) and
\(\langle k\rangle=1+|k|_1\).

For a fixed nonnegative integer $p$ bounding $|\ell|$, consider the conditions
\begin{equation}\label{eq:csinv-eight}
 (p+2)B_0<1,\qquad (p+2)L<\tfrac12,\qquad d\delta_0<\tfrac14,
\end{equation}
used only for bounded charge. In both cases below we obtain
\begin{equation}\label{eq:csinv-measure}
 \frac{|\mathcal B|}{|\Pi|\,|I|}\le C_{\mathrm{old}}\gamma .
\end{equation}

\emph{Bounded charge.}
For $|\ell|\le p$ under \eqref{eq:csinv-eight},
every remaining divisor at $k=0$ has magnitude greater than one.
For $k\ne0$ the signed difference quotient is at least
$[1-d\delta_0-(p+2)L]|k|_\infty$. For every $\tau>d-1$,
\eqref{eq:csinv-measure} holds uniformly in $t$, with a constant that
may also depend on $p$. Preparation through total weight six uses $p=6$.

\emph{Unrestricted charge.}
Assume
$B_0<1/8$, $L<1/4$ and
\[
 c_*:=\min\{3/4-d\delta_0,\ 1-d\delta_0-4L\}>0.
\]
For every admissible $t\ge1$ the remaining divisors at $k=0$
have magnitude greater than one, and
$\mathcal N(k)\le C_{\rm cfg}K\log(2K)$ for $K=|k|_\infty\ge1$
as in \eqref{eq:csinv-count}.

For all sufficiently large $t$, depending only on the fixed old bounds,
every potentially resonant divisor with $k\ne0$ has signed difference
quotient at least $c_*|k|_\infty$. At these sites,
\eqref{eq:csinv-measure} holds for every $\tau>d$.
Since $\tau>0$, the threshold for the old index satisfies
\[
 \gamma(1+|k|_1)^{-\tau}\ge
 \gamma(1+|k|_1+|\ell|)^{-\tau}.
\]
Hence on \(\mathcal P\setminus\mathcal B\) the full index \((k,\ell)\)
satisfies \eqref{eq:csinv-signed-family}, even beyond the source cutoff.

In both estimates \(C_{\mathrm{old}}\) may depend on the exponent
and the fixed old data. It is independent of \(\gamma\), the normal
indices and \(|I|\). The estimates require neither an extension off
$\mathcal P$ nor a derivative bound in $\rho$.
\end{proposition}

\begin{proof}
Write $K=|k|_\infty$, $h=|\ell|$, $P=\sum_a\sigma_a n_a$ and
$Q=\sum_a\sigma_a n_a^2$.

\emph{The case $k=0$.}
With no normal factors, momentum
leaves only the omitted zero divisor. With one normal factor,
its index is $ht$. The case $h=1$ is excluded, and for $h\ge2$
the integer gap has magnitude $h(h-1)t^2$. For two opposite
signs, take $P=n-m=-\ell t$. After cancellation,
$h\ge1$ and $m+n=ht+2\min(m,n)$, so
\[
 |\ell t^2+n^2-m^2|
   =h t\,|t-m-n|\ge2ht.
\]
For two equal signs, $m+n=ht$. The magnitude of the integer gap is $2mn$ for
$h=1$, is $2(m-t)^2$ for $h=2$, and is at least
$h(h-2)t^2/2$ for $h\ge3$. When $h=2$, $m=t$ would force $n=t$,
which is excluded.
Since the gaps are integers, each nontrivial gap has magnitude at least
two. For $h\le p$, \eqref{eq:csinv-eight} bounds the correction by $(p+2)B_0<1$.
For the unrestricted family, $B_0<1/8$ gives the same conclusion when
$h\le6$. For $h\ge7$ the integer gap has magnitude at least $2h$ for
$t\ge1$, and $2h-(h+2)B_0>1$.

\emph{Transversality on parameter fibers.}
For $k\ne0$, the term $k\cdot\eta$ contributes $K$ to the signed
difference quotient along the $\eta_i$-axis. The contributions of
$k\cdot e$ and $\ell b_t+\sum_a\sigma_a b_{n_a}$ are bounded in
magnitude by $d\delta_0K$ and $L(h+q)$, respectively. Thus the quotient is at least
\[
 (1-d\delta_0)K-L(h+q).
\]
For $h\le p$ use $q\le2$ and $K\ge1$ to obtain the stated bound.
For unrestricted $h$, the case $\ell=0$ follows directly. If
$K\ge4L(h+2)$, the quotient is at least
$(3/4-d\delta_0)K$. If $h\ge1$ and $K<4L(h+2)$, put
\[
 A_{\rm fib}=12dL,\quad R_0=|j|_\infty A_{\rm fib},\quad
 C_{\rm gap}=W_\Pi A_{\rm fib}+3B_0+1,
\]
so $|k|_1\le A_{\rm fib}h$. For a potentially resonant configuration, evaluate
$D$ at one point of $\mathcal P$ where $|D|\le1$. Momentum and the
frequency bounds give
\[
 |P|\ge h(t-R_0),\qquad
 |Q|\le h(t^2+C_{\rm gap}).
\]
Take $t>R_0$ sufficiently large that
$(t^2+C_{\rm gap})/(t-R_0)^2<3/2$.
Since $|P|>0$, $q\ne0$. For one factor $P^2=|Q|$.
For two opposite signs $(n-m)^2\le|n^2-m^2|$, and for two equal
signs $(n+m)^2\le2(n^2+m^2)$. Thus $P^2\le c|Q|$ with $c=1$
in the first two cases and $c=2$ in the last. It follows that
$h\le c(t^2+C_{\rm gap})/(t-R_0)^2<3c/2$.
Hence $h=1$ for $c=1$ and $h\le2$ for $c=2$.
Thus $h+q\le4$ for this configuration, independently of the
point on the fiber. The signed difference quotient is at least
$(1-d\delta_0-4L)K$ for every pair of distinct points on the same fiber.

\emph{Counting potentially resonant configurations.}
Fix any admissible $t\ge1$ and any $k$ with $K\ge1$.
We first bound the number of possible charges by a constant times $K$.
Put $M=d|j|_\infty$ and $a_*=dW_\Pi+2B_0+1$.
Potential resonance and momentum imply
\[
 |Q+\ell t^2|\le a_*K+B_0h,\qquad
 (ht-MK)_+^2\le2h(t^2+B_0)+2a_*K.
\]
For the second inequality, use
$|Q|\le ht^2+a_*K+B_0h$ and $P^2\le2|Q|$.
If $ht\le2MK$, then $h\le2MK$ for $t\ge1$.
Otherwise division by $t^2/4$ gives
$h^2\le8(1+B_0)h+8a_*K$, hence
$h\le[8(1+B_0)+\sqrt{8a_*}]K$.
Set
\[
 H=\max\{2M,8(1+B_0)+\sqrt{8a_*}\},\qquad A_*=a_*+B_0H.
\]
Then $h\le HK$ and
\begin{equation}\label{eq:csinv-window}
 |Q+\ell t^2|\le A_*K.
\end{equation}
These constants are uniform in $t$ for fixed old data.
There are at most $(2H+1)K$ choices of $\ell$.

For this count write $J=j\cdot k$, $P_\ell=-J-\ell t$ and $W=A_*K$.
For opposite signs, orient the pair so that $n-m=P_\ell$. When $P_\ell\ne0$,
$Q=2P_\ell n-P_\ell^2$ has spacing $2|P_\ell|$, so
\eqref{eq:csinv-window} admits at most $1+W/|P_\ell|$ pairs.
As $\ell$ varies, the $P_\ell$ are distinct integers. Order the
nonzero $|P_\ell|$ by increasing size. Each positive integer occurs
at most twice, so their reciprocal sum is bounded by twice a harmonic
sum of length $O_H(K)$ and is thus $O_H(\log(2K))$.
At $P_\ell=0$ the pair cancels, leaving a single scalar divisor.

For two equal signs $\sigma\in\{-1,1\}$, momentum fixes
$\Sigma=n+m=-\sigma(J+\ell t)$. Since
$n^2+(\Sigma-n)^2=2(n-\Sigma/2)^2+\Sigma^2/2$, the window becomes
\[
 \bigl|2(n-\Sigma/2)^2-U(\ell)\bigr|\le W,\qquad
 U(x)=-\sigma xt^2-\tfrac12(J+xt)^2
     =U_{\max}-\tfrac{t^2}{2}(x-x_0)^2,
\]
where $x_0$ is the vertex. There are no solutions for $U(\ell)<-W$.
The set $|U(x)|\le W$ consists of at most two intervals of total length
\[
 \frac{2\sqrt2}{t}
 \left(\sqrt{(U_{\max}+W)_+}-\sqrt{(U_{\max}-W)_+}\right)
 \le \frac{4\sqrt W}{t}.
\]
It contains $O(1+\sqrt W/t)$ integer charges, each allowing
$O(1+\sqrt W)$ choices of $n$. For $U(\ell)>W$, the allowed $n$ lie
in two intervals of total length
$\sqrt2(\sqrt{U(\ell)+W}-\sqrt{U(\ell)-W})\le C W/\sqrt{U(\ell)}$.
Thus there are at most $2+CW/\sqrt{U(\ell)}$ choices at that charge.
On each side of $x_0$, $U^{-1/2}$ is monotone where $U>W$.
Bounding the largest sampled value on each side by $W^{-1/2}$
and comparing the others with the integral gives
\[
 \sum_{\ell\in\mathbb Z:\,U(\ell)>W}\frac1{\sqrt{U(\ell)}}
 \le \frac{2}{\sqrt W}+\int_{\{U>0\}}\frac{dx}{\sqrt{U(x)}}
 \le \frac{2}{\sqrt W}+\frac{\pi\sqrt2}{t}.
\]
For $U_{\max}>0$, substitute
$x=x_0+t^{-1}\sqrt{2U_{\max}}\sin\theta$ in the integral. For
$U_{\max}\le0$ the integration set is empty. Summing over $|\ell|\le HK$, the equal-sign count
is $O_H(K+\sqrt W+W/t)=O_{\rm old}(K)$.

With zero or one normal factor, momentum leaves at most one tuple
per charge and sign. Summing over all sign patterns therefore gives
\begin{equation}\label{eq:csinv-count}
 \mathcal N(k)\le C_{\rm cfg}\,K\log(2K),
 \qquad K=|k|_\infty\ge1,
\end{equation}
where $C_{\rm cfg}$ depends only on $H$ and $A_*$. Restricting the
normal indices can only decrease this count.

\emph{Summation for unrestricted charges.}
For sufficiently large $t$, the signed difference quotient bounds the
diameter of the intersection of any one band with an $\eta_i$-fiber by
$2\gamma\langle k\rangle^{-\tau}/(c_*K)$, even if the intersection
is disconnected. Fubini, \eqref{eq:csinv-count}, and the
$O_d(K^{d-1})$ vectors in each old Fourier shell give
\[
 |\mathcal B|\le C_{\rm old}\gamma|\Pi||I|
                 \sum_{K\ge1}K^{d-1-\tau}\log(2K).
\]
The series converges for every $\tau>d$, proving
\eqref{eq:csinv-measure} for unrestricted charges. In the relative
measure estimate, coordinate slicing costs at most the reciprocal of the
shortest side length of $\Pi$.

\emph{Summation for bounded charges.}
Fix $|\ell|\le p$ and a dyadic block $R\le|k|_\infty<2R$, $R=2^r$.
The inequality $|D|\le1$ implies
$|Q+\ell t^2|\le W_R:=2dW_\Pi R+(p+2)B_0+1$.
Choose $i_0$ with $j_{i_0}\ne0$. Fix the other $d-1$ Fourier coordinates
and vary $k_{i_0}$ within the block.
The $O(R)$ momenta $P=-j\cdot k-\ell t$ are distinct.
For opposite signs the sum of $1+W_R/|P|$ over $P\ne0$ is
$O_{{\rm old},p}(R\log(2R))$ by the harmonic sum, since each
$|P|$ occurs at most twice. At $P=0$ the pair cancels.

For equal signs $\sigma$, the sums $\Sigma=n+m=\sigma P$ are likewise
distinct. The window now reads
\[
 |2(n-\Sigma/2)^2-U(\Sigma)|\le W_R,\qquad U(\Sigma)=-\sigma\ell t^2-\Sigma^2/2.
\]
Since $U^{\prime\prime}(\Sigma)=-1$, the preceding parabola estimate gives
$O(1+\sqrt{W_R})$ integers with $|U(\Sigma)|\le W_R$, each allowing
$O(1+\sqrt{W_R})$ choices of $n$. Where $U(\Sigma)>W_R$, each $\Sigma$ allows
at most $2+CW_R/\sqrt{U(\Sigma)}$ choices, and the sum of $U(\Sigma)^{-1/2}$
is at most $2/\sqrt{W_R}+\pi\sqrt2$. Thus equal signs contribute
$O_{{\rm old},p}(R)$ pairs on the line. Zero or one normal factor also
gives $O(R)$ tuples. The total count along this Fourier line in the
block is $O_{{\rm old},p}(R\log(2R))$. Summing over the $O(R^{d-1})$
choices of the fixed coordinates and the finitely many charges and
signs gives $O_{{\rm old},p}(R^d\log(2R))$ tuples in the block,
uniformly in $t$.

For each $k$, slice each band along the $\eta_i$-axis with
$|k_i|=K$. This $i$ may differ from $i_0$. Under \eqref{eq:csinv-eight},
the signed difference quotient is at least $K/4$, so each band has
relative measure $O_{\rm old}(\gamma R^{-\tau-1})$.
The dyadic blocks therefore contribute in total at most
\[
 C_{{\rm old},p}\gamma\sum_{r\ge0}(1+r)\,2^{r(d-1-\tau)},
\]
which is finite for $\tau>d-1$.
\end{proof}

\emph{Sharpness of \eqref{eq:csinv-count} for unrestricted charge.}
Take $d=1$, $j=(1)$, $t=2$ and $\mathcal P=\Pi\times I$ with
$\Pi=[0,1]$. Let $\omega=\eta$ and set all frequency corrections
to zero. For large even $k=K$ and even $2\le P\le\sqrt K/4$,
set $n=m+P$ and $\ell=-(K+P)/2$. Momentum holds, and
$D=K(\eta-2)+P(2m+P-2)$. Each integer $m$ with
$K\le P(2m+P-2)\le2K$ gives a zero in $[0,1]$, with $n,m>2$.
The interval for $m$ has length $K/(2P)$. Summing over $P$ gives
$\gtrsim K\log K$ distinct configurations at fixed $k$.
Thus the count is sharp. Distinct configurations can give identical bands.

\begin{corollary}[Measure excluded by the inherited nonresonance conditions]
\label{cor:csinv-inherited-cut}
Let $\mathcal E\subset\Pi$ be measurable, with $\omega(\eta)=\eta$
and $|\eta|_\infty\le W_\Pi$ on $\mathcal E$.
For each $n\in\mathbb N\setminus S$, let the real mean $\Omega_n=n^2+b_n(\eta)$
satisfy $\sup_{\mathcal E}|b_n|\le B_0<\infty$ and
$\operatorname{Lip}_{\mathcal E} b_n\le L\le1/4$ in the old
$\ell^\infty$ metric. Fix $0<\gamma_{\rm old}\le1$ and $\tau_0>d-1$.
Let $\mathcal B_{\rm old}$ consist of the $\eta\in\mathcal E$ for which
$|D|<\gamma_{\rm old}\langle k\rangle^{-\tau_0}$ for some tuple with
$\ell=0$ and at most two normal factors in $\mathbb N\setminus S$.
As above, impose \eqref{eq:csinv-momentum}, cancel opposite signs at the
same normal index and omit $(k,\ell,q)=(0,0,0)$.
Then $|\mathcal B_{\rm old}|\le C_{\rm old}\gamma_{\rm old}|\Pi|$.
The family and the constant are independent of \(t\).
In particular, \(t\) is still among the normal indices.
The scalar conditions concern the nonzero angular
indices of zero spatial charge.
\end{corollary}

\begin{proof}
For $k=0$, momentum leaves only the omitted tuple after cancellation.
For $k\ne0$ and $\ell=0$, momentum fixes $P=-j\cdot k$ and the resonance
window is $|Q|\le dW_\Pi K+2B_0+1$, where $K=|k|_\infty$.
The signed difference quotient is at least $K-2L\ge K/2$.
The dyadic count for $\ell=0$ uses only the old sites and applies
to all of $\mathbb N\setminus S$. Multiply by the fiber bound
$4\gamma_{\rm old}R^{-1-\tau_0}$ and sum over $R=2^r$ to obtain
the claim for $\tau_0>d-1$.
Canceling a pair $w_nw_{-n}$ leaves $k\cdot\eta$ with $j\cdot k=0$.
Each such scalar divisor with $k\ne0$ is tested once.
\end{proof}

At each nonresonance test we restrict the current parameter set to the
points that pass it.
At zero selected action, first test \(\ell=0\) at threshold
\(\gamma_{\rm old}\), including \(t\) among the normal sites.
On the retained set, test \(0<|\ell|\le6\) at threshold \(\gamma_t\).
Both tests cover the full momentum cosets at the chosen stopping
index (Remark~\ref{rem:prep-polynomial-gamma}).
From the second test onward, \(t\) is excluded from the normal sites.
At entry and during the inner iteration, \(\ell\) is unrestricted.
Lemma~\ref{lem:cs-uniform-exclusion} bounds the total measure excluded
in the original labels.


\section{Scalar pullbacks and finite preparation maps}
\label{sec:scalar-pullbacks}

Fix the selected site $t$. Let $H$ be the incoming Hamiltonian and
$E$ the inherited defect ($E=0$ if there is none). At the start of a
preparation step for $H-E$, write $H_{\rm cur}=h_2+Q$ for
$w\in\mathcal A_0\cap h^{1/2}$, where $h_2$ is the reference dispersion
in \eqref{eq:coord-exact-bo}. Let $\Phi_h$ be the time-one map of the
generator $F_h$ at weight $h$. On the part of its source domain
where $w$ lies in this intersection, we have
\[
 H_{\rm cur}\circ\Phi_h-h_2
   = Q\circ\Phi_h+\bigl(h_2\circ\Phi_h-h_2\bigr).
\]
Subsection~\ref{sec:global-class} gives conditions under which
$Q\circ\Phi_h$ inherits the mixed normal Hessian estimate for $Q$.
Subsection~\ref{sec:prepared-generators} verifies these conditions
for $\Phi_h$ and extends the dispersion increment
$h_2\circ\Phi_h-h_2$ to a bounded holomorphic function with the same
type of Hessian estimate on a smaller $\mathcal A_0$ ball. The
dispersion $h_2$ itself can diverge there.

The total weight counts $y_i,\alpha$ twice and $u,v,w_{\pm n}$ once.
The projection $\mathcal J_{\rm rem}$ keeps terms of weight at most
two in $(y,w)$ alone, with $u,v,\alpha$ fixed, as in
\eqref{eq:prep-grading}--\eqref{eq:prep-jet-range}.
The homological equation \eqref{eq:prep-homological} for $F_h$ uses
the quadratic part $N_2$ in \eqref{eq:prep-baseline} and only the
$\mathcal J_{\rm rem}$ projection of the term of total weight $h$ in $Q$.
We nevertheless pull back all of $Q$. In the bracket of a cubic in $w$
with the term of $F_h$ linear in $w$, contracting a normal pair can
give a term of total weight $h+1$ and weight two in $(y,w)$. For
$h<6$ such a term can enter the next projected equation. Similarly,
$y_iw_n$ can contribute a term linear in $y$.

At fixed $t$, Theorem~\ref{thm:prep-finite} applies these estimates
successively at total weights $h=3,\ldots,6$.
Section~\ref{sec:reduced-feedback} uses the resulting normal form to
estimate the frequency slopes for large $t$.

\subsection{Pullbacks of scalar Hamiltonians}
\label{sec:global-class}

Proposition~\ref{prop:global-scalar-pullback} suffices for a finite
composition. For the inner iteration we also need exponential decay
from spatial translation in \eqref{eq:global-to-exponential} and a
factor close to one on the inherited remainder in \eqref{eq:global-tame}.

\subsubsection{The mixed Hessian class and its pullback}
\label{subsec:mixed-hessian-pullback}

We use the Fourier algebras $\mathcal A_0$ and $\mathcal A_1$ of
Subsection~\ref{sec:initial-scope}. The normal variables omit the
zero mode and the tangential modes. Spatial symbols and the profiles
$G^{\pm1}$ below belong to the full algebras. The constants may depend
on the omitted modes.
We measure the finite components of the maps in the fixed target
coordinates of the old chart. We normalize derivatives with respect
to the input actions and the central parameter $\alpha$ only after passing
to polar coordinates in \eqref{eq:prep-polar}.

\begin{definition}[Mixed Hessians with a Toeplitz principal part]
\label{def:global-scalar}
Let $X$ denote a point of the complex product domain $\mathcal D$ in
the finite variables and the remaining normal sequence $w$, with $w$
in a small $\mathcal A_0$ ball. The set $\mathcal N$ of positive
normal indices is cofinite in $\mathbb N$.
A bounded holomorphic scalar $Q$ on $\mathcal D$
belongs to $\mathcal C$ if it admits a bounded holomorphic symbol
$X\mapsto c_Q(X;\cdot)\in\mathcal A_0$ such that, for $n,m\in\mathcal N$,
\begin{equation}\label{eq:global-mixed}
 \begin{aligned}
 Q''(X)[e_{-n},e_m]&=\widehat c_Q(X;n-m)+R^Q_{nm}(X),\\
 K^Q_{nm}&:=\frac{R^Q_{nm}}{n^{-1}+m^{-1}},\qquad
 \sup_{X\in\mathcal D}\|K^Q(X)\|_{\ell^\infty(\mathcal N^2)}
 \le M_Q<\infty .
 \end{aligned}
\end{equation}
Here $\widehat c_Q(X;k)$ is the $k$th Fourier coefficient in the
spatial variable $x$, and $a_Q(X)=\widehat c_Q(X;0)$ is the spatial mean.
The bound $M_Q$ on the normalized remainder is entrywise.
Let $M_{\rm aux}$ bound $\|c_Q\|_{\mathcal A_0}$ on $\mathcal D$
and the operator norms of $DQ,D^2Q$ in the product norm on a smaller
domain with positive Cauchy margin. We take suprema over all phase variables,
including the angles. The bound may depend on the margin.
We specify when derivatives are required on the full domain or
taken in normalized variables. For families on $(P,d_P)$ take
both $M_Q$ and $M_{\rm aux}$ in the weighted parameter norm
$\sup_P+\kappa\Lip_{d_P}$ at common phase points.
\end{definition}

Since $\mathcal N$ is cofinite, taking $n,m\to\infty$ at fixed $n-m$
in \eqref{eq:global-mixed} determines each Fourier coefficient of the
principal symbol at $X$.
Definition~\ref{def:global-scalar} also requires these coefficients
to define a holomorphic $\mathcal A_0$-valued function.

Theorem~\ref{thm:actual-scalar}, applied with $\beta=0$ in
\eqref{eq:seed-entry}, shows that $P_f(v)=\langle f(\Psi(v))\rangle$
has symbol $c_{P_f}(v;x)=f''(\Psi(v)(x))$. Here $v$ denotes the full
sequence of scaled BO Birkhoff coordinates. The estimates following
\eqref{eq:seed-BO-hessian} give $c_{B_4}=0$ for the BO action quartic.
Proposition~\ref{prop:history-bo-quartic} gives the corresponding
diagonal estimate after a change of variables.

Berti--Biasco--Procesi \cite[Proposition~3.2]{BBP} prove that
composition with the flow of a sufficiently small quasi-T\"oplitz
Hamiltonian preserves the quasi-T\"oplitz class on smaller domains
with adjusted class parameters.
In the following proposition the two reciprocal normal profiles
cancel in the principal term of the Hessian.

\begin{proposition}[Pullback of the mixed Hessian estimate]
\label{prop:global-scalar-pullback}
Let $Q\in\mathcal C$ on a target product domain, with bounded first
and second Fr\'echet derivatives there. Let $\chi$ be a bounded
holomorphic map from a source product domain $\mathcal D$ into that
target. Let $P_{\rm nor}$ project onto the target normal modes of
both signs.
At each source point $X$, suppose that a single profile $G(X;\cdot)$
and its pointwise reciprocal satisfy, for all positive source normal
indices $n,m$,
\[
 D\chi e_{\pm n}=(0,P_{\rm nor}(G^{\pm1}e_{\pm n}))+O(n^{-1}),
 \qquad
 \|D^2\chi[e_{-n},e_m]\|\le C(1/n+1/m),
\]
where the zero denotes the finite components. Both estimates are
uniform in $X,n,m$ in the full target norm, and $G,G^{-1}$ are
uniformly bounded in $\mathcal A_1$.
For a parameter family, assume all images lie in a common smaller
target product of strips and balls with a uniform positive Cauchy
margin in the outer target. Take the bounds for $Q$, its derivatives,
symbol and $K^Q$ on the outer target, and those for $\chi$, its profiles,
column errors and mixed second derivatives on $\mathcal D$, in the norm
$\sup_P+\kappa\Lip_{d_P}$, using lifts for angle differences.
Then $Q\circ\chi\in\mathcal C$ on $\mathcal D$, with
\[
 c_{Q\circ\chi}(X;x)=c_Q(\chi(X);x),\qquad
 |R^{Q\circ\chi}_{nm}(X)|\le M_{Q\circ\chi}(n^{-1}+m^{-1}).
\]
The constant $M_{Q\circ\chi}$ is controlled by the stated scalar and map bounds,
the fixed deleted modes and, for parameter families, the common target
margin. The ordinary derivatives are bounded on each smaller source
product with positive Cauchy margin. In particular,
$a_{Q\circ\chi}(X)=a_Q(\chi(X))$.
\end{proposition}

\begin{proof}
The Hessian chain rule gives
\[
 (Q\circ\chi)''[e_{-n},e_m]
 =Q''(\chi)[D\chi e_{-n},D\chi e_m]
                 +Q'(\chi)D^2\chi[e_{-n},e_m].
\]
The last term and each term containing a column error are
$O(1/n+1/m)$ by the ordinary bounds. In the two projected leading columns,
keep shifts of magnitude at most $n/2$ and $m/2$, respectively.
Their discarded tails have $\mathcal A_0$ norms $O(1/n)$ and $O(1/m)$
by the first Fourier moments. The remaining indices are admissible,
retain their signs and have magnitudes at least $n/2$ and $m/2$.
The contribution of the remainder in \eqref{eq:global-mixed} is
bounded by $CM_Q(1/n+1/m)$.

In the principal convolution alone, restore the discarded shifts and the deleted modes.
For the finite set $H$ of deleted target modes, including zero, the
first moment gives
$\sum_{h\in H}|(G^{\pm1})_{h\mp n}|
 \le (1+\max_{h\in H}|h|)\|G^{\pm1}\|_{\mathcal A_1}/n$.
Adding these terms changes the sum by $O(1/n+1/m)$.
At fixed $X$, shifts $a,b$ in the two columns give the signed
indices $-n+a$ and $m+b$. The full principal term is
\[
 \sum_{a,b\in\mathbb Z}(G^{-1})_a G_b\,
      \widehat c_Q(\chi(X);n-m-a-b)
       =\widehat c_Q(\chi(X);n-m).
\]
The sum is absolutely convergent and the equality follows from
$G^{-1}G=1$.

The entries of $K^{Q\circ\chi}$ are holomorphic and uniformly bounded,
so Cauchy's formula gives holomorphy into $\ell^\infty(\mathcal N^2)$
on smaller domains.
For parameter differences, subtract products one factor at a time.
For each evaluated scalar derivative, symbol or normalized remainder,
first change its parameter at the same image point, then integrate its
phase derivative between the two images with the parameter fixed.
On angle lifts this segment stays in the smaller product domain.
Cauchy's estimate on the common margin preserves the inverse-index
bounds. Finally, Cauchy's formula for the bounded scalar $Q\circ\chi$
on the source gives its ordinary derivative bounds on smaller source
domains. Applying the same formula to the scalar parameter differences
gives these bounds in the weighted parameter norm.
\end{proof}

\begin{corollary}[Derivatives of the normalized diagonal remainder]
\label{cor:global-diagonal}
For $Q\in\mathcal C$ the map
\[
 X\longmapsto\bigl(d_n(Q)(X)\bigr)_{n\in\mathcal N},
 \qquad d_n(Q)(X)=n\bigl(Q''(X)[e_{-n},e_n]-a_Q(X)\bigr),
\]
is bounded and holomorphic with values in $\ell^\infty(\mathcal N)$. On each fixed
smaller product domain with a positive Cauchy margin, its Cartesian
derivatives of each fixed order are bounded uniformly in the normal
indices. If the smaller $\mathcal A_0$ ball has margin $\eta>0$,
then at each point $X$ of the smaller product domain
\[
 \sup_{n,m\in\mathcal N}\bigl|D^2d_n(Q)(X)[e_m,e_{-m}]\bigr|
 \le 8M_Q/\eta^2.
\]
\end{corollary}

\begin{proof}
Setting $m=n$ in \eqref{eq:global-mixed} gives
$d_n(Q)(X)=nR^Q_{nn}(X)$, so $\sup_{X,n}|d_n(Q)(X)|\le 2M_Q$.
Cauchy's estimates for the coordinate Taylor series are uniform in
$n$ on smaller balls, giving holomorphy into $\ell^\infty(\mathcal N)$
as in Proposition~\ref{prop:seed-diagonal-family}. For the displayed
bound, keep the finite variables fixed and vary $w$ on the bidisk
$w+z_+e_m+z_-e_{-m}$, $|z_\pm|<\eta/2$. Since
$\|e_{\pm m}\|_{\mathcal A_0}=1$, the bidisk stays in the normal
domain, and its mixed Cauchy bound is $2M_Q/(\eta/2)^2$.
\end{proof}

By Proposition~\ref{prop:global-scalar-pullback}, the corollary applies
also to $Q\circ\chi$. While $t$ is still a normal site, taking $m=t$
bounds the mixed Cartesian derivative in the directions $e_t,e_{-t}$.
Once the pair $(u,v)$ has been separated, the Cauchy estimates use
the margins of its two disks. Differentiating the selected frequency
with respect to
$r_t=uv$ also requires the Taylor multiplicity and the
restriction to the momentum graph, as in Subsections~\ref{sec:physical-preparation}
and~\ref{sec:prepared-feedback}. Even $u=\sqrt{r_t}\,e^{i\phi}$ has an
unbounded $r_t$ derivative as $r_t\downarrow0$.

For the finite preparation one can now pass directly to
Subsection~\ref{sec:prepared-generators}.

\subsubsection{Spatial translation and weighted Schur estimates}
\label{subsec:spatial-translation-schur}

Let $Q\in\mathcal C$ be invariant under real spatial translations.
With a selected Cartesian pair $u,v$ at the site $t$, let $j$ list
the old sites. For $z\in\mathbb R$ the translation acts by
\[
 S_z(\theta,y,u,v,w,\alpha)
 =(\theta+jz,y,e^{itz}u,e^{-itz}v,T_z w,\alpha),
 \qquad (T_z w)_n=e^{inz}w_n .
\]
Otherwise omit $u,v$ and let $j$ list all current tangential sites,
including $t$ after \eqref{eq:prep-polar}. A pullback $Q\circ\chi$ inherits
invariance when $\chi$ intertwines the source and target translations.

Fix spatial widths $0<\rho<\beta<b<\rho_0<a_{\mathrm{sp}}$.
On the outer product domain let $M_{\rm aux}$ bound the symbol and the first
two Fr\'echet derivatives of $Q$ in the product norm, and let $M_Q$
bound $K^Q$ in \eqref{eq:global-mixed}. For a parameter family use common sites and
domains, and take both bounds in $\sup_P+\kappa\Lip_{d_P}$.
The difference $Q_p-Q_{p'}$ is then invariant under the same translations.

We continue the translated Hessian entries to $|\operatorname{Im}z|<b$
only at points $X$ for which $S_zX$ stays in the outer product
throughout this strip. We sum the covector and symbol coefficients
at width $\beta$ and estimate the Schur norms at width $\rho$.
If $s$ is the outer angular width, take
$|\operatorname{Im}\theta|_\infty<s_c$ with
$s_c>0$ and $s-s_c\ge b|j|_1$, where $|j|_1=\sum_i|j_i|$.
Take $w$ in a $\mathcal W_b$ ball of radius at most that of the outer
$\mathcal A_0$ ball and reduce each selected disk radius by the factor
$e^{-bt}$. These choices suffice since
$\|T_z w\|_{\mathcal A_0}\le\|w\|_{\mathcal W_b}$.
In the inner iteration we take $\rho=\rho_{\rm sp}$ and
$s_c=s-a_{\mathrm{sp}}|j|_1$ as in \eqref{eq:fixed-spatial-ladder}.
We fix the site and margins before choosing the amplitude $a$ of the
selected mode. Subsequent angular losses decrease $s$ and $s_c$ by
the same amount.

Put $d=n-m$. Differentiating $Q(S_zX)=Q(X)$ for real $z$ in the
directions $e_{-n},e_m$ gives
$Q''(S_zX)[e_{-n},e_m]=e^{idz}Q''(X)[e_{-n},e_m]$.
Taking the fixed-$d$ limit gives the same law for the symbol coefficient
$\widehat c_Q(X;d)$, and hence for $R^Q_{nm}(X)$. For $w\in\mathcal W_b$
the Fourier series of $T_z w$ converges locally uniformly in $\mathcal A_0$
on $|\operatorname{Im}z|<b$. Thus the translated Hessian entries and
symbol coefficients are holomorphic in $z$ there, and the identity
extends to this strip. Letting $\operatorname{Im}z\to-b\operatorname{sgn}d$
in the bound from \eqref{eq:global-mixed} gives
\begin{equation}\label{eq:global-to-exponential}
 |R^Q_{nm}(X)|\le M_Q(n^{-1}+m^{-1})e^{-b|n-m|}.
\end{equation}
The same argument gives $M_{\rm aux}e^{-b(n+m)}$ for same-sign Hessian
entries, $M_{\rm aux}e^{-bn}$ for normal covector entries of mode magnitude $n$,
and $M_{\rm aux}e^{-b|d|}$ for $|\widehat c_Q(X;d)|$. In particular, the
covectors and the symbol are summable at width $\beta$.

At fixed $t$, reduce the selected disks further so that all translates
$S_zX$, $|\operatorname{Im}z|<b$, have margins $\eta_+,\eta_->0$ in
the outer $u,v$ disks. Applying $\partial_u^{a_+}\partial_v^{a_-}$
to $R^Q_{nm}(S_zX)$ introduces the factor $e^{i(a_+-a_-)tz}$ by
the chain rule. Thus $\partial_u^{a_+}\partial_v^{a_-}R^Q_{nm}$
has spatial charge $d-(a_+-a_-)t$. Cauchy's estimate on those disks gives
\[
 \bigl|\partial_u^{a_+}\partial_v^{a_-}R^Q_{nm}(X)\bigr|
 \le M_Q(n^{-1}+m^{-1})
 \frac{a_+!\,a_-!}{\eta_+^{a_+}\eta_-^{a_-}}
 e^{-b|d-(a_+-a_-)t|}.
\]
When $a_+=a_-$ the exponential in \eqref{eq:global-to-exponential} is unchanged.
Otherwise one recovers $e^{-b|d|}$ at a cost of at most
$e^{bt|a_+-a_-|}$.

Use the Schur norm and the positive diagonal $D_+$ from
\eqref{eq:coord-schur}--\eqref{eq:seed-ideal} on the remaining normal
indices. Since $\max(n,m)(n^{-1}+m^{-1})\le 2+|d|$, every weighted row
and column of $D_+R^Q$ and $R^QD_+$ is bounded by
$M_Q\sum_{d\in\mathbb Z}(2+|d|)e^{-(b-\rho)|d|}$. Thus
\begin{equation}\label{eq:global-ideal}
 \|R^Q\|_{\mathcal I_\rho}
       \le C\bigl(1+(b-\rho)^{-2}\bigr)M_Q .
\end{equation}
After reflection of the first index, a Hessian entry with indices
$\sigma n,\tau m$ has signed row and column indices $-\sigma n,\tau m$.
For $\sigma=\tau$ the signed Schur weight is $e^{\rho(n+m)}$,
which dominates the weight $e^{\rho|n-m|}$ in \eqref{eq:seed-ideal}.
After multiplication by $D_+$ on either
side, each weighted row or column sum is bounded by
$M_{\rm aux}\sum_{\ell\ge1}\ell e^{-(b-\rho)\ell}$.
These bounds use the angular supremum on the strip of width $s_c$.
To obtain the angular Wiener norm at $s_c-\delta_\theta$,
$0<\delta_\theta<s_c$, estimate the Fourier coefficients of each
entry before summing over rows and columns. The additional factor is
at most $\sum_{k\in\mathbb Z^{d_\theta}}e^{-\delta_\theta|k|_1}
=[\coth(\delta_\theta/2)]^{d_\theta}$, where $d_\theta$ is the number of angles.

Let $\mathfrak S_{\rho_0}$ be the space of matrices on signed indices
with finite two-sided Schur norm of weight $e^{\rho_0|i-h|}$.
This norm bounds the operator norm on $\mathcal W_b$, since
$e^{b|i|}\le e^{\rho_0|i-h|}e^{b|h|}$.
The proof of Proposition~\ref{prop:frame-scalar} uses this bound to
show that the affine map $w\mapsto Uw+c$ sends the source ball in
$\mathcal W_b$ into the larger target ball.

\subsubsection{A tame pullback estimate for the inner iteration}
\label{subsec:tame-inner-pullback}

To iterate the pullback estimate, we need a factor close to one on
the inherited mixed Hessian remainder. We derive this factor for
the \emph{ordinary maps} of an inner step, namely the partial flows
of the four $\alpha$-independent generators $F^y,F^0,F^1,F^2$ and
their ordered compositions. Each such map $\Phi$ fixes $\alpha$
and has the triangular form
\[
 \theta'=\Theta(\theta),\quad
 w'=U(\theta)w+c(\theta),\quad
 y'=L(\theta)y+\ell(\theta)w+Q_2(\theta)[w,w]+c_0(\theta),
\]
where $Q_2(\theta)$ is a symmetric bilinear map into the action variables.
Let $q$ bound the generator fields on both Sobolev scales in the
weighted parameter norm of \eqref{eq:ordinary-match-q}
(Lemma~\ref{lem:prepared-two-scale}). For the normal matrix
use the norm $|\cdot|_0^\sharp$ defined before
Proposition~\ref{prop:csinv-critical}, with $D_{ii}=|i|$ on signed indices.
On the wide angular strip of the $\mathcal A_0$ domain
assume $|U-I|_0^\sharp\le C_\delta q$ and
$\|g^{\pm1}-1\|_{\mathcal A_1}\le C_\delta q$ for the reciprocal
normal profiles. For $i\in\pm\mathcal N$, let $P_i$ project onto
the remaining normal modes of the sign of $i$, and set $g_i=g$ for
$i>0$ and $g_i=g^{-1}$ for $i<0$. Define $T_g$ by the compressed
Toeplitz columns $T_g e_i=P_i(g_i e_i)$. Let $E$ bound the column
error of this map, so that
\[
 \sup_{i\in\pm\mathcal N}|i|\,\|(U-T_g)e_i\|_{\mathcal A_0}\le E .
\]

Let $r$ be the working normal radius, and let $R,A,R_\alpha$ be the
normal, action and central scales on the larger domain, with $r\le R$
and $r^2\le A$. Use the same scales on the source and target and for
all labels at this stage. Set
\[
 \mathcal S(\theta,\widehat y,W,\zeta)=(\theta,A\widehat y,RW,R_\alpha\zeta),
 \qquad \widehat\Phi=\mathcal S^{-1}\circ\Phi\circ \mathcal S,\qquad
 \widehat Q=R^{-2}Q\circ \mathcal S .
\]
Then $\widehat Q\circ\widehat\Phi=R^{-2}(Q\circ\Phi)\circ \mathcal S$.
At fixed $\alpha$, two $W$ derivatives cancel the factor $R^{-2}$,
giving $D_W^2(\widehat Q\circ\widehat\Phi)=D_w^2(Q\circ\Phi)\circ \mathcal S$.
Under the coefficient bounds \eqref{eq:frame-ordinary-coefficients},
the quadratic and linear terms in $w$ contribute factors $R^2/A$
and $rR/A\le R^2/A$, respectively, to the normalized action displacement.
Put $q_{\rm eff}=q(1+R^2/A)$. For the action component
$\widehat y'=y'/A$, assume
\[
 \begin{aligned}
 \|D_W\widehat y'[e_i]\|
 &=\tfrac RA\|\ell e_i+2Q_2[w,e_i]\|
       \le C_\delta q_{\rm eff}/|i|,\\
 \|D_W^2\widehat y'[e_i,e_j]\|
 &=\tfrac{2R^2}{A}\|Q_2[e_i,e_j]\|
       \le C_\delta q_{\rm eff}(|i|^{-1}+|j|^{-1}).
 \end{aligned}
\]
For componentwise action scales $A_k\asymp A$ as in
Section~\ref{sec:ph-central-restart}, use $\widehat y_k=y_k/A_k$,
with the fixed comparison constants absorbed in $C_\delta$.

\begin{lemma}[Tame estimate for the mixed Hessian under composition]
\label{lem:global-tame}
Let $Q\in\mathcal C$ on the outer target and let $\Phi$ be holomorphic
in the phase variables. Assume the preceding map bounds and
$q_{\rm eff}\le1$. On the outer target let $M_Q$ bound the normalized
remainder array in \eqref{eq:global-mixed}, and let $M_{\rm aux}$ bound
$c_Q$ in $\mathcal A_0$ and the first two derivatives of $\widehat Q$
in normalized variables. Suppose $\widehat\Phi$ sends the source into
a common smaller target product with Cauchy margin $\eta>0$ in
$(\theta,\widehat y,W,\zeta)$ and
$\|\widehat\Phi-\Id\|^\kappa\le C_\delta q_{\rm eff}$, using a lift
of the angular displacement. For a parameter family take all scalar
and map bounds in $\sup_P+\kappa\Lip_{d_P}$ on their respective common
domains. For a single map use the supremum norm.

Then $Q\circ\Phi\in\mathcal C$ on the source, with principal symbol
$c_{Q\circ\Phi}(X;x)=c_Q(\Phi(X);x)$. We may take
\begin{equation}\label{eq:global-tame}
 M_{Q\circ\Phi}
 \le (1+C_\delta q_{\rm eff})M_Q
                 +C_\delta M_{\rm aux}(E+q_{\rm eff}).
\end{equation}
The constant $C_\delta$ may depend on $\eta$, the fixed set of deleted
normal sites and the allocated strip losses.
\end{lemma}

\begin{proof}
Apply the Hessian chain rule to $\widehat Q\circ\widehat\Phi$ in
the directions $e_{-n},e_m$. For a normal input $e_i$, the normal
output column is $Ue_i$. Its sign-preserving part satisfies
\[
 \sum_{\operatorname{sgn}h=\operatorname{sgn}i}|U_{hi}|
 \le1+C_\delta q,\qquad
 |i|\sum_{\operatorname{sgn}h=\operatorname{sgn}i}
                \frac{|U_{hi}|}{|h|}\le1+C_\delta q
\]
by the bound on $|U-I|_0^\sharp$. For output indices $h<0<k$,
the inherited remainder is bounded by $M_Q(1/|h|+1/k)$.
For $1/|h|$ use the second sum for column $-n$ and the first
for column $m$. Reversing their roles for $1/k$ gives the combined
bound $M_Q(1+C_\delta q)^2(1/n+1/m)$.
For a sign-changing column use $E/|i|$ and
bound the scalar Hessian by $M_{\rm aux}$. Even if both columns change sign,
use the error bound for only one of them. The other has $\mathcal A_0$
norm at most $1+C_\delta q$.

In the principal term replace each sign-preserving column in turn
by $T_g e_i$. Each replacement costs at most $C_\delta M_{\rm aux} E/|i|$.
Let $H$ be the largest magnitude of a deleted site, or zero if
there are none. Since $P_i e_i=e_i$,
\[
 \|(I-P_i)(g_i e_i)\|_{\mathcal A_0}
 \le \frac{1+H}{|i|}\,\|g_i-1\|_{\mathcal A_1}.
\]
Indeed, a discarded index $h$ on the opposite half-line or at zero
satisfies $|i|\le|h-i|$, and at a deleted site $|i|\le H+|h-i|$.
Restoring the full columns therefore costs
$C_\delta M_{\rm aux}q(n^{-1}+m^{-1})$. Their convolution gives the
$(n-m)$th Fourier coefficient of $g^{-1}c_Q(\Phi(X);\cdot)g
=c_Q(\Phi(X);\cdot)$, as in Proposition~\ref{prop:global-scalar-pullback}.
The bounds on the first and second $W$ derivatives of $\widehat y'$ give
$C_\delta M_{\rm aux}q_{\rm eff}(n^{-1}+m^{-1})$ for the remaining
chain-rule terms, using $q_{\rm eff}^2\le q_{\rm eff}$ for the term
with two action outputs.

For parameter differences write $K=K^Q\circ\mathcal S$ in normalized
target coordinates.
At a fixed source point, first compare two members of the family at
the same image, then vary the image with the parameter fixed. The
segment between images lies in the smaller target product on angle
lifts. Cauchy's estimate on the margin $\eta$ gives
\[
 \|K\circ\widehat\Phi\|^\kappa
 \le \|K\|^\kappa+
 C\eta^{-1}\|K\|_{\sup}\,\kappa\Lip_{d_P}(\widehat\Phi-\Id).
\]
The first term includes both the supremum and the parameter difference
at a common image. Combining this bound with the two column estimates
gives a factor at most $1+C_\delta q_{\rm eff}$ on $M_Q$, since
$q\le q_{\rm eff}\le1$. The same Cauchy estimate applies to the
evaluated symbol and ordinary derivatives. Differencing the remaining
products one factor at a time gives $C_\delta M_{\rm aux}(E+q_{\rm eff})$
in the weighted norm, proving \eqref{eq:global-tame}.
\end{proof}

For successive ordinary maps, let $M_0$ bound the initial remainder
and choose $M_{\nu+1}$ by \eqref{eq:global-tame} for $\nu=0,\ldots,N-1$.
Each additive term is multiplied by the factors at all subsequent
steps. Using $1+x\le e^x$ gives
\[
 M_N\le
 \exp\!\Bigl(\sum_{\nu<N}C_{\delta_\nu}q_{{\rm eff},\nu}\Bigr)
 \Bigl(M_0+\sum_{\nu<N}C_{\delta_\nu}M_{{\rm aux},\nu}
                        (E_\nu+q_{{\rm eff},\nu})\Bigr).
\]

For the ordinary maps \eqref{eq:frame-triangular},
\eqref{eq:frame-ordinary-coefficients}--\eqref{eq:frame-effective-size}
give the coefficient and displacement bounds with
$Q_{\rm eff}=C_\delta q_{\rm eff}$. The first estimate in
\eqref{eq:frame-map-symbol} gives the column bound, and the wide-strip
estimates immediately preceding it control $U-I$ and $g^{\pm1}-1$.
Proposition~\ref{prop:frame-scalar} and Lemma~\ref{lem:restart-tame-jets}
treat the central shears separately and combine
\eqref{eq:global-tame} on the wide strip with the weighted
estimate for the full signed remainder on the narrower strip.
Section~\ref{sec:cs-majorants} controls the sums.

\subsection{Finite preparation and the change in \texorpdfstring{$h_2$}{h2}}
\label{sec:prepared-generators}

Fix the old stage and the selected site $t$. We estimate one
preparation step of total weight $h\in\{3,4,5,6\}$. Write $F_h$ for
its generator and $\Phi_h$ for the time-one map.
The constants may depend on the old-stage bounds, $t$, the domain
margins and the scalar inverse estimates. They are uniform in the
remaining normal indices and fixed before we choose the amplitude $a$.
For fixed $S$ and $\mathcal F=S\cup\{t\}$, the constant
in \eqref{eq:csinv-holes} is $O(1+t)$ by \eqref{eq:csinv-toeplitz-product}.
Subsection~\ref{sec:prepared-feedback} estimates the error in the
selected frequency slope uniformly for large $t$ in \eqref{eq:feedback-final}.

\subsubsection{Homological equations for the preparation generators}

Write $j$ for the vector of old tangential sites, $(\theta,y)$ for
their angle and action variables, and $(u,v)$ for the coordinate pair
at the selected site $t$, with $\{u,v\}=it$. Set $\xi=(\theta,y,u,v)$.
Let $\mathcal N$ consist of all positive sites except $t$ and
$|j_i|$. This is the set $\mathcal N_t$ of
Subsection~\ref{subsec:prep-analytic-input}. Write $w_{\pm n}$,
$n\in\mathcal N$, for the remaining normal coordinates. We hold the central
parameter $\alpha$ fixed during each flow. The centered momentum is
\[
 M=j\cdot y+uv+S_w,\qquad S_w=\sum_{n\in\mathcal N}w_nw_{-n}.
\]

Give $y,\alpha$ weight two and $u,v,w$ weight one. We seek a generator
$F_h$ commuting with $M$ and homogeneous of total weight $h$.
The projection $\mathcal J_{\rm rem}$ keeps only terms of weight at
most two in $(y,w)$ at fixed $u,v,\alpha$
(see \eqref{eq:prep-grading}--\eqref{eq:prep-jet-range}).
We require $\mathcal J_{\rm rem}F_h=F_h$, so
\begin{equation}\label{eq:gen-actual-list}
 F_h=c_h+y\cdot b_h^{\rm tan}+L_h[w]+\tfrac12 B_h[w,w],\qquad 3\le h\le6.
\end{equation}
The coefficients depend on $\theta,u,v,\alpha$, with $L_h$ a covector
and $B_h$ a symmetric bilinear form on the remaining normals. In
$(u,v,\alpha)$ the weights of $c_h,L_h,b_h^{\rm tan},B_h$ are respectively
$h,h-1,h-2,h-2$.

Assume that the current bounded part $Q$ is momentum invariant
and belongs to $\mathcal C$ of Definition~\ref{def:global-scalar}.
Let $A_h$ be its component of total weight $h$. On the range of
$\mathcal J_{\rm rem}$, the projection $\mathcal P$ retains the
angular means of the scalar and $y$-linear terms of zero charge at $t$.
It also retains the entire coefficient of each $w_nw_{-n}$, including its
dependence on $\theta,u,v,\alpha$. With $N_2$ as in
\eqref{eq:prep-baseline}, we solve the coefficient equations
\[
 (I-\mathcal P)\mathcal J_{\rm rem}\bigl(A_h+\{N_2,F_h\}\bigr)=0,
 \qquad \mathcal PF_h=0 .
\]
The first equation is equivalent to \eqref{eq:prep-homological}
after eliminating the retained term $Z_h$. The normalization sets the mixed diagonal of $B_h$
to zero. The assumptions on $Q$ are imposed on $Q_{\rm in}$ in
Subsection~\ref{subsec:prep-analytic-input} and propagated through
the four steps in the proof of Theorem~\ref{thm:prep-finite}.

For $X=(\xi,w,\alpha)$, the symbol $c_Q(X)\in\mathcal A_0$ is bounded
and holomorphic, and \eqref{eq:global-mixed} reads
\begin{equation}\label{eq:gen-source-global}
 Q_{w_{-n}w_m}(X)=\widehat c_Q(X;n-m)+R^Q_{nm}(X),\qquad
 |R^Q_{nm}(X)|\le C(1/n+1/m).
\end{equation}
We work on a complex product domain with a small $\mathcal A_0$ ball
for $w$ and a positive margin in the old angle strip. On the retained
old parameter set $(P,d_P)$ we use $\sup_P+\kappa\Lip_{d_P}$ with
$\kappa=\kappa_{\rm old}$ for $Q$, its required ordinary derivatives,
$c_Q$, and the normalized array $K^Q$ in $\ell^\infty$.
The common domain has a positive Cauchy margin for finite-variable derivatives.

In $N_2$ the preliminary phase change makes the selected frequency
$\nu_t$ independent of $\theta$. Write the remaining normal frequencies as
$\Omega_n+\vartheta_n(\theta)$. As in Subsection~\ref{subsec:csinv-measure},
$\Omega_n$ denotes the angular mean, written $\overline\Omega_n$ in
Subsection~\ref{subsec:csinv-gauge}.
Each $\vartheta_n$ has zero angular mean and zero spatial charge.
Choose its zero-mean primitive $\beta_n$ under
$\omega\cdot\partial_\theta$ with Fourier support in $\mathcal C_0(j)$.
As in Lemma~\ref{lem:csinv-signed-family}, on a common smaller angle
strip of width $s$ we assume
\[
 \sup_{n\in\mathcal N}\bigl(\|\Omega_n-n^2\|^\kappa
       +\|\vartheta_n\|_s^\kappa+\|\beta_n\|_s^\kappa\bigr)<\infty .
\]
The old-parameter norm also bounds $\omega$ and $\nu_t-t^2$ at the
fixed site $t$.
Suppressing factors of $y_i$ and $\alpha$, which have zero charge,
consider a monomial $u^pv^q\prod_a w_{\sigma_a n_a}$ with at most two
normal factors, where $\sigma_a=\pm1$, and put $\ell=p-q$.
Momentum restricts the angular Fourier indices to the set defined by
\[
 j\cdot k=-\ell t-\sum_a\sigma_a n_a,\qquad |\ell|\le h\le6.
\]
If this set is empty, the coefficient vanishes. Otherwise the set is a
coset of $\mathcal C_0(j)$. The coefficient operator is
\[
 \mathcal L_\lambda=i\omega\cdot\partial_\theta+\lambda+\mu(\theta),
 \qquad
 \lambda=-\ell\nu_t-\sum_a\sigma_a\Omega_{n_a},\qquad
 \mu=-\sum_a\sigma_a\vartheta_{n_a}.
\]
For corresponding coefficients $A,f$ of
$(I-\mathcal P)\mathcal J_{\rm rem}A_h$ and $F_h$,
$A+i\mathcal L_\lambda f=0$, so $\mathcal L_\lambda f=g$ with $g=iA$.
The term $(N_2)_\theta\cdot(F_h)_y$ contributes only to the retained
diagonal. It adds $n^{-1}\partial_\theta\vartheta_n\cdot b_h^{\rm tan}$
to the coefficient of $w_nw_{-n}$, giving a frequency correction
$+\partial_\theta\vartheta_n\cdot b_h^{\rm tan}$.

Apply Lemma~\ref{lem:csinv-signed-family} with $\beta_t=0$ and
$\beta=-\sum_a\sigma_a\beta_{n_a}$. The gauge preserves the coset.
For each coefficient to be eliminated, impose the divisor bound for
$\lambda-k\cdot\omega=-D_k^{\rm av}$ throughout the coset, even for
a truncated source. For $\ell=0$ we use the inherited threshold
$\gamma_{\rm old}$ fixed before $t$ is chosen
(Corollary~\ref{cor:csinv-inherited-cut}). For $0<|\ell|\le6$ we use
$\gamma_t$. Only for scalar and $y$-linear terms with $\ell=0$ do we
omit $k=0$. Then $\beta=0$, and we subtract the angular mean of the
source and choose the zero-mean solution.

Put $\lambda_*=\inf_P|\lambda|$. In Lemma~\ref{lem:csinv-scalar}
take $\lambda_0=-\ell t^2-\sum_a\sigma_a n_a^2$, so $\lambda-\lambda_0$
is uniformly bounded in the old-parameter norm. For $0<s''<s'<s$
choose $0<\delta<\min\{s/3,s-s',(s-s'')/2\}$.
For $g$ on the prescribed coset with the normalization above,
restriction to the smaller strips gives
\begin{align}
 \|\mathcal L_\lambda^{-1}g\|_{s'}^\kappa
 &\le \frac{C_t}{1+\lambda_*}\|g\|_s^\kappa,\notag\\
 \|\mathcal L_\lambda^{-1}g-g/\lambda\|_{s''}^\kappa
 &\le \frac{C_t}{\lambda_*^2}\|g\|_s^\kappa
                      \qquad(\lambda_*\ge1).
 \label{eq:gen-scalar-inverse}
\end{align}
For $\lambda_*<1$ the basic inverse bound gives the first inequality
since $1+\lambda_*<2$. The first inequality in
\eqref{eq:gen-scalar-inverse} controls $b_h^{\rm tan}$ for all $\lambda_*$. Cauchy's estimate for
$\partial_\theta\vartheta_n$ then bounds the retained frequency
correction uniformly in $n$ on a smaller strip.

Corollary~\ref{cor:prep-zero-action} and
Remark~\ref{rem:prep-polynomial-gamma} give the measure estimate for
the divisor conditions above. At the initial stage there are no old
parameters to exclude.

\subsubsection{Coefficient estimates for the generator fields}

We split the linear part of the normal field into blocks according to the
signs of the input and output indices. In each diagonal block we use the magnitudes
$n,m\in\mathcal N$. On these positive indices let $D=\operatorname{diag}(n)$
and let $\mathfrak S_\varrho$ be the space of matrices with finite
two-sided Schur norm weighted by $e^{\varrho|n-m|}$. On signed normal
indices put $D_{\rm abs}e_i=|i|e_i$.
For a spatial symbol $b$ write
\[
 \|b\|_{\mathcal A_{1,\varrho}}
   =\sum_{d\in\mathbb Z}(1+|d|)e^{\varrho|d|}|b_d|,
 \qquad (T_b)_{nm}=b_{n-m}\quad(n,m\in\mathcal N).
\]
In the symbol and Schur sums we take the weighted angular Wiener
norm of Lemma~\ref{lem:csinv-scalar} at the indicated strip width
on each entry before summing. On smaller
domains the estimates below hold also for finite-variable derivatives
of any fixed order, including unscaled $\alpha$ derivatives at fixed $(\xi,w)$.

\begin{lemma}[Normal field blocks and the derivative of the finite component]
\label{lem:gen-coefficients}
Fix $3\le h\le6$. Let $Q\in\mathcal C$ be momentum invariant
with the domain and old-parameter bounds of \eqref{eq:gen-source-global}
and the paragraph following it. Assume the frequency, primitive
and divisor bounds used in \eqref{eq:gen-scalar-inverse} on the
specified strips and momentum cosets. Let $F=F_h$ in
\eqref{eq:gen-actual-list} solve the preceding coefficient equations
with $\mathcal PF_h=0$.
For $n\ne m$, let $A^{(h)}_{nm}$ be the component of weight $h-2$ in
$u,v,\alpha$ of $\partial_{w_{-n}}\partial_{w_m}Q$ at $y=w=0$, with
its full $\theta$-dependence. Thus $A^{(h)}_{nm}$ is the coefficient
of $w_{-n}w_m$ in the projected source of weight $h$. For $d\ne0$ set
\[
 a_d^{(h)}=\lim_{m\to\infty}A^{(h)}_{m+d,m},\qquad
 b_d=-\frac{a_d^{(h)}}{2d},\qquad b_0=0 .
\]
The limit along remaining normal pairs exists in the old-parameter
norm and equals the part of weight $h-2$ in $\widehat c_Q(X;d)$
at $y=w=0$.

Write $B_{nm}=\partial_{w_{-n}}\partial_{w_m}F$ and let $V^+=iDB$
be the block of the normal field on positive modes.
On a smaller angular strip, for some $\varrho>0$,
\begin{equation}\label{eq:gen-matrix-class}
 V^+=T_b+E,\qquad
 \|b\|_{\mathcal A_{1,\varrho}}+\|V^+\|_{\mathfrak S_\varrho}
       +\|ED\|_{\mathfrak S_\varrho}+\|DE\|_{\mathfrak S_\varrho}<\infty .
\end{equation}
The block on negative modes has entries
$V^-_{-n,-m}=-b_{m-n}+E^-_{-n,-m}$, with
$DE^-,E^-D\in\mathfrak S_\varrho$.
The blocks mapping positive indices to negative indices and conversely
have entries $O_t(e^{-\varrho(n+m)})$. The affine normal forcing
has entries $O_t(e^{-\varrho n})$.
If the source is real on the real phase space, then
$b_{-d}=-\overline{b_d}$ there, so $b(x)$ is purely imaginary for real $x$.
The mixed Hessian satisfies
\begin{equation}\label{eq:gen-hessian-gain}
 \|DB\|_{\mathfrak S_\varrho}+\|BD\|_{\mathfrak S_\varrho}<\infty .
\end{equation}
On a fixed normal ball the derivative of the finite component
$X_F^\xi$ in a signed normal direction $z$ satisfies
\begin{equation}\label{eq:gen-low-covector}
 |D_w X_F^\xi(\xi,w,\alpha)[z]|
       \le C_t\|D_{\rm abs}^{-1}z\|_{\mathcal A_0}
\end{equation}
in the fixed Cartesian scales of the old stage.
\end{lemma}

\begin{proof}
\emph{Decay of the mixed coefficients.}
At $y=w=0$, Cauchy's estimate in $u,v,\alpha$ bounds the part of weight
$h-2$ of $R^Q_{nm}$ in \eqref{eq:gen-source-global} by $C_t(1/n+1/m)$
in the old-parameter norm. Taking $n=m+d$ and letting $m\to\infty$
gives the asserted limit.

Fix a monomial $u^pv^q\alpha^r$ of weight $p+q+2r=h-2$ and write
$\ell=p-q$, $d=n-m\ne0$. In the mixed-block calculation $A_{nm},a_d,B_{nm}$
denote the coefficients of this monomial in the source, its symbol
and the mixed Hessian of $F$, respectively. Momentum gives
$j\cdot k+\ell t=d$ for every angular Fourier mode of $A_{nm}$.
Passing to the fixed-shift limit shows that $a_d$ and $A_{nm}-a_d$
have the same Fourier support restriction. With
$J=\max(1,\|j\|_\infty)$, and $J=1$ when there are no old sites,
we have $|k|_1\ge (|d|-6t)_+/J$.
Choose $\sigma,\delta_1>0$ so that the source bounds hold on the
strip of width $s+\sigma+\delta_1$. The factor $e^{-\sigma|k|_1}$
is summable over the old angular indices. For $c=\delta_1/J$ we have
$e^{-\delta_1|k|_1}\le e^{6tc}e^{-c|d|}$. Absorbing $e^{6tc}$ into
$C_t$, we obtain at width $s$
\[
 \|A_{nm}\|_s^\kappa+\|a_d\|_s^\kappa\le C_t e^{-c|d|},\qquad
 \|A_{nm}-a_d\|_s^\kappa
        \le C_t(1/n+1/m)e^{-c|d|}.
\]
The second estimate uses the uniform bound on the normalized remainder
for all pairs, also for differences of old parameters. The inverse
estimates \eqref{eq:gen-scalar-inverse} now apply from $s$ to $s'$ and $s''$.

\emph{The two diagonal blocks.}
Put $S=n+m$. The zeroth-order coefficient of $\mathcal L_\lambda$ is
$\lambda+\mu(\theta)$, where $\lambda=\Omega_n-\Omega_m-\ell\nu_t=dS+e$,
$\|e\|^\kappa\le C_t$ and $\mu=\vartheta_n-\vartheta_m$.
The coefficient equation gives
\[
 A_{nm}+i\mathcal L_\lambda B_{nm}=0,\qquad
 V^+_{nm}=in B_{nm}=-n\mathcal L_\lambda^{-1}A_{nm}.
\]
On the coset $j\cdot k=d-\ell t$, apply the entrywise calculation
in the proof of Proposition~\ref{prop:csinv-critical} with $h$ replaced
by $S$ and $\Delta$ by $e=(\Omega_n-n^2)-(\Omega_m-m^2)-\ell\nu_t$.
If $S|d|\ge2(1+\sup_P|e|)$, then $\lambda_*\ge S|d|/2$. Since
$2nd-\lambda=d^2-e$, we obtain
\[
 \frac n\lambda-\frac1{2d}=\frac{d^2-e}{2d\lambda},\qquad
 S\Big\|\frac n\lambda-\frac1{2d}\Big\|^\kappa\le C_t .
\]
For the parameter differences the last bound follows from
$\kappa\Lip_{d_P}(n/\lambda)\le n\kappa\Lip_{d_P}(e)/\lambda_*^2$.
Since $Sn/\lambda_*^2\le4/d^2$, the second estimate in
\eqref{eq:gen-scalar-inverse} gives
\[
 S\bigl\|V^+_{nm}+A_{nm}/(2d)\bigr\|_{s''}^\kappa
       \le C_t\|A_{nm}\|_s^\kappa .
\]
For the remaining pairs $S$ is bounded in terms of $t$ and the
old-stage bounds, so the basic inverse estimate gives the same inequality.

Let $N=\max(n,m)$. Since
$N(1/n+1/m)/|d|=2/|d|+1/\min(n,m)\le3$, the source remainder bound
and the last display give, after summing the finitely many monomials,
\[
 N\|E_{nm}\|_{s''}^\kappa
   =N\|V^+_{nm}-b_{n-m}\|_{s''}^\kappa\le C_t e^{-c|n-m|}.
\]
On the diagonal $B_{nn}=0$ by the normalization of the generator.
For $0<\varrho<\varrho'<c$, summation along rows and columns gives
the bounds in \eqref{eq:gen-matrix-class} even at width $\varrho'$.
Symmetry of the Hessian and the factors $\pm in$ in the field give
\[
 V^-_{-n,-m}=-in B_{mn}=-\frac nm V^+_{mn},\qquad
 E^-_{-n,-m}=-\frac nm E_{mn}-\frac{n-m}{m}b_{m-n}.
\]
Since $n/m,m/n\le1+|n-m|$, the loss from $\varrho'$ to $\varrho$
absorbs the additional powers of $|n-m|$ in both weighted Schur sums
for $DE^-$ and $E^-D$. It also bounds $BD=-iD^{-1}V^+D$, while
$DB=-iV^+$. For a real source, conjugation interchanges $p$ and $q$
and reverses $d$. On the real slice this gives
$a_{-d}^{(h)}=\overline{a_d^{(h)}}$ and hence
$b_{-d}=-\overline{b_d}$.

\emph{Linear and same-sign quadratic terms.}
Testing the first two derivatives of $Q$ at $w=0$ on coordinate vectors
gives uniform source bounds by Cauchy's estimate on the full normal ball.
Momentum gives the same exponential estimate as above with $|d|$
replaced by $n$ or $n+m$, respectively. Applying \eqref{eq:gen-scalar-inverse} on the corresponding
coset preserves this decay on a smaller strip. Since $\varrho<c$,
the decay at rate $\varrho$ persists after multiplication by the
normal index in the vector field or by any fixed power of the indices.
The same estimates hold for
parameter differences and, by Cauchy's estimate on smaller domains,
for fixed finite-variable derivatives. In particular, a term $uvL[w]$
has selected charge zero and uses the inherited nonresonance condition
for one remaining normal factor with threshold $\gamma_{\rm old}$
(Corollary~\ref{cor:csinv-inherited-cut}).

\emph{The finite component.}
Each component of $D_wX_F^\xi[z]$ is a sum of a linear covector
applied to $z$ and a bilinear term $C[w,z]$. The linear covector is
exponentially localized. The matrix $C$ is a finite linear combination
of finite-variable derivatives of the full signed normal Hessian of $F$.
For the two mixed blocks, \eqref{eq:gen-hessian-gain} bounds the
column weight of $B$ and of its transpose. For the two same-sign blocks
the decay in the sum of the index magnitudes gives the same bound.
Consequently $\sup_{i,j}|j|\,|C_{ij}|\le C_t$ on the signed indices, and
\[
 |C[w,z]|\le \sup_{i,j}\bigl(|j|\,|C_{ij}|\bigr)
        \|w\|_{\mathcal A_0}\|D_{\rm abs}^{-1}z\|_{\mathcal A_0}.
\]
The localized covector satisfies the corresponding linear estimate.
This proves \eqref{eq:gen-low-covector}.
\end{proof}

\subsubsection{The Cartesian preparation flows}

Here $s$ denotes real flow time. Equations
\eqref{eq:gen-flow-frame}--\eqref{eq:gen-flow-pairs} verify the derivative
hypotheses of Proposition~\ref{prop:global-scalar-pullback}, while the
Sobolev bounds are used to prove the field identity \eqref{eq:gen-product-field-pullback}.

\begin{theorem}[Reciprocal profiles of the normal derivative]
\label{thm:gen-flow}
For $F_h$ as in Lemma~\ref{lem:gen-coefficients}, write
$\Phi^s=\Phi_{F_h}^s$, so $\Phi_h=\Phi^1$. For $|s|\le1$, the flow maps
a smaller Cartesian product domain into a larger one.
For initial data $X=(\xi,w,\alpha)$ with $w$ in
the small $\mathcal A_0$ ball, write $\xi_s(X)$ and $w_s(X)$ for the
finite and normal components of the flow at fixed $\alpha$.
With $b$ from \eqref{eq:gen-matrix-class}, put
\[
 G_s(X)=\exp\!\left(\int_0^s b(\xi_\tau(X),\alpha)\,d\tau\right).
\]
The normal profile $G_s$ and its pointwise reciprocal $G_s^{-1}$
are uniformly bounded in $\mathcal A_1$. For each remaining $n>0$,
\begin{align}
 D_w w_s e_{\pm n}
  &=P_{\mathcal N}(G_s^{\pm1}e_{\pm n})+O_{\mathcal A_0}(n^{-1}),\notag\\
 D_w\xi_s e_{\pm n}&=O(n^{-1}),\qquad
 D_wG_s[e_{\pm n}]=O_{\mathcal A_0}(n^{-1}).
 \label{eq:gen-flow-frame}
\end{align}
Here $P_{\mathcal N}$ projects onto the remaining normal modes of both signs.
Both the $\mathcal A_1$ bounds and the estimates in \eqref{eq:gen-flow-frame}
hold uniformly in $s,X$ in the norm $\sup_P+\kappa\Lip_{d_P}$.
On a smaller source with positive Cauchy margin, for all signed
remaining indices $j,k$ we have
\begin{equation}\label{eq:gen-flow-pairs}
 \|D_w^2\Phi^s[e_j,e_k]\|\le C(1/|j|+1/|k|)
\end{equation}
in the full target norm (finite coordinates and $\mathcal A_0$) and
in the same old-parameter norm. Each fixed number of additional phase
derivatives in unit directions satisfies the same bound on a smaller
domain, with a constant depending on the order and the margin.

The same vector field defines local flows on products with normal
factor $\mathcal W_\beta$ for $0\le\beta<\varrho$ or $h^{-\sigma}$
for $0<\sigma<1/2$. The flows agree on common domains. For each fixed
$p>1/2$, the forward and backward maps and their differentials are
bounded on smaller products with normal factors $h^p$ and $h^{p-1}$,
including the finite outputs. On the forward image,
$(D\Phi^s(X))^{-1}=D\Phi^{-s}(\Phi^s(X))$.
For each choice of spaces the domains and bounds are fixed before
the amplitude $a$ in \eqref{eq:prep-polar} is chosen. This includes
derivatives of any fixed order in $\xi$ and unscaled $\alpha$
derivatives at fixed $(\xi,w)$ on smaller domains.
\end{theorem}

\begin{proof}
\emph{Local existence at fixed $t$.}
The vector field has the form
\[
 \dot\xi=Z(\xi,w,\alpha),\qquad
 \dot w=V(\xi,\alpha)w+a_F(\xi,\alpha),\qquad \dot\alpha=0,
\]
where $V$ is the full signed normal matrix and $Z$ is at most
quadratic in $w$. Lemma~\ref{lem:gen-coefficients} bounds the field
coefficients on the fixed Cartesian domain. Give $u,v,w$ radius $r$
and $y,\alpha$ radius $r^2$, keeping a fixed angular margin.
By weighted homogeneity the angle velocities are $O(C_t r^{h-2})$,
the old-action velocities are $O(C_t r^h)$, and the velocities of
$u,v,w$ are $O(C_t r^{h-1})$. The relative size is therefore
$O(C_t r^{h-2})$. For small $r$ the flow exists for $|s|\le1$ from
an inner domain into an intermediate one with a positive margin in
the outer domain. The margins can also accommodate the return flow.

\emph{Derivatives in the directions $e_{\pm n}$.}
Along the trajectory write $b_s=b(\xi_s,\alpha)$. Both $G_s$ and
$G_s^{-1}$ are bounded in the Banach algebra $\mathcal A_1$.
For input $e_n$ with $n\in\mathcal N$, let $\psi_{s,n}=G_s e_n$,
$c_s=P_{\mathcal N}\psi_{s,n}$ and write the variational column as
$(\delta\xi_s,\delta w_s)=(\zeta_s,c_s+r_s)$. Then
$U_s=(\zeta_s,r_s)$ has zero initial value and satisfies
\[
 \dot U_s=A_sU_s+f_{s,n},\qquad
 f_{s,n}=(D_w Z[c_s],\,Vc_s-\dot c_s),
\]
where $A_s$ is the differential of the $(\xi,w)$ vector field at the
trajectory, with $\alpha$ fixed. Since
$n\le |k|(1+|k-n|)$ for $k\ne0$,
$\|D_{\rm abs}^{-1}c_s\|_{\mathcal A_0}\le\|G_s\|_{\mathcal A_1}/n$.
The inverse weight in \eqref{eq:gen-low-covector} therefore gives
$|D_wZ[c_s]|\le C/n$ for the finite component of the forcing.

Let $P_+$ and $P_-$ project onto the positive and negative remaining
modes. If $H$ is the largest deleted positive site (zero if there
is none), then
\[
 \|(I-P_+)(f e_n)\|_{\mathcal A_0}
      \le \frac{1+H}{n}\|f\|_{\mathcal A_1}.
\]
Indeed, each omitted index $k$ is nonpositive or deleted, and
$n\le(1+H)(1+|k-n|)$. In particular $P_-\psi_{s,n}=O_{\mathcal A_0}(1/n)$,
so the bounded matrix $V$ sends this part to $O_{\mathcal A_0}(1/n)$.
On $P_+\psi_{s,n}$, the bounds for $ED$ and $V_{-+}D$ from
Lemma~\ref{lem:gen-coefficients} give the same error, since
$\|D^{-1}P_+\psi_{s,n}\|_{\mathcal A_0}\le\|G_s\|_{\mathcal A_1}/n$.
Here $V_{-+}$ is the block from positive inputs to negative outputs.
It remains to compare $P_+(b_sP_+\psi_{s,n})$ with
$\dot c_s=P_{\mathcal N}(b_s\psi_{s,n})$. Their difference is
\[
 -P_+\bigl(b_s(I-P_+)\psi_{s,n}\bigr)-P_-(b_s\psi_{s,n}).
\]
The tail estimate applied to $G_s$ and to $b_sG_s$, respectively,
bounds both terms by $C/n$. Hence $\|f_{s,n}\|\le C/n$, and
Gronwall's inequality gives $|\zeta_s|+\|r_s\|_{\mathcal A_0}\le C/n$.
For input $e_{-n}$ take $\psi_{s,-n}=G_s^{-1}e_{-n}$ and interchange $P_+$ and
$P_-$. Since $(-n)-(-m)=m-n$, the negative block has symbol $-b_s$
in signed indices. Use the bounds for $E^-D,V_{+-}D$.
This proves the estimates for $D_w w_s$ and $D_w\xi_s$ in
\eqref{eq:gen-flow-frame}.

\emph{Dependence on the old parameters.}
For $\eta,\eta'\in P$, start both flows at the same $X$ and use
compatible angle lifts. For any quantity $Y$ along the two flows,
write $\Delta Y=Y_\eta-Y_{\eta'}$. Set $z_s=(\xi_s,w_s)$.
Comparing the vector fields first at a common
phase point and then along the segment between the lifted trajectories
gives, by Gronwall,
$\kappa\|\Delta z_s\|\le C d_P(\eta,\eta')$.
The exponential formula gives the same bound for $\Delta G_s^{\pm1}$
in $\mathcal A_1$. Applying the trajectory comparison to $DX_{F_h}$
on the common target with its Cauchy margin gives
$\kappa\|\Delta A_s\|\le C d_P(\eta,\eta')$ in operator norm.
In $f_{s,n}$ the derivative $D_wZ$ is affine in $w$. Its weighted bound
and those for the normal field blocks hold under parameter differences
and finite-variable differentiation by Lemma~\ref{lem:gen-coefficients}.
The tail estimate applies to $\Delta G_s$ and $\Delta(b_sG_s)$,
and likewise to their negative-input counterparts. Thus
$\kappa\|\Delta f_{s,n}\|\le C d_P(\eta,\eta')/n$.
Subtracting the equations for $U_s$ adds the forcing
$(\Delta A_s)U_{s,\eta'}$, which has the same bound after
multiplication by $\kappa$. Gronwall gives
$\kappa\|\Delta U_s\|\le C d_P(\eta,\eta')/n$ for both input signs.

\emph{Profile and second derivatives.}
For a signed remaining index $k$, differentiation of the exponential gives
\[
 D_wG_s[e_k]=G_s\int_0^s
 D_\xi b(\xi_\tau,\alpha)[D_w\xi_\tau e_k]\,d\tau .
\]
The estimate for $D_w\xi_\tau e_k$ bounds this derivative by
$C/|k|$ in $\mathcal A_1\subset\mathcal A_0$, including differences
in the old parameters.
The reciprocal satisfies
$D_w(G_s^{-1})=-G_s^{-2}D_wG_s$.
Put $H_{+,s}=G_s$, $H_{-,s}=G_s^{-1}$. For a signed index $j$ let
$R_{j,s}=D_w\Phi^s[e_j]-(0,P_{\mathcal N}(H_{\operatorname{sgn}j,s}e_j))$
be the full column remainder. Then
\[
 D_w^2\Phi^s[e_j,e_k]=D_wR_{j,s}[e_k]
  +(0,P_{\mathcal N}((D_wH_{\operatorname{sgn}j,s}[e_k])e_j)).
\]
On a smaller source Cauchy's estimate gives $C/|j|$ for the first
term, since $\|e_k\|_{\mathcal A_0}=1$. The profile derivative gives
$C/|k|$ for the second. The same estimates apply to parameter
differences on the common domain. This proves \eqref{eq:gen-flow-pairs}.
Further Cauchy estimates give the asserted fixed-order derivatives,
using the margin in the disk for $\alpha$ when differentiating in
the unscaled parameter.

\emph{Weighted spaces and inverse maps.}
The exponentially weighted column sums of $V$ and the localization
of $a_F$ bound the normal component on $\mathcal W_\beta$.
The embedding $\mathcal W_\beta\subset\mathcal A_0$ gives the bound
for the finite component. The matrix $V$ acts boundedly on $h^q$ for each
fixed $q\in\mathbb R$. Indeed, in the blocks $V^+,V^-$ that preserve
the sign of the index, the ratios $n/m,m/n\le1+|n-m|$ allow us to
apply Schur's test after conjugation by the Sobolev weights.
The blocks $V_{+-},V_{-+}$ that reverse the sign decay exponentially
in $n+m$, and $a_F$ belongs to every fixed Sobolev space.

Let $C[w,z]$ be the bilinear form associated with a quadratic term
in the finite field. Its matrix is a finite linear combination of
finite-variable derivatives of the full signed normal Hessian of $F_h$.
Its ordinary Schur bound suffices for $q\ge0$.
For $q=-\sigma$, $0<\sigma<1/2$, we must bound $C[w,z]$ with both
$w$ and $z$ in $h^{-\sigma}$. We therefore estimate the Schur norm of
$D_{\rm abs}^\sigma C D_{\rm abs}^\sigma$. On the two mixed blocks,
$|i|^\sigma|j|^\sigma\le\max(|i|,|j|)$, so the two bounds in
\eqref{eq:gen-hessian-gain} control the weighted Schur sums for the
mixed Hessian and its transpose. On the two same-sign blocks,
exponential decay in $|i|+|j|$ absorbs both weights. Schur's test gives
\[
 |C[w,z]|\le C_t\|w\|_{h^{-\sigma}}\|z\|_{h^{-\sigma}} .
\]
The localized linear covectors obey the corresponding linear bound.
These estimates also hold for the required coefficient derivatives
and parameter differences. They define the full vector field directly
on $h^q$ for $q>-1/2$, in particular for $q=p,p-1$ when $p>1/2$.
The $h^p$ source ball can be taken inside the $\mathcal A_0$ domain.

On each of these products the same weighted scaling and variational
equations give bounded flows and differentials for both signs of time.
Uniqueness identifies the flows on their common domains and gives
$\Phi^{-s}(\Phi^s(X))=X$ on the inner source. The trajectory comparison
and Cauchy's formula for parameter differences give the differential
bounds on smaller domains in the old-parameter norm. Finally,
$M\circ\Phi^s=M$ on regular data by momentum invariance. By continuity
this identity holds on the common $h^0$ domain.
\end{proof}

\emph{Example (the zero diagonal condition).}
An $O(n^{-1})$ bound on the diagonal Hessian alone does not imply
\eqref{eq:gen-flow-frame}. Consider the quadratic Hamiltonian
$(\pi/2)\sum_{n\in\mathcal N}(-1)^n w_nw_{-n}/n$.
This example lies outside the range $3\le h\le6$. Its mixed
Hessian has diagonal entries $(\pi/2)(-1)^n/n$. The time-one multipliers on the positive modes alternate between $i$ and $-i$
along the cofinite set $\mathcal N$. A common profile $G$ in
\eqref{eq:gen-flow-frame} would give diagonal entries
$\widehat G(0)+O(n^{-1})$ at each fixed phase point.

\subsubsection{Bounded dispersion increments}

With the old sites in action--angle coordinates and the selected pair in
Cartesian coordinates, the reference dispersion of \eqref{eq:coord-exact-bo}
takes the form
\[
 h_2=h_2^{\rm low}(\xi)+\sum_{n\in\mathcal N}n w_nw_{-n},
 \qquad h_2^{\rm low}=\sum_i j_i^2y_i+tuv+\text{constant}.
\]
Since the normal sum may diverge on $\mathcal A_0$, we first extend
the bracket $\{h_2,F_h\}$ to the Wiener ball and then integrate it
along the flow.

For the field estimates at fixed $\alpha$, write
$E_p=\mathbb C^{2d_\theta+2}\times h^p$ in local coordinates,
where $d_\theta$ is the number of old angles, the finite variables are
$\xi=(\theta,y,u,v)$ and $h^p$ is taken on the remaining signed modes.

\begin{proposition}[The bracket of the reference dispersion with a preparation generator]
\label{prop:gen-dispersion}
Let $F=F_h$ be a homological solution of weight $3\le h\le6$ from
Lemma~\ref{lem:gen-coefficients}. For finitely supported normal data
define $Q_F=\{h_2,F\}=d h_2[X_F]$. It has a unique bounded holomorphic
extension to the product of a fixed smaller finite-variable domain and
a small normal ball in $\mathcal A_0$.
Its holomorphic principal symbol $c_{Q_F}(\xi,\alpha;x)$ satisfies
\begin{equation}\label{eq:gen-dispersion-symbol}
 \langle c_{Q_F}\rangle_x=0,\qquad
 (Q_F)_{w_{-n}w_m}=\widehat c_{Q_F}(n-m)
                       +O(1/n+1/m)
\end{equation}
for all $n,m\in\mathcal N$, with $(Q_F)_{w_{-n}w_n}=0$ for each $n$.
With $D_x=-i\partial_x$ and the projected source coefficients
$a_d^{(h)}$ of Lemma~\ref{lem:gen-coefficients},
\[
 c_{Q_F}=2D_x b,
 \qquad \widehat c_{Q_F}(d)=2d b_d=-a_d^{(h)}\quad(d\ne0).
\]
These estimates hold in the weighted parameter norm of
Lemma~\ref{lem:csinv-scalar}, also for derivatives of any fixed
order in $\xi$ and $\alpha$ on smaller domains.

For each fixed $0\le\rho<\varrho$, with $\varrho$ as in
Lemma~\ref{lem:gen-coefficients}, the mixed Hessian on this domain has
the decomposition
\[
 (Q_F)''_{-+}=T_{c_{Q_F}}+R_F,\qquad R_F\in\mathcal I_\rho,
\]
and the same-sign Hessian blocks belong to $\mathcal I_\rho$.

For each fixed $p>1/2$, take a smaller product in $E_p$ whose normal
ball lies in the stated $\mathcal A_0$ ball. Then $X_{Q_F}$ is bounded
and holomorphic from this product into $E_{p-1}$. The field bound
holds in $\sup_P+\kappa\Lip_{d_P}$, also for derivatives of any
fixed order in $\xi$ and $\alpha$ on smaller Cartesian domains.
\end{proposition}

\begin{proof}
The finite part $\{h_2^{\rm low},F\}$ differentiates only the
finite-variable coefficients.  Its quadratic normal coefficient
inherits \eqref{eq:gen-hessian-gain} and has zero principal symbol.
Its pure finite part is bounded, and its linear coefficients remain
exponentially localized.

In the bracket of the normal part of $h_2$ with $F$, the coefficient
of $w_{-n}w_m$ is $C_{nm}=i(n^2-m^2)B_{nm}$. For $d=n-m$ we have
$(n^2-m^2)/n=2d-d^2/n$. Substituting $V^+_{nm}=inB_{nm}=b_d+E_{nm}$ gives
\[
 C_{nm}-2d b_d
 =\left(2d-\frac{d^2}{n}\right)E_{nm}-\frac{d^2}{n}b_d .
\]
By \eqref{eq:gen-matrix-class}, both $\max(n,m)|E_{nm}|$ and $|b_d|$
are bounded by $Ce^{-\varrho|d|}$. Since $\max(n,m)/n\le1+|d|$,
multiplying the right side by $\max(n,m)e^{\rho|d|}$ gives a bound
of $C(1+|d|)^3 e^{-(\varrho-\rho)|d|}$. For $\rho<\varrho$ this
is summable in $d$ and controls both Schur sums. Together with \eqref{eq:gen-hessian-gain} for the finite
bracket, it gives \eqref{eq:gen-dispersion-symbol} for every pair
and $R_F\in\mathcal I_\rho$. On the diagonal the multiplier
$n^2-m^2$ vanishes. The finite bracket also has zero mixed diagonal,
since $B_{nn}\equiv0$ as a function of the finite variables.

For $\sigma=\pm1$ the bracket with the normal part of $h_2$
multiplies $w_{\sigma n}w_{\sigma m}$
by $-i\sigma(n^2+m^2)$ and $w_{\sigma n}$ by $-i\sigma n^2$.
Exponential localization in $n+m$ or $n$ absorbs these factors
after a fixed width loss. In particular the same-sign blocks belong
to $\mathcal I_\rho$. The resulting polynomial of degree at most two
in $w$ defines a bounded holomorphic scalar on the stated product,
with ordinary derivative bounds on smaller products. It agrees with
$d h_2[X_F]$ on finitely supported normal data, which are dense in
the normal ball. Its principal symbol $2D_x b$ has zero spatial mean
for every $(\xi,\alpha)$ in the domain.

For the field estimate, the mixed coefficient $C_{nm}$ satisfies
\begin{equation}\label{eq:gen-dispersion-field-matrix}
 |C_{nm}|
 \le |n-m|(2+|n-m|)|V^+_{nm}|,\qquad
 \|C\|_{\mathfrak S_\eta}
 \le C_{\varrho-\eta}\|V^+\|_{\mathfrak S_\varrho},
 \quad 0<\eta<\varrho.
\end{equation}
Indeed $(n^2-m^2)/n=(n-m)(1+m/n)$ and
$m/n\le1+|n-m|$. Let $C^{\rm full}$ be the sum of $C$ and the mixed
coefficient matrix of the finite bracket. The latter satisfies the
weighted Schur bound because \eqref{eq:gen-hessian-gain} holds for
the finite-variable derivatives of $B$. Indexed by the magnitudes
of the modes, the two field blocks that preserve the sign
are $iDC^{\rm full}$ and $-iD(C^{\rm full})^{\mathsf T}$.
The algebraic transpose preserves the two-sided weighted Schur norm.
Conjugating by the $h^p$ weights costs at most
$(1+|n-m|)^{|p|}$ in each entry, which the exponential weight absorbs.
Thus, for $A=C^{\rm full}$ or $(C^{\rm full})^{\mathsf T}$,
\begin{equation}\label{eq:gen-dispersion-one-loss}
 \|DAw\|_{h^{p-1}}=\|Aw\|_{h^p}
 \le C_{p,t}\|w\|_{h^p}.
\end{equation}
Exponential decay of the same-sign and linear coefficients absorbs
the normal index in the field. The finite field components are
finite-variable derivatives of polynomials of degree at most two in $w$.
Thus the entire field is holomorphic with values in the target
product space. The same coefficient estimates and fixed-domain
Cauchy estimates apply to derivatives in $\xi$ and $\alpha$
and to differences at a common phase point for each pair of old parameters.
\end{proof}

\begin{theorem}[Dispersion increment under a finite composition]
\label{thm:gen-dispersion-history}
Hold $\alpha$ fixed along each flow. Let
$\chi=\Phi_{K_1}^1\circ\cdots\circ\Phi_{K_L}^1$
be a single preparation step or a finite composition of preparation
flows and auxiliary maps, indexed in the order in which we pull back
the Hamiltonian. Here $\Phi_{K_\ell}^s$ is the flow of $K_\ell$.
The auxiliary maps in \S\ref{subsec:finite-preparation-repairs}
are the rotation of the selected pair, the translation of the old
actions and the $B$ shear in the old angles. Their generators depend
only on $(\xi,\alpha)$, so these maps fix $w$. Measure their
coefficients in the same old-parameter norm. Fix nested Cartesian domains and a common
disk for $\alpha$ before choosing the amplitude $a$ of the selected
mode. Require a positive target margin for each partial flow.

Set $\chi_{L+1,1}=\mathrm{Id}$ and
$\chi_{\ell,s}=\Phi_{K_\ell}^s\circ\chi_{\ell+1,1}$ for $\ell=L,\ldots,1$.
Thus the map with index $L$ acts first on points.
With $Q_{K_\ell}=\{h_2,K_\ell\}$,
define the dispersion increment on the Cartesian product $\mathcal D$
with normal ball in $\mathcal A_0$ by
\begin{equation}\label{eq:gen-exact-history}
 \Delta_\chi(z):=\sum_{\ell=1}^L\int_0^1
                       Q_{K_\ell}\bigl(\chi_{\ell,s}(z)\bigr)\,ds .
\end{equation}
\textup{(i)} For $z\in\mathcal D$ with $w\in\mathcal A_0\cap h^{1/2}$,
$\Delta_\chi(z)=h_2(\chi(z))-h_2(z)$.

\textup{(ii)} On all of $\mathcal D$, $\Delta_\chi$ is bounded and
holomorphic, including in $\alpha$ on the common disk.
It belongs to $\mathcal C$ of
Definition~\ref{def:global-scalar} and its principal symbol has zero
spatial mean. In particular,
\begin{equation}\label{eq:gen-history-diagonal}
 \sup_{z\in\mathcal D,\ n\in\mathcal N}
   \bigl|n\,\partial_{w_{-n}}\partial_{w_n}\Delta_\chi(z)\bigr|<\infty .
\end{equation}
The normalized diagonal remainder $(d_n(\Delta_\chi))_{n\in\mathcal N}$
is holomorphic from $\mathcal D$ into $\ell^\infty$.

\textup{(iii)} For every fixed $p>1/2$, the full field $X_{\Delta_\chi}$
is bounded and holomorphic from a smaller source product in $E_p$
into $E_{p-1}$.

The scalar, diagonal and field estimates hold in
$\sup_P+\kappa\Lip_{d_P}$, also for derivatives of any fixed order
in $\xi$ and $\alpha$ on strictly smaller domains. The constants are fixed before choosing $a$.
\end{theorem}

\begin{proof}
\emph{(i) Identity on the intersection.}
Take $z\in\mathcal D$ with $w\in h^{1/2}$. Along the finite
coordinates of its $\mathcal A_0$ trajectory, the affine normal
equation of Theorem~\ref{thm:gen-flow} has bounded coefficients and
forcing on $\mathcal A_0$ and on $h^{1/2}$. Solving this equation on
their intersection with the sum norm gives the same trajectory by
uniqueness in $\mathcal A_0$. In particular it is $C^1$ in
$h^{1/2}$. Each auxiliary map fixes the remaining normals.
The normal differential $d_wh_2(w)\in h^{-1/2}$ pairs continuously
with $X^w_{K_\ell}\in h^{1/2}$. Since Fourier truncations converge in
$\mathcal A_0$ and $h^{1/2}$ and the affine normal field is continuous on $h^{1/2}$,
$d h_2[X_{K_\ell}]=Q_{K_\ell}$ holds on the intersection. Integration along the
$\ell$th flow gives
\[
 \int_0^1 Q_{K_\ell}(\chi_{\ell,s}(z))\,ds
   =h_2(\chi_{\ell,1}(z))-h_2(\chi_{\ell+1,1}(z)),
\]
because $\chi_{\ell,0}=\chi_{\ell+1,1}$. Summing gives the asserted identity on this intersection.

\emph{(ii) Extension and mixed Hessian.}
On all of $\mathcal D$, Proposition~\ref{prop:gen-dispersion} bounds
the integrand for each preparation flow. At fixed $\alpha$ each auxiliary map
has a finite-variable generator and acts as the identity on the
normals. Its normal profile is one, and its integrand
$\{h_2^{\rm low},K_\ell\}$ has zero normal symbol.
For the other factors, Theorem~\ref{thm:gen-flow} gives the reciprocal
profiles and the parameter bounds. Apply
Proposition~\ref{prop:global-scalar-pullback} one factor at a time on
the nested domains. The common margins give uniform Cauchy bounds
for the derivatives of the integrands in \eqref{eq:gen-exact-history}
on smaller products, so we may differentiate under the integrals.
Each pullback changes only the phase argument of the symbol and leaves
$x$ fixed. Thus
\[
 c_{\Delta_\chi}(z;x)=\sum_{\ell=1}^L\int_0^1
       c_{Q_{K_\ell}}\bigl(\chi_{\ell,s}(z);x\bigr)\,ds .
\]
The pullbacks preserve the zero spatial mean of each symbol,
although their mixed diagonals need not vanish. The remainder bound
in \eqref{eq:global-mixed} is uniform in $s$ in
the old-parameter norm.
Thus $(\Delta_\chi)_{w_{-n}w_n}=R^{\Delta_\chi}_{nn}$ and
$n|R^{\Delta_\chi}_{nn}|\le 2M_{\Delta_\chi}$ by
Definition~\ref{def:global-scalar}. This gives
\eqref{eq:gen-history-diagonal}. Corollary~\ref{cor:global-diagonal}
gives holomorphy of the normalized diagonal remainder into $\ell^\infty$.
Cauchy's formula gives the derivative bounds on smaller products,
also for parameter differences. By density of finitely supported
normal data, $\Delta_\chi$ is the unique continuous extension of the
dispersion difference to $\mathcal D$.

\emph{(iii) The pulled-back field.}
For fixed $p>1/2$ and $\alpha$, take a common smaller source in $E_p$.
Let $\Phi$ be any partial composition and $J=d\Phi(z)$.
By Theorem~\ref{thm:gen-flow} and the finite-dimensional bounds for the
auxiliary maps, $J$ and its inverse on the image are bounded on both
$E_p$ and $E_{p-1}$.
Use the symplectic pairing $\mathfrak s$ with $\mathfrak s(X_F,v)=dF[v]$.
Along each flow the derivative of the pairing of two variational
solutions in $E_p$ vanishes by symmetry of the generator's Hessian.
Thus $J$ preserves the pairing on $E_p$. Since
$1/n\le n^{2(p-1)}$, the pairing is continuous on
$E_{p-1}\times E_{p-1}$, so the identity extends there by density.

For a holomorphic scalar $Q$ on the target with field
$X_Q\colon E_p\to E_{p-1}$, pair $J^{-1}X_Q(\Phi(z))$ with $v\in E_p$.
The result is $\mathfrak s(X_Q(\Phi(z)),Jv)=d(Q\circ\Phi)(z)[v]$.
Testing against the finite coordinate vectors and the individual normal
modes determines the field uniquely in $E_{p-1}$. Hence
\begin{equation}\label{eq:gen-product-field-pullback}
 X_{Q\circ\Phi}(z)
   =(d\Phi(z))^{-1}X_Q(\Phi(z)).
\end{equation}
In \eqref{eq:gen-exact-history} take $Q=Q_{K_\ell}$ and $\Phi=\chi_{\ell,s}$.
Proposition~\ref{prop:gen-dispersion} bounds $X_Q$ for preparation
flows. For auxiliary maps it has only finite components and Cauchy's
estimate suffices. The right side of \eqref{eq:gen-product-field-pullback}
is therefore bounded and holomorphic from the smaller $E_p$ product
into $E_{p-1}$. For parameter differences compare the evaluated fields
on a common interior target. For $J_\eta=d\Phi_\eta(z)$ on $E_{p-1}$ use
$J_\eta^{-1}-J_{\eta'}^{-1}
=J_\eta^{-1}(J_{\eta'}-J_\eta)J_{\eta'}^{-1}$.
Summing the integrals of these pulled-back fields in
\eqref{eq:gen-exact-history} gives $X_{\Delta_\chi}$ with the same
type of parameter bound. Banach-valued Cauchy estimates on smaller
source products give the derivatives in $\xi$ and $\alpha$.
\end{proof}

For the diagonal estimate \eqref{eq:gen-history-diagonal} alone,
Proposition~\ref{prop:history-dispersion-criterion} in Appendix~\ref{app:dispersion}
requires the symbol expansion only for comparable indices and allows
countable sums under additional convergence hypotheses.

\subsubsection{Auxiliary maps and field estimates after finite preparation}
\label{subsec:finite-preparation-repairs}

Fix $\alpha$ and let $j$ be the vector of old sites. The following
auxiliary maps act in Cartesian coordinates. Their coefficients
$\psi_t,q,B$ have zero spatial charge, so
$j\cdot\partial_\theta$ annihilates each of them.

The rotation generated by $\psi_t(\theta)uv/t$ removes the oscillatory part
$\omega\cdot\partial_\theta\psi_t$ of the selected frequency. Indeed,
its flow fixes $\theta,w,uv$ and sends
\[
 u_s=e^{is\psi_t}u,\qquad v_s=e^{-is\psi_t}v,\qquad
 y_s=y-s\frac{uv}{t}\partial_\theta\psi_t,\qquad 0\le s\le1 .
\]
The change in $\omega\cdot y$ at $s=1$ cancels the oscillatory term.
Let $r_{\rm in},r_{\rm out}$ be the source and target radii for $u,v$
and $\Delta_y$ the available margin in the old actions. It suffices that
\[
 r_{\rm in}\exp\!\bigl(\sup|\operatorname{Im}\psi_t|\bigr)<r_{\rm out},
 \qquad
 \frac{r_{\rm in}^2}{t}\sup\|\partial_\theta\psi_t\|_\infty<\Delta_y .
\]
The suprema run over the common complex angle strip and old labels.
These inequalities cover every $s\in[0,1]$. Use the second one
componentwise if the action margins differ.

If a term $\alpha c(\theta)$ remains, momentum invariance gives
$c$ zero spatial charge.
The inherited divisor bound for $k\ne0$ with $j\cdot k=0$ gives
a zero-mean solution of $\omega\cdot\partial_\theta q=c-\langle c\rangle_\theta$
on a smaller strip.
The flow of $\alpha q$ translates $y$ by
$-s\alpha\partial_\theta q$. Under the hypotheses of
Lemma~\ref{lem:actual-central-extraction}, subtracting the full
defect $E$ removes the oscillatory term linear in $\alpha$, so $q=0$.

The $B$ shear generated by $(\alpha-j\cdot y)B(\theta)$ has flow
\[
 \theta_s=\theta-sjB(\theta),\qquad
 y_s=y-s(\alpha-j\cdot y)\partial_\theta B(\theta).
\]
Since $j\cdot\partial_\theta B=0$, the quantities $B$,
$\partial_\theta B$ and $j\cdot y$ are constant along the flow.
For $0\le s\le1$ the displacements satisfy
\[
 |\theta_s-\theta|_\infty\le |j|_\infty\|B\|,\qquad
 |(y_s-y)_i|\le
 \Bigl(|\alpha|+\sum_l |j_l|\,|y_l|\Bigr)\|\partial_{\theta_i}B\|.
\]
With $\langle B\rangle_\theta=0$ as in \eqref{eq:central-B-equation},
$\|B\|\le C_j\|\partial_\theta B\|$ on the same strip
(cf.~\eqref{eq:central-domain-cost}). Choose the margins for both
the translation and the shear uniformly on their input domains before
choosing $a$. Proposition~\ref{prop:restart-ordinary-entry} treats
the entry shear after the change to polar coordinates.

Each of the three maps preserves $M$, fixes $w$ and has finite
components independent of $w$. Its dispersion increment is therefore
a bounded function of the finite variables with zero normal symbol.

In the proof of Theorem~\ref{thm:prep-finite} we apply the following
corollary at each weight, starting with $Q_{\rm in}=(H-E)-h_2$ for
$w\in\mathcal A_0\cap h^{1/2}$.
We restore $E\circ\chi$ separately on the Sobolev product.

\begin{corollary}[Field estimates after finite preparation]
\label{cor:gen-ordinary-initialization}
Fix $p>1/2$, the old stage, the site $t$, the scalar inverse bounds
and the Cartesian domains. Let $\chi$ be a composition as in
Theorem~\ref{thm:gen-dispersion-history}. Suppose $Q$ is bounded
and holomorphic on the Cartesian product with $w\in\mathcal A_0$
and $H_{\rm cur}=h_2+Q$ for $w\in\mathcal A_0\cap h^{1/2}$.
Fix any integer $k\ge0$. The prescribed derivatives are those of
total order at most $k$ in $\xi$ and $\alpha$, with $\partial_\alpha$
unscaled. Assume that at fixed $\alpha$ the field
$X_Q\colon E_p\to E_{p-1}$ is holomorphic and that $X_Q$ and these
derivatives are bounded in the weighted norm of the old parameters.

On smaller Cartesian products set $Q^\chi=Q\circ\chi+\Delta_\chi$.
Then $Q^\chi=H_{\rm cur}\circ\chi-h_2$ for $w\in\mathcal A_0\cap h^{1/2}$.
If we add $(\alpha-M)b_i$ after step $i$ for $i\in I\subset\{0,\ldots,L\}$,
the final bounded part is
\[
 Q^\chi+(\alpha-M)\sum_{i\in I} b_i\circ\chi_{i+1,1}.
\]
Step zero precedes the first pullback. Thus $\chi_{1,1}=\chi$ and $\chi_{L+1,1}=\Id$.
At insertion $b_i=b_i(\xi,\alpha)$ is momentum invariant, real on
the real locus, bounded and holomorphic on a larger common product
with the prescribed derivative and old-parameter bounds.

In both cases the Hamiltonian vector field of the final bounded part,
computed at fixed $\alpha$, and its prescribed derivatives are bounded
from $E_p$ to $E_{p-1}$ in the weighted norm of the old parameters.
These bounds also hold for the
fields of the Taylor projections through total weight six, the projection
$\mathcal J_{\rm rem}$ and the corresponding remainders. For a fixed
length $L$ of the current composition, the constants depend only on
$k$, the incoming estimates, the sum of the multiplier bounds,
the auxiliary map bounds, the sites, the scalar inverse bounds and the
domain margins, all fixed before choosing the amplitude $a$.
They are independent of the number of maps used to obtain the incoming chart.

Suppose $E$ and $X_E\colon E_p\to E_{p-1}$ are holomorphic on the Sobolev
product, including the common $\alpha$ disk, with old-parameter norms
at most $\delta_{\rm old}$. Then $E\circ\chi$, its field and their
prescribed derivatives are $O_t(\delta_{\rm old})$ in the same norm
on smaller Sobolev products.
\end{corollary}

\begin{proof}
Apply \eqref{eq:gen-product-field-pullback} to $Q\circ\chi$ and
Theorem~\ref{thm:gen-dispersion-history} to $\Delta_\chi$.

At insertion $b=b_i$ is independent of $w$. The product rule at fixed
$\alpha$ and differentiation in $\alpha$ at fixed phase give
\begin{equation}\label{eq:gen-quotient-field}
 X_{(\alpha-M)b}=(\alpha-M)X_b-bX_M,\qquad
 X^w_{\partial_\alpha[(\alpha-M)b]}=-b_\alpha X_M^w .
\end{equation}
Here $X^w_{(\alpha-M)b}=-bX_M^w$, with
$\|X_M^w\|_{h^{p-1}}=\|w\|_{h^p}$. For the finite components, $M$
is bounded on the source, and Cauchy's estimate controls the prescribed
derivatives of $b$ on each smaller product domain with a positive margin.

Each subsequent map preserves $M$, so the contribution from step $i$
is $(\alpha-M)(b_i\circ\chi_{i+1,1})$. It vanishes on $\alpha=M$,
where its field at fixed $\alpha$ is $-(b_i\circ\chi_{i+1,1})X_M$.
Since the transported coefficient can depend on $w$, apply
\eqref{eq:gen-product-field-pullback} to each full multiple and sum
the resulting bounds.

To extract terms of a given total weight, scale the variables to
$(\zeta^2y,\zeta^2\alpha,\zeta u,\zeta v,\zeta w)$.
For the weight in $(y,w)$ alone, replace $(y,w)$ by
$(\zeta^2y,\zeta w)$ and hold $u,v,\alpha$ fixed.
Differentiation in $u$ or $v$ lowers the total weight by one and
leaves the weight in $(y,w)$ unchanged. A scalar term of weight $d$ gives $(X^\theta,X^y,(X^u,X^v),X^w)$
the respective weights
\[
 (d-2,d,d-1,d-1) \quad\text{(total)},\qquad
 (d-2,d,d,d-1) \quad\text{(in $(y,w)$)} .
\]
Components of negative weight vanish. On a smaller product centered
in the scaled variables, apply Cauchy's formula on $|\zeta|=1$
to each field component and its parameter differences. The respective
upper cutoffs are $(4,6,5,5)$ for total weight at most six and
$(0,2,2,1)$ for $\mathcal J_{\rm rem}$. Each coordinate is holomorphic
in $\zeta$ by the scalar formula for the field. The $E_{p-1}$ bound
controls the Cauchy integrals uniformly on finite coordinate
projections and hence in $E_{p-1}$. Subtraction gives the remainder
bounds, and Cauchy's estimates on smaller products give the prescribed
derivatives.

For the defect, $X_{E\circ\chi}=(d\chi)^{-1}(X_E\circ\chi)$.
On the common interior target, Cauchy's estimate bounds the variation
of $E$ and $X_E$ with their argument by $C_t\delta_{\rm old}$ times
the displacement. The inverse differential satisfies the parameter
bounds used in \eqref{eq:gen-product-field-pullback}. Cauchy's formula
on smaller products gives the derivatives, also for parameter differences.
\end{proof}

\section{Reduced frequencies and the squared amplitude}
\label{sec:reduced-feedback}

Fix a label $p$ of the preceding torus. After preparing $H-E$, where
$E$ is the defect from the preceding stage, we study the mean reduced
frequencies as functions of the squared amplitude $r=uv$ of the selected
mode $t$. Under the hypotheses of Theorem~\ref{thm:prepared-feedback},
their derivatives at $r=0$ are $\mu_*(p)t+O_{\rm old}(1)$ at $t$ and
$O_{\rm old}(1)$ at the old tangential and remaining normal sites,
with $\mu_*$ as in \eqref{eq:coord-mu-star}. These bounds hold for
all sufficiently large $t$ and every label retained at $t$, uniformly
in the remaining normal index.

Theorem~\ref{thm:prep-finite} constructs the normal form at fixed $t$
and $\alpha$ using Subsection~\ref{sec:prepared-generators},
independently of the slope estimates. After
Subsection~\ref{sec:physical-preparation}, one may follow the
construction from Subsection~\ref{subsec:prep-analytic-input} through
Theorem~\ref{thm:prep-finite}, then return to
Subsection~\ref{sec:prepared-feedback} for the estimates as $t$ increases.

In Subsection~\ref{sec:physical-preparation} we average over the phase
of $(u,v)$ and impose the momentum constraint. At $y=w=0$ it gives
$\alpha=r$, so differentiation along the graph acts by
$\partial_r+\partial_\alpha$. We then average over the old angles.
In Subsection~\ref{sec:prepared-feedback} we use the incoming
Hessian bound \eqref{eq:feedback-incoming-pair} to estimate the
individual contributions to the slopes uniformly in $t$.

\subsection{Reduction on the momentum graph}
\label{sec:physical-preparation}

We first identify the reduced frequencies and then show how adding a
multiple of the constraint affects the estimates off the graph.

\subsubsection{Exact reduced frequency coefficients}

Since $\{u,v\}=it$, the canonical action on the real slice is
$r/t$. We work in Cartesian coordinates near the origin.
Write $\mathcal N_t$ for the positive sites other than $t$ and the
old tangential sites. Set
\[
 S_w=\sum_{m\in\mathcal N_t}w_mw_{-m},\qquad
 M=j\cdot y+r+S_w,\qquad \mathcal Q=\alpha-M,
\]
where $M$ is the centered momentum and $\alpha$ is central for the
frozen bracket. The momentum graph $\alpha=M$ is the physical constraint
$\mathcal Q=0$. In the coordinates after the preliminary changes, let
$\chi_{\rm prep}$ be the map of Theorem~\ref{thm:prep-finite}.
The prepared Hamiltonian and its bounded part are
\[
 H_{\rm prep}=(H-E)\circ\chi_{\rm prep},\qquad
 P=Q^{(6)}=Q_{\rm in}\circ\chi_{\rm prep}+\Delta_{\chi_{\rm prep}} .
\]
The function $P$ belongs to the class $\mathcal C$ of
Definition~\ref{def:global-scalar} on the Cartesian $\mathcal A_0$
product and equals $H_{\rm prep}-h_2$ for
$w\in\mathcal A_0\cap h^{1/2}$, by Proposition~\ref{prop:global-scalar-pullback}
and Theorem~\ref{thm:gen-dispersion-history}. A bar over $P$ or $H_{\rm prep}$
denotes the average under $(u,v)\mapsto(e^{i\phi}u,e^{-i\phi}v)$, $\phi\in\mathbb T$.
On a common product of disks this average retains only the powers
$u^kv^k=r^k$, so it is holomorphic in $r$ at zero. It commutes with
differentiation in the remaining normal variables.
Thus $Q=\overline P$ belongs to $\mathcal C$ with the averaged principal
symbol. Since $h_2$ is invariant under the rotation,
$Q=\overline{H_{\rm prep}}-h_2$ on the intersection. Put
$h(\theta,y,r,\alpha)=\overline{H_{\rm prep}}|_{w=0}$.
At $w=0$ the remaining diagonal coefficients are
\[
 p_m=m+\left.\partial_{w_{-m}}\partial_{w_m}Q\right|_{w=0}
      =m+a+d_m/m,\qquad m\in\mathcal N_t.
\]
Here $a=a_Q|_{w=0}$ is the spatial mean of the principal symbol at
$w=0$, and $d_m=d_m(Q)|_{w=0}$ in the notation of
Corollary~\ref{cor:global-diagonal}. By \eqref{eq:global-mixed},
$|d_m|\le 2M_Q$, so $a=\lim_{m\to\infty}(p_m-m)$.
Both $a$ and $h$ may still depend on $\theta$. We denote the mean over
these old angles by $\langle\cdot\rangle_\theta$.

\begin{lemma}[Reduced frequencies on the momentum graph]
\label{lem:ph-physical-reduced}
On $w=0$ the momentum graph is $\alpha=j\cdot y+r$. We take partial
derivatives of $h,a,d_m$ before restricting to this graph and
differentiate the reduced frequencies along it. Pointwise in the old
angles, the reduced tangential frequencies are
\begin{equation}\label{eq:ph-reduced-vector}
 \Gamma_{\rm old}=h_y-ja,\qquad
 \nu_t^{\rm red}=t(h_r-a),
\end{equation}
and the remaining normal frequencies are $\Omega_m^{\rm red}=m^2+d_m$.
Fix the old parameter label and
write $|_0$ for evaluation at $y=0$, $r=\alpha=0$. The slopes of
the mean tangential frequencies at this center are
\begin{align}
 \left.\frac{d}{dr}\langle\nu_t^{\rm red}\rangle_\theta\right|_0
 &=t\left.\left\langle h_{rr}+h_{r\alpha}-a_r-a_\alpha
                         \right\rangle_\theta\right|_0,
                                                        \label{eq:ph-self}\\
 \left.\frac{d}{dr}\langle\Gamma_{\rm old}\rangle_\theta\right|_0
 &=\left.\left\langle h_{yr}+h_{y\alpha}
                         -j(a_r+a_\alpha)\right\rangle_\theta\right|_0.
                                                        \label{eq:ph-old-row}
\end{align}
For each remaining site we have, pointwise in the old angles,
\begin{equation}\label{eq:ph-future}
 \partial_r\Omega_m^{\rm red}=(\partial_r+\partial_\alpha)d_m,\qquad
 \partial_y\Omega_m^{\rm red}=(\partial_y+j\partial_\alpha)d_m,
\end{equation}
with the right sides evaluated at $\alpha=j\cdot y+r$. Averaging over
$\theta$ gives the same identities for the mean frequencies of the
remaining normal modes. For any holomorphic $b(\theta,y,r,\alpha)$
independent of $w$, adding $\mathcal Q b$ leaves the reduced frequencies
and their derivatives along the graph unchanged.
\end{lemma}

\begin{proof}
Differentiate $\overline{H_{\rm prep}}(\theta,y,r,w,M)$ at $w=0$,
allowing only finitely many normal coordinates to vary.
The old and selected coefficients are $h_y+jh_\alpha$ and
$t(h_r+h_\alpha)$. Since $D_wM=0$ at $w=0$ and
$\partial_{w_{-m}}\partial_{w_m}M=1$, the $m$th physical diagonal
frequency coefficient is $m(p_m+h_\alpha)$. Subtracting the common
transport velocity $a+h_\alpha$ times each spatial index gives
\eqref{eq:ph-reduced-vector} and $m(p_m+h_\alpha)-m(a+h_\alpha)=m^2+d_m$.
Along the graph the $r$ derivative is
$\partial_r+\partial_\alpha$ and the $y_i$ derivative is
$\partial_{y_i}+j_i\partial_\alpha$. These derivatives commute with
the angular mean on fixed smaller analytic domains, proving
\eqref{eq:ph-self}--\eqref{eq:ph-future}.
By Proposition~\ref{prop:history-mass-residual}, adding $\mathcal Q b$
leaves $d_m$ unchanged. It sends
$h\mapsto h+(\alpha-j\cdot y-r)b$ and $a\mapsto a-b$.
Thus $h_r-a$ changes by $(\alpha-j\cdot y-r)b_r$, and $h_y-ja$ by
$(\alpha-j\cdot y-r)b_y$. These changes and their derivatives along the
momentum graph vanish, proving the remaining invariance claims.
\end{proof}

The pure quartic density $s\mapsto\lambda s^4/4$ illustrates why the
derivative along the momentum graph is needed. In the quartic normal form
at the zero solution, set the old Fourier actions to zero and write
$r_m=w_mw_{-m}$. Taking the coefficient of the quartic density to be
$\lambda/4$ in \cite[arXiv version, Theorem~2, (23)]{BGgBO}
gives the contribution
$3\lambda(r+S_w)^2-(3\lambda/2)(r^2+\sum_{m\in\mathcal N_t}r_m^2)$.
At $y=w=0$ this polynomial gives $h=(3\lambda/2)r^2$.
We read off $a=6\lambda r$ directly from the common coefficient of $w_mw_{-m}$.
Adding $6\lambda r\mathcal Q$ cancels $6\lambda rS_w$, giving
$h=-(9\lambda/2)r^2+6\lambda\alpha r$ and $a=0$.
Differentiating $t(h_r-a)$ along $\alpha=r$ as in \eqref{eq:ph-self}
gives the same slope $t(3\lambda-6\lambda)=t(-9\lambda+6\lambda)=-3\lambda t$.

\subsubsection{Multiples of the momentum constraint under composition}

When adding $\mathcal Q b$ in the iteration, we require $b$ to be
independent of $w$ and real on the real locus. We also require
$\{M,b\}=0$ to preserve momentum, since
$\{M,\mathcal Q b\}=\mathcal Q\{M,b\}=0$.
Before site selection the independence condition includes all Cartesian
normals. Once the pair $(u,v)$ has been separated, $b$ may depend on
$u$ and $v$ individually. Since the phase rotation preserves $\mathcal Q$,
$\overline{\mathcal Q b}=\mathcal Q\,\overline b$, and
Lemma~\ref{lem:ph-physical-reduced} applies to the averaged multiplier
$\overline b(\theta,y,r,\alpha)$. At insertion $d_m$ is unchanged
even at fixed $\alpha$ (Proposition~\ref{prop:history-mass-residual}).
After composition the multiplier may depend on $w$, and $d_m$ may
change off the graph.

Arbitrary dependence on $w$ can violate \eqref{eq:global-mixed}.
For example, take $b=6S_w$. On the slice $\alpha=y=u=v=0$ we have
$\mathcal Q b=-6S_w^2$. Its mixed diagonal is $-12S_w-12r_n$,
so its limiting diagonal coefficient is $-12S_w$. For any small $c>0$, take the real background with $w_{\pm 2^k}=c/k^2$
at the remaining sites $2^k$, $k\ge1$, and all other coordinates zero.
Its $\mathcal A_0$ norm is at most $2c\sum_{k\ge1}k^{-2}$, while
the normalized diagonal remainder has magnitude
$12nr_n=12c^2 2^k/k^4$, which is unbounded along these sites.
Thus smallness in $\mathcal A_0$ alone does not control the normalized
diagonal remainder.

For the multipliers $c$ obtained by composition below, the selected-phase
average $\bar c$ satisfies $\partial_{w_m}\partial_{w_{-m}}\bar c=O(1/m)$.
At $w=0$ the change in $d_m$ is then a bounded multiple of
$\alpha-j\cdot y-r$. Hence the change and its derivatives along the
graph vanish at $\alpha=j\cdot y+r$. The next lemma gives the bound
for finite preparation and a separate estimate for one inner step
that we will iterate in
Section~\ref{sec:uniform-enlargement}.

\begin{lemma}[Normal derivatives of a transported multiplier]
\label{lem:ph-transported-quotient}
\emph{Finite preparation.}
Let $\chi$ be a finite composition as in Theorem~\ref{thm:gen-dispersion-history}
with image in a fixed interior subdomain of a common Cartesian product.
Let $b$ be holomorphic on this product and independent of $w$. Assume
bounds in the old parameter norm for $b$ and its derivatives of the
required orders in the finite phase variables and in $\alpha$ at fixed
phase variables. Put $\widetilde b=b\circ\chi$.
On fixed smaller Cartesian products, for $\sigma,\tau\in\{-1,1\}$,
\[
 |D\widetilde b[e_{\sigma n}]|\le C/n,\qquad
 |D^2\widetilde b[e_{\sigma n},e_{\tau m}]|
                         \le C/\max(n,m).
\]
The same estimates hold for weighted differences between any two retained
old labels and, on smaller products, after any fixed number of additional
derivatives in the finite phase variables, in $\alpha$, and in unit
normal directions in $\mathcal A_0$. The constant $C$ may depend on
the fixed site $t$, the finite preparation, the bounds for $b$, the
derivative order and the domain margins. In particular $\widetilde b$
has zero principal normal Hessian symbol, and $\mathcal Q\widetilde b$ belongs to
the class $\mathcal C$ of Definition~\ref{def:global-scalar} with principal
symbol $-\widetilde b$. The derivative $\partial_\alpha(\mathcal Q\widetilde b)$
at fixed phase variables belongs to the same class with principal symbol
$-\partial_\alpha\widetilde b$.

\emph{One normalized inner step.}
Write an inner map $\Phi$ of Section~\ref{sec:ph-central-restart}
in the normalized variables $\widehat y_i=y_i/A_i$, $W=w/R$ and
$\zeta=\alpha/R_\alpha$, using the same radii on the source and target.
Assume the displacement and signed-column bounds of
Proposition~\ref{prop:frame-coordinate}, with $Q_{\rm eff}\le1$ and
a common interior margin $\delta$ for all images. Use the size
\eqref{eq:frame-effective-size} for ordinary maps and its stated
modification for central shears with $R_\alpha\asymp A_i\asymp A$.
Let $c$ be a transported multiplier holomorphic on the larger target
with finite norms
\[
 \mathcal N_1(c)=\|c\|^\kappa+\|Dc\|^\kappa,\qquad
 L(c)=\sup_i |i|\,\|\partial_{W_i}c\|^\kappa .
\]
Here $\mathcal N_1(c)$ is the normalized $C^1$ norm, with $D$ differentiating
in all normalized phase variables and in $\zeta$. The index $i$ ranges
over the signed normal sites and $\|\cdot\|^\kappa$ is the weighted
parameter norm in \eqref{eq:restart-parameter-norm}.
On the smaller source,
\[
 \mathcal N_1(c\circ\Phi)+L(c\circ\Phi)
 \le (1+C_\delta Q_{\rm eff})\bigl(\mathcal N_1(c)+L(c)\bigr).
\]
\end{lemma}

\begin{proof}
\emph{Finite preparation.}
For each preparation flow, \eqref{eq:gen-flow-frame} of
Theorem~\ref{thm:gen-flow} bounds the derivative of the finite component
in direction $e_i$ by $C/|i|$. Denote the finite and normal components
of a map $A$ by $A^\xi$ and $A^w$. In $D_w(A\circ B)^\xi e_i$ the
contribution from the normal component of the inner map $B$ is
$\sum_k(\partial_{w_k}A^\xi)(B)(D_w B^w)_{ki}$.
In \eqref{eq:gen-flow-frame} take $G=G_s$ for $i>0$ and $G=G_s^{-1}$
for $i<0$. Then
\[
 \sum_{k\ne0}\frac{|G_{k-i}|}{|k|}
 \le \frac{\|G\|_{\mathcal A_1}}{|i|},
\]
since $|i|\le |k|(1+|k-i|)$. The ordinary derivative bounds control
the finite component and the column remainder. The auxiliary maps of
\S\ref{subsec:finite-preparation-repairs} fix $w$ and their
finite components are independent of $w$. Iteration gives
$D_w\chi^\xi e_{\pm n}=O(n^{-1})$, also for parameter differences on the fixed
interior domains. The chain rule for $b\circ\chi$ gives the first bound.
Cauchy differentiation in the
unit direction $e_{\pm m}$ on a smaller normal ball in $\mathcal A_0$
retains the bound $C/n$.
Symmetry also gives $C/m$, hence the second bound. On smaller domains
with a fixed margin, Cauchy's formula applied to the columns and their
parameter differences gives the extra derivatives, including those
with respect to the unscaled parameter $\alpha$. For the mixed Hessian,
the product rule gives
\[
 (\mathcal Q\widetilde b)_{-n,m}
 =-\widetilde b\,\delta_{nm}
   +\mathcal Q\widetilde b_{-n,m}
   -w_n\widetilde b_m-w_{-m}\widetilde b_{-n}.
\]
All three remainder terms have bound $C(1/n+1/m)$ on this normal
ball. Moreover
$(\mathcal Q\widetilde b)_\alpha
 =\widetilde b+\mathcal Q\widetilde b_\alpha$,
so its principal symbol is $-\widetilde b_\alpha$ and its remainder
has the same bound. Momentum preservation gives
$(\mathcal Q b)\circ\chi=\mathcal Q\widetilde b$ exactly.

\emph{One normalized inner step.}
Write $\Phi=(\Phi^{\rm fin},\Phi^W)$, including $\zeta$ in the finite
block. Put $U=D_W\Phi^W=I+V$ and $G_i=|i|\partial_{W_i}c$. The chain
rule gives
\[
 |i|\partial_{W_i}(c\circ\Phi)
 =G_i\circ\Phi+\sum_k\frac{|i|}{|k|}(G_k\circ\Phi)V_{ki}
   +|i|(D_{\rm fin}c\circ\Phi)\,\partial_{W_i}\Phi^{\rm fin}.
\]
We use the weighted Schur norm
$|\cdot|_0^\sharp$ defined before Proposition~\ref{prop:csinv-critical}
with signed indices as in \S\ref{subsec:tame-inner-pullback}, taking
the weighted parameter norm of each entry before summing.
Let $q$ be the generator bound used in \eqref{eq:frame-effective-size}.
By Proposition~\ref{prop:frame-coordinate} and the column
estimates preceding \eqref{eq:frame-paired-all-indices},
$|i|\sum_k\|V_{ki}\|^\kappa/|k|\le C_\delta q$ and the finite
component of the normalized column has norm at most
$C_\delta Q_{\rm eff}/|i|$. For each fixed $i$, the identity term
in $|i|\partial_{W_i}(c\circ\Phi)$ satisfies
\[
 \|G_i\circ\Phi\|^\kappa\le(1+C_\delta Q_{\rm eff})\|G_i\|^\kappa .
\]
Indeed, compare the two labels at the same image point, then use
Cauchy's estimate on the common margin for the change of image,
as in the proof of Lemma~\ref{lem:restart-tame-jets}.
The $V$ and finite terms are bounded by $C_\delta qL(c)$ and
$C_\delta Q_{\rm eff}\mathcal N_1(c)$, respectively. Taking the supremum
in $i$ gives a coefficient at most $1+C_\delta Q_{\rm eff}$ on $L(c)$.
The same argument for
$c,Dc$ with $\|D\Phi-I\|^\kappa\le C_\delta Q_{\rm eff}$ gives the
joint bound. For the central shears $U=I$, the central derivative is in
$\zeta$ and the ratio $R_\alpha/A_i$ is bounded. The recurrence for
the sum $T_\nu^{\rm mass}$ of these multiplier norms in the proof of
Proposition~\ref{prop:uniform-labelled-history} uses the joint bound.
\end{proof}

\BOProofTarget{inherited-multipliers}\emph{Multipliers inherited from the preceding stage.}
In a term $\mathcal Q c$ carried over from the preceding stage, $c$ may
already depend on $w$. Use the old parameter norm and fixed Cartesian scales,
with the same normal radius for normalization on source and target.
Assume $\mathcal N_1(c)+L(c)<\infty$. For each Cartesian
preparation flow $\Phi$, apply the chain rule to $c\circ\Phi$.
In signed column $i$, the finite output and the normal remainder
in \eqref{eq:gen-flow-frame} contribute at most $C_t\mathcal N_1(c)/|i|$
to the derivative. With $G=G_s$ for $i>0$ and $G=G_s^{-1}$ for $i<0$,
the convolution estimate above bounds the principal contribution by
$L(c)\|G\|_{\mathcal A_1}/|i|$. Thus on a smaller product
\[
 \mathcal N_1(c\circ\Phi)+L(c\circ\Phi)
 \le C_t\bigl[\mathcal N_1(c)+L(c)\bigr].
\]
For parameter differences use the column bounds in \eqref{eq:gen-flow-frame}
and Cauchy's estimate on a common smaller domain for the change of
evaluation point. Cauchy's estimate in a second normal direction and
symmetry give the factor $1/\max\{|i|,|j|\}$ for the second normal
derivatives. These bounds hold through the finite preparation at fixed $t$.

\emph{Cancellation on the momentum graph.}
Let $c$ be the multiplier after transport, whether newly inserted or
inherited, and let $\bar c$ denote its selected-phase average. Put
$\bar c_0=\bar c|_{w=0}$,
$\bar c_{m,-m}=\partial_{w_m}\partial_{w_{-m}}\bar c$ and
$q_0=\alpha-j\cdot y-r$. Since $\mathcal Q$ is invariant under the
phase rotation, adding $\mathcal Q c$ changes $h$ by $q_0\bar c_0$ and
$p_m$ by $-\bar c_0+q_0\bar c_{m,-m}|_{w=0}$.
Lemma~\ref{lem:ph-transported-quotient} and the estimate for inherited
multipliers above give $\bar c_{m,-m}=O(1/m)$ in the respective cases.
Hence $\Delta a=-\bar c_0$ and $\Delta d_m=mq_0\bar c_{m,-m}|_{w=0}$.
The changes in $h_r-a$ and $h_y-ja$ are $q_0\partial_r\bar c_0$ and
$q_0\partial_y\bar c_0$, respectively.
Since $(\partial_r+\partial_\alpha)q_0=0$ and
$(\partial_y+j\partial_\alpha)q_0=0$,
$d_m$, $h_r-a$, $h_y-ja$ and their graph derivatives in
\eqref{eq:ph-self}--\eqref{eq:ph-future} agree for the two
representatives on $q_0=0$, pointwise in the old angles. On the full
physical tube of \eqref{eq:cs-physical-domain}, the product $\mathcal Q c$
vanishes at $\alpha=M$, whereas its $\alpha$-derivative at fixed phase
variables equals $c|_{\alpha=M}$.

\subsection{Contributions of the quartic Hamiltonian to the frequency slopes}
\label{sec:prepared-feedback}

Fix an old stage with finite tangential set $S$ and select $t\notin S$.
To define the defect $E$, subtract the retained terms, including the
full normal diagonals, from the incoming Hamiltonian $H$ and take the
Taylor polynomial of the remainder through weight two
(Lemma~\ref{lem:cs-fixed-defect}). Thus $H-E$ and $H$ have the same
cubic and quartic terms in these coordinates. We compute the slopes
for $H-E$. The leading coefficient $\mu_*(p)$ in the selected slope
satisfies $|\mu_*(p)|\ge 3|\varepsilon a_4|/2$ on the small
backgrounds of \eqref{eq:coord-mu-star}.

Before the preliminary changes of variables, the bounded parts of
$H$ and $H-E$ are $P_{\rm in}$ and $P_{\rm in}-E$, respectively.
Here $P_{\rm in}$ is defined on the Cartesian $\mathcal A_0$ product
and equals $H-h_2$ for $w\in\mathcal A_0\cap h^{1/2}$.
After these changes we write $H-E=N_2+R_{\ge3}$ with $N_2$ as in
\eqref{eq:prep-baseline} and denote the bounded part of $H-E$ by
$Q_{\rm in}$ as in Subsection~\ref{subsec:prep-analytic-input}.

Up to an additive parameter constant,
$P_{\rm in}$ is the sum of the local term
$Q_f=\varepsilon\langle f(\Xi)\rangle_x$, the pulled-back BO quartic,
the bounded dispersion integrals and the transported multiples of the
constraint. Here $\Xi=\Psi\circ\chi$ has the
reciprocal profiles of Proposition~\ref{prop:history-frame-composition}.
The principal symbol of $Q_f$ has spatial mean
$\varepsilon\langle f''(\Xi)\rangle_x$. The pulled-back BO quartic
and the bounded dispersion integrals have zero principal spatial mean.
The multiples of the constraint vanish on the momentum graph.

For each bounded component $Q$ of $P_{\rm in}$ the mixed Hessian satisfies
\begin{equation}
 Q''[e_{-n},e_m]
 =\widehat c_Q(n-m)+R^Q_{nm},\qquad
 |R^Q_{nm}|\le C_{\rm old}(n^{-1}+m^{-1}),
 \label{eq:feedback-incoming-pair}
\end{equation}
on the common complex $\mathcal A_0$ domain, for all
$m,n\in\mathbb N\setminus S$, including $m=n=t$. The entries are
holomorphic, and setting $n=m$ gives $|mR^Q_{mm}|\le 2C_{\rm old}$.
For $Q$ and $\partial_\alpha Q$ at fixed phase variables, assume that
the norms specified in Proposition~\ref{prop:uniform-labelled-history}
have bounded sums over the components. These include the scalar and field
norms, the bounds on symbols and normalized remainders, the prescribed
derivatives and differences between arbitrary retained old labels.
Fix the old domains and the bounds on the diagonal primitives.
Section~\ref{sec:uniform-enlargement} verifies these assumptions
uniformly over the eligible stopping indices $N$ of a fixed stage.
For the cohomological equations in the preparation, we restrict the
labels to those passing both divisor tests in Theorem~\ref{thm:prepared-feedback}.

\emph{The normal form used below.}
At fixed $t$ and $\alpha$, Theorem~\ref{thm:prep-finite} applies four
successive flows to $H-E$ under the hypotheses of
Subsection~\ref{subsec:prep-analytic-input}. Give $y,\alpha$ weight two
and $u,v,w$ weight one. At total weights three through six,
\eqref{eq:prep-exact-normalform} specifies which terms of weight
at most two in $(y,w)$ survive. The scalar and $y$-linear terms
depend on $u,v$ only through $r=uv$ and are independent of the old
angles. The only other terms in this range are the diagonals
$w_mw_{-m}$, whose full angle-dependent coefficients are retained.

The domains and bounds for these flows are fixed before the amplitude
is chosen and may depend on $t$. In particular,
$|p_m-m-a|\le C_t/m$ identifies the limiting diagonal at fixed $t$.
For the slopes we must bound the derivatives of $m(p_m-m-a)$
at the center uniformly in both $m$ and $t$.
For $m\in\mathcal N_t$ we write $g_m=d_m$ for the diagonal
remainder of Lemma~\ref{lem:ph-physical-reduced}, reserving $d_t$ for the
selected mean slope.

The terms linear in $\alpha$ illustrate the distinction between the
selected and remaining modes. For the selected mode we compare the
old-angle mean of the coefficient of $\alpha r$ with the mean of the
limiting coefficient of $\alpha r_m$ as $m\to\infty$ at fixed $t$.
For the remaining modes we must subtract this limit pointwise in
$\theta$ before multiplying by $m$.

\subsubsection{Uniform coefficient and inverse estimates}

\paragraph{Removing the oscillatory part of the selected frequency.}
After removal of the common transport as in
Subsection~\ref{subsec:prep-analytic-input}, let $h^{\rm in},a^{\rm in}$
denote the functions of Lemma~\ref{lem:ph-physical-reduced} formed from
$H-E$ before rotation of the selected pair. The mixed Hessian entry at
$u=v=w=0$ is $p_t^{\rm in}=h^{\rm in}_r|_{r=0}$. For fixed
$\theta,y,\alpha,\eta$ set
\[
 g_t^{\rm in}=t\bigl(p_t^{\rm in}-t-a^{\rm in}|_{r=0}\bigr).
\]
Since $E$ has zero normal diagonal, \eqref{eq:feedback-incoming-pair}
with $m=n=t$ gives $g_t^{\rm in}=\sum_Q tR^Q_{tt}$ at $u=v=w=0$.
Cauchy's estimate bounds $g_t^{\rm in}$ and its $y$-derivatives uniformly
on smaller old domains, also in the old parameter norm. In particular,
$h^{\rm in}_{yr}=a^{\rm in}_y+t^{-1}\partial_y g_t^{\rm in}$ at $r=0$.

At each old label take the zero-mean diagonal primitive $\psi_t$ given by
\[
 \omega\cdot\partial_\theta\psi_t
  =\left.(g_t^{\rm in}-\langle g_t^{\rm in}\rangle_\theta)
     \right|_{y=\alpha=0}.
\]
Its Fourier support lies in $j\cdot k=0$. The assumed primitive bounds
give uniform bounds for the required angle derivatives on a smaller
strip in the old parameter norm. The flow of $\psi_t uv/t$ multiplies
$u,v$ by $e^{i\psi_t},e^{-i\psi_t}$ and translates $y$ by $-r q_t/t$,
where $q_t=\partial_\theta\psi_t$
(\S\ref{subsec:finite-preparation-repairs}).
Since $j\cdot q_t=0$, the flow preserves the momentum graph.
The phases cancel in the selected-phase average. In the following
rotation formulas write $h,a,g_m$ for the pre-rotation quantities.
For $G=h$ or $a$ the pullback is $G^\sharp(\theta,y,r,\alpha)
=G(\theta,y-rq_t/t,r,\alpha)$. Writing $\Delta G=G^\sharp-G$,
we obtain at $r=0$, with $\alpha$ independent,
\[
\begin{aligned}
 \Delta h_{rr}&=-2q_t\cdot h_{yr}/t+h_{yy}[q_t,q_t]/t^2,
 &\Delta h_{r\alpha}&=-q_t\cdot h_{y\alpha}/t,\\
 \Delta a_r&=-q_t\cdot a_y/t,
 &\Delta a_\alpha&=0 .
\end{aligned}
\]
The bound for $h_{yr}$ and the old bounds for $h_{yy},h_{y\alpha},a_y$
give an $O_{\rm old}(1)$ change in the selected slope after
multiplication by $t$ in \eqref{eq:ph-self}. Each remaining $g_m$
undergoes the same action translation. At $y=r=\alpha=0$,
\eqref{eq:ph-future} gives
\[
 \left.\Delta\bigl[(\partial_r+\partial_\alpha)g_m\bigr]\right|_0
 =-\left.t^{-1}q_t\cdot\partial_y g_m\right|_0
 =O_{\rm old}(t^{-1})
\]
uniformly in $m\in\mathcal N_t$, by the normalized diagonal bound.
These coefficient estimates are uniform in $t$. The bounds for the
full preparation map may depend on $t$.

\paragraph{Charge and scalar inverse estimates.}
In \eqref{eq:prep-baseline} the remaining frequencies are
$\Omega_n+\vartheta_n(\theta)$ with $\langle\vartheta_n\rangle_\theta=0$.
Put $b_n=\Omega_n-n^2$ for $n\in\mathcal N_t$ and $b_t=\nu_t-t^2$.
Use the sup norm in the old frequency coordinates $\eta$, where
$\eta=\omega_N(p)$ after $N$ inner steps. Assume
\begin{equation}
 B:=\sup_{n\in\mathcal N_t\cup\{t\}}\sup_\eta|b_n(\eta)|<1/32,\qquad
 L:=\sup_{n\in\mathcal N_t\cup\{t\}}\operatorname{Lip}_\eta b_n<1/32.
 \label{eq:feedback-strict-margins}
\end{equation}
Thus $8B<1$ and $8L<1/2$, as required by \eqref{eq:prep-smallBL} for $p=6$.
Choosing the first site large
and then the initial amplitude small gives \eqref{eq:feedback-strict-margins}
with room for the summable losses at subsequent stages
(Lemma~\ref{lem:canonical-seed}). For a monomial containing $u^bv^c$,
the selected charge is $\ell=b-c$. The coefficient equations through
total weight six have $|\ell|\le6$ and at most two remaining normal
factors. For $\ell\ne0$ the nonresonance
condition at zero action uses the threshold
$\gamma_t=\bar\gamma\langle t\rangle^{-A}$ with $0<\bar\gamma\le1$
and $A\ge0$. For $\ell=0$,
Corollary~\ref{cor:csinv-inherited-cut} gives the fixed threshold
$\gamma_{\rm old}$.

Fix $\kappa=\kappa_{\rm old}>0$. In the following scalar estimates
$p$ denotes an angular coefficient, as in Lemma~\ref{lem:csinv-scalar}.
Put $\|p\|_s=\sum_k e^{s|k|_1}|\widehat p(k)|$ and
$\|p\|_{s,*}=\sup_\eta\|p\|_s+
\kappa\operatorname{Lip}_\eta(p;\|\cdot\|_s)$ on the retained labels.
We omit $s$ when it is fixed. For the old-angle mean this leaves
the weighted parameter norm $\sup_\eta+\kappa\operatorname{Lip}_\eta$.
In this subsection $D=j\cdot k$ denotes the spatial charge of a Fourier
mode in the old angles. The modes of charge $D$ satisfy $|k|_1\ge |D|/J$ with
$J=\max(1,\|j\|_\infty)$. For $p_D$ supported on those modes, applying the
inequality also to differences between labels gives, for $0<\delta<s$,
\begin{equation}
 \|p_D\|_{s-\delta,*}
 \le e^{-\delta |D|/J}\|p_D\|_{s,*}.
 \label{eq:feedback-charge}
\end{equation}
The resulting exponential in $|D|$ is summable against any fixed
polynomial in $D$.

Consider a Cartesian scalar equation of Lemma~\ref{lem:csinv-signed-family}
in the old angles, with mean gap $\lambda$, oscillatory coefficient $\mu$
and source $p$. Assume the divisor bound on every Fourier mode of the
prescribed momentum coset, with the zero-mode exception of that lemma.
The coefficient $\mu$ and its zero-charge primitive have the uniform bounds of
Lemma~\ref{lem:csinv-scalar}. By \eqref{eq:feedback-strict-margins},
$\operatorname{Lip}_\eta\lambda\le (|\ell|+2)L\le8L$.
Put $\lambda_*=\inf_\eta|\lambda(\eta)|$ on the retained set. For
$\lambda_*\ge1$ and fixed $0<\delta<s/3$, there are constants
$C_{\rm old},c,B_*>0$, uniform in $t$ and in the parameter-independent
part $\lambda_0$ of the mean gap, such that
\begin{equation}
 \|\mathcal L_\lambda^{-1}p\|_{s-\delta,*}
 \le C_{\rm old}\bigl(\lambda_*^{-1}
             +t^{B_*}e^{-c\lambda_*}\bigr)\|p\|_{s,*}.
 \label{eq:feedback-inverse}
\end{equation}
On the next smaller strip,
\[
 \|\mathcal L_\lambda^{-1}p-p/\lambda\|_{s-2\delta,*}
 \le C_{\rm old}\bigl(\lambda_*^{-2}
             +t^{B_*}e^{-c\lambda_*}\bigr)\|p\|_{s,*}.
\]

Use the Fourier decomposition in the proof of
Lemma~\ref{lem:csinv-scalar}. Conjugation preserves the source coset.
With $W=\max(1,\sup_\eta|\omega|_\infty)$, the estimate there for
$|k|_1\le\lambda_* /(2W)$ gives the factor $C_{\rm old}/\lambda_*$
including weighted parameter differences. On the remaining modes
retain the exponential $e^{-\delta\lambda_* /(4W)}$ from half the strip
loss. The other half absorbs the Fourier powers in the divisor bounds.
For $\ell\ne0$ the reciprocal and its weighted differences cost a factor
$\gamma_t^{-1}+\kappa\gamma_t^{-2}=O_{\rm old}(\langle t\rangle^{2A})$.
This proves \eqref{eq:feedback-inverse}. In the resolvent identity of
Lemma~\ref{lem:csinv-scalar}, estimate $(i\omega\cdot\partial_\theta+\mu)p$
on the strip of width $s-\delta$. Apply \eqref{eq:feedback-inverse}
there with loss $\delta/2<(s-\delta)/3$ and restrict to width $s-2\delta$
to obtain the expansion. For
$\lambda_*\ge c_0t$ with fixed $c_0>0$, the exponential terms are
bounded by the respective inverse powers. For $\ell=0$ the inherited
threshold is fixed, so Lemma~\ref{lem:csinv-scalar} gives the factors
$C_{\rm old}\lambda_*^{-1}$ and $C_{\rm old}\lambda_*^{-2}$,
respectively, for every $\lambda_*\ge1$.

\paragraph{Cubic coefficients.}
Write $H_3$ for the term of total weight three in $H-E$ after rotation
of the selected pair. We first estimate the coefficients at a shift $d$
for Lemma~\ref{lem:feedback-opposite}, then the paired normal derivatives
used in Lemmas~\ref{lem:feedback-balanced} and~\ref{lem:ph-central-coboundary}.
Let $c_{P_{\rm in}}$ be the principal symbol of $P_{\rm in}$ before
averaging over the selected phase. For $m,m+d\in\mathcal N_t$ put
$D=d-t$. Denote by $A_{m,t,d},B_{m,t,d}$ the coefficients of
$u w_mw_{-(m+d)}$ and $v w_{-m}w_{m+d}$ in $H_3$.
Their principal terms are
\[
 a_{t,d}=e^{i\psi_t}D_{e_t}\widehat c_{P_{\rm in}}(d),\qquad
 b_{t,d}=e^{-i\psi_t}D_{e_{-t}}\widehat c_{P_{\rm in}}(-d),
\]
where we differentiate on the incoming product at $y=\alpha=u=v=w=0$
with $\theta,\eta$ fixed. The action translation has a factor $uv$
and contributes to neither monomial. The two coefficients and their
respective principal terms have old spatial charges $D$ and $-D$.

The symbol is bounded and holomorphic into $\mathcal A_0$ on the
larger common product. Since $\|e_{\pm t}\|_{\mathcal A_0}=1$,
Cauchy's estimate bounds both symbol derivatives uniformly in $t,d$.
The phases are bounded and have zero charge. On a smaller angular strip,
\eqref{eq:feedback-charge} therefore gives
$\|a_{t,d}\|_*+\|b_{t,d}\|_*\le C_{\rm old}e^{-c|D|}$.
The same differentiation of the remainder in
\eqref{eq:feedback-incoming-pair} gives, for every admissible pair,
\begin{equation}
 \begin{aligned}
 A_{m,t,d}&=a_{t,d}+R_{m,t,d},\qquad
 B_{m,t,d}=b_{t,d}+\widetilde R_{m,t,d},\\
 \|R_{m,t,d}\|_*+\|\widetilde R_{m,t,d}\|_*
 &\le C_{\rm old}e^{-c|D|}\bigl(m^{-1}+(m+d)^{-1}\bigr).
 \end{aligned}
 \label{eq:feedback-cubic-symbol}
\end{equation}
Thus both full coefficients are $O_{\rm old}(e^{-c|D|})$ even for
widely separated indices. For comparable indices the remainder is
$O_{\rm old}(e^{-c|D|}/m)$, as used below when $|D|\le t^{1/3}$
and $m\ge Ct$ for a sufficiently large fixed $C$. The case $d=0$ gives
the retained diagonal terms treated after Lemma~\ref{lem:feedback-balanced}.

Write $y\cdot B_y(w)$ for the terms in $H_3$ linear in both $y$ and $w$.
For $n\in\mathcal N_t$ let $L_n(w)$ be the part linear in the
remaining normals of $\partial_{w_n}\partial_{w_{-n}}H_3$ at
$y=\alpha=u=v=0$. For $n=t$ use $\partial_u\partial_v H_3$.
The paired derivatives include the multiplicities of repeated indices.
Let $A_1(w)$ be the part linear in $w$ of the spatial mean
$\langle c_{P_{\rm in}}\rangle_x$ at the same center. For $q\ge0$ put
$\|L\|_{*,q}=\sum_{k\in\pm\mathcal N_t}(1+|k|)^q\|L[e_k]\|_*$.
Then for each fixed $q$,
\begin{equation}
 \|L_n-A_1\|_{*,q}\le C_{{\rm old},q}/n,\qquad
 n\in\mathcal N_t\cup\{t\}.
 \label{eq:feedback-balanced-localization}
\end{equation}
Indeed, before the rotation, differentiating the bounded family
$\sum_Q nR^Q_{nn}$ in $e_k$ leaves an angular coefficient of charge
$-k$. Cauchy's estimate and \eqref{eq:feedback-charge} bound the
$e_k$ component of the diagonal error by $C_{\rm old}e^{-c|k|}/n$.
For $n\in\mathcal N_t$ the rotation fixes the section $u=v=0$
pointwise. For $n=t$ the phases cancel and the action translation
in the incoming term $y\cdot B_y(w)$ adds $-q_t\cdot B_y(w)/t$ to the
paired derivative. Each $B_y[e_k]$ has charge $-k$, so the ordinary
coefficient bound and \eqref{eq:feedback-charge} give
$\|B_y[e_k]\|_*\le C_{\rm old}e^{-c|k|}$. The component estimate thus
holds also for $n=t$. Summing with the weight $(1+|k|)^q$ proves
\eqref{eq:feedback-balanced-localization}.

\paragraph{Limits of the prepared diagonal coefficients.}
Fix $t$ and consider the preparation of Theorem~\ref{thm:prep-finite}.
Proposition~\ref{prop:global-scalar-pullback} and
Theorem~\ref{thm:gen-dispersion-history} give
$\|p_m-m-a\|_*\le C_t/m$ on a common Cartesian product after
selected-phase averaging. Cauchy's formula gives the same order
for $\partial_u\partial_v(p_m-m-a)$ and $\partial_\alpha(p_m-m-a)$
on smaller disks, including differences at retained labels.
At the center, $\partial_u\partial_v$ of an averaged function of
$r=uv$ is its derivative in $r$. Thus the coefficients of $rr_m$
and $\alpha r_m$ tend to $a_r|_0$ and $a_\alpha|_0$, respectively,
as $m\to\infty$. This identifies the limits at fixed $t$. To bound the
remainders uniformly in $t$ after multiplication by $m$, we use the
incoming estimates and treat the quartic terms individually.

\subsubsection{Quartic terms generated by the cubic flow}

With weights two for $y,\alpha$ and one for $u,v,w$, only the terms
of weight four in the prepared Hamiltonian contribute to the slopes
at the center. Substitution of $\alpha=j\cdot y+r+S_w$ preserves weight.
By \eqref{eq:prep-bracket-degree}, the bracket of a term of weight $c$
with $F_d$ has weight $c+d-2$ whenever it is nonzero. Thus the flows
of $F_5$ and $F_6$ leave the quartic terms unchanged. We compute the
terms generated by $F_3$ and account below for the diagonal corrections
from $F_4$.

Write $x=(u,v)$ for the selected pair. A monomial has zero charge at
$t$ if and only if $u$ and $v$ occur with equal powers.
The cubic Hamiltonian $H_3$ consists of terms of the types
\[
 x^3,\quad yx,\quad x^2w,\quad xw^2,\quad
 w^3,\quad yw,\quad \alpha x,\quad\alpha w.
\]
The projection $\mathcal J_{\rm rem}$ in \eqref{eq:prep-jet-range} omits
$w^3$ and $yw$, while
$\mathcal P$ retains the diagonal terms $xr_m$, where $r_m=w_mw_{-m}$.
Thus $U_3=(I-\mathcal P)\mathcal J_{\rm rem}H_3$ consists of the
other cubic terms, including $\alpha x$ and $\alpha w$.
The equation for $F_3$ uses only $N_2$, the projected cubic and the
coefficient inverses of Subsection~\ref{sec:prepared-generators}.
It is independent of the slope estimates below.

As in \eqref{eq:gen-actual-list}, write $y\cdot b_3^{\rm tan}(\theta,u,v)$
for the old-action part of $F_3$. The bracket $\{N_2,F_3\}$ lies in
the range of $\mathcal J_{\rm rem}$. Indeed, all terms preserve the
monomials of $F_3$ in $(y,u,v,w)$ except
$(N_2)_\theta\cdot(F_3)_y$, which gives a retained diagonal.
Thus \eqref{eq:prep-homological} and $\mathcal P F_3=0$ give
$\{N_2,F_3\}=-U_3+D_3$, where
\[
 D_3=\sum_{m\in\mathcal N_t}\frac{r_m}{m}\,
                  \partial_\theta\vartheta_m\cdot b_3^{\rm tan} .
\]
Set $P_3=-\{N_2,F_3\}=U_3-D_3$. Bracketing with $F_3$ raises weight
by one. The double bracket of $N_2$ contributes
$\tfrac12\{\{N_2,F_3\},F_3\}=-\tfrac12\{P_3,F_3\}$.
Thus the quartic term added by the time-one flow of $F_3$ is
\begin{equation}
 \begin{aligned}
 \Delta H_4
 &=\{H_3,F_3\}-\tfrac12\{P_3,F_3\}\\
 &=\tfrac12\{U_3,F_3\}+\{H_3-U_3,F_3\}+\tfrac12\{D_3,F_3\}.
 \end{aligned}
 \label{eq:feedback-exact-quartic}
\end{equation}

In a Poisson bracket we call the contribution from differentiation
in one conjugate pair a contraction. Among the terms independent
of $\alpha$, only $r^2$, $rr_m$ and $yr$ contribute to the
$r$-derivatives at the center in
\eqref{eq:ph-self}--\eqref{eq:ph-future}.
Table~\ref{tab:cubic-pairings} lists the relevant pairings in
\eqref{eq:feedback-exact-quartic}. One factor comes from $F_3$, which
contains no $w^3$, $yw$ or $xr_m$ terms. In the rows for $w^3$ and $yw$,
$rw$ denotes the term $rf_t(w)$ of $F_3$ obtained by solving the
homological equation for $rL_t(w)$ (Lemma~\ref{lem:feedback-balanced}).
In the first row, a normal
contraction leaving the pair $m,-m$ requires the two input pairs to
be negatives of each other. Thus neither pair can be diagonal.
An old angle--action bracket of $xw^2$ with $yx$ preserves both normal
indices, so it can give $rr_m$ only from a diagonal pair.

\begin{center}\begin{minipage}{\linewidth}\centering\small
\captionof{table}{Cubic pairings contributing to $r^2$, $rr_m$ and $yr$, with $x=(u,v)$ and $r=uv$.}
\label{tab:cubic-pairings}
\begin{tabular}{@{}p{0.29\linewidth}p{0.67\linewidth}@{}}
\toprule
Monomials paired & Terms contributing to the $r$-derivatives\\ \midrule
$xw^2$ with $xw^2$ &
The bracket in $w$ gives $rr_m$ for both sign patterns.\\
$x^2w$ with $x^2w$ &
The bracket in $w$ gives $r^2$. In $(u,v)$, factors with charges
$2$ and $-2$ at $t$ give $rr_m$. If both factors are proportional
to $r$, their $(u,v)$-bracket vanishes.\\
$w^3$ with $rw$ &
For $rr_m$, differentiate the normal bracket in $w_m,w_{-m}$
(see Lemma~\ref{lem:feedback-balanced}).\\
$yw$ with $rw$ &
The bracket in $w$ gives $yr$. The bracket in $(\theta,y)$ gives
$rr_m$ with a coefficient exponentially small in $m$.\\
$x^3$ with $x^3$ or $yx$ &
Two $x^3$ terms give $r^2$ in $(u,v)$. With $yx$, the brackets
in $(\theta,y)$ and $(u,v)$ give $r^2$ and $yr$, respectively.\\
Retained $xr_m$ with $x^3$ or $yx$ &
Both give $rr_m$, in $(u,v)$ and $(\theta,y)$, respectively.
The $D_3$ term has factor $1/2$. Before multiplying by $m$, subtract
the limit of the $rr_m$ coefficient as $m\to\infty$ at fixed $t$.\\
$yx$ with $yx$ &
The $yr$ coefficient from $(\theta,y)$ is exponentially small in $t$.\\
\bottomrule
\end{tabular}
\end{minipage}\end{center}

\begin{lemma}[Opposite-sign normal pairs]
\label{lem:feedback-opposite}
For sufficiently large $t$ on the retained set of old labels, let
$m\in\mathcal N_t$ and $d\ne0$. Let $c_{m,d}$ be the coefficient
of $rr_m$ produced by contracting the remaining normal factors of
$u w_s w_{-(s+d)}$ and $v w_{-s}w_{s+d}$ at shift $d$ in
\eqref{eq:feedback-exact-quartic}. The uncontracted pair is at $m$,
so $s=m-d$ or $s=m$. Only pairs $s,s+d\in\mathcal N_t$ are included.
Then
\[
 \sup_{m\in\mathcal N_t}
 \left\|m\sum_{d\ne0}c_{m,d}\right\|_*
 \le C_{\rm old}\bigl(1+t^{B_*}e^{-ct^{1/3}}\bigr).
\]
For fixed $t$ the coefficient $\sum_{d\ne0}c_{m,d}$ tends to zero
as $m\to\infty$. Its product with $m$ can have a nonzero limit.
\end{lemma}

\begin{proof}
Fix $d\ne0$. Write $q_s=u w_s w_{-(s+d)}$ and
$q_s^-=v w_{-s}w_{s+d}$, with coefficients $A_{s,t,d}$ and
$B_{s,t,d}$ as in \eqref{eq:feedback-cubic-symbol}. Their bracket is
\[
 \{q_s,q_s^-\}
   =i\bigl[t r_sr_{s+d}+srr_{s+d}-(s+d)rr_s\bigr].
\]
Write $\lambda_{s,d}=\Omega_{s+d}-\Omega_s-\nu_t$ for the mean gap
and $\zeta_{s,d}=\vartheta_{s+d}-\vartheta_s$ for its oscillatory part.
For this pair abbreviate $A=A_{s,t,d}$, $B=B_{s,t,d}$, and put
\[
 L_{s,d,\pm}=\pm i\omega\cdot\partial_\theta+\lambda_{s,d}+\zeta_{s,d},
 \qquad
 S_{s,d}=\tfrac12\bigl(A L_{s,d,-}^{-1}B+B L_{s,d,+}^{-1}A\bigr).
\]
The generator coefficients are $iL_{s,d,+}^{-1}A$ and
$-iL_{s,d,-}^{-1}B$. The term $\tfrac12\{U_3,F_3\}$ in
\eqref{eq:feedback-exact-quartic} contributes to $rr_m$ for
$s=m-d$ and $s=m$, giving
\begin{equation}\label{eq:feedback-two-paths}
 c_{m,d}=(m-d)S_{m-d,d}-(m+d)S_{m,d}.
\end{equation}
Include the first term only if $m-d\in\mathcal N_t$ and the second only if
$m+d\in\mathcal N_t$. When $\zeta_{s,d}=0$ and $A,B$ are independent
of $\theta$, one has $S_{s,d}=AB/\lambda_{s,d}$. For illustration, take
exact quadratic dispersion and only the shift $d=t$, with $A=a$, $B=b$
independent of $s$ and $\theta$. Then $\lambda_{s,t}=2st$ and, for
all sufficiently large $m$,
\[
 c_{m,t}=(m-t)\frac{ab}{2(m-t)t}-(m+t)\frac{ab}{2mt}
        =-\frac{ab}{2m}.
\]
The interaction generated by the cubic term in \cite[arXiv version, Theorem~2,
(23)]{BGgBO} has the same $1/\max(m,t)$ dependence for $m>t$.

Put $D=d-t$ and $K_t=t^{1/3}$. First suppose $|D|\le K_t$.
We estimate the two terms of \eqref{eq:feedback-two-paths} separately
for $m\le C_1t$ and use their cancellation for larger $m$, with $C_1$
a sufficiently large constant. The mean gap is
\[
 \lambda_{s,d}=2sd+d^2-t^2+O(1)
              =2t(s+D)+2sD+D^2+O(1).
\]
If $s\ge4|D|+C$, then $|\lambda_{s,d}|\ge cts$. Otherwise
$s\le C(1+|D|)$ and $|s+D|=|s+d-t|\ge1$ since $s+d=t$
is excluded. As $(1+|D|)^2=o(t)$ uniformly in this range,
$|\lambda_{s,d}|\ge ct$.

For $m\le C_1t$ each admissible index
$s\in\{m-d,m\}$ is $O(t)$, and these two bounds give
\[
 \frac{s(s+d)}{\inf_\eta|\lambda_{s,d}|}\le C(1+|D|).
\]
The numerator includes the factor $m$ for each term of
\eqref{eq:feedback-two-paths}. By \eqref{eq:feedback-cubic-symbol},
$\|A_{s,t,d}\|_*+\|B_{s,t,d}\|_*\le C_{\rm old}e^{-c|D|}$ even
for widely separated indices. Since
$|\lambda_{s,d}|\ge ct$, \eqref{eq:feedback-inverse} gives the summable
majorant $C(1+|D|)e^{-c|D|}$ for $m\|c_{m,d}\|_*$ even when only one
term is present.

For $m>C_1t$ and $t$ large, $m-d,m,m+d$ are comparable and exceed
every site in $S\cup\{t\}$ throughout $|D|\le K_t$.
Put $a=a_{t,d}$ and $b=b_{t,d}$. For both indices $s\in\{m-d,m\}$,
the source estimate \eqref{eq:feedback-cubic-symbol} and the expansion
following \eqref{eq:feedback-inverse} give
\[
 S_{s,d}=\frac{ab}{2sd}+E_{s,d},\qquad
 \|E_{s,d}\|_*\le C e^{-c|D|}/s^2 .
\]
Indeed $d$ is comparable to $t$, and replacing $\lambda_{s,d}^{-1}$
by $(2sd)^{-1}$ costs $C(1+|d^2-t^2|)/(s^2d^2)$ in the old
parameter norm. The source errors are $O(e^{-c|D|}/s)$ and the
inverse contributes a factor $O(1/(s|d|))$. Since $a,b$ are independent
of $s$, substitution in \eqref{eq:feedback-two-paths} gives the
following cancellation pointwise in the old angles.
\[
 c_{m,d}=-\frac{ab}{2m}+(m-d)E_{m-d,d}-(m+d)E_{m,d}.
\]
It follows that $m\|c_{m,d}\|_*\le Ce^{-c|D|}$.

For $|D|>K_t$ set $X_D=1+t+|D|$ and $M_d=C(1+t^2+d^2+\max(S\cup\{0\}))$.
If $m>M_d+2|d|$, both terms are present and $s$ is comparable to $m$.
Since $|d|\ge1$ and $s>M_d$, the term $2sd$ dominates
$d^2-t^2+O(1)$ for large enough $C$, giving $|\lambda_{s,d}|\ge c s|d|$.
The bounded frequency shifts and their old-parameter differences give
\[
 \left\|\lambda_{s,d}^{-1}-(2sd)^{-1}\right\|_*
 \le \frac{C(1+t^2+d^2)}{s^2d^2}.
\]
The same source and inverse estimates now bound $\|E_{s,d}\|_*$
by $C(1+t^2+d^2)e^{-c|D|}/s^2$. The same cancellation therefore
gives $m\|c_{m,d}\|_*\le C(1+t^2+d^2)e^{-c|D|}$.

Suppose now that $m\le M_d+2|d|$. For fixed $m,D$ there are at
most two terms in \eqref{eq:feedback-two-paths}. In each term
the contraction factor, including the output weight $m$, satisfies
\[
 s(s+d)\le (M_d+3|d|)^2\le C_{\rm old} X_D^4 .
\]
On a fixed smaller strip the basic inverse estimate of
Lemma~\ref{lem:csinv-scalar}, including weighted parameter differences,
gives a factor at most $C_{\rm old}(\gamma_t^{-1}+\kappa\gamma_t^{-2})$.
With $A$ the exponent in $\gamma_t=\bar\gamma\langle t\rangle^{-A}$,
this factor is $O_{\rm old}(\langle t\rangle^{2A})$.
Using \eqref{eq:feedback-cubic-symbol} in this range and the cancellation
above for $m>M_d+2|d|$, we obtain
\[
 \sup_{m\in\mathcal N_t}
 \sum_{\substack{d\ne0\\ |d-t|>K_t}}m\|c_{m,d}\|_*
 \le C_{\rm old}\langle t\rangle^{2A}
     \sum_{|D|>K_t} X_D^4 e^{-c|D|}
 \le C'_{\rm old}\langle t\rangle^{2A+4} e^{-cK_t/2}.
\]
Indeed, $X_D\le(1+t)(1+|D|)$ and
$\sum_D(1+|D|)^4e^{-c|D|/2}<\infty$.
Together with the estimate for $|D|\le K_t$ this proves the assertion.
\end{proof}

\begin{lemma}[Same-sign normal pairs and the terms $u^2w_{\pm n},v^2w_{\pm n}$]
\label{lem:feedback-other-unbalanced}
Let $C_{\rm self}$ and $C_m$ denote the coefficients of $r^2$ and
$rr_m$ produced in \eqref{eq:feedback-exact-quartic} by contracting
$xw^2$ terms with same-sign normal pairs or $x^2w$ terms with
$\ell=\pm2$. For sufficiently large $t$, take the norm over the set
of old labels passing both zero-action tests at $t$. Then
\[
 \|2tC_{\rm self}\|_*+\sup_{m\in\mathcal N_t}\|mC_m\|_*
 \le C_{\rm old}\bigl(1+t^{B_*}e^{-ct^{1/3}}\bigr).
\]
\end{lemma}

\begin{proof}
Cauchy's estimate in unit normal directions on the incoming product
bounds these cubic coefficients uniformly. The rotation only multiplies
them by bounded phase factors. On a smaller strip \eqref{eq:feedback-charge} gives
exponential decay in the old spatial charge $D$.
For $u w_{-m}w_{-n}$ put $D=m+n-t$ and first take $|D|\le t^{1/3}$.
The mean gap in Lemma~\ref{lem:csinv-signed-family} is
\[
 \lambda=\Omega_m+\Omega_n-\nu_t
 =-2mn+2D(m+n)-D^2+O(1).
\]
If $\min(m,n)\ge C(1+|D|)$ for sufficiently large $C$, then
$|\lambda|\ge cmn$. Since $\max(m,n)\ge(t-t^{1/3})/2$, this also gives
$|\lambda|\ge c't$, as required in \eqref{eq:feedback-inverse}.
Otherwise name the smaller index $m$ and use
\[
 \lambda=-2t(m-D)+m^2+(D-m)^2+O(1).
\]
The integer $m-D$ cannot vanish, since that would
give $n=t$. For $|D|\le t^{1/3}$ the two squares are
$O((1+|D|)^2)=o(t)$, so $|\lambda|\ge ct$ for all sufficiently large $t$.
For $m\ne n$ the normalized contraction numerator is $mn$. When
$m=n$, differentiating the repeated factor in $u w_{-m}^2$ and its
conjugate gives $4m^2$. In either case division by $|\lambda|$
gives $O(1+|D|)$. Both normal indices are at most $t+|D|$.

For $q=u^2w_{-n}$ put $D=n-2t$. If $|D|\le t^{1/3}$, then
$|\Omega_n-2\nu_t|\ge ct^2$. With $q^-=v^2w_n$, direct differentiation gives
$\{q,q^-\}=i(4t\,rr_n-nr^2)$. Applying $t\partial_r^2$ and
$n\partial_r\partial_{r_n}$ to the polynomial in parentheses gives
$-2tn$ and $4tn$, respectively. Both factors are $O(t^2)$, which the
gap absorbs. For the same-sign pairs, a fixed output $m$ and charge $D$
determine the partner $n=t+D-m$. For $u^2w_{-n}$,
$D$ fixes $n=2t+D$, also in the sum for $C_{\rm self}$.
By \eqref{eq:feedback-charge} the bounds for $|D|\le t^{1/3}$
are therefore summable uniformly in $t$.

The orientations $uw_mw_n$ and $u^2w_n$ have $|D|=t+m+n$ and
$|D|=2t+n$, respectively, so $|D|>t^{1/3}$.
Conjugation gives the terms containing $v$. For $|D|>t^{1/3}$ momentum gives
$m+n\le 2t+|D|$ for a same-sign pair and $n\le 2t+|D|$ for a
single normal. Put $X_D=1+t+|D|$. For each orientation the charge
fixes the sum $m+n$ or the single index $n$. Even counting all ordered
pairs gives at most $2X_D$ choices per orientation. The normalized
factors $mn,4m^2,2tn,4tn$ are bounded by $C X_D^2$. Thus, including
the inverse and weighted parameter differences, the contribution
at charge $D$ is at most
$C_{\rm old}\langle t\rangle^{2A}X_D^3e^{-c|D|}$ by
Lemma~\ref{lem:csinv-scalar} and \eqref{eq:feedback-charge}.
The sum is bounded by the large-charge estimate at the end of
the proof of Lemma~\ref{lem:feedback-opposite}.
\end{proof}

\begin{lemma}[Brackets with the generator $rf_t(w)$]
\label{lem:feedback-balanced}
With $L_t$ and $A_1$ as defined before \eqref{eq:feedback-balanced-localization},
let $rf_t(w)$ be the generator for $rL_t(w)$. Its brackets with
$rL_t(w)$, the cubic in $w$ and $y\cdot B_y(w)$
contribute $O_{\rm old}(1)$ to the $r$-derivatives of the selected
and old mean frequencies and to the pointwise $r$-derivative of each
remaining normal frequency in \eqref{eq:ph-self}--\eqref{eq:ph-future},
uniformly in the remaining site. For these terms, which are independent
of $\alpha$, the common quantity subtracted from the contribution to
$h_{rr}$ and from the coefficients of $rr_m$ is $\{A_1,f_t\}_w$.
\end{lemma}

\begin{proof}
At $\ell=0$ the inverse for terms linear in the remaining normal
variables preserves the angular charge of each coefficient of $L_t$.
On smaller strips in the old angles, \eqref{eq:feedback-charge} and the inverse estimate of
Lemma~\ref{lem:csinv-scalar} bound the $e_{\pm k}$ coefficients of
$f_t$ and, after a further strip loss, of $\partial_\theta f_t$
by $C_{\rm old}e^{-ck}$ for $k\in\mathcal N_t$.
For linear forms $P,Q$ on the remaining normals, the Gardner bracket
and the weighted norms in \eqref{eq:feedback-balanced-localization} give
\[
 \|\{P,Q\}_w\|_*\le \|P\|_{*,1}\|Q\|_{*,0}.
\]

The half bracket in \eqref{eq:feedback-exact-quartic} contributes
$\tfrac12r^2\{L_t,f_t\}_w$, whose second derivative in $r$ is
$\{L_t,f_t\}_w$. The bracket of the cubic in $w$ with
$rf_t$ contributes $\{L_m,f_t\}_w$ to the coefficient of $rr_m$.
Indeed, paired differentiation in $w_m,w_{-m}$ commutes with the
normal bracket against the linear form $f_t$, including when an
index is repeated. At fixed $t$, the bracket bound and
\eqref{eq:feedback-balanced-localization} give
$\{L_m,f_t\}_w\to\{A_1,f_t\}_w$ in the old parameter norm as
$m\to\infty$. Subtracting this common coefficient gives
\[
 t\big\langle\{L_t-A_1,f_t\}_w\big\rangle_\theta,\qquad
 m\{L_m-A_1,f_t\}_w
\]
for the selected mean slope and the remaining pointwise slopes from
these two sources. Equation~\eqref{eq:feedback-balanced-localization}
bounds both expressions by $C_{\rm old}$.

The old angle--action bracket of $y\cdot B_y(w)$ with $rf_t(w)$ is
$-r B_y(w)\cdot\partial_\theta f_t(w)$. Both linear factors have
exponentially decaying coefficients by \eqref{eq:feedback-charge}.
Its $rr_m$ coefficient is therefore $O_{\rm old}(e^{-cm})$ and has
zero common limit. The normal bracket contributes
$r y\cdot\{B_y,f_t\}_w$. By \eqref{eq:ph-old-row} the joint contribution
to the derivative of the old mean frequencies is
$\langle\{B_y,f_t\}_w-j\{A_1,f_t\}_w\rangle_\theta$, which is bounded.
\end{proof}

It remains to consider the cubics in the finite variables and the
retained terms $xr_m$ in Table~\ref{tab:cubic-pairings}.
The coefficients of $x^3,yx$ and their generator coefficients have
old charges of magnitude at least $t$, so their norms on a smaller
strip are bounded by $C_{\rm old}t^{B_*}e^{-ct}$.
For the retained $xr_m$ terms, \eqref{eq:feedback-cubic-symbol} at
$d=0$ gives a principal coefficient of size $O_{\rm old}(e^{-ct})$
and a remainder of size $O_{\rm old}(e^{-ct}/m)$. Their brackets
with the finite-variable cubics can thus have a common $rr_m$
coefficient, of size $O_{\rm old}(t^{B_*}e^{-ct})$. After subtraction,
the remainder is $O_{\rm old}(t^{B_*}e^{-ct}/m)$, including the
angular derivatives on a smaller strip. The coefficient in $D_3$
already has the factor $1/m$ and zero common limit.

\subsubsection{Terms linear in the central parameter}

Write $\alpha U(w)$ for the term in $H_3$ linear in both $\alpha$ and
$w$. Let $f_\alpha(w)$ be the linear form multiplying $\alpha$ in
the corresponding term of $F_3$. With $\delta=\{N_2,\cdot\}$, the
equations for this generator and for $rf_t$ in
Lemma~\ref{lem:feedback-balanced} reduce to
$\delta f_\alpha=-U$ and $\delta f_t=-L_t$.
Both equations use the inherited nonresonance condition for one
remaining normal factor at $\ell=0$
(Corollary~\ref{cor:csinv-inherited-cut}). For $k\in\pm\mathcal N_t$
the coefficient $U[e_k]$ has old spatial charge $-k$. By
\eqref{eq:feedback-charge} and Lemma~\ref{lem:csinv-scalar},
the coefficients of $f_\alpha$ are $O_{\rm old}(e^{-c|k|})$ on a
smaller old-angle strip, as are those of $\partial_\theta f_\alpha$
after a further strip loss.

Let $C_{\rm in}$ be the $\alpha$-derivative of the spatial mean of the
incoming principal symbol, taken at fixed phase variables and evaluated
on the zero section. For
$n\in\mathcal N_t\cup\{t\}$, with $r_t=r$, the coefficient of
$\alpha r_n$ before the cubic flow is $C_{\rm in}+\epsilon_n^{\rm in}/n$, where
$\sup_n\|\epsilon_n^{\rm in}\|_*\le C_{\rm old}$. This follows from the normalized
diagonal bound for $\partial_\alpha Q$ following \eqref{eq:feedback-incoming-pair}.
At $n=t$ the rotation changes $h_{r\alpha}$ by
$-q_t\cdot h_{y\alpha}/t$ and leaves $a_\alpha$ fixed.

\begin{lemma}[Cancellation in the mean coefficient of $\alpha r$]
\label{lem:ph-central-coboundary}
Put $C=\{A_1,f_\alpha\}_w$ and $K=\{f_t,f_\alpha\}_w$.
In the quartic correction $\Delta H_4$ of \eqref{eq:feedback-exact-quartic},
the pairings of $rL_t$ with $\alpha f_\alpha$ and of $\alpha U$ with $rf_t$
contribute the following term to the coefficient of $\alpha r$.
\begin{equation}\label{eq:feedback-central-coboundary}
 S_t:=\tfrac12\{L_t,f_\alpha\}_w+\tfrac12\{U,f_t\}_w
     =C+\tfrac12\delta K+\{L_t-A_1,f_\alpha\}_w .
\end{equation}
The corresponding coefficient of $\alpha r_m$ from the cubic
in $w$ is $\{L_m,f_\alpha\}_w$, and
\[
 t\big\|\langle S_t-C\rangle_\theta\big\|_*
 +\sup_{m\in\mathcal N_t}m\big\|\{L_m,f_\alpha\}_w-C\big\|_*
 \le C_{\rm old}.
\]
Taken together, the terms linear in $\alpha$ contribute $O_{\rm old}(1)$
to the $r$-derivatives of the mean tangential frequencies
in \eqref{eq:ph-self}--\eqref{eq:ph-old-row} and, pointwise in $\theta$,
to the $r$-derivative of each remaining normal frequency in
\eqref{eq:ph-future}, uniformly in $m$.
\end{lemma}

\begin{proof}
The terms $rL_t$ and $\alpha U$ occur in $U_3$, so their pairings with
$\alpha f_\alpha$ and $rf_t$, respectively, each carry the factor $1/2$
in \eqref{eq:feedback-exact-quartic}. The cubic in $w$ occurs in
$H_3-U_3$, so its pairing with $\alpha f_\alpha$ has coefficient $1$.
As in Lemma~\ref{lem:feedback-balanced}, differentiation in $w_m,w_{-m}$
commutes with the normal bracket against the linear form $f_\alpha$,
including when an index is repeated.

Since $f_t,f_\alpha$ are independent of $y,u,v$, their bracket $K$
is a scalar function of the old angles at each label. Jacobi's identity
and the two homological equations give
\[
 -\omega\cdot\partial_\theta K=\delta K
 =\{\delta f_t,f_\alpha\}+\{f_t,\delta f_\alpha\}
 =\{U,f_t\}_w-\{L_t,f_\alpha\}_w .
\]
One may first truncate $N_2,f_t,f_\alpha$ to the same finite set
of remaining sites. Since $N_2$ is diagonal in the remaining normal
variables, this truncation preserves the equations for the linear forms
$f_t,f_\alpha$. The exponentially decaying coefficients absorb the polynomial
frequency and bracket factors when the truncation is removed.
This proves \eqref{eq:feedback-central-coboundary}. At each retained label the coboundary $\delta K$
has zero mean in $\theta$. The bracket estimate in
Lemma~\ref{lem:feedback-balanced} and \eqref{eq:feedback-balanced-localization}
now give the claimed bound for the selected mean and the pointwise
$O_{\rm old}(m^{-1})$ error in the remaining coefficients.

\emph{The full coefficient of $\alpha r_m$.}
To find the limit of the $\alpha r_m$ coefficient as $m\to\infty$,
we must also pair $xr_m$ with the generator for $\alpha x$ in $(u,v)$. At $d=0$,
\eqref{eq:feedback-cubic-symbol} bounds the principal coefficients by
$O_{\rm old}(e^{-ct})$ and the remainders by $O_{\rm old}(e^{-ct}/m)$.
The bracket and inverse cost at most a fixed power of $t$. Hence this
pairing contributes $E_t(\theta)+O_{\rm old}(t^{B_*}e^{-ct}/m)$ to
the coefficient of $\alpha r_m$, where $E_t$ comes from the principal
coefficients and $\|E_t\|_*\le C_{\rm old}t^{B_*}e^{-ct}$.
The bracket $\tfrac12\{D_3,F_3\}$ in
\eqref{eq:feedback-exact-quartic} also pairs $D_3$ with the generator
for $\alpha x$. Each factor linear in $(u,v)$ has old spatial charge
of magnitude $t$. Together with the factor $1/m$ in $D_3$, this bounds
the coefficient by $C_{\rm old}t^{B_*}e^{-ct}/m$. Its common limit is zero.

Pairing $y\cdot B_y(w)$ with $\alpha f_\alpha(w)$
gives $-\alpha B_y(w)\cdot\partial_\theta f_\alpha(w)$ in the old
angle--action bracket. Its $\alpha r_m$ coefficient is
$O_{\rm old}(e^{-cm})$. Its normal bracket gives the bounded term
$\alpha y\cdot\{B_y,f_\alpha\}_w$.

In the other pairings contributing to $\alpha r$ or $\alpha y_i$,
the two factors have opposite old spatial charges of magnitude $t$.
The old angle--action bracket of $yx$
with $\alpha x$ can give $\alpha r$. The selected contractions giving
$\alpha r$ or $\alpha y_i$ are, up to conjugation,
\[
 \{u^2v,\alpha v\}_{u,v}=2it\,\alpha r,\qquad
 \{y_i u,\alpha v\}_{u,v}=it\,\alpha y_i .
\]
By \eqref{eq:feedback-charge} their contributions are
$O_{\rm old}(t^{B_*}e^{-ct})$ on a smaller strip.

The incoming $h_{y\alpha}$ is bounded by the estimates for
$\partial_\alpha Q$ at fixed phase variables. Together with the normal
bracket and the selected pairings above, this bounds the coefficient of
$\alpha y$ uniformly in $t$. Its oscillatory part has zero spatial charge.
At weight four we invert $\omega\cdot\partial_\theta$ on this zero-mean
part to obtain the generator $\alpha y\cdot b_\alpha(\theta)$.
Lemma~\ref{lem:csinv-scalar} with the inherited threshold gives
$\|b_\alpha\|_*\le C_{\rm old}$ on a smaller strip.
For both $z=\alpha$ and $z=r$ the corresponding bracket is
\[
 \{N_2,z y\cdot b_z\}
 =-z y\cdot(\omega\cdot\partial_\theta)b_z
 +z\sum_{m\in\mathcal N_t}\frac{r_m}{m}\,
                      b_z\cdot\partial_\theta\vartheta_m .
\]
Since $\nu_t$ is independent of $\theta$, the second term is the
diagonal correction from $zy\cdot b_z$ in \eqref{eq:prep-homological}.
Cauchy's estimate bounds $\partial_\theta\vartheta_m$ uniformly in $m$
on a smaller strip. Thus for $z=\alpha$ the coefficient of $\alpha r_m$
in this correction is $O_{\rm old}(1/m)$.
Altogether the prepared coefficient of $\alpha r_m$ is
\[
 C_{\rm in}+C+E_t+O_{\rm old}(m^{-1}),\qquad
 a_\alpha|_0=C_{\rm in}+C+E_t .
\]
Although $E_t$ is exponentially small in $t$, it is independent of $m$.
Subtracting the full limit $a_\alpha|_0$ pointwise before multiplying
by $m$ bounds the $\partial_\alpha d_m$ term in \eqref{eq:ph-future}
uniformly in $m$ and $t$.

\emph{The selected and old tangential means.}
For the selected coefficient, the zero-mean generator that removes
$\alpha r\,\delta K/2$ at weight four is
$-\alpha r(K-\langle K\rangle_\theta)/2$.
The same cohomological inverse removes the remaining oscillation in
the selected coefficient. The scalar coefficient of this $\alpha r$ generator is $O_{\rm old}(1)$,
and its selected vector field contains the factor $t$.
The generator is independent of $y$ and preserves $r$, so its bracket
with $N_2$ leaves the remaining diagonal unchanged. The selected
mean is consequently $\langle C_{\rm in}+C\rangle_\theta+
O_{\rm old}(t^{-1}+t^{B_*}e^{-ct})$. Since $t\|E_t\|_*$ is bounded,
\eqref{eq:ph-self} gives $t\|\langle h_{r\alpha}-a_\alpha
\rangle_\theta\|_*=O_{\rm old}(1)$.

For the old mean frequencies in \eqref{eq:ph-old-row}, both the prepared
$h_{y\alpha}$ and $a_\alpha$ are bounded by the estimates above.
A term $A(\theta)\alpha^2$ contributes zero to $h_r,h_y$ at fixed
$\alpha$ and to $a$, so it leaves all three reduced slopes unchanged.
\end{proof}

\subsubsection{The reduced frequency slopes}

\emph{The old tangential frequencies.}
To estimate \eqref{eq:ph-old-row}, write the terms in the prepared
Hamiltonian linear in $y$ and proportional to $r$ or $\alpha$ as
$y\cdot(r V_t+\alpha B_\alpha)$,
where $V_t=h_{yr}|_0$ and $B_\alpha=h_{y\alpha}|_0$. Before the rotation,
$V_t^{\rm in}=\partial_y p_t^{\rm in}|_0$ is bounded by the diagonal
estimates and $B_\alpha^{\rm in}=h^{\rm in}_{y\alpha}|_0$ by the
bounds on the first derivative in $\alpha$. The shift $y\mapsto y-rq_t/t$
adds $-h_{yy}^{\rm in}|_0\,q_t/t$ to $V_t^{\rm in}$.

Among the pairings giving $ry$ in Table~\ref{tab:cubic-pairings},
Lemma~\ref{lem:feedback-balanced} bounds the bracket in $w$ of
$y\cdot B_y(w)$ with $rf_t(w)$. Every other such pairing has a factor
linear in $(u,v)$ with old spatial charge of magnitude at least $t$.
Thus the coefficient of $ry$ is bounded in the old parameter norm.
As for $b_\alpha$, the inherited scalar inverse applied to the
oscillatory part gives the generator $ry\cdot b_r(\theta)$ with
$\|b_r\|_*\le C_{\rm old}$ on a smaller strip. By the bracket formula
in the proof of Lemma~\ref{lem:ph-central-coboundary} with $z=r$, the induced $rr_m$
coefficient is $O_{\rm old}(1/m)$. The bracket with $N_2$ preserves
each off-diagonal index pair in $F_4$. Theorem~\ref{thm:prep-finite}
retains the full angular coefficient of every remaining diagonal
and removes the oscillatory parts of the scalar and $y$-linear terms
with $\ell=0$.

By \eqref{eq:ph-old-row}, the derivative of the old mean frequencies is
$\langle V_t+B_\alpha-j(a_r+a_\alpha)|_0\rangle_\theta$.
The incoming derivatives $a_r,a_\alpha$ are bounded on smaller old domains.
Lemmas~\ref{lem:feedback-balanced} and~\ref{lem:ph-central-coboundary}
bound the corrections from $rf_t$ and the terms linear in $\alpha$,
including the correction to $B_\alpha$. The other cubic contributions to the common derivatives
come from the retained $xr_m$ terms and are
$O_{\rm old}(t^{B_*}e^{-ct})$ by \eqref{eq:feedback-cubic-symbol}
at $d=0$. The remaining terms of Lemmas~\ref{lem:feedback-opposite}
and~\ref{lem:feedback-other-unbalanced} have zero common limit. Hence
\begin{equation}
 \left\|\left.\frac{d}{dr}\langle\Gamma_{\rm old}\rangle_\theta\right|_0\right\|_*
 \le C_{\rm old}+C_{\rm old}t^{B_*}e^{-ct}=O_{\rm old}(1).
 \label{eq:feedback-old-row}
\end{equation}

\Needspace{5\baselineskip}
\begin{theorem}[Slopes of the mean reduced frequencies at zero action]
\label{thm:prepared-feedback}
Fix an old stage with the component decomposition and bounds of
Subsection~\ref{sec:prepared-feedback}, including
\eqref{eq:feedback-incoming-pair}, the margins
\eqref{eq:feedback-strict-margins} and the bounds on the diagonal primitives.
In particular, the incoming chart satisfies the hypotheses
of Proposition~\ref{prop:history-frame-composition} on a common product
where Proposition~\ref{prop:history-local-diagonal} applies to $f$ and $f''$.
Fix the divisor exponent $\tau_0$, $0<\gamma_{\rm old},\bar\gamma\le1$
and $A\ge0$. For $\ell=0$ use the inherited threshold $\gamma_{\rm old}$
on $\mathbb N\setminus S$, including $t$, as in
Corollary~\ref{cor:csinv-inherited-cut}. For $0<|\ell|\le6$ use
$\gamma_t=\bar\gamma\langle t\rangle^{-A}$ in \eqref{eq:prep-divisors}
with normal indices in $\mathcal N_t$. Both tests impose momentum
conservation and involve at most two normal factors.
There exist $t_*,C_{\rm old},c>0$ and a finite $B_*>0$, depending
only on these data and the old domains, with the following property.

For $t\notin S$, $t\ge t_*$, take the Cartesian preparation of $H-E$
in Theorem~\ref{thm:prep-finite}, with the weights and projection
in \eqref{eq:prep-grading}--\eqref{eq:prep-jet-range}. Require each multiplier of
$\mathcal Q$ to be independent of the remaining normal variables
when it is inserted. In $\|\cdot\|_*$ use the old frequency coordinates
$\eta$ to compare all pairs of labels passing both tests at $t$.

At each fixed retained label $p$, vary $r=uv$ on $y=w=0$, $\alpha=r$.
Use $h,a,d_m$ from Lemma~\ref{lem:ph-physical-reduced} and recall that
$g_m=d_m$ for $m\in\mathcal N_t$. Define
\[
 d_t(p)=t\left.\frac{d}{dr}
 \big\langle(h_r-a)(\theta,0,r,r)\big\rangle_\theta\right|_{r=0},
 \qquad
 \overline g_m^{\rm red}(r)=
              \big\langle g_m(\theta,0,r,r)\big\rangle_\theta .
\]
On the graph $\overline g_m^{\rm red}=\langle\Omega_m^{\rm red}-m^2\rangle_\theta$.
Then
\begin{align}
 \|d_t-\mu_*t\|_*&\le C_{\rm old}
       \bigl(1+t^{B_*}e^{-ct^{1/3}}\bigr),\notag\\
 \sup_{m\in\mathcal N_t}
       \bigl\|(\overline g_m^{\rm red})'(0)\bigr\|_*
 &\le C_{\rm old}\bigl(1+t^{B_*}e^{-ct^{1/3}}\bigr),
 \label{eq:feedback-final}
\end{align}
where
\[
 \mu_*(p)=-\frac{\varepsilon}{2}
   \big\langle f^{(4)}(u_{\rm old}(p,\theta,x))\big\rangle_{x,\theta}.
\]
The old mean slope satisfies \eqref{eq:feedback-old-row} in the same norm.
\end{theorem}

\begin{proof}
Before rotating the selected pair, set $Q_f=\varepsilon\langle f(\Xi)\rangle_x$
and $a_{\rm loc}=\varepsilon\langle f''(\Xi)\rangle_x$. For every
incoming normal site $n$, define on the full incoming complex product
\[
 \widetilde R_n^{\rm loc}
   =nR^{Q_f}_{nn}=n\bigl(D_{e_n}D_{e_{-n}}Q_f-a_{\rm loc}\bigr).
\]
Proposition~\ref{prop:history-local-diagonal} bounds this family
and its prescribed derivatives on a common smaller product in the
old parameter norm. In particular, $\partial_u\partial_v \widetilde R_n^{\rm loc}$
is bounded uniformly in $n,t$, including $n=t$, since $e_{\pm t}$
are unit directions in $\mathcal A_0$.

At the center the $u^2v^2$ coefficient of $Q_f$ is
$\partial_u^2\partial_v^2 Q_f/(2!2!)$. Hence the local contribution
to $h_{rr}$ is $\tfrac12\partial_u^2\partial_v^2 Q_f$.
The local contribution to $a_r$ is $\partial_u\partial_v a_{\rm loc}$
by selected-phase averaging. Differentiating the identity for
$\widetilde R_t^{\rm loc}$ on the incoming product and then evaluating at the
center gives
\[
 (h_{rr}-a_r)_{\rm loc}
 =-\tfrac12\,\partial_u\partial_v a_{\rm loc}
       +\tfrac1{2t}\,\partial_u\partial_v \widetilde R_t^{\rm loc}.
\]
Apply Proposition~\ref{prop:history-local-diagonal} also to the density
$f''$, using the reciprocal profiles of
Proposition~\ref{prop:history-frame-composition}. It gives
$\partial_u\partial_v a_{\rm loc}
=\varepsilon\langle f^{(4)}(\Xi)\rangle_x+O_{\rm old}(t^{-1})$.
On the real old zero section each frozen map preserves momentum
and commutes with spatial translations. The phases in
\eqref{eq:cs-physical-map} therefore combine into one translation
at each old angle and label. Thus
$\langle f^{(4)}(\Xi)\rangle_x=\langle f^{(4)}(u_{\rm old})\rangle_x$
there. Taking the old-angle mean gives $t\langle(h_{rr}-a_r)_{\rm loc}\rangle_\theta
=\mu_*(p)t+O_{\rm old}(1)$.

For the incoming BO quartic and the accumulated dispersion increment,
the principal spatial mean vanishes on the product. For each such
component $Q$, the normalized diagonal
$\widetilde R_n^Q=nR^Q_{nn}=nD_{e_n}D_{e_{-n}}Q$ is bounded by the component estimates
in \eqref{eq:feedback-incoming-pair}.
Proposition~\ref{prop:history-bo-quartic} treats the BO quartic and
Theorem~\ref{thm:gen-dispersion-history} treats the dispersion increments
in finite preparation.
The contribution of $Q$ to $h_{rr}-a_r$ is
$(2t)^{-1}\partial_u\partial_v \widetilde R_t^Q$. By Cauchy's estimate on a common
smaller incoming product and the bounds on the component sums assumed
after \eqref{eq:feedback-incoming-pair}, the total contribution is
$O_{\rm old}(t^{-1})$.

For an incoming multiple $Q=\mathcal Q\widetilde b$ of the constraint,
let $B=\overline{\widetilde b}|_{w=0}$, with the bar denoting the selected-phase
average. By the calculation following Lemma~\ref{lem:ph-transported-quotient},
$(h_r-a)_Q=(\alpha-j\cdot y-r)\partial_r B$.
The $r$-derivative at fixed $\alpha$ and the $\alpha$-derivative
at fixed $r$ therefore satisfy, at the center,
\[
 (h_{rr}-a_r)_Q=-\partial_r B,\qquad
 (h_{r\alpha}-a_\alpha)_Q=\partial_r B
     =R^{\partial_\alpha Q}_{tt}=O_{\rm old}(t^{-1}).
\]
Indeed, $(h_{r\alpha})_Q$ is the mixed entry of $\partial_\alpha Q$
at the selected pair and $(a_\alpha)_Q$ is its limiting diagonal.
The last estimate follows from the bound on $tR^{\partial_\alpha Q}_{tt}$
assumed after \eqref{eq:feedback-incoming-pair}.

After the preliminary changes, continue to write
$Q=\mathcal Q\widetilde b$. For the same preparation map $\chi_{\rm prep}$,
$Q\circ\chi_{\rm prep}=\mathcal Q(\widetilde b\circ\chi_{\rm prep})$
contributes zero to the reduced frequencies and their derivatives along
the momentum graph. The homological equation uses the
projection $(I-\mathcal P)\mathcal J_{\rm rem}$ of the full incoming
cubic, including the multiples of the constraint. The retained terms
also enter the quartic correction
\eqref{eq:feedback-exact-quartic}.

The identities for the rotation preceding \eqref{eq:feedback-strict-margins}
give $t\Delta(h_{rr}-a_r)=O_{\rm old}(1)$. For the remaining sites,
write $p_m^{\rm in},a^{\rm in},g_m^{\rm in}$ for the coefficients before
rotation. By \eqref{eq:feedback-incoming-pair} and Cauchy's estimate
in $e_t,e_{-t}$, $m\partial_r(p_m^{\rm in}-m-a^{\rm in})|_0$ is
bounded uniformly in $m,t$. The rotation translates the argument $y$
of $g_m^{\rm in}$ by $-rq_t/t$, changing its $r$-derivative by
$O_{\rm old}(t^{-1})$.

For the quartic terms independent of $\alpha$, combine
Lemmas~\ref{lem:feedback-opposite}--\ref{lem:feedback-balanced} and
Table~\ref{tab:cubic-pairings} with the retained $rr_m$ terms in
$\{N_2,ry\cdot b_r\}$. Lemma~\ref{lem:ph-central-coboundary} treats
the terms linear in $\alpha$.

To collect the contributions, let $[U]$ denote the coefficient of
$U$ in $\overline{H_{\rm prep}}$ at the center, before imposing
$\alpha=r$, and write $[zy]=([zy_i])_{i=1}^d$. With all derivatives
evaluated at the center, we have
\[
\begin{array}{c@{\qquad}c@{\qquad}c@{\qquad}l}
 z & [zr] & [zy] & [zr_m]\\
 \midrule
 r & \tfrac12 h_{rr} & V_t & a_r+m^{-1}\partial_r d_m\\
 \alpha & h_{r\alpha} & B_\alpha & a_\alpha+m^{-1}\partial_\alpha d_m
\end{array}
\qquad a_\alpha=C_{\rm in}+C+E_t .
\]
In the last column we subtract $a_z$ pointwise in the old angles
before multiplying by $m$. The subtraction for $z=\alpha$ includes
$E_t$, which is independent of $m$. The estimates above then give
$\sup_{m\in\mathcal N_t}\|\partial_z d_m\|_*\le C_{\rm old}$
uniformly in $t$ for both rows. For the selected mode we use the mean
estimate $t\|\langle h_{r\alpha}-a_\alpha\rangle_\theta\|_*
\le C_{\rm old}$ of Lemma~\ref{lem:ph-central-coboundary}.
Combining the two partial derivatives along the graph as in
\eqref{eq:ph-self} and \eqref{eq:ph-future} gives \eqref{eq:feedback-final}.
All bounds include differences between any two labels passing both
zero-action tests at $t$, as in \eqref{eq:feedback-inverse}.
\end{proof}

\paragraph*{Application at a finite stage.}
Theorem~\ref{thm:uniform-actual-feedback} applies
Theorem~\ref{thm:prepared-feedback} to $H_N-E_N$, with selected slope
$d_{t,N}$ and mean normal correction $\bar g^{\rm red}_{m,N}$.
Fix the inherited threshold and the rule for $\gamma_t$.
Under the small-background hypothesis of Remark~\ref{rem:uniform-mu},
with $\varepsilon a_4\ne0$, we can choose $t$ so that $d_{t,N}$
has the sign of $-\varepsilon a_4$ and magnitude at least $c_{\rm old}t$
on $E_{t,N}$ for every sufficiently large eligible $N$.
We then choose the amplitude scale and one such $N$
(Table~\ref{tab:enlargement-order}).
On the selected circle at $y=w=0$ we have $r=\alpha=\rho$. At this fixed $t$,
restoring the transported defect before the entry shears changes the
mean frequencies and their first $\rho$-derivatives by at most
$C_t\delta_N$ in the old parameter norm, uniformly in the remaining
normal index and eligible $N$ (Subsection~\ref{subsec:cs-chart-closure}).

\section{Finite normal form and passage to polar coordinates}
\label{sec:finite-preparation}

We add the phase of mode $t$ to the tangential angles.
For fixed $t$ we prepare $H-E$ in Cartesian coordinates, where $E$ is
the inherited defect. We use the estimates of Sections~\ref{sec:csinv} and~\ref{sec:scalar-pullbacks}
independently of the slope estimates in Section~\ref{sec:reduced-feedback}.
Corollary~\ref{cor:prep-zero-action} and Remark~\ref{rem:prep-polynomial-gamma}
bound the measure excluded when the action of mode $t$ is zero.
At each total weight from three to six, Theorem~\ref{thm:prep-finite}
normalizes the terms of weight at most two in the old action deviations $y$ and remaining normals $w$.
Each flow acts on the entire current transform of $H-E$.

After fixing the Cartesian domains and estimates, we choose the amplitude
scale $a$. In the polar estimates through Section~\ref{sec:cs-majorants},
$r$ denotes the normal radius. Near the real circle $|u|^2=\rho\in[a^2,2a^2]$,
the product denoted by $r$ in Section~\ref{sec:reduced-feedback} becomes
$uv=\rho+tY_t$ in \eqref{eq:prep-polar}, where $Y_t$ is the new action
deviation. The projected remainder has total weight at least seven,
giving $a^7/r^2$ in \eqref{eq:prep-P1}. Theorem~\ref{thm:prep-opening}
also estimates the transported defect. Corollary~\ref{cor:prep-opening-scales}
gives the initial KAM radii.

\subsection{Variables, weights and analytic assumptions}
\label{subsec:prep-analytic-input}

\paragraph*{Coordinates and the two weights.}
Let $(\theta,y)$ be the old canonical angles and action deviations, with
spatial indices $j=(j_1,\ldots,j_d)$. For the selected site
$t\in\mathbb N\setminus\{|j_1|,\ldots,|j_d|\}$ write $(u,v)$ for its
Cartesian coordinates. The remaining normal variables are
$w=(w_n,w_{-n})_{n\in\mathcal N_t}$, where
\[
 \mathcal N_t=\mathbb N\setminus\{t,|j_1|,\ldots,|j_d|\},\qquad
 \{u,v\}=it,\qquad \{w_n,w_{-n}\}=in .
\]
On the real locus $v=\overline u$ and $w_{-n}=\overline{w_n}$.
The selected mode then has squared amplitude $uv$ and canonical action $uv/t$.
We hold $\alpha$ fixed in the preparation brackets. On the momentum graph,
\[
 \alpha=M=j\cdot y+uv+S_w,\qquad
 S_w=\sum_{n\in\mathcal N_t}w_nw_{-n}.
\]

The total weight determines the order of the normalization steps. We set
\begin{equation}\label{eq:prep-grading}
 \deg y_i=\deg\alpha=2,\qquad \deg u=\deg v=\deg w_{\pm n}=1 .
\end{equation}
At each step the weight in $(y,w)$ determines which terms enter the
homological equation. The projection $\mathcal J_{\rm rem}$ keeps terms
of weight at most two in $(y,w)$, holding $u,v,\alpha$ fixed. Thus
\begin{equation}\label{eq:prep-jet-range}
 \mathcal J_{\rm rem}H
 =c(\theta,u,v,\alpha)+b(\theta,u,v,\alpha)\cdot y
 +L(\theta,u,v,\alpha)[w]+\tfrac12 B(\theta,u,v,\alpha)[w,w].
\end{equation}
On the range of $\mathcal J_{\rm rem}$, let $\mathcal P$ retain the
$\theta$-averages of the scalar and $y$-linear terms of zero charge
at $t$, that is, those in which $u$ and $v$ occur with equal powers.
For each $w_nw_{-n}$, $\mathcal P$ retains the full coefficient,
including all angular modes.

\paragraph*{The Hamiltonian and its analytic bounds.}
Let $\eta$ denote the old parameter. On each retained old parameter set
$(P,d_P)$ we use the norm $\sup_P+\kappa_{\rm old}\operatorname{Lip}_{d_P}$
of Lemma~\ref{lem:csinv-scalar}, with the old-stage weight $\kappa_{\rm old}>0$.
Differences are taken at the same phase point for arbitrary pairs of
retained labels. All Hamiltonians are real on the real locus and
invariant under spatial translations. We use Cartesian products of old
angle strips, old action domains, selected disks, normal neighborhoods
and a complex disk for $\alpha$. These domains and the margins for
Cauchy estimates, including a central margin after preparation, are
fixed before we choose the amplitude $a$ and the normal radius $r$
of the tube in the polar chart.

At a finite BO approximation the mixed normal diagonal of the
incoming defect vanishes, including at $t$
(Lemma~\ref{lem:cs-fixed-defect}). We also allow $E=0$.
We first remove the common transport from the frequencies
(Lemma~\ref{lem:ph-physical-reduced}). We then rotate the selected pair
as in \S\ref{subsec:finite-preparation-repairs} to make its frequency
$\nu_t$ independent of $\theta$. We continue to write $H$ and $E$ for
their pullbacks. Then
\begin{equation}\label{eq:prep-input}
 H=N_2+R_{\ge3}+E .
\end{equation}
The remainder $R_{\ge3}$ starts at total weight three.
The quadratic part of $H-E$ is
\begin{equation}\label{eq:prep-baseline}
 N_2=\omega(\eta)\cdot y+\frac{\nu_t(\eta)}{t}uv
    +\sum_{n\in\mathcal N_t}
        \frac{\Omega_n(\eta)+\vartheta_n(\theta;\eta)}{n}w_nw_{-n}.
\end{equation}
Here $\Omega_n$ is the angular mean of the $n$th normal frequency
and $\vartheta_n$ its oscillatory part. Each $\vartheta_n$ has
zero angular mean and zero spatial charge.
The shifts $\Omega_n-n^2$ and the analytic functions $\vartheta_n$
are bounded uniformly in $n$ in the old parameter norm.
We assume the same parameter
bounds for $\omega$ and $\nu_t-t^2$ at the fixed site $t$.

One may include $c_0(\eta)+c_1(\eta)\alpha$ in $N_2$. Its frozen
field vanishes, and on the momentum graph its field $c_1X_M$ cancels
from the reduced frequencies (Lemma~\ref{lem:ph-physical-reduced}).
In the BO iteration we subtract the full defect, so the oscillatory term
linear in $\alpha$ vanishes and $F_2=0$ by
Lemma~\ref{lem:actual-central-extraction}.
If a different subtraction leaves $\alpha c(\theta)$ in $H-E$,
apply the time-one map of $F_2=\alpha q(\theta)$ from
\S\ref{subsec:finite-preparation-repairs} to both $H$ and $E$.
This translation preserves $M$ and total weight and leaves
$\alpha\langle c\rangle_\theta$ in $N_2$.

\emph{The bounded part on the Wiener product.}
Assume there is a bounded holomorphic scalar $Q_{\rm in}$ on the
Cartesian product with $w\in\mathcal A_0$ such that
$Q_{\rm in}=(H-E)-h_2$ whenever $w\in\mathcal A_0\cap h^{1/2}$.
Here $h^{1/2}$ is the form domain of $h_2$. On the full $\mathcal A_0$
product the mixed Hessian of $Q_{\rm in}$ satisfies \eqref{eq:gen-source-global}. The old
parameter norm bounds $Q_{\rm in}$, its $\mathcal A_0$-valued symbol and
the normalized array $(K^{Q_{\rm in}}_{nm})_{n,m\in\mathcal N_t}$ in
$\ell^\infty$, with the derivatives specified in
Definition~\ref{def:global-scalar} and Subsection~\ref{sec:prepared-generators}
on smaller fixed products. These include ordinary and finite-variable
derivatives and unscaled $\alpha$-derivatives at fixed phase variables.

\emph{Sobolev bounds.}
Fix $s>3/2$ and $0<\sigma<1/2$. Put $E_p=\mathbb C^{2d+2}\times h^p$
in local coordinates $(\theta,y,u,v,w)$, with $w$ on the signed
remaining modes. Assume the frozen field
$X_{Q_{\rm in}}\colon E_s\to E_{s-1}$ is jointly holomorphic in the
phase variables and the independent complex parameter $\alpha$.
The field and its prescribed finite-variable and $\alpha$-derivatives
are bounded in the old parameter norm.

\emph{Bounds on the defect.}
For Theorem~\ref{thm:prep-opening}, assume that the scalar $E$ and the
frozen field $X_E\colon E_s\to E_{s-1}$ are jointly holomorphic in the
same variables on the Sobolev product, with old parameter norms at most
$\delta_{\rm old}$. The prescribed finite-variable and $\alpha$-derivatives
of $X_E$ are also bounded in this norm.

Proposition~\ref{prop:restart-ordinary-entry} additionally requires
$E\in\mathcal C$ on the Cartesian product with $w\in\mathcal A_0$.
Its scalar, symbol and normalized mixed remainder must be bounded by
$\delta_{\rm old}$ in the old parameter norm, including the prescribed
derivatives on smaller products.
At a finite BO approximation these bounds follow from
Lemma~\ref{lem:cs-fixed-defect}, allowing for the preliminary changes
at fixed $t$.
For the BO Hamiltonian, \eqref{eq:feedback-incoming-pair} gives the
mixed Hessian estimates before the preliminary changes.
Proposition~\ref{prop:global-scalar-pullback} transports the bounded
part through these changes, whose dispersion increments depend only on the finite variables
(\S\ref{subsec:finite-preparation-repairs}).

\paragraph*{Mixed coefficients and divisor conditions.}
Let $Q$ be the bounded part at the current preparation step, initially
$Q_{\rm in}$. Assume \eqref{eq:gen-source-global} at this step, as
verified inductively in Theorem~\ref{thm:prep-finite}.
At $X_0=(\theta,0,u,v,0,\alpha)$ in the variables
$(\theta,y,u,v,w,\alpha)$, set
\[
 A_{nm}=Q''(X_0)[e_{-n},e_m],\qquad
 a_\Delta=\widehat c_Q(X_0;\Delta),\qquad \Delta=n-m .
\]
For $0<|\Delta|\le m/2$ we have $1/n+1/m\le 3/m$.
Passing to the angular Wiener norm on a strictly smaller old angle
strip of width $s_\theta$, also for old parameter differences, gives
\begin{equation}\label{eq:prep-symbol-input}
 \|A_{m+\Delta,m}\|_{s_\theta}^{\kappa_{\rm old}}\le M_{\rm W},\qquad
 \|A_{m+\Delta,m}-a_\Delta\|_{s_\theta}^{\kappa_{\rm old}}\le M'_{\rm W}/m .
\end{equation}
The entries $A_{nm}$ are bounded also outside this range.
At total weight $h=3,\ldots,6$, the mixed quadratic source uses the
part of $A_{nm}$ of weight $h-2$ in $u,v,\alpha$. For a monomial
$u^bv^c\alpha^\beta$ in that part, put $\ell=b-c$. Momentum gives
$j\cdot k=\Delta-\ell t$ for every old angular Fourier index $k$ of
its coefficient. Since $b+c+2\beta=h-2$,
$|\Delta|\le |j|_\infty|k|_1+(h-2)t$ when there are old angles.
At fixed $t$ a further strip loss therefore gives exponential decay
in $|\Delta|$ (Lemma~\ref{lem:gen-coefficients}). At the seed only
$\Delta=\ell t$ occurs.

For each term of \eqref{eq:prep-jet-range} to be eliminated through
total weight six, let $\ell$ be its charge at $t$ and
$w_{\sigma_a n_a}$ its signed normal factors. Then $|\ell|\le6$
and there are at most two such factors. Impose the bounds of
Lemma~\ref{lem:csinv-signed-family} on the full momentum coset.
Only for scalar and $y$-linear terms with $\ell=0$ do we omit
$k=0$ and require the corresponding generator coefficients to have
zero angular mean.
With $\langle k\rangle=1+|k|_1$,
the bounds read
\[
 \left|k\cdot\omega+\ell\nu_t+\sum_a\sigma_a\Omega_{n_a}\right|
 \ge \gamma(\ell)\langle k\rangle^{-\tau_0},
 \qquad j\cdot k+\ell t+\sum_a\sigma_a n_a=0,
\]
where $\gamma(0)=\gamma_{\rm old}$ and $\gamma(\ell)=\gamma_t$
for $\ell\ne0$, with both thresholds in $(0,1]$.
The coefficients of $w_nw_{-n}$ are retained in full.

The scalar part of the inherited test covers every nonzero $k$
with $j\cdot k=0$. On a smaller strip it bounds the zero-mean
primitive of $-\sum_a\sigma_a\vartheta_{n_a}$ under
$\omega\cdot\partial_\theta$, uniformly in the remaining sites.
The primitive has Fourier support in $\mathcal C_0(j)$. The selected
frequency is constant in $\theta$ after rotation, so $\beta_t=0$
in Lemma~\ref{lem:csinv-signed-family}.
The gauge can introduce new Fourier modes in the same momentum
coset, which explains the condition on the whole coset. The inverse estimates \eqref{eq:gen-scalar-inverse}
on smaller strips and Lemma~\ref{lem:gen-coefficients} then give the
field bounds for the preparation flows of Theorem~\ref{thm:gen-flow},
also on products with normal factor $h^{-\sigma}$. The constants may
depend on $t$, the old data, the strip losses and the inverse thresholds.

\subsection{Measure excluded at zero selected action}

We estimate the excluded measure in the old frequency coordinates $\eta$.

\begin{corollary}[Measure estimate for bounded charge at zero action]
\label{cor:prep-zero-action}
Fix $d\ge1$, $p\in\mathbb N$, nonzero old spatial indices
$j=(j_1,\ldots,j_d)$ and a compact set $K\subset[-E_*,E_*]^d$.
For $t\in\mathbb N\setminus\{|j_1|,\ldots,|j_d|\}$ use the remaining
normal sites $\mathcal N_t$ of Subsection~\ref{subsec:prep-analytic-input}.
On $K$ let $\nu_t=t^2+b_t(\eta)$ and $\Omega_n=n^2+b_n(\eta)$ for
$n\in\mathcal N_t$. Assume that all $b_m$, $m\in\{t\}\cup\mathcal N_t$,
are real with $\sup_K|b_m|\le B$ and $\operatorname{Lip}_K b_m\le L$
in the maximum norm, where
\begin{equation}\label{eq:prep-smallBL}
 (p+2)B<1,\qquad (p+2)L<\tfrac12.
\end{equation}
For $k\in\mathbb Z^d$, $\ell\in\mathbb Z$, $\sigma_a=\pm1$ and
$n_a\in\mathcal N_t$, use the cancellation and counting conventions of
Proposition~\ref{prop:csinv-arithmetic}. Omit $(k,\ell,q)=(0,0,0)$.
The divisors and momentum constraint are
\begin{equation}\label{eq:prep-divisors}
 D=k\cdot\eta+\ell\nu_t+\sum_{a=1}^q\sigma_a\Omega_{n_a},
 \quad |\ell|\leq p,\quad q\leq2,\qquad
 j\cdot k+\ell t+\sum_{a=1}^q\sigma_an_a=0.
\end{equation}
Every remaining \(k=0\) divisor obeys \(|D|>1\).
For every \(\tau>d-1\) and \(0<\gamma\le1\), the union in \(K\) of bands
\begin{equation}\label{eq:prep-bands}
 |D|<\gamma\langle k\rangle^{-\tau}
\end{equation}
has Lebesgue measure at most \(C\gamma\), with
\(C=C(d,j,p,\tau,E_*,B,L)\) uniform in \(t\) and \(K\).
\end{corollary}

\begin{proof}
Apply the bounded-charge part of Proposition~\ref{prop:csinv-arithmetic}
on $K\times[0,1]$ with frequencies independent of the last variable.
Here $e=0$, $\delta_0=0$, $W_\Pi=E_*$ and $B_0=B$, so
\eqref{eq:prep-smallBL} gives \eqref{eq:csinv-eight}.
Take a fixed rectangle $\Pi$ of positive side lengths containing
$[-E_*,E_*]^d$. The excluded set in \eqref{eq:csinv-measure} is the
product of the excluded set in $K$ with the unit interval, so the two
sets have the same measure.
\end{proof}

\begin{remark}\label{rem:prep-polynomial-gamma}
For BO with $d\ge1$, take $p=6$ to cover all terms removed through
weight six. Fix one eligible stopping index $N$ as in
Theorem~\ref{thm:uniform-actual-feedback}. On the compact label set
$E_{\rm lab}=E\subset[1,2]^d$ of Definition~\ref{def:cs-stage},
item~5 gives a uniformly bi-Lipschitz chart $x\mapsto\eta=\omega_N(x)$.
Then $\omega(\eta)=\eta$ and the mean corrections $b_m=\bar g_{N,m}$,
including $m=t$, satisfy \eqref{eq:prep-smallBL} since $B,L<1/32$.

Fix $0<\gamma_{\rm old}\le1$ and $\tau_0>d$. Take a bounded rectangle
$\Pi$ of positive side lengths containing $\omega_N(E_{\rm lab})$ for
all eligible $N$. Apply both tests only at the chosen $N$.
For $\ell=0$ use the full old normal complement, including $t$.
This test includes the scalar bounds in Subsection~\ref{subsec:prep-analytic-input}.
Since $L<1/4$, Corollary~\ref{cor:csinv-inherited-cut} bounds the excluded
measure by $C_{\rm old}\gamma_{\rm old}|\Pi|$.

Let $K$ be the compact subset of $\omega_N(E_{\rm lab})$ left by the
first test. On $K$ test $0<|\ell|\le6$ with normal indices in
$\mathcal N_t$, excluding $t$.
These bands are among those of Corollary~\ref{cor:prep-zero-action}
with $\tau=\tau_0$, $\gamma=\gamma_t$ and $\Pi\subset[-E_*,E_*]^d$.
The additional loss is therefore at most $C\gamma_t$.
For the bounds in the original labels see
\eqref{eq:cs-exclusion-distortion} and \eqref{eq:cs-uniform-exclusion}.

For \(\gamma_t=\bar\gamma\langle t\rangle^{-A}\), \(0<\bar\gamma\le1\),
the estimate holds for \(A\ge0\) and the second bound tends to zero
for \(A>0\) as \(t\to\infty\). Theorem~\ref{thm:cs-enlargement} takes
\(A=A_0>2\) and chooses \(\bar\gamma\) within the exclusion budget.
\end{remark}

At the BO seed there are no old angles and the frequencies at zero
are exact squares. By the integer-gap calculation in the proof of
Proposition~\ref{prop:csinv-arithmetic}, the divisors in \eqref{eq:prep-divisors}
for the terms to be removed satisfy $|D|\ge2$. No parameters are excluded.
The BO action Hamiltonian has no cubic term and the pullback of
$f(u)=a_4u^4/4+O(u^5)$ starts at degree four. Thus $F_3=0$.
Lemma~\ref{lem:canonical-seed} uses generators of total weights four
through six to construct the first circle at a sufficiently high site.

\subsection{Normal form through weight six}

\begin{theorem}[Cartesian normal form]
\label{thm:prep-finite}
Fix \(t\). For \(H-E\) in \eqref{eq:prep-input}, assume the analytic
and divisor hypotheses of Subsection~\ref{subsec:prep-analytic-input}
on \(N_2\) and \(Q_{\rm in}\), including \eqref{eq:gen-source-global}
on the full \(\mathcal A_0\) product and the Sobolev bounds on
\(X_{Q_{\rm in}}\). There are real, momentum-preserving generators
\(F_h\), \(h=3,4,5,6\), homogeneous of total weight \(h\), with
\(\mathcal J_{\rm rem}F_h=F_h\) and \(\mathcal PF_h=0\).
Their time-one maps \(\Phi_h=\Phi_{F_h}^1\) compose on a fixed smaller
Cartesian domain. Put \(\chi=\Phi_3\circ\Phi_4\circ\Phi_5\circ\Phi_6\).

On the smaller Sobolev product we have
\begin{equation}\label{eq:prep-exact-normalform}
 (H-E)\circ\chi
   =N_2+\sum_{h=3}^{6} Z_h+R_{\rm high}+R_{\rm low},
\end{equation}
where \(Z_h=\mathcal P Z_h\) is homogeneous of total weight \(h\).
The remainders satisfy
\[
 \mathcal J_{\rm rem} R_{\rm high}=0,\qquad
 \mathcal J_{\rm rem} R_{\rm low}=R_{\rm low}.
\]
The subscripts refer to weight in \((y,w)\). Every Taylor monomial of
\(R_{\rm low}\) has total weight at least seven.

On the smaller Wiener product with \(w\in\mathcal A_0\), the bounded part satisfies
\[
 Q^{(6)}:=Q_{\rm in}\circ\chi+\Delta_\chi
   =(N_2-h_2)+\sum_{h=3}^6 Z_h+R_{\rm high}+R_{\rm low}.
\]
Here \(R_{\rm high}=(1-\mathcal J_{\rm rem})Q^{(6)}\) and
\(R_{\rm low}=(\mathcal J_{\rm rem}Q^{(6)})_{\deg\ge7}\).
By \eqref{eq:prep-baseline} and the expression for \(h_2\) in
Subsection~\ref{sec:prepared-generators}, the coefficient of \(w_nw_{-n}\)
in \(N_2-h_2\) is \((\Omega_n-n^2+\vartheta_n)/n=O(1/n)\) uniformly
in \(n\). Thus the difference extends to the \(\mathcal A_0\) product.
The increment \(\Delta_\chi\) in \eqref{eq:gen-exact-history} equals
\(h_2\circ\chi-h_2\) for \(w\in\mathcal A_0\cap h^{1/2}\).

The mixed Hessian of \(Q^{(6)}\) satisfies \eqref{eq:gen-source-global}
for all \(n,m\in\mathcal N_t\), with the bounds of Subsection~\ref{subsec:prep-analytic-input}
for the symbol, the normalized remainder and their prescribed
derivatives in the old parameter norm on smaller fixed products. At fixed \(\alpha\),
the field \(X_{Q^{(6)}}\colon E_s\to E_{s-1}\) satisfies the bounds of
Corollary~\ref{cor:gen-ordinary-initialization} in the old parameter norm,
including the prescribed finite-variable and unscaled \(\alpha\)-derivatives on
smaller domains. The four maps satisfy the derivative estimates
\eqref{eq:gen-flow-frame}--\eqref{eq:gen-flow-pairs} and the
\(h^{-\sigma}\) flow bounds of Theorem~\ref{thm:gen-flow}.
The domains and constants are fixed before \(a,r\).
\end{theorem}

\begin{proof}
The kernel of \(\mathcal J_{\rm rem}\) is not a Poisson ideal, even
among momentum-preserving Hamiltonians. Take $t=3$ with $1,5,6$
remaining. Both $A=w_6w_{-1}w_{-5}$ and $F=u^2w_{-6}$ have zero
momentum. Although $\mathcal J_{\rm rem}A=0$, their bracket
$6i\,u^2w_{-1}w_{-5}$ survives the projection. Adding the conjugate
to each monomial gives a real example.
We therefore apply each flow to the entire current Hamiltonian
and project again at the next total weight.

The induction is triangular in the total grading \eqref{eq:prep-grading}, since
\begin{equation}\label{eq:prep-bracket-degree}
 \deg\{A_c,F_h\}=c+h-2
\end{equation}
for homogeneous terms, whenever the bracket is nonzero.
Each conjugate pair \((\theta_i,y_i)\), \((u,v)\) or \((w_n,w_{-n})\)
contributes two derivatives that together lower total weight by two.

\emph{Homological equations at each total weight.}
Let \(H^{(2)}=H-E\), \(Q^{(2)}=Q_{\rm in}\) and
\(H^{(h)}=H^{(h-1)}\circ\Phi_h\) for \(h=3,\ldots,6\).
Assume inductively that for \(3\le c<h\) the projection
\(\mathcal J_{\rm rem}\) of the weight-\(c\) component of \(H^{(h-1)}\)
equals \(Z_c\). Let \(A_h\) be the full component of total weight \(h\).
On the common form domain \(Q^{(h-1)}=H^{(h-1)}-h_2\).
Since \(h_2\) has weight at most two, \(A_h\) is also the component
of \(Q^{(h-1)}\) of total weight \(h\).
We determine \(F_h\) by solving
\begin{equation}\label{eq:prep-homological}
 \mathcal J_{\rm rem}\big(A_h+\{N_2,F_h\}\big)=Z_h,\qquad
 Z_h=\mathcal P Z_h.
\end{equation}
The normalization \(\mathcal PF_h=0\) sets the coefficient of each
\(w_nw_{-n}\) in \(F_h\) to zero. Its scalar and \(y\)-linear coefficients
with \(\ell=0\) have zero angular mean. Each selected charge
satisfies \(|\ell|\le h\).
On each momentum coset we solve the coefficient equations of
Subsection~\ref{sec:prepared-generators} on a smaller strip in the
old angles using \eqref{eq:gen-scalar-inverse}.
Conjugation preserves the equations and the normalization, so uniqueness
gives a generator real on the real locus.

Write \(y\cdot b_h^{\rm tan}(\theta,u,v,\alpha)\) for the old-action part of
\(F_h\). In \(\{N_2,F_h\}\) the only term that changes the monomial
in \((y,u,v,w)\) is \(+(N_2)_\theta\cdot(F_h)_y\). It contributes
to the retained normal diagonal. For scalar and \(y\)-linear terms
of zero charge at \(t\), the angular derivative of the coefficient
has zero mean. Projecting \eqref{eq:prep-homological} thus gives
\[
 Z_h=\mathcal P\mathcal J_{\rm rem} A_h+
 \sum_{n\in\mathcal N_t}\frac{w_nw_{-n}}{n}\,
       \partial_\theta\vartheta_n\cdot b_h^{\rm tan} .
\]
The equation for \(b_h^{\rm tan}\) determines the second summand.
For \(h=3\) it is the term \(D_3\) preceding \eqref{eq:feedback-exact-quartic}.

For \(n\ne m\) the source coefficient of \(w_{-n}w_m\) in
\eqref{eq:prep-homological} is obtained as in
Subsection~\ref{subsec:prep-analytic-input} by extracting weight \(h-2\)
from both terms of \eqref{eq:gen-source-global} for \(Q^{(h-1)}\) at \(y=w=0\).
Cauchy's estimate bounds the extracted remainder by \(C_t(1/n+1/m)\)
in the weighted old parameter norm for all mixed pairs, giving
\eqref{eq:prep-symbol-input} for the extracted coefficients.
At fixed \(t\), \eqref{eq:gen-matrix-class} in Lemma~\ref{lem:gen-coefficients}
bounds the row and column sums of the positive-to-positive block
\(V^+=iDB\) of the normal field of \(F_h\) with an exponential weight
in \(|n-m|\) on a smaller strip. For \(w_nw_m\) and \(w_{-n}w_{-m}\)
momentum gives exponential decay in \(n+m\), and for linear forcing
it gives exponential decay in \(n\).

\emph{Exact flows and analytic remainders.}
On Cartesian domains of radius $\delta$ in $u,v,w$ and $\delta^2$
in $y,\alpha$, the scaled size of $X_{F_h}$ is $O(C_t\delta^{h-2})$
by Theorem~\ref{thm:gen-flow}. Since $h\ge3$, at each of the four
stages the time-one map sends a sufficiently small Cartesian domain
into the preceding one. We choose these domains before the amplitude
$a$. On the Sobolev product the exact Lie formula gives
\[
 H^{(h)}=H^{(h-1)}+\{N_2,F_h\}
                   +\text{terms of total weight at least }h+1.
\]
Indeed, \eqref{eq:prep-bracket-degree} gives
\(c+h-2\geq h+1\) for \(c\geq3\), and the second bracket of
\(N_2\) with \(F_h\) has weight \(2h-2\geq h+1\).
Consequently later flows preserve the components already normalized.
On the smaller \(\mathcal A_0\) product the bounded part at this step is
\[
 Q^{(h)}=Q^{(h-1)}\circ\Phi_h+\Delta_{\Phi_h}.
\]

The column and paired derivative bounds of Theorem~\ref{thm:gen-flow}
allow us to apply Proposition~\ref{prop:global-scalar-pullback} to the
first summand. This gives \eqref{eq:gen-source-global} for all mixed
pairs on a smaller Cartesian product with normal factor $\mathcal A_0$.
Theorem~\ref{thm:gen-dispersion-history} gives it for the second,
with the fixed derivatives needed for the next Taylor extraction.
Corollary~\ref{cor:gen-ordinary-initialization}
gives the one-derivative field bound for the sum and its Taylor projections.

Induction through $h=6$ proves \eqref{eq:prep-exact-normalform} on the
Sobolev product. For finitely supported $w$, the point
$(\theta,\zeta^2y,\zeta u,\zeta v,\zeta w,\zeta^2\alpha)$ lies in both
products for small $\zeta$. There $Q^{(6)}=H^{(6)}-h_2$ by
\eqref{eq:gen-exact-history}. Comparing powers of $\zeta$ through
degree six and applying $\mathcal J_{\rm rem}$ gives
\[
 \mathcal J_{\rm rem}(Q^{(6)})_{\deg\le6}
    =(N_2-h_2)+\sum_{h=3}^6 Z_h .
\]
Both sides are continuous in $w$ in the $\mathcal A_0$ norm by
holomorphy of $Q^{(6)}$ and uniform boundedness of the diagonal
coefficients on the right. The identity extends by density to the
smaller Wiener product. Since $\mathcal J_{\rm rem}$ commutes with
truncation in total weight, this gives the stated remainders.
On the Sobolev product, adding \(E\circ\chi\) to
\eqref{eq:prep-exact-normalform} restores the full Hamiltonian.
\end{proof}

\begin{remark}[Restriction to the momentum graph]
Under the finite preparation hypotheses of
Lemma~\ref{lem:ph-transported-quotient}, the multiplier $b$ of
$\alpha-M$ is independent of $w$ at insertion. Since $\chi$ preserves
$\alpha-M$, the pullback of $(\alpha-M)b$ is $(\alpha-M)(b\circ\chi)$.
The lemma bounds the derivatives of $b\circ\chi$.

At fixed \(\alpha\) the generators are at most quadratic in the
remaining normal variables \(w\). For example, if \(m=n+4t\) with
\(m,n\in\mathcal N_t\), then \(u^4w_nw_{-m}\) has zero momentum,
degree two in \(w\) and total weight six.
A momentum-invariant term \(\alpha L\), with \(L=L_\theta[w]\)
linear in \(w\), has total weight three.
On the momentum graph $\alpha=M$, this becomes
$ML=(j\cdot y+uv)L+S_wL$, whose last term is cubic in $w$.
Differentiating at fixed \(\alpha\) and then setting \(\alpha=M\) gives
\(\left.X_{\alpha L}^{\rm frozen}\right|_{\alpha=M}=M X_L\).
Differentiating the restricted Hamiltonian gives
\(X_{ML}=M X_L+L X_M\), where \(L X_M\) is the spatial transport
term in \eqref{eq:cs-physical-field}.
\end{remark}

\subsection{The polar chart and the scaled norm}

After the Cartesian preparation, choose the amplitude scale \(a>0\)
and let \(\rho\in[a^2,2a^2]\) be the reference squared amplitude at site \(t\).
The map \(\Phi_{{\rm pol},\rho}\) leaves \(\theta,y,w\) fixed, sets
\(\alpha_{\rm old}=\rho+\alpha\), and uses the canonical chart
\begin{equation}\label{eq:prep-polar}
 u=\sqrt{\rho+tY_t}\,e^{i\phi},\qquad
 v=\sqrt{\rho+tY_t}\,e^{-i\phi}.
\end{equation}
Since \(uv/t=\rho/t+Y_t\), the canonical bracket
\(\{\phi,Y_t\}=1\) gives \(\{u,v\}=it\). Write
\(\Theta=(\theta,\phi)\), \(Y=(y,Y_t)\), and \(j^+=(j,t)\).

\emph{Ordinary Sobolev tubes.}
Take \(|Y|_\infty<r^2\), \(\|w\|_{h^s}<r\) and a fixed smaller
complex angle strip, with
\begin{equation}\label{eq:prep-radius}
 0<r\leq c_{\rm dom}(t)a,\qquad 0<a\leq a_0.
\end{equation}
Let $B_{\rm ord}\ge1$ be the largest fixed multiplier of the ordinary
action radius $r^2$ among the enlarged tubes. Choose $c_{\rm dom}(t)>0$
so that $tB_{\rm ord}c_{\rm dom}(t)^2\le 1/2$. Then $|tY_t|\le a^2/2$ throughout
these tubes.
The old centered momentum becomes \(M_{\rm old}=\rho+M\), where
\(M=j^+\cdot Y+S_w\). Thus the momentum graph is \(\alpha=M\).
Since \(\sum_{n>0}|w_nw_{-n}|\le r^2/2\), the disk
\(|\alpha|<C_\alpha r^2\) contains this graph for \(C_\alpha>|j^+|_1+1\).
For an enlarged tube with \(|Y|_\infty\le B r^2\) and
\(\|w\|_{h^s}\le b r\), choose its central radius greater than
\((B|j^+|_1+b^2/2)r^2\). All radius multipliers are fixed before \(a\).

\emph{Larger domains of Section~\ref{sec:nonlinear-frame}.}
On both families of domains we compute the fields at fixed $\alpha$.
Only the ordinary tubes require the central disk to contain the
momentum graph. On the larger domains we estimate the accumulated
map and the bounded part of the Hamiltonian with the normal radius $R$
fixed before $a$.
Let $b_{\max}\ge1$ cover the fixed enlargements of the selected action
disk. Choose its radius $A=c_{\rm pol}a^2/t$ with
$0<b_{\max}c_{\rm pol}<1/2$ and take $R_\alpha\asymp_t A$ for the central
disk. On $|Y_t|\le b_{\max}A$ we again have
$|tY_t|\le a^2/2$. Thus on both families of disks,
$\operatorname{dist}(\rho/a^2,[1,2])<1/4$ implies
$\operatorname{Re}(\rho+tY_t)>a^2/4$, and the square root in
\eqref{eq:prep-polar} has a common analytic branch positive on the real tube.
Inside the common Cartesian central disk of
Theorem~\ref{thm:gen-dispersion-history} after preparation, fix a smaller
disk with a positive margin. Choose $a_0$ so that
$\alpha_{\rm old}=\rho+\alpha$ stays in the smaller disk on both
families of tubes and their fixed enlargements, including the complex
$\rho/a^2$ neighborhood above. This is possible
since $|\rho|+|\alpha|=O_t(a^2)$ there.

\emph{Scaled norms.}
On an ordinary tube the scaled vector-field norm is
\begin{equation}\label{eq:prep-field-norm}
 \|X\|_{r,s-1}
 =\sup\left(
       |X^\Theta|+r^{-2}|X^Y|
                       +r^{-1}\|X^w\|_{s-1}\right)
\end{equation}
with the supremum over the tube. Fix $\kappa>0$ for the next iteration.
Set $p_{\rm new}=\rho/a^2$ and define
\[
 d_a=|\Delta\eta|_\infty+|\Delta p_{\rm new}|,\qquad
 \mathcal E_r^\kappa(P)=\|X_P\|_{r,s-1}^\kappa+
                          C_{j^+}\|P_\alpha\|^\kappa .
\]
Both terms use $\sup+\kappa\operatorname{Lip}_{d_a}$ on the same
ordinary tube, with $X_P$ computed at fixed $\alpha$.
At fixed $\rho$, the norm with weight $\kappa$ is at most
$\max\{1,\kappa/\kappa_{\rm old}\}$ times the old norm in the
same frequency metric. For the BO chart in
Remark~\ref{rem:prep-polynomial-gamma}, item~5 of Definition~\ref{def:cs-stage}
gives $|x-x'|_\infty\le\ell_E^{-1}|\omega_N(x)-\omega_N(x')|_\infty$
uniformly for eligible $N$.

Take \(C_{j^+}=1+\max\{|j^+|,|j^+|_1\}\), where \(|j^+|\) uses the angle norm
in \eqref{eq:prep-field-norm}. The field \(X_M\) has angle component
\(j^+\), zero action component, and
\(\|X_M^w\|_{h^{s-1}}=\|w\|_{h^s}\). Thus
\(\|X_M\|_{r,s-1}\le C_{j^+}\) on the ordinary tube.
The quantity $\mathcal E_r^\kappa$ is a norm modulo additive functions of
$(\eta,\rho)$ alone. At fixed $\rho$,
$\partial_\alpha=\partial_{\alpha_{\rm old}}$.
These definitions agree with \eqref{eq:restart-parameter-norm}
and \eqref{eq:iter-aug-norm} for $p=s$ and $j=j^+$.

\emph{The polar normal form.}
To define \(N_a\), apply the polar chart \(\Phi_{{\rm pol},\rho}\) to
\(N_2+\sum_{h=3}^6 Z_h\) in \eqref{eq:prep-exact-normalform}.
For the part independent of \(w\),
take the affine Taylor polynomial in \((Y,\alpha)\) at \((0,0)\),
including the term linear in \(\alpha\). Evaluate the coefficient of
each \(w_nw_{-n}\) at that center with \(\Theta,\eta,\rho\) fixed.
The resulting \(N_a\) has constant tangential frequencies, and its
angle-dependent normal quadratic form has zero field at \(w=0\).
Hence the zero section \(Y=w=\alpha=0\) is invariant under \(N_a\).
The transported defect belongs to the remainder \(P_{a,r}\).
Lemma~\ref{lem:restart-primitive-entry} later defines the initial KAM
normal form \(N_0\) using the full diagonal after projection and both shears.

\begin{theorem}[Remainder estimate in polar coordinates]
\label{thm:prep-opening}
Let \(\chi\) be the Cartesian preparation of Theorem~\ref{thm:prep-finite}.
Assume the Cartesian bounds of Subsection~\ref{subsec:prep-analytic-input}
with \(d_P(\eta,\eta')=|\eta-\eta'|_\infty\). For \(E\) only the
Sobolev bounds there are required. Write
\[
 H\circ\chi\circ\Phi_{{\rm pol},\rho}=N_a+P_{a,r}.
\]
On each ordinary tube satisfying \eqref{eq:prep-radius}, with
$|\alpha|<C_\alpha r^2$ and a fixed smaller angle strip, the remainder satisfies
\begin{equation}\label{eq:prep-P1}
 \boxed{\displaystyle
 \mathcal E_r^\kappa(P_{a,r})
    \leq C_t\left(
        r+\frac{a^7}{r^2}
                    +\frac{\delta_{\rm old}}{r^2}\right).}
\end{equation}
The constant $C_t$ may depend on $t$, the fixed old data and inverse
bounds, the domain margins and the two parameter weights. It is independent of
$a,r,\delta_{\rm old}$. The parameter norm uses the rescaled squared
amplitude $p_{\rm new}=\rho/a^2$.
\end{theorem}

\begin{proof}
On pullbacks of Cartesian functions through \eqref{eq:prep-polar},
at fixed $\rho$ and recentered $\alpha$,
\[
 \partial_{Y_t}=\frac{t}{2(\rho+tY_t)}
        (u\partial_u+v\partial_v),\qquad
 \partial_\phi=i(u\partial_u-v\partial_v).
\]
On the chosen strip $|u|+|v|=O_t(a)$ and $|\rho+tY_t|\asymp a^2$.
We estimate the polar pullbacks of $R_{\rm high}$ and $R_{\rm low}$,
the terms discarded in forming $N_a$, and the transported defect.

\emph{Terms of weight at least three in \((y,w)\).}
Since \(\mathcal J_{\rm rem} R_{\rm high}=0\), the dilation
\((y,w)\mapsto(\zeta^2y,\zeta w)\) at fixed \(u,v,\alpha_{\rm old}\)
gives scalar size \(O_t(r^3)\). An old action derivative lowers this
weight by two and gives an angle component \(O_t(r)\).
The scaled old-action component is \(O_t(r^3/r^2)=O_t(r)\);
the \(w\)-component is \(O_t(r^2/r)=O_t(r)\) in
\(h^{s-1}\), by the field estimates for the Taylor projections in
Corollary~\ref{cor:gen-ordinary-initialization}.
Cartesian derivatives in $u,v$ preserve the weight in $(y,w)$.
The polar identities bound the selected angle component by
$C_t r^3/a$ and the scaled selected action component by $C_t ar$.
These are $O_t(r^2)$ and $O_t(r)$, respectively, by \eqref{eq:prep-radius}.
Differentiation in $\alpha$ preserves the weight in $(y,w)$.
Cauchy's estimate on the fixed Cartesian margin in $\alpha_{\rm old}$
therefore gives $\|(R_{\rm high})_\alpha\|\le C_t r^3$ on the tube.

\emph{Terms in the projected jet of total weight at least seven.}
On the ordinary tube, $u,v,w$ have size $O_t(a)$. The old action deviations $y$
and the independent parameter $\alpha_{\rm old}=\rho+\alpha$ have
size $O_t(a^2)$. Thus
$R_{\rm low}=O_t(a^7)$. The total-weight dilation in the proof of
Corollary~\ref{cor:gen-ordinary-initialization} gives bounds of orders
$a^5$, $a^7$ and $a^6$ for the old angle, old action and remaining
normal components of its field, respectively, with the last bound in
$h^{s-1}$. Both $u\partial_u$ and $v\partial_v$ preserve total weight,
so the polar identities above give $\partial_{Y_t}R_{\rm low}=O_t(a^5)$
and $\partial_\phi R_{\rm low}=O_t(a^7)$. The $\alpha$-derivative
lowers the weight by two and is $O_t(a^5)$. In the scaled norm, the
action components are divided by $r^2$ and the normal component by $r$.
Factoring $a^7/r^2$ out of $a^5$, $a^7/r^2$ and $a^6/r$ leaves
$(r/a)^2$, $1$ and $r/a$, respectively. Each is at most one since $r\le a$.

\emph{Extraction of \(N_a\).}
The retained scalar terms and terms linear in $y$ are polynomials
in $uv=\rho+tY_t$, $y$ and $\alpha_{\rm old}$.
Their second derivatives in $(Y,\alpha)$ are uniformly bounded, so
the joint Taylor remainder has scaled field and $\alpha$-derivative
$O_t(r^2)$. For example, a term $c\alpha_{\rm old}^2$ contributes
$c(\rho^2+2\rho\alpha)$ to $N_a$.

The coefficient of $w_nw_{-n}$ can contain unequal powers of $u$ and $v$.
For example, under the hypotheses of Subsection~\ref{subsec:prep-analytic-input}
with one old site $j_1=1$, the real term
$(e^{-it\theta}u+e^{it\theta}v)w_nw_{-n}$ has momentum zero.
At $Y_t=0$ the derivatives of its coefficient with respect to $Y_t$
and $\rho$ are $t\cos(\phi-t\theta)/\sqrt{\rho}$ and
$\cos(\phi-t\theta)/\sqrt{\rho}$, respectively. The latter can be
of order $a^{-1}$ and has zero mean in $\phi$. Even before averaging,
the derivative in $p_{\rm new}$ is $O(a)$ since
$\partial_{p_{\rm new}}=a^2\partial_\rho$ at fixed old label,
as in \eqref{eq:restart-parameter-norm}.

In general the coefficient of
\(w_nw_{-n}\) in the retained Hamiltonian is \(n+c_n\), with \(n\)
from \(h_2\). The corresponding frequency is \(n(n+c_n)\).
In Cartesian coordinates \(c_n\)
is the Taylor polynomial through weight four in \(u,v,\alpha_{\rm old}\)
of \(\partial_{w_n}\partial_{w_{-n}}Q^{(6)}\) at \(y=w=0\), with
\(\theta\) fixed. The two normal derivatives lower the total weight by
two. Since \(e_n,e_{-n}\) have unit \(\mathcal A_0\) norm, Cauchy's
estimate for \(Q^{(6)}\) on the fixed smaller product bounds \(c_n\)
and its finite-variable derivatives uniformly in \(n\), also for
differences between old parameters. In polar coordinates put
\(\Delta c_n=c_n(\Theta,Y,\alpha)-c_n(\Theta,0,0)\) at fixed
\(\eta,\rho\), so that \(\alpha_{\rm old}=\rho\) at the center.
The reference coefficient \(n\) cancels. The remainder
\(R_{\rm diag}=\sum_{n\in\mathcal N_t}\Delta c_n w_nw_{-n}\) satisfies
\begin{equation}\label{eq:prep-diagonal-error}
 \|X_{R_{\rm diag}}\|_{r,s-1}\le C_t\,r^2/a\le C'_t r .
\end{equation}
Indeed, the polar identities give $\partial_{Y_t}c_n=O_t(1/a)$, while
$\partial_y c_n=0$ by \eqref{eq:prep-jet-range} and
$\partial_\alpha c_n=O_t(1)$. Integration from the center gives
$\Delta c_n=O_t(r^2/a)$.
The normal components $\pm in\Delta c_n w_{\pm n}$ have scaled
$h^{s-1}$ norm at most $r^{-1}\sup_n|\Delta c_n|\,\|w\|_{h^s}=O_t(r^2/a)$.
Since $\sum_{n>0}|w_nw_{-n}|\le r^2/2$, the angle components are
also $O_t(r^2/a)$, and the $\alpha$-derivative is $O_t(r^2)$.
On a smaller angle strip Cauchy's estimate gives
$\partial_\Theta\Delta c_n=O_t(r^2/a)$, which yields the same
$O_t(r^2/a)$ bound for the action components after division by $r^2$.

\emph{The transported old defect.}
On the fixed Cartesian Sobolev product the estimates for $E$ and
\eqref{eq:gen-product-field-pullback} bound the scalar and field
norms of $E\circ\chi$ by $C_t\delta_{\rm old}$.
The polar identities bound its selected angle component by
$O_t(\delta_{\rm old}/a)$ and its scaled selected action component
by $O_t(a\delta_{\rm old}/r^2)$. The old action and normal components
cost at most $r^{-2}$ and $r^{-1}$ under rescaling. The fixed central
margin gives $\|\partial_\alpha(E\circ\chi\circ\Phi_{{\rm pol},\rho})\|
\le C_t\delta_{\rm old}$. All these terms are
$O_t(\delta_{\rm old}/r^2)$ by \eqref{eq:prep-radius}.

\emph{Dependence on the parameters.}
Throughout $\operatorname{dist}(p_{\rm new},[1,2])<1/4$,
the polar factors satisfy
the same bounds as above and $\alpha_{\rm old}=a^2p_{\rm new}+\alpha$
stays in the smaller central disk, with $\partial_{p_{\rm new}}\alpha_{\rm old}=a^2$
at fixed $\alpha$. The preceding estimates therefore
hold uniformly there for the scaled field components and the
$\alpha$-derivative, all holomorphic in $p_{\rm new}$. Cauchy's estimate
on a smaller neighborhood gives the same bounds for their
$p_{\rm new}$-derivatives on $[1,2]$, hence for
$\operatorname{Lip}_{p_{\rm new}}=a^2\operatorname{Lip}_\rho$ at fixed $\eta$.
At fixed \(p_{\rm new}\), the Cartesian bounds in the old reduced-frequency
metric give the same estimates for Lipschitz differences in \(\eta\). On the product of the retained old set and $[1,2]$,
varying first $p_{\rm new}$ and then $\eta$ gives the joint estimate
in $d_a$ and proves \eqref{eq:prep-P1}.
\end{proof}

\begin{remark}
For \(z_{\pm n}=w_{\pm n}/\sqrt n\), \(n>0\), the canonical normal
space \(h^{s+1/2}\) corresponds to \(h^s\) in the \(w\)-coordinates.
The target spaces are \(h^{s-1/2}\) and \(h^{s-1}\), respectively.
In the $w$-coordinates, suppose the coefficients $c_n$ are independent
of $w$ and uniformly bounded in $n$. The diagonal term $c_nw_nw_{-n}$
contributes $in c_nw_n$ to the positive normal field. The factor $n$
accounts for the one-derivative loss in \eqref{eq:prep-field-norm}.
\end{remark}

\subsection{Diagonal frequencies and initial radii}

\emph{From the retained diagonal to the full diagonal.}
A term \(e^{ik\cdot\theta}u^bv^c\alpha_{\rm old}^\beta w_nw_{-n}\)
contributing to \(N_a\) has \(b+c+2\beta+2\le6\). Thus
\(|\ell|=|b-c|\le4\), and momentum gives \(j\cdot k+t\ell=0\).
For \(d\ge1\) the full diagonal at \(Y=w=\alpha=0\) may contain
higher harmonics \(|\ell|>4\) from \(R_{\rm low}\) or the transported
defect. Since \(\mathcal J_{\rm rem}R_{\rm high}=0\),
\(\partial_{w_n}\partial_{w_{-n}}R_{\rm high}|_{y=w=0}=0\).
At the seed there are no old angles, so momentum gives \(t\ell=0\)
even for the full diagonal.

In the BO application of Subsection~\ref{subsec:entry-primitives-cuts}
with \(d\ge1\), let \(F=(\omega_{\rm old},\omega_t^{\rm red})\) be the
reduced tangential mean after the projection \(\mathcal P_M\) in
\eqref{eq:iter-mass-projection} and before the two entry shears.
For the full diagonal we impose the scalar entry condition
\[
 |\xi\cdot F|\ge\gamma_{\rm ent}(1+|k|_1)^{-\tau}
 \quad\text{for every } \xi=(k,\ell)\ne0
 \text{ with } j\cdot k+t\ell=0 .
\]
There is no restriction on \(|\ell|\). Each such \(\xi\) has \(k\ne0\),
and the divisor is independent of \(n\). Since
\(1+|k|_1\le\langle\xi\rangle\), this choice implies the bound
\(\gamma_{\rm sc}\langle\xi\rangle^{-\tau}\) used for the shears and
diagonal primitives, with \(\gamma_{\rm sc}=\gamma_{\rm ent}\).
Shifts of the tangential mean along \(j^+\) preserve these scalar
divisors. With normal factors, \(\xi\cdot j^+\) may be nonzero.
Subsection~\ref{subsec:entry-primitives-cuts} gives the full signed test
at the updated means and estimates both exclusions under the hypotheses
of Lemma~\ref{lem:cs-uniform-exclusion}.

\Needspace{12\baselineskip}
\emph{Choice of the initial radii.}
Let \(r_0\) be the initial working radius and \(8r_0\) the initial
auxiliary radius.
At fixed \(t\), write \(a=r_0^x\), \(A=c_{\rm pol}a^2/t\) and
\(\epsilon_0=C'_t r_0\). We need the polar remainder in
\eqref{eq:prep-P1} to be \(O_t(r_0)\) and the derivative cost in
\eqref{eq:cs-opening-cost-dictionary} to tend to zero. Thus
\[
 \frac{a^7}{r_0^2}=O(r_0)\quad\Longleftrightarrow\quad x\ge\frac37,
 \qquad
 \frac{\epsilon_0}{A}\longrightarrow0
       \quad\Longleftrightarrow\quad x<\frac12 .
\]
A bound of order \(a^6/r_0^2\) alone would require \(x\ge1/2\)
to meet the first condition. Preparation through weight six allows us
to take \(x=3/7\), giving \(\epsilon_0/A=O_t(r_0^{1/7})\).
The defect contributes \(O_t(r_0)\) if
\(\delta_{\rm old}\le c_t r_0^3\).

\begin{corollary}[Initial radii for the next KAM iteration]
\label{cor:prep-opening-scales}
Under the hypotheses of Theorem~\ref{thm:prep-opening}, fix \(t\),
the common preparation bounds, a constant \(c_t>0\) for the defect,
and the margin \(0<b_{\max}c_{\rm pol}<1/2\).
For each sufficiently small \(r_0>0\), set
\[
 a=r_0^{3/7},\qquad A=c_{\rm pol}a^2/t,\qquad R_\alpha\asymp_t A.
\]
For every incoming preparation with \(\delta_{\rm old}\le c_t r_0^3\),
we have \(\mathcal E_r^\kappa(P_{a,r})\le C'_t r_0\) for \(r=r_0,8r_0\)
and on the prescribed fixed enlargements with the corresponding scaled
norms. On each ordinary tube the recentered central radius is
proportional to \(r^2\). Taking \(\epsilon_0=C'_t r_0\) gives
\(\epsilon_0/A=O_t(r_0^{1/7})\).
The polar chart satisfies the Cartesian domain conditions.
On the real zero section in the incoming chart, \(|u|\ge a/2\).
If the old action centers \(I_i^0\) have a fixed lower bound \(I_*>0\), then
\(I_i^0+y_i\ge I_*/2\) for sufficiently small \(r_0\).
\end{corollary}
\begin{proof}
For \(r=br_0\) with fixed \(b>0\), \(r/a=br_0^{4/7}\) and
\(tr^2/a^2=tb^2r_0^{8/7}\), so \eqref{eq:prep-polar} applies for small \(r_0\).
Since \(a^7/r_0^2=r_0\), \eqref{eq:prep-P1} gives \(C_t[b+(1+c_t)b^{-2}]r_0\).
Each prescribed enlargement fits in such a tube with comparable norms.
Take the maximum over these finitely many bounds and use \(A=c_{\rm pol}r_0^{6/7}/t\).

On the real zero section \(Y=w=\alpha=0\), including at the seed,
the flows of \(F_3,\ldots,F_6\) give displacements of \(O_t(a^2)\)
in the selected pair and in the \(h^s\) norm of the remaining normals,
\(O_t(a^3)\) in the old actions and \(O_t(a)\) in the old angles,
by the weight estimates in the proof of Theorem~\ref{thm:gen-flow}.
The preliminary rotation preserves \(|u|\) and shifts \(y\) by
\(O_t(a^2)\). The optional Cartesian translation has the same action
bound. Thus in the incoming chart
\(|u|\ge\sqrt\rho-C_ta^2\ge a/2\) and \(|y|_\infty\le C_ta^2\)
for sufficiently small \(a\). If \(I_i^0\ge I_*>0\), choosing
\(C_ta^2\le I_*/2\) gives \(I_i^0+y_i\ge I_*/2\).
\end{proof}

For the original BO Birkhoff actions, see the comparison after
Proposition~\ref{prop:cs-physical-comparison}, where one first takes
\(a\) small and then \(N\) large.


\clearpage
\part{Analytic KAM iteration}
\section{One KAM step on two Sobolev scales}
\label{sec:ordinary-correction}

Write $p>1/2$ for the Sobolev exponent and $s$ for the angular strip
width. At fixed $\alpha$ the normal component of the perturbing field
maps $h^p$ into $h^{p-1}$. We estimate the displacement of the canonical
map on $h^p$ and the deviation of its inverse differential from the
identity on $h^{p-1}$ (Lemmas~\ref{lem:prepared-two-scale}
and~\ref{lem:prepared-one-loss-pullback}).

Under the hypotheses of Corollary~\ref{cor:iter-majorants}, the next
error bound is $\epsilon_{\nu+1}=\epsilon_\nu^{1+\chi}$, with $0<\chi<1/3$.
Translations of the actions or normal variables can produce terms of
weighted degree at most two from the higher-order remainder. We therefore
extract the current jet before each homological equation.
Table~\ref{tab:split-step} lists the transformations and their effects
on the normal form.

\emph{Domains of the estimates.}
Corollary~\ref{cor:prep-opening-scales} bounds the perturbation before
the projection \eqref{eq:iter-mass-projection} and the two initial shears.
After these transformations, \eqref{eq:restart-repaired-entry} in
Lemma~\ref{lem:restart-primitive-entry} gives an $O_t(r_0)$ bound on
two Sobolev tubes. On the working tube the normal radius $r_\nu$ tends
to zero and the action radius is $r_\nu^2$. We first estimate the
higher-order remainder on an auxiliary tube of normal radius
$4r_0\le\bar r_\nu\le8r_0$, then restrict it to the next working tube.
The angular widths stay bounded away from zero
(Proposition~\ref{prop:iter-positive-strip}).

To add the next site we need estimates on the larger products of
Section~\ref{sec:nonlinear-frame}. We fix their initial normal radius
$R$ before choosing the amplitude scale $a$ of the current site $t$.
The action and central radii are comparable to $A=c_{\rm pol}a^2/t$.
At fixed $a$ all these radii stay bounded away from zero throughout
the iteration. Theorem~\ref{thm:restart-nonlinear} and
Lemma~\ref{lem:cs-majorants} bound the ordinary and strong norms
and give $\sum_\nu S_\nu<\infty$ for the off-diagonal remainder.
Consequently the Taylor defect tends to zero on fixed Cartesian
domains (Lemma~\ref{lem:cs-fixed-defect}).

\emph{Nonresonance tests.}
There are two tests at entry (Lemma~\ref{lem:restart-primitive-entry}).
Each subsequent step requires at most ten tests of the full signed family.
This count allows one test before each of the nine homological equations
and one for the final update (\S\ref{subsubsec:ordered-inner-step}).
At each test within the step we compute the frequency means on the
incoming set and update the diagonal primitives on the retained set
(Lemma~\ref{lem:iter-batch-primitives}).

\subsection{The perturbation norm and the homological equations}
\label{sec:prepared-ordinary-matching}

In the polar chart \eqref{eq:prep-polar}, write
$(j,\theta,y)=(j^+,\Theta,Y)$, so $j=(j_{\rm old},t)$,
$\theta=(\theta_{\rm old},\phi)$ and $y=(y_{\rm old},Y_t)$.
After the polar substitution we reuse $v$ for the sequence of remaining
normal variables denoted by $w$ in Section~\ref{sec:finite-preparation}.
The new canonical action is $\rho/t+Y_t$, so $r_t=\rho+tY_t$.

We use two parameters, the old reduced frequency vector $\eta=\omega_N(x)$
of the label $x$ after $N$ steps of the preceding iteration and the reference
squared amplitude $\rho\in[a^2,2a^2]$ of the new mode.
Write $\omega$ for the enlarged tangential
frequency in the current homological equation. Fix $\kappa>0$ throughout
the inner iteration and compare all pairs in the current parameter set using
\begin{equation}\label{eq:restart-parameter-norm}
 d_a((\eta,\rho),(\eta',\rho'))
 =|\eta-\eta'|_\infty+a^{-2}|\rho-\rho'|,
 \qquad \|F\|^\kappa=\sup\|F\|+
                     \kappa\operatorname{Lip}_{d_a}F.
\end{equation}
On a fixed-$\eta$ slice the Lipschitz term is
$\kappa a^2\operatorname{Lip}_\rho F$. Constants may depend on the
stage and the indicated losses.

On the remaining signed normal modes use
$\|v\|_p^2=\sum_{|n|\in\mathcal N_t}|n|^{2p}|v_n|^2$.
Here $\mathcal N_t$ is as in Subsection~\ref{subsec:prep-analytic-input}.
In the BO application of Theorem~\ref{thm:prep-opening} we take $p>3/2$.
For $1/2<p\le3/2$, Lemmas~\ref{lem:prepared-two-scale}
and~\ref{lem:prepared-one-loss-pullback} require the incoming field,
jet and parameter estimates at that exponent.

\subsubsection{The ordinary tube and the weighted Taylor jet}

For normal radius $r$, set
\[
 D(s,r)=\{\abs{\Im\theta}_\infty<s,\ \abs y_\infty<r^2,\
            \norm v_p<r,\ \abs\alpha<C_\alpha r^2\}.
\]
The working and auxiliary Sobolev tubes at step $\nu$ are
$D(s_\nu,r_\nu)$ and $D(s_\nu,\bar r_\nu)$, respectively.
Write $r_n=v_nv_{-n}$, with $\{v_n,v_{-n}\}=in$ for
$n\in\mathcal N_t$. In the centered momentum $M=j\cdot y+\sum_n r_n$
and below, sums of $r_n$ run over these positive remaining sites.
The choice $C_\alpha>|j|_1+1$ puts the graph
$\alpha=M$ inside the central disk.

For a perturbation $R$ modulo additive energies depending only on
$(\eta,\rho)$, compute $X_R$ at fixed $\alpha$ using
\eqref{eq:prep-field-norm} and set
\begin{equation}
 \mathcal E_r^\kappa(R)=\norm{X_R}_{r,p\to p-1}^\kappa
                              +C_j\norm{\partial_\alpha R}_{D(s,r)}^\kappa .
 \label{eq:iter-aug-norm}
\end{equation}
On $\alpha=M$ the chain rule \eqref{eq:cs-physical-field} adds
$(\partial_\alpha R)|_{\alpha=M}X_M$ to $X_R|_{\alpha=M}$.
Section~\ref{sec:cs-physical} uses this term to bound the accumulated
spatial translation.
Take $C_j$ as in the bound for $X_M$ following \eqref{eq:prep-field-norm}.
In both summands use \eqref{eq:restart-parameter-norm} at the same
phase point and the same $\alpha$. For a fixed pair $(\eta,\rho)$
we write $\mathcal E_r(R)$.

Give $y$ and $\alpha$ weight two and $v$ weight one. The Taylor
projection $\mathcal J$ keeps all terms of weighted degree at most two.
In particular, $\alpha v_n$ has weight three here, whereas
$\mathcal J_{\rm rem}$ in \eqref{eq:prep-jet-range} holds $\alpha$
fixed and counts $\alpha w_n$ as linear in $w$.
Write $|_0$ for evaluation at $y=v=\alpha=0$, with $\theta$ and
$(\eta,\rho)$ fixed. At the input of each homological equation in the
inner step, after projection when required, we retain from $H$
\begin{equation}
 N_2=\omega\cdot y+c\alpha+
             \sum_n\frac{n^2+g_n(\theta)}n r_n,
 \qquad j\cdot\partial_\theta g_n=0.
 \label{eq:iter-frozen-N}
\end{equation}
Here $\omega=\langle H_y|_0\rangle_\theta$ and
$c=\langle H_\alpha|_0\rangle_\theta$ are angular means. For each $n$,
the coefficient of $r_n$ is the full mixed derivative
$(\partial_{v_n}\partial_{v_{-n}}H)|_0$. It retains its dependence on
$\theta$ and satisfies the displayed transport identity by spatial
translation invariance. Modulo the additive energy, the part of the
perturbation of weighted degree at most two is $\mathcal J(H-N_2)$.
It includes $\alpha u(\theta)$, where $u(\theta)=H_\alpha|_0-c$.

\subsubsection{Estimates for generators and pullbacks}

The four ordinary generators are $F^y=f(\theta)\cdot y$, $F^0(\theta)$,
$F^1$ linear in $v$, and $F^2$ homogeneous of degree two in $v$.
For $F^y$ we solve the homological equation with $\omega\cdot y$ alone
and transport the diagonal coefficients by composition with the angle map.
\BOProofTarget{inner-equation-order}We call an ordinary map followed by the projection $\mathcal P_M$
and the associated central shears a \emph{batch}. The central generators
are $F_B=(\alpha-j\cdot y)B$ and $F_C=\alpha C$.
We solve nine homological equations in the order
\[
 (F^y,C_y),\qquad(F^0,C_0),\qquad(F^1,B_1,C_1),\qquad(F^2,C_2).
\]
These are the cotangent, scalar, affine and quadratic batches, respectively.
Under \eqref{eq:central-full-section-invariant} only $F^1$ can require a
nontrivial projection and a $B$ shear, by \eqref{eq:central-common-exact-difference}.
The projection requires no equation. We truncate only the four ordinary
sources but test the full signed family before each equation
(\S\ref{subsubsec:ordered-inner-step}). We index the equations and their
maps by $e$ and the batches by $b$.

\begin{lemma}[Bounds for the generating vector fields]
\label{lem:prepared-two-scale}
Assume that each source is invariant under spatial translations at fixed
$\alpha$ and that the quadratic source belongs to the scalar class of
Definition~\ref{def:global-scalar}. Solve for $F^y,F^0,F^1,F^2$ at
$\alpha=0$ and extend the solutions independently of $\alpha$.
Retain the full coefficient of each $v_nv_{-n}$ in $N_2$ and set the
corresponding coefficient of $F^2$ to zero. Truncate the four ordinary
sources by $\Pi_K$ to $|k|_1\le K$, $k=(k_{\rm old},\ell)$, before any
change of gauge. For $F_B$ and $F_C$ solve the five scalar equations
of zero spatial charge without truncation. In each equation without
normal factors, remove the angular mean of the source and take the
solution of zero angular mean.

Let $\epsilon_e\le\epsilon$ bound the augmented norm \eqref{eq:iter-aug-norm}
of the untruncated source Hamiltonian on the outer working tube for
equation $e$ with generator $F_e$. For the shears the sources are the
right sides of \eqref{eq:central-B-equation} and \eqref{eq:central-C-equation}
multiplied by $\alpha-j\cdot y$ and $\alpha$, respectively.
At the current frequency impose the hypotheses
of Lemma~\ref{lem:csinv-signed-family} for the enlarged angles on the
retained parameter set, taking $d_P=d_a$ from
\eqref{eq:restart-parameter-norm} when applying Lemma~\ref{lem:csinv-scalar}. Let $s$ be the input width for the
scalar inverse. If the source bound uses an angular supremum, first
pass from width $s+\delta$ to the Wiener norm at width $s$.
Allow separate strip losses for the inverse and the Fourier tail.
On the strip of width $s$, the
coefficients $g_n$ and their zero-mean primitives $\beta_n$ have zero
spatial charge, are real on real angles and satisfy
\[
 g_n-\bar g_n=\omega\cdot\partial_\theta\beta_n,\qquad
 G=\sup_n\|g_n\|_s^\kappa<\infty,\qquad
 B_{\rm prim}=\sup_n\|\beta_n\|_s^\kappa<\infty .
\]
In \eqref{eq:csinv-signed-family} cancel opposite signs of the same
normal index and omit $k=0$ only if no normal factors remain.
For equation $e$ write
\[
 T_e^{\rm inv}=C_{p,j,\delta}(1+K)^{N_p}
             \mathcal T(\delta,K,\gamma,B_{\rm prim},G)\ge1 ,
\]
using the divisor threshold, angular losses and frequency bounds for
equation $e$. For the central equations, $K$ enters only in the bound
for the inverse.
Here $\mathcal T$ includes the scalar inverse costs of
Proposition~\ref{prop:csinv-critical}. It is polynomial in $1+K$,
$1+G$ and the inverse margins. Only $B_{\rm prim}$ enters exponentially.
The cost is independent of the bound $S$ on the mixed entries of the
remainder and its signed ideal norm, defined before \eqref{eq:ordinary-wide-strong}.
For $\ell=p,p-1$, write $\|X\|_{r,\ell\to\ell}^\kappa$ for the
weighted norm on the tube with normal space $h^\ell$. As in
\eqref{eq:prep-field-norm}, the angle, action and normal components
have weights $1,r^{-2},r^{-1}$, with normal output measured in $h^\ell$.
After the allocated strip and radius losses the generator fields satisfy
\begin{equation}\label{eq:ordinary-match-q}
 \max_{\ell\in\{p,p-1\}}\|X_{F_e}\|_{r,\ell\to\ell}^\kappa
 \le q_e:=T_e^{\rm inv}\epsilon_e,\qquad
 q=\max\{\epsilon,\max_e q_e\}\le(\max_e T_e^{\rm inv})\epsilon .
\end{equation}
For the quadratic equation the same $q_e$ bounds the Schur norms
in \eqref{eq:ordinary-match-V} on the output strip of the inverse.

Each generator field is analytic on both scales. For its time-one map
and inverse, assume that $C_\delta q$ is smaller than one and than
the reserved angular and normalized radius margins. Here $C_\delta$
includes the Cauchy constants on the intervening tubes.
Then both maps differ from the identity by at most $C_\delta q$ on the smaller
tubes in the normalized map and derivative norms. The same bounds
hold on a larger auxiliary Sobolev tube under its own margin condition,
with action and central radii proportional to its squared normal radius.
\end{lemma}

In the iteration we take $B_{\rm prim}\le B_*$ and use
\eqref{eq:iter-primitive-coefficient-cost} for $G$ on a narrower strip.

\begin{proof}
\emph{Quadratic source.}
Liu and Yuan \cite[\S3, (3.46)]{LY} estimate the mixed quadratic part
of the generator on both Sobolev spaces for a source mapping the upper
space into the lower one. Here the signed Hessian also controls the
action component of the Gardner field on the lower space.
Let $H^{\rm src}$ be the symmetric Hessian of the quadratic source and
$D=\operatorname{diag}(|i|)$
on the signed normal indices. For the mixed block
$A_{nm}=H^{\rm src}_{-n,m}$, $n,m>0$, differentiating the vector field
at $v=0$ gives
\[
 \|DA\|_{h^p\to h^{p-1}}\le C_\delta\epsilon_e .
\]
Testing the signed field derivative on input $e_m$ and output mode $n$
gives $|A_{nm}|\le C_\delta\epsilon_e(m/n)^p$. Input $e_{-n}$ and output
mode $-m$ give the reverse ratio at the same background, since
$H^{\rm src}_{m,-n}=H^{\rm src}_{-n,m}$. Thus
\begin{equation}\label{eq:ordinary-match-entry}
 |A_{nm}|\le C_\delta\epsilon_e
       \min\{(m/n)^p,(n/m)^p\}\le C_\delta\epsilon_e.
\end{equation}
The same tests apply to parameter differences and to the other signed
Hessian blocks, with absolute normal indices. The conversion from
the angular supremum at $s+\delta$ to the Wiener norm at $s$ costs
$\sum_{k\in\mathbb Z^d}e^{-\delta|k|_1}
\le C_d(1+\delta^{-d})$, where $d$ is the dimension of the enlarged angle vector.
The same conversion applies to parameter differences.

In the following estimate, $A$ denotes the mixed block after angular
Fourier truncation. The entries and symbol coefficients in
\eqref{eq:ordinary-match-source} use the weighted angular Wiener norm
$\|\cdot\|_s^\kappa$ on the input strip of the scalar inverse.
Put $P=|j|_\infty K$, enlarging it by a fixed integer if necessary.
Momentum gives $|n-m|\le P$ for mixed terms and $n+m\le P$ for
same-sign terms. In each block every row and column has at most
$2P+1$ entries, and $n/m,m/n\le1+P$ whenever an entry is present. For
\[
 |C|^\sharp=\max_{\ell=-1,0,1}|D^\ell CD^{-\ell}|_{\rm Schur}
\]
the truncated source consequently satisfies
\begin{equation}\label{eq:ordinary-match-source}
 |A|^\sharp+\sum_\Delta(1+|\Delta|)|a_\Delta|
       \le C_\delta(1+P)^2\epsilon_e.
\end{equation}
Here $a_\Delta$ is the limit of $A_{nm}$ as $n,m\to\infty$ with $n-m=\Delta$.
The scalar class guarantees its existence, so \eqref{eq:ordinary-match-entry}
bounds it independently of $S$. The truncated symbol is supported on
$|\Delta|\le P$. Retaining the normal diagonal in $N_2$ leaves
$A_{nn}=0$ and $a_0=0$, as required by the scalar inverse.

\emph{Quadratic generator.}
Let $B_F$ be the full symmetric Hessian of the quadratic generator,
so $F^2=\tfrac12 B_F[v,v]$ and its signed normal field has matrix
$V_{nm}=in(B_F)_{-n,m}$ for signed $n,m$. For the mixed block
$B_{nm}=(B_F)_{-n,m}$, $n,m>0$, we have $V_{nm}=inB_{nm}$.
Set $L=|n-m|(n+m)$ for a mixed pair ($n\ne m$) and $L=n^2+m^2$
for a same-sign pair (including $n=m$). In both cases
$L\ge\max(n,m)$. If $L\ge4(1+G)$, the absolute mean gap is at least
$L-2G\ge L/2$, so \eqref{eq:csinv-decay} absorbs either Gardner
factor $n$ or $m$. Otherwise both factors are bounded by $4(1+G)$
and the basic inverse in Lemma~\ref{lem:csinv-signed-family} suffices.
Thus the estimate from width $s$ to $s-\delta$ bounds each entry of
$B_F$ multiplied by either normal index in the weighted Wiener norm.

The inverse acts separately on each normal pair. Its zero-charge gauge
can introduce angular harmonics above $K$ but preserves the normal
indices. Thus $|n-m|\le P$ for mixed terms and $n+m\le P$ for
same-sign terms still hold for $B_F$.
Applying the row and column counts and index ratios from
\eqref{eq:ordinary-match-source} on the output strip gives
\begin{equation}\label{eq:ordinary-match-V}
 |V|^\sharp+|DB_F|_{\rm Schur}+|B_FD|_{\rm Schur}
       \le C_{d,\delta}\mathcal T(1+P)^2\epsilon_e.
\end{equation}
Here $C_{d,\delta}$ includes the conversion from the strip supremum
to the Wiener norm. For $E=V_{++}-T_b$ in the positive mixed block, we apply the ideal
estimate following \eqref{eq:csinv-V} to the source on the narrower
strip in \eqref{eq:ordinary-wide-strong}. The second strip loss makes
the coefficient of the mixed remainder seminorm $S_s$ independent
of $K$ at fixed $j,\delta$.
The normal bandwidth gives, for every fixed $\ell\in\mathbb R$,
\[
 \|V\|_{h^\ell\to h^\ell}
 \le(1+P)^{|\ell|}|V|_{\rm Schur}.
\]
Taking $\ell=p$ and $\ell=p-1$ gives a polynomial cutoff cost on
both scales. Fixed angular derivatives are
bounded after further additive angular losses. All these costs are
included in \eqref{eq:ordinary-match-q}.

\emph{Action component on the lower space.}
We estimate $-\tfrac12\partial_\theta B_F[v,v]$ on $h^{p-1}$. For
$1/2<p<1$ this space has negative Sobolev index. Put
$\sigma=1-p\in(0,1/2)$. Since
\[
 n^\sigma m^\sigma\le\max(n,m),
\]
the matrix $D^\sigma B_FD^\sigma$ is bounded in two-sided Schur
norm by $|DB_F|_{\rm Schur}+|B_FD|_{\rm Schur}$. Write
$v=D^\sigma\widetilde v$ and $z=D^\sigma\widetilde z$, so that
$\|\widetilde v\|_{\ell^2}=\|v\|_{p-1}$ and similarly for $z$.
The Schur bound on $\ell^2\times\ell^2$ gives
\begin{equation}\label{eq:ordinary-match-low-form}
 |B_F[v,z]|\le Cq_e\|v\|_{p-1}\|z\|_{p-1}.
\end{equation}
The same estimate holds for the required angular derivatives.
For $p\ge1$, it follows directly from $h^{p-1}\subset\ell^2$.
Thus the generator Hessian $B_F$ controls the action component of
the vector field and its derivatives on the lower Sobolev space.

\emph{The remaining generators.}
For a source $\sum_n a_n(\theta)v_n$ linear in $v$, with signed
indices $n$, the normal field has component $-in a_n$ at $-n$.
Its $h^{p-1}$ bound gives $\|a_n\|_s^\kappa\le C_{d,\delta}r\epsilon_e|n|^{-p}$
after the strip loss.
Momentum gives $j\cdot k+n=0$ for each Fourier mode $k$ of $a_n$.
After applying $\Pi_K$, the source is therefore supported on
$|n|\le |j|_\infty K\le P$. The inverse acts separately on each normal
index and preserves this support.
If $F^1=\sum_n f_n(\theta)v_n$ is the solution, its normal field is
$(in f_{-n})_n$ and its action field is
$-\sum_n(\partial_\theta f_n)v_n$. On this support,
$\|f\|_{h^u}\le(1+P)^{\max(u-w,0)}\|f\|_{h^w}$ for all real $u,w$,
so conversion between Sobolev and dual norms costs only powers
of $1+P$. The inverse estimate
and angular Cauchy bound thus give sizes $rq_e$ and $r^2q_e$,
respectively, on each Sobolev space.

For the scalar equation
write $S^0$ for the current scalar coefficient. Its angular gradient
has size $O(r^2\epsilon_e)$ in the joint norm. The zero-mean equation
$\omega\cdot\partial_\theta F^0=\Pi_K(S^0-\langle S^0\rangle)$
commutes with $\partial_\theta$, so $\|\partial_\theta F^0\|^\kappa
\le r^2q_e$ after enlarging the fixed constant in \eqref{eq:ordinary-match-q}.
For the terms linear in the actions write $F^y(\theta,y)=f(\theta)\cdot y$.
The oscillatory source coefficient has size $O(\epsilon_e)$, so the angle
field $f$ has size $O(q_e)$. On a narrower strip, Cauchy's estimate bounds
the action field $-(D_\theta f)^{\mathsf T}y$ by $C_\delta r^2q_e$.
For the central shears the same bounds follow from
\eqref{eq:central-B-map} and the map following \eqref{eq:central-C-equation},
since $|\alpha|\le C_\alpha r^2$ and $q_e$ controls the angular
derivatives of the corresponding coefficient $B$ or $C$.

\emph{Flows on the two Sobolev spaces.}
On each scale the normalized field bound keeps the trajectories for
$|\tau|\le1$ within the reserved margins. The variational equation for
positive and negative times bounds the differential's deviation from
the identity by $e^{C_\delta q}-1\le 2C_\delta q$ when
$C_\delta q\le1$. By $h^p\hookrightarrow h^{p-1}$, an upper-scale trajectory
also solves the lower-scale equation. Uniqueness identifies the flows on
the upper tube, so their differentials agree there on upper-scale variations.
Compare the integral and variational equations at two retained parameters
on the common smaller tubes. The spare Cauchy margin bounds the second
phase derivative of the generator field when its first derivative is
evaluated along the two trajectories. This gives the same bounds for
the weighted parameter differences.

On the auxiliary tube of radius
$\bar r\ge r$, the normal translation of $F^1$ is $O_\delta(rq)$
and its action term linear in $v$ is $O_\delta(r\bar r q)$.
Both are $O_\delta((r/\bar r)q)$ after normalization. The constant
action shift in the $F^1$ flow is $O_\delta(r^2q^2)$, obtained by
integrating the linear term along the translation. The normalized
action translation of $F^0$ is $O_\delta((r/\bar r)^2q)$.
The homogeneous linear and quadratic bounds are
unchanged. The central disk of that tube is proportional to its
action radius, so its central shears obey the same assertion.
\end{proof}

\begin{lemma}[Pullback estimate for a vector field losing one derivative]
\label{lem:prepared-one-loss-pullback}
Let $\Phi=\Phi_{F_e}^\tau$, $-1\le\tau\le1$, be a partial flow of a
generator in Lemma~\ref{lem:prepared-two-scale} with the stated
two-scale bounds and smallness. Use nested ordinary
tubes $D_{\rm in}\subset D_{\rm mid}\subset D_{\rm out}$ common
to the retained parameters, with reference radius $r$.
Require $\Phi(D_{\rm in})\subset D_{\rm mid}$ at every parameter.
From $D_{\rm mid}$ to $D_{\rm out}$ assume an angular Cauchy margin
and gaps of at least $\mu r^2$ and $\mu r$ in the action and normal
radii, respectively, for some $\mu>0$ uniform in the parameters.
For each retained parameter and fixed $\alpha$, assume that $X_R$ and
$\partial_\alpha R$ are holomorphic in the phase variables on $D_{\rm out}$,
with $X_R$ taking values in the product space with normal component $h^{p-1}$.
Write $\mathcal E_r^\kappa(R;D)$ for \eqref{eq:iter-aug-norm}
on $D$, with the same $r$ throughout. If
$\epsilon_R=\mathcal E_r^\kappa(R;D_{\rm out})<\infty$, then
\[
 \mathcal E_r^\kappa(R\circ\Phi-R;D_{\rm in})\le C_\delta q\,\epsilon_R,
 \qquad
 \mathcal E_r^\kappa(R\circ\Phi;D_{\rm in})\le(1+C_\delta q)\epsilon_R .
\]
The estimates are uniform in $\tau$ whenever the stated inclusions hold.
Renormalizing the output at $r'\le r$ costs at most $(r/r')^2$ by
the action weight. The estimates also hold on the auxiliary Sobolev
tube with its own outer norm and margins. The unbounded dispersion
is treated separately by its exact homological identity.
\end{lemma}

\begin{proof}
Fix $\alpha$ and differentiate in the phase variables $z$.
Canonicality gives
\begin{equation}\label{eq:ordinary-match-pullback}
 X_{R\circ\Phi}(z)=(D_z\Phi(z))^{-1}X_R(\Phi(z)).
\end{equation}
Here we evaluate $X_R$ at a point with normal component in $h^p$.
The inverse differential acts boundedly on the product space with
normal component in $h^{p-1}$. The Gardner pairing is continuous
on $h^{p-1}\times h^{p-1}$ since $|n|^{-1}\le |n|^{2(p-1)}$.
Testing against smooth variations and passing to the limit as in
the proof of \eqref{eq:gen-product-field-pullback} identifies this
field on the source tube. Subtracting $X_R(z)$ gives
\[
 \bigl((D_z\Phi(z))^{-1}-I\bigr)X_R(\Phi(z))
                  +X_R(\Phi(z))-X_R(z).
\]
The inverse differential on the product with normal component $h^{p-1}$
bounds the first term by $C_\delta\epsilon_R q$. For the second,
Cauchy's estimate bounds $DX_R$ from the upper to the lower space.
The normalized displacement on the upper space is $O_\delta(q)$.
The action and normal
displacements $O(r^2q)$ and $O(rq)$ cancel the powers of $r$ in the
Cauchy denominators $\mu r^2$ and $\mu r$. The constant $C_\delta$
includes the inverse relative margins.

For $\lambda=(\eta,\rho)$ write $\Delta_\lambda=\Phi_\lambda-I$ in an
angular lift. For $z\in D_{\rm in}$ the segment from $z$ to
$\Phi_\lambda(z)$ lies in the convex lifted tube $D_{\rm mid}$.
The same holds for the segments joining the evaluation points at two
parameters. Thus
\[
 X_{R_\lambda}(z+\Delta_\lambda)-X_{R_\lambda}(z)
 =\int_0^1 DX_{R_\lambda}(z+t\Delta_\lambda)\Delta_\lambda\,dt ,
 \qquad \Delta_\lambda=\Delta_\lambda(z).
\]
A weighted difference in $\Delta_\lambda$, or in $DX_{R_\lambda}$ at a
fixed point, contributes $C_\delta\epsilon_R q$. Varying the evaluation
point in $DX_{R_\lambda}$ costs $C_\delta\epsilon_R q^2$ by a second
Cauchy estimate on $D_{\rm mid}$ using the margin to $D_{\rm out}$. For
$J_\lambda=D_z\Phi_\lambda(z)$ use
$J_\lambda^{-1}-J_{\lambda'}^{-1}
 =J_\lambda^{-1}(J_{\lambda'}-J_\lambda)J_{\lambda'}^{-1}$
on the target scale.

For an $\alpha$-independent map the central derivative is
$(\partial_\alpha R)\circ\Phi$. For the time-$\tau$ map $\Phi$ of
a central shear with coefficient $U\in\{B,C\}$ the chain rule gives
\[
 \partial_\alpha(R\circ\Phi)
 =(\partial_\alpha R)\circ\Phi-\tau(R_y\circ\Phi)\cdot\partial_\theta U(\theta).
\]
The scalar Cauchy estimate applies to $\partial_\alpha R$, and the ordinary
field norm bounds $R_y$ by $C\epsilon_R$. The shear term and its
weighted differences therefore cost $C_\delta\epsilon_R q$ on
$D_{\rm in}$. The triangle inequality and
$\mathcal E_r^\kappa(R;D_{\rm in})\le\epsilon_R$ give the pullback
bound with coefficient $1+C_\delta q$. For a composition apply
the estimate on successively smaller tubes.
\end{proof}

\subsubsection{Angular strip losses and spatial weights}

Momentum allows us to trade a fixed amount of angular width for
exponential decay in the normal indices. On $|\Im\theta|_\infty<s_\nu$
we control the ordinary $h^p\to h^{p-1}$ error, the bounds defining $\mathcal C$ in
Definition~\ref{def:global-scalar}, the retained coefficients $g_n$
and their zero-mean primitives $\beta_n$.
The ordinary norm on this strip has spatial weight zero
and retains the parameter weight $\kappa$ in \eqref{eq:restart-parameter-norm}.
Fix the enlarged site vector $j$. Before choosing the amplitude scale $a$,
choose the spatial widths and an angular reserve $s_*>0$ so that,
with $s_\infty=\lim_{\nu\to\infty}s_\nu$,
\begin{equation}\label{eq:fixed-spatial-ladder}
 0<\rho_{\rm sp}<\beta<b<\rho_0<a_{\mathrm{sp}},\qquad
 s_\infty>a_{\mathrm{sp}}|j|_1+s_* .
\end{equation}
In \eqref{eq:iter-positive-width} the angular losses are chosen with
sum less than $s_0-a_{\mathrm{sp}}|j|_1-s_*$. Thus each available
wide strip of width $s$ has an inner strip of positive width
$s_c=s-a_{\mathrm{sp}}|j|_1$, and an angular loss on both strips
decreases their widths by the same amount.

On the zero section a mixed Hessian coefficient with normal indices
$-n,m$ has angular Fourier support $j\cdot k=n-m$. The same rule holds
on an equivariant analytic section whose graph lies in the common
product domain over the strip. Since $|j\cdot k|\le |j|_\infty|k|_1$,
\[
 e^{\rho_0|n-m|}e^{s_c|k|_1}\le e^{s|k|_1}.
\]
For a same-sign pair the spatial exponent uses $n+m$, and for a
term linear in $v$ it uses $|n|$. For the generators take $s$ to be
the width available after the inverse estimate. Summing in the angular
Wiener and Schur norms gives a finite signed Schur norm
$|\cdot|_{\rho_0}^{\sharp}$ for each normal generator matrix on the
inner strip. The inverse gauge
preserves the charge relation even at angular orders above the cutoff.
The normal propagator inherits the weight by the Schur algebra estimate
for the flow. These matrices act on $\mathcal W_b$ since $\rho_0>b$.

For a general normal variable $v\in\mathcal W_b$, translate angles
and normals together by $(\theta,v)\mapsto(\theta+jz,T_z v)$. Take the
$\mathcal W_b$ radius at most equal to the outer $\mathcal A_0$ radius
of Subsection~\ref{sec:global-class}. If $|\Im\theta|_\infty<s_c$ and $|\Im z|<b$, then
$\|T_z v\|_{\mathcal A_0}\le\|v\|_{\mathcal W_b}$ and $\theta+jz$
stays in the wide strip. Equation~\eqref{eq:global-to-exponential}
then bounds the mixed Hessian remainder by
$M_Q(n^{-1}+m^{-1})e^{-b|n-m|}$. The same argument, using the
bound $M_{\rm aux}$ of Subsection~\ref{sec:global-class} on the symbol,
gradient and Hessian, controls the symbol and normal covectors in
$\mathcal W_\beta$.
Equation~\eqref{eq:global-ideal} gives the mixed remainder bound in
$\mathcal I_{\rho_{\rm sp}}$ in the angular supremum on $s_c$.
Its angular Wiener bound holds on $s_c-\sigma$ for $0<\sigma<s_c$.
The spatial widths in \eqref{eq:fixed-spatial-ladder} stay fixed
throughout this inner iteration.

At $y=v=\alpha=0$ we estimate the mixed entries on the wide strip
and the signed remainder on the inner strip before Fourier truncation.
After retaining the full coefficient of each $v_nv_{-n}$,
let $H^{\rm src}$ be the symmetric Hessian of the remaining quadratic
source. Write $A_{nm}=H^{\rm src}_{-n,m}$ for
$n,m\in\mathcal N_t$ and $A=T_a+R^{\rm mix}$, with $a_0=0$ and
$R^{\rm mix}=(R_{nm})$, $R_{nn}=0$. As in the signed extension of
Proposition~\ref{prop:csinv-closure} in \hyperlink{signed-normal-indices}{\S\ref*{subsubsec:signed-normal-indices}}, reflect the row index by
$\mathsf J e_i=e_{-i}$ and set
\[
 R^{\rm signed}_{ih}=H^{\rm src}_{-i,h}
       -\mathbf 1_{\{ih>0\}}a_{i-h},\qquad i,h\in\pm\mathcal N_t .
\]
The monomial $v_{-i}v_h$ is mixed for $ih>0$. For $ih<0$ the two
variables have the same sign and the principal entry vanishes.
For $n=|i|$, $m=|h|$, the spatial weight uses $|i-h|=|n-m|$
in the mixed blocks and $|i-h|=n+m$ in the same-sign blocks.

Let $\epsilon_s$ bound the ordinary source norm at angular width $s$.
Define the mixed-pair seminorm on the wide strip by
\[
 S_s=\sup_{n\ne m}
       \frac{\|R_{nm}\|_{\sup,s}^\kappa}{n^{-1}+m^{-1}}.
\]
Let $S_{\nu,b}$ bound both $S_s$ and
$\|R^{\rm signed}\|_{\mathcal I_{\rho_{\rm sp}},s_c}$ at step $\nu$.
The subscript $b\in\{F^y,F^0,F^1,F^2\}$ identifies the batch by its
first map, as in $S_{\nu,F^1}$.
If the inner Wiener bound comes from a supremum estimate, we take
the latter on a wider strip.
The ideal norm at angular width $s'$ uses the parameter-weighted
Wiener norm $\|\cdot\|_{s'}^\kappa$ of each entry before the row and
column sums. For a parameter-dependent section these bounds apply to
the evaluated coefficients. Write $S$ for $S_{\nu,b}$ within the batch
and $S_\nu$ at step entrance.

Put $P=|j|_\infty K$. The cutoff gives the first bound on the wide
strip. A further loss removes the dependence on $K$. For $0<2\delta<s$,
\begin{equation}\label{eq:ordinary-wide-strong}
 \begin{aligned}
 \|\Pi_K R^{\rm mix}\|_{\mathcal I_0,s-\delta}
   &\le C_\delta(1+P)^2 S_s,\\
 \|\Pi_K R^{\rm mix}\|_{\mathcal I_0,s-2\delta}
   &\le \|R^{\rm mix}\|_{\mathcal I_0,s-2\delta}
    \le C_{j,\delta} S_s .
 \end{aligned}
\end{equation}
The first loss converts the strip supremum to the angular Wiener norm.
After the cutoff, $|n-m|\le P$, so each row and column has at most
$2P+1$ entries and $\max(n,m)(n^{-1}+m^{-1})\le 2+P$.
For the second bound the extra loss and the charge relation give
\[
 \|R_{nm}\|_{s-2\delta}^\kappa
 \le C_\delta S_s(n^{-1}+m^{-1})
           e^{-\delta|n-m|/|j|_\infty}.
\]
Writing $d=n-m$, each ideal weight costs at most $2+|d|$.
Summing $(2+|d|)e^{-\delta|d|/|j|_\infty}$ gives the uncut bound,
and $\Pi_K$ is contractive in the angular Wiener norm.

For the untruncated mixed block, \eqref{eq:ordinary-match-entry} and the
charge relation give
\[
 \|A_{nm}\|_{s-2\delta}^\kappa
 \le C_\delta\epsilon_s e^{-\delta|n-m|/|j|_\infty}.
\]
The same estimate holds for $a_d$ by passage to the limit at fixed
$d=n-m$. Summation bounds $|A|^\sharp$
and the $\mathcal A_1$ norm of its principal symbol by
$C_{j,\delta}\epsilon_s$. For same-sign entries the exponential
in $n+m$ gives the same bound in $\mathcal I_0$. For the real
Hamiltonians of the iteration, $A=A^*$ at real angles and parameters.
We apply
Proposition~\ref{prop:csinv-critical} on $s-2\delta$. After its
prescribed output loss, the estimate following \eqref{eq:csinv-V}
bounds the field remainder by $\tfrac12 C_{j,\delta}S_s+
T C_{j,\delta}\epsilon_s$. The coefficient of $S_s$ is independent
of $K$ at fixed $j,\delta$. The strip-conversion constants are
polynomial in $\delta^{-1}$. For the current source, the mixed-pair
seminorm of the Fourier tail on $s-2\delta$ is at most
$C_{j,\delta}e^{-K\delta}S$, with separate losses for Wiener conversion
and the tail. The signed ideal already uses the Wiener norm, so its
tail on $s_c-\delta$ is bounded by $e^{-K\delta}S$.

For the quadratic equation apply Proposition~\ref{prop:csinv-closure}
and its \hyperlink{signed-normal-indices}{signed extension in \S\ref*{subsubsec:signed-normal-indices}} with spatial weight $\varrho=0$ at width
$s-2\delta$ and $\varrho=\rho_{\rm sp}$ at width $s_c-2\delta>0$,
reserving the prescribed further losses and flow margins.
At weight zero the ideal norm bounds the mixed-pair seminorm.
At either weight, a same-sign source block
has ideal norm $O_{j,\delta}(\epsilon)$, and the corresponding block
of the generator field has ideal norm $O_{j,\delta}(q)$,
where $q$ is as in \eqref{eq:ordinary-match-q}, $q\le1$ and $\epsilon$
bounds the source in the ordinary norm. Bracket products containing
either same-sign factor thus have ideal norm $O_{j,\delta}(\epsilon q)$.
For the mixed blocks, write
$b^F$ for the generator symbol in \eqref{eq:csinv-V}. Since
$|a|_{\varrho,1}+|b^F|_{\varrho,1}\le C_{j,\delta}\epsilon$,
\eqref{eq:csinv-holes} bounds $[T_a,T_{b^F}]$ in the ideal norm by
$C_{j,\delta}\epsilon^2\le C_{j,\delta}\epsilon q$.
The commutator $[R^{\rm mix},T_{b^F}]$ has ideal norm
$O_{j,\delta}(\epsilon S)$. Products of the full source with the
generator remainder have ideal norm $O_{j,\delta}(\epsilon(S+q))$.
For the quadratic flow, \eqref{eq:csinv-recur} thus bounds the nonlinear
source and the normalized diagonal increment by
$C_{j,\delta}e^{Cq}(\epsilon S+\epsilon q)$.
Proposition~\ref{prop:restart-affine-feed} estimates how the preceding
translations and central corrections change the quadratic source. It
also treats the residual tangential term after the flow and bounds the
diagonal increment separately. On the next strip we update the primitives
using the divisors without normal factors (Lemma~\ref{lem:iter-batch-primitives}).

\subsection{The split KAM step and the higher-order remainder}
\label{sec:iter-ordinary}

We need the fixed-radius Taylor bound below in
Lemma~\ref{lem:restart-common-feed} and the dilation estimates in
Proposition~\ref{prop:iter-fixed-ordinary-buffer} and Corollary~\ref{cor:iter-majorants}.

\begin{lemma}[Weighted dilation of the augmented norm]
\label{lem:iter-central-calculus}
Let $R$ be a holomorphic Hamiltonian perturbation of finite augmented
norm on a tube $D(s,r)$ common to all parameter pairs. Write
$L=\mathcal J R$ and $R_{\ge3}=R-L$. For any radius factor
$0<\vartheta\le1/2$ common to these parameters,
\begin{equation}
 \mathcal E_{\vartheta r}^\kappa(R_{\ge3})
        \le C\vartheta\mathcal E_r^\kappa(R_{\ge3}).
 \label{eq:iter-high-shrink}
\end{equation}
The low jet satisfies
$\mathcal E_{\vartheta r}^\kappa(L)\le\vartheta^{-2}\mathcal E_r^\kappa(L)$
under the same radius change. At the original radius,
\[
 \mathcal E_r^\kappa(\mathcal J R)+
 \mathcal E_r^\kappa((I-\mathcal J)R)\le C\mathcal E_r^\kappa(R).
\]
\end{lemma}

\begin{proof}
For $(\theta,y,v,\alpha)\in D(s,r)$, evaluate
$(X_R^\theta,r^{-2}X_R^y,r^{-1}X_R^v,\partial_\alpha R)$ at
$(\theta,\lambda^2y,\lambda v,\lambda^2\alpha)$. Passing to the
jet $\mathcal J R$ retains the Taylor coefficients in $\lambda$
of orders at most $0,2,1,0$ in the four components, respectively.
Cauchy's formula on $|\lambda|=1$ bounds each coefficient
by the corresponding component norm on $D(s,r)$, also for the
difference at any two parameters. This gives the fixed-radius bound.
Apply the same coefficient estimates to $R_{\ge3}$ itself.
For a term of Hamiltonian weight $d$, evaluation at $\lambda=\vartheta$
and normalization at radius $\vartheta r$ give a factor $\vartheta^{d-2}$
in every nonzero component. Since $\sum_{d\ge3}\vartheta^{d-2}
=\vartheta/(1-\vartheta)\le2\vartheta$, we obtain \eqref{eq:iter-high-shrink}.
For the low jet, restriction to the smaller tube and the change in
the field weights cost at most $\vartheta^{-2}$.
\end{proof}

\subsubsection{Removing the spatial mean of the principal symbol on
\texorpdfstring{$v=0$}{v=0}}

Adding a multiple of $\mathcal Q=\alpha-M$ can change the field at
fixed $\alpha$ but preserves the Hamiltonian on the momentum graph
$\alpha=M$. We choose the multiplier so that the mixed normal Hessian
symbol has zero spatial mean on the full section $v=0$, where $y$ and $\alpha$ vary
independently at each $\theta$. We need this identity at the
displaced action $Ly+a_0$ in \eqref{eq:central-common-exact-difference}.

For $R\in\mathcal C$, write $m_R(X)=\langle c_R(X;\cdot)\rangle_x$
for the spatial mean denoted by $a_R(X)$ in Definition~\ref{def:global-scalar}.
At $X_0=(\theta,y,0,\alpha)$ set $a_R(\theta,y,\alpha)=m_R(X_0)$.
Define the projection by
\begin{equation}
 \mathcal P_M R=R+\mathcal Q a_R(\theta,y,\alpha).
 \label{eq:iter-mass-projection}
\end{equation}
Since $a_R$ is independent of $v$, at every $X=(\theta,y,v,\alpha)$
and for all $n,m\in\mathcal N_t$,
\[
 (\mathcal Q a_R)''(X)[e_{-n},e_m]=-a_R(\theta,y,\alpha)\delta_{nm}.
\]
Thus the symbol in \eqref{eq:global-mixed} becomes $c_R(X;\cdot)-a_R(\theta,y,\alpha)$
with the same remainder. Its mean at $X_0$ is zero, so the linear map
$\mathcal P_M$ is a projection. Since $\mathcal Q$ has weight two,
$\mathcal Q[a_R-a_R(\theta,0,0)]$ has weight at least four. Hence
$\mathcal J(\mathcal Q a_R)=\mathcal Q a_R(\theta,0,0)$. The mixed
normal Hessian of $\mathcal J R$ equals that of $R$ at $y=v=\alpha=0$,
so $a_{\mathcal J R}=a_R(\theta,0,0)$ and $\mathcal P_M\mathcal J=\mathcal J\mathcal P_M$.

For the ordinary estimates assume $\mathcal E_r(R)<\infty$ on the
outer tube $D(s,r)$. At $X_0$, \eqref{eq:global-mixed} gives
$|\partial_{v_{-n}}\partial_{v_n}R-a_R|\le 2M_R/n$. To bound $a_R$,
test $D_vX_R^v(X_0)$ on $e_n/n^p$. The $n$th output
coordinate is $in\,\partial_{v_{-n}}\partial_{v_n}R/n^p$ and has
Sobolev weight $n^{p-1}$. Thus the operator norm from $h^p$ to
$h^{p-1}$ bounds each mixed diagonal coefficient. Cauchy's estimate
at $v=0$ bounds that norm by $r^{-1}\sup_{D(s,r)}\|X_R^v\|_{p-1}
\le\mathcal E_r(R)$. Passing to the limit and applying Cauchy's
estimate in the finite variables gives
\begin{equation}
 \norm{a_R}\le C\mathcal E_r(R),\qquad
 r^2(\norm{\partial_y a_R}+\norm{\partial_\alpha a_R})
                           \le C_\delta\mathcal E_r(R).
 \label{eq:iter-principal-ordinary}
\end{equation}
Here the derivatives in $y$ and $\alpha$ are measured on smaller
action and central disks, with their relative Cauchy margins
included in $C_\delta$. An angular loss $\delta$ gives
$\|\partial_\theta a_R\|\le C_\delta\mathcal E_r(R)$.
At fixed $\alpha$ the correction has field
$X_{\mathcal Q a_R}=\mathcal Q X_{a_R}-a_RX_M$ and its central
derivative is $a_R+\mathcal Q\,\partial_\alpha a_R$.
Using $|\mathcal Q|\le(C_\alpha+|j|_1+1)r^2$ and
$\norm{X_M}_{r,p\to p-1}\le C_j$ gives
\begin{equation}
 \mathcal E_r(\mathcal P_MR)\le C_{j,C_\alpha,\delta}\mathcal E_r(R)
 \label{eq:iter-projection-bound}
\end{equation}
on the smaller domains at the same reference radius $r$. The
multiplier $C_\alpha$ is fixed before the amplitude scale is chosen.
For fixed angular and relative margins the constant is uniform in $r$.
At fixed sites the projection is linear and independent of
$(\eta,\rho)$, so the same bound holds for weighted parameter
differences on the common domains.

\subsubsection{The exact two-shear correction}

The $B$ shear cancels the oscillatory part of the projection term
linear in $(y,\alpha)$ and preserves the projected normal diagonal.
The $C$ shear then reduces the central oscillation to the product in
\eqref{eq:central-u-new}.

\emph{Coefficients after an ordinary map.}
Suppose the incoming principal symbol has spatial mean zero at $v=0$
for every $y,\alpha$. Let $\Phi$ be the time-one map of one of the
$\alpha$-independent generators $F^y,F^0,F^1,F^2$ in
Lemma~\ref{lem:prepared-two-scale}. It has the triangular form
\[
 \theta'=\Theta(\theta),\quad v'=Uv+b,\quad
 y'=Ly+\ell v+Q_2[v,v]+a_0.
\]
The normal translation $b$ and the action translation $a_0$ satisfy
$\|b\|_{h^p}\le C_\delta rq$ and $\abs{a_0}\le C_\delta r^2q$.
They are denoted by $c(\theta)$ and $c_0(\theta)$, respectively,
in \eqref{eq:frame-triangular}.
Use the normal radius $R$ and action radii $A_i\asymp A$ of
Section~\ref{sec:nonlinear-frame}. Throughout the estimates below we
use the parameter norm \eqref{eq:restart-parameter-norm} on common
domains. Let $O$ be the ordinary bound from Section~\ref{sec:nonlinear-frame}
for the incoming principal symbols and $H_\alpha-c$ in
\eqref{eq:cs-first-central-scope} on the larger domains.
On smaller domains Cauchy's estimate bounds $R D_v(H_\alpha-c)$
and $A_i\partial_{y_i}(H_\alpha-c)$ by $C_\delta O$.
The translations change the central derivative by the scalar
\[
 v_\alpha=H_\alpha(\Theta,a_0,b,0)-H_\alpha(\Theta,0,0,0).
\]
Since $\Phi$ is independent of $\alpha$, we have
\begin{equation}\label{eq:central-jet-source}
 (H\circ\Phi)_\alpha|_0=c+u\circ\Theta+v_\alpha,
 \qquad
 \norm{v_\alpha}\le C_\delta O
                 \left(\frac{rq}{R}+\frac{r^2q}{A}\right).
\end{equation}
Conservation of $M$ gives $j\cdot a_0+\sum_n b_nb_{-n}=0$ at $y=v=0$.

Write $\widehat H=H\circ\Phi=h_2+\widehat P$ on the form domain.
Here and in Lemma~\ref{lem:restart-common-feed} write
$a=a_{\widehat P}(\theta,y,\alpha)$ for the multiplier in
\eqref{eq:iter-mass-projection} and $a_*(\theta)=a(\theta,0,0)$.
Let $A_*$ and $V$ be any bounds on the common angular strip such that
\begin{equation}\label{eq:central-new-mean}
 \|a_*\|^\kappa\le A_*,\qquad \|v_\alpha\|^\kappa\le V .
\end{equation}
Lemma~\ref{lem:restart-common-feed} gives separate estimates on the working
tube and on the larger domains, where we fix $R$ before choosing the amplitude scale.

\emph{The two shear identities.}
Decompose the section coefficients of $\widehat H$ as
\[
 \widehat H_y|_0=\omega_1+Y_1,\quad\av{Y_1}=0,\qquad
 \widehat H_\alpha|_0=c+v_1,
 \qquad v_1=u\circ\Theta+v_\alpha.
\]
The projection $\mathcal P_M$ replaces $\widehat H$ by
$h_2+\mathcal P_M\widehat P=\widehat H+\mathcal Q a$.
The two coefficients become $\omega_1+Y_1-ja_*$ and $c+v_1+a_*$,
respectively, and the projection subtracts $a_*$ from the coefficient of each $r_n$.
Indeed, by \eqref{eq:global-mixed} the contribution of $\widehat P$
to the $n$th normal frequency on the zero section differs from $na_*$
by at most $2M_{\widehat P}$. Even a small nonzero $a_*$ would give
an unbounded sequence. The projection removes $na_*$, and
\eqref{eq:restart-proved-batch-diagonal} bounds the change in the
projected diagonal.

For both shear equations assume the nonresonance and Lipschitz
bounds on $\omega_1$ in Lemma~\ref{lem:restart-common-feed}.
We use all nonzero modes with $j\cdot k=0$, including those above $K$.
Subtract the angular average of the spatial mean $a_*$ and solve
\begin{equation}\label{eq:central-B-equation}
 \omega_1\cdot B_\theta=a_*-\av{a_*},\qquad\av B=0.
\end{equation}
Translation invariance gives the section coefficients $a_*,Y_1,v_1$
zero spatial charge. Solving \eqref{eq:central-B-equation} on the
modes $j\cdot k=0$ gives $j\cdot B_\theta=0$.
The generator $F_B=(\alpha-j\cdot y)B$ has the exact time-one map
\begin{equation}\label{eq:central-B-map}
 \theta'=\theta-jB,\qquad
 y'=y-(\alpha-j\cdot y)B_\theta,\qquad v'=v.
\end{equation}
Since $a_*$ has zero charge, this map fixes $\mathcal Q a_*$.
By \eqref{eq:central-B-equation}, the change in $\omega_1\cdot y$ is
$-(\alpha-j\cdot y)(a_*-\av{a_*})$. Thus the term
$-a_*(\theta)\sum_n r_n$ retains its angular dependence.
Let $\omega_B=\omega_1-j\av{a_*}$ be the mean after projection
and before the $B$ shear. After the shear write the section coefficients
as $\omega_B+Y_B$ and $c_B$, so $Y_B$ need not have zero mean.
Since $Y_1,v_1,a_*$ have zero charge, the angle shift preserves them.
Differentiating the action shift in \eqref{eq:central-B-map} in $y$ and $\alpha$ gives
\begin{align}
 Y_B&=Y_1+j(Y_1\cdot B_\theta),\label{eq:central-YB}\\
 c_B&=c+v_1+\av{a_*}-Y_1\cdot B_\theta.\label{eq:central-cB}
\end{align}
The actual tangential mean after the $B$ shear is
$\omega_{\rm actual,B}=\omega_B+\av{Y_B}$. By \eqref{eq:central-YB},
$\av{Y_B}$ is parallel to $j$, so it drops out of every zero-charge
scalar divisor. The full signed divisor test also includes modes
of nonzero charge and uses $\omega_{\rm actual,B}$.
The physical tangential vector satisfies
\begin{equation}\label{eq:central-physical-cancellation}
 \omega_B+Y_B+jc_B
   =\omega_1+Y_1+j(c+v_1).
\end{equation}
In particular, the two contributions from $\av{a_*}$ cancel.
Each projected diagonal coefficient has zero charge and is unchanged
by $\theta\mapsto\theta-jB$. An off-diagonal coefficient of charge
$n-m$ acquires the factor $e^{-i(n-m)B(\theta)}$.
Next solve
\begin{equation}\label{eq:central-C-equation}
 \omega_B\cdot C_\theta=c_B-\av{c_B},\qquad\av C=0.
\end{equation}
The right-hand side has zero charge by \eqref{eq:central-cB}. On its
modes $j\cdot k=0$, the provisional and actual means give the same
divisor, and $j\cdot C_\theta=0$.
The generator $F_C=\alpha C$ has the exact map
$\theta'=\theta$, $y'=y-\alpha C_\theta$, $v'=v$.
The map fixes $\alpha=0$ pointwise, preserving the full normal quadratic
form at $y=0$ on this slice and the reduced normal frequencies.
Differentiating the action shift in $\alpha$ adds
$-(\omega_B+Y_B)\cdot C_\theta$ to $c_B$, so by
\eqref{eq:central-C-equation} the new central derivative on the section is
\[
 \av{c_B}-Y_B\cdot C_\theta.
\]
Retain
\begin{equation}\label{eq:central-u-new}
 c^+=\av{c_B}-\av{Y_B\cdot C_\theta},\qquad
 u^+=-\operatorname{osc}(Y_B\cdot C_\theta).
\end{equation}
By \eqref{eq:central-YB} and $j\cdot C_\theta=0$,
$Y_B\cdot C_\theta=Y_1\cdot C_\theta$ pointwise. The same product
is obtained with the centered defect $Y_B-\av{Y_B}$.

\emph{Estimates for the shears.}
In the norm \eqref{eq:restart-parameter-norm} set $\zeta=\|u\|^\kappa$
on the input strip, $\zeta^+=\|u^+\|^\kappa$ on the output strip and
$\epsilon_Y=\|Y_1\|^\kappa$.
Let $\Gamma_\delta$ bound the operator taking a zero-charge source
to the angular gradient of the zero-mean solution after subtraction
of the source mean.
For $k\ne0$ with $j\cdot k=0$, put
$D_k=k\cdot\omega_1$. Taking the difference of $1/D_k$ at two
retained parameters and applying the divisor bound at each gives
\[
 \kappa\Lip_{d_a}(D_k^{-1})
 \le \kappa\gamma_\nu^{-2}\langle k\rangle^{2\tau}
       |k|_1\,\Lip_{d_a}\omega_1 .
\]
Both equations have these divisors. If $\Lip_{d_a}\omega_1\le W_*$,
Fourier summation on a strip narrower by $\delta_\nu$ bounds each
inverse by $C_t\delta_\nu^{-N_{\rm inv}}\gamma_*^{-1}4^\nu$ for
$\gamma_\nu=\gamma_*2^{-\nu-2}$ and $\kappa\asymp\gamma_*$.
At a fixed stage the exponent $N_{\rm inv}$ is independent of $K$,
$\nu$ and the amplitude scale.
The constant $\av{a_*}$ in \eqref{eq:central-cB} drops out of
\eqref{eq:central-C-equation}. Use \eqref{eq:central-new-mean} and successive
angular losses for $B$ and $C$. With $q_\theta$ bounding
$\|\Theta-\mathrm{Id}\|^\kappa$ on the common
smaller strip, Cauchy's estimate for $u\circ\Theta$ and the
preceding identities give
\begin{align}
 \norm{B_\theta}&\le\Gamma_\delta A_*,\label{eq:central-B-bound}\\
 \norm{C_\theta}&\le C\Gamma_\delta
  [(1+C_\delta q_\theta)\zeta+V+
                                      \epsilon_Y\Gamma_\delta A_*],
                                      \label{eq:central-C-bound}\\
 \zeta^+&\le C\epsilon_Y\Gamma_\delta
  [(1+C_\delta q_\theta)\zeta+V+
                                      \epsilon_Y\Gamma_\delta A_*].
                                      \label{eq:central-recurrence}
\end{align}
On the larger domains, using the entrance radii $A_i,R_\alpha$,
we bound the $i$th action displacement by $(R_\alpha+\sum_l|j_l|A_l)\|\partial_i B\|
+R_\alpha\|\partial_i C\|$. Divide by $A_i\asymp A$ to obtain its
relative size. The angle displacement is $-jB$. At each imaginary
part, $B$ has zero mean over the real angles, so integration of its
gradient along real segments gives $\|B\|\le C_j\|B_\theta\|$ on
the same strip, also for label differences. Together the angular and
normalized action displacements satisfy
\begin{equation}\label{eq:central-domain-cost}
 Q_{\rm cen}\le C_j(1+R_\alpha/A)\norm{B_\theta}
                         +C(R_\alpha/A)\norm{C_\theta}.
\end{equation}
The absolute angle displacement must fit the reserved angular loss
and the relative action displacements must fit their radial margins.
Both equations use the section frequencies at $\alpha=0$.

\begin{lemma}[Zero spatial mean of the symbol on $v=0$ and estimate for the central derivative]
\label{lem:restart-common-feed}
Consider the working tube of radius $r$ and the larger domains of
Section~\ref{sec:nonlinear-frame}. Let $P$ be a bounded scalar
in the class of Definition~\ref{def:global-scalar} on the full
product, with $H=h_2+P$ for $v\in\mathcal A_0\cap h^{1/2}$.
Assume $P$ is invariant under spatial translations at each fixed
$\alpha$ and the spatial mean $m_P$ satisfies
\begin{equation}\label{eq:central-full-section-invariant}
 m_P(\theta,y,0,\alpha)=0
 \quad\hbox{for every admitted }(\theta,y,\alpha).
\end{equation}
Let $\Phi$ be the time-one map of $F\in\{F^y,F^0,F^1,F^2\}$ in
Lemma~\ref{lem:prepared-two-scale}, with weighted ordinary size $q$.
Assume that on the working tube and on the larger domains the
partial flows map the prescribed smaller domains into the corresponding
outer domains with the required Cauchy margins, uniformly in the parameters.
On the larger domains measure the displacement by \eqref{eq:frame-effective-size} and use
the bound $O$ specified before \eqref{eq:central-jet-source}.
On the working input tube assume
$\mathcal E_r^\kappa(H-N_2)\le\epsilon$, including the entire
higher-order remainder.

Let $\mathcal D_F$ be the bounded dispersion increment given by
$\int_0^1\{h_2,F\}\circ\Phi_F^s\,ds$. The bounded scalar
$\widehat P=P\circ\Phi+\mathcal D_F$ satisfies
$\widehat H:=H\circ\Phi=h_2+\widehat P$ on the form domain.
With $a=a_{\widehat P}$ and $a_*(\theta)=a(\theta,0,0)$ as above,
the corrected bounded scalar $\widehat P+\mathcal Q a$ satisfies
\eqref{eq:central-full-section-invariant}.

We have the following bounds for $a$ on the larger domains and
$a_*$ on the working tube, respectively.
\begin{equation}\label{eq:central-common-feed-proved}
 \|a\|^\kappa+R_\alpha\|a_\alpha\|^\kappa
       \le C_\delta O\,rq/R,\qquad
 \|a_*\|^\kappa\le C_\delta\epsilon q.
\end{equation}
The first estimate includes any fixed normalized action and central
jets on the prescribed smaller domains. For $v_\alpha$ we have
\eqref{eq:central-jet-source} on the larger domains and the following
bound on the working tube.
\begin{equation}\label{eq:central-jet-ordinary}
 \|v_\alpha\|^\kappa\le C_\delta\epsilon q.
\end{equation}

For the two central equations assume also that the mean
$\omega_1=\av{\widehat H_y|_0}$ has unweighted Lipschitz seminorm
$\Lip_{d_a}\omega_1\le W_*$ on the retained labels and satisfies
$|k\cdot\omega_1|\ge\gamma_\nu\langle k\rangle^{-\tau}$
for every nonzero $k$ with $j\cdot k=0$. If the preceding ordinary
generators, the current central error and the tangential defect have
size $O(C_\nu\epsilon)$, then the two central generators have ordinary
size $O(C'_\nu\epsilon)$. Here $W_*$ is a fixed ordinary bound.
The constant $C'_\nu$ includes the two inverse costs and is
independent of the strong majorant on the larger domains.
\end{lemma}

\begin{proof}
\emph{Covariance of the principal symbol.}
For $F^2$, Propositions~\ref{prop:csinv-critical}
and~\ref{prop:csinv-closure} give reciprocal principal normal
profiles, with smoothing column errors along the partial flow.
For the full signed flow use the extension of
Proposition~\ref{prop:csinv-closure} in \hyperlink{signed-normal-indices}{\S\ref*{subsubsec:signed-normal-indices}}. The generator blocks for
same-sign monomials satisfy $n+m\le |j|_\infty K$, so their dispersion brackets
have finite normal support and zero principal symbol. Their
contributions under the full propagator belong to the smoothing ideal.
The angular derivative of the generator Hessian $B_F$ in \eqref{eq:ordinary-match-V}
gives the bounds on the smoothing columns and mixed second normal
derivatives of the quadratic action output by integration along that flow.
See the formula for $2Q_{2,i}$ following \eqref{eq:frame-ideal}.
For the other three maps the normal linear part is the identity and any action term linear in the normal variables has
finite normal support. Thus Proposition~\ref{prop:global-scalar-pullback}
gives covariance of the bounded scalar's symbol.

For the dispersion bracket with $F^2$, put
$B^{\rm mix}_{nm}=(B_F)_{-n,m}$ for $n,m>0$, so that
$(V_{++})_{nm}=inB^{\rm mix}_{nm}$. Write $V_{++}=T_{b^F}+E$ as in
\eqref{eq:csinv-V}. For $d=n-m$ the calculation in the proof of
Proposition~\ref{prop:gen-dispersion} gives
\[
 i(n^2-m^2)B^{\rm mix}_{nm}-2d\,b^F_d
   =(2d-d^2/n)E_{nm}-d^2 b^F_d/n .
\]
Both terms on the right vanish outside $|d|\le |j|_\infty K$.
Within this band the smoothing estimate on $E$ bounds the remainder
by $C(n^{-1}+m^{-1})$, also for weighted label differences.
Here $C$ may depend on the cutoff and the current coefficient bounds.
This proves \eqref{eq:global-mixed} for the
dispersion bracket with symbol coefficients $2d\,b^F_d$, whose spatial
mean is zero. For the quantitative bound used later in the iteration,
see \eqref{eq:restart-dispersion-split}. The tangential action terms
differentiate $B_F$ in the angles and have zero principal symbol.
Covariance along the partial flow preserves the zero mean in the exact
dispersion integral, as in Lemma~\ref{lem:restart-dispersion-history}.
For $F^y,F^0,F^1$ the dispersion increment is at most affine in
the normals. Thus, writing $\Phi(\theta,y,0,\alpha)=(\Theta,Ly+a_0,b,\alpha)$,
we obtain the identity
\begin{align}
 a(\theta,y,\alpha)
  & =m_P(\Theta,Ly+a_0,b,\alpha)\notag\\
  & =m_P(\Theta,Ly+a_0,b,\alpha)
       -m_P(\Theta,Ly+a_0,0,\alpha).
 \label{eq:central-common-exact-difference}
\end{align}
The second equality uses \eqref{eq:central-full-section-invariant} at
$Ly+a_0$. Thus $b=0$ implies $a=0$, and only $F^1$ can require a
nontrivial projection in an inner step.
The correction $\mathcal Q a$ adds $-a\delta_{nm}$ to the mixed
Hessian, restoring \eqref{eq:central-full-section-invariant}.
Both central shears leave $v$ unchanged and their finite components
are independent of $v$. The mixed normal Hessian of the pullback is
therefore the original mixed normal Hessian at the shifted finite
variables. Thus \eqref{eq:central-full-section-invariant} persists.

\emph{Larger domains.}
On the wide strip the normal translation satisfies
$\|b\|_{\mathcal A_0}^\kappa\le C_p\|b\|_{h^p}^\kappa\le C_\delta rq$.
Momentum gives the same bound in the weighted Wiener norm on the inner
strip, as in \eqref{eq:frame-ordinary-coefficients}. Cauchy's estimate
on a smaller normal ball gives $\|a\|^\kappa\le C_\delta O\,rq/R$.
Differentiating the same identity and applying Cauchy's estimate in the
finite variables gives the normalized derivative bounds, including
$R_\alpha\|a_\alpha\|^\kappa$.
In \eqref{eq:central-common-exact-difference}, integrate the normal
derivative along the segment from $0$ to $b$. Taking a parameter
difference then gives one term with a factor $b$ and another with the
difference of the displacements. A Cauchy estimate on the common smaller
domain and the weighted norm of $b$ bound both terms.

To estimate $v_\alpha$, integrate the derivative of
$s\mapsto(H_\alpha-c)(\Theta,s a_0,s b,0)$ from $0$ to $1$.
The increment in the joint norm is at most
$C_\delta O\bigl(\sum_i\|(a_0)_i\|^\kappa/A_i+\|b\|^\kappa/R\bigr)$.
For parameter differences, a further Cauchy estimate on the common
smaller domain controls the change of evaluation point.
This proves the bound in \eqref{eq:central-jet-source}.

\emph{Working tube.}
Write $P=\mathcal JP+R_{\ge3}$. Since
$N_2-h_2$ has weighted degree at most two,
$R_{\ge3}=(I-\mathcal J)P=(I-\mathcal J)(H-N_2)$.
The mixed normal Hessian of the weighted low jet $\mathcal JP$ is
independent of $v$. Its symbol cancels between the two evaluations
in \eqref{eq:central-common-exact-difference}, leaving the difference
of the means of $R_{\ge3}$. By Lemma~\ref{lem:iter-central-calculus}
and Cauchy's estimate on a smaller working tube,
\[
 \|D_vX^v_{R_{\ge3}}\|_{h^p\to h^{p-1}}
                         \le C_\delta\epsilon.
\]
The normalized diagonal test used in
\eqref{eq:iter-principal-ordinary} applies at each interior point.
Passing to the limit as $n\to\infty$ bounds the spatial mean of the
symbol of $R_{\ge3}$ by $C_\delta\epsilon$. Cauchy's estimate for its
normal derivative costs a further factor $C_\delta/r$.
Applying \eqref{eq:central-common-exact-difference} with
$b=O(rq)$ proves the second bound in
\eqref{eq:central-common-feed-proved}.

Since the retained $g_n$ are frozen at $y=\alpha=0$ and $c$ is
phase independent,
\[
 H_\alpha=c+u+(R_{\ge3})_\alpha,
 \qquad (R_{\ge3})_\alpha|_0=0.
\]
Bounded weighted projection in the augmented norm gives
$\|(R_{\ge3})_\alpha\|^\kappa\le C\epsilon$.
The exact $\alpha$-independence of $\Phi$ therefore gives
\[
 v_\alpha=(R_{\ge3})_\alpha(\Theta,a_0,b,0),\qquad
 \|v_\alpha\|^\kappa
 \le C_\delta\epsilon
       (\|a_0\|^\kappa/r^2+\|b\|_{h^p}^\kappa/r)
 \le C_\delta\epsilon q.
\]

\emph{The central equations.}
At fixed $\alpha$ the ordinary map commutes with spatial translations,
so $a_*,Y_1,v_1$ have zero charge. Since $\omega_B-\omega_1$ is parallel
to $j$, both central equations use $k\cdot\omega_1$ on these modes,
also for parameter differences. The proof of Lemma~\ref{lem:iter-batch-primitives}
checks the separate bound $\Lip_{d_a}\omega_1\le W_*$ required here
by estimating the shift $j\av{a_*}$ before the $B_1$ test.
By \eqref{eq:central-common-feed-proved} and \eqref{eq:central-jet-ordinary}
we can now take $A_*=V=C_\delta\epsilon q$ in
\eqref{eq:central-new-mean} on the working tube. Equations
\eqref{eq:central-B-bound}--\eqref{eq:central-C-bound} then bound
$B_\theta,C_\theta$ by $C'_\nu\epsilon$.
\end{proof}

Under the intermediate bounds of \S\ref{subsubsec:ordered-inner-step},
$A_*,V\le C_\nu\epsilon_\nu q_\nu$. If $\zeta,\epsilon_Y,q_\nu\le
C_\nu\epsilon_\nu$, then \eqref{eq:central-recurrence} gives
$\zeta^+\le C'_\nu\epsilon_\nu^2$ on the reserved margins.
The constant $C'_\nu$ includes the factors from the two successive
scalar inverses in \eqref{eq:iter-geometric-inverse}.

For bounds on $H_\alpha-c$ and its normalized derivatives on the larger
domains, see Lemma~\ref{lem:restart-tame-jets} and
Subsection~\ref{subsec:restart-first-central}.

\begin{lemma}[Tangential frequency changes in the $F^0$, $F^1$ and $F^2$ batches]
\label{lem:restart-actual-frequency-feed}
At every operation retain the section mean
$\omega=\langle H_y|_0\rangle$ and write
$H_y|_0=\omega+Y_{\rm osc}$, $\langle Y_{\rm osc}\rangle=0$.
At the start of an $F^0$, $F^1$ or $F^2$ batch assume the hypotheses
of Lemma~\ref{lem:restart-common-feed} for
\eqref{eq:central-common-feed-proved}, with the current ordinary bound
on the larger domains at most a fixed multiple of $O_\nu$.
For each equation $e$ in the batch, let $H_{\nu,e}$
and $N_{\nu,e}$ be the Hamiltonian and retained form just before that
equation. Assume on its input tube that
$\mathcal E_{r_\nu}^{\kappa}(H_{\nu,e}-N_{\nu,e})+\epsilon_e
\le C_{\nu,e}\epsilon_\nu$. The finite induction in
\S\ref{subsubsec:ordered-inner-step} uses only preceding maps to prove
this bound. At each operation we use the bounds available so far on
the retained labels.
The frequency change at each operation and over the completed batch satisfies
\begin{equation}\label{eq:central-full-frequency-feed}
 \|\Delta\omega\|^\kappa
 \le C_\nu(\epsilon_\nu q_\nu+O_\nu r_\nu q_\nu),
\end{equation}
where $q_\nu$ bounds the generator sizes in the ordinary norm,
including the central shears in the batch.
The estimate includes the change parallel to $j$ due to the projection
$\mathcal P_M$ and the central shears. Both shears preserve the reduced
normal coefficients $g_n$ obtained after the projection.
\end{lemma}

\begin{proof}
For an $F^0$ or $F^1$ flow the exact map has
$\theta'=\theta$, $v'=v+b$, and
$y'=y+\ell v+a_0$. Since $\partial_y y'=I$ and the other
outputs are independent of $y$, the change in $H_y|_0$ is
\[
 R_{\ge3,y}(\theta,a_0,b,0)-R_{\ge3,y}(\theta,0,0,0).
\]
The retained low Hamiltonian is affine in $y$ with its normal
coefficients independent of $y$. Cauchy's estimate on the working
tube bounds this change by $C_\nu\epsilon_\nu q_\nu$.
A homogeneous $F^2$ flow has $v'=Uv$, $y'=y+Q_2[v,v]$ and fixes
the section. It therefore fixes $H_y|_0$ exactly.

The projection $\mathcal P_M$ changes $H_y|_0$ by $-ja_*$, since
$\mathcal Q a_y$ vanishes there. The mean changes by
$-j\langle a_*\rangle$. Equation~\eqref{eq:central-common-feed-proved}
bounds its norm by $C_\nu\epsilon_\nu q_\nu$ on the working tube
and by $C_\nu O_\nu r_\nu q_\nu/R$ after shrinking the larger domain.
The fixed factor $R^{-1}$ is included in $C_\nu$ in
\eqref{eq:central-full-frequency-feed}.
At the start of the batch, the oscillatory part of $H_y|_0$ is a component
of the ordinary low error. The $F^0,F^1$ changes estimated above are
$O(C_\nu\epsilon_\nu q_\nu)$, and $F^2$ fixes this coefficient.
Hence $\|Y_1\|^\kappa\le C_\nu\epsilon_\nu$ at the $B$ shear.
Using the mean identity following \eqref{eq:central-cB} together with
\eqref{eq:central-YB} and $\|B_\theta\|^\kappa\le q_\nu$ gives
\begin{equation}\label{eq:central-B-actual-mean}
 \omega_{\rm actual,B}
 =\omega_B+j\langle Y_1\cdot B_\theta\rangle,\qquad
 \|\omega_{\rm actual,B}-\omega_B\|^\kappa\le C_\nu\epsilon_\nu q_\nu .
\end{equation}
The $C$ map is the identity on the whole $\alpha=0$ domain and hence fixes
$H_y|_0$ exactly. Summing the finitely many displayed changes
proves \eqref{eq:central-full-frequency-feed}.

Both action shifts vanish at $y=\alpha=0$ and are independent of $v$.
The only possible change to the projected normal diagonal comes from
$\theta\mapsto\theta-jB$. Since $j\cdot\partial_\theta g_n=0$,
we have $g_n(\theta-jB)=g_n(\theta)$.
Averaging \eqref{eq:central-physical-cancellation} and using
\eqref{eq:central-u-new} gives the physical mean after the two shears,
\[
 \omega_{\rm actual,B}+jc^+
 =\omega_1+j\bigl(c+\av{v_1}\bigr)-j\av{Y_B\cdot C_\theta}.
\]
The last term is the $O(C_\nu\epsilon_\nu q_\nu)$ change from the physical mean
before the projection. The tangential estimate \eqref{eq:central-full-frequency-feed}
includes the parallel shift in \eqref{eq:central-B-actual-mean}, as required for $W_*$.
\end{proof}

\subsubsection{Order of the transformations and one-step estimates}
\label{subsubsec:ordered-inner-step}

\emph{Divisor tests.}
Before each of the \hyperlink{inner-equation-order}{nine equations}
listed above Lemma~\ref{lem:prepared-two-scale}, test the full signed
family at the current reduced means. On the retained set update the
diagonal primitives using the divisors without normal factors
(Lemma~\ref{lem:iter-batch-primitives}). After each ordinary map
apply $\mathcal P_M$ to restore \eqref{eq:central-full-section-invariant}.
Only $F^1$ can require a nontrivial projection, by
\eqref{eq:central-common-exact-difference}. The test before $B_1$ uses the projected diagonal
and the tangential mean $\omega_1-j\langle a_*\rangle$. For the
modes with $k\cdot j=0$ in \eqref{eq:central-B-equation},
$k\cdot(\omega_1-j\langle a_*\rangle)=k\cdot\omega_1$.
Before $C_1$ use the actual mean
\eqref{eq:central-B-actual-mean}. Allow one further test for the final
update of the primitives. Each $C$ shear fixes the slice $\alpha=0$,
so the retained set can be reused when the means and threshold agree.
Counting each test separately gives at most $J_{\rm sub}=10$ tests per
step, excluding the two entry tests of Lemma~\ref{lem:restart-primitive-entry}.
Each test covers all normal indices.

Retain the full normal diagonal. The cutoff $\Pi_K$ precedes the gauge
change, which can introduce harmonics above $K$ in the equations for
$F^1$ and $F^2$. The cotangent equation preserves the cutoff.
Write $h=e^{-K\sigma}$ for the tail factor. Proposition~\ref{prop:iter-positive-strip} counts the loss
$\sigma$ and any preceding conversion to the angular Wiener norm
separately.

\emph{Flow identities.}
Table~\ref{tab:split-step} lists the changes by operation. On the nested
working tubes between $r$ and $r/2$ keep the reference radius $r$.
For now let $\epsilon$ bound $\mathcal E_r^\kappa(H-N_2)$ and
$\epsilon_e$ on each input tube, with $q$ as in \eqref{eq:ordinary-match-q}.
We justify this common bound below.

For the cotangent step put $N=\omega\cdot y$ and
$L=Y_{\rm osc}(\theta)\cdot y$ after retaining the section mean. Choose
$F=f(\theta)\cdot y$ with $\{N,F\}=-\Pi_K L$. The exact Lie formula is
\[
 (N+L)\circ\Phi_F^1-N=(I-\Pi_K)L+
 \int_0^1\{L-(1-s)\Pi_K L,F\}\circ\Phi_F^s\,ds .
\]
The bracket of two action-linear
Hamiltonians uses one angular derivative and has coefficient
$O(C_\delta\epsilon q)$ on the smaller strip. The cotangent lift is
bounded there uniformly for $0\le s\le1$. After removing the new mean, the oscillatory
residual is $O_\delta(h\epsilon+\epsilon q)$. The normal coordinates
are fixed and their retained
coefficients are transported exactly to $g_n\circ\Theta$.

\begin{table}[htbp]
\centering\small
\caption{Normal-form changes and residuals by type of operation.
A $C$ shear follows each ordinary transformation, including $F^2$.
Only $F^1$ can require a nontrivial projection $\mathcal P_M$ and
a $B$ shear before its $C$ shear.}\label{tab:split-step}
\begin{tabular}{>{\raggedright\arraybackslash}p{0.15\linewidth}>{\raggedright\arraybackslash}p{0.44\linewidth}>{\raggedright\arraybackslash}p{0.31\linewidth}}
\toprule
Operation & Action on the normal form & Displacements and residual terms \\
\midrule
$F^y(\theta,y)$ & Use the exact cotangent angle map and retain
$g_n\circ\Theta$ in full. The term $c\alpha$ is unchanged.
& The tangential residual is $O_\delta(h\epsilon+\epsilon q)$.
Higher terms retain their weighted degree. \\
$F^0(\theta)$ & $\{N_2,F^0\}=-\Pi_K(S^0-\langle S^0\rangle)$
for the current scalar $S^0$. The second bracket vanishes.
& The action shift is $O(r^2q)$ and changes the perturbation
by $O_\delta(\epsilon q)$. \\
$F^1(\theta)[v]$ & $\{N_2,F^1\}$ is linear in $v$. The second Poisson
bracket is independent of $v$ and the third vanishes.
& The normal shift is $O(rq)$. Higher terms contribute
$O_\delta(\epsilon q)$ to the low jet. \\
$\mathcal P_M$ & Remove the spatial mean of the principal normal
Hessian symbol on the full section $v=0$. &
Only $F^1$ can produce a low correction $\mathcal Q a_*$.
Its augmented norm is $O_\delta(\epsilon q)$ by
\eqref{eq:central-common-feed-proved} and Cauchy's estimate in $\theta$. \\
$F_B$ & $\{N_2,F_B\}=-(\alpha-j\cdot y)\omega\cdot B_\theta$.
The normal term vanishes by $j\cdot\partial_\theta g_n=0$.
& The second Poisson bracket vanishes by zero charge.
The terms involving $\av{a_*}$ cancel in $\omega+cj$. \\
$F_C$ & $\{N_2,F_C\}=-\alpha\omega\cdot C_\theta$.
The second Poisson bracket vanishes.
& The central residual is $-\alpha\operatorname{osc}(Y_B\cdot C_\theta)$. \\
$F^2(\theta)[v,v]$ & Solve $\{N_2,F^2\}=-S_K$ for the truncated
quadratic source after retaining the full normal diagonal.
& The map is $\alpha$-independent and preserves weighted degree.
The low residual is $O_\delta(h\epsilon+\epsilon q)$. \\
\bottomrule
\end{tabular}
\end{table}

For $F^1$ or $F^2$ write $H=N_2+R$ and let $S_K$ be the current
truncated source. Since $\{N_2,F\}=-S_K$,
integration along the partial flow gives
\[
 H\circ\Phi^1-N_2-(R-S_K)
 =R\circ\Phi^1-R-\int_0^1(S_K\circ\Phi^s-S_K)\,ds .
\]
This identity holds first on regular data. By
Lemma~\ref{lem:prepared-one-loss-pullback} the differences on the
right extend to the smaller working tube and have augmented norm
$O_\delta(\epsilon q)$. For the dispersion alone,
$\{h_2,F\}=-S_K-\{N_2-h_2,F\}$.

\emph{Induction on the equations.}
Set $r=r_\nu$ and let $\epsilon_\nu$ bound the entrance error.
For the Hamiltonian $H_{\nu,e}$ and retained form $N_{\nu,e}$ just
before equation $e$, we prove on its input tube that
\[
 \mathcal E_{r_\nu}^\kappa(H_{\nu,e}-N_{\nu,e})+\epsilon_e
       \le C_{\nu,e}\epsilon_\nu .
\]
We use only the maps already constructed on the labels retained so
far. Thus $C_{\nu,e}$ includes inverse estimates only for equations
preceding $e$. Once the source is bounded, \eqref{eq:ordinary-match-q}
gives $q_e\le T_e^{\rm inv}C_{\nu,e}\epsilon_\nu$.

To prove the input bound, first extract the low jet using
Lemma~\ref{lem:iter-central-calculus}. To retain the diagonal, average
the normal quadratic part under $v_n\mapsto e^{in\tau}v_n$ for
signed $n$ at fixed $\theta$. These rotations are isometries on
both Sobolev spaces. Angular averaging gives the other retained
coefficients. Thus extraction is bounded in the augmented norm.

For $F^y$ retain $g_n\circ\Theta$
and use the cotangent formula above. For $F^1,F^2$ use the flow
identity, and for $F^0,F_B,F_C$ use the exact brackets in
Table~\ref{tab:split-step}. Under the stated margin assumptions,
Lemma~\ref{lem:prepared-one-loss-pullback} bounds the transformed
error relative to this reference form by $C_\delta$ times the sum
of the incoming error and the source norm. After each ordinary map,
apply \eqref{eq:iter-projection-bound} before extracting the new diagonal.
The projection fixes the bounded part of the
reference form since $g_n/n\to0$, also after composition with
$\Theta$. For $B_1$ use \eqref{eq:central-common-feed-proved}
from the preceding affine map to bound $a_*$. For each $C$ equation
use the current oscillatory central derivative. Cauchy's estimate
on the reserved strips gives the required angular derivatives.
This proves the input bound by finite induction, as used in the proof
of Theorem~\ref{thm:restart-nonlinear}.

\emph{Residual of weighted degree at most two.}
Each truncated equation leaves a tail of size $O_\delta(h\epsilon)$.
After the changes in Table~\ref{tab:split-step}, the pullback
difference contributes at most $C_\delta\epsilon q$ to previously
treated low coefficients. The low part $\mathcal Q a_*$ of the
correction in \eqref{eq:iter-mass-projection} has the same bound by
\eqref{eq:central-common-feed-proved} and Cauchy's estimate.
The input bound now allows us to apply Lemma~\ref{lem:restart-actual-frequency-feed}.
Its translation estimate, the cotangent estimate and \eqref{eq:central-YB}
give $\|Y_1\|^\kappa=O_\delta(\epsilon)$
throughout the step. Since $q$ bounds $\|C_\theta\|^\kappa$,
$Y_B\cdot C_\theta=Y_1\cdot C_\theta$ has size $O_\delta(\epsilon q)$.
Let $s_+$ be the output angular width. On the common tube
$D(s_+,r/2)$ the low residual has augmented norm
$O_\delta(h\epsilon+\epsilon q)$ with reference radius $r$.

The maps preserve the space of weighted polynomials of degree at
most two, and the bounded
dispersion increment has degree at most two. Since $\mathcal P_M$
commutes with $\mathcal J$, only the incoming high remainder can
contribute to the output high part. The pullback bound and
\eqref{eq:iter-projection-bound} give $O_\delta(\epsilon)$ for it
on the same tube.
Let $H^+$ be the Hamiltonian after the final $C_2$ shear. Form
$N_2^+$ as in \eqref{eq:iter-frozen-N} using the angular means of
$H^+_y|_0$ and $H^+_\alpha|_0$ and the full normal diagonal on
the section. Set $R^+=H^+-N_2^+$ modulo additive
parameter energies. Changing the reference radius from $r$ to $r/2$
on $D(s_+,r/2)$ costs at most four in the augmented norm. For
$0<\vartheta\le1/4$ the dilation from this tube to $D(s_+,\vartheta r)$ has
ratio $2\vartheta\le1/2$. By Lemma~\ref{lem:iter-central-calculus},
the high part gains a factor $C\vartheta$ and the low jet costs at most
$(2\vartheta)^{-2}$. For $\epsilon_{\rm actual}^+=\mathcal E_{\vartheta r}^\kappa(R^+)$
on the output strip this gives
\begin{equation}
 \epsilon_{\rm actual}^+\le
 C_\delta[\vartheta\epsilon+\vartheta^{-2}(\epsilon q+h\epsilon)],\qquad q\le T\epsilon.
 \label{eq:iter-raw-step}
\end{equation}
Here $T=\max_e T_e^{\rm inv}$ in \eqref{eq:ordinary-match-q}.
After the induction we can take $C_{\nu,e}\ge1$ and use
$\epsilon=(\max_e C_{\nu,e})\epsilon_\nu$. For the iteration set
\[
 q_\nu=\max\{\epsilon_\nu,\max_e q_e\}\le T_\nu\epsilon_\nu,
 \qquad T_\nu=\max\{1,\max_e T_e^{\rm inv}C_{\nu,e}\}.
\]
Within a step the maxima over $e$ range only over equations solved so far.
After the full step $q\le(\max_e C_{\nu,e})q_\nu$. Thus the low residual
is bounded by $C_\nu(\epsilon_\nu q_\nu+h_\nu\epsilon_\nu)$, with these
factors included in $C_\nu$ in Corollary~\ref{cor:iter-majorants}.

\emph{Why the higher-order remainder needs an auxiliary tube.}
For $\vartheta=\eta_\nu=\epsilon_\nu^\chi$ we have
$\vartheta\epsilon=(\max_e C_{\nu,e})\epsilon_{\nu+1}$, where
$\epsilon_{\nu+1}=\eta_\nu\epsilon_\nu$. The coefficient of
$\epsilon_{\nu+1}$ in the first term of \eqref{eq:iter-raw-step}
can therefore exceed one. To prove
$\epsilon_{\rm actual}^+\le\epsilon_{\nu+1}$, we estimate the
higher-order remainder and its $\alpha$-derivative on the auxiliary
Sobolev tube.

\emph{Comparison with other one-step estimates.}
Liu--Yuan \cite[\S4.2, (4.28) and (4.42)]{LY} obtain the same three
types of terms as in \eqref{eq:iter-raw-step}.
Bernier--Gr\'ebert--Robert \cite[Theorem~5.3 and Lemma~5.8]{BGR}
track an adapted jet and a remainder at a fixed radius.

\begin{proposition}[Uniform bound for the higher-order remainder on an auxiliary Sobolev tube]
\label{prop:iter-fixed-ordinary-buffer}
Apply the maps in the order given above
on an auxiliary Sobolev tube $D(s_\nu,\bar r_\nu)$ whose normal radius
decreases from $8r_0$ and stays at least $4r_0$. Its action and
central radii are $\bar r_\nu^2$ and $C_\alpha\bar r_\nu^2$.
Write $\bar r_{\nu+1}=(1-b_\nu)\bar r_\nu$ and allocate the summable
losses $b_\nu$ and the angular losses among the finitely many maps
and Cauchy estimates in each step. Use the fixed parameter weight
$\kappa$ on tubes common to the retained parameters.

At the start of step $\nu$, let $H_\nu$ denote the current Hamiltonian
and $N_\nu$ its retained form, including the mean energy.
Its weight-two part is given by \eqref{eq:iter-frozen-N}
with the current coefficients. Set $R_\nu=H_\nu-N_\nu$ for every
$\nu\ge0$. Here $H_0$ is the Hamiltonian after the projection
$\mathcal P_M$ of \eqref{eq:iter-mass-projection} and the two entry shears.
Then $H_0-h_2$ satisfies \eqref{eq:central-full-section-invariant}.
Assume
\begin{equation}
 \mathcal E_{\bar r_0}^\kappa(R_0)\le C_t r_0,
 \label{eq:iter-entry-high}
\end{equation}
with $C_t$ independent of the new amplitude.

Suppose the pullback estimate of Lemma~\ref{lem:prepared-one-loss-pullback} and the
projection estimate \eqref{eq:iter-projection-bound} hold in this
weighted norm on the nested tubes assigned to each operation.
Assume that $q_\nu$ bounds the weighted norms of the generating
vector fields on the working tube, that each map respects the
prescribed margins and that
$\sum_\nu C_\nu q_\nu<\infty$, where $C_\nu$ includes the corresponding
Cauchy factors. Set $R_\nu^{\rm hi}=(I-\mathcal J)R_\nu$.
Then on $D(s_\nu,r)$
\begin{equation}
 \mathcal E_r^\kappa(R_\nu^{\rm hi})\le C M_{\rm hi}r,
 \qquad 0<r\le r_0,
 \label{eq:iter-uniform-high-slope}
\end{equation}
with $M_{\rm hi}$ independent of $\nu$. For a fixed new site,
a common bound on $\sum_\nu C_\nu q_\nu$ gives the same $M_{\rm hi}$
for all amplitude scales satisfying these hypotheses and the
common entry bound \eqref{eq:iter-entry-high}.
\end{proposition}

\begin{proof}
In the BO construction, \eqref{eq:restart-repaired-entry} gives
\eqref{eq:iter-entry-high} after the entry shears, since $\bar r_0=8r_0$.
By Lemma~\ref{lem:prepared-two-scale}, each generating vector field
has norm at most $C_\delta q_\nu$ on the auxiliary tube. We use the
relative margins assigned to each map, with the central radius
equal to $C_\alpha$ times the action radius.

For each map the new angles depend only on $\theta$, the normal
variables are affine functions of $v$, and the new actions are sums
of terms linear in $(y,\alpha)$ and polynomials of degree at most two
in $v$, with coefficients depending on $\theta$. Thus pullback preserves
the space of polynomials of weighted degree at most two. On the form domain,
$h_2\circ\Phi-h_2$ also has degree at most two. Its bounded
extension from the homological identity therefore has no terms of higher degree.
Let $H_{\nu,e}$ and $N_{\nu,e}$ be the Hamiltonian and its retained normal
form just before map $e$ of step $\nu$. Write
$R_{\nu,e}^{\rm hi}=(I-\mathcal J)(H_{\nu,e}-N_{\nu,e})$.
At entry the bounded part $H_0-h_2$ is fixed by $\mathcal P_M$.
The projection after the first map of each batch restores
\eqref{eq:central-full-section-invariant}. Each central shear preserves
this identity, so applying $\mathcal P_M$ to the bounded part after
a shear has no effect. Since $N_{\nu,e}-h_2$ has weighted degree at
most two and $\mathcal P_M$ commutes with $\mathcal J$, we have
$\mathcal P_M R_{\nu,e}^{\rm hi}=R_{\nu,e}^{\rm hi}$.
Thus the following formulas apply to every map $\Phi_{\nu,e}$,
with the output of the last map serving as input to step $\nu+1$.
\begin{align}
 R_{\nu,e+1}^{\rm hi}
   &=(I-\mathcal J)\mathcal P_M(R_{\nu,e}^{\rm hi}\circ\Phi_{\nu,e}),
                                                        \label{eq:iter-high-update}\\
 R_{\nu,e+1}^{\rm hi}-R_{\nu,e}^{\rm hi}
   &=(I-\mathcal J)\mathcal P_M
             (R_{\nu,e}^{\rm hi}\circ\Phi_{\nu,e}-R_{\nu,e}^{\rm hi}).
                                                        \label{eq:iter-high-increment}
\end{align}
In \eqref{eq:iter-high-increment} the projection acts only on the pullback
difference. Thus the incoming higher-order remainder enters the next
estimate with coefficient one, also after differentiation in $\alpha$.

For the map generated by $F^1$, the increment before the projection $\mathcal P_M$ is
$(I-\mathcal J)(R^{\rm hi}\circ\Phi-R^{\rm hi})$.
The projection then adds
$(\mathcal P_M-I)(I-\mathcal J)(R^{\rm hi}\circ\Phi-R^{\rm hi})$,
because $\mathcal P_MR^{\rm hi}=R^{\rm hi}$. Both increments therefore
carry a factor $q_\nu$. This also controls the remainder before projection,
where we estimate its contribution to the quadratic terms.

Put $M_\nu^{\rm hi}=\mathcal E_{\bar r_\nu}^\kappa
(R_\nu^{\rm hi})/\bar r_\nu$. At fixed reference radius $\bar r_\nu$,
the pullback and projection bounds applied to \eqref{eq:iter-high-increment}
give a factor $1+D_{\nu,e}q_\nu$ for map $e$. Include
$\sum_e D_{\nu,e}$ in $C_\nu$. Renormalizing the field
at $\bar r_{\nu+1}$ costs at most $(\bar r_\nu/\bar r_{\nu+1})^2$
by Lemma~\ref{lem:prepared-one-loss-pullback}. Division by the new
radius gives one more factor, hence
\begin{equation}
 M_{\nu+1}^{\rm hi}\le
 \left(\frac{\bar r_\nu}{\bar r_{\nu+1}}\right)^3
 \prod_e(1+D_{\nu,e}q_\nu)\,M_\nu^{\rm hi}.
 \label{eq:iter-high-M}
\end{equation}
The radius factors telescope. For every finite $N$ this gives
\[
 M_N^{\rm hi}\le
 \left(\frac{\bar r_0}{\bar r_N}\right)^3
 \exp\!\left(\sum_{\nu<N}C_\nu q_\nu\right)M_0^{\rm hi}.
\]
The radius ratio is at most two. By fixed-radius Taylor projection in
Lemma~\ref{lem:iter-central-calculus},
\eqref{eq:iter-entry-high} gives $M_0^{\rm hi}\le C C_t/8$.
Applying \eqref{eq:iter-high-shrink} with $\vartheta=r/\bar r_N\le1/4$
now proves \eqref{eq:iter-uniform-high-slope}.
\end{proof}

\begin{corollary}[Decay of the perturbation and choice of radii]
\label{cor:iter-majorants}
Fix $0<\chi<1/3$, for example $\chi=1/8$, and a common bound
$M_{\rm hi}$ as in Proposition~\ref{prop:iter-fixed-ordinary-buffer}.
Choose $\epsilon_0$ with $\mathcal E_{r_0}^\kappa(R_0)\le\epsilon_0$ and
$0<\epsilon_0^\chi<1/4$. Require the following bound on $r_0/\epsilon_0$
with $C$ from \eqref{eq:iter-uniform-high-slope}, and define the
three sequences by
\begin{equation}
 \frac{r_0}{\epsilon_0}\le\frac1{16CM_{\rm hi}},\qquad
 \epsilon_{\nu+1}=\epsilon_\nu^{1+\chi},\quad
 \eta_\nu=\epsilon_\nu^\chi,\quad
 r_{\nu+1}=\eta_\nu r_\nu.
 \label{eq:iter-majorants}
\end{equation}
Perform the ordered step with $\mathcal E_{r_\nu}^\kappa(R_\nu)\le\epsilon_\nu$
and $q_\nu\le T_\nu\epsilon_\nu$. Use its bound
$C_\nu(\epsilon_\nu q_\nu+h_\nu\epsilon_\nu)$ for the low residual
on $D(s_{\nu+1},r_\nu/2)$ with reference radius $r_\nu$, and assume
\eqref{eq:iter-uniform-high-slope} on the output strip with the
reserved $M_{\rm hi}$. Include the constants from low-jet dilation
in $C_\nu$ and suppose that
\begin{equation}
 C_\nu T_\nu\epsilon_\nu^{1-3\chi}\le1/16,
 \qquad C_\nu h_\nu\epsilon_\nu^{-3\chi}\le1/16.
 \label{eq:iter-low-slack}
\end{equation}
Then $\mathcal E_{r_{\nu+1}}^\kappa(R_{\nu+1})
\le 3\epsilon_{\nu+1}/16$, and
\begin{equation}
 \frac{r_\nu}{\epsilon_\nu}=\frac{r_0}{\epsilon_0},\qquad
 \abs{\log\epsilon_\nu}=(1+\chi)^\nu\abs{\log\epsilon_0}.
 \label{eq:iter-exact-ratio}
\end{equation}
\end{corollary}

\begin{proof}
The recurrences in \eqref{eq:iter-majorants} give
\eqref{eq:iter-exact-ratio}. At radius $r_{\nu+1}$ the high
contribution is at most $CM_{\rm hi}r_{\nu+1}$. For the low residual,
changing the reference radius from $r_\nu$ to $r_\nu/2$ costs at most
four. The subsequent dilation has ratio $2\eta_\nu<1/2$, so the combined
factor is at most $4(2\eta_\nu)^{-2}=\eta_\nu^{-2}$.
Dividing all three contributions by $\epsilon_{\nu+1}$ gives
\[
 CM_{\rm hi}\frac{r_0}{\epsilon_0},\qquad
 C_\nu T_\nu\epsilon_\nu^{1-3\chi},\qquad
 C_\nu h_\nu\epsilon_\nu^{-3\chi}
\]
as upper bounds. Each is at most $1/16$ by
\eqref{eq:iter-majorants} and \eqref{eq:iter-low-slack}.
\end{proof}

\emph{Choice of the auxiliary radii.}
Take $b_\nu=2^{-\nu-3}$. Then
$\prod_{\nu\ge0}(1-b_\nu)\ge1-\sum_{\nu\ge0}b_\nu=3/4$, so
$\bar r_\nu\ge6r_0$. Divide each loss equally among the fixed number of
intermediate tubes. The Cauchy estimates then cost at most fixed powers
of $b_\nu^{-1}$. For every finite sequence of completed steps with
$\sum_{\mu<\nu}C_\mu q_\mu\le1$, the product of the factors in
\eqref{eq:iter-high-M} is at most $(4/3)^3 e$ since
$\bar r_0/\bar r_\nu\le4/3$. This bound and \eqref{eq:iter-entry-high}
fix $M_{\rm hi}$ uniformly over such sequences.
Choose $C'_t\ge\max\{1,16CM_{\rm hi}\}$ large enough to bound the entry error
per unit $r_0$, and set $\epsilon_0=C'_t r_0$. Under the substep bounds
and the strip and cutoff choices of Proposition~\ref{prop:iter-positive-strip},
the superexponential decay of $\epsilon_\nu$ absorbs the powers of
$b_\nu^{-1}$ and of the inverse angular losses. For sufficiently small
$r_0$ the maps then respect the margins on the working and auxiliary
Sobolev tubes, \eqref{eq:iter-low-slack} holds and
$\sum_{\mu<\nu} C_\mu q_\mu\le1$ for every finite sequence of completed
steps. Hence $\sum_\nu C_\nu q_\nu\le1$ for an infinite iteration.

\subsubsection{A positive lower bound for the angular strip width}
\label{sec:iter-positive-strip}

The angular losses must leave enough width for the fixed spatial
weights in \eqref{eq:fixed-spatial-ladder}. We choose the losses
assuming the bounds below at each substep.
Lemma~\ref{lem:restart-primitive-entry} gives initial frequency and
primitive bounds uniform in the amplitude scale. The induction
in Subsection~\ref{subsec:restart-coupled} and Section~\ref{sec:cs-majorants}
verifies the bounds over each finite sequence of steps.
Lemma~\ref{lem:cs-majorants} gives $O_\nu\le2O_0$, and
Lemma~\ref{lem:iter-batch-primitives} estimates the updated means
before each test and bounds the primitives by $B_*=B_0+1$
on the retained parameter set.

\begin{proposition}[Summable angular losses]
\label{prop:iter-positive-strip}
At each substep assume the ordinary background bounds of
Section~\ref{sec:nonlinear-frame} and
$\sup_n\|\beta_n\|_s^\kappa\le B_*$ in the weighted angular Wiener
norm on the current strip. Use the zero-mean, zero-charge primitives
of Lemma~\ref{lem:csinv-signed-family}.
Assume fixed bounds for $\omega$ and the means $\bar g_n$ of
$g_n=\Omega_n-n^2$, including their unweighted Lipschitz seminorms
in $d_a$, independent of the remaining normal index. Other analytic
coefficient bounds used by the inverse may grow by a fixed polynomial
in the reciprocal of the allocated angular loss. On a smaller strip,
$g_n-\bar g_n=\omega\cdot\partial_\theta\beta_n$ gives
\begin{equation}\label{eq:iter-primitive-coefficient-cost}
 \sup_n\|g_n\|_{s-\delta}^{\kappa}
 \le \sup_n\|\bar g_n\|^{\kappa}
       +C\delta^{-1}\|\omega\|^{\kappa}B_*.
\end{equation}
Let $L_0$ bound the number of elementary losses of angular width
per step, including every update of the primitives and every
required norm conversion. Subsection~\ref{subsec:restart-coupled} gives
an allocation with $L_0=160$. For the fixed spatial widths in
\eqref{eq:fixed-spatial-ladder}, take $a_{\mathrm{sp}}|j|_1+s_*<s_0$ and choose
\begin{equation}
 \delta_\nu=c s_0 2^{-\nu},\qquad
 s_{\nu+1}=s_\nu-L_0\delta_\nu,
 \qquad 0<2cL_0<\min\left\{\tfrac12,1-\frac{a_{\mathrm{sp}}|j|_1+s_*}{s_0}\right\}.
 \label{eq:iter-positive-width}
\end{equation}
Then $s_\nu\ge s_\infty=s_0(1-2cL_0)>s_0/2$, and the
limiting inner strip has width $s_\infty-a_{\mathrm{sp}}|j|_1>s_*$.
Fix $0<\gamma_*\le1$ and $c_\kappa>0$ before choosing the amplitude
scale. Before each of the nine equations impose the divisor
bounds at the current means with threshold $\gamma_\nu$ and weight $\kappa$, where
\begin{equation}
 \gamma_\nu=\gamma_*2^{-\nu-2},\qquad
 \kappa=c_\kappa\gamma_*.
 \label{eq:iter-geometric-gamma}
\end{equation}
Use $\gamma_{\nu+1}=\gamma_\nu/2$ for the final primitive update.
Under the hypotheses of Lemma~\ref{lem:cs-uniform-exclusion},
the bound with the old Fourier index $k_{\rm old}$ implies
\eqref{eq:csinv-signed-family} for $k=(k_{\rm old},\ell)$ by
Proposition~\ref{prop:csinv-arithmetic}.
There are at most $J_{\rm sub}=10$ divisor tests per step. Since
$\sum_{\nu\ge0}\gamma_\nu=\gamma_*/2$, the inner tests contribute at most
$C_1J_{\rm sub}\gamma_*/2$ to the quantity in square brackets
in \eqref{eq:cs-uniform-exclusion}.

Take $\epsilon_\nu=\epsilon_0^{(1+\chi)^\nu}$, $0<\chi<1/3$, as in
\eqref{eq:iter-majorants}. Allocate one elementary loss
$\sigma_\nu=\delta_\nu$ to the Fourier tail and set
$K_\nu=\lceil2\delta_\nu^{-1}|\log\epsilon_\nu|\rceil$.
Then $h_\nu=e^{-K_\nu\sigma_\nu}\le\epsilon_\nu^2$.
For a fixed exponent $N_{\rm inv}$ independent of $K_\nu$, $\nu$
and the amplitude scale, the cost $T_\nu^{\rm sc}$ of one scalar
inverse in the ordinary and strong estimates satisfies
\begin{equation}
 T_\nu^{\rm sc}\le C e^{CB_*}\delta_\nu^{-N_{\rm inv}}(1+K_\nu)^{N_{\rm inv}}
             (\gamma_\nu^{-1}+\kappa\gamma_\nu^{-2})
 \le C'\gamma_*^{-1}4^\nu
                    \delta_\nu^{-N_{\rm inv}}(1+K_\nu)^{N_{\rm inv}}.
 \label{eq:iter-geometric-inverse}
\end{equation}
For fixed stage data, thresholds, $B_*$ and frequency bounds, the constants
are uniform in $\nu$, the remaining normal indices and the amplitude
scale. For sufficiently small $\epsilon_0$ the resulting costs
satisfy \eqref{eq:iter-low-slack}.
\end{proposition}

\begin{proof}
Summing the losses in \eqref{eq:iter-positive-width} gives
$s_\infty=s_0(1-2cL_0)$. The transfer to spatially weighted
norms in Subsection~\ref{sec:prepared-ordinary-matching} uses the
fixed width $a_{\rm sp}|j|_1$, leaving an inner strip wider than~$s_*$.

Each enlarged-angle equation in Lemma~\ref{lem:csinv-signed-family} uses
at most two normal primitives, so the two gauge multiplications cost
$Ce^{CB_*}$. For a divisor $D_k$ in \eqref{eq:csinv-signed-family},
the difference between two parameter values contains the change in
$k\cdot\omega$ and at most two signed differences of normal means
$\bar g_n$. The terms $\pm n^2$ are parameter independent.
In both central equations $D_k=k\cdot\omega_1$ on the modes $j\cdot k=0$,
so no normal means occur. At threshold $\gamma_\nu$ we obtain
\[
 \kappa\Lip_{d_a}(D_k^{-1})
 \le \kappa\gamma_\nu^{-2}\langle k\rangle^{2\tau}
 \left(|k|_1\Lip_{d_a}\omega+2\sup_n\Lip_{d_a}\bar g_n\right).
\]
After estimating $g_n$ on the strip of width $s-\delta$ in
\eqref{eq:iter-primitive-coefficient-cost}, apply
Lemma~\ref{lem:csinv-scalar} with a further loss of angular width.
This loss absorbs the factor $\langle k\rangle^{2\tau+1}$ uniformly in $k$.
This gives \eqref{eq:iter-geometric-inverse}, since
$\gamma_\nu^{-1}+\kappa\gamma_\nu^{-2}
=\gamma_*^{-1}(4\cdot2^\nu+16c_\kappa4^\nu)$.
At the terminal threshold $\gamma_{\nu+1}$ the two terms increase
by factors of two and four, respectively.

For a source $f$ in the angular Wiener norm, summing over
$|k|_1>K_\nu$ gives
$\|(I-\Pi_{K_\nu})f\|_{s-\sigma_\nu}^\kappa
\le h_\nu\|f\|_s^\kappa$.
For a source bounded in the strip supremum norm, first use a
separate angular loss to pass to the Wiener norm, as in
Lemma~\ref{lem:prepared-two-scale}. Both losses are counted in $L_0$.
The full divisor bounds cover harmonics introduced by the gauge
after truncation (\S\ref{subsubsec:ordered-inner-step}).

A step has a fixed number of successive batches of scalar equations.
A quadratic batch may contain infinitely many pairs with the same
normal index difference. Its inverse bound is uniform over those
pairs, and the row and column estimates
\eqref{eq:ordinary-match-source}--\eqref{eq:ordinary-match-V}
give a polynomial cost in $1+K_\nu$ at fixed $j$. Thus only the
costs of successive operations multiply. Put $L=|\log\epsilon_0|$.
By \eqref{eq:iter-exact-ratio},
$K_\nu\le1+2L[2(1+\chi)]^\nu/(cs_0)$, so all these products are
bounded by $C(1+L)^{P'}e^{c'\nu}$. For any fixed $u>0$,
$(1+\chi)^\nu\ge1+\chi\nu$ gives
\[
 (1+L)^{P'}e^{c'\nu}\epsilon_\nu^u
 \le (1+L)^{P'}e^{-uL}\exp\bigl((c'-u\chi L)\nu\bigr).
\]
For large $L$ the right-hand side is summable and tends to zero
uniformly in $\nu$, even after division by a margin proportional
to $2^{-\nu}$. Taking $u=1$ and using $q_\nu\le T_\nu\epsilon_\nu$
fits the maps within the angular margins and those of the auxiliary tube. Taking
$u=1-3\chi$ and $u=2-3\chi$ gives the two bounds in
\eqref{eq:iter-low-slack}.
\end{proof}

\section{Estimates on larger domains and the central derivative}
\label{sec:nonlinear-frame}
\label{sec:ph-central-restart}

Section~\ref{sec:ordinary-correction} controls the perturbation on the
tube $D(s_\nu,r_\nu)$, where $r_\nu\to0$. To add a further site
after $t$, we need bounds for the accumulated chart and the bounded
part $P=H-h_2$ of the Hamiltonian on domains whose normal radii
stay positive. On the wide strip we estimate the chart columns and
mixed Hessian entries on a ball in $\mathcal A_0$. On the inner
strip we estimate the reflected signed Hessian remainder on a ball
in $\mathcal W_b$, with the widths in \eqref{eq:fixed-spatial-ladder}.
On the larger Sobolev domain we bound the normal field from $h^p$
to $h^{p-1}$.

We first estimate individual transformations and the quadratic terms
produced by translating the higher-order remainder.
Subsections~\ref{subsec:entry-central-polar} and~\ref{subsec:entry-primitives-cuts}
establish the initial bounds at $t$, and
Subsection~\ref{subsec:restart-first-central} tracks the central
derivative through a step. Theorem~\ref{thm:restart-nonlinear} combines
these estimates for one step. Section~\ref{sec:cs-majorants} sums
them at each fixed stage.

Fix the entrance normal radius $R>0$ before choosing the
amplitude scale $a$. At the new site $t$, the canonical action
deviation has radius $A=c_{\rm pol}a^2/t$
(Corollary~\ref{cor:prep-opening-scales}). Choose the central radius
$R_\alpha\asymp A$ and restrict the old action deviations to common
centered disks with $A_i\asymp A$ for all retained labels. The
comparison constants are independent of $a$. As the domains shrink
by summable relative margins, the norms retain the entrance scales
$R,A_i,R_\alpha$, and the old chart retains its target scales.
Proposition~\ref{prop:iter-fixed-ordinary-buffer} controls the
higher-order remainder separately on the auxiliary Sobolev tube
of radius $4r_0\le\bar r_\nu\le8r_0$.

Write $v=w$ for the remaining normal variables, with signed indices
in $\pm\mathcal N$, where $\mathcal N=\mathcal N_t$.
The ordinary bound $O_\nu\ge1$ controls the maps, scalars, principal
symbols, normal covectors in $\mathcal W_\beta$ on the inner strip,
and the normal field of $P$ at step $\nu$. Fix a nonnegative integer $m$.
Use the normalized directions $\partial_{\theta_j}$, $A_i\partial_{y_i}$
and $R_\alpha\partial_\alpha$ in the finite variables, with the
prescribed strip margins for angular derivatives.
The scalar $P$ has weight $R^{-2}$. For normal input in $h^p$ on the
larger Sobolev domain $\mathcal D_R$, the field bounds include
\begin{equation}\label{eq:frame-broad-normal-field}
 \frac{R_\alpha^l\prod_i A_i^{k_i}}{R}
 \sup_{\mathcal D_R}
 \bigl\|X^w_{\partial_y^k\partial_\alpha^l P}\bigr\|_{h^{p-1}},
\end{equation}
for $|k|_1+l\le m+1$, including $(k,l)=(0,0)$.
At each step, let $c$ be the angular mean of $H_\alpha$ at $y=w=\alpha=0$.
For $Z=H_\alpha-c$ the scalar and normal-field weights are $1$ and $R$,
respectively, by \eqref{eq:cs-first-central-scope}. The ordinary norm
of $Z$ includes the first derivatives $A_i Z_{y_i}$ and
$R_\alpha Z_\alpha$ even for $m=0$. We take normalized finite-variable
derivatives through order $m$ for $Z$ and $m+1$ for $P$, since
\eqref{eq:restart-full-central} involves $P_y$. Use
\eqref{eq:restart-parameter-norm} for all pairs of retained labels,
keeping the metric, weight and identification of parameters fixed
under restriction.

The strong bound $M_\nu$ controls the mixed Hessian remainders of
order $n^{-1}+\ell^{-1}$ for the pair $(-n,\ell)$ on the wide strip
and the matrix ideal norms of the reflected signed remainders on
the inner strip. It also controls the column remainders and second
normal derivatives of the accumulated chart. At every step choose
$M_\nu\ge O_0$.

Write $\mathcal O_m$ and $\mathcal M_m$ for the ordinary and strong
bounds including all normalized finite-variable derivatives of total
order at most $m$. These derivatives also act on the columns, profiles
and second normal derivatives of the chart.

In the quadratic Taylor coefficient at $y=w=\alpha=0$, the normal
form retains the full angle-dependent coefficient of each action term
$w_{-n}w_n$. Remove these terms and subtract the principal part.
Before Fourier truncation, $S_\nu$ bounds both the mixed entries
of the off-diagonal remainder divided by $n^{-1}+\ell^{-1}$ on the wide strip
and the $\mathcal I_{\rho_{\rm sp}}$ norm of the reflected signed
remainder on the inner strip, as in
Subsection~\ref{sec:prepared-ordinary-matching}. Same-sign terms
such as $w_n^2$ remain in the signed source.
The example \eqref{eq:cs-strong-necessity} shows why scalar and Cartesian
derivative bounds alone cannot control $M_0$, even when $S_0=0$.

The ordinary estimate \eqref{eq:restart-coupled-O} closes independently
of the strong bounds. In both this estimate and \eqref{eq:iter-high-M},
the coordinate changes enter only through their ordinary bounds.
Translations can increase the off-diagonal remainder during a step.
After the quadratic batch, however, the contribution of $S_\nu$ to
$S_{\nu+1}$ in \eqref{eq:closure-S} carries a factor $\epsilon_\nu$.
This allows us to sum the terms $C_\nu O_\nu S_\nu$ in the strong
estimate \eqref{eq:closure-M} under the hypotheses of
Lemma~\ref{lem:cs-majorants}.

For the BO equation, fix the incoming stage, site $t$, preparation
bounds and divisor thresholds, and take $a=r_0^{3/7}$ as in
Corollary~\ref{cor:prep-opening-scales}. The proof of
Theorem~\ref{thm:cs-enlargement} bounds $O_0,M_0,S_0$ uniformly over
sufficiently small $a$ and eligible indices $N$ of the previous
iteration satisfying $\delta_{\rm old}\le c_t r_0^3$. The bound on
$S_0$ need not be small. Corollary~\ref{cor:cs-majorant-scales} bounds $O_\nu$ and
$M_\nu$ uniformly in the number of steps completed in the current
iteration. The ordinary bound is uniform in $r_0$, and the strong
bound may grow as a fixed power of $1+|\log r_0|$.

\subsection{Normalized coordinate changes}

We estimate a correction on the normal ball of radius $r$ and its
effect on the accumulated chart on the ball of radius $R$.
Use the normalized variables $\widehat y_i=y_i/A_i$, $W=v/R$ and
$\zeta=\alpha/R_\alpha$.

The ordinary generators occur in the order $F^y,F^0,F^1,F^2$
of \S\ref{subsubsec:ordered-inner-step}.
Table~\ref{tab:split-step} gives the effect of each map. The ordinary
flows fix $\alpha$ and are independent of it. Each partial flow of
an ordinary generator and each ordered composition of these ordinary
flows within one step has the triangular form
\begin{equation}
 \theta'=\Theta(\theta),\quad
 v'=U(\theta)v+c(\theta),\quad
 y'=L(\theta)y+\ell(\theta)v+Q_2(\theta)[v,v]+c_0(\theta).
 \label{eq:frame-triangular}
\end{equation}
The central shears have $\alpha$-dependent action shifts and will
be treated separately. Here and in \eqref{eq:restart-affine-exact-map},
$c(\theta)$ denotes the normal translation and $c_0(\theta)$
the action shift at $y=v=\alpha=0$. In $Z=H_\alpha-c$, the scalar $c$
denotes the angular mean defined above. Write $Q_{2,i}$ for the
symmetric bilinear coefficient of the $i$th action output. In the
normalized variables its contribution is $(R^2/A_i)Q_{2,i}[W,W]$.

Assume $r\le R$ and $r^2\le A$. Let $q$ bound the individual
generators as in \eqref{eq:ordinary-match-q}, under the margin and
smallness hypotheses of Lemma~\ref{lem:prepared-two-scale}.
The following estimates apply to the partial flows and their
compositions within one ordered step. The constants may depend on its
fixed number of maps, the site vector, the spatial widths, the action
radius ratios, and the allocated losses. All coefficient norms include
the weighted parameter differences in \eqref{eq:restart-parameter-norm}.

For the action-linear flow $L=(D_\theta\Theta)^{-\mathsf T}$ by the
cotangent lift formula. The other three ordinary flows fix the angles
and have $L=I$. The flow and derivative bounds in
Lemma~\ref{lem:prepared-two-scale}, together with $A_i\asymp A$,
therefore give, with $D_A=\operatorname{diag}(A_i)$,
\[
 \|\Theta-\Id\|+\|D_A^{-1}(L-I)D_A\|\le C_\delta q .
\]
For the remaining coefficients we have
\begin{align}
 \norm{U-I}_{\rho_0}^{\sharp}&\le C_\delta q,&
 \norm c_{\mathcal W_b}&\le C_\delta rq,\notag\\
 \sup_n |n|\abs{\ell_n}&\le C_\delta rq,&
 \sup_{n,m}\max(|n|,|m|)\abs{(Q_2)_{nm}}&\le C_\delta q,
 \quad \abs{c_0}\le C_\delta r^2q.
 \label{eq:frame-ordinary-coefficients}
\end{align}
The bounds on $\ell_n$, $(Q_2)_{nm}$ and $c_0$ are uniform in the
action component. Here $\rho_0$ and $b$ are the spatial weights on
the inner angular strip of width $s_c=s-a_{\mathrm{sp}}|j|_1$ in
\eqref{eq:fixed-spatial-ladder}. The unweighted entry bounds hold on
the wide strip $s$, after the allocated flow losses. Writing
$\ell_i=(\ell_{i,n})_n$ for the row of action component $i$, we also have
\[
 \|\ell_i\|_{\mathcal W_b,s_c}\le C_\delta rq,\qquad
 \|Q_{2,i}\|_{\mathcal I_0,s}
       +\|Q_{2,i}\|_{\mathcal I_{\rho_0},s_c}\le C_\delta q .
\]
In both ideal norms we reflect the first signed index of $Q_{2,i}$.

In these coordinates $D_W^2\widehat y_i'=2R^2Q_{2,i}/A_i$ at fixed $\alpha$ on both
strips. On the larger domains the contributions of $Q_2[v,v]$, $\ell v$
and $c_0$ to the normalized action displacement are
$O_\delta(qR^2/A)$, $O_\delta(qrR/A)$, and
$O_\delta(qr^2/A)$, respectively. The affine normal shift costs
$O_\delta(rq/R)$ and induces an additional constant action shift of
size $O_\delta(r^2q^2/A)$. A common bound for the normalized generator
fields and their partial-flow displacements is therefore
\begin{equation}
 Q_{\rm eff}=C_\delta q\left(1+\frac{R^2}{A}\right).
 \label{eq:frame-effective-size}
\end{equation}
This bound must fit the margins of the larger domains. For either
central shear, use $Q_{\rm eff}=C_{j,\delta}q$ by
\eqref{eq:central-domain-cost} when $R_\alpha\asymp A_i\asymp A$
and $q$ bounds the shear generator. Lemma~\ref{lem:restart-tame-jets}
estimates the additional term that arises when differentiating the
pullback with respect to $\alpha$.

For $a=r_0^{3/7}$ we have $A\asymp_t r_0^{6/7}$, so
\eqref{eq:frame-effective-size} gives, if $q=O_t(r_0)$,
\begin{equation}
 Q_{\rm eff}=O_{t,R}(r_0^{1/7}).
 \label{eq:frame-opening-smallness}
\end{equation}

\emph{Proof of the coefficient bounds.}
Evaluating the normal component of \eqref{eq:frame-triangular} at
$v=0$ and differentiating it in $v$, we obtain from
Lemma~\ref{lem:prepared-two-scale}, for $\sigma=p,p-1$,
\[
 \|c\|_{s;h^\sigma}^{\kappa}\le C_\delta rq,\qquad
 \|U^{\pm1}-I\|_{s;h^\sigma\to h^\sigma}^{\kappa}\le C_\delta q .
\]
The inverse bound follows by smallness. These estimates persist
on the larger domains since $U$ and $c$ are independent of $v$.
Equivariance gives $n=j\cdot k$ whenever the angular Fourier
coefficient $\widehat c_n(k)$ of a signed normal output is nonzero.
Each $k$ therefore determines at most one $n$. Fourier coefficient
extraction on the wide strip, at each parameter and for each weighted
difference, gives
\[
 \sum_{n,k}e^{b|n|+s_c|k|_1}
       \|\widehat c_n(k)\|^{\kappa}
 \le C_\delta rq\sum_k
      e^{-(a_{\mathrm{sp}}|j|_1-b|j|_\infty)|k|_1}
 \le C_{j,b,a_{\mathrm{sp}},\delta}rq .
\]
The margin is positive since $b<a_{\mathrm{sp}}$.

For the single affine flow generated by $F^1=\sum_n f_n(\theta)v_n$,
Hamilton's equations give $c_{-n}=-in f_n$ and
$\ell_{i,n}=-\partial_{\theta_i}f_n$ at time one. The resulting
constant action shift $\tfrac12\ell c$ follows by integrating along
$v+\tau c$, as in \eqref{eq:restart-affine-exact-map} with $f_0=C_0=0$.
The identity $|n|\,|\ell_{i,n}|=|\partial_{\theta_i}c_{-n}|$
gives the wide-strip bound in \eqref{eq:frame-ordinary-coefficients}
by Cauchy's estimate in the angles. The same bound holds for
partial flows since both coefficients scale with the flow time.

For an ordered composition extract the coefficient along $e_n$ on
a strip of width $s+\sigma$, $\sigma>0$. The action displacement
$O_\delta(r^2q)$ on the working ball and $\|e_n\|_{h^p}=|n|^p$
give $|\ell_{i,n}|\le C_\delta rq\,|n|^p$. Equivariance gives
$j\cdot k=-n$ on the Fourier support of $\ell_{i,n}$. On the strip
of width $s$ the sum
$\sum_k(1+|k|_1)^{p+1}e^{-\sigma|k|_1}$ absorbs the extra factor
$|n|^{p+1}$. This proves the wide-strip estimate for the composition,
including parameter differences. The same spatial margin as for $c$
then gives $\|\ell_i\|_{\mathcal W_b,s_c}\le C_\delta rq$.

For the quadratic coefficient we use the two-sided ideal estimate
\begin{equation}\label{eq:frame-ideal}
 \|U K V\|_{\mathcal I_\rho}
 \le \|U\|_\rho^\sharp\,\|K\|_{\mathcal I_\rho}\,\|V\|_\rho^\sharp .
\end{equation}
Indeed, $DUKV=(DUD^{-1})(DK)V$ and $UKVD=U(KD)(D^{-1}VD)$, so the
weighted Schur algebra inequality controls both terms of the ideal norm.

For a pure quadratic generator $F^2=\tfrac12 B_F[v,v]$, the angle is
fixed and $v_\tau=U_\tau v$. At time $u$, $|u|\le1$, integration
of $\dot y_i=-\partial_{\theta_i}F^2$ gives
\[
 2Q_{2,i}(u)=-\int_0^u U_\tau^{\mathsf T}
                (\partial_{\theta_i}B_F)U_\tau\,d\tau .
\]
Equation~\eqref{eq:ordinary-match-V} bounds $DB_F$ and $B_FD$
in the unweighted Schur norm on the wide strip. Cauchy's estimate
applied to both products bounds $D\partial_{\theta_i}B_F$ and
$(\partial_{\theta_i}B_F)D$ on a narrower strip. Momentum gives
the corresponding bounds at weight $\rho_0$ on the inner strip $s_c$.
The Schur algebra argument after \eqref{eq:fixed-spatial-ladder}
gives the partial propagator bound
$\|U_\tau-I\|_\rho^\sharp\le C_\delta q$ at the respective weights
$\rho=0,\rho_0$. Thus $\|U_\tau\|_\rho^\sharp\le1+C_\delta q$.
With $\mathsf J e_n=e_{-n}$,
the left multiplier after reflection is $\mathsf J U_\tau^{\mathsf T}\mathsf J$,
whose $\|\cdot\|_\rho^\sharp$ norm equals that of $U_\tau$. Thus the ideal inequality
\eqref{eq:frame-ideal} bounds the integral. The other three ordinary
maps and both central shears have $Q_{2,i}=0$ at fixed $\alpha$.

For an outer map $\Phi$ and an inner map $\Psi$, write $Q_i=Q_{2,i}$.
Comparing quadratic coefficients in \eqref{eq:frame-triangular} gives
\[
 Q_i^{\Phi\circ\Psi}
  =\sum_h(L^\Phi_{ih}\circ\Theta^\Psi)Q_h^\Psi
   +(U^\Psi)^{\mathsf T}(Q_i^\Phi\circ\Theta^\Psi)U^\Psi .
\]
To estimate the angle substitution, take a scalar entry $f$ of the
outer coefficient and write $\Theta_\lambda$ for the inner angle
map at label $\lambda$. For retained labels $\lambda,\mu$, set
$\Delta\Theta=\Theta_\lambda-\Theta_\mu$. Then
\[
 \begin{aligned}
 f_\lambda\circ\Theta_\lambda-f_\mu\circ\Theta_\mu
  &=(f_\lambda-f_\mu)\circ\Theta_\lambda\\
  &\quad+\int_0^1 D_\theta f_\mu
       (\Theta_\mu+u\Delta\Theta)\,\Delta\Theta\,du .
 \end{aligned}
\]
The segment of lifted angles stays inside the input strip with a
fixed Cauchy margin, so the derivative is bounded by
$C_\delta\|f_\mu\|_s$. The weighted difference quotient of $\Delta\Theta$
is $O_\delta(q)$. Passing to the angular Wiener norm on a narrower
strip of width $s'<s$ gives
$\|f\circ\Theta\|_{s'}^\kappa\le C_\delta\|f\|_s^\kappa$,
uniformly in the entry. Apply this estimate on the wide
strip and the inner strip before taking the weighted row and column sums.
After reflection, \eqref{eq:frame-ideal} bounds the product with the
two normal matrices. This proves the asserted ideal estimates through
one ordered step.

\emph{Displacement at the first step.}
The $B$ shear at entry has normalized displacement $O_t(a)$ by
Proposition~\ref{prop:restart-ordinary-entry}. For the first inner
step after the entry shears we must also allow for the cutoff.
Equations~\eqref{eq:closure-envelope} and \eqref{eq:closure-q} with
$\epsilon_0=C'_t r_0$ give $q_0\le C''_t(1+|\log r_0|)^{P_{\log}} r_0$.
Thus the bound corresponding to \eqref{eq:frame-opening-smallness} is
$Q_{{\rm eff},0}=O_{t,R}(r_0^{1/7}(1+|\log r_0|)^{P_{\log}})\to0$
at the scales of Corollary~\ref{cor:cs-majorant-scales}.

\subsection{Column estimates for the accumulated chart}

We estimate the columns of the accumulated chart $\chi$ on the
$\mathcal A_0$ normal ball, where $\|e_n\|_{\mathcal A_0}=1$ for
every signed normal index $n$. On the weighted ball,
$\|e_n\|_{\mathcal W_b}=e^{b|n|}$. The input derivatives are $A_i\partial_{y_i}$ at all
tangential sites and $R_\alpha\partial_\alpha$ in the central
variable. Each output keeps the fixed scale of the original target chart. Write $\|\cdot\|_{\rm tar}$
for the maximum of the finite-output norm at those scales and the
target normal Wiener norm. The inner correction $\Phi$ takes a smaller
product into the preceding larger one, with the same entrance scales
on both.

For example, the fixed Cartesian preparation may contribute a term
quadratic in the normal variables to an old target action.
Measuring the output in its original chart keeps its initial bound
independent of $A$. On the input side the selected polar components
$v_{\pm t}=\sqrt{\rho+t y_t}\,e^{\pm i\phi}$ in \eqref{eq:prep-polar}
satisfy $A_t\partial_{y_t}v_{\pm t}=O_t(a)$ since $A_t\asymp_t a^2/t$
on the action disk $|t y_t|\le a^2/2$. In the chain rule
$A_i\partial_{y_i}\chi$ acts on the $i$th inner action variation
divided by $A_i$, as accounted for in $Q_{\rm eff}$.

The columns below use the unscaled normal input $v$, so
$D_v=R^{-1}D_W$. For $n\in\mathcal N$ positive, take matching signs
in $e_{\pm n}$ and $G_\chi^{\pm1}$, with the reciprocal profile for
the negative sign. Suppose that
\begin{equation}
 \begin{gathered}
 D_v\chi\,e_{\pm n}=(0,P_{\rm nor}(G_\chi^{\pm1}e_{\pm n}))+R_{\pm n},\\
 \sup_n n\norm{R_{\pm n}}_{\rm tar}\le M_\chi,
 \qquad \norm{D_vG_\chi[e_{\pm n}]}_{\mathcal A_0}\le M_\chi/n.
 \end{gathered}
 \label{eq:frame-coordinate-class}
\end{equation}
Here $P_{\rm nor}$ projects onto all target normal modes of both signs,
and the zero denotes the finite part of the leading column. The ordinary bound $O$
controls the $\mathcal A_1$ norms of $G_\chi^{\pm1}$ and the ordinary
derivatives of the chart and its profiles on the larger product,
with normalized finite input directions.
For the second normal derivatives in the directions $e_i,e_k$,
include in the strong bound the supremum over all signed indices
\[
 \sup_{i,k\in\pm\mathcal N}
 \frac{\|D_v^2\chi[e_i,e_k]\|_{\rm tar}}{|i|^{-1}+|k|^{-1}} .
\]
Take $M_\chi$ to bound the maximum of this quantity and the two
weighted bounds in \eqref{eq:frame-coordinate-class}, including
their prescribed angular, normalized action and central derivatives
in the parameter norm \eqref{eq:restart-parameter-norm}.

To estimate the second normal derivatives at entry, let $M_{\rm col}$
bound the two quantities in \eqref{eq:frame-coordinate-class} on
the larger product. With $\sigma=\operatorname{sgn}i$, differentiation gives
\[
 D_v^2\chi[e_i,e_k]
 =\bigl(0,P_{\rm nor}((D_vG_\chi^\sigma[e_k])e_i)\bigr)
   +D_vR_i[e_k].
\]
Since $D(G_\chi^{-1})=-G_\chi^{-2}DG_\chi$, the first term is
bounded by $C_O M_{\rm col}/|k|$. If we reduce the unscaled normal radius at
entry by a fixed $h>0$, Cauchy's estimate gives the bound
$M_{\rm col}/(h|i|)$ for the second term. Enlarge $M_\chi$ once to include these constants
and the prescribed derivatives on the smaller domains. This fixed
radius loss occurs only at entry. Thereafter
\eqref{eq:frame-paired-all-indices} propagates the second normal
derivative bound directly.

The map $\chi$ takes values in the scaled Birkhoff coordinates.
Proposition~\ref{prop:history-frame-composition} combines these column
estimates for $\chi$ with those for the inverse Birkhoff map $\Psi$
in Theorem~\ref{thm:actual-initialization} to estimate the columns
of $\Xi=\Psi\circ\chi$.

Write $T_g$ for the signed block-diagonal compression of the reciprocal
profiles $g,g^{-1}$ of $U$. As in \S\ref{subsec:tame-inner-pullback},
$T_g e_i=P_i(g^{\operatorname{sgn}i}e_i)$. The intermediate
projection $P_i$ keeps only the remaining normal modes of the sign
of $i$, whereas $P_{\rm nor}$ in \eqref{eq:frame-coordinate-class}
keeps target normal modes of both signs.
Subsection~\ref{sec:prepared-ordinary-matching}
and Proposition~\ref{prop:csinv-closure} give the following bounds after
the allocated losses. On the wide strip,
$\|U-I\|_{0,s}^{\sharp}+\|g-1\|_{\mathcal A_1,s}
+\|g^{-1}-1\|_{\mathcal A_1,s}\le C_\delta q$.
In the following estimates $E$ bounds the two norms of $U-T_g$,
while the last bound depends only on $q$.
\begin{equation}
 \begin{gathered}
 \sup_{n\in\pm\mathcal N}|n|\,\|(U-T_g)e_n\|_{\mathcal A_0,s}\le E,\\
 \|U-T_g\|_{\mathcal I_{\rho_{\rm sp}},s_c}\le E,
 \qquad \|U-I\|_{\rho_0,s_c}^{\sharp}\le C_\delta q.
 \end{gathered}
 \label{eq:frame-map-symbol}
\end{equation}
The first bound follows from the signed $\mathcal I_0$ estimate on the
wide strip. Both remainder bounds include the blocks with row and
column indices of opposite signs. All three estimates use the
parameter norm \eqref{eq:restart-parameter-norm} and allow the
prescribed angular derivatives on smaller strips.
For $F^y,F^0,F^1$ and both central shears we have $U=I$, $g=1$ and
may take $E=0$. For $F^2$, $E$ may depend on the strong bound for
the quadratic source.

The same hypotheses give exponential bounds for the principal profiles.
Let $\|\cdot\|_*$ denote the parameter-weighted angular Wiener norm
on $s_c$. At a fixed stage only finitely many positive sites are
excluded. Thus for each fixed shift $d$, both $m$ and $m+d$ are
positive normal indices for all sufficiently large $m$. The ideal
bound in \eqref{eq:frame-map-symbol} controls the weighted Schur
norm of $(U-T_g)D$ for $D=\operatorname{diag}(|i|)$. Hence
\[
 \|U_{m+d,m}-\widehat g(d)\|_*\le m^{-1}e^{-\rho_{\rm sp}|d|}E .
\]
Thus each entry converges in $\|\cdot\|_*$ for fixed $d$.
Extend the summand by zero when $m+d$ is omitted. Fatou's lemma
applied to the $\rho_0$-weighted column sums of $U-I$ yields
\[
 \sum_{d\in\mathbb Z}e^{\rho_0|d|}
       \|\widehat g(d)-\delta_{d0}\|_*
 \le\liminf_{m\to\infty}
       \sum_{\substack{d\in\mathbb Z\\m+d\text{ normal}}}
       e^{\rho_0|d|}\|U_{m+d,m}-\delta_{d0}\|_*
 \le C_\delta q.
\]
The negative block gives the same estimate for $g^{-1}-1$. Thus
$g-1$ and $g^{-1}-1$ have exponential norms $O_\delta(q)$ at $\rho_0$,
independently of $E$, and finite first weighted Fourier moments at
every smaller spatial weight.

In Propositions~\ref{prop:frame-coordinate} and~\ref{prop:frame-scalar}
we first compute the derivatives of the two pullbacks at a fixed
parameter and estimate the resulting products.
Lemma~\ref{lem:restart-tame-jets} completes both proofs by estimating
the change of evaluation point in the inner Wiener norm and treating
the prescribed finite derivatives and parameter differences.

\begin{proposition}[Tame coordinate composition]
\label{prop:frame-coordinate}
Assume the bounds above on the columns and second normal derivatives
of $\chi$, with ordinary bound $O$ for the profiles and the first and
second derivatives of the chart on the larger product.
For an $\alpha$-independent ordinary correction $\Phi$, assume
the triangular form and the coefficient and displacement bounds
\eqref{eq:frame-triangular}--\eqref{eq:frame-effective-size}, including
the row and ideal bounds following \eqref{eq:frame-ordinary-coefficients}.
Assume also the wide-strip bounds immediately preceding \eqref{eq:frame-map-symbol}
and the estimates in \eqref{eq:frame-map-symbol}. For either central shear, treat
$\alpha$ as an independent variable and take $U=I$, $g=1$, $E=0$ and
$Q_{\rm eff}=C_{j,\delta}q$ by \eqref{eq:central-domain-cost}, with
$R_\alpha\asymp A_i\asymp A$. In both cases assume $Q_{\rm eff}\le1$
and that the normalized displacement fits the reserved margins.
On the smaller product $\chi^+=\chi\circ\Phi$ has profile
$G_{\chi^+}=(G_\chi\circ\Phi)g$ and admits the strong bound
\begin{equation}
 M_{\chi^+}\le e^{C_\delta Q_{\rm eff}}M_\chi
       +C_\delta O(E+Q_{\rm eff}).
 \label{eq:frame-coordinate-recurrence}
\end{equation}
The estimate holds for every pair of signs and for the prescribed
finite jets in the weighted parameter norm. The constant may depend
on the fixed normal radius $R$, tangential sites, action-radius
ratios, jet order and allocated margins.
\end{proposition}

\begin{proof}
Consider an ordinary correction at a fixed label. We first estimate
the undifferentiated strong components. On the wide strip, let $C_\chi$
be the leading operator in \eqref{eq:frame-coordinate-class}, evaluated
at $\Phi$. On each input of sign $\sigma$ it multiplies by
$G_\chi^\sigma\circ\Phi$ and projects onto the target normal modes.
Its $\mathcal A_0$ operator norm is bounded by the ordinary profile
bound. Split the normal product as
\[
 (D_v\chi\circ\Phi)U
 =[(D_v\chi\circ\Phi)-C_\chi]U+C_\chi(U-T_g)+C_\chi T_g .
\]
For each signed $n$,
$|n|\sum_p |U_{pn}|/|p|\le\|D^{-1}UD\|_{\ell^1\to\ell^1}
\le1+C_\delta q$ on the wide strip.
The first term therefore contributes at most
$M_\chi(1+C_\delta q)/|n|$ to column $n$. The second contributes
$C OE/|n|$ by the wide estimate in \eqref{eq:frame-map-symbol}.
For the last term let $\sigma=\operatorname{sgn}n$. Forming $T_g e_n$
keeps the intermediate normal indices of sign $\sigma$. To recover
the full product $(G_\chi\circ\Phi)^\sigma g^\sigma e_n$ before the
target projection $P_{\rm nor}$, restore the omitted intermediate
indices $h$. The identity column $e_n$ is retained. For every omitted
$h$ on the opposite half-line or among the finitely many excluded
indices (including zero), $|n|\le C_{\rm stage}(1+|h-n|)$. The first moment of
$g^\sigma-1$ therefore bounds the boundary error by
$C_{\rm stage}O\|g^\sigma-1\|_{\mathcal A_1}/|n|$.
As in the Toeplitz boundary estimates of Proposition~\ref{prop:csinv-closure},
the constant may depend on the omitted normal sites.

Write $\mathbf d_i=D_v\widehat y'[e_i]$ for the derivative of the
normalized action output in the unscaled normal direction $e_i$.
Thus $D_W\widehat y'[e_i]=R\mathbf d_i$. For each action component
$\iota$, \eqref{eq:frame-triangular} gives
\[
 (\mathbf d_i)_\iota=\frac{\ell_{\iota,i}+2Q_{2,\iota}[v,e_i]}{A_\iota},\qquad
 D_v^2\widehat y'_\iota[e_i,e_k]=\frac{2Q_{2,\iota}[e_i,e_k]}{A_\iota}.
\]
The angle and central components are independent of $v$, and the
normal component is affine in $v$. Since $\|v\|_{\mathcal A_0}\le R$,
$r\le R$ and $A_\iota\asymp A$, \eqref{eq:frame-ordinary-coefficients}
and \eqref{eq:frame-effective-size} give
\[
 \|\mathbf d_i\|\le C_{\delta,R}Q_{\rm eff}/|i|,\qquad
 \|D_v^2\Phi[e_i,e_k]\|
     \le C_{\delta,R}Q_{\rm eff}(|i|^{-1}+|k|^{-1}).
\]
The term $(D_{\widehat y}\chi)(\Phi)\mathbf d_i$ thus completes the column estimate.
For the profile, $g$ depends only on $\theta$, so
\[
 D_vG_{\chi^+}[e_i]
 =\bigl((D_{\widehat y}G_\chi)(\Phi)\mathbf d_i+(D_vG_\chi)(\Phi)Ue_i\bigr)g .
\]
The first term costs $C_{\delta,R}OQ_{\rm eff}/|i|$. The weighted
column sum above and $\|g\|_{\mathcal A_0}\le 1+C_\delta q$ bound the
second by $(1+C_\delta q)^2M_\chi/|i|$.
For the second normal derivatives, the bound on $\|U-I\|_{0,s}^{\sharp}$ gives
\[
 \sum_h |U_{hi}|\le 1+C_\delta q,\qquad
 \sum_h |U_{hi}|/|h|\le (1+C_\delta q)/|i|.
\]
Each sum includes both signs of $h$, with the identity contribution
only in the block of the input sign. In $D^2(\chi\circ\Phi)$ the normal--normal term is consequently
bounded by
\begin{equation}\label{eq:frame-paired-all-indices}
 \sum_{h,k'}\|(D_v^2\chi)(\Phi)[e_h,e_{k'}]\|
                         |U_{hi}U_{k'k}|
 \le M_\chi(1+C_\delta q)^2(|i|^{-1}+|k|^{-1}).
\end{equation}
In $D^2\chi(\Phi)[D_v\Phi\,e_i,D_v\Phi\,e_k]$, each term involving
an action derivative contains $\mathbf d_i$ or $\mathbf d_k$. The last chain-rule term is
$D\chi(\Phi)D_v^2\Phi[e_i,e_k]$. Since $Q_{\rm eff}\le1$, the ordinary
derivative bounds control all these terms by
$C_{\delta,R} OQ_{\rm eff}(|i|^{-1}+|k|^{-1})$. Restriction to the image
does not increase the supremum of the inherited derivatives. This proves
\eqref{eq:frame-coordinate-recurrence} at the fixed parameter.
For either central shear, with $\alpha$ an independent variable,
the normal map is the identity and the finite outputs are independent
of $v$. Thus each column remainder, normal profile derivative, and
second normal derivative of $\chi$ transforms by evaluation alone.
For any such family $K$, integrate $DK$ along the segment from the
identity to $\Phi$ to estimate $K\circ\Phi-K$. By
\eqref{eq:central-domain-cost} and $R_\alpha\asymp A_i$, the normalized
displacement and its prescribed derivatives on the smaller domains are
$O_{m,\delta}(q)$, including weighted parameter differences.
Lemma~\ref{lem:restart-tame-jets} applies the same displacement
estimate to the derivatives and parameter differences, giving a
factor $1+C_{m,\delta}q$ on the inherited coordinate norm at each
fixed order $m$.
\end{proof}

\subsection{Hessian estimates for scalar Hamiltonians under pullback}

On the form domain of $h_2$, with $P=H-h_2$, we have
\[
 H\circ\Phi-h_2=P\circ\Phi+(h_2\circ\Phi-h_2).
\]
We first estimate the pullback of a bounded scalar Hamiltonian $Q$,
in particular $Q=P$. Lemma~\ref{lem:restart-dispersion-history}
estimates the dispersion increment for the flow of $F^2$. Write
\[
 \mathcal S(\theta,\widehat y,W,\zeta)
   =(\theta,D_A\widehat y,RW,R_\alpha\zeta),\qquad
 \widehat Q=R^{-2}Q\circ\mathcal S,\qquad
 \widehat\Phi=\mathcal S^{-1}\circ\Phi\circ\mathcal S .
\]
Then $D_W^2\widehat Q=(D_v^2Q)\circ\mathcal S$.
On the wide $\mathcal A_0$ domain assume that
$Q$ belongs to the scalar class of Definition~\ref{def:global-scalar}.
Let $M_Q$ bound the normalized mixed remainder in \eqref{eq:global-mixed}.
On the $\mathcal W_b$ ball over the inner strip use the same $M_Q$
for the reflected signed remainder. With $\mathsf J e_i=e_{-i}$ and
$\rho_{\rm sp}$ from \eqref{eq:fixed-spatial-ladder}, this means
\begin{equation}
 D_v^2 Q=\mathfrak T_{c_Q}+\mathcal R_Q,
 \qquad \norm{\mathsf J\mathcal R_Q}_{\mathcal I_{\rho_{\rm sp}}}\le M_Q .
 \label{eq:frame-scalar-class}
\end{equation}
Here $\mathfrak T_{c_Q}$ has mixed blocks $T_{c_Q}$ and
$T_{c_Q}^{\mathsf T}$ in the $(-,+)$ and $(+,-)$ positions, respectively,
and its two same-sign blocks vanish. Let $O$ bound the ordinary derivatives
of $\widehat Q$ through the orders used below and the symbol $c_Q$ in
$\mathcal A_0$ on the wide domain. On the $\mathcal W_b$ ball over
the inner strip $O$ also bounds $c_Q$, $\widehat Q_W$ and $\widehat Q_{\widehat y W}$ in
$\mathcal W_\beta$. Use the same bounds for the prescribed normalized
derivatives on smaller domains and the weighted parameter norm
\eqref{eq:restart-parameter-norm} throughout. In the ideal on the inner strip, take
the parameter-weighted angular Wiener norm of each entry before the
Schur sums.

\begin{proposition}[Tame scalar pullback]
\label{prop:frame-scalar}
For an ordinary correction $\Phi$ assume the triangular form and
bounds \eqref{eq:frame-triangular}--\eqref{eq:frame-effective-size},
including the row and ideal bounds following
\eqref{eq:frame-ordinary-coefficients}. Assume the wide-strip bounds
immediately preceding \eqref{eq:frame-map-symbol} and the estimates
in \eqref{eq:frame-map-symbol}. For either central shear use
\eqref{eq:central-domain-cost} at fixed $\alpha$,
with $U=I$, $g=1$, $E=0$ and $Q_{\rm eff}=C_{j,\delta}q$.
Assume $Q_{\rm eff}\le1$ and that the normalized displacement fits the
reserved margins. On each domain take the images at all retained labels
in a common smaller target product. Fix the tangential sites across these labels. At each label
assume that $Q$ is invariant under spatial translations at fixed
$\alpha$ and that $\Phi$ commutes with those translations.
The two remainder bounds for the pullback admit a common majorant
\begin{equation}
 M_{Q\circ\Phi}\le e^{C_\delta Q_{\rm eff}}M_Q
                  +C_\delta O(E+Q_{\rm eff}).
 \label{eq:frame-scalar-recurrence}
\end{equation}
The symbol is $c_{Q\circ\Phi}=c_Q\circ\Phi$. The ordinary derivatives
and localized covectors obey composition bounds independent of $E$.
For fixed jets the constants may also depend on their order.
\end{proposition}

\begin{proof}
On the inner strip, \eqref{eq:frame-ordinary-coefficients} and
$\rho_0>b$ give $\|Uv+c-v\|_{\mathcal W_b}\le C_\delta q(R+r)$
for $\|v\|_{\mathcal W_b}\le R$. The reserved normal margin
therefore keeps the image inside the preceding $\mathcal W_b$ ball.
For the inherited Hessian remainder, reflection gives
\[
 \mathsf J\bigl(U^{\mathsf T}(\mathcal R_Q\circ\Phi)U\bigr)
 =(\mathsf J U^{\mathsf T}\mathsf J)\bigl((\mathsf J\mathcal R_Q)\circ\Phi\bigr)U .
\]
The left multiplier has the same $\|\cdot\|_{\rho_{\rm sp}}^\sharp$ norm as $U$, so
\eqref{eq:frame-ideal} applies. For the principal part put
$T=\mathfrak T_{c_Q\circ\Phi}$. Then
\[
 U^{\mathsf T}T U-T_g^{\mathsf T}\,T\,T_g
   =(U-T_g)^{\mathsf T}T U+T_g^{\mathsf T}\,T(U-T_g).
\]
After reflection, \eqref{eq:frame-ideal} bounds each term by $C OE$.
Only $U-T_g$ requires the ideal norm. Before compression, the two
reciprocal profiles cancel in the mixed block,
$g^{-1}(c_Q\circ\Phi)g=c_Q\circ\Phi$.
The compression error $\mathsf J(T_g^{\mathsf T}\,T\,T_g-T)$ belongs to $\mathcal I_{\rho_{\rm sp}}$
by \eqref{eq:csinv-toeplitz-product}, the profile estimate following \eqref{eq:frame-map-symbol}
and the fixed margin $\beta-\rho_{\rm sp}$.
Each boundary defect contains a factor $g-1$ or $g^{-1}-1$,
so its bound is $C Oq$, including the fixed-stage contribution of the
finitely many missing indices from
Proposition~\ref{prop:csinv-closure}.

For the terms involving the action variables set $L_W=D_W\widehat y'$ and
$L_{\widehat y}=D_{\widehat y}\widehat y'$. For a normal index $n$
and an action index $i$ we have
\[
 L_W e_n=R \mathbf d_n,\qquad
 (L_W)_{i,\cdot}=\frac R{A_i}(\ell_i+2Q_{2,i}[v,\cdot]),
\]
where $\mathbf d_n$ is the column in the proof of
Proposition~\ref{prop:frame-coordinate}. In the sum over $h$ defining
$Q_{2,i}[v,e_n]$, use $e^{\beta|n|}\le e^{\rho_0|h+n|}e^{b|h|}$
and the reflected Schur bound. On $\|v\|_{\mathcal W_b}\le R$
the estimates for $\ell_i,Q_{2,i}$ on the inner strip bound the $\mathcal W_\beta$
norm of row $i$ by $C_\delta Q_{\rm eff}$. After reflection, outer
products of two $\mathcal W_\beta$ covectors belong to $\mathcal I_{\rho_{\rm sp}}$
since the margin $\beta-\rho_{\rm sp}>0$ absorbs the index weight.
Thus the two mixed terms involving $\widehat Q_{\widehat y W}$, $L_W$ and $U$
cost $C_\delta OQ_{\rm eff}$, and
$L_W^{\mathsf T}(\widehat Q_{\widehat y\widehat y}\circ\widehat\Phi)L_W$ costs
$C_\delta OQ_{\rm eff}^2$. The latter fits the same bound by smallness.
The final term pairs $\widehat Q_{\widehat y_i}\circ\widehat\Phi$ with
$D_W^2\widehat y'_i=2R^2Q_{2,i}/A_i$, whose reflected ideal norm is at
most $C_\delta Q_{\rm eff}$.

Since $D_W W'=U$ and $D_{\widehat y} W'=0$, the normal
gradient is $U^{\mathsf T}\widehat Q_W(\widehat\Phi)+L_W^{\mathsf T}\widehat Q_{\widehat y}(\widehat\Phi)$.
The action map is affine in $\widehat y$ with $L_{\widehat y}$ independent of $W$, so
\[
 D^2_{\widehat y W}(\widehat Q\circ\widehat\Phi)[h,z]
 =\widehat Q_{\widehat y W}(\widehat\Phi)[L_{\widehat y} h,Uz]
   +\widehat Q_{\widehat y\widehat y}(\widehat\Phi)[L_{\widehat y} h,L_W z].
\]
The ordinary bound for $U^{\mathsf T}$ on $\mathcal W_\beta$ and the
localized bound for $L_W$ control both covectors at each fixed parameter.

Lemma~\ref{lem:global-tame} bounds the normalized mixed Hessian
remainder on the wide domain for an ordinary correction. For a central shear only the
evaluation point of the normal Hessian changes.
Lemma~\ref{lem:restart-tame-jets} estimates the increment
$\mathcal R_Q\circ\Phi-\mathcal R_Q$ on the inner strip, including
derivatives and parameter differences.
\end{proof}

\paragraph*{Two pullback identities.}
An ordinary generator extended independently of $\alpha$ gives
$(H\circ\Phi)_\alpha=H_\alpha\circ\Phi$ on the entire central disk.
For the two central shears,
\[
 \Phi_B:(\theta,y,w)\mapsto
 (\theta-jB,y-(\alpha-j\cdot y)B_\theta,w),\qquad
 \Phi_C:(\theta,y,w)\mapsto(\theta,y-\alpha C_\theta,w).
\]
The functions $B,C$ are independent of $\alpha$, and zero charge
makes $B_\theta$ invariant under the angle substitution. Hence
\begin{equation}
 (H\circ\Phi_B)_\alpha
       =(H_\alpha-B_\theta\cdot H_y)\circ\Phi_B,
 \qquad
 (H\circ\Phi_C)_\alpha
       =(H_\alpha-C_\theta\cdot H_y)\circ\Phi_C .
 \label{eq:restart-full-central}
\end{equation}
These identities hold on the form domain of $h_2$. For $D=B,C$ the
right-hand side extends to the larger product as
\[
 (P_\alpha-D_\theta\cdot P_y)\circ\Phi_D-\omega^{(2)}\cdot D_\theta,
 \qquad \omega^{(2)}=(h_2)_y .
\]
The finite dispersion term has zero normal field and Hessian.

Consider an $\alpha$-independent triangular canonical map as in
\eqref{eq:frame-triangular}, with $\theta'=\Theta(\theta)$ and
$w'=U(\theta)w+c(\theta)$.
For a scalar Hamiltonian $G$ with vector field $X_G$, solve the angle component of
$D\Phi\,X_{G\circ\Phi}=X_G\circ\Phi$ at fixed $\alpha$ to obtain
$X^\theta_{G\circ\Phi}=(D\Theta)^{-1}(G_y\circ\Phi)$.
Substitution into the normal component gives
\begin{equation}\label{eq:restart-central-normal-block}
 X^w_{G\circ\Phi}
 =U^{-1}\left[
 X_G^w\circ\Phi
 -\partial_\theta(Uw+c(\theta))(D\Theta)^{-1}(G_y\circ\Phi)
 \right].
\end{equation}

For $w\in h^p$ with $\|w\|_{h^p}\le R$ and $p>1/2$, the differential
in this calculation acts on variations with normal component in
$h^{p-1}$. Indeed, $\|w\|_{\mathcal A_0}\le C_p R$, so
\eqref{eq:frame-ordinary-coefficients} gives
\[
 |\ell_{i,n}+2Q_{2,i}[w,e_n]|
      \le C_\delta q(r+C_pR)/|n|.
\]
The resulting action row acts boundedly on $h^{p-1}$ by
Cauchy--Schwarz and $\sum_{n\ge1}n^{-2p}<\infty$. With the bounds
on $U^{\pm1}$ below, the argument of
Lemma~\ref{lem:prepared-one-loss-pullback} therefore applies.

\paragraph*{Derivatives and parameter differences.}
We apply \eqref{eq:restart-tame-jet-bounds} at order $m$ to $Z=H_\alpha-c$
and at order $m+1$ to $P=H-h_2$, including its principal symbol,
normalized Hessian remainder and normal field in \eqref{eq:frame-broad-normal-field}.
The extra derivative of $P$ is needed for $P_{y_i}$ in
\eqref{eq:restart-full-central}.

For ordinary flows, the Sobolev bounds on $U^{\pm1}-I$ and $c$ below
follow from Lemma~\ref{lem:prepared-two-scale} as in the proof of
\eqref{eq:frame-ordinary-coefficients}. At the BO scales the
\hyperlink{bo-first-exit}{first-exit estimate} following
\eqref{eq:cs-opening-cost-dictionary} verifies the domain margins in both
time directions.

\begin{lemma}[Derivative bounds and differences between parameter values]
\label{lem:restart-tame-jets}
Let $\Phi$ be a triangular canonical map satisfying the hypotheses on
the correction in Propositions~\ref{prop:frame-coordinate} and~\ref{prop:frame-scalar}.
At every retained label assume that the scalar Hamiltonians are
translation invariant at fixed $\alpha$ and that $\Phi$ commutes with
the same spatial translations. Use the common interior margins of
these propositions and the widths in \eqref{eq:fixed-spatial-ladder}.
For $\sigma=p,p-1$ assume the bounds
$\|U^{\pm1}-I\|_{h^\sigma\to h^\sigma}^{\kappa}\le C_\delta q$
and $\|c\|_{h^\sigma}^{\kappa}\le C_\delta rq$ on the normal
component of \eqref{eq:frame-triangular}. On the larger Sobolev domain
$\mathcal D_R$ assume that the normalized displacements of $\Phi$
and $\Phi^{-1}$, including weighted parameter differences, are bounded
by $Q_{\rm eff}$ (see \eqref{eq:frame-effective-size} for ordinary flows).
Let $E$ bound the remainder $U-T_g$ in the two norms of
\eqref{eq:frame-map-symbol}.
Under the stated smallness and domain assumptions, composition with
an $\alpha$-independent $\Phi$ gives
\begin{align}
 \mathcal O_m^+&\le(1+C_{m,\delta}Q_{\rm eff})\mathcal O_m,
                                                        \notag\\
 \mathcal M_m^+&\le(1+C_{m,\delta}Q_{\rm eff})\mathcal M_m
             +C_{m,\delta}\mathcal O_m(E+Q_{\rm eff}).
 \label{eq:restart-tame-jet-bounds}
\end{align}
Here $+$ denotes composition with $\Phi$. Thus for $P$ we estimate
$P\circ\Phi$ before adding $h_2\circ\Phi-h_2$ in
\eqref{eq:frame-full-history}. For $Z$ we estimate $Z\circ\Phi$
before the centering in Subsection~\ref{subsec:restart-first-central}.

For either central shear at fixed $\alpha$, the
inherited jets satisfy \eqref{eq:restart-tame-jet-bounds} with $E=0$
and $Q_{\rm eff}=C_{j,\delta}q$. The extra term in
\eqref{eq:restart-full-central} has ordinary size
$C_{m,\delta}q[1+\mathcal O_{m+1}(P)/A]$
and strong size $C_{m,\delta}q\mathcal M_{m+1}(P)/A$.
The constants may depend on the stage, the fixed entrance normal
radius $R$, the comparison constants in $A_i\asymp R_\alpha\asymp A$,
the jet order and the allocated margins. The bounds display the
dependence on the shrinking radii.
\end{lemma}

\begin{proof}
We use the estimates at a fixed parameter in the proofs of
Propositions~\ref{prop:frame-coordinate} and~\ref{prop:frame-scalar}
before differentiation in the finite variables.
Use the entrance scales $\widehat y_i=y_i/A_i$, $W=w/R$ and
$\zeta=\alpha/R_\alpha$ on both domains. In these variables write $\widehat\Phi=\Id+u$,
using a lift for the angular displacement. We omit the hat on this
map in the following estimates. Coefficient estimates
and Cauchy's estimate on the smaller domains in normalized variables give
$\|u\|^\kappa+\|D\Phi-I\|^\kappa\le C_\delta Q_{\rm eff}$ and
$\|D^j\Phi\|^\kappa\le C_{j,\delta}Q_{\rm eff}$ for each
required $j\ge2$.

Let $G$ be one of the prescribed derivatives of a holomorphic
coefficient, with values in the corresponding Banach space.
On the smaller product,
\[
 G\circ\Phi-G=\int_0^1
      (DG\circ(\Id+t u))[u]\,dt .
\]
Restriction has norm at most one in both the strip supremum and the
angular Wiener norm. For a scalar coefficient the strip supremum of
the integral controls its Wiener norm on a narrower strip, as in
Lemma~\ref{lem:prepared-two-scale}. For two retained labels split
the difference of the integrands into the difference of $DG$ at a
common phase point, the change in $DG$ as the phase point varies,
and the difference of $u$. Put $u_*=\|u\|^\kappa$ and let $h$ be
a common interior margin in the normalized variables. After multiplication
by $\kappa/d_a(\lambda,\lambda')$, the three terms are bounded by
$C\|G\|^\kappa$ times $u_*/h$, $u_*^2/h^2$ and $u_*/h$, respectively.
Indeed, the arguments of $DG$ differ by $t(u_\lambda-u_{\lambda'})$,
and the second term still contains $u_\lambda$. Only the phase points
are joined by segments inside the common lifted product.
Thus the weighted difference of the integral costs at most
$C_\delta Q_{\rm eff}$ times the incoming norm of $G$, since
$u_*\le C_\delta Q_{\rm eff}$ and $Q_{\rm eff}\le1$.

In the differentiated chain rule the identity part is the inherited
finite jet evaluated at $\Phi$. Every other term contains
$D\Phi-I$ or $D^j\Phi$ for $j\ge2$. When an angular derivative acts
through the normal argument, it differentiates the normalized
displacement $(U-I)W+c/R$. Each additional phase derivative of the inherited family is bounded
by Cauchy's estimate on the larger domain and occurs with such a
small factor. This also applies when differences fall on the
differentiated factors. It proves the ordinary finite-jet estimate
and allows the jet order to be held fixed at successive steps.

For the strong estimate apply the same argument to the holomorphic
families with norms
\[
 \sup_{n,k}\frac{|R_{nk}|}{1/n+1/k},
 \qquad
 \sup_n n\|R_{\pm n}\|_{\rm tar},
\]
and to the second normal derivatives and profiles of the chart on the wide domain.
Cauchy's estimate preserves the inverse-index weights in the norms
of the mixed Hessian remainder and the column errors. We retain the
original inner-strip bound for $\mathcal R$ with coefficient one.
Only $\mathcal R\circ\Phi-\mathcal R$ requires conversion from a strip
supremum to the angular Wiener norm. We take the parameter-weighted
Wiener norm of each entry before the Schur sums. For positive normal indices
$n,\ell$, let $\mathcal R_{\lambda,n\ell}$ be the mixed Hessian
remainder at label $\lambda$ and put
\[
 \Delta\mathcal R_{\lambda,n\ell}(X)=\mathcal R_{\lambda,n\ell}(\Phi_\lambda X)
                       -\mathcal R_{\lambda,n\ell}(X).
\]
On the wide $\mathcal A_0$ product the displacement integral bounds
$\Delta\mathcal R_{n\ell}$ in the joint parameter norm by
$C_{m,\delta}\mathcal M_m Q_{\rm eff}(n^{-1}+\ell^{-1})$, also for
the prescribed derivatives on smaller domains. With $d=n-\ell$,
equivariance gives $\Delta\mathcal R_{\lambda,n\ell}(S_zX)=e^{idz}\Delta\mathcal R_{\lambda,n\ell}(X)$ for real $z$.
The same law holds for a difference at two labels and after angular,
action or central differentiation. Put
$\sigma=(a_{\rm sp}-b)|j|_1/2>0$. On the $\mathcal W_b$ ball with
$|\Im\theta|_\infty<s_c+\sigma$, the translates $S_zX$ for
$|\Im z|<b$ lie in the wide product since $s_c+\sigma+b|j|_1<s$.
Continuing as in \eqref{eq:global-to-exponential} and passing to the
angular Wiener norm at width $s_c$ gives
\[
 \|\Delta\mathcal R_{n\ell}\|^\kappa_{s_c}
 \le C_{m,\delta,\sigma}\mathcal M_m Q_{\rm eff}
       (n^{-1}+\ell^{-1})e^{-b|d|}.
\]
The row and column sums in the $\mathcal I_{\rho_{\rm sp}}$
norm are controlled by $\sum_d(2+|d|)e^{-(b-\rho_{\rm sp})|d|}$.
For same-sign entries the wide ordinary Hessian increment is
bounded by $C_{m,\delta}\mathcal O_m Q_{\rm eff}$ and its charge $\pm(n+\ell)$ gives
$e^{-b(n+\ell)}$, which absorbs either index in the Schur sums.
For symbol and normal covector increments, the corresponding factors
are $e^{-b|d|}$ and $e^{-bn}$, summable at width $\beta<b$.

For the mixed Hessian on the wide strip, restricting the absolute column sums
used in \eqref{eq:frame-paired-all-indices} to rows of the same sign
as the column index preserves both bounds. These parts of the two
columns therefore transport the inherited mixed remainder with
factor $(1+C_\delta q)^2$. Since $T_g$ preserves the sign of the
index, the part of $Ue_i$ supported on rows $h$ with $hi<0$ has
$\ell^1$ norm at most $E/|i|$ on the wide strip by
\eqref{eq:frame-map-symbol}. Pair this part with the ordinary Hessian,
using the ordinary bound for the other column, as in
Lemma~\ref{lem:global-tame}. On the $\mathcal W_b$ ball apply
\eqref{eq:frame-ideal} to the full signed Hessian remainder after reflection.
For the principal part and the action terms use the product
estimates in the proof of Proposition~\ref{prop:frame-scalar}.
In particular, the first and second normal derivatives of the scaled actions
$D_W\widehat y'[e_i]$ and $D_W^2\widehat y'[e_i,e_k]$ cost at most
$C_{m,\delta}Q_{\rm eff}/|i|$ and
$C_{m,\delta}Q_{\rm eff}(|i|^{-1}+|k|^{-1})$, respectively.
For $P$ the scalar weight $R^{-2}$ cancels the factor $R^2$ from
two $W$-derivatives. For $Z$ the scalar weight is one. In the terms
involving derivatives of $\widehat y'$, converting the Hessian of
$Z\circ\Phi$ from $W$ to $v$ therefore costs a factor $R^{-2}$,
which we absorb in the constant since $R$ is fixed.
For the second normal derivatives of the chart use the two full
signed columns in \eqref{eq:frame-paired-all-indices}.

These product estimates persist under differentiation in the finite
variables. Derivatives of $\Phi-\Id$ cost $C_{m,\delta}Q_{\rm eff}$.
A derivative of a Toeplitz boundary term still contains a factor
$g-1$ or $g^{-1}-1$ or a derivative of one of them. When a derivative
falls on $U-T_g$, use $C_{m,\delta}E$ for that factor and ordinary
bounds for all other factors. The displacement integral above
controls the change of evaluation point. This proves the second
inequality in \eqref{eq:restart-tame-jet-bounds}.

We estimate $G_y$ in \eqref{eq:restart-central-normal-block} directly
on the Sobolev domain $\mathcal D_R$ for $G=P$ or $Z$. Fix the finite
variables and return to the unscaled normal variable $w$. Since
$(X_G^w)_n=in\,\partial_{w_{-n}}G$ for signed $n$, the sequence
$(\partial_{w_n}G)_n$ has $h^p$ norm $\|X_G^w\|_{h^{p-1}}$.
Integrating along the segment from $0$ to $w$ gives
\[
 |G(w)-G(0)|\le \|w\|_{h^{-p}}
   \sup_{0\le u\le1}\|X_G^w(uw)\|_{h^{p-1}} .
\]
The same bound holds for differences between labels at a common point.
Since $\|w\|_{h^{-p}}\le\|w\|_{h^p}\le R$, the scalar bounds at $w=0$
and the field bounds \eqref{eq:frame-broad-normal-field} and
\eqref{eq:cs-first-central-scope} give
$\|P\|^\kappa\le C R^2\mathcal O_m$ and $\|Z\|^\kappa\le C\mathcal O_m$
on $\mathcal D_R$. Cauchy's estimate in $y_i/A_i$ on the smaller
domain gives
\[
 \|P_{y_i}\|^\kappa\le C_\delta R^2\mathcal O_m/A_i,\qquad
 \|Z_{y_i}\|^\kappa\le C_\delta\mathcal O_m/A_i .
\]
The factor $\partial_\theta(Uw+c)$ in \eqref{eq:restart-central-normal-block}
has size $C_\delta q(R+r)$. With field weights $R^{-1}$ for $P$ and
$R$ for $Z$, the term containing $G_y$ therefore costs at most
$C_\delta q R(R+r)\mathcal O_m/A\le C'_\delta Q_{\rm eff}\mathcal O_m$
in either case. The same estimate holds for normalized derivatives
on smaller domains.

For either central shear at fixed $\alpha$ the normal map
is the identity and the finite outputs are independent of $W$.
Thus the inherited scalar symbol, Hessian remainder, normal gradient
and normal field transform by evaluation. The mixed action--normal covector also
acts on $L_{\widehat y} h$ in the action direction. By \eqref{eq:central-domain-cost}
and $R_\alpha\asymp A_i$, the normalized displacement and its fixed
derivatives have size $C_{m,\delta}q$, including weighted parameter
differences. The displacement integral above and $L_{\widehat y}=I+O_\delta(q)$
therefore give the factor $1+C_{m,\delta}q$ for these inherited jets.

In the derivative with respect to $\alpha$, \eqref{eq:restart-full-central}
adds $-B_\theta\cdot H_y$ or $-C_\theta\cdot H_y$ at the image. The constant
$(h_2)_y$ contributes $C_{m,\delta}q$ to the scalar and has
zero normal field and Hessian. For the bounded part, write
$A^k=\prod_j A_j^{k_j}$ and denote the $i$th coordinate
multi-index by $e_i$. Then
\[
 A^k R_\alpha^l\partial_y^k\partial_\alpha^l P_{y_i}
 =A_i^{-1} A^{k+e_i}R_\alpha^l
       \partial_y^{k+e_i}\partial_\alpha^lP .
\]
The identity holds for the symbol, remainder and normal field as well.
Since $B_\theta$ and $C_\theta$ are independent of $y,\alpha$,
the extra action derivative of $P$ costs just one factor $A_i^{-1}$.
Any further Cauchy derivative for a change of evaluation point
acts in normalized variables and is paired with the displacement
difference. For $m=0$, Cauchy's estimate on the smaller
normalized disks also bounds the first scalar derivatives of the
additional term required in \eqref{eq:cs-first-central-scope}.

For the strong bound write $\mathcal R_P$ for the signed remainder
in \eqref{eq:frame-scalar-class} with $Q=P$. The shear $\Phi_D$ fixes
$w$ and its finite outputs are independent of $w$. Thus the
additional Hessian remainder in \eqref{eq:restart-full-central} is
\[
 -\sum_i D_{\theta_i}\,(\partial_{y_i}\mathcal R_P)\circ\Phi_D,
 \qquad D=B,C.
\]
Here the action derivative commutes with extraction of the symbol
by holomorphy. The wide-strip estimate follows from the normalized
mixed remainder bound. On the inner strip fix $w,\alpha$ and the
input actions. Use common Cauchy contours in the normalized actions
enclosing all displaced actions, with a positive margin for all
angles and retained labels. At each contour point apply the angle
substitution estimate following \eqref{eq:frame-ideal} to each
entry of the reflected derivative $\mathsf J\partial_{y_i}\mathcal R_P$.
The Cauchy kernels and
their normalized derivatives have uniform angular Wiener bounds
on a smaller strip, also for weighted parameter differences.
Thus we may sum the weighted absolute values in each row and
column under the contour integrals and use the incoming ideal bound
there. Since $D_\theta$ costs $C_{m,\delta}q$, the result is
$C_{m,\delta}q\mathcal M_{m+1}(P)/A$.

Subsection~\ref{subsec:restart-first-central} centers the scalar
increment by subtracting its section mean.
\end{proof}

\begin{lemma}[The quadratic dispersion increment]
\label{lem:restart-dispersion-history}
Assume reality on the real slice and invariance under spatial
translations for the Hamiltonian and generators, as in
Theorem~\ref{thm:restart-nonlinear}(3).
Retain the full coefficients of $w_{-n}w_n$ in $N_2$ and let
$R^{\rm off}$ be the remaining normal quadratic term. Let $S_*$
bound the same two remainder norms as $S_\nu$, evaluated immediately
after $B_1,C_1$ and before Fourier truncation. Set
$R_*=\Pi_{K_\nu}R^{\rm off}$, retaining the angular modes
$|k|_1\le K_\nu$ before applying the gauge transformation.
On the current nonresonance set let $F=F^2$ solve $\{N_2,F\}=-R_*$.
Assume on this set the ordinary bounds and the bounds on the primitives,
$\omega$ and $\bar g_n$ of Subsection~\ref{subsec:restart-coupled},
including the parameter estimates. As in \eqref{eq:closure-envelope},
write $\widehat C_\nu$ for preliminary bounds, which may vary between
estimates, and $C_\nu$ for the common bound chosen before imposing
smallness. Suppose $R_*$ has ordinary size at most
$\widehat C_\nu\epsilon_\nu$ on the input domain for this equation. Let
$\epsilon_\nu\le q\le\widehat C_\nu\epsilon_\nu$ bound the generator as in
Lemma~\ref{lem:prepared-two-scale}, including the prescribed coefficient
and derivative estimates. Assume that the partial flows satisfy the
domain margins of that lemma on both Sobolev scales and the required
margins on the larger domains, with $C_\nu q\le1$ in the propagator estimate.
For $w\in\mathcal A_0\cap h^{1/2}$ in the working domain, the
dispersion increment satisfies
\[
 \mathcal D_F=h_2\circ\Phi_F^1-h_2
       =\int_0^1\{h_2,F\}\circ\Phi_F^s\,ds .
\]
The bracket integral extends $\mathcal D_F$ to a bounded quadratic
form on the larger $\mathcal A_0$ ball. The ordinary bounds for
the scalar and its normal field from $h^p$ to $h^{p-1}$ are $C_\nu q$.
The strong bound is $C_\nu(S_*+q)$. These estimates include the
prescribed derivatives and differences between retained labels on
the wide and inner strips. On the inner strip the ordinary bound
also controls the scaled normal covector in $\mathcal W_\beta$.
The principal symbol has zero
spatial mean and $(\mathcal D_F)_\alpha=0$.
\end{lemma}

\begin{proof}
Write the finite linear dispersion as $\omega^{(2)}\cdot y$.
Up to an additive constant,
\[
 N_2-h_2=(\omega-\omega^{(2)})\cdot y+c\alpha+Q_{D_g},
 \qquad D_g=\operatorname{diag}(g_n/n).
\]
On a narrower strip, \eqref{eq:iter-primitive-coefficient-cost} gives
\[
 G:=\sup_n\|g_n\|^\kappa
 \le\sup_n\|\bar g_n\|^\kappa+
                C_\delta\|\omega\|^\kappa B_*.
\]
The matrix $D_g$ has zero principal symbol. Since
$DD_g=D_gD=\operatorname{diag}(g_n)$ and the spatial weight is one
on the diagonal, its ideal norm is at most $CG$, independently of the
final strong majorant.
In this proof $\mathcal I$ denotes $\mathcal I_0$ on the wide strip and
$\mathcal I_{\rho_{\rm sp}}$ on the inner strip. Write $B_F^{\rm mix}$
for the mixed block of the generator Hessian and $V=iDB_F^{\rm mix}$
for the corresponding normal field block. In this block the normal bracket of $Q_{D_g}$
with $F$ has coefficient $D_gV+V^*D_g$ on the real slice. On the
complex strip the adjoint denotes the holomorphic continuation
$\theta\mapsto V(\bar\theta)^*$. Since $|V^*|_\rho^\sharp=|V|_\rho^\sharp$
at either spatial weight, \eqref{eq:frame-ideal} applied to each product gives
\[
 |D_gV+V^*D_g|_{\mathcal I}\le CG|V|^\sharp\le CGq.
\]
The angle--action part of $\{Q_{D_g},F\}$ vanishes because both
functions are independent of the actions. Also $\{c\alpha,F\}=0$.
The finite tangential term differentiates the generator Hessian in
$\theta$ and costs $\widehat C_\nu q$ in the ideal norm by
\eqref{eq:ordinary-match-V} and Cauchy's estimate in the angles.
Put $P_K=|j|_\infty K_\nu$. For a same-sign monomial the Fourier
cutoff and momentum conservation give $n+m\le P_K$, and the
zero-charge gauge preserves this normal support. Thus a polynomial
in $P_K$ times the ordinary bound controls the unweighted ideal norm. On the inner strip,
each contributing angular mode $k$ satisfies $n+m=|j\cdot k|$.
The angular reserve in \eqref{eq:fixed-spatial-ladder} absorbs
$e^{\rho_{\rm sp}(n+m)}$ with the same polynomial cost. The exact identity
\begin{equation}
 Q_F:=\{h_2,F\}=-R_*-\{N_2-h_2,F\}
 \label{eq:restart-dispersion-split}
\end{equation}
gives an ordinary Schur bound $\widehat C_\nu q$ for the full signed Hessian
of $Q_F$ by the truncated-source estimate \eqref{eq:ordinary-match-source}
and the bracket estimates above. For the strong bound,
\eqref{eq:ordinary-wide-strong} controls the Fourier-truncated mixed remainder
in the unweighted ideal on a smaller strip. Together with the
same-sign estimate and the bound on the signed remainder on the inner strip, this gives
$\widehat C_\nu(S_*+q)$. The principal symbol of $\{N_2-h_2,F\}$ vanishes.
By \eqref{eq:restart-dispersion-split} the principal symbol of $Q_F$
is therefore the negative of that of $R_*$. Its spatial mean vanishes
because all terms $w_{-n}w_n$ were retained in $N_2$ before truncation.

Let $\mathfrak A_F$ be the full symmetric Hessian of $Q_F$ in
the signed normal variables. In \eqref{eq:restart-dispersion-split},
angular differentiation and multiplication by the diagonal $D_g$
preserve the normal pairs of the generator. Both $R_*$ and $F$
have $|n-m|\le P_K$ for mixed terms and $n+m\le P_K$ for same-sign
terms. Hence the ratio of the two absolute index sizes in either
order is at most $1+P_K$ for every nonzero entry of $\mathfrak A_F$.
Schur's bound gives
\[
 \|\mathfrak A_F\|_{h^p\to h^p}
 \le C_p(1+P_K)^{|p|}|\mathfrak A_F|_{\rm Schur}
 \le \widehat C_\nu q.
\]
The Gardner multiplier therefore gives
$\|X_{Q_F}^w(w)\|_{h^{p-1}}\le\widehat C_\nu q\|w\|_{h^p}$.

Let $\mathfrak U_s$ be the full normal propagator of $F$. The angles
are fixed and $Q_F$ is independent of $y,\alpha$. Thus its
transported signed Hessian is
\[
 \mathfrak A_s:=(Q_F\circ\Phi_F^s)_{ww}
      =\mathfrak U_s^{\mathsf T}\mathfrak A_F\mathfrak U_s.
\]
This identity holds on the real slice and extends holomorphically.
Since $Q_F$ and the normal map are independent of $\alpha$,
$(Q_F\circ\Phi_F^s)_\alpha=0$.

For each angular mode $k$ of $(\mathsf J\mathfrak A_F)_{ih}$,
momentum gives $|i-h|=|j\cdot k|$. Thus the angular reserve in
\eqref{eq:fixed-spatial-ladder} gives
$|\mathsf J\mathfrak A_F|_{\rho_0}\le\widehat C_\nu q$ on the inner
strip. By \eqref{eq:frame-ordinary-coefficients},
$|\mathfrak U_s-I|_{\rho_0}^\sharp\le\widehat C_\nu q$.
Since the reflected transpose preserves the sharp norm, the identity
\[
 \mathsf J\mathfrak A_s
 =(\mathsf J\mathfrak U_s^{\mathsf T}\mathsf J)
   (\mathsf J\mathfrak A_F)\mathfrak U_s
\]
yields $|\mathsf J\mathfrak A_s|_{\rho_0}\le\widehat C_\nu q$.
Reflection preserves $|i|$. Summing the columns with
$e^{\beta|i|}\le e^{\rho_0|i-h|}e^{b|h|}$ gives the bound for the
scaled normal covector
\[
 \|\mathfrak A_s W\|_{\mathcal W_\beta}
 \le\widehat C_\nu q\|W\|_{\mathcal W_b},\qquad W=w/R .
\]
The mixed action--normal covector vanishes. On the wide strip the
same product at weight zero bounds the quadratic form on $\mathcal A_0$.

For the strong estimate, Proposition~\ref{prop:csinv-closure} and its
\hyperlink{signed-normal-indices}{signed extension in \S\ref*{subsubsec:signed-normal-indices}}
give reciprocal principal profiles for $\mathfrak U_s$ and a remainder
$E_s$ with $|E_s|_{\mathcal I}\le\widehat C_\nu(S_*+q)$ uniformly
for $0\le s\le1$. Apply \eqref{eq:frame-ideal} to the reflected
product above with $\mathfrak A_F$ replaced by its remainder.
For the principal part replace the two propagator factors one at a
time by their compressed profiles, as in Proposition~\ref{prop:frame-scalar}.
Each difference pairs one $E_s$ with a principal coefficient of size
$\widehat C_\nu q$ and a factor bounded in the ordinary norm.
The reciprocal profiles $g,g^{-1}$ preserve the symbol. Each
compression error contains $g-1$ or $g^{-1}-1$, so
\eqref{eq:csinv-toeplitz-product} and the profile bounds around
\eqref{eq:frame-map-symbol} give a contribution at most $\widehat C_\nu q^2$.

Let $d_\nu\ge1$ bound the preliminary constants in these estimates,
so in particular $|E_s|_{\mathcal I}\le d_\nu(S_*+q)$. Choose
$C_\nu\ge(e+2)d_\nu$ in \eqref{eq:closure-envelope}.
Since $d_\nu q\le C_\nu q\le1$,
\[
 \begin{aligned}
 M_{Q_F\circ\Phi_F^s}
 &\le e^{d_\nu q}d_\nu(S_*+q)+d_\nu q(|E_s|_{\mathcal I}+q)\\
 &\le (e+2)d_\nu(S_*+q)\le C_\nu(S_*+q).
 \end{aligned}
\]
On the wide strip $\mathcal I_0$ controls the normalized mixed
remainder. On the inner strip we use $\mathcal I_{\rho_{\rm sp}}$.

For the normal field after transport we use
\eqref{eq:restart-central-normal-block}. The term containing
$(Q_F)_y$ vanishes. Lemma~\ref{lem:prepared-two-scale} bounds
$\mathfrak U_s$ on $h^p$ and $\mathfrak U_s^{-1}$ on $h^{p-1}$,
so the same field estimate holds after pullback. The fixed angular
derivatives and parameter differences use the product rule on the
allocated margins and the same two-scale bounds. The dispersion
identity follows by integration on regular data and by continuity
on the dispersion form domain, which the partial propagators preserve
by Proposition~\ref{prop:csinv-closure} and its \hyperlink{signed-normal-indices}{signed extension in \S\ref*{subsubsec:signed-normal-indices}}.
The bounds on the bracket integral give the asserted extension.
\end{proof}

When we apply this lemma, the estimate for $A^{\rm off}$ in
Proposition~\ref{prop:restart-affine-feed}(ii) and
\eqref{eq:ordinary-match-source} give the assumed ordinary bound for
$R_*$ independently of $S_*$.

\paragraph*{The full update.}
Proposition~\ref{prop:frame-scalar} controls the Hessian of $P\circ\Phi$.
For the flow of $F^2$, Lemma~\ref{lem:restart-dispersion-history}
estimates both the tangential and the normal dispersion increments.
For the remaining flows, the tangential dispersion contributes
$\omega^{(2)}\cdot(y'-y)$, controlled by the action bounds in
\eqref{eq:frame-ordinary-coefficients} and the finite maps in
Table~\ref{tab:split-step}. Of these flows only the translation
$v\mapsto v+c$ generated by $F^1$ changes the normal dispersion.
Its increment is
\[
 \sum_{n\in\mathcal N} n(c_n v_{-n}+v_n c_{-n}+c_n c_{-n}).
\]
Its normal Hessian vanishes. Since $c_{\pm n}=0$ for
$n>|j|_\infty K_\nu$, the dispersion and Gardner multipliers cost
only a fixed power of the cutoff.

With the bounds on the retained diagonal and the primitives fixed,
the strong bound for $P$ and the accumulated chart after one map
satisfies
\begin{equation}\label{eq:frame-full-history}
 M^+\le (1+C_\nu Q_{\rm eff})M
                 +C_\nu O(S_*+q+Q_{\rm eff}).
\end{equation}
The term $S_*$ is needed only for the flow of $F^2$. It bounds
the source remainder before truncation in
Lemma~\ref{lem:restart-dispersion-history} and enters through the
normal propagator and the dispersion increment. For every other map
$U=I$ and the dispersion increment has zero normal Hessian, so we
omit $S_*$. The bound $O\ge1$ covers the additive dispersion cost.
Since $M\ge O_0$ by the convention at the start of this section,
under the bound $O\le2O_0$ we can absorb $C_\nu OQ_{\rm eff}$ into
the multiplicative term.

For $P_\Phi=H\circ\Phi-h_2$, the coefficient
$a_{P_\Phi}(\theta,y,\alpha)=m_{P_\Phi}(\theta,y,0,\alpha)$ in
\eqref{eq:iter-mass-projection} is independent of $w$. At insertion
the term $\mathcal Q a_{P_\Phi}$ thus has mixed normal Hessian
$-a_{P_\Phi}\delta_{nm}$, zero same-sign blocks and zero smoothing
remainder. After composition the multiplier may depend on $w$
(Lemma~\ref{lem:ph-transported-quotient}).
Subsection~\ref{subsec:restart-first-central} treats the contribution
of the projection to $Z$.

\subsection{Quadratic terms produced by translations}

After the cotangent map generated by $F^y$ and the shear $C_y$, the diagonal
is $g_n^0=g_n^{\rm old}\circ\Theta$. The higher-order remainder has zero
normal Hessian at $y=v=\alpha=0$. The scalar and affine translations
move this section, and the affine action shift also depends on $v$.
We use $S$ for the incoming off-diagonal bound, $S_{\rm feed}$ for
the contribution of the translated higher-order terms, and $S_*$ for
the full bound after $B_1,C_1$ and before truncation for $F^2$.

\begin{proposition}[Estimates before and after the quadratic step]
\label{prop:restart-affine-feed}
Fix $p>1/2$ and use the parameter norm \eqref{eq:restart-parameter-norm}
with $\kappa>0$ fixed throughout the iteration.
At the start of the scalar batch, after $F^y,C_y$ and before $F^0$,
write $H=N_2+R_{\rm pert}$ with current retained normal form $N_2$ and
$R^{\rm hi}=(I-\mathcal J)R_{\rm pert}$, the part of weighted degree at least
three ($y,\alpha$ have weight two and $v$ weight one).
For the quadratic source on the zero section, remove the entries of
the normal Hessian corresponding to $v_{-n}v_n$ and subtract the
principal part of the remaining Hessian. Measure the remainder by
the mixed-pair seminorm on the wide strip and, after reflection of
the first index ($\mathsf J e_i=e_{-i}$), by the signed ideal norm
$\mathcal I_{\rho_{\rm sp}}$ on the inner strip. Let $S$ bound the
maximum of these two quantities at the start of this batch.
Assume reality on the real slice, momentum invariance of the
Hamiltonian and all generators, and the full-section identity
\eqref{eq:central-full-section-invariant} for $H-h_2$.
Reserve common relative margins in the action and normal variables
on both domains below.
\begin{enumerate}
\item On the working tube with action radius $r^2$ and normal
radius $r$, assume
$\mathcal E_r^\kappa(R_{\rm pert})\le\epsilon$ in the augmented
norm \eqref{eq:iter-aug-norm}. Weighted Taylor projection bounds
both $\mathcal J R_{\rm pert}$ and $R^{\rm hi}$ by $C_\delta\epsilon$ on
the smaller tube.
\item On the larger $\mathcal A_0$ domain with action radii $A_i\asymp A$
and normal radius $R$, the higher part $R^{\rm hi}$ has the decomposition
\[
 (R^{\rm hi})''[e_{-n},e_m]
 =\widehat c_{\rm hi}(n-m)+\mathcal R^{\rm hi}_{nm},\qquad
 \mathfrak R^{\rm hi}_{nm}:=
       \frac{\mathcal R^{\rm hi}_{nm}}{n^{-1}+m^{-1}}.
\]
The normalized family $\mathfrak R^{\rm hi}$ is bounded and holomorphic
with values in $\ell^\infty$, and has joint norm at most $M$.
Let $O$ bound the principal symbol and the prescribed ordinary
derivatives on the larger domain. Here $r\le R$ and $r^2\le A$.
\item Apply the scalar transformation generated by $F^0=f_0(\theta)$
and then the shear $C_0$. From the updated coefficients determine
the generator $F^1=f(\theta)[v]$, which is linear in $v$.
Both $F^0$ and $F^1$ are independent of $y,\alpha$. For each equation use the
current means, the full signed divisor test and the primitive bounds of
Lemma~\ref{lem:prepared-two-scale}, in the order of
\S\ref{subsubsec:ordered-inner-step}.
At each stage let $q<1$ bound the sizes of the generators used so
far, with $C_\delta q$ small enough for the reserved margins.
For the first estimate include $F^0,C_0,F^1$.
\end{enumerate}

\emph{(i) After the translations and projection.}
With $\Phi_{F^0},\Phi_{C_0},\Phi_{F^1}$ denoting the time-one maps,
put $\Phi_{\rm tr}=\Phi_{F^0}\circ\Phi_{C_0}\circ\Phi_{F^1}$.
All three maps fix $\theta$. Apply the projection $\mathcal P_M$ of
\eqref{eq:iter-mass-projection} to the bounded part of $H\circ\Phi_{\rm tr}$.
On the labels retained for $F^1$, let $g_n^{\rm tr}$ be the reduced
diagonal after this projection, before the test for $B_1$.
Restrict $g_n^0$ to these labels and set
$\Delta_{\rm tr}=\sup_n\|g_n^{\rm tr}-g_n^0\|^\kappa$.

For $D_v^2(R^{\rm hi}\circ\Phi_{\rm tr})|_{y=v=\alpha=0}$ alone,
remove the diagonal and principal part as above. Let $S_{\rm feed}$
be the maximum of the two remainder bounds for this contribution. With
$\Lambda_r=r/R+r^2/A$, on the smaller domains we have
\begin{equation}\label{eq:restart-affine-direct-feed}
 \Delta_{\rm tr}+S_{\rm feed}
 \le C_\delta\bigl(Mq\Lambda_r+\epsilon q\bigr).
\end{equation}
The low-degree terms generated by $R^{\rm hi}$ have ordinary size at most
$C_\delta\epsilon q$.

\emph{(ii) Before the quadratic equation.}
Enlarge $q$ if necessary to include the shears $B_1,C_1$, subject
to the same smallness condition. Let $S_*$ denote the maximum of
the two quantities for the full off-diagonal remainder after these
shears and before Fourier truncation for $F^2$. Then
\begin{equation}\label{eq:restart-affine-prequadratic-source}
 S_*\le(1+C_\delta q)S+
              C_\delta\bigl(Mq\Lambda_r+\epsilon q\bigr).
\end{equation}
Let $H_*$ be the updated symmetric Hessian in the signed normal
variables before truncation. Reflect the first index and remove
the diagonal corresponding to $v_{-n}v_n$ by setting
$A^{\rm off}=\mathsf J H_*-\operatorname{diag}(\mathsf J H_*)$. Thus
$(A^{\rm off})_{ih}=(H_*)_{-i,h}$ for $i,h\in\pm\mathcal N_t$,
$i\ne h$, including the entries corresponding to same-sign squares.
Let $c_{A^{\rm off}}$ denote its principal symbol and $Y_{\rm osc}$
the tangential coefficient with its angular mean subtracted.
On the smaller domains,
\[
 |A^{\rm off}|_\sigma^\sharp+|c_{A^{\rm off}}|_{\sigma,1}\le C_{j,\delta}\epsilon,
 \quad \sigma=0,\rho_{\rm sp},\qquad
 \|Y_{\rm osc}\|^\kappa\le C_\delta\epsilon .
\]
Here $\sigma=0$ refers to the wide strip and $\sigma=\rho_{\rm sp}$
to the inner strip.

\emph{(iii) After the quadratic flow.}
For the quadratic step, enlarge $q$ if necessary to bound the
generator sizes in \eqref{eq:ordinary-match-q} and require
$\epsilon\le q<1$, still with $C_\delta q$ within the reserved margins.
Let $S^+$ denote the same maximum after $F^2,C_2$.
Set $h=e^{-K\sigma_{\rm tail}}$ for the angular loss
$\sigma_{\rm tail}>0$ in estimating the Fourier tail.
Then $S^+\le C_\delta(h+\epsilon)S_*+C_\delta\epsilon q$.
For the change in the angle-dependent diagonal, put
$d_n=g_n^{\rm end}-g_n^0$, with both diagonals restricted to the
final parameter set. Then
\begin{equation}\label{eq:restart-affine-complete-diagonal}
 \sup_n\|d_n\|^\kappa
 \le C_\delta\bigl(\epsilon S+\epsilon q+Mq\Lambda_r\bigr),
 \qquad 0<\epsilon\le1.
\end{equation}
With $C_\nu$ in place of $C_\delta$, the same estimate holds for the
diagonal increment of each batch after transport of its incoming
diagonal. Measure the increments for $F^y,F^0,F^1,F^2$ after
projection and before the tests for $C_y,C_0,B_1,C_2$, respectively.
Each subsequent shear in the batch preserves the projected diagonal
on its retained set.
\end{proposition}

\begin{proof}
After $F^0$ the normal displacement is zero, so
\eqref{eq:central-common-exact-difference} gives $a=0$ and both the
projection $\mathcal P_M$ and the $B$ shear act trivially.
Put $a_0=-(f_0)_\theta$. With
$f[v]=\sum_{n\in\pm\mathcal N_t}f_n v_n$ and $\{v_n,v_{-n}\}=in$,
the map $\Phi_{\rm tr}$ fixes $\theta,\alpha$ and acts by
\begin{equation}\label{eq:restart-affine-exact-map}
 \begin{gathered}
 v'=v+c,\qquad y'=y+\ell v+c_0-\alpha\,\partial_\theta C_0,\\
 c_n=in f_{-n},\qquad \ell=-f_\theta,\qquad
 c_0=-(f_0)_\theta+\tfrac12\ell c .
 \end{gathered}
\end{equation}
Indeed the scalar map shifts $y$ by $a_0$, and the $C_0$
shear adds $-\alpha\,\partial_\theta C_0$. Along the affine flow
$v(\tau)=v+\tau c$, so integration of $\dot y=\ell(v+\tau c)$
gives the term $\tfrac12\ell c$. The generator bounds in
\eqref{eq:ordinary-match-q} and Cauchy's estimate in the angles give
\begin{equation}\label{eq:restart-affine-map-bounds}
 \|c\|_{h^p}^\kappa\le C_\delta rq,\qquad
 \sup_{n\in\mathcal N_t}\|n\ell_{\pm n}\|^\kappa\le C_\delta rq,
 \qquad |c_0|^\kappa\le C_\delta r^2q.
\end{equation}
The second estimate follows directly by differentiating
$c_{-n}=-in f_n$ in $\theta$. The quadratic term in $c_0$ is
$O(r^2q^2)$. The embedding $h^p\hookrightarrow\mathcal A_0$ for
$p>1/2$ gives $\|c\|_{\mathcal A_0}^\kappa\le C_{p,\delta}rq$.

\emph{The new linear term.}
Suppress $\theta$ and list the arguments in the order $(y,v,\alpha)$.
After the scalar translation and $C_0$, the contribution of
$R^{\rm hi}$ to the linear coefficient at $\alpha=0$ is
\begin{equation}\label{eq:restart-affine-refreshed-linear}
 R^{\rm hi}_v(a_0,0,0)-R^{\rm hi}_v(0,0,0)
       =\int_0^1R^{\rm hi}_{vy}(\tau a_0,0,0)a_0\,d\tau.
\end{equation}
The Gardner multiplier gives
$\|R^{\rm hi}_v\|_{h^p}=\|X^v_{R^{\rm hi}}\|_{h^{p-1}}$.
The field bounds on the working tube and Cauchy's estimate in $y$
at radius $r^2$ give
\[
 \|R^{\rm hi}_v\|_{h^p}\le C_\delta r\epsilon,\qquad |R^{\rm hi}_y|\le C_\delta\epsilon,
 \qquad
 \|R^{\rm hi}_{vy}\|_{h^p}\le C_\delta\epsilon/r,
 \qquad |R^{\rm hi}_{yy}|\le C_\delta\epsilon/r^2.
\]
These estimates hold in the joint parameter norm on the translated
section. Since $|a_0|^\kappa\le C_\delta r^2q$,
\eqref{eq:restart-affine-refreshed-linear} has norm at most
$C_\delta r\epsilon q$. The corresponding term linear in $v$ has
augmented norm at most $C_\delta\epsilon q$, including the action
component after an angular loss. Thus the ordinary bound for $F^1$
is independent of the strong source size.

\emph{The translated Hessian.}
Under \eqref{eq:restart-affine-exact-map} a polynomial of weighted
degree at most two retains its normal Hessian, since it is affine
in $y$ and its normal quadratic coefficients are independent of $y$.
On its form domain the retained dispersion likewise changes only by
affine and scalar terms. Thus the incoming diagonal is $g^0$ and
all new quadratic terms before the projection come from $R^{\rm hi}$.
Differentiating at $y=v=\alpha=0$ gives
\begin{align}
 (R^{\rm hi}\circ\Phi_{\rm tr})_{vv}\big|_0
 ={}&R^{\rm hi}_{vv}(c_0,c,0)+R^{\rm hi}_{vy}(c_0,c,0)\ell
       +\ell^{\mathsf T}R^{\rm hi}_{yv}(c_0,c,0)\notag\\
    &+\ell^{\mathsf T}R^{\rm hi}_{yy}(c_0,c,0)\ell.
 \label{eq:restart-affine-fed-hessian}
\end{align}
There is no second-derivative chain term because the map is affine
in $(y,v)$, and no angular chain term because $\theta'=\theta$.

Since $R^{\rm hi}$ has weighted degree at least three,
$R^{\rm hi}_{vv}(0,0,0)=0$. Uniqueness of the principal symbol by the
fixed-shift high-index limit implies
$c_{\rm hi}(0,0,0)=0$ and $\mathfrak R^{\rm hi}(0,0,0)=0$.
On the larger domain, Cauchy's estimate for $\mathfrak R^{\rm hi}$
costs $C_\delta/A$ for an action derivative and $C_\delta/R$ for a
normal derivative. Integration along the segment to $(c_0,c,0)$ gives
\begin{align}
 \|\mathfrak R^{\rm hi}(c_0,c,0)\|^\kappa
 &\le C_\delta M
       \left(\frac{|c_0|^\kappa}{A}
                +\frac{\|c\|_{\mathcal A_0}^\kappa}{R}\right)
 \notag\\
 &\le C_\delta Mq\Lambda_r.
 \label{eq:restart-affine-background-remainder}
\end{align}
In particular the scalar shift alone costs $C_\delta Mr^2q/A$.
Only the displacement of the section enters this estimate.
On the whole larger domain the normalized action shifts include
$O_\delta(qrR/A)$ for $F^1$ and $O_\delta(qR^2/A)$ for $F^2$.
When applying Lemma~\ref{lem:restart-common-feed} on that domain,
we require the displacement bound \eqref{eq:frame-effective-size}
for the partial flows to fit the reserved margins.
At the BO scales this condition in Theorem~\ref{thm:restart-nonlinear}
is verified by the \hyperlink{bo-first-exit}{first-exit argument} following
\eqref{eq:cs-opening-cost-dictionary}.

For two labels use the product inequality in the norm
\eqref{eq:restart-parameter-norm} for the derivative and displacement
in the integral. Compare the derivatives first at a common point,
then vary this point along the segment between the two arguments.
A further Cauchy estimate bounds the contribution of this variation
by $C_\delta M(q\Lambda_r)^2$, absorbed since $q<1$ and $\Lambda_r\le2$.
The same argument applies to the products below. With the radii
and $\kappa$ fixed, these estimates incur no additional factor
$\kappa^{-1}$ or $a^{-2}$.

For the $(-n,m)$ entry, consider the three terms containing $\ell$
in \eqref{eq:restart-affine-fed-hessian}. Write
$R^{\rm hi}_{-n,y}=\partial_{v_{-n}}\partial_y R^{\rm hi}$ and
$R^{\rm hi}_{y,m}=\partial_y\partial_{v_m} R^{\rm hi}$.
The preceding ordinary field estimate bounds each component of $R^{\rm hi}_{vy}$ by
$C_\delta\epsilon/r$, while
$|\ell_{\pm n}|^\kappa\le C_\delta rq/n$. Hence
\begin{align}
 |R^{\rm hi}_{-n,y}\ell_m|^\kappa
       +|\ell_{-n}R^{\rm hi}_{y,m}|^\kappa
   &\le C_\delta\epsilon q(n^{-1}+m^{-1}),\notag\\
 |\ell_{-n}R^{\rm hi}_{yy}\ell_m|^\kappa
   &\le C_\delta\epsilon q^2/(nm)
    \le C_\delta\epsilon q^2(n^{-1}+m^{-1}).
 \label{eq:restart-affine-mixed-pairs}
\end{align}
All coefficients here are evaluated at $(c_0,c,0)$.
Dividing \eqref{eq:restart-affine-mixed-pairs} by $n^{-1}+m^{-1}$
gives a bound $C_\delta\epsilon q$. For fixed $n-m$ the unnormalized
entries tend to zero as $n,m\to\infty$, so these three terms have
zero principal symbol.

The displaced section is equivariant, so the mixed remainder has charge
$d=n-m$. The reserve \eqref{eq:fixed-spatial-ladder} supplies the
spatial weight. With a further angular loss the argument of
\eqref{eq:ordinary-wide-strong} gives exponential decay in $|d|$.
Since $\max(n,m)(n^{-1}+m^{-1})\le 2+|d|$, both weighted Schur sums
converge with the same bound.

The mixed off-diagonal contribution in
\eqref{eq:restart-affine-direct-feed} is thus bounded by
$C_\delta(Mq\Lambda_r+\epsilon q)$.
Apply Lemma~\ref{lem:prepared-one-loss-pullback}
on successively smaller working tubes to the three maps in $\Phi_{\rm tr}$.
Weighted Taylor projection then bounds
$\mathcal J(R^{\rm hi}\circ\Phi_{\rm tr}-R^{\rm hi})$ by
$C_\delta\epsilon q$ in the augmented norm. Its same-sign Hessian
entries have charge $\pm(n+m)$. After an angular loss they gain
$e^{-\delta(n+m)/|j|_\infty}$, which absorbs either index and the
Schur sum. The strip margin in \eqref{eq:fixed-spatial-ladder} gives the corresponding
bound on the inner strip. For the unscaled $\alpha$-derivative, \eqref{eq:restart-affine-exact-map}
gives
\[
 (R^{\rm hi}\circ\Phi_{\rm tr})_\alpha
 =R^{\rm hi}_\alpha\circ\Phi_{\rm tr}
   -(R^{\rm hi}_y\circ\Phi_{\rm tr})\cdot\partial_\theta C_0 .
\]
The additional term costs $C_\delta\epsilon q$ in the joint norm,
since the transported action derivative is bounded by
$C_\delta\epsilon$ and $\|\partial_\theta C_0\|^\kappa\le C_\delta q$.

\emph{Projection and shears.}
By \eqref{eq:central-full-section-invariant}, the symbol of the
incoming low jet of $H-h_2$ has zero spatial mean. Translation
leaves the normal Hessian of this jet unchanged. In \eqref{eq:restart-affine-fed-hessian}
only the first term contributes to the symbol. Thus the projection
$\mathcal P_M$ adds $\mathcal Qa$ with
\[
 a_*(\theta)=a(\theta,0,0)
    =\langle c_{\rm hi}(\theta,c_0,c,0;x)\rangle_x .
\]
Subtracting this mean from the mixed diagonal before multiplying by
$n$ gives, on the labels retained for $F^1$,
\[
 g_n^{\rm tr}-g_n^0=n\mathcal R^{\rm hi}_{nn}(c_0,c,0)
   +n\bigl(R^{\rm hi}_{vy}\ell+\ell^{\mathsf T}R^{\rm hi}_{yv}
                         +\ell^{\mathsf T}R^{\rm hi}_{yy}\ell\bigr)_{-n,n}.
\]
Since $n(n^{-1}+n^{-1})=2$,
\eqref{eq:restart-affine-background-remainder}--\eqref{eq:restart-affine-mixed-pairs}
give the bound for $\Delta_{\rm tr}$ in
\eqref{eq:restart-affine-direct-feed} before the $B_1$ test.

The diagonal test in \eqref{eq:iter-principal-ordinary} applied to
$\mathcal J(R^{\rm hi}\circ\Phi_{\rm tr}-R^{\rm hi})$ gives
$\|a_*\|^\kappa\le C_\delta\epsilon q$, as in
\eqref{eq:central-common-feed-proved}. By \eqref{eq:iter-mass-projection},
the low correction $\mathcal J(\mathcal Qa)=\mathcal Qa_*$ has
mixed normal Hessian $-a_*I$, zero smoothing remainder and
$\alpha$-derivative $a_*$. Its augmented norm is at most
$C_\delta\epsilon q$ after an angular loss. Both $B_1$ and $C_1$
preserve weighted degree. On the labels passing the $B_1$ test,
$B_1$ composes the normal Hessian on the zero section with
$\theta\mapsto\theta-jB_1$. This fixes each $g_n^{\rm tr}$ pointwise
by zero spatial charge. On the labels passing the next test, $C_1$
fixes the whole slice $\alpha=0$.

Restricting either the inherited or the newly generated off-diagonal
remainder to the smaller domain cannot increase its norm. For either
remainder $\mathcal R$, an angle substitution $\Theta=\Id+u$
(here $u=-jB_1$) adds
\[
 \mathcal R\circ\Theta-\mathcal R=\int_0^1 (\partial_\theta\mathcal R)\circ(\Id+tu)\,u\,dt .
\]
On the wide strip, Cauchy's estimate in the angles bounds the mixed-pair
seminorm of this increment by $C_\delta q$ times that of the incoming remainder. On the inner strip, the
angular Wiener algebra inequality gives the same bound, using the reserved margin for
$u$ and taking the signed weighted Schur sums. Parameter differences
of the integral obey the same estimate by one further Cauchy loss.
Removing the diagonal after reflection is contractive in both norms.
Adding the translation contribution from \eqref{eq:restart-affine-direct-feed} proves
\eqref{eq:restart-affine-prequadratic-source}.

\emph{The source before truncation.}
Before $F^2$ the inherited quadratic jet has ordinary
field size $C_\delta\epsilon$. The scalar and affine translations add
at most $C_\delta\epsilon q$. The projection removes the spatial mean,
and the two shears preserve this ordinary bound on a smaller domain.
The retained dispersion adds no quadratic source in these batches.
Let $R^{\rm off}$ be the quadratic source for $F^2$ before Fourier
truncation and put $\epsilon_{\rm off}=\mathcal E_r^\kappa(R^{\rm off})$
on the input tube for this equation. The rotation average in the induction
following Table~\ref{tab:split-step} is bounded in the augmented norm,
so subtracting the diagonal gives
$\epsilon_{\rm off}\le C_\delta\epsilon$.

By \eqref{eq:ordinary-match-entry}, the entries of $A^{\rm off}$ are
bounded by $C_\delta\epsilon_{\rm off}$. After the strip losses
following \eqref{eq:ordinary-wide-strong}, the momentum estimate and
\eqref{eq:fixed-spatial-ladder} give
\[
 |A^{\rm off}|_\sigma^\sharp+|c_{A^{\rm off}}|_{\sigma,1}
 \le C_{j,\delta}\epsilon_{\rm off},\qquad \sigma=0,\rho_{\rm sp}.
\]
On the wide strip the mixed remainder has $\mathcal I_0$ norm at
most $C_{j,\delta}S_*$, and the blocks corresponding to same-sign
monomials have $\mathcal I_0$ norm at most $C_{j,\delta}\epsilon$.
The signed ideal norm on the inner strip is already bounded by $S_*$.

At the start of the scalar batch the oscillatory
part of $H_y|_0$ is $O_\delta(\epsilon)$ by hypothesis~1.
The two translations and the projection change $H_y|_0$ by
$O_\delta(\epsilon q)$, as in the proof of
Lemma~\ref{lem:restart-actual-frequency-feed}. Since $C_1$ fixes
$\alpha=0$, we have $Y_{\rm osc}=Y_B-\av{Y_B}$. Equation~\eqref{eq:central-YB}
and $\|\partial_\theta B_1\|^\kappa\le C_\delta q$ therefore give
$\|Y_{\rm osc}\|^\kappa\le C_\delta\epsilon$.

Thus the ordinary bounds for $A^{\rm off}$, its symbol and
$Y_{\rm osc}$ are independent of $S_*$.

\emph{The quadratic flow.}
For part~(iii), Fourier truncation preserves the preceding bound
for the matrix and symbol on both strips. Since
$\epsilon_{\rm off}\le\epsilon_{F^2}$, we choose $T_{F^2}^{\rm inv}$
in \eqref{eq:ordinary-match-q} to cover the conversion on both strips
and the inverse cost in Proposition~\ref{prop:csinv-closure}, so that
\[
 T^{\rm quad}_{\delta_{\rm C}}C_{j,\delta}\epsilon_{\rm off}
 \le T_{F^2}^{\rm inv}\epsilon_{F^2}=q_{F^2}\le q .
\]
This choice also includes the cutoff factor in
\eqref{eq:ordinary-match-source}. For the full source in the Lie
integral we use $C_{j,\delta}\epsilon_{\rm off}\le C'_{j,\delta}\epsilon$.

The residual $Y_{\rm osc}(\theta)\cdot y$ contributes a normal
quadratic term. For $F^2$ write the time-one action shift as
$\tfrac12 v^{\mathsf T}L_i v$ in component $i$. By the integral
following \eqref{eq:frame-ideal}, $L_i=2Q_{2,i}$.
The contribution of this residual to the normal Hessian is
$D_{\rm osc}=\sum_i(Y_{\rm osc})_i L_i$. The other scalar, central and affine
residuals retain their normal degrees, and the higher-order remainder keeps
weighted degree at least three.

The bound on the reflected action Hessian gives $|\mathsf J L_i|_{\mathcal I_\sigma}\le C_\delta q$ at weight
$\sigma=0$ on the wide strip and $\sigma=\rho_{\rm sp}$ on the inner strip,
since $\rho_{\rm sp}<\rho_0$. Summing against $(Y_{\rm osc})_i$
gives $|\mathsf J D_{\rm osc}|_{\mathcal I_\sigma}\le C_\delta\epsilon q$,
including parameter differences by the product inequality.
For all signed indices $i,h$, the weight-zero ideal bounds
$\|(D_{\rm osc})_{ih}\|^\kappa/(|i|^{-1}+|h|^{-1})$. In particular,
$\sup_n n\|(D_{\rm osc})_{-n,n}\|^\kappa\le C_\delta\epsilon q$.
Thus extracting the coefficients of $v_{-n}v_n$ adds at most this
amount to the normalized diagonal, and the off-diagonal part
has the same strong bound.

Apply \eqref{eq:csinv-recur} and its
\hyperlink{signed-normal-indices}{signed extension in \S\ref*{subsubsec:signed-normal-indices}} on both strips.
By the estimates following \eqref{eq:ordinary-wide-strong}, the
Fourier tail costs at most $C_\delta hS_*$ in the mixed-pair
seminorm on the wide strip and in the full signed ideal on the
inner strip. On the wide strip the same-sign blocks enter the
mixed estimate only through nonlinear products, at cost
$C_\delta\epsilon q$. The tail has zero diagonal. Including
$D_{\rm osc}$, the diagonal increment before the $C_2$ test
is therefore at most $C_\delta(\epsilon S_*+\epsilon q)$.
Since the flow of $F^2$ preserves $v=0$, the projection $\mathcal P_M$ and $B$ shear
act trivially by \eqref{eq:central-common-exact-difference}.
The terminal $C_2$ shear fixes $\alpha=0$. Thus the off-diagonal
bound at the end of the step is
\begin{equation}\label{eq:frame-updated-contraction}
 S^+\le C_\delta(h+\epsilon)S_*+
                                      C_\delta\epsilon q.
\end{equation}
Adding the contribution of the translations, substituting
\eqref{eq:restart-affine-prequadratic-source}, and using
$\epsilon,q\le1$ proves
\eqref{eq:restart-affine-complete-diagonal}. For the scalar batch
alone, \eqref{eq:restart-affine-background-remainder} with
$c=0$, $\ell=0$ and $c_0=a_0$ bounds the reduced diagonal
increment before the $C_0$ test by $C_\delta Mr^2q/A$. For the affine
increment restrict the diagonal after $C_0$ to the labels retained for $F^1$ and subtract
it from $g_n^{\rm tr}$. Comparing both values with $g_n^0$ and using
\eqref{eq:restart-affine-direct-feed} gives the batchwise bound there.
For the cotangent map the increment after transport is zero even
before the $C_y$ test, since the normal variables are fixed and
the actions transform linearly.
\end{proof}

For the normal propagator of $F^2$, Proposition~\ref{prop:csinv-closure}
and its \hyperlink{signed-normal-indices}{signed extension in \S\ref*{subsubsec:signed-normal-indices}} give $E\le C_\delta(S_*+q)$ for the
remainder bound in \eqref{eq:frame-map-symbol}.

For the off-diagonal source, substituting
\eqref{eq:restart-affine-prequadratic-source} into
\eqref{eq:frame-updated-contraction} and using $q,\epsilon,h\le1$
gives the bound in terms of the data at the start of the scalar batch,
\begin{equation}\label{eq:frame-source-recurrence}
 S^+\le C_\delta\left[
 (h+\epsilon)S+(h+\epsilon)Mq\Lambda_r+\epsilon q\right].
\end{equation}
The proof of Theorem~\ref{thm:restart-nonlinear} absorbs the displacement
term $C_\nu OMq\Lambda_r$ arising from $S_*$ in
\eqref{eq:frame-full-history} and accounts
for the factor $q_\nu/A$ from the $\alpha$-derivative of the shears.

\subsection{The first central derivative in polar coordinates}
\label{subsec:entry-central-polar}

We now use the Cartesian preparation to obtain the initial bounds at
site $t$. The first task is to control the unscaled $\alpha$-derivative
through the polar change of variables and the two entry shears.
Subsection~\ref{subsec:entry-primitives-cuts} then estimates the
normal frequencies and their primitives on the initial parameter sets.
In the polar chart \eqref{eq:prep-polar}, $\Theta=(\theta_{\rm old},\phi)$
denotes the enlarged angle vector and $w$ the remaining normal variables.
Let $d$ be the number of old angles and write $j^+=(j_{\rm old},t)$
and $Y=(y,Y_t)$.
The normalized action deviations are $\widehat y_i=Y_i/A_i$, with
$tY_t=v_tv_{-t}-\rho$.
Passing to polar coordinates at $t$ can cost a factor $O_t(a^{-1})$
in a derivative with respect to $Y_t$. In the formula for the
$\alpha$-derivative after the first shear, this derivative is
multiplied by $B_\phi=O_t(a)$.

\begin{proposition}[Uniform bounds in polar coordinates and after the initial shears]
\label{prop:restart-ordinary-entry}
Fix the old stage, the selected site $t$ and the parameter weight
$\kappa>0$. Assume the Cartesian preparation hypotheses of
Theorem~\ref{thm:prep-opening}, including the Sobolev bounds at exponent
$p>3/2$ (denoted by $s$ in Section~\ref{sec:finite-preparation})
and the fixed central margin after preparation. Use the scales and
defect bound of Corollary~\ref{cor:prep-opening-scales}. Assume also
that on the fixed Wiener domain the Cartesian defect $E$ belongs to the class
$\mathcal C$ of Definition~\ref{def:global-scalar}, with its scalar,
spatial symbol and normalized mixed Hessian remainder bounded by $\delta_{\rm old}$ in the
old parameter norm, including the prescribed derivatives in the finite
variables and the unscaled derivatives with respect to $\alpha$ on
fixed smaller products.

For each eligible stopping index $N$ of the preceding iteration, use
the metric $d_a$ and weight $\kappa$ of \eqref{eq:restart-parameter-norm}
on the prepared product $\omega_N(E_{t,N})\times[a^2,2a^2]$.
We compare labels within this product or a retained subset of it.
On the larger domains take $A_i\asymp R_\alpha\asymp A$ and fix the
radius $R$ for the remaining normal variables inside the prepared
Cartesian domain. In polar coordinates, $P=H-h_2$ denotes the bounded
extension from $\mathcal A_0\cap h^{1/2}$ to the Wiener domain.

For each such $N$ satisfying the defect bound, $P$ and $P_\alpha$
are bounded on the larger Wiener domain, and their normal vector
fields are bounded from the ball in $h^p$ to $h^{p-1}$. These bounds
are uniform for sufficiently small $a$. They also hold for normalized
derivatives in the finite variables through order $m+1$ for $P$
and $m$ for $P_\alpha$, as specified at the start of
Section~\ref{sec:nonlinear-frame}. These bounds persist
under the projection $\mathcal P_M$ of \eqref{eq:iter-mass-projection}.

Before the projection, let $a_*$ denote the spatial mean of the principal
symbol on $Y=w=\alpha=0$ and write $H_Y|_0=\omega_1+Y_1$, where
$\omega_1=\langle H_Y|_0\rangle_\Theta$ and $Y_1$ is the oscillatory
part of $H_Y|_0$. On the product,
$\|a_*\|^\kappa\le C_t a$, $\|Y_1\|^\kappa\le C_t\epsilon_0$ and
$\|\omega_1\|^\kappa\le C_t$, with $\epsilon_0=C_t'r_0$.

Fix $\gamma_{\rm sc}>0$ and positive angular margins for the two
entry shears before choosing $a$. Write $\xi=(k,\ell)$ for the enlarged
angular Fourier index, with $k$ the old index and $\ell$ the new one.
On the labels satisfying the scalar test
\[
 |\xi\cdot\omega_1|\ge\gamma_{\rm sc}\langle \xi\rangle^{-\tau}
 \qquad (\xi\ne0,\ \xi\cdot j^+=0),
\]
the shears $B$ and $C$ preserve the scalar and field bounds on
the reserved smaller domains, with $\|B_\Theta\|^\kappa\le C_ta$ and
$\|C_\Theta\|^\kappa\le C_t\epsilon_0$. The constants are uniform over
indices $N$ satisfying the defect bound when the Cartesian bounds, radii
and margins, the preparation inverse estimates and the inverse
frequency-chart bounds are uniform in $N$. The constants may depend
on the fixed weights, threshold and angular margins.
\end{proposition}

\begin{proof}
Theorem~\ref{thm:prep-finite} bounds the defect-free scalar $Q^{(6)}$
and its vector field after Cartesian preparation. The transported
defect $E\circ\chi$ has scalar, symbol and normalized mixed remainder
of size $O_t(\delta_{\rm old})$ by
Proposition~\ref{prop:global-scalar-pullback}. The same bound holds
for its vector field by the hypothesis on $E$ and
Corollary~\ref{cor:gen-ordinary-initialization}.
Cauchy's formula on the fixed central disk gives the corresponding
bounds for the derivative with respect to $\alpha_{\rm old}$.

For the fixed site $t$, take any sufficiently small $a$ and any
eligible $N$ satisfying the defect bound. For $\rho\in[a^2,2a^2]$ we have
\[
 v_{\pm t}=\sqrt{\rho+tY_t}\,e^{\pm i\phi},\qquad
 A\asymp_t a^2/t,\qquad R_\alpha\asymp_t A.
\]
Choose $c$ with $b_{\max}c_{\rm pol}<c<1/2$.
For $|tY_t|\le ca^2$ and $\operatorname{dist}(p_{\rm new},[1,2])<1/4$,
where $p_{\rm new}=\rho/a^2$, the domain estimates following
\eqref{eq:prep-polar} give $\operatorname{Re}(\rho+tY_t)>a^2/4$
and keep $\alpha_{\rm old}=\rho+\alpha$ in the common Cartesian
central disk of Theorem~\ref{thm:gen-dispersion-history}. Cauchy's estimate in
$p_{\rm new}$ and the Cartesian old-parameter bounds give the estimates
below in the weighted product parameter norm.
Let $G$ denote the polar pullback of one of these Cartesian coefficients,
measured in the scalar norm or the $h^{p-1}$ norm for the normal field.
Holding $(\rho,\alpha)$ fixed when differentiating in $Y_t$, we have
\begin{equation}
 \|\partial_{Y_t}G\|\le C_t/a,
 \qquad A^k\|\partial_{Y_t}^kG\|\le C_{t,k}.
 \label{eq:restart-polar-central}
\end{equation}
On this disk,
\[
 \partial_{Y_t}^k\sqrt{\rho+tY_t}
 =t^k\Bigl(\tfrac12\Bigr)_{\underline{k}}
        (\rho+tY_t)^{1/2-k}=O_k(t^k a^{1-2k}).
\]
Multiplying by $A^k$ leaves $O_{t,k}(a)$ for $k\ge1$.
Every chain-rule term with $h$ derivatives in $v_t,v_{-t}$ thus
gains $a^h$ after normalization. Each term in the estimate for the
unscaled derivative $\partial_{Y_t}G$ has $h\ge1$. Removing the
weight $A$ from this derivative leaves a bound of
$O_t(a/A)=O_t(a^{-1})$. Thus for each prescribed multi-index $\lambda$
and derivative order $l$,
\begin{equation}\label{eq:restart-polar-first-jet}
 \left\|A^{|\lambda|}R_\alpha^l
 \partial_Y^\lambda\partial_\alpha^l
       \bigl(\partial_{Y_t}G\bigr)\right\|
 \le C_{t,\lambda,l}a^{-1}.
\end{equation}
The same chain rule applies to the field because the chart fixes the
remaining normals. At fixed $\rho$, the unscaled $\alpha$-derivative is
$\partial_\alpha=\partial_{\alpha_{\rm old}}$.

Write $m(\Theta,Y,\alpha)=m_P(\Theta,Y,0,\alpha)$ for the spatial
mean of the prepared principal symbol at $w=0$, and set
$a_*=m(\Theta,0,0)$.
At $y=v_t=v_{-t}=w=\alpha_{\rm old}=0$, hold the old angle and label
fixed. In the prepared identity \eqref{eq:prep-exact-normalform},
the $Z_h$ and $R_{\rm low}$ start at total weight at least three,
and $\mathcal J_{\rm rem}R_{\rm high}=0$. Thus the mixed normal
diagonal of $Q^{(6)}$ there is that of $N_2-h_2$ in
\eqref{eq:prep-baseline}, namely $(\Omega_n-n^2+\vartheta_n)/n$.
It tends to zero in the old parameter norm. By \eqref{eq:global-mixed}
its limit is the spatial mean of the defect-free principal symbol.
On the polar zero section $Y=w=\alpha=0$, the displacement $(v_t,v_{-t},\alpha_{\rm old})$
and its derivative with respect to $p_{\rm new}$
are $O_t(a)$. Integrating the Cartesian derivative of the symbol mean
from the center gives $O_t(a)$ also in old-label differences, by the
fixed-domain bounds for that derivative. The transported defect adds
$O_t(\delta_{\rm old})$ in the same norm. Hence
$\|a_*\|^\kappa\le C_t(a+\delta_{\rm old})\le C_ta$. The projection
$\mathcal P_M$ adds $\mathcal Qm$, where
$\mathcal Q=\alpha-j^+\cdot Y-\sum_n w_nw_{-n}$. Its unscaled
$\alpha$-derivative is $m+\mathcal Q m_\alpha$. The fixed Cartesian disk
bounds $m_\alpha$, and $\mathcal Q$ and its normal field
are bounded on the larger domains. The product rule and
\eqref{eq:restart-polar-first-jet} therefore give the same bounds
after projection, including the $O_t(a^{-1})$ bound for $\partial_{Y_t}$.

Since $(N_a)_Y|_0$ is independent of $\Theta$, \eqref{eq:prep-P1} of
Theorem~\ref{thm:prep-opening} and Corollary~\ref{cor:prep-opening-scales}
give $\|Y_1\|^\kappa\le C_t r_0$ independently of any later increase in $C'_t$.
To compute $\omega_1$, set $w=0$
in the full prepared Hamiltonian before the projection and average over the
old angles and the new angle $\phi$. Averaging in $\phi$ retains only
equal powers of $v_t,v_{-t}$. The surviving terms are powers of
$r_t=v_tv_{-t}$, so the averaged scalar $b(y,r_t,\alpha_{\rm old})$ is
analytic in $r_t$ on a disk independent of $a$. With the old parameter
understood, on the zero section we have
\[
 (\omega_1)_i=b_{y_i}(0,\rho,\rho)\quad(i\ {\rm old}),\qquad
 (\omega_1)_t=t b_{r_t}(0,\rho,\rho).
\]
The derivative $\partial_{Y_t}$ is taken at fixed $\rho,\alpha$, hence
at fixed $\alpha_{\rm old}$. On the zero section, varying $\rho$
changes both $r_t$ and $\alpha_{\rm old}$. Thus
$\partial_\rho(\omega_1)_t=t(b_{r_t r_t}+b_{r_t\alpha_{\rm old}})(0,\rho,\rho)$.
Cauchy's estimates on the fixed Cartesian domains bound the derivatives
of $b$ and their old-parameter differences, giving $\|\omega_1\|^\kappa\le C_t$.

Now restrict to the labels retained by the scalar test. Taking
differences at two such labels gives
$\Lip_{d_a}((\xi\cdot\omega_1)^{-1})\le
\gamma_{\rm sc}^{-2}\langle \xi\rangle^{2\tau}|\xi|_1\Lip_{d_a}(\omega_1)$
for $\xi\ne0$ with $\xi\cdot j^+=0$. The first angular margin absorbs
the polynomial in $|\xi|_1$, so \eqref{eq:central-B-equation} gives
$\|B_\Theta\|^\kappa\le C_ta$. Since $A_i\asymp R_\alpha\asymp A$,
\eqref{eq:central-B-map} gives an action displacement $O_t(Aa)$
and an angle displacement $O_t(a)$. These fit the reserved polar
margins, and the normal radius is unchanged.
We apply the chain rule \eqref{eq:restart-full-central} with the
sharper polar bound \eqref{eq:restart-polar-first-jet}.
For either shear $\Phi$, write the incoming Hamiltonian as $h_2+P$.
The shear fixes $w$ and its finite outputs are independent of $w$, so
$h_2\circ\Phi-h_2=\omega^{(2)}\cdot(Y'-Y)$ on the form domain, where
$\omega^{(2)}$ is the finite dispersion vector. The right-hand side
extends to the larger domain. Its $\alpha$-derivative is bounded
and its normal field and Hessian vanish. For the shear $\Phi_B$,
differentiation of $P\circ\Phi_B$ adds
$-B_\Theta\cdot(P_Y\circ\Phi_B)$ to $P_\alpha\circ\Phi_B$.
Before this shear the old-action derivatives of $P$ are $O_t(1)$
by Cartesian Cauchy estimates and the product rule for the projection.
The term involving $\partial_{Y_t}P$ is $O_t(a\,a^{-1})=O_t(1)$ by
\eqref{eq:restart-polar-first-jet}, also for the normal field.
Since $D_Y Y'=I+B_\Theta (j^+)^{\mathsf T}$, each first action derivative
of the new bounded part is $O_t(a^{-1})$. The same estimate holds
after the prescribed normalized finite-variable derivatives on the
smaller domains, by \eqref{eq:restart-polar-first-jet} and the
comparability of $A_i$ and $R_\alpha$.

Before the projection, $(N_a)_\alpha$ is constant, so the central
oscillation on the section $Y=w=\alpha=0$ comes from $P_{a,r}$.
By \eqref{eq:prep-P1} and Corollary~\ref{cor:prep-opening-scales}
its joint norm is $O_t(r_0)$ on the smaller strip. The projection and
the $B$ shear add $-\osc_\Theta(Y_1\cdot B_\Theta)$ to this oscillation by
\eqref{eq:central-cB}. Hence, on the retained labels,
\[
 \|\osc_\Theta c_B\|^\kappa
 \le C_t(1+a)r_0 .
\]

The right-hand side of \eqref{eq:central-C-equation} has zero
spatial charge. On its Fourier support the provisional frequency
$\omega_B=\omega_1-j^+\langle a_*\rangle$ satisfies
$\xi\cdot\omega_B=\xi\cdot\omega_1$. Thus the same scalar test
applies, and the second angular margin gives
$\|C_\Theta\|^\kappa\le C_t r_0$. The action shift is
$O_t(Ar_0)$, and the action-derivative term in the unscaled
$\alpha$-derivative costs $O_t(r_0/a)=O_t(r_0^{4/7})$.
This proves the bounds after both shears.
\end{proof}

\subsection{Initial diagonal primitives and the two nonresonance tests}
\label{subsec:entry-primitives-cuts}

The conjugation in \eqref{eq:csinv-gauge} makes the inverse estimate
depend exponentially on the norms of the primitives of the oscillatory
normal frequencies. On the prepared product we first test the
scalar divisors. On the labels that pass this test we perform both
entry shears and construct the primitives. We then test the full
signed family \eqref{eq:csinv-signed-family}, including the scalar
divisors, at the updated means and restrict the primitives to the
labels that pass this second test.

\begin{lemma}[Bounds for the initial normal frequencies and their primitives]
\label{lem:restart-primitive-entry}
Fix the incoming stage, the selected site $t$, and common Cartesian
radii, bounds and pre-entry margins. For each eligible stopping index
$N$ of the preceding iteration, apply the finite Cartesian preparation
to the approximation at $N$ on its own retained parameter set.
Let $P$ be the bounded part of the prepared Hamiltonian, including
the transported old defect. Assume that at each such index
\[
 P''[e_{-n},e_m]=\widehat c(n-m)+\mathcal R_{nm},\qquad
 \sup_{n,m}\left\|\frac{\mathcal R_{nm}}{n^{-1}+m^{-1}}\right\|
       \le M_{\rm ent},
\]
with uniform bounds also for the Cartesian derivatives and differences
between all pairs of old parameters on the common smaller domains.
Assume the hypotheses on the parameter product in
Proposition~\ref{prop:restart-ordinary-entry}.

Before choosing $a$ or the preceding stopping index, fix
$\gamma_{\rm sc},\gamma_{\rm ent},\kappa>0$ and the angular margins.
Choose a strip of width $s_e$ inside the domains of both shears
such that the Cartesian coefficients, after composition with the
polar chart, are bounded on a strip of width $s_e+h$, $h>0$.
Choose $0<\delta_{\rm ent}<s_e/2$ with
$s_*+a_{\mathrm{sp}}|j^+|_1<s_0\le s_e-\delta_{\rm ent}$ for
Proposition~\ref{prop:iter-positive-strip}.

For each sufficiently small $r_0$, set $a=r_0^{3/7}$ and take any
eligible $N$ satisfying the defect bound
$\delta_{{\rm old},N}\le c_t r_0^3$ of Corollary~\ref{cor:prep-opening-scales}.
Let $D_{\rm prep}=\omega_N(E_{t,N})\times[a^2,2a^2]$
and let $D_{\rm sc}\subseteq D_{\rm prep}$ be a retained set on
which the scalar test of Proposition~\ref{prop:restart-ordinary-entry}
holds at threshold $\gamma_{\rm sc}$. On $D_{\rm sc}$ let $H_0$ be the
Hamiltonian after the projection $\mathcal P_M$ and both shears.
Write $|_0$ for evaluation at
$Y=w=\alpha=0$, and put $\omega_0=\langle (H_0)_Y|_0\rangle_\Theta$.
For each positive remaining site retain the full coefficient of
$w_nw_{-n}$ on this section. As in \eqref{eq:iter-frozen-N}, its
associated frequency is $n^2+g_{0,n}$, where
\[
 g_{0,n}=n\bigl((\partial_{w_{-n}}\partial_{w_n}H_0)|_0-n\bigr).
\]
Use the weighted angular Wiener norm on the strip of width $s_e$
for $g_{0,n}$ and the unweighted Lipschitz seminorm in $d_a$ for
$\omega_0$. There are constants $G_{\rm ent},W_{\rm ent}$ such that
\begin{align}
 \sup_n\|g_{0,n}\|_{s_e}^{\kappa}&\le G_{\rm ent},\notag\\
 \sup|\omega_0|_\infty+\operatorname{Lip}_{d_a}\omega_0
       &\le W_{\rm ent}.
 \label{eq:restart-primitive-entry-data}
\end{align}
Let $N_0$ consist of the retained energy, the constant tangential
and central means, and the full angle-dependent normal diagonal on
the zero section. On the initial working strip of width $s_0$,
the remainder $R_0=H_0-N_0$ satisfies
\begin{equation}\label{eq:restart-repaired-entry}
 \mathcal E_{r_0}^{\kappa}(R_0)+
 \mathcal E_{8r_0}^{\kappa}(R_0)\le C_t r_0 .
\end{equation}
Under the common bounds of Definition~\ref{def:cs-stage}, the constants are uniform over all such pairs $(r_0,N)$.

On $D_{\rm sc}$, each $g_{0,n}-\bar g_{0,n}$
has a unique zero-mean primitive of zero spatial charge satisfying
\[
 \omega_0\cdot\partial_\Theta\beta_{0,n}=g_{0,n}-\bar g_{0,n},
 \qquad \bar g_{0,n}=\langle g_{0,n}\rangle_\Theta,\qquad
 \langle\beta_{0,n}\rangle_\Theta=0 .
\]
On $D_{\rm sc}$ the bound \eqref{eq:restart-primitive-entry-bound}
below holds with $\gamma_{\rm sc}$ in place of $\gamma_{\rm ent}$.
Let $D_{\rm ent}\subseteq D_{\rm sc}$ be any subset on which the
signed divisors for $(\omega_0,\bar g_0)$ satisfy
\eqref{eq:csinv-signed-family} with lower bound
$\gamma_{\rm ent}\langle\xi\rangle^{-\tau}$. The restriction of
the same primitive to $D_{\rm ent}$ satisfies
\begin{equation}\label{eq:restart-primitive-entry-bound}
 \sup_n\|\beta_{0,n}\|_{s_e-\delta_{\rm ent}}^{\kappa}
 \le C\delta_{\rm ent}^{-(2\tau+1)}
       \bigl(\gamma_{\rm ent}^{-1}
          +\kappa\gamma_{\rm ent}^{-2}W_{\rm ent}\bigr)
       G_{\rm ent}=:B_0.
\end{equation}
Both bounds can be fixed before choosing the amplitude or the
preceding stopping index.
\end{lemma}

\begin{proof}
Let $\widehat H$ be the prepared Hamiltonian in polar coordinates
before the projection $\mathcal P_M$ and the two shears. On
$D_{\rm prep}$ write $\widehat H_Y|_0=\omega_1+Y_1$ as in
Proposition~\ref{prop:restart-ordinary-entry}.
Evaluate $\mathcal R_{nn}$ on the polar zero section.
Before projection the coefficient of $w_nw_{-n}$ is
$n+a_*+\mathcal R_{nn}$, where $a_*=\widehat c(0)|_0$ is the spatial
mean of the principal symbol. The projection changes this coefficient
to $n+\mathcal R_{nn}$, so the frequency correction on the prepared
product is
\begin{equation}\label{eq:restart-entry-diagonal-remainder}
 g_n=n\mathcal R_{nn},\qquad
 \sup_n\|g_n\|\le2M_{\rm ent}.
\end{equation}
The strip supremum bound uses $n(n^{-1}+n^{-1})=2$. The coefficient
includes the contributions of $R_{\rm low}$ and the transported
defect. The diagonal Hessian of $R_{\rm high}$ vanishes here since
$\mathcal J_{\rm rem}R_{\rm high}=0$ in the decomposition
\eqref{eq:prep-exact-normalform}.

On $D_{\rm sc}$ both shears fix $w$, their finite outputs are
independent of $w$, and their action shifts vanish on the section.
The $B$ shear shifts the angles along $j^+$, and translation
invariance gives $j^+\cdot\partial_\Theta g_n=0$. The $C$ shear
fixes the angles. Hence $g_{0,n}=g_n$ on $D_{\rm sc}$.

On the section $a^2\partial_\rho v_{\pm t}=O_t(a)$ and
$a^2\partial_\rho\alpha_{\rm old}=a^2$. The Cartesian
derivative bounds therefore give a uniform bound for
$a^2\partial_\rho g_n$ in \eqref{eq:restart-entry-diagonal-remainder}.
The inverse of the old frequency chart has a
uniform Lipschitz bound, and changing the old parameter weight to
$\kappa$ costs a fixed factor. Passing from the strip supremum at
width $s_e+h$ to the angular Wiener norm at $s_e$ costs at most
$\sum_{\xi\in\mathbb Z^{d+1}}e^{-h|\xi|_1}$ for both values and
parameter differences.
This proves the diagonal bound in \eqref{eq:restart-primitive-entry-data}.

On $D_{\rm prep}$ set $F=\omega_1-j^+\langle a_*\rangle$,
the provisional mean $\omega_B$ of Section~\ref{sec:ordinary-correction}.
On $D_{\rm sc}$ use the bounds for
$a_*,Y_1$ and the two shears
from Proposition~\ref{prop:restart-ordinary-entry} to estimate the
augmented norm on the working and auxiliary Sobolev tubes,
$r=r_0,8r_0$.
With $S_w=\sum_n r_n$, $\mathcal Q=\alpha-j^+\cdot Y-S_w$, and
$c_1=\langle\widehat H_\alpha|_0\rangle$, write
\[
 \widehat H=e+\omega_1\cdot Y+c_1\alpha+
      \sum_n(n+g_n(\Theta)/n)r_n +a_*S_w+R .
\]
Here $e$ is the section energy mean and $r_n=w_nw_{-n}$.
To obtain $R$ from $P_{a,r}$ in Theorem~\ref{thm:prep-opening},
subtract the angular means of its constant and linear terms in
$(Y,\alpha)$ at $w=0$ and the full normal diagonal on the section. By
Corollary~\ref{cor:prep-opening-scales}, $P_{a,r}$ has augmented
norm $O_t(r_0)$ on both tubes with fixed relative margins.
Its action and central derivatives bound the mean affine coefficients.
Let $p_n$ be the coefficient of $w_nw_{-n}$ in $P_{a,r}$ alone,
evaluated on the section. Cauchy's estimate in $w$ gives
$\|D_wX^w_{P_{a,r}}|_0\|_{h^p\to h^{p-1}}\le C_t r_0$.
The corresponding diagonal entry is $in p_n$. Since
$n\|e_n\|_{p-1}/\|e_n\|_p\asymp1$, this gives
$\sup_n\|p_n\|^\kappa\le C_t r_0$, including parameter differences.
Here the field estimate controls the unscaled coefficient $p_n$.
The bound on $n\mathcal R_{nn}$ in \eqref{eq:restart-entry-diagonal-remainder}
uses the normalized mixed remainder after projection.
The action component of the diagonal term is bounded using one
fixed angular Cauchy margin and $\sum_n|r_n|\le C\|w\|_p^2$. Thus
$\mathcal E_r^\kappa(R)=O_t(r_0)$ for both radius choices.

For the projection coefficient $m(\Theta,Y,\alpha)$ at $w=0$, put
$\Delta m=m-a_*$. The polar chart maps both tubes, with the reserved
margins, into the fixed smaller Cartesian domain. There the prepared symbol has
bounded derivatives in $\alpha$ and the old actions. The polar substitution
gives $\partial_{Y_t}m=O_t(a^{-1})$. Consequently
$\Delta m=O_t(r^2/a)$, $\partial_\alpha m=O_t(1)$ and
$\partial_Ym=O_t(a^{-1})$ on both tubes, including weighted
parameter differences. Since $\mathcal Q=O_t(r^2)$ and $a_*$ is
independent of $Y$, the angle component satisfies
\[
 X^\Theta_{\mathcal Q\Delta m}=\partial_Y(\mathcal Q\Delta m)
 =-j^+\Delta m+\mathcal Q\,\partial_Ym=O_t(r^2/a).
\]
After a fixed angular loss the scaled action component
$-r^{-2}\mathcal Q\,\partial_\Theta\Delta m$ has the same bound.
Since $\Delta m$ is independent of $w$,
$r^{-1}\|X^w_{\mathcal Q\Delta m}\|_{p-1}\le C_t\|\Delta m\|$.
The central derivative is $\Delta m+\mathcal Qm_\alpha$. Thus
$\mathcal E_r^\kappa(\mathcal Q\Delta m)=O_t(r^2/a)=O_t(r_0^{11/7})$
for $r=r_0,8r_0$.
Adding $\mathcal Qm$ cancels $a_*S_w$ and leaves the explicit term
$(\alpha-j^+\cdot Y)a_*$. The $B$ shear fixes $\alpha-j^+\cdot Y$, $w$,
and every zero-charge coefficient depending only on $\Theta$.
By its defining equation it transforms
\[
 \omega_1\cdot Y+c_1\alpha+(\alpha-j^+\cdot Y)a_*
 \quad\hbox{into}\quad
 F\cdot Y+(c_1+\langle a_*\rangle)\alpha .
\]
The remaining error is $(R+\mathcal Q\Delta m)\circ\Phi_B$.
On both tubes the normalized displacement of the shear and the
derivative of that displacement are $O_t(a)$. In the central chain
rule the extra term is $-B_\Theta\cdot(R+\mathcal Q\Delta m)_Y$
at the image point. Thus the augmented error is $O_t(r_0)$ on
both tubes. For $r=r_0$ and $r=8r_0$ we have $|\alpha|<C_\alpha r^2$,
so the normalized action shift of the $C$ shear satisfies
$r^{-2}\|\alpha C_\Theta\|^\kappa\le C_\alpha\|C_\Theta\|^\kappa\le C_t r_0$.
This shear fixes the normal diagonal and changes the affine part by $-\alpha F\cdot C_\Theta$,
of augmented size $O_t(r_0)$. The same chain rule bounds its
pullback of the error. Both maps fit the fixed relative margins when
$a$ is small. Taking the new section means is a bounded projection.
This proves \eqref{eq:restart-repaired-entry} in the norm
\eqref{eq:restart-parameter-norm} without dividing by $R_\alpha$.

Since the $C$ shear is the identity at $\alpha=0$, taking the
angular mean in \eqref{eq:central-YB} gives
\begin{equation}\label{eq:restart-entry-mean-correction}
 \omega_0=F+j^+\langle Y_1\cdot B_\Theta\rangle,
 \qquad
 \|\omega_0-F\|^{\kappa}\le C_ta\epsilon_0.
\end{equation}
Proposition~\ref{prop:restart-ordinary-entry} bounds $\|F\|^\kappa$
on $D_{\rm prep}$. On $D_{\rm sc}$ this gives the tangential
bound in \eqref{eq:restart-primitive-entry-data} since
$\Lip_{d_a}\omega_0\le\kappa^{-1}\|\omega_0\|^\kappa$.

By \eqref{eq:restart-entry-mean-correction},
$\xi\cdot\omega_0=\xi\cdot F=\xi\cdot\omega_1$ for $\xi\cdot j^+=0$.
The projected normal means are unchanged by the shears. For a
signed divisor with remaining normal factors the change from $F$
to $\omega_0$ contributes
$(\xi\cdot j^+)\langle Y_1\cdot B_\Theta\rangle$. This term can be
nonzero, so the full test uses $(\omega_0,\bar g_0)$.

Since $g_{0,n}$ has zero spatial charge, on $D_{\rm sc}$ we set
$\widehat\beta_{0,n}(\xi)=\widehat g_{0,n}(\xi)/(i\xi\cdot\omega_0)$
for $\xi\ne0$ with $\xi\cdot j^+=0$ and set all other Fourier
coefficients to zero.
The scalar test gives uniqueness among zero-mean, zero-charge solutions,
and Fourier conjugate symmetry gives reality on real angles.
Use $\gamma=\gamma_{\rm sc}$ on $D_{\rm sc}$ and
$\gamma=\gamma_{\rm ent}$ on $D_{\rm ent}$. In either case,
differences at two retained labels give
\[
 \operatorname{Lip}_{d_a}\bigl((\xi\cdot\omega_0)^{-1}\bigr)
 \le \gamma^{-2}|\xi|_1\langle \xi\rangle^{2\tau}
                  \operatorname{Lip}_{d_a}\omega_0 .
\]
The coefficients of $g_{0,n}$ are already summable in the weighted
Wiener norm at $s_e$. Thus the only further strip loss comes from
\[
 \sup_{u\ge1}(1+u)^{2\tau+1}e^{-\delta_{\rm ent}u}
 \le C\delta_{\rm ent}^{-(2\tau+1)}.
\]
This gives both bounds on the strip of width $s_e-\delta_{\rm ent}$.
\end{proof}

\paragraph*{Measure of the two entry exclusions.}
Here $E$ denotes the old label set of Definition~\ref{def:cs-stage}.
Use the old charts and strict bounds \eqref{eq:cs-arithmetic-buffers}
of Lemma~\ref{lem:cs-uniform-exclusion}, with $d\ge1$, $t$ above its
old-data threshold, $\tau>d+1$ and $\gamma_{\rm sc}=\gamma_{\rm ent}\le1$.
Consider a family of pairs $(r_0,N)$ satisfying the hypotheses of
Lemma~\ref{lem:restart-primitive-entry}. On each prepared product write
$F=(\eta+e,t^2+b_t)$ and $b_n=\bar g_n=\langle g_n\rangle_\Theta$.
Assume \eqref{eq:cs-arithmetic-input} on every fixed-$\rho$ slice,
with a common margin $\sigma_{\rm ar}>0$ in the bounds on $|b_t|$,
$\operatorname{Lip}_\eta b_t$, $\operatorname{Lip}_\eta e$ and
$\sup|\eta+e|_\infty$ throughout this family.

Restrict to pairs for which $C_t\max(1,\kappa^{-1})a\epsilon_0<\sigma_{\rm ar}$,
with $C_t$ from \eqref{eq:restart-entry-mean-correction}.

Fix $\rho$. For $\xi=(k,\ell)$ both entry tests use the lower
bound $\gamma_{\rm ent}(1+|k|_1)^{-\tau}$ of
Lemma~\ref{lem:cs-uniform-exclusion}. Since
$1+|k|_1\le\langle\xi\rangle=1+|k|_1+|\ell|$, the retained labels
satisfy the divisor bounds used for inversion above. The scalar test
uses $\xi\cdot F=\xi\cdot\omega_1$ for $\xi\ne0$ with
$j^+\cdot\xi=0$. On the retained part of this slice,
$d_a=|\Delta\eta|_\infty$ and \eqref{eq:restart-entry-mean-correction}
gives
\[
 \sup|\omega_0-F|_\infty\le C_ta\epsilon_0,\qquad
 \operatorname{Lip}_\eta(\omega_0-F)
       \le C_t\kappa^{-1}a\epsilon_0 .
\]
Since $\bar g_{0,n}=\bar g_n$, the post-shear means
$(\omega_0,\bar g_0)$ satisfy \eqref{eq:cs-arithmetic-input} on
the labels retained by the scalar test. The second test uses the
full signed family at these means.

Both tests retain relatively closed sets by continuity.
For each such pair, \eqref{eq:cs-uniform-exclusion} bounds the total
measure excluded by the two tests in $E\times[1,2]$ by
$2\mathfrak D_E C_1\gamma_{\rm ent}|E|$.
Theorem~\ref{thm:cs-enlargement} verifies the common margin for
sufficiently small $r_0$ and all sufficiently large eligible $N$
with $\delta_N\le c_t r_0^3$, as in Table~\ref{tab:enlargement-order}.

Lemma~\ref{lem:canonical-seed} treats the one-mode seed.

\subsection{Propagation of \texorpdfstring{$Z=H_\alpha-c$}{the centered derivative}}
\label{subsec:restart-first-central}

After each update we center the unscaled derivative $H_\alpha$ by
subtracting its angular mean on $y=w=\alpha=0$. Write
$c=\langle H_\alpha|_0\rangle_\theta$ and $Z=H_\alpha-c$.
On the larger domains the ordinary norm of $Z$ includes
\begin{equation}\label{eq:cs-first-central-scope}
 \|Z\|+R\sup_{(\theta,y,w,\alpha)\in\mathcal D_R}
       \|X_Z^w(\theta,y,w,\alpha)\|_{h^{p-1}}
       +\sum_i A_i\|Z_{y_i}\|+R_\alpha\|Z_\alpha\|.
\end{equation}
Here $\mathcal D_R$ is the current Sobolev domain with $w\in h^p$.
As in \eqref{eq:frame-broad-normal-field} for $P=H-h_2$, the weights
$R,A_i,R_\alpha$ retain their entrance values.
The ordinary bounds include the localized covectors and principal symbol
of $Z$. The strong bounds control its normalized Hessian remainder.
We bound the normalized finite-variable derivatives of $Z$ through
order $m$ and those of $P$ through order $m+1$, in the parameter norm
of \eqref{eq:restart-parameter-norm}. On the working tube the augmented norm
\eqref{eq:iter-aug-norm} controls the unscaled central derivative of
the perturbation. Since $(N_2)_\alpha=c$ by \eqref{eq:iter-frozen-N},
this derivative is $(H-N_2)_\alpha=H_\alpha-c=Z$.

For an update $H\mapsto H^+$, restrict $c,Z$ to the outgoing
parameter set and compare the two Hamiltonians on the
common smaller phase domain. At each retained label put
$\Pi G=\langle G|_{y=w=\alpha=0}\rangle_\theta$ and
$\Delta=(H^+)_\alpha-H_\alpha$. Since $\Pi Z=0$,
\[
 c^+-c=\Pi\Delta,\qquad Z^+=Z+(I-\Pi)\Delta .
\]
Evaluation on the section and angular averaging are contractions
also for differences of retained parameter pairs. Thus
$\|c^+-c\|^\kappa\le\|\Delta\|^\kappa$ and the centered scalar
increment costs at most $2\|\Delta\|^\kappa$, with coefficient one
on the inherited $Z$. The subtracted mean depends only on the label
and has zero phase derivatives, normal field and Hessian.

\emph{Initial bound for the signed remainder.}
At entry we extend the action-derivative estimate
\eqref{eq:restart-polar-first-jet} first to the normalized mixed Hessian
remainder and then to the reflected signed remainder in the ideal
norm. For the bounded part of the prepared Cartesian Hamiltonian,
including the transported defect, set
$\mathbf R=(\mathcal R_{nk}/(n^{-1}+k^{-1}))_{n,k>0}$ on the remaining
sites. Theorem~\ref{thm:prep-finite} and the defect hypothesis of
Proposition~\ref{prop:restart-ordinary-entry} bound this array in
$\ell^\infty$ on a fixed smaller Cartesian domain. The superscript
$\mathrm{pol}$ denotes composition with the polar chart \eqref{eq:prep-polar}.
At fixed $(\rho,\alpha)$ the selected-action derivative is
\[
 \partial_{Y_t}\mathbf R^{\rm pol}
  =\frac{t}{2(\rho+tY_t)}
     \big[(u\partial_u+v\partial_v)\mathbf R\big]^{\rm pol}.
\]
Here $(u,v)=(v_t,v_{-t})$, $|u|+|v|=O_t(a)$ and $|\rho+tY_t|\asymp a^2$. Cartesian
Cauchy estimates give $C_t/a$ in the full array norm. The chain rule
used in \eqref{eq:restart-polar-first-jet} gives the same estimate for
the prescribed normalized derivatives. The Cartesian old-label bounds
and Cauchy's estimate in $\rho/a^2$ give it in the weighted parameter norm.
For the same-sign entries, Cauchy's estimate in the normal variables
on the ball of fixed radius $R$ gives the required Hessian bound from
the scalar estimate in \eqref{eq:restart-polar-first-jet}.
Since the action derivative commutes with spatial translations,
\eqref{eq:global-to-exponential}--\eqref{eq:global-ideal} with the
prescribed angular and spatial margins give the bound $C_t/a$ in
the signed ideal.

Before the shears the $\alpha$-derivative of the Cartesian array
is bounded on a fixed smaller central disk. The same holds for the
unscaled $\alpha$-derivative of the initial projection coefficient by
the proof of Proposition~\ref{prop:restart-ordinary-entry}.
The projection $\mathcal P_M$ leaves the Hessian remainder unchanged.
For each $D=B,C$, write
$\mathbf R^{\rm in}$ for the normalized mixed remainder immediately
before $\Phi_D$. Each shear fixes the normals and has finite outputs
independent of them. Thus the normalized mixed remainder in
\eqref{eq:restart-full-central} is
$(\partial_\alpha\mathbf R^{\rm in}-D_\Theta\cdot
\partial_Y\mathbf R^{\rm in})\circ\Phi_D$. For the $B$ shear, the
factor $B_\Theta=O_t(a)$ cancels the loss of one power of $a$ in
the selected-action derivative. The old-action derivatives are $O_t(1)$
on the smaller Cartesian domain. The action Jacobian
$D_Y Y'=I+B_\Theta (j^+)^{\mathsf T}$ preserves the $O_t(a^{-1})$ bound
for each first action derivative, including the normalized higher
derivatives on smaller domains. For the $C$ shear, $\mathbf R^{\rm in}$
already includes composition with $\Phi_B$, and $C_\Theta=O_t(\epsilon_0)$
multiplies the resulting action derivative. On the labels retained by the scalar
test, the additional terms $-D_\Theta\cdot\partial_Y\mathbf R^{\rm in}$
for $D=B,C$ are respectively $O_t(1)$ and
$O_t(\epsilon_0/a)=O_t(r_0^{4/7})$. Together with the transported
derivative these give a uniform bound for the strong norm of $Z$ at
entry. Proposition~\ref{prop:restart-ordinary-entry} gives the same
estimates for the scalar and the field in the remaining normal variables.

\emph{Ordinary maps.}
For an ordinary inner map $\Phi$, independence of $\Phi$ from $\alpha$
gives $\Delta=Z\circ\Phi-Z$. To estimate the change in the normal
field, apply \eqref{eq:restart-central-normal-block}
with $G=Z$. The first term $U^{-1}(X_Z^w\circ\Phi)$ differs from $X_Z^w$ by
\[
 (U^{-1}-I)(X_Z^w\circ\Phi)+(X_Z^w\circ\Phi-X_Z^w).
\]
Lemma~\ref{lem:prepared-two-scale} bounds $U^{-1}-I$ on the output
space $h^{p-1}$. In the second difference, Cauchy's estimate on the
Sobolev domain $\mathcal D_R$ uses the displacement on the input space
$h^p$ with the normalized size in \eqref{eq:frame-effective-size}.
The sum costs $C_\delta Q_{\rm eff}O$ with field weight $R$.
As in the proof of Lemma~\ref{lem:restart-tame-jets}, the $R$-weighted
cross term costs at most $C_\delta qR(R+r)O/A\le C'_\delta Q_{\rm eff}O$.
The same lemma gives the derivative and parameter-difference estimates
on smaller domains.

For the quadratic flow, Lemma~\ref{lem:restart-dispersion-history}
bounds $h_2\circ\Phi-h_2$ by $C_\nu q$ in the ordinary norm for $P$.
This dispersion increment has zero $\alpha$-derivative. For the
pullback of $Z$, the strong estimate \eqref{eq:restart-tame-jet-bounds}
has an additive term bounded by $C_{m,\delta}O(E+Q_{\rm eff})$,
where $E$ bounds $U-T_g$ in \eqref{eq:frame-map-symbol}.

\emph{Projection.}
After an ordinary inner map $\Phi$, put $P_\Phi=H\circ\Phi-h_2$.
The coefficient $a_{P_\Phi}(\theta,y,\alpha)=m_{P_\Phi}(\theta,y,0,\alpha)$
in the projection \eqref{eq:iter-mass-projection} is independent of $w$.
The identity $\mathcal Q=\alpha-j\cdot y-\sum_n r_n$ gives
\[
 (\mathcal Q a_{P_\Phi})_\alpha=a_{P_\Phi}+\mathcal Q(a_{P_\Phi})_\alpha,
 \qquad X^w_{(\mathcal Q a_{P_\Phi})_\alpha}=-(a_{P_\Phi})_\alpha X_M^w .
\]
The mixed normal Hessian of $(\mathcal Q a_{P_\Phi})_\alpha$ has entries
$-(a_{P_\Phi})_\alpha\delta_{nk}$, and its same-sign blocks vanish. Its
symbol is therefore the spatial constant $-(a_{P_\Phi})_\alpha$, with zero
remainder.
The incoming principal mean vanishes on the full section $w=0$ by
\eqref{eq:central-full-section-invariant}. The normal displacement
in \eqref{eq:central-common-exact-difference} then gives
\eqref{eq:central-common-feed-proved}, in particular
\[
 \|a_{P_\Phi}\|^\kappa+R_\alpha\|(a_{P_\Phi})_\alpha\|^\kappa
       \le C_\delta O\,\frac{rq}{R}.
\]
The same estimate holds for the prescribed normalized derivatives,
with constant $C_{m,\delta}$. Since $A_i\asymp R_\alpha$, we have
$|\mathcal Q|\le C(R_\alpha+R^2)$ and
$\|X_M^w\|_{h^{p-1}}\le CR$ on $\mathcal D_R$.
Thus the scalar and the $R$-weighted field are bounded by
$C_{m,\delta}(1+R^2/R_\alpha)O\,rq/R$, including the normalized
derivatives on smaller domains. The principal symbol is bounded by
$C_{m,\delta}O\,rq/(RR_\alpha)$. Since $r\le R$, both bounds are at most
$C_{m,\delta}\mathfrak D_A Oq$ with $\mathfrak D_A$ from
\eqref{eq:closure-domain-factor}.
Under subsequent maps, Lemma~\ref{lem:ph-transported-quotient}
controls the transported coefficient and Lemma~\ref{lem:restart-tame-jets}
controls the Sobolev field and Hessian.

\emph{Central shears.}
For an inner shear of size $q$, Lemma~\ref{lem:restart-tame-jets}
accounts for the factor $A_i^{-1}$ in $P_{y_i}$. The additional term
in \eqref{eq:restart-full-central} is bounded by
$C_{m,\delta}q[1+\mathcal O_{m+1}(P)/A]$ in the ordinary norm and
$C_{m,\delta}q\mathcal M_{m+1}(P)/A$ in the strong norm.
The definition of $Q_\nu$ in Theorem~\ref{thm:restart-nonlinear}
includes the coefficient $C_{m,\delta}q_\nu/A$.

For example, \eqref{eq:restart-full-central} gives
$\Delta=Z\circ\Phi_B-Z-(B_\theta\cdot H_y)\circ\Phi_B$ for the $B$
shear. The displacement integral of Lemma~\ref{lem:restart-tame-jets}
bounds the first difference, and the shear estimate bounds the last
term. The centering identity then applies to their sum.

\subsection{The coupled analytic recurrence}
\label{subsec:restart-coupled}

For each full divisor test, write $D^-$ for the parameter set entering
the test and $D^+\subseteq D^-$ for the retained set. Compute the
means on $D^-$ and update the primitives on $D^+$. We assume the
following bounds through the current operation. Section~\ref{sec:cs-majorants}
verifies them by induction over any finite sequence of steps.
The ordinary norm is at most $2O_0$, and the incoming primitives
are bounded by $B_0+1$. On $D^-$ assume
$\sup|\omega_{\nu,b}|_\infty+\operatorname{Lip}_{d_a}\omega_{\nu,b}
 \le W_{\rm ent}+1$ for the tangential mean and assume that the normal means satisfy
\[
 \sup_n\|\bar g_{\nu,b,n}\|^\kappa\le G_{\rm ent}+1,\qquad
 \sup_n\operatorname{Lip}_{d_a}\bar g_{\nu,b,n}
                   \le \kappa^{-1}G_{\rm ent}+1 .
\]
At entry, Proposition~\ref{prop:restart-ordinary-entry} bounds the
scalar, the normal field and the shears. For the chart we also use
the Cartesian preparation, as in the proof of
Theorem~\ref{thm:cs-enlargement}. Lemma~\ref{lem:restart-primitive-entry}
supplies $B_0,G_{\rm ent},W_{\rm ent}$. The nonresonance test in frequency
coordinates uses the arithmetic margins reserved for this stage.
These bounds specify the inputs of Proposition~\ref{prop:iter-positive-strip}
throughout the finite sequence.

For the normal, action and central radii of the larger domains, reserve
relative losses $\lambda_\nu=\rho_{\rm br}(1+\nu)^{-2}$ with
$\rho_{\rm br}>0$ and $\sum_{\nu\ge0}\lambda_\nu<1/8$.
Use the angular losses, thresholds and cutoff of
Proposition~\ref{prop:iter-positive-strip}.

\emph{Common domains for one step.}
The choice $L_0=16(9+1)=160$ in \eqref{eq:iter-positive-width}
allows sixteen consecutive intervals for each of the nine equations
in the order of \S\ref{subsubsec:ordered-inner-step} and
sixteen for the terminal update. At $x=i/L_0$, $0\le i\le L_0$,
decrease both angular widths by $i\delta_\nu$. On the working and
auxiliary tubes take normal radii
\[
 r_\nu(1-x/2),\qquad \bar r_\nu(1-b_\nu x),
\]
with action radii equal to their squares and central radii equal to
$C_\alpha$ times those squares. Multiply each current larger radius by
$1-\lambda_\nu x$. For each pair of retained labels use the same products,
keeping the initial scales of the step on the tubes and the entrance
scales on the larger domains. The respective normalized radial gaps per
interval are at least $1/(2L_0)$, $b_\nu/L_0$ and
$7\lambda_\nu/(8L_0)$, since each larger radius retains at least
$7/8$ of its entrance value. Under the assumption
$\epsilon_0^\chi<1/4$ of Corollary~\ref{cor:iter-majorants},
\eqref{eq:iter-majorants} gives $r_{\nu+1}=\epsilon_\nu^\chi r_\nu
<r_\nu/4$, inside the final working radius $r_\nu/2$.

In each group use the first four intervals for the means, divisor test,
primitive update and \eqref{eq:iter-primitive-coefficient-cost}.
Allow two for source extraction and norm conversion, one full
$\delta_\nu$ for the Fourier tail of an ordinary source, three for
inversion and differentiation, two for the flow in either time
direction and its variations, and four for the pullback, projection
and jet estimates. The central equations are untruncated.
The terminal update uses only the first four intervals and restriction.
Fixed subdivisions for Cauchy estimates cost only powers of the
inverse margins.

Each step uses a fixed number of inverse, cutoff, parameter-difference
and Cauchy estimates. Denote preliminary bounds by $\widehat C_\nu$.
They may vary between estimates and have the same form as $C_\nu$
below. Bound them and their finite products for the successive maps by
\begin{equation}\label{eq:closure-envelope}
 C_\nu=C_*(1+|\log\epsilon_0|)^{P_{\log}} e^{c_*\nu}.
\end{equation}
Choose $C_*,P_{\log},c_*$ before choosing the amplitude scale $a$.
They may depend on the stage, the selected site, the preparation,
the fixed radius $R$, the comparison constants in
$A_i\asymp R_\alpha\asymp A$, and the prescribed bounds and schedules.
In particular, the exponential gauge estimate uses the bound
$B_0+1$ for the primitives.
The exponent $P_{\log}$ covers the products of cutoff factors in a
step. It accounts for the dependence of $K_\nu$ on $\epsilon_0$
in \eqref{eq:iter-geometric-inverse}.
For the action and central radii and the unscaled central derivative
we use the factor
\begin{equation}\label{eq:closure-domain-factor}
 \mathfrak D_A=1+\frac{1+R^2}{A}
                         +\frac{1+R^2}{R_\alpha}.
\end{equation}
Here $\mathfrak D_A$ is distinct from the action scaling matrix
$D_A=\operatorname{diag}(A_i)$.

\begin{theorem}[Coupled estimates for one KAM step]
\label{thm:restart-nonlinear}
Fix the stage, site, budgets and schedules above, and a Sobolev exponent
$p>1/2$ at which the incoming field, jet and parameter estimates hold.
On each successive parameter set use \eqref{eq:restart-parameter-norm}
with the same $d_a$ and $\kappa$. Assume the following at the start
of step $\nu$ and at the indicated homological equations.
\begin{enumerate}
\item Assume the holomorphic bounds on the coordinate maps, including
\eqref{eq:frame-coordinate-class} for the chart columns and the
subsequent bound on second normal derivatives. For $P=H-h_2$ and
$Z=H_\alpha-c$ assume the holomorphic scalar, symbol and remainder
bounds of Definition~\ref{def:global-scalar} and
\eqref{eq:frame-scalar-class}, with the weights of
Subsection~\ref{subsec:restart-first-central} for $Z$. The ordinary and strong
bounds $O_\nu\ge1$, $M_\nu\ge O_0$ hold on the larger domains, with the
derivatives of Lemma~\ref{lem:restart-tame-jets} and the prescribed
Cauchy margins. At $y=w=\alpha=0$, let $S_\nu$ bound the off-diagonal
quadratic remainder before Fourier truncation in both norms specified
at the beginning of Section~\ref{sec:nonlinear-frame}.
\item With $N_\nu$ the retained normal form and
$R_\nu=H_\nu-N_\nu$ the full perturbation, assume
$\mathcal E_{r_\nu}^\kappa(R_\nu)\le\epsilon_\nu$ on the
working tube $D(s_\nu,r_\nu)$, including the higher weighted degrees.
For the auxiliary Sobolev tubes assume \eqref{eq:iter-entry-high}
at radius $\bar r_0$ and the pullback estimates, projection estimates
and map margins of Proposition~\ref{prop:iter-fixed-ordinary-buffer}
through the current step. Suppose the finite product in
\eqref{eq:iter-high-M} over the completed steps bounds
$M_\nu^{\rm hi}=\mathcal E_{\bar r_\nu}^\kappa((I-\mathcal J)R_\nu)/
\bar r_\nu$ by the reserved $M_{\rm hi}$. The representative
satisfies \eqref{eq:central-full-section-invariant} at $w=0$ for all
admissible $y,\alpha$.
\item The Hamiltonian and generators are real on the real slice and
momentum invariant. Retain the tangential mean and the full
angle-dependent coefficient of each $w_{-n}w_n$ on the zero section.
Before each homological equation, use the bounds specified above on
the ordinary norms, primitives, tangential frequencies and retained
normal means. Test the full family of signed divisors at the current
tangential and normal means. In particular, use the projected means
before $B_1$ and the actual tangential mean
\eqref{eq:central-B-actual-mean} before $C_1$. On the retained
labels update the primitives using the divisors without normal factors
before applying the signed inverse of
Lemma~\ref{lem:csinv-signed-family} or
Proposition~\ref{prop:csinv-critical}.
\end{enumerate}
Put $\mu_0=r_0/\epsilon_0$, set
$r_\nu=\mu_0\epsilon_\nu$, and assume $r_\nu\le R$,
$r_\nu^2\le A$ and $r_0/A\le1$. Use the prescribed margins on the
working and auxiliary tubes and the prescribed angular and radial
margins on the larger domains. As in
\S\ref{subsubsec:ordered-inner-step}, apply the smallness conditions
to the bounds on the respective input tubes.

Let $\epsilon_e$ be the source bound for homological equation $e$ obtained in
\S\ref{subsubsec:ordered-inner-step} and put
$q_e=T_e^{\rm inv}\epsilon_e$ as in \eqref{eq:ordinary-match-q}.
Use two running maxima. As soon as an equation is solved, include
its $q_e$ in $q_\nu=\max\{\epsilon_\nu,\max_e q_e\}$, where $e$
ranges over the equations solved so far. With this value of $q_\nu$,
estimate the current partial flow in both time directions up to a
possible first exit from the larger domains. Include in $Q_\nu$ the
bounds $Q_{\rm eff}$ for the normalized displacements, the bounds
for their prescribed derivatives and, for each shear, the coefficient
$C_{m,\delta}q_\nu/A$ of Lemma~\ref{lem:restart-tame-jets}.
Before composing each map, include its bounds in the running maximum
$Q_\nu$ and require $Q_\nu<1$. Use only the hypotheses through the
current operation. Before applying the flow of $F^2$, require also
$C_\nu q\le1$ for the propagator, with $q$ as in
Lemma~\ref{lem:restart-dispersion-history}.
For $Q_\nu<1$ and the relative radial margins $\lambda_\nu$ it suffices that
\[
 c_0\sup_{\nu\ge0}(1+\nu)^2C_\nu\mathfrak D_A\epsilon_\nu<\rho_{\rm br},
\]
where $c_0\ge1$ is fixed before choosing the amplitude. Take $c_0$ at least
$64L_0/7$ times the maximum number of displacement bounds summed
in any one interval. Impose the angular margins
separately. The \hyperlink{bo-first-exit}{first-exit argument} following
\eqref{eq:cs-opening-cost-dictionary} verifies the radial
margins in both time directions and $Q_\nu<1$ at the BO scales using
only the other hypotheses through the current operation.

\emph{Bounds for a complete step.}
Then the incoming $Z$ enters the centered update with coefficient one,
and the following estimates hold.
\begin{align}
 q_\nu&\le C_\nu\epsilon_\nu,\qquad
 Q_\nu\le C_\nu\mathfrak D_A\epsilon_\nu,
                              \label{eq:closure-q}\\
 O_{\nu+1}&\le(1+C_\nu\mathfrak D_A\epsilon_\nu)O_\nu,
                              \label{eq:restart-coupled-O}\\
 S_{\nu+1}&\le C_\nu\bigl[
       \epsilon_\nu S_\nu+(1+\mu_0M_\nu)\epsilon_\nu^2\bigr],
                              \label{eq:closure-S}\\
 M_{\nu+1}&\le(1+C_\nu\mathfrak D_A\epsilon_\nu)M_\nu
                  +C_\nu O_\nu(S_\nu+\epsilon_\nu).
                              \label{eq:closure-M}
\end{align}

\emph{Intermediate bounds.}
At each intermediate batch $b$, the corresponding remainder satisfies
\begin{equation}\label{eq:restart-intermediate-source}
 S_{\nu,b}\le C_\nu\left[S_\nu+
 M_\nu q_\nu(r_\nu/R+r_\nu^2/A)+\epsilon_\nu q_\nu\right].
\end{equation}
The contraction estimate \eqref{eq:closure-S} holds at the end of
the complete step. At intermediate stages the ordinary norm is bounded by
$(1+C_\nu\mathfrak D_A\epsilon_\nu)O_\nu$, and the strong norm
satisfies the bound in \eqref{eq:closure-M} with the same initial
data for the step. The first additive term of size $C_\nu O_\nu S_\nu$
occurs when solving the quadratic equation.

\emph{Frequency changes before the next test.}
For batch $b$, let $g^{\rm in}_{\nu,b,n}$ and $g^{\rm out}_{\nu,b,n}$
denote the angle-dependent corrections $\Omega_n-n^2$ to the reduced
normal frequencies at the start of the batch and immediately after
its ordinary map and the projection $\mathcal P_M$, respectively.
With $\Theta_b$ the angle map for $F^y$ and the identity in the
other batches, set
\[
 d_{\nu,b,n}=g^{\rm out}_{\nu,b,n}
                -g^{\rm in}_{\nu,b,n}\circ\Theta_b .
\]
For all four batches measure $d_{\nu,b,n}$ on $D^-$ at the first
shear test of the batch (the $B_1$ test for $F^1$). Each shear
preserves the projected diagonal on its retained set.
For $F^0,F^1,F^2$, let $\Delta\omega_{\nu,b}$ be the change in the
tangential mean over the batch, including its corrections. The bound
below for this change also holds for each operation in the batch on
the labels entering the next test.
\begin{align}
 \sup_n\|d_{\nu,b,n}\|^\kappa
 &\le C_\nu\left[\epsilon_\nu S_\nu+\epsilon_\nu q_\nu+
 M_\nu r_\nu q_\nu(R^{-1}+r_\nu/A)\right],
                 \label{eq:restart-proved-batch-diagonal}\\
 \|\Delta\omega_{\nu,b}\|^\kappa
 &\le C_\nu(\epsilon_\nu q_\nu+O_\nu r_\nu q_\nu),
            \qquad b\in\{F^0,F^1,F^2\}.
                 \label{eq:restart-proved-batch-frequency}
\end{align}
At $F^y$, composition with $\Theta_b$ can change the angular mean of
the diagonal even when $d_{\nu,b,n}=0$. The tangential mean changes
according to \eqref{eq:iter-cotangent-frequency-mean}.

The estimates for the sources, their changes and the frequency increments
concern the Taylor coefficients at $y=w=\alpha=0$ and their angular
derivatives on the prescribed smaller strips. The bounds $O_\nu,M_\nu$
control derivatives transverse to the zero section. The recurrences
contain no $S_\nu^2$ or $M_\nu S_\nu$ term and require no inverse
radius beyond \eqref{eq:closure-domain-factor}.

\emph{Return to the working tube.}
If the product extended through step $\nu$ also bounds
$M_{\nu+1}^{\rm hi}$ by $M_{\rm hi}$, the numerical hypotheses of
Corollary~\ref{cor:iter-majorants}, including $\epsilon_0^\chi<1/4$
and \eqref{eq:iter-majorants}--\eqref{eq:iter-low-slack}, give
$\mathcal E_{r_{\nu+1}}^\kappa(R_{\nu+1})\le 3\epsilon_{\nu+1}/16$.
\end{theorem}

\begin{proof}
The bound $S_*$ for the off-diagonal remainder before $F^2$ enters twice.
The quadratic step reduces its contribution to $S_{\nu+1}$,
but the strong estimate for the map uses the full $S_*$.
We form products of preliminary constants $\widehat C_\nu$
before applying \eqref{eq:closure-envelope}.

\emph{Successive equations and domain margins.}
Keep $r_\nu$ as the reference radius on the working tubes.
We solve the nine equations in the order
\[
 (F^y,C_y),\qquad (F^0,C_0),\qquad (F^1,B_1,C_1),\qquad (F^2,C_2).
\]
At each test compute the means on $D^-$ and update the primitives on $D^+$.
Using only earlier maps, the induction in \S\ref{subsubsec:ordered-inner-step}
bounds the input perturbation and source of equation $e$ by
$C_{\nu,e}\epsilon_\nu$. Thus \eqref{eq:ordinary-match-q} gives
$q_e\le T_e^{\rm inv}C_{\nu,e}\epsilon_\nu$ on $D^+$.

After $F^y,C_y$ use $\epsilon_{\rm sc}=C_{\nu,F^0}\epsilon_\nu$,
$C_{\nu,F^0}\ge1$, for $\epsilon$ in Proposition~\ref{prop:restart-affine-feed}.
By \eqref{eq:restart-affine-refreshed-linear} the scalar shift adds at most
$C_\delta\epsilon_{\rm sc}q_\nu$ to the affine source in the augmented norm.
After each ordinary map, \eqref{eq:central-common-feed-proved}--\eqref{eq:central-jet-ordinary}
bound the induced $a_*,v_\alpha$ by $\widehat C_\nu\epsilon_\nu q_\nu$.

Test $B_1$ at $\omega_B=\omega_1-j\langle a_*\rangle$ and $C_1$ at
the actual mean in \eqref{eq:central-B-actual-mean}. For $k\cdot j=0$ both scalar shear
divisors equal $k\cdot\omega_1$ on their respective sets. The bound on
$\Lip_{d_a}\omega_1$ follows from that on $\omega_B$ and the estimate
for $a_*$ through $F^1$, as in the proof of Lemma~\ref{lem:iter-batch-primitives}.
Thus the shear estimates \eqref{eq:central-B-bound}--\eqref{eq:central-C-bound}
are independent of the strong norm.

After $F^1,\mathcal P_M,B_1,C_1$, Proposition~\ref{prop:restart-affine-feed}(ii)
bounds the ordinary size of the quadratic source independently of $S_\nu$.
Thus $q_\nu\le\widehat C_\nu\epsilon_\nu$ at each equation.
In Lemma~\ref{lem:restart-dispersion-history} take $q=q_\nu$
after solving for $F^2$ and before its flow. Then
$C_\nu^2\epsilon_\nu\le1$ suffices for $C_\nu q\le1$.

Up to a possible first exit, \eqref{eq:frame-effective-size} and
\eqref{eq:central-domain-cost} bound each normalized displacement in
either time direction by $\widehat C_\nu\mathfrak D_A\epsilon_\nu$.
Under the stated sufficient radial condition their sum per interval is
less than $7\lambda_\nu/(64L_0)$, at most one eighth of the radial gap.
Impose the angular margins separately. Apply Cauchy's estimates on
the remaining margins and include $C_{m,\delta}q_\nu/A$ for the shears.
Since $A^{-1}\le\mathfrak D_A$, this gives \eqref{eq:closure-q}
and, under the same radial condition, $Q_\nu<1$.

\emph{The remainder before the quadratic flow.}
The cotangent map transports the quadratic coefficient, symbol and
remainder by $\Theta$, and $C_y$ fixes $\alpha=0$. The angle substitution
estimate in the proof of Proposition~\ref{prop:restart-affine-feed}, applied entrywise
before summation, gives $S=(1+\widehat C_\nu q_\nu)S_\nu$ in both norms.

Before $F^2$ the normal linear part is the identity and the dispersion
increments have zero normal Hessian. Thus Lemma~\ref{lem:restart-tame-jets}
bounds the current strong norm by $\widehat C_\nu M_\nu$.
The mixed normal Hessian of $\mathcal J P$ equals that of $P$ on
the zero section. Subtracting it at most doubles the normalized remainder bound.
Thus \eqref{eq:restart-affine-background-remainder} bounds the translation by
$\widehat C_\nu M_\nu q_\nu\Lambda_{r_\nu}$, where
$\Lambda_{r_\nu}=r_\nu/R+r_\nu^2/A$.
In \eqref{eq:restart-affine-mixed-pairs} one affine action factor
$\ell_{\pm n}=O_\delta(r_\nu q_\nu/n)$ cancels the factor $r_\nu^{-1}$
in the bound for $R^{\rm hi}_{vy}$. Two such factors cancel
$r_\nu^{-2}$ in the bound for $R^{\rm hi}_{yy}$.
After division by $n^{-1}+m^{-1}$ the three terms cost
$C_\delta\epsilon_{\rm sc}q_\nu$. With the same-sign estimate following
\eqref{eq:restart-affine-mixed-pairs} this gives \eqref{eq:restart-intermediate-source}
through the translations. After $B_1,C_1$ and before truncation,
\eqref{eq:restart-affine-prequadratic-source} gives
\[
 S_*\le\widehat C_\nu
  \bigl[S_\nu+M_\nu q_\nu\Lambda_{r_\nu}+\epsilon_\nu q_\nu\bigr].
\]

\emph{Contraction in the quadratic batch.}
For Proposition~\ref{prop:restart-affine-feed}(iii) take
$q'=\max\{q_\nu,\epsilon_{\rm sc}\}\le C_{\nu,F^0}q_\nu$.
Here the margin condition applies to $C_\delta q'$ with $q'<1$.
At the BO scales the growth estimate in the proof of Proposition~\ref{prop:iter-positive-strip}
with $u=1$ allows the extra factor $C_{\nu,F^0}$.
Since $h_\nu\le\epsilon_\nu^2$ and $r_\nu/A\le1$, we have
$h_\nu+\epsilon_{\rm sc}\le\widehat C_\nu\epsilon_\nu$ and
$\Lambda_{r_\nu}\le(R^{-1}+1)\mu_0\epsilon_\nu$.
By \eqref{eq:frame-updated-contraction},
\[
 \begin{aligned}
 S_{\nu+1}
 &\le C_\delta(h_\nu+\epsilon_{\rm sc})S_*+
                       C_\delta\epsilon_{\rm sc}q'\\
 &\le C_\nu\bigl[\epsilon_\nu S_\nu+
      \mu_0 M_\nu\epsilon_\nu^3+\epsilon_\nu^2\bigr].
 \end{aligned}
\]
The second line is \eqref{eq:frame-source-recurrence}
at the current scales. Since $C_2$ fixes the slice $\alpha=0$,
the contraction persists through the final shear.
Using $\epsilon_\nu^3\le\epsilon_\nu^2$ now gives \eqref{eq:closure-S}.

\emph{Ordinary and strong bounds on the larger domains.}
Lemma~\ref{lem:restart-tame-jets} controls the pullbacks, including the
normal field from $h^p$ to $h^{p-1}$. Lemma~\ref{lem:restart-dispersion-history}
and the formulas following it control the dispersion increments.
In products of $1+\widehat C_\nu Q_\nu$ use $Q_\nu^k\le Q_\nu$ for $k\ge1$
before applying \eqref{eq:closure-q}. Since $O\le2O_0\le2M_\nu$ and $O_\nu\ge1$,
we have $OQ_\nu\le2M_\nu Q_\nu$ and $O\le2O_0O_\nu$.

For the flow of $F^2$, the estimate \eqref{eq:frame-full-history}
for $P$ and the chart uses the full $S_*$. For $Z$, apply
\eqref{eq:restart-tame-jet-bounds} with $E\le C_\delta(S_*+q_\nu)$
as shown after Proposition~\ref{prop:restart-affine-feed}. The dispersion
increment has zero $\alpha$-derivative. Substituting the bound for $S_*$ gives
\[
 O_\nu(S_*+q_\nu)\le \widehat C_\nu
 \bigl[O_\nu(S_\nu+\epsilon_\nu)+M_\nu\epsilon_\nu\bigr].
\]
Indeed, $O_\nu M_\nu q_\nu\Lambda_{r_\nu}\le4O_0M_\nu q_\nu$
since $\Lambda_{r_\nu}\le2$. As $q_\nu\le\widehat C_\nu\epsilon_\nu$
and $\mathfrak D_A\ge1$, the $M_\nu$ term fits the multiplicative bound. Only $O_\nu$ multiplies $S_\nu$ in the additive term.

\emph{Centering, projection and shears.}
Let $\Pi$ be the angular mean on the zero section and
$\Delta=(H^+)_\alpha-H_\alpha$. By Subsection~\ref{subsec:restart-first-central},
$Z^+=Z+(I-\Pi)\Delta$. Centering at most doubles the increment.

The projection adds $\mathcal Q a_{P_\Phi}$ to $P_\Phi$ and
$a_{P_\Phi}+\mathcal Q(a_{P_\Phi})_\alpha$ to the central derivative.
Since $a_{P_\Phi}$ is independent of $w$, both corrections have zero
Hessian remainder. Their symbols are $-a_{P_\Phi}$ and $-(a_{P_\Phi})_\alpha$.
Estimating the second by \eqref{eq:central-common-feed-proved}
costs one factor $R_\alpha^{-1}$. For the correction to $P$, the weighted scalar and field together
cost at most $C(1+R_\alpha/R^2)\|a_{P_\Phi}\|^\kappa$.
On the inner strip the normal covector is a multiple of $(w_{-n})_n\in\mathcal W_\beta$
since $\beta<b$. With $R$ fixed, Subsection~\ref{subsec:restart-first-central}
thus gives the overall bound $\widehat C_\nu\mathfrak D_A O_\nu\epsilon_\nu$
including the central derivative.

In \eqref{eq:restart-full-central}, estimating $P_{y_i}$ through order
$m$ uses the normalized derivatives of $P$ through order $m+1$ and
one factor $A_i^{-1}$. Lemma~\ref{lem:restart-tame-jets} and
\eqref{eq:closure-q} thus give the required multiplicative bounds.
At $C_2$ the strong bound for $P$ already contains the additive term
$\widehat C_\nu O_\nu(S_\nu+\epsilon_\nu)$. Its coefficient in the
extra shear term is at most $C_{m,\delta}q_\nu/A\le Q_\nu<1$,
so the shear adds at most one more copy. This proves
\eqref{eq:restart-coupled-O} and \eqref{eq:closure-M}, also through
each intermediate operation.

\emph{Frequency increments on the entering sets.}
Measure each diagonal increment on $D^-$ after projection and before
the tests for $C_y,C_0,B_1,C_2$ in the respective batches.
Apply the batchwise form of
\eqref{eq:restart-affine-complete-diagonal} in
Proposition~\ref{prop:restart-affine-feed}(iii), with the generators
available at that test. The bound for $S$ and the inequality
$\max(q_\nu,\epsilon_{\rm sc})\le C_{\nu,F^0}q_\nu$
give \eqref{eq:restart-proved-batch-diagonal}.
For $F^0,F^1,F^2$, Lemma~\ref{lem:restart-actual-frequency-feed}
gives \eqref{eq:restart-proved-batch-frequency} for each operation and
the whole batch, including shifts parallel to $j$ in the full signed tests.

For $F^y$, composition with $\Theta_b$ gives $d_{\nu,b,n}=0$
but can change the mean of the diagonal. Averaging the
cotangent conjugacy gives the tangential mean change
\eqref{eq:iter-cotangent-frequency-mean}, which $C_y$ preserves.

\emph{Return to the working tube.}
The triangular maps preserve polynomials of weighted degree at most two.
In \eqref{eq:iter-high-increment} the inherited higher-order remainder
has coefficient one. Its increment on the auxiliary tube carries a factor
$q_\nu$, also after $\alpha$-differentiation. If the product in
\eqref{eq:iter-high-M} extended through step $\nu$ gives a bound at most
$M_{\rm hi}$, weighted dilation gives \eqref{eq:iter-uniform-high-slope}
on the output strip. Under the numerical assumptions of
Corollary~\ref{cor:iter-majorants}, including
$\epsilon_0^\chi<1/4$ and \eqref{eq:iter-majorants}--\eqref{eq:iter-low-slack},
the higher-order remainder, low-order nonlinear error and Fourier tail
each contribute at most $\epsilon_{\nu+1}/16$. Their sum is at most
$3\epsilon_{\nu+1}/16$.
\end{proof}

Section~\ref{sec:cs-majorants} sums the recurrences with
$D_\nu=C_\nu$, $K=\mathfrak D_A$, $\mu=\mu_0$ and $\chi=1/8$.


\section{Summation and closure of the inner iteration}
\label{sec:cs-majorants}

At a fixed stage we estimate $R_N=H_N-N_N$ on tubes of radii
$r_N\to0$. To add another site we must control the defect
$E_N=\mathcal J R_N$, the Taylor polynomial of weighted degree at
most two, on Cartesian domains independent of $N$. Write $|_0$ for
evaluation at $y=w=\alpha=0$ with the angle and label fixed.
Since $N_N$ includes the mean energy, $\langle R_N|_0\rangle_\theta=0$.
The angular derivative therefore determines the constant term
$R_N|_0$ of this polynomial.

We first sum the recurrences of Theorem~\ref{thm:restart-nonlinear}.
The estimate for $M_\nu$ depends on $S_0$, the initial bound on the
off-diagonal remainder before Fourier truncation. We allow $S_0$ to be large.
We then estimate the frequency means before each nonresonance test
and the diagonal primitives on the retained set, and derive the
corresponding estimates in $\eta,\rho$. For iterations with common
numerical data, initial bounds and domain margins,
Lemma~\ref{lem:cs-fixed-defect} gives
$\|E_N\|_{\rm fix}\le C_{\rm stage}(\epsilon_N+S_N)\to0$ as $N\to\infty$.
We prove the uniform bound for the higher-order remainder on common
smaller domains after Proposition~\ref{prop:uniform-labelled-history}.

\subsection{Summation of the ordinary and strong estimates}

\begin{lemma}[Bounds for the coupled recurrences]
\label{lem:cs-majorants}
Let $0<\epsilon_0<1$ and $\epsilon_\nu=\epsilon_0^{(9/8)^\nu}$,
as in the error recurrence in \eqref{eq:iter-majorants} with
$\chi=1/8$. Put
\[
 D_\nu=C\mathcal L^P\exp(c\nu),\qquad
 \mathcal L=1+|\log\epsilon_0|,\qquad C\ge1,\quad P,c\ge0.
\]
Let $K\ge1$, $\mu\ge0$, and $N\in\{0,1,\ldots\}\cup\{\infty\}$.
Let $O_\nu,M_\nu,S_\nu$ be nonnegative for all integers $\nu$ with
$0\le\nu\le N$. Suppose that for $0\le\nu<N$,
\begin{align}
 O_{\nu+1}&\le(1+K D_\nu \epsilon_\nu)O_\nu,
 \label{eq:cs-majorant-O}\\
 S_{\nu+1}&\le D_\nu\bigl(\epsilon_\nu S_\nu+
                  (1+\mu M_\nu)\epsilon_\nu^2\bigr),
 \label{eq:cs-majorant-S}\\
 M_{\nu+1}&\le(1+K D_\nu \epsilon_\nu)M_\nu
                       +D_\nu O_\nu(S_\nu+\epsilon_\nu).
 \label{eq:cs-majorant-M}
\end{align}
Define
\[
 D_*:=\sum_{\nu\ge0}D_\nu \epsilon_\nu,\qquad
 \vartheta:=\sup_{\nu\ge0}D_{\nu+1}\epsilon_\nu,\qquad
 T_*:=\sum_{\nu\ge0}D_{\nu+1}D_\nu \epsilon_\nu^2.
\]
Assume
\begin{equation}\label{eq:cs-majorant-smallness}
 KD_*\le\log2,\qquad \vartheta\le\tfrac12,
 \qquad 8O_0\mu T_*\le\tfrac12.
\end{equation}
Then, without a smallness condition on $S_0$,
\begin{align}
 \sup_{0\le\nu\le N} O_\nu&\le2O_0,\label{eq:cs-O-bound}\\
 \sup_{0\le\nu\le N} M_\nu&\le M^\sharp
 :=4M_0+16O_0D_0S_0+16O_0T_*+8O_0D_* ,
 \label{eq:cs-M-bound}\\
 \sum_{\nu=0}^N D_\nu S_\nu
 &\le2D_0S_0+2T_*(1+\mu M^\sharp).
 \label{eq:cs-S-sum}
\end{align}
For sufficiently small $\epsilon_0$, with $C,c,P$ fixed,
\begin{equation}\label{eq:cs-series-bounds}
 D_*\le2C\mathcal L^P\epsilon_0,\qquad
 \vartheta\le C\exp(c)\mathcal L^P\epsilon_0,\qquad
 T_*\le2C^2\exp(c)\mathcal L^{2P}\epsilon_0^2.
\end{equation}
\end{lemma}

\begin{proof}
For finite $N$ we include the term $D_NS_N$ in
\eqref{eq:cs-S-sum} because the tests in step $N$ use $S_N$ before
$S_{N+1}$ is available. Put $M^{(N)}=\max_{0\le\nu\le N}M_\nu$
and $W_N=\sum_{\nu=0}^ND_\nu S_\nu$. Iterating
\eqref{eq:cs-majorant-O} gives $O_\nu\le O_0\exp(KD_*)\le2O_0$.
Multiplying \eqref{eq:cs-majorant-S} by $D_{\nu+1}$ and summing
over $0\le\nu<N$ gives
\[
 W_N\le D_0S_0+\vartheta W_N+T_*(1+\mu M^{(N)}).
\]
Therefore
\[
 W_N\le2D_0S_0+2T_*(1+\mu M^{(N)}).
\]
Each product in the iteration of \eqref{eq:cs-majorant-M} is bounded
by $\exp(KD_*)\le2$. Hence
\[
 M^{(N)}\le2M_0+4O_0(W_N+D_*).
\]
Combining these two inequalities gives
\[
 M^{(N)}\le2M_0+8O_0D_0S_0+8O_0T_*+4O_0D_*
                                      +8O_0\mu T_*M^{(N)}.
\]
By \eqref{eq:cs-majorant-smallness}, $1-8O_0\mu T_*\ge1/2$.
Dividing by this factor gives \eqref{eq:cs-M-bound}, and substitution
in the bound for $W_N$ gives \eqref{eq:cs-S-sum}. For an infinite
sequence apply the same bounds to each finite initial segment.
The maxima and partial sums increase to the corresponding suprema and series.

For \eqref{eq:cs-series-bounds}, Bernoulli's inequality gives
$(9/8)^\nu\ge1+\nu/8$. For every fixed $\xi>0$ and $q\ge0$,
\[
 \sum_{\nu\ge0}\exp(q\nu)\epsilon_\nu^\xi
 \le\epsilon_0^\xi\sum_{\nu\ge0}
                \bigl(\exp(q)\epsilon_0^{\xi/8}\bigr)^\nu
 \le2\epsilon_0^\xi
\]
as soon as $\exp(q)\epsilon_0^{\xi/8}\le1/2$. Taking
$(q,\xi)=(c,1)$ and $(2c,2)$ gives the bounds for $D_*$ and $T_*$
with geometric ratios $e^c\epsilon_0^{1/8}$ and its square.
Since $D_{\nu+1}\epsilon_\nu\le e^cD_0\epsilon_0
(e^c\epsilon_0^{1/8})^\nu$, the supremum defining $\vartheta$
is attained at $\nu=0$ for sufficiently small $\epsilon_0$.
\end{proof}

\begin{corollary}[Bounds at the BO scale $a=r_0^{3/7}$]
\label{cor:cs-majorant-scales}
Fix the preceding stage, the newly selected site $t$, the preparation
constants and the nonresonance thresholds. Assume common bounds on
$O_0,M_0,S_0$ for all sufficiently small $r_0>0$ and all approximations of the
preceding stage under consideration. Put
\[
 a=r_0^{3/7},\qquad\epsilon_0=C'_t r_0,\qquad
 A\asymp_t a^2/t,\qquad R_\alpha\asymp_t A,
 \qquad\mu_0=r_0/\epsilon_0.
\]
Use $\epsilon_\nu$ from Lemma~\ref{lem:cs-majorants}.
For \eqref{eq:restart-coupled-O}--\eqref{eq:closure-M}, take $D_\nu=C_\nu$ from
\eqref{eq:closure-envelope}, $K=\mathfrak D_A$ from
\eqref{eq:closure-domain-factor} and $\mu=\mu_0$.
Fix $R>0$, $(C,P,c)=(C_*,P_{\log},c_*)$, $C'_t>0$ and the
radius comparison constants independently of $r_0$ and of the
preceding approximation.
For an integer $N\ge0$, suppose the nonnegative sequences
$O_\nu,S_\nu,M_\nu$ satisfy \eqref{eq:cs-majorant-O}--\eqref{eq:cs-majorant-M}
for $0\le\nu<N$.

For sufficiently small $r_0>0$, \eqref{eq:cs-majorant-smallness} holds.
Uniformly in the number $N$ of completed steps and over the preceding
approximations under consideration,
\[
 \sup_{0\le\nu\le N}O_\nu=O_t(1),\qquad
 M^\sharp+\sum_{\nu=0}^N D_\nu S_\nu=O_t(\mathcal L^P).
\]
\end{corollary}

\begin{proof}
Since $K=O_t(r_0^{-6/7})$, \eqref{eq:cs-series-bounds} gives
\[
 KD_*=O_t(r_0^{1/7}\mathcal L^P),\qquad
 \vartheta=O_t(r_0\mathcal L^P),\qquad
 8O_0\mu T_*=O_t(r_0^2\mathcal L^{2P}).
\]
All three quantities tend to zero as $r_0\to0$ for any fixed $C'_t>0$.
The asserted bounds follow from
\eqref{eq:cs-O-bound}--\eqref{eq:cs-series-bounds} since
$D_0=C\mathcal L^P$ and $O_0,M_0,S_0$ are uniformly bounded.
\end{proof}

\emph{Choice of the amplitude scale.}
For the BO enlargement choose $C'_t$ large enough to cover the entry
bounds per unit $r_0$ before and after the shears, including
\eqref{eq:restart-repaired-entry}. Require also $C'_t\ge\max\{1,16CM_{\rm hi}\}$,
with $C$ from Corollary~\ref{cor:iter-majorants}. Then fix $r_0$
sufficiently small and choose an eligible stopping index $N_{\rm old}$
of the preceding stage (Definition~\ref{def:cs-stage})
with $\delta_{\rm old}\le\delta_{N_{\rm old}}\le c_t r_0^3$, as in
Table~\ref{tab:enlargement-order}. Thus
$\mathcal E_{r_0}^\kappa(R_0)\le\epsilon_0$ and $CM_{\rm hi}\mu_0\le1/16$.

At these scales,
\begin{equation}\label{eq:cs-opening-cost-dictionary}
 \frac{\epsilon_0}{A}+\frac{\epsilon_0}{R_\alpha}
       =O_t(r_0^{1/7}),\qquad
 \frac{\epsilon_0}{\kappa a^2}
       =O_t(\kappa^{-1}r_0^{1/7}),\qquad
 \frac{r_0^2}{R_\alpha}=O_t(r_0^{8/7}),
\end{equation}
where the parameter weight $\kappa>0$ is fixed before $r_0$.
The first bound enters the estimates on the larger domains, including
those for the unscaled derivative $\partial_\alpha$. The second applies
to any increment $G$ with $\|G\|^\kappa\le C\epsilon_0$, since
\eqref{eq:restart-parameter-norm} gives
$\operatorname{Lip}_\rho G\le C\epsilon_0/(\kappa a^2)$ at fixed $\eta$.
The third places the momentum graph inside the larger central disk
for sufficiently small $r_0$, since $|j\cdot y+\sum_n r_n|\le C_jr_0^2$
on the working tube.
All three bounds tend to zero after multiplication by any fixed power
of $1+|\log r_0|$.

\BOProofTarget{bo-first-exit}\emph{First-exit estimate at the BO scales.}
For the application in Theorem~\ref{thm:cs-enlargement}, we verify
the margins on the larger domains and the bound $Q_\nu<1$ at the
scales of Corollary~\ref{cor:cs-majorant-scales}.
At each partial flow we assume the other hypotheses of
Theorem~\ref{thm:restart-nonlinear} only up to and including that
flow, in particular the margins on the working and auxiliary tubes.

With the preparation data fixed, \eqref{eq:closure-envelope} and
\eqref{eq:closure-domain-factor} give
\[
 \sup_{\nu\ge0}\max\{(1+\nu)^2,2^\nu\}\,
 C_\nu\mathfrak D_A\epsilon_\nu
 =O\!\left(r_0^{1/7}(1+|\log r_0|)^{P_{\log}}\right).
\]
Indeed, $\mathfrak D_A\epsilon_0=O(r_0^{1/7})$ and
$(9/8)^\nu\ge1+\nu/8$ gives
$\epsilon_\nu\le\epsilon_0(\epsilon_0^{1/8})^\nu$.
Both weights are at most $4^\nu$, and
$4e^{c_*}\epsilon_0^{1/8}<1$ for small $r_0$.

At step $\nu$ the proof of Theorem~\ref{thm:restart-nonlinear}
uses only the preceding maps to bound the source of the current
equation $e$ by $\epsilon_e\le C_{\nu,e}\epsilon_\nu$. Once this
equation is solved, include $q_e=T_e^{\rm inv}\epsilon_e$ from
\eqref{eq:ordinary-match-q} in the maximum
$q_\nu=\max\{\epsilon_\nu,\max_e q_e\}$ over the equations solved so far.
Up to a possible first exit, the displacement estimate in that proof,
based on \eqref{eq:frame-effective-size} and
\eqref{eq:central-domain-cost}, bounds each normalized displacement
in either time direction by $C_\nu\mathfrak D_A\epsilon_\nu$.

In Subsection~\ref{subsec:restart-coupled} each interval involves a
bounded number of partial flows. The normalized radial gap on the
larger domains is at least $7\lambda_\nu/(8L_0)$ per interval, and
the angular gap is $\delta_\nu$. Here $\lambda_\nu$ is proportional
to $(1+\nu)^{-2}$ and $\delta_\nu$ to $2^{-\nu}$. For sufficiently
small $r_0$ the supremum estimate above makes the sum of the
displacements in each interval less than one eighth of each gap.
This excludes a first exit for times of absolute value at most one
and leaves a common interior margin for the images at both labels in
Lemma~\ref{lem:restart-tame-jets}. Cauchy's estimates on the remaining
margins and the shear bound $C_{m,\delta}q_\nu/A$ give $Q_\nu<1$,
since \eqref{eq:closure-envelope} absorbs the margin constants and
$A^{-1}\le\mathfrak D_A$.

\emph{Summation of the normal propagator estimates.}
Consider $N$ completed steps at these scales under the hypotheses of
Theorem~\ref{thm:restart-nonlinear}. Write $S_{\nu,*}$ for the bound
on the off-diagonal remainder after $B_1,C_1$ and
before Fourier truncation for $F^2$. The estimate following
Proposition~\ref{prop:restart-affine-feed} bounds the remainder
$U-T_g$ of the normal propagator of $F^2$ in both norms of
\eqref{eq:frame-map-symbol} by $C_\delta(S_{\nu,*}+q_\nu)$.

Use \eqref{eq:closure-q} and \eqref{eq:restart-intermediate-source}
with preliminary constants as in \eqref{eq:closure-envelope}. Since
$r_\nu/R+r_\nu^2/A\le (R^{-1}+1)\mu_0\epsilon_\nu$ by
$r_\nu=\mu_0\epsilon_\nu$ and $r_\nu/A\le1$, we obtain
\[
 q_\nu\le\widehat C_\nu\epsilon_\nu,\qquad
 S_{\nu,*}\le\widehat C_\nu
 \bigl[S_\nu+(1+\mu_0M_\nu)\epsilon_\nu q_\nu\bigr].
\]
As in \eqref{eq:closure-envelope}, choose $C_*,P_{\log},c_*$
before $r_0$ so that $D_\nu=C_\nu$
dominates the finite products of preliminary constants used here
and in Lemma~\ref{lem:iter-batch-primitives}. Substitution gives
\[
 C_\delta(S_{\nu,*}+q_\nu)
 \le D_\nu\bigl[S_\nu+\epsilon_\nu+(1+\mu_0M_\nu)\epsilon_\nu^2\bigr].
\]
Since $\epsilon_\nu^2\le\epsilon_0\epsilon_\nu$ and $M_\nu\le M^\sharp$,
\[
 \sum_{\nu<N} C_\delta(S_{\nu,*}+q_\nu)
 \le W_N+D_*\bigl[1+\epsilon_0(1+\mu_0 M^\sharp)\bigr].
\]
By \eqref{eq:cs-M-bound}--\eqref{eq:cs-S-sum} this bound is uniform
in $N$ at fixed $r_0$. The term $D_0S_0$ in $W_N$ need not be small.

\emph{Why an initial strong bound is needed.}
Let $\mathcal N$ be the set of positive normal sites and consider
\begin{equation}\label{eq:cs-strong-necessity}
 Q_L(w)=c_4\sum_{\substack{n\in\mathcal N\\ n\le L}}(w_nw_{-n})^2,
 \qquad c_4\in\mathbb R\setminus\{0\}.
\end{equation}
Since $|Q_L(w)|\le |c_4|\|w\|_{\mathcal A_0}^4$, Cauchy's estimate
on a slightly larger ball bounds all Cartesian derivatives of each
fixed order uniformly in $L$. The quadratic jet at the origin
vanishes, so we may take $S_0=0$. Finite support gives a zero
principal symbol. For $n\in\mathcal N$ with $n\le L$ the normalized diagonal of
Corollary~\ref{cor:global-diagonal} satisfies
\[
 d_n(Q_L)=4c_4n w_nw_{-n},\qquad
 D^2\!\left(d_n(Q_L)\right)(0)[e_n,e_{-n}]=4c_4n .
\]
Each polynomial has a finite strong bound. On a smaller ball with
fixed margin $\eta>0$, the same corollary gives
$M_{Q_L}\ge |c_4|\eta^2 L/2$ for $L\in\mathcal N$.
Thus even with $S_0=0$ the scalar and Cartesian derivative bounds
cannot give a uniform $M_0$. In the proof of
Theorem~\ref{thm:cs-enlargement},
finite preparation supplies the strong Cartesian bounds. The smallness of
$\delta_{\rm old}$ controls the contribution of the transported
defect through the polar substitution \eqref{eq:prep-polar} and
the two entry shears.


\subsection{Updating the diagonal primitives}

For each remaining normal mode $n$, let $\beta_n$ denote the diagonal
primitive, the zero-mean, zero-charge solution of
\[
 \omega\cdot\partial_\theta\beta_n=g_n-\bar g_n,\qquad
 g_n=\Omega_n-n^2,\qquad \bar g_n=\langle g_n\rangle .
\]
We compute both frequency means on the set $D^-$ entering each full
signed nonresonance test. On the retained set $D^+\subseteq D^-$
the divisors without normal factors suffice to update $\beta_n$.

\emph{Order of the updates.}
Index the tests by $i=1,\ldots,J_\nu$ in the order of
\S\ref{subsubsec:ordered-inner-step}. At each test we estimate the
changes made by the preceding operation. Before $F^y$ the means are
unchanged. We measure its effect before $C_y$. Each $C$ shear fixes
both means, so the previous test suffices if the threshold stays the
same or decreases. Even counting a test before each of the
\hyperlink{inner-equation-order}{nine equations} and the terminal
update separately gives $J_\nu\le J_{\rm sub}=10$, excluding the two
entry tests. Include the angular losses in $L_0$ before choosing the
widths in \eqref{eq:iter-positive-width}.

Write $\beta_{\nu,0,n}$ for the incoming primitive and $\beta_{\nu,i,n}$
for its value after update $i$. Put
\[
 B_{\nu,i}=\sup_n\|\beta_{\nu,i,n}\|^\kappa,\qquad
 \mathfrak b_{\nu,i}=\sum_{h=1}^i\sup_n
      \|\beta_{\nu,h,n}-\beta_{\nu,h-1,n}\|^\kappa,\qquad
 \mathfrak b_\nu=\mathfrak b_{\nu,J_\nu}.
\]
Use the weighted angular Wiener norm on the incoming strip and labels
for $B_{\nu,0}$. Measure each subsequent primitive and its increment
on the strip and retained set after that update. Restriction has norm
at most one, so
\[
 B_{\nu,i}\le B_{\nu,0}+\mathfrak b_{\nu,i},\qquad
 B_{\nu+1,0}\le B_{\nu,J_\nu}.
\]

\begin{lemma}[Primitive estimates at successive tests]
\label{lem:iter-batch-primitives}
Use the entry bounds of Lemma~\ref{lem:restart-primitive-entry},
the schedules of Proposition~\ref{prop:iter-positive-strip} and the
scales and uniform bounds of Corollary~\ref{cor:cs-majorant-scales}.
Fix $\kappa>0$ before choosing $a$ and restrict the metric $d_a$
of \eqref{eq:restart-parameter-norm} to each successive set.
By \eqref{eq:restart-primitive-entry-bound}, $B_{0,0}\le B_0$.
Put $B_*=B_0+1$ and $W_*=W_{\rm ent}+1$.

Suppose the bounds of Subsection~\ref{subsec:restart-coupled} hold
through the preceding update. Use \eqref{eq:closure-q}--\eqref{eq:closure-M}
for completed steps. Within a step use Theorem~\ref{thm:restart-nonlinear}
only through the last operation performed, with
\eqref{eq:restart-intermediate-source} for the source.
Take $q_\nu$ to be the maximum of $\epsilon_\nu$ and the sizes
$q_e$ of the equations solved so far. Only a completed step gives
\eqref{eq:closure-S}.

At update $i$ write $(g_n,\omega,\beta_n)$ for the preceding data.
Use the cotangent angle map $\Theta$ at the test before $C_y$ and
put $\Theta=\Id$ elsewhere. On $D^-$ write
\[
 d_{\nu,i,n}=g_n^{\rm new}-g_n\circ\Theta,\qquad
 \omega^{\rm new}-\omega=(\omega'-\omega)+\Delta\omega .
\]
Before $C_y$, $\omega'$ is the mean after cotangent transport and
$\Delta\omega=0$. At all other tests $\omega'=\omega$.
Let $\widehat C_\nu$ denote preliminary bounds of the form
\eqref{eq:closure-envelope}, which may differ between estimates.
Assume on $D^-$ that
\begin{equation}\label{eq:iter-batch-diagonal-feed}
 \Delta_{\nu,i}:=\sup_n\|d_{\nu,i,n}\|^\kappa
 \le \widehat C_\nu\left[
 \epsilon_\nu S_\nu+\epsilon_\nu q_\nu+
 M_\nu r_\nu q_\nu(R^{-1}+r_\nu/A)\right]
\end{equation}
and
\begin{equation}\label{eq:iter-batch-frequency-feed}
 \|\Delta\omega\|^\kappa
 \le \widehat C_\nu\bigl(\epsilon_\nu q_\nu+O_\nu r_\nu q_\nu\bigr).
\end{equation}
For $F^y$ let $Y_{\rm osc},Y_{\rm osc}^\prime$ be the zero-mean
tangential coefficients before and after the map. Assume
$\|Y_{\rm osc}\|^\kappa+\|Y_{\rm osc}^\prime\|^\kappa
\le\widehat C_\nu\epsilon_\nu$ on the set entering the $C_y$ test,
with the angle displacement and its derivative controlled by $q_\nu$
after the allocated losses.

For sufficiently small $\epsilon_0$ the following bounds hold
uniformly over the preceding approximations and through any finite
sequence of updates.

\emph{Means before each test.}
Let $(\omega_0,\bar g_{0,n})$ be the means at the full entry test
after the entry shears. For each inner update $u=(\nu,i)$ put
$\Delta_u\omega=\omega^{\rm new}-\omega$ and
$\Delta_u\bar g_n=\langle g_n^{\rm new}-g_n\rangle$ on its entering
set $D_u^-$. Summing through the current test, we have
\[
 \sum_u\left(\|\Delta_u\omega\|^\kappa_{D_u^-}+
       \sup_n\|\Delta_u\bar g_n\|^\kappa_{D_u^-}\right)
 \le\delta_{\rm mean}:=C_t\epsilon_0(1+|\log\epsilon_0|)^{P'} .
\]
On the current $D^-$ this bounds $\|\omega^{\rm new}-\omega_0\|^\kappa$
and $\sup_n\|\bar g_n^{\rm new}-\bar g_{0,n}\|^\kappa$. We also have
$\sup|\omega^{\rm new}|_\infty+\Lip_{d_a}\omega^{\rm new}
\le W_{\rm ent}+1/2$.

\emph{Primitives on the retained sets.}
With the common $C_\nu$ of \eqref{eq:closure-envelope}, we have
\begin{equation}\label{eq:closure-B}
 \mathfrak b_{\nu,i}\le C_\nu\left[
  \epsilon_\nu(1+B_*+S_\nu)
       +(1+\mu_0M_\nu)\epsilon_\nu^2\right]
 \qquad(1\le i\le J_\nu).
\end{equation}
The sums $\sum_{\nu<N}\mathfrak b_\nu+\mathfrak b_{N,i}$ have a common
upper bound less than $1/2$. Thus $B_{\nu,i}\le B_0+1/2$ at every
update and $\sum_\nu\mathfrak b_\nu<1/2$ along an infinite iteration.
\end{lemma}

\begin{proof}
\emph{Data available before the test.}
Consider the first update $(N,i)$ at which an inductive bound might
fail. Apply Lemma~\ref{lem:cs-majorants} with
$(D_\nu,K,\mu)=(C_\nu,\mathfrak D_A,\mu_0)$.
The $N$ completed steps already give
\[
 M_N\le M^\sharp,\qquad
 W_N=\sum_{\nu=0}^N C_\nu S_\nu=O_t(\mathcal L^{P_{\log}})
\]
by \eqref{eq:cs-M-bound}, \eqref{eq:cs-S-sum} and
Corollary~\ref{cor:cs-majorant-scales}. At $N=0$ these are entrance
bounds. For the current ordinary norm, the intermediate estimate of
Theorem~\ref{thm:restart-nonlinear} gives
\[
 O_{N,i}\le O_0\prod_{\nu=0}^N(1+\mathfrak D_A C_\nu\epsilon_\nu)
       \le O_0\exp(\mathfrak D_A D_*)\le 2O_0 .
\]

We verify \eqref{eq:iter-batch-diagonal-feed} and
\eqref{eq:iter-batch-frequency-feed} for the BO step.
Before $F^y$ we have $d_{\nu,1,n}=0$. The incoming primitive
restricts to the retained set by uniqueness, even if the first inner
threshold $\gamma_0$ differs from $\gamma_{\rm ent}$.
Before $C_y$ the cotangent
calculation preceding Table~\ref{tab:split-step} gives
$d_{\nu,i,n}=0$ and bounds the new oscillatory part by
$O_{\delta_\nu}(h_\nu\epsilon_\nu+\epsilon_\nu q_\nu)$.
Since $F^y$ fixes the normals, \eqref{eq:central-common-exact-difference}
gives no projection correction and the $B$ shear is the identity.
In the other batches the two estimates follow from
\eqref{eq:restart-proved-batch-diagonal} and
\eqref{eq:restart-proved-batch-frequency} through each operation.

In particular, before $B_1$ the projection
\eqref{eq:iter-mass-projection} removes the term $na_*$ in the
normal frequencies arising from the common symbol mean $a_*$.
It changes the tangential mean $\omega_1=\av{\widehat H_y|_0}$ to
$\omega_B=\omega_1-j\av{a_*}$. Before $C_1$ the $B_1$ shear adds
$j\langle Y_1\cdot B_\theta\rangle$ by \eqref{eq:central-B-actual-mean}.
It preserves the projected normal diagonal by zero charge.
Each $C$ shear fixes the slice $\alpha=0$ pointwise. Thus
$d_{\nu,i,n}=0$ at the tests following these shears.

\emph{Transport and the new means.}
For the cotangent map put $\beta_n^c=\beta_n\circ\Theta$.
The exact conjugacy
\[
 D\Theta(\omega'+Y_{\rm osc}^\prime)=(\omega+Y_{\rm osc})\circ\Theta
\]
and the chain rule give
\[
 D\beta_n^c\,\omega'
  =(D\beta_n\circ\Theta)(\omega+Y_{\rm osc}\circ\Theta)
       -D\beta_n^c\,Y_{\rm osc}^\prime .
\]
Since $g_n=\bar g_n+D\beta_n\,\omega$, it follows that
\begin{align}
 g_n\circ\Theta-\omega'\cdot\partial_\theta\beta_n^c
   &=\bar g_n+E_n^{\rm tr},                                      \label{eq:iter-primitive-identity}\\
 E_n^{\rm tr}&=-(Y_{\rm osc}\circ\Theta)\cdot(D\beta_n\circ\Theta)
                         +Y_{\rm osc}^\prime\cdot D\beta_n^c.
                                                        \label{eq:iter-primitive-error}
\end{align}
By Cauchy's estimate in the angles and the bounds on the two
oscillatory coefficients, on the smaller strip we have
\[
 \sup_n\|E_n^{\rm tr}\|^\kappa
     \le C_{\delta_\nu}\widehat C_\nu\epsilon_\nu B_{\nu,i-1}.
\]
At every other update put $\beta_n^c=\beta_n$
and $E_n^{\rm tr}=0$. Then \eqref{eq:iter-primitive-identity} still holds.
Write $d_n=d_{\nu,i,n}$. On $D^-$, averaging
$g_n^{\rm new}=g_n\circ\Theta+d_n$ gives
\begin{equation}\label{eq:iter-batch-mean}
 \bar g_n^{\rm new}=\bar g_n+\langle E_n^{\rm tr}+d_n\rangle.
\end{equation}
Thus the normal mean can change even when $d_n=0$.
For the tangential mean at the cotangent map, periodicity of
$\Theta(\theta)-\theta$ gives $\langle D\Theta\rangle=I$.
Averaging the same conjugacy yields
\begin{equation}\label{eq:iter-cotangent-frequency-mean}
 \omega'-\omega
   =\langle Y_{\rm osc}\circ\Theta-D\Theta\,Y_{\rm osc}^\prime\rangle .
\end{equation}
The field bounds on the smaller strip give
$\|\omega'-\omega\|^\kappa\le\widehat C_\nu\epsilon_\nu$.
At the other tests \eqref{eq:iter-batch-frequency-feed} gives
$\|\Delta\omega\|^\kappa\le(1+2O_0\mu_0)\widehat C_\nu\epsilon_\nu q_\nu$
since $O_\nu\le 2O_0$ and $r_\nu=\mu_0\epsilon_\nu$.

\emph{Bounds on the entering set.}
For each $\nu\le N$, sum over the updates $u$ reached in step $\nu$,
including the current test if $\nu=N$. Use the incoming primitive bound
$B_*$, the preliminary estimate $q_\nu\le\widehat C_\nu\epsilon_\nu$
from \eqref{eq:closure-q} and $r_\nu/A\le r_0/A\le1$.
By \eqref{eq:iter-batch-diagonal-feed}, \eqref{eq:iter-primitive-error},
\eqref{eq:iter-batch-mean} and the tangential estimates just proved,
\begin{align*}
 &\sum_{u\ \mathrm{in\ step}\ \nu}
   \left(\|\Delta_u\omega\|^\kappa_{D_u^-}
         +\sup_n\|\Delta_u\bar g_n\|^\kappa_{D_u^-}\right)\\
 &\qquad\le C_\nu\left[\epsilon_\nu(1+B_*+S_\nu)
                  +(1+\mu_0M_\nu)\epsilon_\nu^2\right].
\end{align*}
Here $C_\nu$ absorbs the finite products of preliminary bounds
and the factor $J_{\rm sub}$. Each summand uses only the primitive
available before its test. Since $\epsilon_\nu\le\epsilon_0$, summing the right-hand
sides through step $N$ gives
\begin{align*}
 &\sum_{\nu=0}^N C_\nu\left[\epsilon_\nu(1+B_*+S_\nu)
                  +(1+\mu_0M_\nu)\epsilon_\nu^2\right]\\
 &\qquad\le (1+B_*)D_*+\epsilon_0W_N
                  +(1+\mu_0M^\sharp)\epsilon_0D_*
          =O_t(\epsilon_0\mathcal L^{P_{\log}})
\end{align*}
by \eqref{eq:cs-series-bounds} and Corollary~\ref{cor:cs-majorant-scales}.
This gives the stated $\delta_{\rm mean}$. Restricting the increments
to the current $D^-$ and telescoping gives the bounds relative to the
entry means.
Take $\delta_{\rm mean}<\tfrac12\min(1,\kappa)$. By
\eqref{eq:restart-parameter-norm} the increase in
$\sup|\omega|_\infty+\operatorname{Lip}_{d_a}\omega$ is at most
$\max(1,\kappa^{-1})\delta_{\rm mean}<1/2$. The change of each normal
mean has weighted norm at most $\delta_{\rm mean}$ and Lipschitz
seminorm at most $\delta_{\rm mean}/\kappa$. Thus both bounds on
the normal means in Subsection~\ref{subsec:restart-coupled} also hold.

The test before $B_1$ uses $\omega_B$, but the central equations
in Lemma~\ref{lem:restart-common-feed} require a bound for $\omega_1$.
On the working tube, \eqref{eq:central-common-feed-proved} uses the
bound $C_{\nu,F^1}\epsilon_\nu$ for the full perturbation at the
input of $F^1$ from \S\ref{subsubsec:ordered-inner-step}.
It requires no estimate for either subsequent shear. Thus
\[
 \Lip_{d_a}\omega_1
 \le \Lip_{d_a}\omega_B+
       |j|_\infty\widehat C_\nu\epsilon_\nu q_\nu/\kappa\le W_* .
\]
Indeed, the second term is less than $1/2$ uniformly in $\nu$ for
small $\epsilon_0$ by \eqref{eq:closure-q} through the affine solve.
On modes with $k\cdot j=0$ we have $k\cdot\omega_1=k\cdot\omega_B$.

\emph{Inversion on the retained set.}
Now impose the signed test at $\omega^{\rm new}$ and $\bar g_n^{\rm new}$.
To update the primitive, set
\[
 f_n:=E_n^{\rm tr}+d_n-\Delta\omega\cdot D\beta_n^c
     =g_n^{\rm new}-\bar g_n-\omega^{\rm new}\cdot\partial_\theta\beta_n^c .
\]
By \eqref{eq:iter-frozen-N} and equivariance of $\Theta$ under translations
along $j$, both $g_n^{\rm new}$ and $\beta_n^c$ have zero spatial charge.
Thus $f_n$ has zero charge and $\langle f_n\rangle=\langle E_n^{\rm tr}+d_n\rangle$.
The component of $\Delta\omega$ parallel to $j$ drops out of the
derivative but enters the full signed test. On $D^+$ divide the
Fourier coefficients with $k\ne0$, $k\cdot j=0$ by
$\mathrm i k\cdot\omega^{\rm new}$ and put
\begin{align}
 \beta_n^{\rm new}
  &=\beta_n^c-\langle\beta_n^c\rangle
    +(\omega^{\rm new}\cdot\partial_\theta)^{-1}
                       (f_n-\langle f_n\rangle).
 \label{eq:iter-batch-primitive}
\end{align}
Substitution gives
$g_n^{\rm new}=\bar g_n^{\rm new}
 +\omega^{\rm new}\cdot\partial_\theta\beta_n^{\rm new}$.

Let $I_\nu$ bound the inverse in \eqref{eq:iter-batch-primitive}
throughout step $\nu$. For $D_k=k\cdot\omega^{\rm new}$ at two retained
labels $\lambda,\lambda'$,
\[
 \left|D_k(\lambda)^{-1}-D_k(\lambda')^{-1}\right|
 =\frac{|k\cdot(\omega^{\rm new}(\lambda)-\omega^{\rm new}(\lambda'))|}
 {|D_k(\lambda)D_k(\lambda')|}.
\]
For threshold $\gamma$ the inverse in the weighted angular Wiener
norm therefore costs at most
\[
 C\delta_\nu^{-(2\tau+1)}
      \bigl(\gamma^{-1}+\kappa W_*\gamma^{-2}\bigr).
\]
Indeed, the allocated strip loss absorbs $\langle k\rangle^{2\tau+1}$
as in the proof of \eqref{eq:iter-geometric-inverse}. For $I_\nu$ use
the terminal threshold $\gamma_{\nu+1}=\gamma_\nu/2$, which increases
this bound by at most a factor of four.

Write $h=\Theta-\Id$ for the periodic angular displacement. Then
\[
 \beta_n^c-\beta_n
   =\int_0^1 D\beta_n(\theta+th(\theta))\,h(\theta)\,dt,\qquad
 \langle\beta_n^c\rangle=\langle\beta_n^c-\beta_n\rangle .
\]
On a smaller strip the integral is bounded in the weighted norm by
$\widehat C_\nu q_\nu B_{\nu,i-1}$. For differences at two labels,
a change of evaluation point costs one further angular derivative and
a difference of $h$. Cauchy's estimate and the passage to the Wiener
norm use fixed subdivisions of the reserved strip loss.
In $f_n$ the terms $E_n^{\rm tr}$, $d_n$ and
$-\Delta\omega\cdot D\beta_n^c$ give the three terms in brackets
below, respectively. Since $\langle\beta_n\rangle=0$,
\eqref{eq:iter-batch-primitive} gives
\begin{align}
 \sup_n\|\beta_n^{\rm new}-\beta_n\|^\kappa
 &\le \widehat C_\nu q_\nu B_{\nu,i-1}\notag\\
 &\quad+I_\nu \widehat C_\nu\left[
       \epsilon_\nu B_{\nu,i-1}+\Delta_{\nu,i}
                   +\epsilon_\nu q_\nu B_{\nu,i-1}\right],
 \label{eq:iter-batch-primitive-cost}
\end{align}
where both old and new functions are restricted to the new parameter
set and strip. When $\Theta=\Id$, the first term on the right of
\eqref{eq:iter-batch-primitive-cost} may be omitted.

\emph{Summation of the primitive increments.}
Substitute \eqref{eq:iter-batch-diagonal-feed},
$q_\nu\le\widehat C_\nu\epsilon_\nu$ and $r_\nu=\mu_0\epsilon_\nu$
in \eqref{eq:iter-batch-primitive-cost}. With $R$ fixed,
$r_\nu/A\le1$ and $B_{\nu,i-1}\le B_*$, summing through at most
$J_{\rm sub}$ updates gives \eqref{eq:closure-B}. The common
$C_\nu$ includes the inverse and Cauchy costs in these products.
The numerical sum estimated above thus also bounds
$\sum_{\nu<N}\mathfrak b_\nu+\mathfrak b_{N,i}$ by a quantity
uniformly less than $1/2$. Hence $B_{N,i}\le B_0+1/2$, which
closes the induction.
\end{proof}

In an enlargement, Theorem~\ref{thm:cs-enlargement} uses the bounds
on $D^-$ to verify \eqref{eq:cs-arithmetic-input} before each test.
Lemma~\ref{lem:cs-uniform-exclusion} then bounds the excluded measure.
Lemma~\ref{lem:canonical-seed} treats the single-site initialization.

\paragraph{Terminal primitive and frequency means.}
Write $g_{\nu,0,n}$ and $g_n^+$ for the normal corrections at the
start of step $\nu$ and at the terminal test, respectively.
After the cotangent map $\Theta$, all angle shifts preserve zero-charge
functions. Thus on the labels entering the terminal test,
\begin{equation}\label{eq:iter-terminal-diagonal}
 g_n^+=g_{\nu,0,n}\circ\Theta+\sum_{i=1}^{J_\nu}d_{\nu,i,n}.
\end{equation}
The change in the normal mean is
$\langle E_n^{\rm tr}+\sum_{i=1}^{J_\nu}d_{\nu,i,n}\rangle$ by
\eqref{eq:iter-batch-mean}, since only the cotangent map contributes
to \eqref{eq:iter-primitive-error}. The final shear $C_2$ fixes both
means and the threshold decreases to $\gamma_{\nu+1}$ by the schedule
following \eqref{eq:iter-geometric-gamma}. By uniqueness on the
zero-mean, zero-charge subspace, direct inversion for
$g_n^+-\bar g_n^+$ gives the same primitive as restriction of the
one obtained by the successive updates \eqref{eq:iter-batch-primitive}.

\subsection{Dependence of the frequencies on \texorpdfstring{$\eta$ and $\rho$}{eta and rho}}

We add a site $t$ to a stage with $d\ge1$ tangential sites.
For each sufficiently small $r_0$, take any eligible
stopping index $N_{\rm old}$ of the preceding iteration
(Definition~\ref{def:cs-stage}) satisfying
$\delta_{N_{\rm old}}\le c_t r_0^3$. The estimates below are uniform
over these indices.

Let $E_{t,N_{\rm old}}$ be the set of labels retained by the two
zero-action tests. For $x\in E_{t,N_{\rm old}}$ set $\eta=\omega_{N_{\rm old}}(x)$ and take
$\rho\in[a^2,2a^2]$. In the entry and inner tests the new angular
index $\ell$ ranges over all integers allowed by momentum conservation.
Use the parameter sets of Lemma~\ref{lem:restart-primitive-entry}.
On the prepared product $D_{\rm prep}$ let
$F=\omega_1-j^+\langle a_*\rangle$ be the projected reduced tangential
mean before the entry shears. On the set $D_{\rm sc}$ retained by the
scalar test, the shears preserve the projected normal diagonal.
Thus $G_n=\bar g_{0,n}$ in the notation of
Subsection~\ref{subsec:cs-chart-closure}. The shears change $F$ to $\omega_0$
at the full entry test, with $\|\omega_0-F\|^\kappa\le C_t a\epsilon_0$
by \eqref{eq:restart-entry-mean-correction}.

Suppose the inductive bounds hold through the operations preceding
the current inner test. On its entering set $D^-\subseteq D_{\rm ent}$,
Lemma~\ref{lem:iter-batch-primitives} bounds the inner increments
$\omega-\omega_0$ and $\bar g_n-\bar g_{0,n}$ by $\delta_{\rm mean}$
in the weighted norm, uniformly in $n$.

\BOProofTarget{bo-pair-increments}Since $D^-$ need not be a product,
we use \eqref{eq:restart-parameter-norm} directly for arbitrary pairs
in $D^-$. Writing $\omega-F=(\omega_0-F)+(\omega-\omega_0)$ gives
\[
 \operatorname{Lip}_{d_a}(\omega-F)
 \le\kappa^{-1}(C_t a\epsilon_0+\delta_{\rm mean}),\qquad
 \sup_n\operatorname{Lip}_{d_a}(\bar g_n-\bar g_{0,n})
 \le\delta_{\rm mean}/\kappa .
\]
Subsection~\ref{subsec:cs-chart-closure} combines these estimates with
\eqref{eq:cs-normalized-inverse} to obtain \eqref{eq:cs-chart-update}.

At fixed $\rho$, the Lipschitz seminorm in $\eta$ of each inner
increment is at most $\delta_{\rm mean}/\kappa$. The proof of
Theorem~\ref{thm:cs-enlargement} uses these bounds on each slice to
verify \eqref{eq:cs-arithmetic-input} before the test.
At fixed $\eta$ the corresponding seminorm in $\rho$ is at most
\[
 \frac{\delta_{\rm mean}}{\kappa a^2}
 =O_t\!\left(\kappa^{-1}r_0^{1/7}(1+|\log r_0|)^{P'}\right)=o(1)
\]
as $r_0\to0$ with $t,\kappa$ fixed, since $a=r_0^{3/7}$ and
$\epsilon_0=C'_tr_0$. For $\omega-F$ the entry correction adds at
most $C_t\epsilon_0/(\kappa a)=O_t(\kappa^{-1}r_0^{4/7})$ to this
last bound.


\subsection{Decay of the defect on fixed Cartesian domains}
\label{subsec:cs-fixed-defect}

Here $N$ counts completed steps of the current iteration. We estimate
the Taylor coefficients of $R_N$ on the shrinking tube and extend
the weighted Taylor polynomial $E_N$ to fixed Cartesian products.

\begin{lemma}[A uniform estimate for the weighted Taylor polynomial]
\label{lem:cs-fixed-defect}
Fix a finite stage and let $H_N$ be its Hamiltonian after $N$ inner steps.
Write $|_0$ for evaluation at $y=w=\alpha=0$ with the angle and label
fixed. Let $N_N$ be the sum of the mean energy $\langle H_N|_0\rangle_\theta$
and the retained form \eqref{eq:iter-frozen-N}, with the tangential and
central means and the full coefficient of each $w_{-n}w_n$. Suppose $R_N=H_N-N_N$
is holomorphic on the tube $D(s_N,r_N)$ of
Subsection~\ref{sec:prepared-ordinary-matching} at exponent $p>1/2$,
real on the real slice, and invariant under spatial translations. Assume
\[
 \mathcal E_{r_N}^{\kappa}(R_N)\le\epsilon_N,\qquad
 r_N\le r_0,\qquad s_N\ge s_\infty>0.
\]
With weights two for $y,\alpha$ and one for $w$, the defect is
\[
 E_N=\mathcal J R_N=R_N|_0+Y_N(\theta)\cdot y
       +\alpha u_N(\theta)+\ell_N(\theta)[w]
       +\mathcal Q_N^{(2)}(\theta,w).
\]
Here $Y_N=(R_N)_y|_0$ and $u_N=(R_N)_\alpha|_0$ have zero angular mean.
For positive remaining indices $n,m$ let
$(A_N)_{nm}=D_w^2E_N[e_{-n},e_m]$. This mixed block has zero
diagonal. The same-sign blocks include the squares $w_{\pm n}^2$.
On the zero section before Fourier truncation, suppose $S_N$ bounds
the mixed-pair seminorm for $n\ne m$ at width $s_N$ and the
$\mathcal I_{\rho_{\rm sp}}$ norm of the reflected signed remainder at
width $s_N-a_{\rm sp}|j|_1$, as defined before
\eqref{eq:ordinary-wide-strong}.

Fix Cartesian radii independent of $N$ and an angular strip of width
$0<s'<s_\infty-a_{\mathrm{sp}}|j|_1$ as in \eqref{eq:fixed-spatial-ladder}.
Let $\|\cdot\|_{\rm fix}$ be the maximum of the following norms.
\begin{enumerate}
\item On the $\mathcal A_0$ ball take the scalar, its unscaled
$\alpha$-derivative, its $\mathcal A_0$-valued symbol and its
normalized mixed remainder, including the diagonal.
\item On the $h^p$ ball take the normal field in $h^{p-1}$.
\item On the $\mathcal W_b$ ball take the reflected signed Hessian
remainder in $\mathcal I_{\rho_{\rm sp}}$, including the same-sign squares.
\end{enumerate}
Include the prescribed finite-order derivatives on smaller domains.
Use the parameter norm \eqref{eq:restart-parameter-norm} of this stage
throughout, comparing all pairs of retained labels at the same
centered phase variables.
Then the principal symbol $c_E$ of $E_N$ has zero spatial mean,
$\widehat c_E(0)=0$, and
\begin{equation}\label{eq:cs-fixed-defect-bound}
 \|E_N\|_{\rm fix}\le C_{\rm stage}
                           (\epsilon_N+S_N).
\end{equation}
The constant is independent of $N$. Set
$\delta_N=C_{\rm stage}(\epsilon_N+S_N)$.
As $N\to\infty$, $\delta_N\to0$ uniformly over finite iterations of
length $N$ satisfying Lemma~\ref{lem:cs-majorants} with the same
numerical data, domain margins and initial bounds.
\end{lemma}

\begin{proof}
\emph{Coefficients on the shrinking tube.}
The field norm \eqref{eq:prep-field-norm} controls $(R_N)_y$,
$r_N^{-2}(R_N)_\theta$ and $r_N^{-1}X^w_{R_N}$, and
\eqref{eq:iter-aug-norm} also controls $(R_N)_\alpha$.
Cauchy's estimate for $D_wX^w_{R_N}|_0$ costs $r_N^{-1}$, canceling
the factor $r_N$ in the bound on $X^w_{R_N}$. Thus weighted Taylor
projection as in Lemma~\ref{lem:iter-central-calculus} gives,
on a fixed smaller angular strip,
\begin{align*}
 \|Y_N\|+\|u_N\|
       +\|X_{\mathcal Q_N^{(2)}}^w\|_{h^p\to h^{p-1}}
     &\le C\epsilon_N,\\
 \|X_{\ell_N}^w\|_{h^{p-1}}
     &\le Cr_N\epsilon_N,\\
 \|R_N|_0\|&\le Cr_N^2\epsilon_N.
\end{align*}
Since $N_N$ includes the mean energy, $R_N|_0$ has zero angular mean.
Recovering its nonzero Fourier coefficients from $(R_N)_\theta|_0$
on a smaller strip gives the last inequality.

\emph{Extension to fixed balls.}
The mixed normal field has entries $\mathrm i n(A_N)_{nm}$. Test the quadratic
field on $e_m$ at output $n$ and on $e_{-n}$ at output $-m$.
By Hessian symmetry at the same complex angle, as in
\eqref{eq:ordinary-match-entry}, we obtain
\[
 |(A_N)_{nm}|\le C\epsilon_N\min\{(m/n)^p,(n/m)^p\}\le C\epsilon_N .
\]
The same argument bounds the other signed blocks. The constant
normal forcing gives
$|(\ell_N)_n|\le Cr_N\epsilon_N|n|^{-p}$. Since
$\|w\|_{\cA_0}=\sum_n|w_n|$, the linear term satisfies
\[
 \sum_n |(\ell_N)_n w_n|
 \le \sup_n |(\ell_N)_n|\,\|w\|_{\cA_0}
 \le Cr_N\epsilon_N\|w\|_{\cA_0}.
\]
The uniform entry bounds on the signed quadratic blocks likewise give
$|\mathcal Q_N^{(2)}(\theta,w)|\le C\epsilon_N\|w\|_{\cA_0}^2$.
These entries define a bounded linear functional and a bounded bilinear
form on $\mathcal A_0$. They agree with the original coefficients on
finite sequences, hence on $h^p$ by density and $h^p\hookrightarrow\mathcal A_0$.
This extends the polynomial $E_N$ to the fixed ball.

\emph{The symbol and the signed remainder.}
Choose $s'<s''<s_\infty-a_{\rm sp}|j|_1$ and put
$\sigma=s_\infty-s''-\rho_0|j|_\infty>0$ by \eqref{eq:fixed-spatial-ladder}.
On the angular Fourier support of a coefficient of spatial charge $d$,
we have $|d|=|j\cdot k|\le |j|_\infty|k|_1$. Thus
\[
 e^{s''|k|_1+\rho_0|d|}\le e^{(s_\infty-\sigma)|k|_1}.
\]
Estimate the Fourier coefficients on the strip of width
$s_\infty-\sigma/2$ and sum with the remaining margin $\sigma/2$.
This gives exponential decay in $|n|$ for the linear term and in
$n+m$ for same-sign entries.

For the mixed block $j\cdot k=d=n-m$, so for $d\ne0$ on the strip
of width $s''$,
$\|(A_N)_{m+d,m}\|^\kappa_{\sup}\le C_{\rm stage}\epsilon_N e^{-\rho_0|d|}$.
Summing rows and columns gives Schur bounds at any smaller spatial weight.
For $d\ne0$, denote the coefficient in the mixed-pair bound by
$\widehat c_E(d)$. Then
\[
 \|(A_N)_{m+d,m}-\widehat c_E(d)\|^\kappa_{\sup}
 \le S_N\bigl((m+d)^{-1}+m^{-1}\bigr).
\]
At a finite stage, $m,m+d$ belong to the normal complement for all
sufficiently large $m$. At fixed $d\ne0$ the entries therefore converge
in the parameter norm, uniformly on the strip, to a holomorphic
coefficient satisfying
$\|\widehat c_E(d)\|^\kappa_{\sup}\le C_{\rm stage}\epsilon_N e^{-\rho_0|d|}$.

At shift zero set $\widehat c_E(0)=\lim_{n\to\infty}(A_N)_{nn}=0$,
since $N_N$ retains the full coefficient of each $w_{-n}w_n$.
The diagonal remainder is then zero, in accordance with the convention
$R_{nn}=0$ in Subsection~\ref{sec:prepared-ordinary-matching}.
Summing over the nonzero shifts gives a holomorphic
$\mathcal A_0$-valued symbol of norm at most $C_{\rm stage}\epsilon_N$.
Thus \eqref{eq:global-mixed} holds for all mixed pairs.

Since $D_w^2E_N$ depends only on the angle and label, the signed
remainder has the same $\mathcal I_{\rho_{\rm sp}}$ bound $S_N$
throughout the fixed $\mathcal W_b$ ball as on the zero section,
including the same-sign blocks.

The central derivative is $u_N(\theta)$. On the $h^p$ ball the normal
field is the sum of the constant and linear fields estimated above,
and $h^p\hookrightarrow\mathcal A_0$ gives the tangential component
bounds from the scalar derivatives. Angular derivatives use the
margin $s''-s'$. The estimates apply equally to weighted differences
at common centered phase variables, proving \eqref{eq:cs-fixed-defect-bound}.

\Needspace{21\baselineskip}
\emph{Uniform decay.}
Under the hypotheses of Lemma~\ref{lem:cs-majorants}, let $W$ be the
common upper bound in \eqref{eq:cs-S-sum}.
For each iteration of length $N\ge1$, the last application
of \eqref{eq:cs-majorant-S} gives
\[
 S_N\le W\epsilon_{N-1}
       +D_{N-1}(1+\mu M^\sharp)\epsilon_{N-1}^2 .
\]
Indeed $D_{N-1}S_{N-1}\le W$ and $M_{N-1}\le M^\sharp$.
Since $\epsilon_\nu=\epsilon_0^{(9/8)^\nu}$ and $D_\nu$ grows at most
exponentially, the right side tends to zero uniformly. Thus
\eqref{eq:cs-fixed-defect-bound} gives $\delta_N\to0$.

At fixed $t$, separating the selected Cartesian pair and taking the
required derivatives costs a factor $C_t$ independent of $N$.
Indeed, the directions $e_{\pm t}$ have fixed norms in each of the
three spaces. We use the prescribed margins for differentiation.
Restricting to the remaining indices can only decrease the absolute
row and column sums.
\end{proof}

\emph{Application to the next preparation.}
Estimate \eqref{eq:cs-fixed-defect-bound} uses the metric $d_a$ of the
present stage. In the original labels $x=(p,p_{\rm new})$ we have
$d_a=|\Delta\eta|_\infty+|\Delta p_{\rm new}|$ by
\eqref{eq:restart-parameter-norm}, since $\rho=a^2p_{\rm new}$.
The incoming chart bound gives $d_a\le C_{\rm stage}|x-x'|_\infty$.
For the initial circle $d_a=|p_{\rm new}-p'_{\rm new}|$. For eligible $N$, item~5 of
Definition~\ref{def:cs-stage} gives
$|x-x'|_\infty\le\ell_E^{-1}|\omega_N(x)-\omega_N(x')|_\infty$.
Thus passage to the old frequency coordinates of
Theorem~\ref{thm:uniform-actual-feedback} costs a factor independent
of $N$ for fixed parameter weights. After fixing $t$ and before
choosing the next amplitude, we may multiply $\delta_N$ by a fixed
constant to cover both this change and separation of the selected pair.


\clearpage
\part{Physical reconstruction and~successive~enlargement}
\section{The physical flow and comparison of successive tori}
\label{sec:cs-physical}

For a momentum-invariant generator, the physical flow differs from the
frozen flow by a spatial translation, as in \eqref{eq:cs-physical-map}.
Translations act continuously on each fixed profile in $h^p$, but
translation by $\pi/n$ changes the sign of a unit vector supported
at $\pm n$. Thus arbitrarily small translations can move a unit vector
by distance two. For uniform estimates we control the accumulated phase
and use one extra derivative of the profiles
(Lemma~\ref{lem:cs-higher-sobolev} and \eqref{eq:cs-translation-reserve}).

Fix the new site $t$ and put $a=r_0^{3/7}$. At fixed original action labels,
Proposition~\ref{prop:cs-physical-comparison} compares successive embeddings
and the physical frequencies of the old modes. It bounds the changes
due to the new mode uniformly for eligible stopping indices $N$ of the
preceding iteration with $\delta_{{\rm old},N}\le c_t r_0^3$.
Since the old defect and approximation errors tend to zero
(Definition~\ref{def:cs-stage}), we can choose $N$ after $a$.
Keeping both fixed, we pass to the limit in \eqref{eq:cs-physical-defect}
as the number of new inner steps tends to infinity.

\subsection{The momentum graph and the centered derivative}
\label{subsec:cs-graph-domain}

Let $S$ be the current set of tangential sites and $J$ the vector of
these sites. For $z=(\theta,y,w)$ the momentum relative to the current
action center is
\[
 M(z)=J\cdot y+S_w,\qquad
 S_w=\sum_{\substack{n>0\\ n\notin S}}w_nw_{-n}.
\]
On the real subspace $w_{-n}=\overline{w_n}$.
The central parameter $\alpha$ is held fixed in the frozen bracket.
Write $(\evM F)(z)=F(z,M(z))$ for restriction to the momentum graph.
When we add the site $t$ to the old list $j$, we have $J=j^+=(j,t)$.
In \eqref{eq:prep-polar}, $r_t=uv=\rho+tY_t$, where $\rho$ is the
reference squared amplitude. Thus $M_{\rm old}=\rho+M$.
At each label we set $\alpha_{\rm old}=\rho+\alpha$, so recentering
preserves $\alpha-M$ even when $\rho$ varies with the label.

We differentiate $H$ in $\alpha$ before restricting to the graph
and set $c=\langle H_\alpha(\theta,0,0,0)\rangle_\theta$.
Subsection~\ref{subsec:restart-first-central} controls $Z=H_\alpha-c$
with the fixed entrance weights $A_i,R,R_\alpha$ in
\eqref{eq:cs-first-central-scope} and estimates the Hessian remainder
separately. The term $c\alpha$ contributes $Jc$ to the physical
angular velocity.

Write $\mathcal Q=\alpha-M$. Adding $\mathcal Q b$ to $H$ preserves
the physical Hamiltonian since $\evM (\mathcal Q b)=0$. On the graph,
\[
 \evM X_{\mathcal Q b}=-(\evM b)X_M,\qquad
 \evM [\partial_\alpha(\mathcal Q b)]=\evM b .
\]
These contributions cancel by the chain rule in
\eqref{eq:cs-physical-field}. As in Subsection~\ref{sec:physical-preparation},
the multiplier $b$ is analytic, real on real data and momentum invariant.
At insertion it is independent of the remaining normal variables,
though it may depend on the selected pair after its separation.
Lemma~\ref{lem:ph-transported-quotient} controls the normal derivatives
of $b\circ\chi$ after a finite preparation map $\chi$.

\emph{The working tube.}
If $|y_i|\le r^2$ and $\|w\|_{h^p}\le r$ with $p\ge0$, then
\begin{equation}\label{eq:cs-physical-domain}
 |M|\le C_Jr^2,\qquad C_J=|J|_1+\tfrac12,
\end{equation}
since $2|w_nw_{-n}|\le |w_n|^2+|w_{-n}|^2$. At step $\nu$ we have
$|M|\le C_Jr_\nu^2<C_\alpha r_\nu^2$ by the choice
$C_\alpha>|J|_1+1$. For the larger disk
$|\alpha|<R_\alpha$, \eqref{eq:cs-opening-cost-dictionary} gives
$r_0^2/R_\alpha=O_t(r_0^{8/7})$, so $C_Jr_0^2<R_\alpha/4$
for sufficiently small $r_0$ at fixed $t$.

\emph{A common real tube.}
To compare the compositions and their inverses at different steps,
fix the amplitude scale $a$ and the Sobolev exponent $p>1/2$ of
this iteration. Choose common interior radii $A_{i,-},R_-,R_{\alpha,-}$
for the larger $h^p$ and $\mathcal A_0$ products of
Lemma~\ref{lem:uniform-companions}. By Cauchy--Schwarz,
$\|w\|_{\mathcal A_0}\le C_p\|w\|_{h^p}$ with $C_p\ge1$.
The real tube $|y_i|\le r_g^2$, $\|w\|_{h^p}\le r_g$, $\alpha=M$
lies in both products whenever
\[
 C_pr_g<R_-,\qquad r_g^2<\min_i A_{i,-},\qquad
 C_Jr_g^2<R_{\alpha,-}.
\]
In Subsection~\ref{subsec:cs-physical-comparison} we take $r_g=c_ga$
and verify the margins for the forward maps and their inverses,
uniformly in the number of inner steps.
Lemma~\ref{lem:cs-higher-sobolev} uses a separate spatially analytic
domain for the higher regularity estimate.

\subsection{Reconstruction on the momentum graph}

For perturbed mKdV, Wu and Yuan \cite[proof of Proposition~5.3]{WYMKDV}
reconstruct the Hamiltonian flow by translating trajectories of a
bounded vector field. Here the chain rule
$d(\evM F)=\evM (d_zF)+(\evM F_\alpha)dM$ identifies the transport
coefficient $\evM F_\alpha$.

\begin{lemma}[Reconstruction of the physical flow]
\label{lem:cs-physical-reconstruction}
Let $F$ be jointly real analytic in $(z,\alpha)$ and momentum invariant
for each fixed $\alpha$. Assume that the frozen field $X_F$ is analytic
with normal component in $h^p$, $p>1/2$. The flow of $M$ is
\[
 T_\sigma(\theta,y,w)
    =(\theta+J\sigma,\,y,\,(e^{in\sigma}w_n)_n).
\]
For an initial point $z$ in a real tube on the momentum graph put
\[
 m=M(z),\qquad \gamma(s)=\Phi_F^s(z;m),\qquad
 \sigma_F(s,z)=\int_0^s F_\alpha(\gamma(q),m)\,dq .
\]
Assume that for every such $z$ the frozen trajectory $\gamma(s)$
exists for $0\le s\le1$ and that both $\gamma(s)$ and
$T_{\sigma_F(s,z)}\gamma(s)$ stay in the chart throughout this interval.
For a backward map impose the same conditions for $-F$ on its tube.

For each initial point $z$ in the tube, the physical equation has a
unique real solution with $C^1$ angle and action components and
$w\in C([0,1];h^p)\cap C^1([0,1];h^{p-1})$.
Write $\sigma_F(z)=\sigma_F(1,z)$. The field of $\widehat F=\evM F$
and its time-one map satisfy
\begin{align}
 X_{\widehat F}
   &=\evM X_F+(\evM F_\alpha)X_M,\label{eq:cs-physical-field}\\
 \widehat\Phi_F(z)
   &=T_{\sigma_F(z)}\Phi_F^1(z;M(z)),\notag\\
 \sigma_F(z)
   &=\int_0^1 F_\alpha(\Phi_F^s(z;M(z)),M(z))\,ds.
 \label{eq:cs-physical-map}
\end{align}

Let $G$ be momentum invariant for each fixed $\alpha$. Suppose $G$ is
jointly real analytic in $(z,\alpha)$ and its frozen field has the same
regularity as $X_F$. Then
\begin{equation}\label{eq:cs-evaluation-bracket}
 \{\evM F,\evM G\}=\evM \{F,G\}.
\end{equation}
The identity also holds when both sides are defined by continuous
extension from dense smooth graph data on which the bracket chain
rule applies.

Write $\Phi_F=\Phi_F^1$ for the time-one map at fixed $\alpha$.
If $\widetilde H$ is momentum invariant and $\evM \widetilde H=H$, then
\begin{equation}\label{eq:cs-physical-conjugacy}
 H\circ\widehat\Phi_F=\evM (\widetilde H\circ\Phi_F).
\end{equation}
\end{lemma}

\begin{proof}
\emph{Existence.}
The chain rule above gives \eqref{eq:cs-physical-field} with normal
component in $h^{p-1}$. On smooth data translation invariance gives
$\{M,F\}=0$, and continuity of $dM[X_F]$ gives conservation of $M$
along every frozen trajectory. Translation invariance also implies
that the frozen flow commutes with translations and that $F_\alpha$
is translation invariant.
For $v\in h^p$, the difference quotient of $T_\sigma v$ in $\sigma$
converges to $T_\sigma(in v_n)_n$ in $h^{p-1}$ by dominated
convergence. The product rule now shows that
$T_{\sigma_F(s,z)}\gamma(s)$ solves the physical equation with
initial value $z$.

\emph{Uniqueness.}
Let $z(s)$ be any real solution with the stated regularity.
Then $S_w=\sum_{n>0,\,n\notin S}|w_n|^2$.
Writing $w^+=w(s+h)$ and $w=w(s)$, we have
\[
 \frac{S_{w^+}-S_w}{h}
 =\operatorname{Re}\sum_{n>0,\,n\notin S}
     (w_n^++w_n)\,\overline{\frac{w_n^+-w_n}{h}} .
\]
As $h\to0$, the sum $w^++w$ converges in $h^p\subset h^{1-p}$ and
$(w^+-w)/h$ converges in $h^{p-1}$. Thus the dual
pairing differentiates $S_w$ along the trajectory. Since
\[
 dM[\evM X_F]=0,\qquad
 dM[X_M]=2\operatorname{Re}\sum_{n>0,\,n\notin S}in|w_n|^2=0,
\]
\eqref{eq:cs-physical-field} gives $dM[\dot z]=0$. Put
$m=M(z(0))$ and $\tau(s)=\int_0^s F_\alpha(z(q),m)\,dq$.
While $v(s)=T_{-\tau(s)}z(s)$ lies in the frozen chart,
equivariance gives $\dot v=X_F(v;m)$, with the normal equation
in $h^{p-1}$.
The normal component of $X_F(v;m)$ is continuous in $h^p$, so its
integral lies in $h^p$. Since $h^p\hookrightarrow h^{p-1}$ is injective,
the integral identity holds in $h^p$ as well.
By uniqueness for the frozen equation, $v(s)=\Phi_F^s(z(0);m)$ while
$v$ stays in the chart. The frozen trajectory remains in the chart,
so continuity extends this equality to $[0,1]$.
Translation invariance of $F_\alpha$ gives $\tau(s)=\sigma_F(s,z(0))$.

\emph{Bracket and pullback.}
Since $(X_F^w)_n=in\,\partial_{w_{-n}}F$ and similarly for $G$,
the normal gradients of $F,G$ lie in $h^{p+1}$.
Those of $\evM F,\evM G$ lie in $h^p$ since $\nabla_w M\in h^p$.
The normal Poisson pairing on gradients has multiplier $in$ and
is continuous on $h^p\times h^p$ since
$\sum_{n\ne0}|n|\,|a_{-n}b_n|\le\|a\|_{h^p}\|b\|_{h^p}$ for $p>1/2$.
On smooth data the bracket chain rule adds only terms containing
$\{M,F\}$, $\{M,G\}$, or $\{M,M\}$, all zero.
Thus \eqref{eq:cs-evaluation-bracket} extends by density whenever
both brackets extend continuously.

Finally, $M$ is conserved along the frozen trajectory and
$\widetilde H$ is translation invariant. Evaluating it at the
translated endpoint gives \eqref{eq:cs-physical-conjugacy}.
\end{proof}

\emph{Symplecticity on analytic variations.}
For each generator, the margins of Lemma~\ref{lem:cs-higher-sobolev}
allow differentiation of \eqref{eq:cs-physical-map} in spatially analytic
directions, forward and backward in time. A width loss $\delta>0$
controls the first two derivatives of the translation since
$\sup_n |n|^k e^{-\delta|n|}<\infty$ for $k=1,2$.
At this smaller width the transported variations $\xi_s,\eta_s$ are $C^1$ in time.
The product rule for the continuous bilinear pairing preceding
\eqref{eq:gen-product-field-pullback} gives
\[
 \frac{d}{ds}\mathfrak s(\xi_s,\eta_s)
 =D^2(\evM F)[\xi_s,\eta_s]-D^2(\evM F)[\eta_s,\xi_s]=0 .
\]
Thus the reconstructed maps preserve the symplectic pairing on these
variations.

\emph{Convergence of the frozen maps and of the phases.}
Repeating the generator $c\alpha$ gives identity frozen maps and
physical translations $T_{mc}$ after $m$ steps. For $c=\pi$ each
remaining normal mode of odd index changes sign at every step, so
convergence of the frozen maps alone does not suffice. For $c=2\pi$
every physical map is the identity although the real phases diverge.
The next lemma gives a sufficient condition in terms of the real
phases. For the inner iteration, Subsection~\ref{subsec:cs-physical-comparison}
verifies this condition using \eqref{eq:cs-phase-step} and
\eqref{eq:cs-phase-sum}.

\begin{lemma}[Invertibility of the reconstructed limit]
\label{lem:cs-physical-inverse}
Let $f_i$ be the frozen maps of the successive steps. The maps and
their inverses, taken at fixed $\alpha$, depend continuously on
$(z,\alpha)$. On the nested products with normal space $h^p$, $p>1/2$,
assume the bounds
\[
 \|f_i^{\pm1}-\Id\|\le a_i,\qquad
 \|Df_i^{\pm1}-I\|\le d_i,\qquad
 \sum_{i\ge0}(a_i+d_i)<\infty
\]
in the scaled variables, uniformly in the independent parameter
$\alpha$, with total displacements smaller than the reserved margins.
Assume that the maps preserve $M$ and are translation equivariant,
and that each constituent reconstruction phase is translation invariant.
Put
\[
 \Phi_{0:m}=f_0\circ\cdots\circ f_{m-1},\qquad
 \Upsilon_m=\Phi_{0:m}^{-1}.
\]
Write $\Phi_{0:m}^{\rm gr}(z)=\Phi_{0:m}(z;M(z))$ and use the same
convention for $\Upsilon_m$. Denote the sum of the generator phase
integrals along the frozen composition by $\sigma_m$ and its restriction
to the graph by $\sigma_m^{\rm gr}=\evM\sigma_m$. We take this sum in
$\mathbb R$ on real data.
Choose a translation-invariant real tube $U$ containing the torus
section so that all $\Phi_{0:m}^{\rm gr}(U)$ stay a fixed positive
distance inside a common domain for the graph inverses.
Suppose $\sigma_m^{\rm gr}\to\sigma^{\rm gr}$ uniformly on $U$,
with $\sigma^{\rm gr}$ continuous.

The graph maps $\Phi_{0:m}^{\rm gr}$ and $\Upsilon_m^{\rm gr}$ converge
uniformly on their respective common interior domains to $\Phi^{\rm gr}$
and $\Upsilon^{\rm gr}$. On $U$ the map $\Phi^{\rm gr}$ is injective
with inverse $\Upsilon^{\rm gr}$ on $\Phi^{\rm gr}(U)$. Its physical
reconstruction is also injective on $U$ and has the same image.

Let $V$ be an interior domain on which $\Upsilon_m^{\rm gr}$ and
$\Upsilon^{\rm gr}$ take values in $U$. The finite reconstructions
and their inverses converge uniformly on compact subsets of $U$ and
$V$, respectively. For $B\subset U$, forward convergence is uniform
on $B$ if
$\sup_m\sup_{z\in B}\|\pi_w\Phi_{0:m}^{\rm gr}(z)\|_{h^{p+1}}<\infty$,
where $\pi_w$ denotes the normal component. For $B\subset V$, inverse
convergence is uniform on $B$ if the frozen inverse normal components
satisfy the same bound and the inverse phases converge uniformly on $B$.
\end{lemma}

\begin{proof}
On common interior domains the derivative bound for $\Phi_{0:m}$ and
the identity $\Upsilon_{m+1}=f_m^{-1}\circ\Upsilon_m$ give
\[
 \|\Phi_{0:m+1}-\Phi_{0:m}\|\le a_m\prod_{i<m}(1+d_i),\qquad
 \|\Upsilon_{m+1}-\Upsilon_m\|\le a_m.
\]
The product is bounded, so both sequences converge uniformly.
Since the maps preserve $M$, their restrictions to the graph are
mutual inverses on the corresponding domains. The common margin
around $\Phi_{0:m}^{\rm gr}(U)$ permits passage to the limit in
$\Upsilon_m^{\rm gr}\circ\Phi_{0:m}^{\rm gr}=\Id$ on $U$.
For $x\in V$, the points $\Upsilon_m^{\rm gr}(x)$ and their limit
lie in $U$. Uniform convergence there and continuity of $\Phi^{\rm gr}$
give $\Phi^{\rm gr}(\Upsilon^{\rm gr}(x))=x$. Hence
$V\subset\Phi^{\rm gr}(U)$.

Each $\sigma_m^{\rm gr}$ is translation invariant, being a sum of
invariant functions composed with equivariant maps. The limit
$\sigma^{\rm gr}$ inherits this invariance. Since $U$ is translation
invariant, $z\mapsto T_{\sigma^{\rm gr}(z)}z$ is a bijection of $U$
with inverse $z\mapsto T_{-\sigma^{\rm gr}(z)}z$. By equivariance,
\[
 \widehat\Phi(z)=T_{\sigma^{\rm gr}(z)}\Phi^{\rm gr}(z)
                =\Phi^{\rm gr}(T_{\sigma^{\rm gr}(z)}z).
\]
The same factorization holds at each finite step. For $x$ in the
respective images put $z_m=\Upsilon_m^{\rm gr}(x)$ and
$z=\Upsilon^{\rm gr}(x)$. Then
\[
 \widehat\Phi_{0:m}^{-1}(x)=T_{-\sigma_m^{\rm gr}(z_m)}z_m,\qquad
 \widehat\Phi^{-1}(x)=T_{-\sigma^{\rm gr}(z)}z.
\]

For compact $K\subset V$, $z_m\to z$ uniformly in $x\in K$ and
$\Upsilon^{\rm gr}(K)$ is compact in $U$. Continuity of $\sigma^{\rm gr}$
and uniform convergence of $\sigma_m^{\rm gr}$ on $U$ give
$\sigma_m^{\rm gr}(z_m)\to\sigma^{\rm gr}(z)$ uniformly for $x\in K$.
In either direction, real translations are isometries on $h^p$
and act continuously on the compact set of limiting normal profiles.
Thus the reconstructed normal components converge uniformly on
compact subsets of the corresponding domain. The angle shifts converge
with the phases, and translations fix the actions.

For the assertions on $B$, apply the Fourier estimate
\begin{equation}\label{eq:cs-translation-reserve}
 \|(T_\sigma-I)v\|_{h^p}
       \le |\sigma|\,\|v\|_{h^{p+1}},\qquad \sigma\in\mathbb R,
\end{equation}
to each finite frozen profile. For real phases $s_m,s$ and frozen
profiles $v_m\in h^{p+1}$ with limit $v$ in $h^p$, this gives
\[
 \|T_{s_m}v_m-T_s v\|_{h^p}
 \le \|v_m-v\|_{h^p}+|s_m-s|\,\|v_m\|_{h^{p+1}} .
\]
\end{proof}

\emph{The physical shears.}
For $F_B=(\alpha-J\cdot y)B$ and $F_C=\alpha C$ the frozen angular
velocities are $-JB$ and zero, respectively.
Since $J\cdot B_\theta=J\cdot C_\theta=0$, both functions and their
angular gradients are constant along shifts parallel to $J$.
Thus the phase integrals up to time $\tau$, $|\tau|\le1$, are
$\tau B(\theta)$ and $\tau C(\theta)$, respectively. On the graph
$\evM F_B=S_w B$ and $\evM F_C=MC$. The physical $B$ flow fixes the
angles and preserves $S_w$. The physical $C$ flow shifts the angles
along $J$ and preserves $M$. Their time-one maps on real data are
\begin{align}
 \widehat\Phi_B(\theta,y,w)
   &=\bigl(\theta,\ y-S_w B_\theta(\theta),\
                    (e^{inB(\theta)}w_n)_n\bigr),\notag\\
 \widehat\Phi_C(\theta,y,w)
   &=\bigl(\theta+JC(\theta),\ y-MC_\theta(\theta),\
                    (e^{inC(\theta)}w_n)_n\bigr).
 \label{eq:cs-exact-physical-shears}
\end{align}
The $B$ shear fixes $w=0$ pointwise because the frozen angle shift
$-JB$ cancels the reconstruction shift $JB$. On $y=w=0$ the $C$ shear
sends $\theta$ to $\theta+JC(\theta)$. Both maps preserve $M$.
Replacing $B,C$ by $-B,-C$ gives their inverses on the respective images.

\subsection{Spatial analyticity and bounds on the translation phases}

For a physical profile $v$, the same Fourier estimate as in
\eqref{eq:cs-translation-reserve} gives
$\|(T_\sigma-I)v\|_{H^s}\le|\sigma|\,\|v\|_{H^{s+1}}$ for real $\sigma$.
For complex translations we use the spatial weights in
\eqref{eq:fixed-spatial-ladder}. On the inner angular strip the linear
parts $U$ of the ordinary normal maps in
\eqref{eq:frame-triangular}--\eqref{eq:frame-ordinary-coefficients}
have spatial weight $\rho_0>b$ and thus act on $\mathcal W_b$.

\begin{lemma}[Uniform spatial analyticity at a fixed stage]
\label{lem:cs-higher-sobolev}
Fix $s>5/2$. At the first site use the initial BO chart, with zero
incoming phase and zero defect. At later sites we assume that the
preceding stage was obtained by the split iteration of
\S\ref{subsubsec:ordered-inner-step} and satisfies items~2 and~3
of Definition~\ref{def:cs-stage}.

Fix the new site $t$, its divisor bounds, the common Cartesian domains
and bounds for the preparation, the scalar threshold $\gamma_{\rm sc}$
and the angular margins for both entry shears. For sufficiently small
$r_0$ put $a=r_0^{3/7}$. When there is a preceding stage, take any
eligible stopping index $N$ with $\delta_{{\rm old},N}\le c_t r_0^3$.

Assume the entry hypotheses of Proposition~\ref{prop:restart-ordinary-entry}.
After the projection $\mathcal P_M$ test the scalar divisors at the
projected mean $F$ as in Lemma~\ref{lem:restart-primitive-entry}.
Since $F-\omega_1$ is parallel to $J$, the test is
\[
 |\xi\cdot F|=|\xi\cdot\omega_1|
 \ge\gamma_{\rm sc}\langle\xi\rangle^{-\tau}
 \qquad(\xi\ne0,\ \xi\cdot J=0).
\]
On the retained labels apply both entry shears, then test the full
signed family at the updated means. For the inner iteration assume
the hypotheses of Theorem~\ref{thm:restart-nonlinear} at the scales
of Corollary~\ref{cor:cs-majorant-scales}.

For each partial forward composition $\chi_m$ into the original
scaled Birkhoff variables, write $V_m=\Psi\circ\chi_m$ for the frozen
profile and $\Sigma_m$ for the sum of the phases evaluated
along the composition. We include the incoming chart and its successive
compositions with the preparation, the polar map, the entry shears
and the inner maps.

The following bounds and widths are uniform in $r_0$ and in the
number of inner steps on the labels retained at each step. At later
sites they are also uniform over eligible $N$ satisfying the defect bound.

\emph{Frozen profiles and phases.}
On a smaller product with independent $\alpha$ and normal input in
a fixed fraction of the radius-$R$ ball in $\mathcal W_b$, the
profiles $V_m$ are uniformly bounded in $\mathcal W_{b'}$ for some
$0<b'<b$. The phases $\Sigma_m$ are uniformly bounded and holomorphic.
On a slightly smaller product the derivatives of the forward frozen
profiles and phases with respect to $\theta$, $y_i$ and $\alpha$
are uniformly bounded at each fixed order, with weights $A_i$ for
$\partial_{y_i}$ and $R_\alpha$ for $\partial_\alpha$.
The operators $R D_w$ are uniformly bounded from $\mathcal W_b$ to
$\mathcal W_{b'}$ for the profiles and to $\mathbb C$ for the phases.
All these derivatives are taken before restriction to the graph.

\emph{Translation margins and reconstruction.}
Write $\Sigma_m^+=\Sigma_m$ for the forward phase. Evaluate the
inverse phase $\Sigma_m^-$ on the image of the smaller weighted
product under the corresponding frozen forward map, taking the polar
inverse locally at each fixed label. The angle shift uses the old
vector $j$ before the polar substitution and $J=(j,t)$ afterwards,
so $|J|_\infty$ controls both shifts.
In both directions the frozen angle images have a common margin
$\delta_\theta>0$ to the boundary of their strips. For some $b_*>0$,
\[
 \sup |J\,\Im\Sigma_m^\pm|_\infty<\delta_\theta,\qquad
 b_*+\sup|\Im\Sigma_m^\pm|<b'.
\]
The suprema run over both phases on their respective domains,
all choices of $r_0$ and $N$ as above and the labels retained at each step.

On the part of the momentum graph in the smaller product the
reconstructed profiles $T_{\evM \Sigma_m}(\evM V_m)$ have a common
angular strip, spatial width $b_*$ and a uniform $H^{s+1}$ bound.
The radius $r_g$ of the real graph tube, with $|y_i|\le r_g^2$
and $\|w\|_{h^p}\le r_g$, may shrink with $a$ to keep $M$ in the
central disk by \eqref{eq:cs-physical-domain}.
\end{lemma}

\begin{proof}
Before restriction to the graph, use the phase integral
\[
 \sigma_F^\tau(z,\alpha)
   =\int_0^\tau F_\alpha(\Phi_F^q(z;\alpha),\alpha)\,dq,
 \qquad |\tau|\le1,
\]
with independent $\alpha$. For $0\le\tau\le1$ its restriction
$(\evM \sigma_F^\tau)(z)=\sigma_F(\tau,z)$ is the phase in
\eqref{eq:cs-physical-map} integrated up to time $\tau$.
Reversing the frozen trajectory negates the phase integral. Thus the
phase of each inverse composition at an image point is the negative
of the forward phase at its preimage.

\emph{The incoming chart and the Cartesian preparation.}
Lemma~\ref{lem:coord-weighted-majorants} gives the initial BO chart
on a small weighted ball. Choose $0<b'<b$ below the available spatial
and Cartesian localization widths. At later sites also require
$b'|j|_\infty$ to be smaller than the old angular margin.
For an old frozen profile $V$, equivariance under real translations
gives $\widehat{V(S_x X)}(n)=e^{inx}\widehat{V(X)}(n)$ for each Fourier
coefficient. Here $S_x$ shifts the old angles by $jx$ and translates
the Fourier inputs by $x$. For inputs of spatial width greater than
$b'$ on a smaller product, $S_zX$ lies in the unweighted chart domain
for $|\Im z|\le b'$. Continue the scalar identity to $z=-ib'$ for
$n>0$ and to $z=ib'$ for $n<0$. Summing gives
\[
 \|V(X)\|_{\mathcal W_{b'}}
 \le \|V(S_{-ib'}X)\|_{\mathcal A_0}
     +\|V(S_{ib'}X)\|_{\mathcal A_0}.
\]

The inherited phases are also uniformly bounded on a smaller
$\mathcal A_0$ product. The generator integrals bound the phases
through the entry shears of the preceding stage. Its ordinary inner
generators are independent of $\alpha$ and contribute zero. Its inner
shear phases depend only on the angles, whose images stay in the
allotted strips by Lemma~\ref{lem:uniform-companions}. Applied at the
preceding stage, \eqref{eq:cs-phase-sum} bounds the sum of these
phases in either direction uniformly in $N$. Cauchy's estimate gives
uniform derivative bounds on a smaller product.

For the Cartesian preparation take an intermediate width above $b'$
and below both $b$ and the localization width of Theorem~\ref{thm:gen-flow}.
The Cartesian flows and the auxiliary maps of
Theorem~\ref{thm:gen-dispersion-history} have common interior margins.
By the generator bounds and Cauchy's estimate, the derivatives of
the phase integral are uniformly bounded in $N$ for $|\tau|\le1$.
The inherited and preparation phases are real on the real slice.
Integrating their derivatives from that slice bounds the imaginary
parts by a constant times the distance to it. The same estimate holds
after composition with the inherited and Cartesian maps by their
uniform derivative bounds. With $t$ fixed, we can therefore narrow
the product before choosing $a$ so that the shifts in the angles and
in the spatial variable leave strict margins in both directions.

\emph{The polar substitution.}
In the polar chart \eqref{eq:prep-polar}, the reserved disk satisfies
$\Re(\rho+tY_t)>a^2/4$ and $|\rho+tY_t|\le C a^2$. Thus
$A|\partial_{Y_t}\sqrt{\rho+tY_t}|=At/(2|\sqrt{\rho+tY_t}|)=O_t(a)$.
On $|\Im\phi|<h$ the selected pair has $\mathcal W_b$ norm at most
$C e^{bt+h}a$, so a fixed angle strip fits the Cartesian chart.
For the inverse map, $|u|,|v|\asymp_t a$ on this image and
\[
 Y_t=(uv-\rho)/t,\qquad d\phi=(du/u-dv/v)/(2i).
\]
At a fixed label, perturbations of size $\lambda a$ in $u,v$ about
the real section change $Y_t$ by $O_t(\lambda a^2/t)$ and $\phi$
locally by $O_t(\lambda)$. For sufficiently small $\lambda$ both changes
fit the prescribed domains.

\emph{Displacements in the inner iteration.}
Lemma~\ref{lem:prepared-two-scale} controls the ordinary maps on both
Sobolev scales. For each partial ordinary flow $e$ with $w'=Uw+c$,
use the local constant $C_\delta$ in
\eqref{eq:frame-ordinary-coefficients}--\eqref{eq:frame-effective-size}.
Since $r_\nu\le R$, on the radius-$R$ ball in either time direction
we have
\[
 \frac{\|w'-w\|_{\mathcal W_b}}{R}
 \le C_\delta q_e\,\frac{\|w\|_{\mathcal W_b}+r_\nu}{R}
 \le 2 C_\delta q_e\le 2Q_{{\rm eff},e}\le 2Q_\nu
\]
by the definition of $Q_\nu$ in Theorem~\ref{thm:restart-nonlinear}.
At the initial scales, \eqref{eq:closure-envelope}--\eqref{eq:closure-q}
and \eqref{eq:cs-series-bounds}--\eqref{eq:cs-opening-cost-dictionary} give
\[
 \sum_\nu Q_\nu
 \le C_t\mathfrak D_A\epsilon_0(1+|\log\epsilon_0|)^{P_{\log}}
 =O_t\bigl(r_0^{1/7}(1+|\log r_0|)^{P_{\log}}\bigr).
\]
These bounds keep the successive images of a fixed smaller ball
inside the larger product. Since $Q_\nu$ also bounds the derivatives
of the scaled displacements and the number of maps per step is bounded,
the norms of the differentials of the compositions in scaled variables
are bounded by
$\prod_\nu(1+C Q_\nu)\le\exp(C\sum_\nu Q_\nu)$.

\emph{Entry and inner phases.}
The partial phases of the two shears are $\tau B$ and $\tau C$
as in the derivation of \eqref{eq:cs-exact-physical-shears}.
Each coefficient has zero angular mean, so integration over real
angle shifts bounds its supremum by a constant times that of its
gradient on the same strip. At entry,
Proposition~\ref{prop:restart-ordinary-entry} thus gives
$\|B\|=O_t(a)$ and $\|C\|=O_t(\epsilon_0)$ on the retained labels.

In each inner step the ordinary generators are independent of $\alpha$
and contribute no phase. Denote the coefficient of the single $B$
shear after $F^1$ by $B_\nu^{\rm sh}$ and those of the four $C$ shears
after $F^\lambda$ by $C_{\nu,\lambda}^{\rm sh}$, $\lambda\in\{y,0,1,2\}$.
At the zero section of the current working tube,
\eqref{eq:central-common-feed-proved}--\eqref{eq:central-jet-ordinary}
bound the induced coefficients $a_*,v_\alpha$ by
$C_\delta\epsilon_\nu q_\nu$. The current bounds for the tangential
error $Y_{\rm osc}$ and the oscillatory central coefficient $u$
are $O(C_\nu\epsilon_\nu)$. Applying
\eqref{eq:central-B-bound}--\eqref{eq:central-C-bound} as in the proof
of Theorem~\ref{thm:restart-nonlinear} bounds the five shear gradients.

Write $\ell(x)=1+|\log x|$. Fix $C_t,P_1,c_1$ before choosing $r_0$.
Take $\widetilde C_\nu$ below to dominate twice the sum of the five
shear constants. It also bounds the finite products of constants of
the form \eqref{eq:closure-envelope} used for the Sobolev displacements
and physical frequency increments in
Subsection~\ref{subsec:cs-physical-comparison}. Taking each supremum
on the strip where the corresponding shear is defined gives
\begin{equation}\label{eq:cs-phase-step}
 P_\nu^{\rm ph}:=\|B_\nu^{\rm sh}\|
      +\sum_{\lambda\in\{y,0,1,2\}}\|C_{\nu,\lambda}^{\rm sh}\|
 \le \widetilde C_\nu\epsilon_\nu,
 \qquad
 \widetilde C_\nu=C_t\ell(\epsilon_0)^{P_1}e^{c_1\nu}.
\end{equation}
Summing over the inner steps by \eqref{eq:cs-series-bounds} gives
\begin{equation}\label{eq:cs-phase-sum}
 \sum_\nu P_\nu^{\rm ph}
       \le C_t\epsilon_0\ell(\epsilon_0)^{P_1}.
\end{equation}
Since $|\tau|\le1$, the entry and inner shears together contribute
at most
$C_t(a+\epsilon_0\ell(\epsilon_0)^{P_1})$ to the accumulated phase.
This tends to zero with $r_0$, even after multiplication by
$|J|_\infty$ for the angle shift. Hence the angular and spatial margins
left by the inherited chart and preparation remain positive in both
directions. Since
$\|T_\sigma v\|_{\mathcal W_{b'-|\Im\sigma|}}\le\|v\|_{\mathcal W_{b'}}$,
the translated forward profiles retain a common width $b_*>0$.
The bound $\sup_{n\ge1}n^{s+1}e^{-b_*n}<\infty$ gives the claimed
$H^{s+1}$ estimate. Cauchy's estimate on a smaller product with
independent $\alpha$ gives the normalized derivatives.
\end{proof}

Since $R$ is fixed, \eqref{eq:closure-domain-factor} gives
$\mathfrak D_A\le C_R(1+A^{-1}+R_\alpha^{-1})$. Thus the estimate
for $\sum_\nu Q_\nu$ in the proof of Lemma~\ref{lem:cs-higher-sobolev}
and \eqref{eq:cs-phase-sum} imply, for a fixed exponent $P\ge P_1$,
\begin{equation}\label{eq:cs-summed-cost}
 \sum_{\nu\ge0}Q_\nu
       +\sum_{\nu\ge0}P_\nu^{\rm ph}
       \le C_t\left(1+A^{-1}+R_\alpha^{-1}\right)
                  \epsilon_0\ell(\epsilon_0)^P.
\end{equation}
The inverse radii enter through the normalized displacements $Q_\nu$.
The inner phases alone satisfy \eqref{eq:cs-phase-sum}. On a fixed
smaller angular strip, Cauchy's estimate gives the corresponding
bounds for each fixed order of angular derivatives of the individual
inner displacements and phases, summed over the steps.

\subsection{Accumulated phases and comparison of successive tori}
\label{subsec:cs-physical-comparison}

\emph{Convergence of the phases.}
We work on the common real tube of Subsection~\ref{subsec:cs-graph-domain}
and on the smaller weighted product of Lemma~\ref{lem:cs-higher-sobolev}.
On the latter we restrict to the graph only where $|M|<R_{\alpha,-}$.
The estimates through each finite step hold on the labels retained
at that step. For convergence we take the intersection of these sets.

Let $f_i$ be the frozen map of inner step $i$ and $\varphi_i$ its
phase, with $|\varphi_i|\le P_i^{\rm ph}$ on the reserved domains.
At fixed $\alpha$ put $\Phi_{i:m}=f_i\circ\cdots\circ f_{m-1}$ and
$\Phi_{m:m}=\Id$. Write $\Sigma_{\rm in}$ for the phase of the incoming
chart including the preparation and both entry shears. By equivariance,
the inner phase $\sigma_m$ and the total phase $\Sigma_m$ satisfy
\[
 \sigma_m=\sum_{i=0}^{m-1}\varphi_i\circ\Phi_{i+1:m},\qquad
 \Sigma_m=\Sigma_{\rm in}\circ\Phi_{0:m}+\sigma_m.
\]
Thus $\sigma_m^{\rm gr}=\evM\sigma_m$ is the phase of the inner
composition in Lemma~\ref{lem:cs-physical-inverse}.

As $m$ increases, the arguments of the earlier phases change.
For fixed $i$, the displacements in \eqref{eq:closure-q} are summable
and the products of differential norms are bounded as in the proof
of Lemma~\ref{lem:uniform-companions}. Hence $\Phi_{i:m}$ converges
uniformly on smaller products with independent $\alpha$, both in
$h^p$ and in $\mathcal W_b$ for the normal variables.
The derivatives of $\Sigma_{\rm in}$ and of each fixed $\varphi_i$
are bounded there. For fixed $L$ the incoming term and the sum over
$i<L$ therefore converge uniformly. For $m\ge L$ the remaining sum
is bounded by $\sum_{i\ge L}P_i^{\rm ph}$, which tends to zero by
\eqref{eq:cs-phase-sum}. This proves uniform convergence of both phases
on the real graph tube and on the smaller weighted product.

\emph{Inverse maps on the common tube.}
Take $r_g=c_ga$. Since $A_i,R_\alpha\asymp_t a^2$ and $R$ is fixed,
we can choose $c_g>0$ so that the real graph tube of radius $2r_g$
lies inside the reserved $h^p$ and $\mathcal A_0$ products. Indeed,
$|y_i|\le4r_g^2$ and $|M|\le4C_Jr_g^2$ there.
To keep a margin of order $a$ in the normal variables we estimate
the displacement on this tube using the affine form of the ordinary maps.
For each partial ordinary flow of the inner iteration in either
direction, apply Lemma~\ref{lem:prepared-two-scale} to the map and
its differential at $y=w=\alpha=0$. The normal component
and its derivative in $w$ there give $c(\theta)$ and $U(\theta)$ in
\eqref{eq:frame-triangular}. Since $w'=U(\theta)w+c(\theta)$
is independent of $y,\alpha$, these two bounds control $w'-w$
throughout the tube. The frozen central shears fix $w$.
With $\widetilde C_\nu$ as in \eqref{eq:cs-phase-step}, we obtain
from \eqref{eq:closure-q} and \eqref{eq:cs-series-bounds}
\[
 \|w'-w\|_{h^p}\le \widetilde C_\nu\epsilon_\nu(\|w\|_{h^p}+r_\nu),\qquad
 \sum_\nu\widetilde C_\nu\epsilon_\nu
 =O_t\bigl(\epsilon_0\ell(\epsilon_0)^{P_1}\bigr).
\]
Until a trajectory first leaves the tube of radius $2r_g$, the
total normal displacement is
$O((r_g+r_0)\sum_\nu\widetilde C_\nu\epsilon_\nu)=o(a)$.
By \eqref{eq:cs-summed-cost} each action changes by
$O(A_i\sum_\nu Q_\nu)=o(a^2)$.
For small $r_0$ these bounds are less than $r_g/4$ and $r_g^2/4$,
respectively, in either time direction. Thus a trajectory starting
in the tube of radius $3r_g/2$ cannot leave the tube of radius $2r_g$.

Let $U,V$ be the tubes of radii $r_g,r_g/2$, respectively.
All forward images of $U$ lie strictly inside the tube of radius
$3r_g/2$, a common domain for the graph inverses. All inverse images
of $V$ lie strictly inside $U$. At fixed $a$ these margins are uniform
in the number of steps and persist in the limit. Real translations
preserve the tubes.
By Lemma~\ref{lem:cs-physical-inverse} the limiting reconstructed
inner map is injective on $U$. At each fixed label its image of
the torus section lies in the domain of the finite incoming chart,
including the entry shears, polar substitution and preparation.
The BO chart is injective, each flow has an inverse and the polar
angle is determined modulo $2\pi$ at positive amplitude. Thus the
full limiting map is injective in the angles.

For $x\in V$ put $\alpha=M(x)$ and $z_m=\Phi_{0:m}^{-1}(x;\alpha)$.
The frozen inverses preserve $M$, so $M(z_m)=\alpha$ and the
inverse inner phase is $-\sigma_m(z_m,\alpha)$. The points $z_m$
converge uniformly on $V$ to $z$ with $M(z)=\alpha$.
Write $\sigma^{\rm gr}$ for the uniform limit of $\sigma_m^{\rm gr}$
on $U$. By \eqref{eq:cs-phase-sum} and Cauchy's estimate on a smaller
$h^p$ product with independent $\alpha$, the derivative of $\sigma_m$
at fixed $\alpha$ is bounded uniformly in $m$. Since $z_m$ and $z$
have the same momentum, in the product metric we obtain
\[
 |\sigma_m(z_m,\alpha)-\sigma^{\rm gr}(z)|
 \le C_a\|z_m-z\|+\sup_U|\sigma_m^{\rm gr}-\sigma^{\rm gr}|.
\]
Both terms tend to zero uniformly on $V$.
By Lemma~\ref{lem:cs-physical-inverse} the reconstructed inner inverses
converge uniformly on compact subsets of $V$. For the full inverses,
precompose with the fixed incoming inverse wherever it takes values in
$V$. Estimate~\eqref{eq:cs-translation-reserve} also gives uniform
convergence in $h^p$ on sets where the frozen inverse normal profiles
are uniformly bounded in $h^{p+1}$.

On the smaller $\mathcal W_b$ product the affine flow estimate in
the proof of Lemma~\ref{lem:cs-higher-sobolev} also holds in
backward time. Summing the displacements bounds the frozen normal
components of the inner inverses in $\mathcal W_b\subset
\mathcal W_{b'}$. For the full inverse use the part of the incoming
chart image that its inverse sends into this weighted product.

\emph{Comparison at fixed action labels.}
We now compare the enlarged torus with the old one at the same
original labels. A shear generated by $\alpha q(\theta)$ could change
the parametrization of the old zero section. We first check why this
generator vanishes in the preparation of $H_N-E_N$. Here the weights
are the old Cartesian weights, with the selected pair among the
normal variables.

\begin{lemma}[The term linear in $\alpha$ at weight two]
\label{lem:actual-central-extraction}
Let $H_N$ be the Hamiltonian at step $N$ of the preceding iteration.
Suppose its bounded part satisfies \eqref{eq:central-full-section-invariant}
and the weighted Taylor polynomial $E_N=\mathcal J R_N$ of
Lemma~\ref{lem:cs-fixed-defect} satisfies $\|E_N\|_{\rm fix}\le\delta_N$.
In the preparation of $H_N-E_N$ the only term of weight two linear
in $\alpha$ is $c_N\alpha$, with $c_N$ independent of the angles.
Hence the normalized generator $F_2=\alpha q(\theta)$ of
Section~\ref{sec:finite-preparation} vanishes.
\end{lemma}

\begin{proof}
Subtracting $E_N$ removes the oscillatory coefficient $u_N$ of
$\alpha$ at weight two, so we take $q=0$. By
Lemma~\ref{lem:cs-fixed-defect}, the spatial mean of the defect
symbol satisfies $\widehat c_E(0)=0$. Thus subtraction also preserves
\eqref{eq:central-full-section-invariant} on the old section where
all normal modes, including the selected pair, vanish. The right-hand
side of the old $B$ equation \eqref{eq:central-B-equation} is therefore
zero. The rotation of the selected pair is independent of $\alpha$.
Each later Cartesian generator has weight at least three, so its
bracket with a term of weight at least two has weight at least three.
\end{proof}

The next proposition compares the embeddings and the physical
frequencies on the surviving labels. The proof of
Theorem~\ref{thm:cs-enlargement} verifies the hypotheses at each
finite step and estimates the measure of this set.

\begin{proposition}[Changes in the embedding and physical frequencies]
\label{prop:cs-physical-comparison}
Fix a completed stage with $d$ angles, a compact set $E$ of original
action labels and finite approximations as in Definition~\ref{def:cs-stage}.
For the next site $t$ fix the divisor bounds and the Cartesian
preparation data uniformly over eligible stopping indices $N$ of
the preceding iteration. Put
\[
 \eta_N^K=
  \|K_{{\rm old},N}-K_{\rm old}\|_{C^0(E\times\mathbb T^d;H^s)},
 \qquad
 \eta_N^{\nu}=\|\nu_{{\rm old},N}-\nu_{\rm old}\|_{C^0(E)}.
\]
Here $\nu_{{\rm old},N}=\omega_N+c_Nj$ and
$\eta_N^K+\eta_N^\nu\le\eta_N\to0$.
For each sufficiently small $r_0$ use the initial scales
\[
 a=r_0^{3/7},\quad A\asymp_t a^2/t,\quad
 R_\alpha\asymp_t A,\quad
 \epsilon_0=C_t' r_0.
\]
Take any eligible $N$ with $\delta_{{\rm old},N}\le c_t r_0^3$ and
assume the hypotheses of Lemma~\ref{lem:cs-higher-sobolev}.
Let $E^+=E^+(a,N)\subset E\times[1,2]$ be the intersection of
the label sets retained at all steps of the new iteration.
For fixed $a,N$, as the number of new inner steps tends to infinity,
the embeddings converge uniformly to $K_{\rm new}$ in $H^s$ on
$E^+\times\mathbb T^{d+1}$, and the physical frequencies converge
uniformly to $\nu_{\rm new}$ on $E^+$.
Write $\pi(p,p_{\rm new})=p$ and use the same
symbol for the projection that also drops the new angle $\phi$
when comparing embeddings. Denote the first $d$ components
of $\nu_{\rm new}$ by $\nu_{{\rm new},{\rm old}}$. Then
\begin{align}
 \|K_{\rm new}-K_{\rm old}\circ\pi\|_{C^0(E^+\times\mathbb T^{d+1};H^s)}
 &\le\eta_N^K+
 C_t\left[a+\frac{\epsilon_0}{A}
                           \ell(\epsilon_0)^P\right],
 \label{eq:cs-embedding-comparison}\\
 \|\nu_{{\rm new},{\rm old}}-\nu_{\rm old}\circ\pi\|_{C^0(E^+)}
 &\le\eta_N^{\nu}+
 C_t\left[a+\epsilon_0\ell(\epsilon_0)^P\right].
 \label{eq:cs-frequency-comparison}
\end{align}
For fixed $t$ the constants are independent of $N$ and $a$.
The component of $\nu_{\rm new}$ at site $t$ has
absolute value at most $t^2+C_t(t+1)$.
Given positive tolerances for the embedding and the inherited frequencies,
one can first choose $a$ small enough that every sufficiently large
eligible $N$ meets both tolerances and the defect bound.
\end{proposition}

\begin{proof}
We shall compare translated profiles at two complex phases $\sigma,\tau$.
Let $\delta_{\rm sp}=b'-b_*-\max\{|\Im\sigma|,|\Im\tau|\}>0$.
Integration along the segment from $\tau$ to $\sigma$ and the bound
$|n|e^{-\delta_{\rm sp}|n|}\le1/(e\delta_{\rm sp})$ give
\[
 \|(T_\sigma-T_\tau)v\|_{\mathcal W_{b_*}}
 \le \frac{|\sigma-\tau|}{e\delta_{\rm sp}}\,\|v\|_{\mathcal W_{b'}}.
\]
For the partial phases in either direction,
Lemma~\ref{lem:cs-higher-sobolev} gives a uniform positive lower
bound for $\delta_{\rm sp}$. The angular margin allows the corresponding
shifts, with vector $j$ before the polar substitution and $J$ afterwards.

\emph{Embedding at entry.}
Prepare $H_N-E_N$ as in Lemma~\ref{lem:actual-central-extraction}
and restore the transported defect after the Cartesian preparation.
On the old zero section $v_{\pm t}=0$. In the polar chart
\eqref{eq:prep-polar} put $r_t=v_tv_{-t}=\rho+tY_t$, where
$\rho=a^2p_{\rm new}\in[a^2,2a^2]$. On the polar zero section
$Y=w=\alpha=0$ we have $v_{\pm t}=\sqrt\rho\,e^{\pm i\phi}$
and $\alpha_{\rm old}=\rho$.
For a Cartesian generator of weighted degree $h\ge3$, a normal
derivative lowers the weight by one and an action or central derivative
by two. Thus on the polar zero section the normal field is
$O_t(a^{h-1})$, the action field is $O_t(a^h)$, and the angle field
and phase rate are $O_t(a^{h-2})$. All vanish on the old zero section.
The proof of Theorem~\ref{thm:gen-flow} gives the same orders for the
displacements, with the remaining normal variables measured at the
intermediate Wiener width chosen in Lemma~\ref{lem:cs-higher-sobolev}.

The rotation generated by $r_t\psi_t/t$ fixes the section
$v_t=v_{-t}=0$.
On the polar zero section it multiplies $v_{\pm t}$ by $e^{\pm i\psi_t}$
and shifts the old actions by $-(r_t/t)\partial_\theta\psi_t$.
Thus even if $\psi_t$ is of order one, the displacement is $O_t(a)$
in the selected pair and $O_t(a^2)$ in the old actions. This rotation
is independent of $\alpha_{\rm old}$ and contributes no spatial
translation. After the polar substitution, $w$ denotes the remaining
normals. By \eqref{eq:cs-exact-physical-shears} the physical $B$ shear
at entry fixes the polar zero section pointwise, and the physical $C$
shear shifts its angles by $JC=O_t(\epsilon_0)$.

Choose $h_1>0$ independently of $a,N$ at fixed $t$ so that
$S_{h_1}^{d+1}=\{|\Im\Theta|_\infty<h_1\}$, with $\Theta=(\theta,\phi)$,
lies inside the strip of Lemma~\ref{lem:cs-higher-sobolev} on $E^+(a,N)$
and its projection $S_{h_1}^d$ lies inside the old strip on all of $E$.
We use the common widths $b',b_*$ of Lemma~\ref{lem:cs-higher-sobolev}
for the incoming chart and the composition through the entry shears.
On $S_{h_1}^{d+1}$ the selected pair has $\mathcal W_b$ norm $O_t(a)$.
For the frozen profiles the angular shifts of the entry shears
are $-JB$ and zero. Thus the inputs to the old frozen chart differ
from the old zero section by $O_t(a)$ in the angles and $O_t(a^2)$
in the actions and remaining normals. The central input changes
from zero to $\rho=O(a^2)$. At the intermediate Wiener width used for
the Cartesian preparation, the full normal displacement, including
the selected pair, is $O_t(a)$. The continuation to $S_{\pm ib'}$ in
the proof of Lemma~\ref{lem:cs-higher-sobolev} bounds the old frozen
profile in $\mathcal W_{b'}$ on this product. Since the old Cartesian
radii are fixed, items~2 and~3 of Definition~\ref{def:cs-stage} and
Cauchy's estimate on a smaller product bound the unscaled derivatives
of the profile and the inherited phase uniformly in $N$. Hence the
profile changes by $O_t(a)$ in $\mathcal W_{b'}$ and the phase by
$O_t(a)$.
Each of the finitely many preparation flows of weight $h\ge3$
contributes $O_t(a^{h-2})$ to the phase. The two entry phases
together contribute $O_t(a+\epsilon_0)$. Applying the translation estimate above
and $\mathcal W_{b_*}\hookrightarrow H^s$ gives an $H^s$ displacement
of $O_t(a)$ from $K_{{\rm old},N}\circ\pi$, uniformly in $N$.

\emph{Changes of the embedding during the iteration.}
For inner step $\nu$, let $X$ be a point of the zero section, $X'$
its frozen image, $V$ the preceding frozen profile and $\Sigma$
the preceding phase. Since $M(X')=M(X)=0$, both evaluations use
the same central value $\alpha=0$. By \eqref{eq:frame-ordinary-coefficients}
and Lemma~\ref{lem:cs-higher-sobolev} the normal displacement is at
most $C RQ_\nu$ in $\mathcal W_b$. The action and angle displacements
are at most $C A_iQ_\nu$ and $C Q_\nu$, respectively. The normalized
derivative bounds of that lemma thus control
$V(X')-V(X)$ by $C_tQ_\nu$ in $\mathcal W_{b'}$ and
$\Sigma(X')-\Sigma(X)$ by $C_tQ_\nu$.
The total phases before and after this step are
$\tau=\Sigma(X)$ and $\sigma=\Sigma(X')+\varphi_\nu(X,0)$, respectively.
The change in the reconstructed profile is
\[
 T_\tau[V(X')-V(X)]+(T_\sigma-T_\tau)V(X').
\]
The first term has $\mathcal W_{b_*}$ norm $O_t(Q_\nu)$.
For the second, apply the translation estimate with
$|\sigma-\tau|\le C_tQ_\nu+P_\nu^{\rm ph}$ and use the uniform
$\mathcal W_{b'}$ bound for $V(X')$. The change in $H^s$ is therefore
$O_t(Q_\nu+P_\nu^{\rm ph})$ on $S_{h_1}^{d+1}$. By
\eqref{eq:cs-summed-cost} these bounds are summable, so the embeddings
converge uniformly on $E^+\times S_{h_1}^{d+1}$ and for every label in $E^+$
\[
 \sup_{S_{h_1}^{d+1}}\|K_{\rm new}-K_{{\rm old},N}\circ\pi\|_{H^s}
 \le C_t\left(a+\sum_\nu(Q_\nu+P_\nu^{\rm ph})\right)
 \le C_t\left[a+\epsilon_0 A^{-1}\ell(\epsilon_0)^P\right].
\]
On real angles, adding the old embedding tail $\eta_N^K$ proves
\eqref{eq:cs-embedding-comparison}.

\emph{Physical frequencies at entry.}
For $H_N-E_N$ the physical frequency vector on the old zero section is
$\nu_{{\rm old},N}$. In this preparation $F_2=0$ by
Lemma~\ref{lem:actual-central-extraction}. The Cartesian maps fix
the section pointwise, so their differentials restrict to the
identity on its tangent space. Restore the transported defect and let
$h(\theta,y,r_t,\alpha_{\rm old})$ be the average of the prepared
Hamiltonian over $\phi$ at $w=0$. As in the proof of
Proposition~\ref{prop:restart-ordinary-entry}, averaging retains only
equal powers of $v_t,v_{-t}$, so $h$ is holomorphic in $r_t$ on a
fixed smaller disk. On the momentum graph at $w=0$,
$\alpha_{\rm old}=j\cdot y+r_t$. By
Subsection~\ref{sec:physical-preparation}, the derivatives along this graph
at fixed $\rho$ are
\[
 \left.\partial_{y_i}\right|_{\rm graph}
   =\partial_{y_i}+j_i\partial_{\alpha_{\rm old}},\qquad
 \left.\partial_{Y_t}\right|_{\rm graph}
   =t(\partial_{r_t}+\partial_{\alpha_{\rm old}}).
\]
Taking the partial derivatives of $h$ before evaluation gives the
physical means before the entry shears,
\[
 \big\langle h_y+jh_{\alpha_{\rm old}}\big\rangle_\theta,\qquad
 t\big\langle h_{r_t}+h_{\alpha_{\rm old}}\big\rangle_\theta,
 \qquad y=0,\quad r_t=\alpha_{\rm old}=\rho.
\]
For the Hamiltonian without the defect, the mean physical frequency
vector of the old modes equals $\nu_{{\rm old},N}$ at
$r_t=\alpha_{\rm old}=0$. Cauchy's estimates in $r_t$ and
$\alpha_{\rm old}$ bound its change at $(\rho,\rho)$ by $C_t\rho$.
The transported defect has supremum norm $O_t(\delta_{{\rm old},N})$
on a fixed Cartesian domain. On a smaller domain its contribution
to both means is therefore $O_t(\delta_{{\rm old},N})$.
In the new component
the dispersion contributes $t^2$, and the bounded first derivatives
of the averaged remainder contribute at most $C_t t$.

Before the projection $\mathcal P_M$, write the section coefficients
of the polar Hamiltonian $\widehat H=N_a+P_{a,r}$ as in
Section~\ref{sec:ordinary-correction},
\[
 \widehat H_Y|_0=\omega_1+Y_1,\qquad \av{Y_1}=0,\qquad
 \widehat H_\alpha|_0=c+v_1 .
\]
Here $c=(N_a)_\alpha$ is independent of the angles. The central
correction $v_1=(P_{a,r})_\alpha|_0$ need not have zero mean.
Let $(\omega^+,c^+)$ be the means after both entry shears.
By \eqref{eq:central-physical-cancellation}, the contributions of
the projection and the $B$ shear cancel in the physical vector.
Averaging and using \eqref{eq:central-u-new} gives
\[
 (\omega^++Jc^+)-\bigl[\omega_1+J(c+\av{v_1})\bigr]
   =-J\av{Y_B\cdot C_\Theta}=-J\av{Y_1\cdot C_\Theta}.
\]
The last equality follows since $Y_B-Y_1$ is parallel to $J$ by
\eqref{eq:central-YB} and $J\cdot C_\Theta=0$.
Proposition~\ref{prop:restart-ordinary-entry} bounds both $Y_1$ and
$C_\Theta$ by $O_t(\epsilon_0)$, so the change is $O_t(\epsilon_0^2)$.

\emph{Changes of the frequencies during the iteration.}
Each batch consists of an ordinary map, the projection and the
associated shears. Let $(\omega,c)$ be the incoming means. After
the ordinary map and before projection, write the section coefficients
as $\omega_1+Y_1$ and $c+v_1$ with $\av{Y_1}=0$. Subtracting
$\omega+Jc$ from the outgoing physical mean in the preceding identity
gives the change over the batch,
\[
 (\omega_1-\omega)+J\av{v_1}-J\av{Y_1\cdot C_\Theta}.
\]
Equation~\eqref{eq:iter-cotangent-frequency-mean} controls
$\omega_1-\omega$ at the cotangent map and
\eqref{eq:central-full-frequency-feed} of
Lemma~\ref{lem:restart-actual-frequency-feed} controls this ordinary
increment in the other batches.
Let $\Theta_b$ be the angle map of the ordinary
transformation that begins batch $b$. It is the identity except in the
cotangent batch. In $v_1=u\circ\Theta_b+v_\alpha$, the first term is bounded by
the supremum of $u$ on the preceding strip and the second by
\eqref{eq:central-jet-ordinary}. Together with
\eqref{eq:central-C-bound} and the ordinary bound on $Y_1$, these
estimates bound the physical frequency increment over step $\nu$ by
$\widetilde C_\nu\epsilon_\nu$. The constants in \eqref{eq:cs-phase-step}
cover the finite products of the bounds in \eqref{eq:closure-envelope}
and are fixed before $r_0$. By \eqref{eq:cs-series-bounds}
the frequencies converge uniformly on $E^+$, with total change
$O_t(\epsilon_0\ell(\epsilon_0)^P)$ during the inner iteration.
Combining the estimates for the old components and adding the
old approximation error gives
\[
 \|\nu_{{\rm new},{\rm old}}-\nu_{\rm old}\circ\pi\|_{C^0(E^+)}
 \le \eta_N^\nu+C_t\bigl(a^2+\delta_{{\rm old},N}+\epsilon_0^2
                   +\epsilon_0\ell(\epsilon_0)^P\bigr),
\]
where we used $\rho\le2a^2$. Since
$\delta_{{\rm old},N}\le c_t a^7$ and $\epsilon_0=C_t'a^{7/3}$,
this proves \eqref{eq:cs-frequency-comparison}. The inner frequency
increments are estimated directly on the zero section, without
the factor $A^{-1}$ from the normalized map estimates in
\eqref{eq:cs-embedding-comparison}.
The entry and
inner increments also give the asserted bound for the new component.

Finally, since $r_0=a^{7/3}$,
\[
 \frac{\epsilon_0}{A}\ell(\epsilon_0)^P
       =O_t\bigl(a^{1/3}(1+|\log a|)^P\bigr)\longrightarrow0.
\]
The analytic bounds and margins are uniform over eligible $N$
satisfying the defect bound.
For fixed $a$, the remaining errors $\eta_N^K$ and $\eta_N^\nu$
tend to zero and $\delta_{{\rm old},N}\le c_t r_0^3$ for all sufficiently
large eligible $N$.
\end{proof}

The comparison also gives a positivity statement for the original BO
Birkhoff actions. Suppose $|z_{j_i}|^2\ge I_*>0$ on the old physical
family for every old site $j_i$. These finitely many actions are
continuous on $H^s_0$, so they exceed $I_*/2$ in a neighborhood of
the compact image of $K_{\rm old}$. By
\eqref{eq:cs-embedding-comparison}, first decreasing $a$ and then
choosing $N$ sufficiently large places the new physical family in
that neighborhood.

\begin{remark}[Comparison of angular derivatives]
With $h_1$ as in the proof, fix $0<h_0<h_1$ and an integer $k\ge0$.
Write $K_N=K_{{\rm old},N}$. The error $\eta_N^K$ controls the
difference from $K_{\rm old}$ only on real angles. To compare angular
derivatives we first pass to a smaller complex strip.
The uniform $H^s$ bound on $S_{h_1}^d$
gives $\|\widehat K_N(m)\|_{H^s}\le C_{\rm old}e^{-h_1|m|_1}$
by contour translation. Uniform convergence on the real torus gives
the same estimate for $K_{\rm old}$. Hence the Fourier coefficients
of the difference are bounded by
$\min\{\eta_N^K,2C_{\rm old}e^{-h_1|m|_1}\}$. Summing with weights
$(1+|m|_1)^k e^{h_0|m|_1}$ and applying dominated convergence gives
\[
 \eta_N^{(k)}:=\sup_{p\in E}
 \|K_N(p,\cdot)-K_{\rm old}(p,\cdot)\|_{C^k_\theta(S_{h_0}^d;H^s)}
 \longrightarrow 0 .
\]
On $E^+(a,N)$, Cauchy's estimate for $K_{\rm new}-K_N\circ\pi$
on $S_{h_1}^{d+1}$ therefore bounds the
$C^k_\Theta(S_{h_0}^{d+1};H^s)$ norm of $K_{\rm new}-K_{\rm old}\circ\pi$
by $\eta_N^{(k)}+C_{t,k,h_1-h_0}[a+\epsilon_0 A^{-1}\ell(\epsilon_0)^P]$.
\end{remark}

\subsection{Invariance of the enlarged finite-dimensional torus}
\label{subsec:finite-invariance}

Fix the new site $t$, its amplitude scale $a$ and the stopping index
$N$ of the preceding iteration as in
Proposition~\ref{prop:cs-physical-comparison}. Let $\Lambda_n\subset
E\times[1,2]$ be the set of original labels retained after $n$ new
inner steps. We show that the residual in the invariance equation
is $O_{\rm stage}(\epsilon_n)$ in $H^{s-2}_0$, uniformly for real
angles and labels in $\Lambda_n$. We then pass to the limit on
$E^+(a,N)=\bigcap_{n\ge0}\Lambda_n$ to prove invariance in the
construction of Theorem~\ref{thm:cs-enlargement}.

Use Theorem~\ref{thm:restart-nonlinear} with Sobolev exponent $s>5/2$.
Write $\mathfrak r_n=r_0\epsilon_n/\epsilon_0$ for the working radius
in \eqref{eq:iter-majorants}. We suppress the label $p\in\Lambda_n$
and write $\theta$ for all $d+1$ angles. Let $\chi_n$ be the full frozen
composition into the original scaled Birkhoff variables,
$V_n=\Psi\circ\chi_n$ the frozen profile and $\Sigma_n$ the total
phase, including that of the prepared incoming chart. On the momentum
graph write
\[
 \widehat\chi_n=T_{\evM \Sigma_n}(\evM V_n),\qquad
 z_\theta=(\theta,0,0),\qquad K_n(\theta)=\widehat\chi_n(z_\theta).
\]

Let $N_n$ be the mean energy plus the form \eqref{eq:iter-frozen-N}
at step $n$ and $R_n=H_n-N_n$ the full perturbation.
At $(z_\theta,0)$ the frozen field of $N_n$ is $(\omega_n,0,0)$.
Since $M(z_\theta)=0$ and $X_M(z_\theta)=(J,0,0)$, restriction to the
momentum graph gives $X_{\evM N_n}(z_\theta)=(\nu_n,0,0)$ with physical
frequency $\nu_n=\omega_n+Jc_n$. By \eqref{eq:cs-physical-field} the
perturbation field on the zero section is
\[
 v_n(\theta)=X_{\evM R_n}(z_\theta)
   =\bigl((R_n)_y+J(R_n)_\alpha,\;-(R_n)_\theta,\;
                   X^w_{R_n}\bigr)(z_\theta,0).
\]
On the strip of width $s_n$, \eqref{eq:prep-field-norm}
and \eqref{eq:iter-aug-norm} bound its angle and action components
by $C\epsilon_n$ and $C\mathfrak r_n^2\epsilon_n$, respectively, and its
normal component by $C\mathfrak r_n\epsilon_n$ in $h^{s-1}$.

To apply the derivative bound of Lemma~\ref{lem:cs-higher-sobolev}
we need $v_n^w$ in $\mathcal W_b$. Write $a_k(\theta)=(v_n^w)_k(\theta)$.
Momentum invariance gives $a_k(\theta+Jx)=e^{ikx}a_k(\theta)$ for
real $x$. Since $b|J|_\infty<s_n$ by \eqref{eq:fixed-spatial-ladder},
for real $\theta$ this identity extends analytically to $x=\pm ib$.
Sum at $x=-ib$ for $k>0$ and at $x=ib$ for $k<0$. Using
$h^{s-1}\hookrightarrow\ell^1$ at each shifted angle gives
$\|v_n^w(\theta)\|_{\mathcal W_b}\le C_s\mathfrak r_n\epsilon_n$.

\BOProofTarget{bo-finite-images}\emph{Images of the finite charts.}
By Theorem~\ref{thm:actual-initialization} applied to $f$ and $f''$,
we may take the initial Wiener ball $B_0(r_{\rm im})$ with
$0<r_{\rm im}<\min\{r_{\rm B},r_f,r_{f''}\}$.
At each stage the Cartesian preparation, polar substitution and
entry shears map the smaller products into the preceding domains
by Theorem~\ref{thm:prep-finite} and Proposition~\ref{prop:restart-ordinary-entry}.
Lemma~\ref{lem:uniform-companions} gives the corresponding inclusions
for the inner flows. Composing these inclusions yields
$\chi_n(\mathcal D)\subset B_0(r_{\rm im})$ on a common Wiener product
$\mathcal D$ for every finite $n$ and every label in $\Lambda_n$.

\emph{Finite-step identity.}
We first prove that on the real torus
\begin{equation}\label{eq:cs-physical-defect}
 X_H(K_n(\theta))-D_\theta K_n(\theta)\,\nu_n
   =D\widehat\chi_n(z_\theta)\,v_n(\theta).
\end{equation}
The finite chart starts from the canonical BO coordinates of
Subsection~\ref{sec:initial-scope}. At each stage the canonical
polar substitution \eqref{eq:prep-polar} gives $M_{\rm old}=\rho+M$,
so $\alpha_{\rm old}=\rho+\alpha$ carries the momentum graph to the
old one. After preparing $H_N-E_N$ we restore the pullback of $E_N$
by the preparation map. The multiples of $\alpha-M$ used in the
iteration vanish on the graph. Applying \eqref{eq:cs-physical-conjugacy}
to the intervening generator flows therefore gives
$H\circ\widehat\chi_n=\evM H_n$ up to a label-dependent constant.

Fix $n$ and the label. For a mean-zero trigonometric polynomial
$\varphi$ put $L_\varphi(u)=\av{u\varphi}$. We lift the test direction
$X_{L_\varphi}=\partial_x\varphi$ through the finite chart.
Since $\chi_n(z_\theta,0)\in B_0(r_{\rm im})\subset B_0(r_{\rm B})$,
the inclusion preceding \eqref{eq:boot-exact-inverse} and translation
invariance of the norm give $u=K_n(\theta)\in B_0(r_u)$. Its positive
spatial width (Lemma~\ref{lem:cs-higher-sobolev}) gives
$\|u\|_{\cW_\beta}\to\|u\|_{\cA_0}<r_u$ as $\beta\downarrow0$ by
dominated convergence. Thus for the scaled BO coordinate map $F$,
$dF(u)\partial_x\varphi$ has positive width by
Lemma~\ref{lem:coord-weighted-majorants}.

Apply the remaining inverse differentials in succession. Each polar
inverse is locally analytic since the selected pair has nonzero
amplitude.

For each inverse flow, let $V$ be the normal component of the backward
frozen map evaluated at $\alpha=M$, and let $\sigma$ be the phase of
the inverse flow as in Lemma~\ref{lem:cs-physical-reconstruction}.
Suppose the input $X$ and the variation $Y$ have positive spatial
width. Equivariance under real translations gives
\[
 V(S_xX)=T_xV(X),\qquad
 DV(S_xX)[DS_x(X)Y]=T_xDV(X)[Y],
\]
where $S_x$ acts on the input variables and $T_x$ on the normal
sequence. For sufficiently small $b_0>0$ the translated inputs stay
in the local domain of the backward map for complex $x$ with
$|x|\le b_0$. Continuing both identities coefficientwise to
$x=\pm ib_0$ as in Lemma~\ref{lem:cs-higher-sobolev} gives
$V(X),DV(X)[Y]\in\mathcal W_{b_0}$. Here $\partial_x$ acts on
normal sequences by the Fourier multiplier $ik$ at index $k$.
Differentiating the real translation $T_\sigma V$ adds the term
$D\sigma(X)[Y]\,T_\sigma\partial_x V(X)$. For $0<\delta<b_0$,
\[
 \|\partial_x V(X)\|_{\mathcal W_{b_0-\delta}}
 \le \bigl(\sup_{k\in\mathbb Z}|k|e^{-\delta|k|}\bigr)
       \|V(X)\|_{\mathcal W_{b_0}}
 \le \frac{1}{e\delta}\|V(X)\|_{\mathcal W_{b_0}} .
\]
Thus each of the finitely many inverse differentials leaves a
positive width, possibly smaller at each step. We obtain $Y_\varphi$ of
positive width with $D\widehat\chi_n(z_\theta)Y_\varphi=\partial_x\varphi$.
Its lift to $\alpha=M(z)$ is $(Y_\varphi,dM(z_\theta)[Y_\varphi])$.
No inverse bound uniform in $n$ is needed.

The bound on $v_n^w$ also gives positive spatial width for
$Z_n=X_{\evM H_n}(z_\theta)=(\nu_n,0,0)+v_n(\theta)$.
The canonical BO and polar coordinates and the pairing identity
after Lemma~\ref{lem:cs-physical-reconstruction} show that the
finite chart preserves the symplectic pairing on these variations. Hence
\[
 \begin{aligned}
 dL_\varphi(K_n)[D\widehat\chi_n(z_\theta)Z_n]
 &=\mathfrak s(Y_\varphi,Z_n)=-d(\evM H_n)(z_\theta)[Y_\varphi]\\
 &=-dH(K_n)[\partial_x\varphi]=dL_\varphi(K_n)[X_H(K_n)].
 \end{aligned}
\]
Since $D\widehat\chi_n(z_\theta)(\nu_n,0,0)=D_\theta K_n\,\nu_n$,
expanding $Z_n$ gives \eqref{eq:cs-physical-defect} against $\varphi$.
Mean-zero trigonometric polynomials separate points of $H^{s-2}_0$,
so the identity holds in that space.

\emph{Residual estimate.}
Translation invariance gives
$R_n(\theta+Jx,0,0,0)=R_n(\theta,0,0,0)$, so on the zero section
\[
 dM(z_\theta)[v_n]=J\cdot v_n^y
                 =-J\cdot(R_n)_\theta(z_\theta,0)=0 .
\]
For $B=V_n,\Sigma_n$ the term $(\partial_\alpha B)dM[v_n]$ vanishes
in $D(\evM B)(z_\theta)[v_n]$, so no factor $R_\alpha^{-1}$ enters the
estimate. The bounds for $\partial_\theta$, $A_i\partial_{y_i}$
and $R D_w$ in Lemma~\ref{lem:cs-higher-sobolev} and the component
estimates above give, at $z_\theta$,
\[
 \|D(\evM V_n)[v_n]\|_{\mathcal W_{b'}}+|D(\evM \Sigma_n)[v_n]|
 \le C\epsilon_n\left(1+\sum_i\frac{\mathfrak r_n^2}{A_i}
                              +\frac{\mathfrak r_n}{R}\right).
\]
The radii $A_i,R$ are fixed during this iteration and
$\mathfrak r_n\le r_0$. Differentiating the translation as well gives
\[
 D\widehat\chi_n(z_\theta)[v_n]
 =T_{\evM \Sigma_n}\bigl(D(\evM V_n)[v_n]
       +D(\evM \Sigma_n)[v_n]\,\partial_x(\evM V_n)\bigr).
\]
On real angles the translation is an isometry in $H^{s-2}$, and the
spatial width bounds $\partial_x(\evM V_n)$ in that space. Thus
\[
 \sup_{p\in\Lambda_n,\,\theta\ {\rm real}}
 \|X_H(K_n(p,\theta))-D_\theta K_n(p,\theta)\,\nu_n(p)\|_{H^{s-2}}
 \le C_{\rm stage}\epsilon_n
\]
with a constant uniform in $n$ and its retained labels at this stage.

\emph{Passage to the limit.}
On $E^+=E^+(a,N)$ sum the one-step estimates in the proof of
Proposition~\ref{prop:cs-physical-comparison} from step $n$ onwards.
With the same strip $S_{h_1}^{d+1}$ we obtain
\[
 \begin{aligned}
 &\sup_{E^+\times S_{h_1}^{d+1}}\|K_n-K_{\rm new}\|_{H^s}
       +\sup_{E^+}|\nu_n-\nu_{\rm new}|\\
 &\qquad\le\eta_n:=
 C_{\rm stage}\sum_{j\ge n}(Q_j+P_j^{\rm ph})
       +\sum_{j\ge n}\widetilde C_j\epsilon_j .
 \end{aligned}
\]
The second sum bounds the frequency tail, including the change
in the transport term $Jc_n$.
By \eqref{eq:closure-q}, \eqref{eq:cs-phase-step} and
\eqref{eq:cs-series-bounds}, $\eta_n\to0$. For $0<h<h_1$,
Cauchy's estimate gives uniform convergence of $D_\theta K_n$
in $H^s$ on $S_h^{d+1}$. Hence
$D_\theta K_n\,\nu_n\to D_\theta K_{\rm new}\,\nu_{\rm new}$ there.

\BOProofTarget{finite-invariance}Let $U$ be the neighborhood of zero in
$H^s_0(\mathbb T;\mathbb R)$ from Definition~\ref{def:cs-stage},
chosen small enough that each $u\in U$ takes values in $I_f$. In
Theorem~\ref{thm:cs-enlargement} we choose the tolerance for
\eqref{eq:cs-embedding-comparison} smaller than the distance from
the compact old image to the complement of $U$. Choosing $a$ small
and then $N$ sufficiently large places the real image of $K_{\rm new}$
in $U$. For the first circle the corresponding estimate in the proof
of Lemma~\ref{lem:canonical-seed} compares the embedding with zero.
In both cases the limiting image lies a positive distance from the
complement of $U$. By uniform convergence, $K_n(p,\theta)\in U$
for all sufficiently large $n$, all $p\in E^+$ and all real $\theta$.

The operator
$\partial_x|D|$ maps $H^s_0$ continuously into $H^{s-2}_0$, and
analytic composition in $H^s$ makes
$u\mapsto\partial_x(-u^2+\varepsilon f'(u))$ continuous into
$H^{s-1}_0$. Since $\epsilon_n\to0$, passage to the limit in
\eqref{eq:cs-physical-defect} gives, for every
$(p,\theta)\in E^+(a,N)\times\mathbb T^{d+1}$,
\[
 X_H(K_{\rm new}(p,\theta))
   =D_\theta K_{\rm new}(p,\theta)\,\nu_{\rm new}(p)
   \quad\text{in }H^{s-2}_0.
\]

For the next Cartesian preparation we also need the weighted Taylor
polynomial $E_n=\mathcal J R_n$ on fixed Cartesian domains.
Lemma~\ref{lem:cs-fixed-defect} gives
$\|E_n\|_{\rm fix}\le\delta_n=C_{\rm stage}(\epsilon_n+S_n)$.
Thus both the approximation error $\eta_n$ and the bound $\delta_n$
for the Taylor polynomial tend to zero. Section~\ref{sec:uniform-enlargement}
supplies the common domains and derivative bounds for the finite charts.


\section{Uniform bounds for the next enlargement}
\label{sec:uniform-enlargement}

At a fixed stage, let $H_N$ be the Hamiltonian after $N$ inner steps.
To enlarge the torus in Section~\ref{sec:cs-stage}, we choose the next
site $t$ and its amplitude before fixing the stopping index $N$.
We therefore need estimates uniform in $N$.

Write $E_N=\mathcal J R_N$ for the defect of Lemma~\ref{lem:cs-fixed-defect}.
After preparing $H_N-E_N$, we compare the slopes of the mean reduced
frequencies at zero action. On the labels passing both preparation
tests, Theorem~\ref{thm:uniform-actual-feedback} gives
$d_{t,N}=\mu_N t+O(1)$ for the selected mode, while the slopes for
the old tangential modes and the remaining normal modes are $O(1)$.
These bounds are uniform for large $t$ and eligible $N$. Under the
range condition of Remark~\ref{rem:uniform-mu}, $\mu_N$ has a fixed
sign and is bounded away from zero for all sufficiently large $N$.

Let $h_2^{\rm ref}$ be the quadratic BO dispersion in the current
reference polar chart, including its parameter-dependent constant.
Lemma~\ref{lem:uniform-companions} gives common domains for
$H_N-h_2^{\rm ref}$ and its holomorphic extension to the Wiener
product. To isolate the contribution of the local density to $\mu_N$,
we need separate estimates for the components in
\eqref{eq:uniform-labelled-identity}.
Proposition~\ref{prop:uniform-labelled-history} bounds the sum of
their norms.

\subsection{Common domains and bounds for the Hamiltonian components}

Throughout this subsection $p>1/2$ denotes the Sobolev exponent of the
iteration producing $H_N$. Its tangential sites are fixed and $r_0$
is its initial working radius. The working tubes $D(s_\nu,r_\nu)$
shrink to the zero section over an angular strip of positive width.
On the larger products we measure the normal, action and independent
central variables in units of the entrance radii $R$, $A_i\asymp A$
and $R_\alpha\asymp A$, respectively. We fix $R$ before choosing the
amplitude scale of this iteration and $A_i,R_\alpha$ afterwards.
These radii are independent of $N$ and of the next site $t$.
We set $\alpha=M$ for physical evaluation on the working tubes
and the smaller graph domains of Section~\ref{sec:cs-physical}.

The \hyperlink{bo-first-exit}{first-exit estimate} following
\eqref{eq:cs-opening-cost-dictionary} verifies the margins on the larger
products at each partial flow. We now use these margins to obtain
domains common to all finite compositions.

\begin{lemma}[Common domains and fixed-order derivative bounds]
\label{lem:uniform-companions}
Fix the initial data, domains and bounds of
Theorem~\ref{thm:restart-nonlinear} and assume its hypotheses at
each step $0\le\nu<N$. Assume also
\eqref{eq:cs-majorant-smallness} of Lemma~\ref{lem:cs-majorants}
with $D_\nu=C_\nu$, $K=\mathfrak D_A$ and $\mu=\mu_0$ as in
Corollary~\ref{cor:cs-majorant-scales}.
For each $X\in\{\mathcal A_0,h^p,\mathcal W_b\}$ there are nested
product domains $\mathcal D_-(X)\subset\mathcal D_+(X)$ independent
of $N$, with a positive margin in each radius and in the strip width.
The following estimates are uniform in $N$.

On $\mathcal D_+(\mathcal A_0)$ the holomorphic extension of
$H_N-h_2^{\rm ref}$, its symbol and its normalized mixed Hessian
remainder are bounded. The accumulated frozen chart $\chi_N$ satisfies
\eqref{eq:frame-coordinate-class} and the subsequent bound on second
normal derivatives.

On $\mathcal D_+(h^p)$ the normal field of $H_N-h_2^{\rm ref}$
satisfies the $h^{p-1}$ bound in \eqref{eq:frame-broad-normal-field}.

On $\mathcal D_+(\mathcal W_b)$ the reflected signed Hessian remainder
is bounded in $\mathcal I_{\rho_{\rm sp}}$ on the inner angular strip
specified after \eqref{eq:fixed-spatial-ladder}.

These estimates include the weighted difference quotients in
\eqref{eq:restart-parameter-norm} for labels retained at the same
step, evaluated at common centered phase variables. On $\mathcal D_-$
they hold for derivatives of each fixed order in the phase variables
and in $\alpha$.
\end{lemma}

\begin{proof}
Choose $\mathcal D_-\subset\mathcal D_+$ with the prescribed margins
inside each limiting product, using the interior of the inner strip
specified after \eqref{eq:fixed-spatial-ladder} for the signed Hessian
estimate. By \eqref{eq:closure-q},
$\sum_{\nu<N}Q_\nu\le\mathfrak D_A D_*$. Each step has a fixed number
of partial maps. Hence for any consecutive sequence of inner maps,
the differential of the forward composition and the inverse
differential at the corresponding image point are bounded by
\[
 \prod_{\nu<N}(1+C Q_\nu)\le\exp(C\mathfrak D_A D_*).
\]
The recurrences of Theorem~\ref{thm:restart-nonlinear} give
\eqref{eq:cs-majorant-O}--\eqref{eq:cs-majorant-M} with the stated
choices of $D_\nu,K,\mu$. Thus \eqref{eq:cs-O-bound} and
\eqref{eq:cs-M-bound} give uniform bounds in the ordinary and strong
norms on $\mathcal D_+$.

For the normalized columns and Hessian remainders, apply Cauchy's
formula entrywise as in the proof of
Proposition~\ref{prop:global-scalar-pullback}. For the column and
ideal norms, bound the finite weighted row or column sums under the
integral before taking the supremum. The resulting Taylor estimates
give local convergence in the respective Banach spaces.

Let $h>0$ be the margin between the products in the norm with scales
$R,A_i,R_\alpha$. For any Banach-valued holomorphic family
$\mathcal V_N$ uniformly bounded on $\mathcal D_+$, Cauchy's formula
in these variables gives, for each fixed $k$,
\[
 \sup_N\|D^k\mathcal V_N\|_{\mathcal D_-}
       \le C_k h^{-k}
                    \sup_N\|\mathcal V_N\|_{\mathcal D_+}.
\]
Returning to an unscaled normal, action or central derivative costs
the corresponding factor $R^{-1}$, $A_i^{-1}$ or $R_\alpha^{-1}$.
For two distinct retained labels $\xi,\xi'$, the same argument applies
to $\kappa(\mathcal V_N(\xi)-\mathcal V_N(\xi'))/d_a(\xi,\xi')$
at common centered phase variables whenever these quotients are
uniformly bounded on $\mathcal D_+$.

The directions $e_{\pm t}$ have norms $1$, $t^p$ and $e^{bt}$ in
$\mathcal A_0$, $h^p$ and $\mathcal W_b$, respectively. Thus on the full Wiener
product the Cauchy bounds in these directions are independent of $t$.
\end{proof}

\emph{Decomposition of the Hamiltonian.}
The frozen map $\chi_N$ takes the current variables to the original
scaled Birkhoff sequence through the polar embedding and the preceding
changes of coordinates. Write $\Xi_N=\Psi\circ\chi_N$ for the frozen
profile denoted by $V_N$ in the derivation of
\eqref{eq:cs-physical-defect}. On the zero section, translation by
the accumulated phase of Subsection~\ref{subsec:cs-physical-comparison}
gives the physical profile $K_N$.
Let $J=(j_1,\ldots,j_d)$ be the vector of current tangential sites,
denoted by $j$ in Definition~\ref{def:cs-stage}, and put $S=\{j_1,\ldots,j_d\}$.
Starting at $N=0$, we shall propagate the following identity on
the common product with $w\in\mathcal A_0\cap h^{1/2}$.
\begin{equation}\label{eq:uniform-labelled-identity}
 H_N=h_2^{\rm ref}+B_4\circ\chi_N+
             \varepsilon\langle f(\Xi_N)\rangle_x
             +\mathcal D_N+\mathcal Q\,b_N^{\rm tot},
 \qquad
 \mathcal Q=\alpha-J\cdot y-\sum_{n\in\mathbb N\setminus S}w_nw_{-n}.
\end{equation}
The series $\sum_{n\in\mathbb N\setminus S}n w_nw_{-n}$ in
$h_2^{\rm ref}$ can diverge on the full Wiener product. There we
write $Q_N^{\rm bd}$ for the bounded holomorphic extension of
$H_N-h_2^{\rm ref}$. We estimate the components $P_{i,N}$ of
$Q_N^{\rm bd}$ separately. They are $B_4\circ\chi_N$,
the local term, each dispersion integral in $\mathcal D_N$ and each
transported multiple $\mathcal Q b_{i,N}$, where
$b_N^{\rm tot}=\sum_i b_{i,N}$.
To form $\mathcal D_0$, we write the dispersion increment of each flow
in $\chi_0$ as a Poisson bracket integral and pull it back by the
subsequent maps. The initial chart $\chi_0$ maps the Wiener product
into $B_0(r_{\rm im})$ with $0<r_{\rm im}<r_f$, as required for the
local term in Proposition~\ref{prop:history-local-diagonal}.
In the scalar and parameter-difference estimates
we retain the additive constants from the pullbacks and dispersion
integrals. Terms depending only on the labels vanish under
differentiation in the phase variables. The polar
substitutions $r_t=\rho+tY_t$ and $\alpha_{\rm old}=\rho+\alpha_{\rm new}$
at the next site give $\mathcal Q_{\rm old}=\mathcal Q_{\rm new}$.

\begin{proposition}[Uniform bounds for the sum of the component norms]
\label{prop:uniform-labelled-history}
Assume the hypotheses of Lemma~\ref{lem:uniform-companions} for $N_*$ steps
and suppose that \eqref{eq:uniform-labelled-identity} holds at $N=0$.
On the larger input products at $N=0$, reserve the margins prescribed
in Theorem~\ref{thm:restart-nonlinear} for subsequent pullbacks.
Suppose the ordinary and strong bounds for the components $P_{i,0}$
and their unscaled derivatives $\partial_\alpha P_{i,0}$ at fixed
phase variables are summable over $i$. Use the normalized
finite-variable jets of Lemma~\ref{lem:restart-tame-jets} through
order $m+1$ for $P_{i,0}$ and order $m$ for $\partial_\alpha P_{i,0}$.
Include the scalar bounds, the normal field bounds from $h^p$ to
$h^{p-1}$, and the bounds on symbols, remainders and weighted
parameter differences.

Assume the common coordinate estimates of
Proposition~\ref{prop:frame-coordinate} and the multiplier hypotheses
of Lemma~\ref{lem:ph-transported-quotient}, with
$\sum_i(\mathcal N_1(b_{i,0})+L(b_{i,0}))<\infty$
for the initial multipliers.

For $0\le N\le N_*$, \eqref{eq:uniform-labelled-identity} holds for
$w\in\mathcal A_0\cap h^{1/2}$ in the common product, and
$H_N-h_2^{\rm ref}$ extends holomorphically to the full
$\mathcal A_0$ product. On the common products $\mathcal D_+(X)$ of
Lemma~\ref{lem:uniform-companions}, one can choose bounds $B_{i,N}$
for the indicated norms of $P_{i,N}$ and $\partial_\alpha P_{i,N}$ such that
\[
 \sup_{0\le N\le N_*}\sum_i B_{i,N}\le C .
\]
On a fixed smaller Cartesian product the transported multipliers
satisfy
\[
 \sup_{0\le N\le N_*}\sum_i
 \bigl(\mathcal N_1(b_{i,N})+L(b_{i,N})\bigr)\le C .
\]
For fixed initial bounds, domains and schedules at this stage,
$C$ is independent of $N_*$. If the iteration continues indefinitely,
both bounds hold uniformly for all $N\ge0$.

The spatial mean $m_P=\langle c_P\rangle_x$ of the principal symbol
vanishes for $B_4\circ\chi_N$ and for each dispersion integrand,
hence also for each dispersion integral. For the local term it equals
$\varepsilon\langle f''(\Xi_N)\rangle_x$.
The normalized remainders for the coordinate maps and scalars are
Banach-valued holomorphic families on the common domains of
Lemma~\ref{lem:uniform-companions}.
\end{proposition}

\begin{proof}
Unless otherwise indicated, sums over steps run from $\nu=0$ to
$\nu=N_*-1$, and suprema over iterates include $\nu=N_*$. The bounds
below are independent of $N_*$.

\emph{Pullback of the components.}
Each flow $\Phi=\Phi_F^1$ replaces the existing components $P_i$
by $P_i\circ\Phi$. On regular data the new dispersion increment is
\[
 h_2^{\rm ref}\circ\Phi-h_2^{\rm ref}
   =\int_0^1\{h_2^{\rm ref},F\}\circ\Phi_F^s\,ds .
\]
Except for the flow of $F^2$, each inner flow fixes the normal
variables or translates finitely many of them.
Lemma~\ref{lem:restart-dispersion-history} treats the flow of $F^2$
on the form domain. As in Theorem~\ref{thm:gen-dispersion-history}
for the finite preparation, we compose each increment with all
subsequent maps. The increments, including those of the initial
coordinate changes, then telescope to
$\mathcal D_N=h_2\circ\chi_N-h_2^{\rm ref}$ on
$\mathcal A_0\cap h^{1/2}$. Each bracket integral extends to the
full Wiener product. Since $\Phi$ preserves $M$ at fixed $\alpha$,
$(\mathcal Q a)\circ\Phi=\mathcal Q(a\circ\Phi)$.
The multiplier $a\circ\Phi$ may depend on the normal variables
as in Lemma~\ref{lem:ph-transported-quotient}. The product still
vanishes on $\alpha=M$. Each projection \eqref{eq:iter-mass-projection}
adds a new multiple of $\mathcal Q$. This proves
\eqref{eq:uniform-labelled-identity} by induction.

\emph{Estimates for one batch.}
Let $U_\nu$ be the sum over $i$ of the ordinary bounds for both
$P_{i,\nu}$ and $\partial_\alpha P_{i,\nu}$. Define $V_\nu$ by
summing the corresponding strong bounds. The estimates for the
combined quantities in $O_\nu,M_\nu$ do not by themselves bound
these sums.
Proposition~\ref{prop:frame-coordinate} controls the common coordinate
map. At fixed $\alpha$, \eqref{eq:ordinary-match-pullback} gives
\[
 X_{P_i\circ\Phi}(z)=(D_z\Phi(z))^{-1}X_{P_i}(\Phi(z)).
\]
The forward map acts on the product with normal component in $h^p$.
The inverse differential acts on the field at $\Phi(z)$ with normal
component in $h^{p-1}$, as in Lemma~\ref{lem:prepared-two-scale}.

At fixed $\alpha$ the spatial average of the local density, the BO
quartic and the reference dispersion are translation invariant.
Each multiplier of $\mathcal Q$ is invariant at insertion. Since the
maps commute with translations, each dispersion increment, each
multiple of $\mathcal Q$ and all their pullbacks are invariant.
For each $\alpha$-independent map, \eqref{eq:restart-tame-jet-bounds}
therefore applies to every $P_i$ and its central derivative.
For a central shear $\Phi_D$, $D=B,C$, \eqref{eq:restart-full-central} gives
\[
 \partial_\alpha(P_i\circ\Phi_D)
 =((P_i)_\alpha-D_\theta\cdot(P_i)_y)\circ\Phi_D .
\]
The extra action derivative costs $A_j^{-1}$ in direction $j$ and
is included in the order-$m+1$ jets of $P_i$. With
$\omega^{(2)}=(h_2^{\rm ref})_y$, the term
$-\omega^{(2)}\cdot D_\theta$ occurs once, in the $\alpha$-derivative
of the dispersion increment of that shear.

Summing the ordinary and strong estimates over the components in
batch $b$ gives the componentwise inequality
\[
 \binom{U_{\rm out}}{V_{\rm out}}\le
 \begin{pmatrix}1+p_{\nu,b}&0\\ v_{\nu,b}&1+p_{\nu,b}\end{pmatrix}
 \binom{U_{\rm in}}{V_{\rm in}}+\binom{u_{\nu,b}}{w_{\nu,b}} .
\]
All coefficients are nonnegative. The factor $1+p_{\nu,b}$ bounds
growth in each norm, and $v_{\nu,b}$ measures the contribution of the
incoming ordinary bound to the strong estimate. The quantities
$u_{\nu,b},w_{\nu,b}$ bound the sums of the ordinary and strong norms
of the new terms after pullback by the remaining maps of that batch.

\emph{Composition of the four batches.}
Write $b<c$ if batch $b$ precedes batch $c$ in Table~\ref{tab:split-step}.
Composing the four inequalities in this order gives
\begin{align}
 U_{\nu+1}&\le(1+p_\nu)U_\nu+u_\nu,\notag\\
 V_{\nu+1}&\le(1+p_\nu)V_\nu+
                         U_\nu v_\nu+w_\nu,
 \label{eq:uniform-ledger-recurrence}
\end{align}
where $p_\nu,u_\nu,v_\nu,w_\nu\ge0$.
By \eqref{eq:frame-map-symbol} and \eqref{eq:restart-tame-jet-bounds},
for a fixed $h_*$ we may take
\begin{align*}
 p_{\nu,b}&\le C_{\rm stage} C_\nu^{h_*}(q_\nu+Q_\nu),\\
 v_{\nu,b}&\le C_{\rm stage} C_\nu^{h_*}
   \bigl(q_\nu+Q_\nu+\mathbf 1_{\{b=F^2\}}S_{\nu,*}\bigr).
\end{align*}
Only the flow of $F^2$ can have $U-T_g\ne0$ in
\eqref{eq:frame-map-symbol}. Here $S_{\nu,*}$ bounds the off-diagonal
quadratic source remainder after $B_1,C_1$, before Fourier truncation
for $F^2$. The estimate following Proposition~\ref{prop:restart-affine-feed}
bounds $U-T_g$ in both norms by $C_\delta(S_{\nu,*}+q_\nu)$.
By \eqref{eq:restart-tame-jet-bounds} this contributes to the
lower-left entry. The central shear cost $C_{m,\delta}q_\nu/A$
is included in $Q_\nu$.

Each matrix is $(1+p_{\nu,b})I+v_{\nu,b}E_{21}$, where $E_{21}$ is
the lower off-diagonal matrix unit. Since $E_{21}^2=0$, only products
with at most one factor $E_{21}$ contribute. Thus
$1+p_\nu=\prod_b(1+p_{\nu,b})$, and $v_\nu$ is bounded by this
product times $\sum_b v_{\nu,b}$. Each new term is pulled back by the
maps in the remaining batches. With $C$ bounding the diagonal products,
one may take
\[
 u_\nu\le C\sum_b u_{\nu,b},\qquad
 w_\nu\le C\left(\sum_b w_{\nu,b}
                  +\sum_{b<c}u_{\nu,b}v_{\nu,c}\right).
\]
The last sum accounts for the contribution of the ordinary bound
$u_{\nu,b}$ for terms introduced in batch $b$ to the strong estimate
in each later batch $c>b$. All bounds include the fixed action and
central radius factors.

\emph{New terms.}
The additive terms in \eqref{eq:uniform-ledger-recurrence} come from
the projection and the dispersion increments. Only the projection
$\mathcal P_M$ after $F^1$ can be nontrivial.
For its multiplier $a_\nu$ in \eqref{eq:iter-mass-projection},
Lemma~\ref{lem:restart-common-feed} gives
\[
 \|a_\nu\|^\kappa+R_\alpha\|(a_\nu)_\alpha\|^\kappa
     \le C_\nu O_\nu r_\nu q_\nu/R.
\]
At insertion $a_\nu$ is independent of the remaining normals.
As in Subsection~\ref{subsec:restart-first-central}, the mixed
Hessians of $\mathcal Q a_\nu$ and $(\mathcal Q a_\nu)_\alpha$
then have symbols $-a_\nu$ and $-(a_\nu)_\alpha$, respectively,
with zero remainders. By \eqref{eq:gen-quotient-field},
$\|X_{\mathcal Q}^w(w)\|_{h^{p-1}}=\|w\|_{h^p}$. Thus on the
larger $h^p$ ball the unscaled fields satisfy
\[
 \begin{aligned}
 \|X_{\mathcal Q a_\nu}^w\|_{h^{p-1}}
    &\le R\|a_\nu\|^\kappa\le C_\nu O_\nu r_\nu q_\nu,\\
 \|X_{(\mathcal Q a_\nu)_\alpha}^w\|_{h^{p-1}}
    &\le R\|(a_\nu)_\alpha\|^\kappa
    \le C_\nu O_\nu r_\nu q_\nu/R_\alpha .
 \end{aligned}
\]
The radius $R_\alpha$ is fixed throughout this iteration.

For the dispersion increments from $F^y,F^0,F^1$ and the central
shears, the formulas leading to \eqref{eq:frame-full-history} bound
both norms by $C_{\rm stage}C_\nu^{h_*}(q_\nu+Q_\nu)$, enlarging $h_*$
if necessary.
For $F^1$, momentum conservation and the source cutoff give
$|n|=|J\cdot k|\le |J|_\infty K_\nu$. The homological inverse
preserves this normal support by Lemma~\ref{lem:prepared-two-scale},
so the dispersion factors cost only a fixed power of $1+K_\nu$.
Lemma~\ref{lem:restart-dispersion-history} bounds the dispersion
increment for $F^2$ by $C_\nu q_\nu$ in the ordinary norm and
$C_\nu(S_{\nu,*}+q_\nu)$ in the strong norm.

\emph{Summation over the steps.}
Take $D_\nu=C_\nu$ from \eqref{eq:closure-envelope} in
Lemma~\ref{lem:cs-majorants}. Equations \eqref{eq:cs-O-bound}--\eqref{eq:cs-S-sum}
bound $O_\nu,M_\nu$ and, since $D_\nu\ge1$, $S_\nu$ uniformly.
For $1\le\nu\le N_*$, \eqref{eq:cs-majorant-S} therefore gives
$S_\nu\le C_{\rm stage}D_{\nu-1}\epsilon_{\nu-1}$.
Since $D_\nu$ grows at most exponentially and
$\epsilon_\nu=\epsilon_0^{(9/8)^\nu}$, the sum
$\sum_{\nu=0}^{N_*}D_\nu^{h_*}S_\nu$ is uniformly bounded for each
fixed $h_*\ge0$, including the initial contribution $D_0^{h_*}S_0$.
By Theorem~\ref{thm:restart-nonlinear}, $r_\nu\le r_0\le A$.
Using $r_\nu^2/A\le r_\nu=\mu_0\epsilon_\nu$ and
$q_\nu\le C_\nu\epsilon_\nu$ in \eqref{eq:restart-intermediate-source} gives
\[
 S_{\nu,*}\le C_\nu S_\nu+
       C_{\rm stage}C_\nu^2\epsilon_\nu^2 .
\]
Thus $\sum_{\nu<N_*}C_\nu^{h_*}S_{\nu,*}$ is uniformly bounded for
every fixed $h_*\ge0$. Together with \eqref{eq:closure-q}, the
estimates above give uniform bounds for the sums over $\nu$ of
$p_{\nu,b},v_{\nu,b},u_{\nu,b},w_{\nu,b}$ for each batch $b$.
In particular, the diagonal products are uniformly bounded.
The cross terms are at most $(\sum_b u_{\nu,b})(\sum_c v_{\nu,c})$.
Taking the supremum of the first factor and summing the second
bounds their sum over $\nu$. Thus each of the four coefficients
in \eqref{eq:uniform-ledger-recurrence} has a uniformly bounded sum.

Put $P=\sum_\nu p_\nu$. Iterating the first inequality of
\eqref{eq:uniform-ledger-recurrence} and using the resulting bound
$U_*$ in the second gives
\begin{align*}
 \sup_\nu U_\nu
   &\le e^P\left(U_0+\sum_\nu u_\nu\right)=:U_*,\\
 \sup_\nu V_\nu
   &\le e^P\left(V_0+
             U_*\sum_\nu v_\nu+\sum_\nu w_\nu\right).
\end{align*}

\emph{Transported multipliers.}
For a multiplier $b$ use the normalized $C^1$ norm $\mathcal N_1(b)$
and $L(b)=\sup_i |i|\|\partial_{W_i}b\|^\kappa$ of
Lemma~\ref{lem:ph-transported-quotient}, where $W=w/R$ and $i$
ranges over the signed normal sites. At step $\nu$ put
\[
 T_\nu^{\rm mass}=\sum_k
 \bigl(\mathcal N_1(b_{k,\nu})+L(b_{k,\nu})\bigr).
\]
The initial multiplier bounds give $T_0^{\rm mass}<\infty$.
By the same lemma each pullback increases the bound by at most
a factor $1+C_\delta Q_{\rm eff}$. For two retained labels, apply
the displacement estimate of Lemma~\ref{lem:restart-tame-jets} to
$|i|\partial_{W_i}b$ on the same smaller product, uniformly in $i$.
At insertion $L(a_\nu)=0$. By \eqref{eq:central-common-feed-proved}
and Cauchy's formula on the allocated margins, the sum of the
ordinary bounds for the inserted multipliers and their first
derivatives is uniformly bounded. Hence
\[
 T_{\nu+1}^{\rm mass}\le(1+\pi_\nu)T_\nu^{\rm mass}+I_\nu ,
\]
where $I_\nu$ bounds the new multipliers after pullback by all maps
following their insertion in step $\nu$. The margin factors are
covered by \eqref{eq:closure-envelope}, so \eqref{eq:closure-q} and
\eqref{eq:cs-series-bounds} bound $\sum_{\nu<N_*}(\pi_\nu+I_\nu)$
uniformly. This gives the claimed bound for $T_\nu^{\rm mass}$.

On a smaller normal ball with relative margin $h$, Cauchy's
estimate in $W_j$ bounds $\|\partial_{w_i}\partial_{w_j}b\|^\kappa$
by $CL(b)/(h R^2|i|)$. Interchanging $i,j$ yields
\[
 \|\partial_{w_i}\partial_{w_j}b\|^\kappa
 \le \frac{C L(b)}{h R^2\max(|i|,|j|)} .
\]
This entrywise bound on $\mathcal A_0$ sums uniformly over the
multipliers. The strong estimate in \eqref{eq:uniform-ledger-recurrence}
controls the $\mathcal I_{\rho_{\rm sp}}$ norms of the signed Hessian
remainders of the products $\mathcal Q b$ on the inner strip.
On a still smaller product we may take the prescribed finite-variable
derivatives and the unscaled derivatives in $\alpha$.

\emph{Spatial means of the principal symbols.}
By the proof of Theorem~\ref{thm:gen-dispersion-history}, the
principal symbol of each dispersion integrand from the preparation
has zero spatial mean. In the quadratic batch we retain the full
coefficients of $w_{-n}w_n$ in $N_2$. Hence the symbol of the
bracket in \eqref{eq:restart-dispersion-split} has zero spatial
mean by Lemma~\ref{lem:restart-dispersion-history}. The other inner
dispersion integrands are at most affine in the normals at insertion,
so their normal Hessians vanish there.
Proposition~\ref{prop:global-scalar-pullback} preserves the zero
mean under subsequent pullbacks. Propositions~\ref{prop:history-bo-quartic}
and~\ref{prop:history-local-diagonal} give the stated means for the
BO quartic and the local term.

The normalized remainder entries for the coordinate maps and
individual components are holomorphic and locally uniformly bounded
in the indices. Applying the Cauchy argument in the proof of
Lemma~\ref{lem:uniform-companions} to the column and ideal norms
gives locally convergent Taylor series in the respective Banach
spaces, as in Proposition~\ref{prop:global-scalar-pullback}.
\end{proof}

\paragraph{Uniform bound for the higher-order remainder.}
Under the hypotheses of Lemma~\ref{lem:uniform-companions} and
Proposition~\ref{prop:uniform-labelled-history}, write $R_N=H_N-N_N$
and $E_N=\mathcal J R_N$ as in Lemma~\ref{lem:cs-fixed-defect}.
Since $h_2^{\rm ref}$ and $N_N$ have weighted degree at most two,
$(I-\mathcal J)R_N=(I-\mathcal J)Q_N^{\rm bd}$. Thus on the common
product with $w\in\mathcal A_0\cap h^{1/2}$,
\[
 H_N=N_N+E_N+(I-\mathcal J)Q_N^{\rm bd} .
\]
The bounds for $Q_N^{\rm bd}$ on the common domains are uniform in $N$.
On smaller products, weighted Taylor projection
preserves the scalar bounds and the bounds on the normal field
from $h^p$ to $h^{p-1}$. At each angle,
$\partial_\alpha(\mathcal J Q_N^{\rm bd})=(Q_N^{\rm bd})_\alpha|_0$ and
$D_w^2(\mathcal J Q_N^{\rm bd})=(D_w^2 Q_N^{\rm bd})|_0$.
Subtracting these section values preserves the uniform bounds for
the central derivative, the symbol and the normalized Hessian
remainder, including its signed ideal norm on the weighted Wiener
domain. Thus $(I-\mathcal J)Q_N^{\rm bd}$ is uniformly bounded
on the fixed products.

If the hypotheses of Lemma~\ref{lem:cs-fixed-defect} also hold at
the stopping index $N$, then \eqref{eq:cs-fixed-defect-bound} gives
$\|E_N\|_{\rm fix}\le C_{\rm stage}(\epsilon_N+S_N)$.
For fixed initial bounds, numerical data and margins, this quantity
tends to zero as $N\to\infty$.

\subsection{Slopes of the mean reduced frequencies at zero action}

We apply Theorem~\ref{thm:prepared-feedback} to $H_N-E_N$ with
the same lower bound $t_*$ on the site index and the same constants
for every eligible $N$. The leading coefficient $\mu_N$ depends on
the finite physical approximation $K_N$.

\emph{The old stage and the stopping index.}
Fix a completed stage constructed by the iteration, with tangential
sites $j=(j_1,\ldots,j_d)$, $S=\{j_1,\ldots,j_d\}$ and label set $E$.
Here $j$ is the vector denoted by $J$ in \eqref{eq:uniform-labelled-identity},
and $p\in E$ denotes an original action label.
Write $K_N$ for the physical approximation on the old zero section
after $N$ inner steps and $\eta=\omega_N(p)$ for the old reduced
tangential frequency.
Choose $N_{\rm in}$ so that the bounds on the domains, norms and
reduced frequencies in items~3--5 of Definition~\ref{def:cs-stage},
including the bounds on the diagonal primitives, hold uniformly on
$E$ for all $N\ge N_{\rm in}$. We call these stopping indices eligible.

\emph{The two preparation tests.}
Fix the divisor exponent $\tau_0$, the thresholds
$0<\gamma_{\rm old},\bar\gamma\le1$ and $A_0\ge0$.
For each eligible $N$ and each $t\in\mathbb N\setminus S$, use $\eta$
and the normal means $n^2+\bar g_{N,n}(\eta)$, including $n=t$.
Both tests impose \eqref{eq:csinv-momentum} and allow at most two
normal factors. Cancel opposite signs at the same site and let $q$
count the remaining factors with multiplicity. Count each resulting
scalar divisor once per test and omit $(k,\ell,q)=(0,0,0)$.

\emph{Inherited test, $\ell=0$.} Use the full old normal complement
$\mathbb N\setminus S$, including $t$, with threshold
$\gamma_{\rm old}$ as in Corollary~\ref{cor:csinv-inherited-cut}.
This includes the scalar divisors with $k\ne0$ and $j\cdot k=0$.

\emph{Test with nonzero selected charge, $0<|\ell|\le6$.}
Use \eqref{eq:prep-divisors} with normal indices in
$\mathbb N\setminus(S\cup\{t\})$ and threshold
$\gamma_t=\bar\gamma\langle t\rangle^{-A_0}$.

Let $E_{t,N}\subset E$ consist of the labels satisfying
$|D|\ge\gamma(1+|k|_1)^{-\tau_0}$ in both tests, with the
corresponding threshold $\gamma$ as in \eqref{eq:prep-bands}.
For a scalar or vector $G$ on $E_{t,N}$ we use the old parameter norm
\[
 \|G\|_*=
 \sup_{p\in E_{t,N}}|G(p)|_\infty+
 \kappa_{\rm old}
 \sup_{\substack{p,p'\in E_{t,N}\\p\ne p'}}
 \frac{|G(p)-G(p')|_\infty}{|\omega_N(p)-\omega_N(p')|_\infty}.
\]
The old weight $\kappa_{\rm old}>0$ is fixed. By item~5 of
Definition~\ref{def:cs-stage} the bi-Lipschitz constants
$\ell_E,L_E$ give equivalent estimates in the original labels
uniformly in eligible $N$. The Lipschitz seminorm is zero on a
singleton. Estimates on $E_{t,N}$ are vacuous if it is empty.

\emph{Reduced frequencies and slopes.}
For the Cartesian preparation of $H_N-E_N$ on $E_{t,N}$ in
Theorem~\ref{thm:prep-finite}, write $(u,v)$ for the selected pair,
$r=uv$ and $w$ for the remaining normal variables. On the real slice $r$ is the squared
amplitude and $r/t$ is the canonical action. Average over the selected
phase and subtract the common transport as in
Lemma~\ref{lem:ph-physical-reduced}. Denote the reduced frequencies
of the old tangential modes, the selected mode and the remaining
normal modes by $\Gamma_{{\rm old},N}$, $\nu^{\rm red}_{t,N}$ and
$\Omega^{\rm red}_{m,N}$, respectively.

Fix $p\in E_{t,N}$. On $y=w=0$ the momentum graph is $\alpha=r$,
so to differentiate along the graph we apply
$\partial_r+\partial_\alpha$ before restriction. With
$\langle\cdot\rangle_\theta$ denoting the old-angle mean, put
\[
 d_{t,N}(p)=
 \left.\frac{d}{dr}\langle\nu_{t,N}^{\rm red}\rangle_\theta\right|_{r=0},
 \qquad
 \bar g^{\rm red}_{m,N}(r)
    =\langle\Omega^{\rm red}_{m,N}-m^2\rangle_\theta
 \quad(m\notin S\cup\{t\}).
\]
The derivative formulas for the selected mode, the old tangential
modes and the remaining normal modes are \eqref{eq:ph-self},
\eqref{eq:ph-old-row} and \eqref{eq:ph-future}, respectively.

\Needspace{4\baselineskip}
\begin{theorem}[Frequency slopes uniform in the stopping index]
\label{thm:uniform-actual-feedback}
For the completed stage and the two tests above, assume the decomposition
and uniform estimates of Proposition~\ref{prop:uniform-labelled-history}
and the bounds $B,L<1/32$ in \eqref{eq:feedback-strict-margins} on the
angular means of the normal frequency corrections. As in
Theorem~\ref{thm:prepared-feedback}, assume that each multiplier of
$\mathcal Q$ is independent of the remaining normals at insertion.
There exist $t_*,C,c,B_*>0$, depending only on the old stage, the
fixed bounds and the parameters of the two tests, such that for all
eligible $N$ and all $t\notin S$ with $t\ge t_*$,
\begin{equation}\label{eq:uniform-actual-feedback}
\begin{gathered}
 d_{t,N}=\mu_N t+\mathcal E_{t,N},\qquad
 \|\mathcal E_{t,N}\|_*
       \le C\bigl(1+t^{B_*}e^{-ct^{1/3}}\bigr),\\
 \mu_N(p)=-\frac{\varepsilon}{2}
          \langle f^{(4)}(K_N(p,\theta)(x))\rangle_{x,\theta},\\
 \sup_{m\notin S\cup\{t\}}
       \|(\bar g^{\rm red}_{m,N})'(0)\|_*
   +\left\|\left.\tfrac{d}{dr}\langle\Gamma_{{\rm old},N}\rangle_\theta
             \right|_{r=0}\right\|_*
   \le C\bigl(1+t^{B_*}e^{-ct^{1/3}}\bigr).
\end{gathered}
\end{equation}
The coefficient $\mu_N$ is defined on all of $E$ and is independent
of $t$. The bounds on the slope remainder $\mathcal E_{t,N}$ and on
the other slopes hold on the respective sets $E_{t,N}$.
\end{theorem}

\begin{proof}
\emph{Uniform estimates in the old parameters.}
Lemma~\ref{lem:uniform-companions} gives common Cartesian domains for
the jets, their first $\alpha$-derivatives at fixed phase variables
and their weighted difference quotients in the metric $d_a$ of \eqref{eq:restart-parameter-norm}.
For $p,p'\in E_{t,N}$ the comparison after Lemma~\ref{lem:cs-fixed-defect}
and item~5 of Definition~\ref{def:cs-stage} give
\[
 d_a(p,p')\le C_{\rm stage}|p-p'|_\infty
 \le C_{\rm stage}\ell_E^{-1}|\omega_N(p)-\omega_N(p')|_\infty.
\]
The old amplitude $a$ and the weights are fixed, so the cost of passing to
$\|\cdot\|_*$ is uniform in $N$.

Proposition~\ref{prop:uniform-labelled-history} bounds the sums of
component and multiplier norms in \eqref{eq:uniform-labelled-identity}
and identifies the spatial means of the principal symbols.
By Lemma~\ref{lem:cs-fixed-defect}, $E_N$ has weight at most two and
no term $w_{-n}w_n$. Subtracting it preserves the cubic and quartic terms.
For a fixed preparation map,
transported multiples of $\alpha-M$ contribute zero to the reduced
frequencies and their derivatives along the graph by the calculation
after Lemma~\ref{lem:ph-transported-quotient}. The homological equation
still uses the full cubic, including these multiples, as in
Theorem~\ref{thm:prepared-feedback}.

\emph{Values at zero action.}
The preliminary rotation fixes the old zero section and replaces
the selected frequency by its angular mean. Lemma~\ref{lem:actual-central-extraction}
gives $F_2=0$, and the flows in \eqref{eq:prep-exact-normalform}
preserve \eqref{eq:prep-baseline}. At $y=w=0$, $r=\alpha=0$,
the coefficient of $w_mw_{-m}$ is $p_m=m+O(m^{-1})$ for $m\notin S\cup\{t\}$.
Thus the principal symbol of the bounded part has spatial mean
$\lim_{m\to\infty}(p_m-m)=0$. Lemma~\ref{lem:ph-physical-reduced}
gives the values used in Subsection~\ref{subsec:cs-chart-closure},
\[
 \langle\Gamma_{{\rm old},N}\rangle_\theta=\eta,\qquad
 \langle\nu^{\rm red}_{t,N}\rangle_\theta=t^2+\bar g_{N,t}(\eta),\qquad
 \bar g^{\rm red}_{m,N}(0)=\bar g_{N,m}(\eta).
\]

\emph{The local contribution to the slope.}
By the \hyperlink{bo-finite-images}{domain inclusions} in
Subsection~\ref{subsec:finite-invariance},
$\chi_N(\mathcal D)\subset B_0(r_{\rm im})$ for every eligible $N$.
The common coordinate bounds and Propositions~\ref{prop:history-frame-composition}
and~\ref{prop:history-local-diagonal} therefore bound $d_n^f,d_n^{f''}$
uniformly in $\|\cdot\|_*$. Since $\|e_{\pm t}\|_{\mathcal A_0}=1$,
Cauchy's estimates on a common smaller product also bound
$\partial_u\partial_v d_n^f$ and $\partial_\alpha d_n^f$
uniformly in $n,t,N$, including $n=t$.

Before rotation, the term $u^2v^2=r^2$ gives the factor $2/(2!2!)=1/2$
in $h_{rr}$. Since $(a_r)_{\rm loc}=\varepsilon\partial_u\partial_v
\langle f''(\Xi_N)\rangle_x$, applying Proposition~\ref{prop:history-local-diagonal}
to $f$ and $f''$ at the center as in Theorem~\ref{thm:prepared-feedback} gives
\[
 t(h_{rr}-a_r)_{\rm loc}
 =-\frac{\varepsilon t}{2}\langle f^{(4)}(\Xi_N)\rangle_x
   +\frac{\varepsilon}{2}\bigl(\partial_u\partial_v d_t^f-d_t^{f''}\bigr).
\]
By \eqref{eq:cs-physical-map}, $K_N$ is a spatial translate of $\Xi_N$
on the real zero section. The old-angle mean above is therefore
$\mu_Nt+O(1)$ in $\|\cdot\|_*$. For the $\alpha$-derivative in
\eqref{eq:ph-self}, Lemma~\ref{lem:ph-central-coboundary} gives
$t\|\langle h_{r\alpha}-a_\alpha\rangle_\theta\|_*=O(1)$ after preparation.

\emph{Uniformity of the inverse estimates.}
For fixed $t$ and angular loss, the two thresholds and the
bounds on the diagonal primitives give inverse estimates uniform
in $N$, including weighted differences. For $0<|\ell|\le6$
the threshold factor is $\gamma_t^{-1}+\kappa_{\rm old}\gamma_t^{-2}
=O(\langle t\rangle^{2A_0})$. Uniform convergence of $\omega_N$
on the compact set $E$ (Definition~\ref{def:cs-stage}, item~5)
bounds $W$ in the proof of \eqref{eq:feedback-inverse}. Thus the decay
in \eqref{eq:feedback-charge} and the large-gap estimate
\eqref{eq:feedback-inverse} are uniform in $N$.
Theorem~\ref{thm:prepared-feedback} gives \eqref{eq:uniform-actual-feedback}
on each $E_{t,N}$ with common constants for all eligible $N$ and
$t\ge t_*$ outside $S$. The norm and domains of the full preparation
map may depend on $t$.
\end{proof}

\begin{remark}[Site selection and the limiting coefficient]
\label{rem:uniform-mu}
\emph{Choice of the site.}
Suppose the values $K(p,\theta)(x)$ of the completed profiles, for all
$p\in E$, $\theta\in\mathbb T^d$ and $x\in\mathbb T$, lie in the
interior of an interval on which $|f^{(4)}(u)-6a_4|\le3|a_4|$.
By item~2 of Definition~\ref{def:cs-stage}, the uniform error
$\eta_N^K=\|K_N-K\|_{C^0(E\times\mathbb T^d;H^s)}$ tends to zero.
By Sobolev embedding the convergence is uniform also in the spatial
variable. The real range of $K$ is compact, so the profiles $K_N$ take
values in the interval for all $N\ge N_0$, with $N_0$ independent
of the next site. With $\lambda=\varepsilon a_4\ne0$ as in
\eqref{eq:main-bo}, set $\sigma=-\operatorname{sgn}\lambda$.
The range condition and the formula for $\mu_N$ give
\[
 \mu_{\min}:=\tfrac32|\lambda|
 \le\sigma\mu_N(p)\le\tfrac92|\lambda|
 \qquad(p\in E,\ N\ge N_0).
\]
Let $C_{\rm slope}$ be a common bound for the absolute values of
the slope remainder and the old tangential and remaining normal
slopes in \eqref{eq:uniform-actual-feedback}, uniform over eligible
$N$ and $t\ge t_*$ outside $S$. Choose such a $t$ with
$C_{\rm slope}\le\mu_{\min}t/4$. For every eligible $N\ge N_0$
and every $p\in E_{t,N}$,
\[
 \sigma d_{t,N}(p)\ge\mu_{\min}t-C_{\rm slope}
                     \ge3\mu_{\min}t/4 .
\]
This leaves a margin of $\mu_{\min}t/4$ for the change in action
and the restoration of the defect while retaining the lower bound
$\mu_{\min}t/2$ in Subsection~\ref{subsec:cs-chart-closure}.

\emph{Replacing the coefficient by its limit.}
Write $\mu[K]$ for the coefficient in \eqref{eq:uniform-actual-feedback}
with $K_N$ replaced by the completed embedding $K$. In the original
labels on $E$, Sobolev embedding and the mean-value theorem give
\[
 \|\mu_N-\mu[K]\|_{C^0(E)}
 \le \tfrac12|\varepsilon|\,\|f^{(5)}\|_{L^\infty(I_0)}C_s\eta_N^K,
\]
where $I_0\subset I_f$ is a compact interval containing the real
ranges of $K$ and of $K_N$ for all sufficiently large $N$.
Thus at fixed $t$ the supremum error in replacing $\mu_Nt$ by
$\mu[K]t$ tends to zero. For varying sites,
$d_{t,N}-\mu[K]t=\mathcal E_{t,N}+t(\mu_N-\mu[K])$ on $E_{t,N}$.
A uniform $O(1)$ remainder in the norm of
\eqref{eq:uniform-actual-feedback} with leading term $\mu[K]t$
requires $t\|(\mu_N-\mu[K])|_{E_{t,N}}\|_*=O(1)$ on the respective
nonempty sets. The $C^0(E)$ estimate alone gives neither this rate
nor a bound on the Lipschitz seminorm.
\end{remark}


\section{Successive enlargement of finite-dimensional invariant tori}
\label{sec:cs-stage}

To add a mode to a stage with $d$ tangential sites, we estimate
the measure lost at preparation, entry and iteration
(Subsection~\ref{subsec:cs-exclusion-budgets}). At entry and during
iteration we estimate losses at fixed squared amplitude $\rho$.
For the enlarged frequency map we must also compare retained labels
with different values of $\rho$ (Subsection~\ref{subsec:cs-chart-closure}).

Under the range condition of Remark~\ref{rem:uniform-mu},
Theorem~\ref{thm:cs-enlargement} controls the changes in the embedding
and the first $d$ physical frequencies. Table~\ref{tab:enlargement-order}
gives the order of choices. Lemma~\ref{lem:canonical-seed} uses the same
analytic estimates and a separate divisor argument for the first circle.
Theorem~\ref{thm:actual-realization} shows that we can repeat the enlargement.

\subsection{Data at a completed stage}

\begin{definition}[Admissible completed stage]
\label{def:cs-stage}
Fix $s>5/2$, a small open neighborhood $U$ of zero in $H^s_0$
contained in the domain of analytic composition with $f$, and
positive integer sites $j_1<\cdots<j_d$.
Put $S=\{j_1,\ldots,j_d\}$ and $j=(j_1,\ldots,j_d)$.
An admissible completed stage consists of the following data, with
the same sites $j$ and label set $E$ of item~1 throughout.
For every integer $N\ge0$ we require the finite approximation in
item~2 and the bi-Lipschitz chart in item~5 on $E$.
For some $N_{\rm in}\ge0$ the bounds in items~3--5 hold uniformly for
$N\ge N_{\rm in}$. We call these indices \emph{eligible}.
The constants may depend on the stage, including its sites, amplitudes
and domain widths.

\begin{enumerate}
\item \emph{Physical torus.}
The set $E\subset[1,2]^d$ of original action labels $p=(p_1,\ldots,p_d)$
is compact and has positive Lebesgue measure.
In the chart that introduces site $j_i$, the reference squared
amplitude is $\rho_i=(a^{(i)})^2p_i$.
We fix the scale $a^{(i)}>0$ when introducing $j_i$ and retain it
at all later stages.
The map $K:E\times\mathbb T^d\to U$ is jointly continuous in $H^s_0$,
and the physical frequency $\nu:E\to\mathbb R^d$ is continuous.
For each $p\in E$, $K(p,\cdot)$ is injective and is $C^1$ with
values in $H^{s-2}_0$. It satisfies $X_H(K)=D_\theta K\,\nu$ in that space.

\item \emph{Finite approximations and charts.}
Here $N$ counts inner steps at the current stage, with $N=0$ immediately
after the projection $\mathcal P_M$ and both entry shears.
The full chart $\chi_N$ into the original scaled Birkhoff variables
is a finite composition of frozen maps, including the incoming chart
and the polar substitutions. We specify the generators of the constituent flows,
the pulled-back Hamiltonian $H_N$, the reduced frequencies $\omega_N$
and the translation speed $c_N$. The physical approximations are
\[
 K_N(p,\theta)=\widehat\chi_N(p;\theta,0,0),
 \qquad \nu_N=\omega_N+c_Nj,
\]
where $\widehat\chi_N$ is the physical chart reconstructed on the
momentum graph by \eqref{eq:cs-physical-map}. On the zero section,
$K_N$ is the frozen profile $\Xi_N=\Psi\circ\chi_N$ translated by the
accumulated phase. The residual in the physical invariance equation
\eqref{eq:cs-physical-defect} may be nonzero at a finite step.

\emph{Hamiltonian components.}
The frozen maps pull back the perturbed Hamiltonian of \eqref{eq:main-bo}
in the initial chart. The frozen flows preserve the centered momentum
$M=j\cdot y+\sum_{n\in\mathbb N\setminus S}w_nw_{-n}$.
Each application of the projection $\mathcal P_M$ in
\eqref{eq:iter-mass-projection} adds a multiple of $\mathcal Q=\alpha-M$.
We require \eqref{eq:uniform-labelled-identity} for
$w\in\mathcal A_0\cap h^{1/2}$ and denote the bounded holomorphic
extension of $H_N-h_2^{\rm ref}$ to the full Wiener product by $Q_N^{\rm bd}$.
We keep $B_4\circ\chi_N$, the local density term, each dispersion
integral and each transported multiple of $\mathcal Q$ separate,
including the additive constants. We require the bounds $B_{i,N}$ of
Proposition~\ref{prop:uniform-labelled-history} for these components
and their unscaled central derivatives, with $\sup_{N\ge0}\sum_i B_{i,N}<\infty$.

\emph{Normal form and defect.}
With $|_0$ denoting evaluation at $y=w=\alpha=0$, we retain the
mean energy and the terms in \eqref{eq:iter-frozen-N},
\[
 N_N=\langle H_N|_0\rangle_\theta+\omega_N\cdot y+c_N\alpha+
 \sum_{n\in\mathbb N\setminus S}
 \frac{\Omega_{N,n}(\theta,p)}{n}w_{-n}w_n .
\]
Here $\omega_N=\langle H_{N,y}|_0\rangle_\theta$ and
$c_N=\langle H_{N,\alpha}|_0\rangle_\theta$. The normal diagonal
retains its full angle dependence. Put $R_N=H_N-N_N$.
The Taylor defect $E_N=\mathcal J R_N$ of Lemma~\ref{lem:cs-fixed-defect}
includes the oscillatory central term $\alpha u_N(\theta)$.
The difference $R_N-E_N$ has weight at least three.
The projected bounded part $Q_N^{\rm bd}$ satisfies
$m_{Q_N^{\rm bd}}(\theta,y,0,\alpha)=0$ for every admissible $(\theta,y,\alpha)$,
as in \eqref{eq:central-full-section-invariant}.

\emph{Phases.}
As in Subsection~\ref{subsec:cs-physical-comparison}, the total phase
is $\Sigma_N=\Sigma_{\rm in}\circ\Phi_{0:N}+\sigma_N$, where
$\sigma_N$ is the phase of the inner composition $\Phi_{0:N}$ and
$\Sigma_{\rm in}$ is the phase after the entry shears.
Both $\sigma_N$ and $\Sigma_N$ are real on real data. They converge
uniformly on the common real tube on the momentum graph of
Subsection~\ref{subsec:cs-graph-domain} and on the smaller weighted
Wiener product of item~3.

On the latter product we restrict to the graph only where $|M|<R_{\alpha,-}$.
As in Lemma~\ref{lem:cs-higher-sobolev}, we evaluate the forward phases
$\Sigma_m^+$ on this restricted graph and the inverse phases $\Sigma_m^-$
on its images under the corresponding frozen maps.
In each direction the angular and spatial margins strictly exceed the
respective suprema of $|j\,\Im\Sigma_m^\pm|_\infty$ and $|\Im\Sigma_m^\pm|$
over the partial phases.

\emph{Approximation errors.}
We require sequences $\delta_N\to0$ and $\eta_N\to0$ such that
\[
 \|E_N\|_{\rm fix}\le\delta_N,\qquad
 \|K_N-K\|_{C^0(E\times\mathbb T^d;H^s)}
 +\|\nu_N-\nu\|_{C^0(E)}\le\eta_N.
\]
The first bound controls the Taylor defect for the next preparation.
The second controls the errors from the old approximation in
\eqref{eq:cs-embedding-comparison} and \eqref{eq:cs-frequency-comparison}.
For the stages constructed here one may take
$\delta_N=C_{\rm stage}(\epsilon_N+S_N)$ by Lemma~\ref{lem:cs-fixed-defect}.

\item \emph{Common domains.}
On the common complex products $\alpha$ is independent.
The products have an angular strip for $\theta$ and fixed positive radii
for $y,\alpha,w$. The global Wiener product has a small $\mathcal A_0$
ball for $w$. The weighted Wiener product with $w$ in $\mathcal W_b$
has the widths and angular reserve of \eqref{eq:fixed-spatial-ladder},
\[
 0<\rho_{\rm sp}<\beta<b<\rho_0<a_{\mathrm{sp}},\qquad
 s_\infty>a_{\mathrm{sp}}\sum_i|j_i|+s_*,\qquad s_*>0.
\]
Each product lies inside a larger one of the same type, with a margin
for Cauchy estimates. The ordinary maps act on the Sobolev product
with normal component in $h^s$. Their inverse differentials act on
fields evaluated at the image point, with normal component in $h^{s-1}$,
as in \eqref{eq:ordinary-match-pullback}.

On the smaller product of Lemma~\ref{lem:cs-higher-sobolev},
the forward frozen profiles map
normal inputs in the prescribed $\mathcal W_b$ ball into $\mathcal W_{b'}$
for some $0<b'<b$. The normalized derivatives of the profiles and
phases used in Proposition~\ref{prop:cs-physical-comparison} are
uniformly bounded on a slightly smaller product with $\alpha$ independent.
On the momentum graph within this product the reconstructed profiles
are uniformly bounded in $H^{s+1}$. Physical evaluation sets $\alpha=M$
on the working tubes and the reserved graph domains of
Subsection~\ref{subsec:cs-graph-domain}.

\item \emph{Uniform analytic bounds.}
On the global Wiener product, for $n,n'\in\mathbb N\setminus S$, the
mixed Hessian of $Q_N^{\rm bd}$ satisfies
\[
 (Q_N^{\rm bd})''[e_{-n},e_{n'}]
   =\widehat c_N^Q(n-n')+R^Q_{N,nn'},\qquad
 |R^Q_{N,nn'}|\le C(1/n+1/n'),
\]
with a holomorphic $\mathcal A_0$-valued symbol and a bounded
holomorphic normalized remainder family. On the inner angular strip
of the weighted Wiener domain, the mixed remainder
$(Q_N^{\rm bd})_{w^-w^+}-T_{c_N^Q}$ and both same-sign Hessian blocks are
uniformly bounded in the ideal norm $\|\cdot\|_{\mathcal I_{\rho_{\rm sp}}}$
of \eqref{eq:seed-ideal} after reflection of the first index. Thus the
weight is $e^{\rho_{\rm sp}(n+n')}$ for equal signs, as explained after
\eqref{eq:global-ideal}. See also \eqref{eq:seed-scalar}.
On this strip the normal covectors
$D_wQ_N^{\rm bd}$ belong to $\mathcal W_\beta$.

The columns of each cumulative frozen chart satisfy
\eqref{eq:frame-coordinate-class}, and its second normal derivatives
satisfy the estimate following that equation. The linear part of the
normal component of each ordinary inner flow satisfies the weighted Schur bounds in
\eqref{eq:frame-map-symbol} and the estimate preceding it.
The principal symbol of each dispersion integrand has zero spatial
mean by Proposition~\ref{prop:uniform-labelled-history}.

\emph{Weights and derivative orders.}
For $Q_N^{\rm bd}$ the scalar and normal vector field carry weights $R^{-2}$
and $R^{-1}$, respectively. For $Z_N=H_{N,\alpha}-c_N$ the corresponding
weights are $1$ and $R$. On the larger Sobolev domains both normal fields
map $h^s$ into $h^{s-1}$, as in
\eqref{eq:frame-broad-normal-field} and \eqref{eq:cs-first-central-scope}.
We bound the normalized finite-variable derivatives of $Q_N^{\rm bd}$ through
order $m+1$ and those of $Z_N$ through order $m$, as in
Subsection~\ref{subsec:restart-first-central}. Here $m$ is the derivative order
fixed at the start of Section~\ref{sec:nonlinear-frame}. The extra derivative
accounts for $-D_\theta\cdot(Q_N^{\rm bd})_y$ at the transformed point
in \eqref{eq:restart-full-central}, for $D=B,C$. For $Z_N$ we require
ordinary bounds on the principal symbol and on $D_wZ_N$ in
$\mathcal W_\beta$ on the inner strip, and strong bounds on the
Hessian remainders.
Adding $c_N$ recovers $H_{N,\alpha}$.
Further action and central derivatives carry their respective fixed
radii $A_i$ and $R_\alpha$. In particular, passing from
$A_i\partial_{y_i}Z_N$ to $\partial_{y_i}H_{N,\alpha}$ costs
$A_i^{-1}$, which is independent of $N$ at this stage but may grow as the
amplitude decreases.

\emph{Multipliers.}
At insertion each multiplier of $\mathcal Q$ is independent of the
remaining normal variables. Subsequent maps may introduce dependence
on these variables.
In signed normal directions $e_i,e_k$, we require the bounds
$O(1/|i|)$ and $O(1/\max(|i|,|k|))$ for its first and second
derivatives, respectively, as in Lemma~\ref{lem:ph-transported-quotient},
and the uniform bound on $\sum_b(\mathcal N_1(b)+L(b))$ of
Proposition~\ref{prop:uniform-labelled-history}.
When we select a site for Cartesian preparation, the multiplier may
depend on the selected pair $(u,v)$. Its average over the selected
phase depends on this pair through $r=uv$. We differentiate along
the momentum graph as in Theorem~\ref{thm:uniform-actual-feedback}.

All these estimates include the weighted Lipschitz bounds for every
pair of labels in $E$. On smaller common products, Cauchy's estimates
as in Lemma~\ref{lem:uniform-companions} give the derivatives in the
phase variables and in $\alpha$ needed for preparation through total
weight six.

\item \emph{Reduced frequencies.}
For each $N\ge0$, $\omega_N:E\to\mathbb R^d$ is a bi-Lipschitz
reduced-frequency chart in the vector $\ell^\infty$ norm.
There are constants $\ell_E,L_E$ such that for all
$N\ge N_{\rm in}$ and all $p,p'\in E$,
\[
 \ell_E|p-p'|_\infty
 \le|\omega_N(p)-\omega_N(p')|_\infty
 \le L_E|p-p'|_\infty,
 \qquad 0<\ell_E\le L_E<\infty.
\]
The charts $\omega_N$ converge uniformly on $E$ to a reduced chart
$\omega_\infty$. The same two inequalities hold for $\omega_\infty$
by passing to the limit at each pair $p,p'$.

In the coordinates $\eta=\omega_N(p)\in\omega_N(E)$, write
$g_{N,n}(\theta,\eta)=\Omega_{N,n}(\theta,\omega_N^{-1}(\eta))-n^2$
for the reduced normal frequency correction at $n\in\mathbb N\setminus S$
and $\bar g_{N,n}=\langle g_{N,n}\rangle_\theta$ for its angular mean.
For eligible $N$ the means satisfy
\[
 \sup_n\|\bar g_{N,n}\|_\infty\le B<1/32,
 \qquad
 \sup_n\operatorname{Lip}_{\eta,\infty}\bar g_{N,n}\le L<1/32.
\]
On a common smaller strip, the weighted
angular Wiener norms of $g_{N,n}$ and its primitive $\beta_{N,n}$
are bounded uniformly in $N\ge N_{\rm in}$ and $n\in\mathbb N\setminus S$.
These norms include the Lipschitz seminorms in $\eta$ as in
Lemma~\ref{lem:csinv-signed-family}. Both functions have zero spatial
charge, $j\cdot\partial_\theta g_{N,n}
=j\cdot\partial_\theta\beta_{N,n}=0$. The primitive satisfies
\[
 \eta\cdot\partial_\theta\beta_{N,n}(\theta,\eta)
   =g_{N,n}(\theta,\eta)-\bar g_{N,n}(\eta),\qquad
 \langle\beta_{N,n}\rangle_\theta=0 .
\]
Estimate \eqref{eq:iter-primitive-coefficient-cost} bounds $g_{N,n}$ on a
smaller strip in terms of its mean and its primitive.
\end{enumerate}
\end{definition}

The proofs of Theorem~\ref{thm:cs-enlargement} and
Lemma~\ref{lem:canonical-seed} verify these requirements for an
enlargement and for the first circle, respectively. In particular,
at the scales of Corollary~\ref{cor:cs-majorant-scales},
Lemma~\ref{lem:iter-batch-primitives} gives summable increments of
the reduced frequencies, hence the uniform convergence in item~5.

\subsection{Uniform bounds for the excluded measure}
\label{subsec:cs-exclusion-budgets}

Let $\Phi:E\to\mathbb R^d$ be a bi-Lipschitz chart on a compact set
$E\subset\mathbb R^d$, with lower Lipschitz bound $\ell_\Phi>0$ in the
maximum norm. For $a>0$, put $I=[a^2,2a^2]$. Given a measurable
$D\subset\Phi(E)\times I$, let $\widetilde D$ be its inverse image
under $(p,p_{\rm new})\mapsto(\Phi(p),a^2p_{\rm new})$ and put
$D_\rho=\{\eta:(\eta,\rho)\in D\}$. Slicing in the reference squared
amplitude $\rho=a^2p_{\rm new}$ gives
\[
 |\widetilde D|
 =a^{-2}\int_I |\Phi^{-1}(D_\rho)|\,d\rho
 \le a^{-2}\ell_\Phi^{-d}|D|.
\]
Indeed, the image of any part of a cube of side $h$ under a
$K$-Lipschitz map in the maximum norm lies in a cube of side $Kh$.
Covering the domain by cubes gives the volume bound with factor
$K^d$. Apply it to $\Phi^{-1}$ on almost every slice. For $d=0$,
the old label has unit mass and only the factor $a^{-2}$ occurs.

For each fixed eligible $N$ we bound the fraction of original labels
excluded, with constants independent of $N$. This allows us to fix
the divisor thresholds before choosing $N$. The two preparation
tests use only the old chart and the angular means of the old normal
frequency corrections. The additional bounds in
\eqref{eq:cs-arithmetic-input} are needed only at entry and during
the inner iteration.

\begin{lemma}[Excluded measure at a fixed stopping index]
\label{lem:cs-uniform-exclusion}
Let $d\ge1$ and let $E$ and the old charts $\omega_N$ be as in
Definition~\ref{def:cs-stage}. Fix a bounded rectangle $\Pi$ with
positive side lengths containing $\omega_N(E)$ for every eligible $N$,
and put
\begin{equation}\label{eq:cs-exclusion-distortion}
 W_\Pi=2+\sup_{\eta\in\Pi}|\eta|_\infty,
 \qquad
 \mathfrak D_E=\frac{\ell_E^{-d}|\Pi|}{|E|}.
\end{equation}
Choose constants independent of the site $t$, amplitude $a$ and
stopping index $N$ such that
\begin{equation}\label{eq:cs-arithmetic-buffers}
 B<B_{\rm ar}<1/16,\qquad L<L_{\rm ar}<1/16,
 \qquad 0<d\delta_{\rm ar}<1/4.
\end{equation}

\emph{Preparation.}
Fix an eligible $N$ and $t\in\mathbb N\setminus S$. Define $E_{t,N}$
by the two tests preceding Theorem~\ref{thm:uniform-actual-feedback},
with $\tau_0>d$. The inherited test at threshold $\gamma_{\rm old}$
uses $\ell=0$ and the old normal complement $\mathbb N\setminus S$,
including $t$. On the retained labels test \eqref{eq:prep-divisors}
for $0<|\ell|\le6$ at threshold $\gamma_t$. This and all later tests
use $\mathbb N\setminus(S\cup\{t\})$ for the remaining normal sites.

\emph{Entry and inner tests.}
Use \eqref{eq:csinv-momentum} and \eqref{eq:csinv-D} at the current
angular means, with $\ell\in\mathbb Z$ unrestricted and at most two
normal factors. Keep the same conventions for
cancellation, omission of the null tuple and counting scalar divisors.
For a threshold $\gamma$ exclude
$|D_k^{\rm av}|<\gamma(1+|k|_1)^{-\tau}$, with $\tau>d+1$ and the
old Fourier index $k\in\mathbb Z^d$.

Let $a>0$ and $I=[a^2,2a^2]$. Before each entry or inner test,
assume that the current reduced means are real and jointly measurable
on the subset of $\omega_N(E)\times I$ left by all preceding tests. Write
\[
 \omega_{\rm old}=\eta+e,\qquad
 \omega_t^{\rm red}=t^2+b_t,\qquad \Omega_n=n^2+b_n.
\]
Here $e$ is the change in the old tangential means from $\eta$,
and $b_n$ is the current mean frequency correction at normal site $n$.
Use the maximum norm in $\eta$. On each fixed-$\rho$ slice of the set
remaining just before the test, assume
\begin{equation}\label{eq:cs-arithmetic-input}
 \begin{gathered}
 |b_t|,\ \sup_n|b_n|\le B_{\rm ar},\qquad
 \operatorname{Lip}_\eta b_t,
 \ \sup_n\operatorname{Lip}_\eta b_n\le L_{\rm ar},\\
 \operatorname{Lip}_\eta e\le\delta_{\rm ar},\qquad
 \sup|\eta+e|_\infty\le W_\Pi.
 \end{gathered}
\end{equation}
At entry, first test the scalar divisors for nonzero $(k,\ell)$
with $j\cdot k+t\ell=0$ at the reduced means before the shears.
By \eqref{eq:restart-entry-mean-correction} the shears change the
tangential mean by a vector parallel to $(j,t)$. This leaves these
scalar divisors unchanged but can affect divisors with normal factors.
Test the full signed family at the updated means after the shears.
Use the same threshold $\gamma_{\rm sc}=\gamma_{\rm ent}$ for both
tests in Lemma~\ref{lem:restart-primitive-entry}.

In addition to the two entry tests, perform at most $J_{\rm sub}=10$
full tests at each inner step $\nu$, each with threshold at most
$\gamma_\nu$. Under
\eqref{eq:iter-geometric-gamma} use $\gamma_\nu$ for the tests before
the nine homological equations and $\gamma_{\nu+1}=\gamma_\nu/2$
for the final update of the primitives.

\emph{Excluded measure.}
In $(\eta,\rho)$ coordinates take the union of the preparation exclusions
$(\omega_N(E)\setminus\omega_N(E_{t,N}))\times I$ with the sets
removed by the entry and inner tests. Let
$\mathcal B_N^{\rm lab}\subset E\times[1,2]$ be the inverse image
of this union under $(p,p_{\rm new})\mapsto(\omega_N(p),a^2p_{\rm new})$.
There are finite constants $C_0,C_p,C_1$ and a site threshold $t_0$
such that for $t\ge t_0$ and all divisor thresholds in $(0,1]$,
\begin{equation}\label{eq:cs-uniform-exclusion}
 \frac{|\mathcal B_N^{\rm lab}|}{|E|}
 \le\mathfrak D_E\left[
 C_0\gamma_{\rm old}+C_p\gamma_t
 +C_1\left(2\gamma_{\rm ent}
              +J_{\rm sub}\sum_{\nu\ge0}\gamma_\nu\right)\right].
\end{equation}
In $C_p$ the subscript $p=6$ is the bound on $|\ell|$ in preparation.
The constants and $t_0$ depend only on the fixed old data, $\Pi$,
the exponents and the constants in \eqref{eq:cs-arithmetic-buffers}.
The bound holds separately for each eligible $N$, uniformly in $a$
and $t\ge t_0$.

For any finite initial sequence of tests, it suffices to assume
\eqref{eq:cs-arithmetic-input} at the entry and inner tests in that
sequence. In \eqref{eq:cs-uniform-exclusion} include only the preparation
tests performed and replace the parenthesis by the sum of the entry
and inner thresholds used so far.
\end{lemma}

\begin{proof}
By Corollary~\ref{cor:csinv-inherited-cut}, the inherited test excludes
a set of measure at most $C_0|\Pi|\gamma_{\rm old}$ in the old
frequency coordinates. Continuity of the inherited divisors makes
the retained set $\mathcal K$ closed in $\omega_N(E)$ and hence compact.
For the second test, apply Corollary~\ref{cor:prep-zero-action}
on $\mathcal K$ with $p=6$, $E_*=W_\Pi$ and
$b_m=\bar g_{N,m}|_{\mathcal K}$ at every old normal site $m$,
including~$t$. Item~5 of
Definition~\ref{def:cs-stage} gives the required bounds $8B<1$ and
$8L<1/2$. The corollary covers the larger family $|\ell|\le6$,
so the additional exclusion for $0<|\ell|\le6$ has measure at most
$C\gamma_t$ uniformly in $\mathcal K$ and $t$. Set $C_p=C/|\Pi|$.

For the entry and inner tests, \eqref{eq:cs-arithmetic-buffers} gives
\[
 c_{\rm ar}:=\min\{3/4-d\delta_{\rm ar},
                  1-d\delta_{\rm ar}-4L_{\rm ar}\}>1/2.
\]
By Proposition~\ref{prop:csinv-arithmetic} with the fixed bound $W_\Pi$,
each such test excludes a set of measure at most $C_1\gamma|\Pi||I|$
for $t\ge t_0$, using only the slice bounds on the set entering the test.
The scalar entry test uses a subfamily of these divisors.

Extend each preparation exclusion across $I$. Its measure now contains
the same factor $|I|$ as the entry and inner estimates. Apply the
slice estimate with $\Phi=\omega_N$ to the union of the exclusions.
Since $a^{-2}|I|=1$, division by $|E|$ leaves the factor
$\ell_E^{-d}|\Pi|/|E|=\mathfrak D_E$. Thus each entry or inner test
at threshold $\gamma$ excludes a fraction at most
$\mathfrak D_E C_1\gamma$ of the original labels.
Summing through any given test proves the finite bound. Continuity
of measure from below then gives \eqref{eq:cs-uniform-exclusion}.
No sum over $N$ is taken.
\end{proof}

\subsection{Bi-Lipschitz bounds for the enlarged frequency map}
\label{subsec:cs-chart-closure}

Before the first nonresonance test involving $\rho$, the parameter
set is the product $D_{\rm prep}=\omega_N(E_{t,N})\times I$,
where $I=[a^2,2a^2]$. We can therefore estimate the inverse of the
base frequency map by varying $\eta$ and $\rho$ separately.
After exclusions the intermediate point may be missing, so we
propagate the inverse estimate by comparing retained pairs directly.

\emph{Reduced means before the entry shears.}
For the next site $t$, write $j^+=(j,t)$ and $\Theta=(\theta,\phi)$
for the enlarged site vector and angle vector. After preparing
$H_N-E_N$ in Cartesian coordinates, restore the transported defect
and pass to polar coordinates by \eqref{eq:prep-polar}. For the
resulting Hamiltonian $\widehat H$, write
$\widehat H_Y|_0=\omega_1+Y_1$ with $\langle Y_1\rangle_\Theta=0$,
where $|_0$ denotes evaluation at $Y=w=\alpha=0$. On this section
take the mixed normal Hessian of the bounded part $\widehat H-h_2$.
Let $a_*$ denote the spatial mean of its principal symbol.
Projecting by $\mathcal P_M$ in \eqref{eq:iter-mass-projection}
and then averaging over $\Theta$, we obtain the base frequency map
\[
 F(\eta,\rho)
   =\omega_1-j^+\langle a_*\rangle_\Theta
   =(\eta+e(\eta,\rho),\omega_t^{\rm red}(\eta,\rho)),
 \qquad \rho\in I.
\]
Here $\eta=\omega_N(p)$ with $p\in E_{t,N}$, and $F$ is defined on
$D_{\rm prep}$ as in Subsection~\ref{subsec:entry-primitives-cuts}.
The enclosing rectangle $\Pi$ is used only in the measure estimate.

Apply \eqref{eq:ph-reduced-vector} to the prepared Hamiltonian with
the transported defect restored. Let $h$ be its average over the selected
phase at $w=0$, with $y$, $r=uv$ and $\alpha_{\rm old}$ independent.
Take $h_y,h_r$ before setting $y=0$, $r=\alpha_{\rm old}=\rho$.
On this section the spatial mean of the averaged principal symbol is
$a_{\rm pr}=\langle a_*\rangle_\phi$, denoted by $a$ in
\eqref{eq:ph-reduced-vector}. Thus the components of $F$ are the
old-angle means of $h_y-ja_{\rm pr}$ and $t(h_r-a_{\rm pr})$.
For each remaining normal mode $n\notin S\cup\{t\}$, let $G_n=\bar g_n$
be its mean frequency correction after subtracting the same common
transport. These means precede the $B$ and $C$ entry shears.
Let $\widetilde F,\widetilde G_n$ be the corresponding means for
$H_N-E_N$ under the same Cartesian preparation map, with the defect
omitted.

\emph{The inverse estimate on the product.}
On $D_{\rm prep}$ let $\Delta_\eta$ denote differences at fixed $\rho$
and $\Delta_\rho$ differences at fixed $\eta$. Suppose that $0\le a_c<1$
and that at fixed $\rho$ we have
\[
 |\Delta_\eta e|_\infty\le a_c|\Delta\eta|_\infty,\qquad
 |\Delta_\eta\omega_t^{\rm red}|\le c_c|\Delta\eta|_\infty,\qquad
 |\Delta_\eta G_n|\le L_c|\Delta\eta|_\infty .
\]
At fixed $\eta$ assume
\[
 |\Delta_\rho e|_\infty\le b_c|\Delta\rho|,\qquad
 |\Delta_\rho G_n|\le E_c|\Delta\rho| .
\]
The bounds are uniform in the fixed coordinate and in $n$.
For a fixed sign $\sigma\in\{-1,1\}$ and $0<d_c\le D_c<\infty$,
assume that for all $\eta$ and all distinct $\rho,\rho'\in I$,
\[
 d_c\le\sigma\,\frac{\omega_t^{\rm red}(\eta,\rho')-\omega_t^{\rm red}(\eta,\rho)}
                           {\rho'-\rho}\le D_c .
\]

For two points $z=(\eta,\rho)$ and $z'=(\eta',\rho')$
in the product, put $x=|\Delta\eta|_\infty$, $y=|\Delta\rho|$.
Write $U=|\Delta F_{\rm old}|_\infty$ for the difference in the first
$d$ components and $V=|\Delta F_t|$ for that in the last component.
Splitting through $(\eta',\rho)$ gives $U\le(1+a_c)x+b_cy$ and
$V\le c_cx+D_cy$. Thus the forward Lipschitz constant is at most
$M_F:=\max\{1+a_c+b_c,c_c+D_c\}$. The reverse inequalities are
\[
 (1-a_c)x\le U+b_cy,\qquad d_cy\le V+c_cx.
\]
Eliminating $x$ gives $S_c y\le V+c_cU/(1-a_c)$, where
$S_c=d_c-b_cc_c/(1-a_c)$. If $S_c>0$, we obtain
\[
 y\le\frac{V+c_cU/(1-a_c)}{S_c},\qquad
 x\le\frac U{1-a_c}+\frac{b_c}{1-a_c}
                  \frac{V+c_cU/(1-a_c)}{S_c}.
\]
Thus $F$ is bi-Lipschitz onto its image in the product maximum norm.
Substituting the estimates for $x,y$ in $|\Delta G_n|\le L_c x+E_c y$
gives
\[
 |\Delta G_n|\le\frac{L_c}{1-a_c}U+Q_c\left(V+\frac{c_c}{1-a_c}U\right),
 \qquad Q_c=\frac{E_c+L_cb_c/(1-a_c)}{S_c}.
\]
Since $|\Delta F|_\infty=\max\{U,V\}$, the constant
$L_{\rm base}:=\sup_n\operatorname{Lip}_\infty(G_n\circ F^{-1})$
on the image satisfies
\begin{equation}\label{eq:cs-chart-base}
 L_{\rm base}
 \le\frac{L_c}{1-a_c}
       +Q_c\left(1+\frac{c_c}{1-a_c}\right).
\end{equation}
These two-point estimates hold on every subset of $D_{\rm prep}$.

\emph{Values at zero action and restoration of the defect.}
Fix $\Delta_L>0$, the inherited threshold $\gamma_{\rm old}$ and the
schedule $\gamma_t=\bar\gamma\langle t\rangle^{-A_0}$ of
Theorem~\ref{thm:uniform-actual-feedback}. Assume the range condition
of Remark~\ref{rem:uniform-mu}.
To evaluate the means at $\rho=0$ outside $I$, we return to
Cartesian coordinates. Averaging over the selected phase retains
only powers $u^kv^k=r^k$, so the averages are
holomorphic in $r$ and $\alpha_{\rm old}$ near zero. On $y=w=0$,
$r=\alpha_{\rm old}=\rho$, they therefore extend to a disk about
$\rho=0$ common to all eligible $N$ at fixed $t$. Differentiation
along this graph applies $\partial_r+\partial_{\alpha_{\rm old}}$
before restriction.

By the proof of Theorem~\ref{thm:uniform-actual-feedback}, for
$\eta\in\omega_N(E_{t,N})$ we have
\[
 \widetilde F(\eta,0)=(\eta,t^2+\bar g_{N,t}(\eta)),\qquad
 \widetilde G_n(\eta,0)=\bar g_{N,n}(\eta).
\]
On the common disk, $\widetilde F$ and $\widetilde G_n$ are uniformly
bounded in the old parameter norm $\|\cdot\|_*$ of that theorem.

To estimate the effect of restoring the defect, recall that
$\|E_N\|_{\rm fix}\le\delta_N$.
Let $E^\chi$ denote $E_N$ transported by the same Cartesian changes
as $H_N-E_N$, and let $a_{E^\chi}$ be the spatial mean of its principal
Hessian symbol. For the tangential means we use the scalar $E^\chi$
and $a_{E^\chi}$, and for the remaining normal means we use the
normalized diagonal
\[
 \left(n\big[(E^\chi)''[e_{-n},e_n]-a_{E^\chi}\big]\right)_
 {n\notin S\cup\{t\}} .
\]
By Lemma~\ref{lem:cs-fixed-defect} and
Proposition~\ref{prop:global-scalar-pullback}, $E^\chi$ and $a_{E^\chi}$
are bounded by $C_t\delta_N$ on common Cartesian disks, including
their Lipschitz seminorms in $\eta$. Corollary~\ref{cor:global-diagonal}
gives the same bound for the normalized diagonal uniformly in $n$.
After averaging, Cauchy's estimates on smaller disks control both
the effect of the defect and the variation from zero action.
For $M=F,G_n$ and $i=0,1$ they give
\[
 \|\partial_\rho^i(M-\widetilde M)(\rho)\|_*\le C_t\delta_N,\qquad
 \|(\partial_\rho^i\widetilde M)(\rho)
      -(\partial_\rho^i\widetilde M)(0)\|_*\le C_t|\rho|.
\]
On $I$, the values at zero and the Lipschitz bound $L$ for the old
normal means in $\eta$ thus give
$a_c\le C_t(2a^2+\delta_N)$ and $c_c,L_c\le L+C_t(2a^2+\delta_N)$.

\emph{From the slope at zero to the secant bounds.}
Since $\partial_\rho\widetilde F_t(\eta,0)=d_{t,N}(p)$, we have
$\partial_\rho F_t(\eta,\rho)=d_{t,N}(p)+O_t(\rho+\delta_N)$ on $I$.
Use $\sigma=-\operatorname{sgn}\lambda$, $\mu_{\min}=3|\lambda|/2$
and $C_{\rm slope}$ from Remark~\ref{rem:uniform-mu}.
By \eqref{eq:uniform-actual-feedback}, $C_{\rm slope}$ is uniform in
eligible $N$ and sufficiently large $t$ for this schedule.
If $C_{\rm slope}\le\mu_{\min}t/4$, then
$\sigma d_{t,N}\ge3\mu_{\min}t/4$ on $E_{t,N}$ for every eligible
$N\ge N_0$. For these $t,N$, suppose that
\[
 C_t(2a^2+\delta_N)\le\min\{1,\mu_{\min}t/4\},
\]
with $C_t$ large enough for all the preceding error estimates.
By \eqref{eq:uniform-actual-feedback} the other slopes at zero are
bounded by $C_{\rm slope}$ in absolute value. Thus $b_c,E_c\le C_{\rm slope}+1$
and throughout $I$ we have
\[
 \sigma\partial_\rho F_t\ge 3\mu_{\min}t/4-C_t(2a^2+\delta_N)
                         \ge\mu_{\min}t/2 .
\]
Since $|\mu_N|\le9|\lambda|/2$, integration at fixed
$\eta$ gives the signed secant bounds with $d_c=\mu_{\min}t/2$ and
$D_c=9|\lambda|t/2+C_{\rm slope}+1$.

For $t$ sufficiently large and $2a^2+\delta_N$ sufficiently small
at that site, $a_c\le1/2$ and $S_c\ge\mu_{\min}t/4$, since
$c_c,L_c\le L+1$ and $b_c\le C_{\rm slope}+1$. Hence
\[
 Q_c\le C_{\rm old}/t,\qquad
 \frac{L_c}{1-a_c}\le L+C_t(2a^2+\delta_N).
\]
Thus \eqref{eq:cs-chart-base} gives, after increasing $C_{\rm old}$,
$L_{\rm base}\le L+C_{\rm old}/t+C_t(2a^2+\delta_N)$.
The maximum norm introduces no additional factor of $d$, although
$C_{\rm old}$ may depend on $d$. Choose $t$ sufficiently large for
the slope bounds and for $C_{\rm old}/t<\Delta_L/3$. At this site
take $a$ small and then $N$ large enough to meet the preceding
conditions and ensure
$C_t(2a^2+\delta_N)\le\Delta_L/3-C_{\rm old}/t$. This gives
$L_{\rm base}\le L+\Delta_L/3$.

\emph{Frequency comparisons after exclusions.}
For $z,z'\in D_{\rm prep}$ the metric in \eqref{eq:restart-parameter-norm}
is $d_a(z,z')=x+a^{-2}y$, since $a^{-2}y=|\Delta p_{\rm new}|$.
With $S_c\ge\mu_{\min}t/4$, the inverse inequalities bound
$y$ by $C_t|\Delta F|_\infty/t$ and $x$ by $C_t|\Delta F|_\infty$.
At fixed $t$, the same $C_t$ works for all $a,N$ satisfying
the preceding bounds. Thus on the product and on every retained subset,
\begin{equation}\label{eq:cs-normalized-inverse}
 d_a(z,z')\le C_t(1+a^{-2}/t)|F(z)-F(z')|_\infty.
\end{equation}

For the entry estimates assume the hypotheses of
Proposition~\ref{prop:restart-ordinary-entry} and
Lemma~\ref{lem:restart-primitive-entry}. Fix $\kappa>0$ before $a$
and use the scales of Corollary~\ref{cor:prep-opening-scales}.
In particular $a=r_0^{3/7}$, $\epsilon_0=C'_t r_0$ and
$\delta_N\le c_t r_0^3$. On $D_{\rm sc}$, the set retained by the
scalar entry test, the equation for $B(\Theta)$ can use $F$, since
$j^+\cdot\nabla_\Theta B=0$ gives
$F\cdot\nabla_\Theta B=\omega_1\cdot\nabla_\Theta B$.
Write $\Delta F_{\rm ent}=\omega_0-F$ for the change under the two
shears at a fixed label and $h_{F,\rm ent}$ for its $d_a$-Lipschitz
seminorm. By \eqref{eq:restart-entry-mean-correction},
\begin{equation}\label{eq:cs-entry-chart-increment}
 \Delta F_{\rm ent}=j^+\langle Y_1\cdot\nabla_\Theta B\rangle_\Theta,
 \qquad
 \|\Delta F_{\rm ent}\|^\kappa\le C_ta\epsilon_0,
 \qquad
 h_{F,\rm ent}\le C_t\kappa^{-1}a\epsilon_0.
\end{equation}
The bound follows from $\|Y_1\|^\kappa\le C_t\epsilon_0$ and
$\|\nabla_\Theta B\|^\kappa\le C_ta$. Both shears preserve the
projected normal diagonal by Lemma~\ref{lem:restart-primitive-entry},
so $\bar g_{0,n}=G_n$ on $D_{\rm sc}$. The full signed test at
$(\omega_0,\bar g_0)$ retains $D_{\rm ent}\subseteq D_{\rm sc}$.

Consider any finite sequence of tests beginning with the scalar
entry test. Index by $b$ the data immediately before each
test and at the end of each completed inner step. Write $D_b$ for
the corresponding set of labels in $(\eta,\rho)$ coordinates and
$F_b,G_{b,n}$ for the reduced tangential frequency vector and the mean
frequency corrections of the remaining normal modes. In the affine
batch the test for $B_1$ uses the diagonal after applying $\mathcal P_M$,
as in \eqref{eq:restart-proved-batch-diagonal}.

For any two labels $z,z'\in D_b$, write $\Delta F=F(z')-F(z)$
and similarly for the other maps. Even if $(\eta',\rho)\notin D_b$,
\eqref{eq:cs-normalized-inverse} holds for this pair.
Let $h_F,h_G$ bound the
$d_a$-Lipschitz seminorms on $D_b$ of $F_b-F$ and $G_{b,n}-G_n$,
respectively, uniformly in $b,n$. Set
\[
 \delta_F=C_t(1+a^{-2}/t)h_F,\qquad
 \delta_G=C_t(1+a^{-2}/t)h_G.
\]
The triangle inequality and \eqref{eq:cs-normalized-inverse} give
\[
 (1-\delta_F)|\Delta F|_\infty\le|\Delta F_b|_\infty
                  \le(1+\delta_F)|\Delta F|_\infty,\qquad
 |\Delta G_{b,n}|\le(L_{\rm base}+\delta_G)|\Delta F|_\infty .
\]
For $\delta_F<1$, each $F_b$ is injective on $D_b$, with a uniform
inverse Lipschitz bound. In the frequency coordinates on $F_b(D_b)$,
the mean corrections $G_{b,n}$ satisfy
\begin{equation}\label{eq:cs-chart-update}
 L^+:=\sup_b\,\sup_{n\in\mathbb N\setminus(S\cup\{t\})}
 \operatorname{Lip}_\infty(G_{b,n}\circ F_b^{-1})
 \le\frac{L_{\rm base}+\delta_G}{1-\delta_F}.
\end{equation}

Suppose the hypotheses of Lemma~\ref{lem:iter-batch-primitives}
hold through the operations preceding each inner test. By
\eqref{eq:cs-entry-chart-increment} and the
\hyperlink{bo-pair-increments}{estimates for arbitrary pairs}
on the set entering each test,
we may take $h_F+h_G\le\kappa^{-1}(C_t a\epsilon_0+2\delta_{\rm mean})$.
It follows that
\[
 \delta_F+\delta_G
 \le C_t(1+a^{-2}/t)\kappa^{-1}(C_ta\epsilon_0+2\delta_{\rm mean}).
\]
These bounds persist by restriction at the end of each step.
Since $\epsilon_0/a^2=C'_t r_0^{1/7}$ and $\epsilon_0/a=C'_t r_0^{4/7}$,
the sum $\delta_F+\delta_G$ is
$O_t(\kappa^{-1}r_0^{1/7}(1+|\log r_0|)^{P'})$, and the entry
correction alone is $O_t(\kappa^{-1}r_0^{4/7})$. Taking $r_0$ small gives
$\delta_F\le\min\{1/4,\Delta_L/[8(1+L+\Delta_L)]\}$ and $\delta_G\le\Delta_L/8$.
Then
$\delta_G+(L+\Delta_L)\delta_F\le\Delta_L/4<2\Delta_L/3$.
Since $L_{\rm base}\le L+\Delta_L/3$,
\eqref{eq:cs-chart-update} gives $L^+<L+\Delta_L$.

In the original labels $(p,p_{\rm new})$, compose each $F_b$ with
$(p,p_{\rm new})\mapsto(\omega_N(p),a^2p_{\rm new})$. The forward
Lipschitz constant is at most $(1+\delta_F)M_F\max\{L_E,a^2\}$.
Since $d_a=|\Delta\omega_N|_\infty+|\Delta p_{\rm new}|$ on these labels,
\eqref{eq:cs-normalized-inverse} gives an inverse Lipschitz constant
at most $\max\{1,\ell_E^{-1}\}C_t(1+a^{-2}/t)/(1-\delta_F)$.
These constants are independent of the length of the finite sequence.
Both inequalities continue to hold on restriction to the labels
retained by its last test.

\Needspace{10\baselineskip}
\subsection{The enlargement theorem}

\begin{theorem}[Enlargement by one tangential site]
\label{thm:cs-enlargement}
Let $S$ have $d\ge1$ sites. Suppose that the completed stage of
Definition~\ref{def:cs-stage} for $S$ was obtained by coordinate
initialization, finite preparation and the split KAM iteration of
\S\ref{subsubsec:ordered-inner-step}. Assume the range condition of
Remark~\ref{rem:uniform-mu}. Thus the values $K(p,\theta)(x)$ for
$p\in E$, $\theta\in\mathbb T^d$ and $x\in\mathbb T$ lie in the
interior of an interval on which $|f^{(4)}(u)-6a_4|\le3|a_4|$.

Fix a lower bound $T>0$ for the next site, a relative measure loss
$0<\delta<1$ and tolerances $e,q>0$ for the embedding and inherited
physical frequencies, respectively. Choose $\Delta_B,\Delta_L>0$ with
\[
 B+\Delta_B<1/32,\qquad L+\Delta_L<1/32.
\]
For any finite family of nonzero $k\in\mathbb Z^d$ with $k\cdot j=0$
and $m_k:=\inf_{p\in E}|k\cdot\nu(p)|>0$, prescribe $0<m'_k<m_k$.
Here $\nu$ is the physical frequency of the completed old stage.

Fix the rectangle, exponents and constants of
Lemma~\ref{lem:cs-uniform-exclusion}. Choose
$\gamma_{\rm old},\bar\gamma\in(0,1]$ and $A_0>2$ with
\[
 \mathfrak D_E(C_0\gamma_{\rm old}+C_p\bar\gamma)<\delta,
 \qquad \gamma_t=\bar\gamma\langle t\rangle^{-A_0}.
\]
One can then choose $t>\max\{T,\max S\}$. Once $t$ is fixed, one may
prescribe any finite family $\mathcal F\subset\mathbb Z^{d+1}\setminus\{0\}$
such that $\xi\cdot j^+=0$ for each $\xi\in\mathcal F$, where $j^+=(j,t)$.
The preparation bounds, the entry and inner thresholds and the constants
in \eqref{eq:closure-envelope} can be fixed uniformly over eligible
stopping indices of the old stage.

For any $a_{\max}>0$ one can now choose $0<a\le a_{\max}$ and then
one eligible index $N$ with sufficiently small errors $\delta_N,\eta_N$.
The preparation at this index, passage to polar coordinates for mode
$t$, entry shears and inner iteration give an admissible completed
stage for $S^+=S\cup\{t\}$. Its label set, embedding and physical
frequencies satisfy
\[
 \begin{gathered}
 E^+\subset E\times[1,2],\qquad
 |(E\times[1,2])\setminus E^+|\le\delta|E|,\\
 \|K^+-K\circ\pi\|_{C^0(H^s)}<e,\qquad
 \|\nu^+_{1:d}-\nu\circ\pi\|_{C^0}<q.
 \end{gathered}
\]
The projection $\pi$ drops the last action label and, for $K$, the
last angle. The comparisons hold uniformly on $E^+$ and, for the
embeddings, on the real angles.

The new bounds on the mean corrections satisfy
$B^+\le B+\Delta_B$ and $L^+\le L+\Delta_L$.
At fixed $a$ the finite compositions of frozen maps have common
auxiliary complex domains and uniform bounds as in
Definition~\ref{def:cs-stage}. The reduced frequency maps after
each finite number of new inner steps and their limit satisfy common
two-sided Lipschitz bounds on $E^+$. These bounds may depend on the
outer stage, $a$ and $\lambda$.

On the same $E^+$ we have $|(k,0)\cdot\nu^+|\ge m'_k$ for each
prescribed old $k$. If $\mathcal F\ne\varnothing$, there is a
$\beta_{\mathcal F}>0$, fixed before $a$ and $N$, such that for
every $\xi\in\mathcal F$,
\[
 |\xi\cdot\omega_{\rm ent}|\ge\beta_{\mathcal F},\qquad
 |\xi\cdot\nu^+|\ge\beta_{\mathcal F}/2 .
\]
Here $\omega_{\rm ent}=\omega_0$ is the reduced tangential mean at
the first full test after the entry shears. The first bound holds
on all labels retained by this test and the second on $E^+$.
\end{theorem}

\begin{center}\begin{minipage}{\linewidth}\centering\small
\captionof{table}{Order of choices in Theorem~\ref{thm:cs-enlargement}.}
\label{tab:enlargement-order}
\begin{tabular}{@{}>{\raggedright\arraybackslash}p{0.22\linewidth}
                    >{\raggedright\arraybackslash}p{0.745\linewidth}@{}}
\toprule
Step & Choices and conditions\\
\midrule
Preparation thresholds &
For the given stage and tolerances, fix $\gamma_{\rm old}$ and
the schedule $\gamma_t=\bar\gamma\langle t\rangle^{-A_0}$, $A_0>2$,
leaving a positive allowance for the entry and inner tests.\\[3pt]
New site &
Choose $t>\max\{T,\max S\}$ large enough for
Lemma~\ref{lem:cs-uniform-exclusion} and Subsection~\ref{subsec:cs-chart-closure}
with $C_{\rm old}/t<\Delta_L/3$ and
$\sigma d_{t,N}\ge3\mu_{\min}t/4$ on $E_{t,N}$ for every eligible $N\ge N_0$.\\[3pt]
Bounds at fixed $t$ &
Prescribe $\mathcal F$ if desired. Fix the preparation bounds and
defect allowance $c_t$, then $\gamma_{\rm ent},\gamma_*,\kappa$ and $C_*,P_{\log},c_*$ in
\eqref{eq:closure-envelope}. For $\mathcal F\ne\varnothing$, fix $\beta_{\mathcal F}$.\\[3pt]
Amplitude &
Fix $C'_t$, then take $r_0$ sufficiently small that
$C_t(2r_0^{6/7}+c_t r_0^3)<\min\{1,\mu_{\min}t/4,\Delta_L/3-C_{\rm old}/t\}$.
Set $a=r_0^{3/7}\le a_{\max}$ and $\epsilon_0=C'_t r_0$.\\[3pt]
Stopping index &
Choose one eligible $N\ge N_0$ satisfying $\delta_N\le c_t r_0^3$,
$\eta_N<\tfrac12\min(e,q)$ and the smallness conditions of
Subsection~\ref{subsec:cs-chart-closure}. Here $\delta_N$ includes
the costs of passing to $\eta=\omega_N(p)$ and separating mode $t$
(see the paragraph after Lemma~\ref{lem:cs-fixed-defect}).\\[3pt]
Iteration &
Impose both preparation tests at this $N$ alone. Prepare $H_N-E_N$,
restore the transported defect and pass to polar coordinates.
Apply \eqref{eq:iter-mass-projection} and the scalar entry test.
Perform the two shears and the full signed test at the updated means,
then run the inner iteration.\\
\bottomrule
\end{tabular}
\end{minipage}\end{center}

\begin{proof}
\textbf{1. Choice of the site and the numerical bounds.}
By item~5 of Definition~\ref{def:cs-stage}, the charts $\omega_N$ converge
uniformly on $E$, so a single bounded rectangle $\Pi$ with positive
side lengths contains their images. Apply Lemma~\ref{lem:cs-uniform-exclusion}
with $\tau_0>d$ and $\tau>d+1$, fixing the constants in
\eqref{eq:cs-arithmetic-buffers} and hence $C_0,C_p,C_1$.
Since $\gamma_t\le\bar\gamma$, the strict inequality in the statement
allows us to allocate
positive fractions $\Delta_0,\Delta_p,\Delta_{\rm ent},\Delta_{\rm in}$
of total at most $\delta$ to the inherited and selected preparation
tests, the two entry tests and the inner iteration, respectively, with
\[
 \mathfrak D_E C_0\gamma_{\rm old}\le\Delta_0,\qquad
 \mathfrak D_E C_p\bar\gamma\le\Delta_p .
\]

\emph{Choice of the site and preparation domains.}
Use $N_0$ and $C_{\rm slope}$ from Remark~\ref{rem:uniform-mu}.
By Theorem~\ref{thm:uniform-actual-feedback} we can choose
$t>\max\{T,\max S\}$ above the threshold of
Lemma~\ref{lem:cs-uniform-exclusion} and large enough for
Subsection~\ref{subsec:cs-chart-closure}, with
\[
 C_{\rm slope}\le\mu_{\min}t/4,\qquad C_{\rm old}/t<\Delta_L/3 .
\]
For this $t$ enlarge the bound $\delta_N$ in \eqref{eq:cs-fixed-defect-bound}
by a fixed factor to cover both the change to the metric in
$\eta=\omega_N(p)$ and the separation of mode $t$, as explained after
Lemma~\ref{lem:cs-fixed-defect}. Thus $\delta_{{\rm old},N}\le\delta_N\to0$.
For eligible $N\ge N_0$ we shall require
\[
 C_t(2a^2+\delta_N)
 \le\min\{1,\mu_{\min}t/4,\Delta_L/3-C_{\rm old}/t\}.
\]
The right side is positive. For $2a^2+\delta_N$ sufficiently small,
Subsection~\ref{subsec:cs-chart-closure} then gives
$\sigma\partial_\rho F_t\ge\mu_{\min}t/2$ on $D_{\rm prep}$,
$S_c\ge\mu_{\min}t/4$ and $L_{\rm base}\le L+\Delta_L/3$.

At fixed $t$, Theorems~\ref{thm:gen-flow}
and~\ref{thm:gen-dispersion-history} and
Lemma~\ref{lem:ph-transported-quotient} bound the preparation maps and
the transported components uniformly in $N$. These bounds may depend
on $t$ and the inverse thresholds. Since $E_N$ has weight at most two,
$H_N-E_N$ has the same cubic and quartic terms as $H_N$. After
preparation the transported defect is bounded by $C_t\delta_N$.

Choose the spatial widths in \eqref{eq:fixed-spatial-ladder} for
$j^+=(j,t)$ within the available angular and physical translation
margins. Write $b_{\rm sp}$ for $b$ in \eqref{eq:fixed-spatial-ladder}
and take the radius of the $\mathcal W_{b_{\rm sp}}$ ball at most equal
to the old $\mathcal A_0$ radius. Before the
change to polar coordinates, leave a margin $b_{\rm sp}|j|_1$ in the
old angle strip and multiply the selected disk radii by $e^{-b_{\rm sp}t}$.
Simultaneous complex translation of the angles and the modes then
takes this product into the old unweighted Wiener domain.
Equations~\eqref{eq:global-to-exponential}--\eqref{eq:global-ideal}
give the localized covector and signed Hessian remainder bounds on
the new inner angular strip. The estimates are linear in each inherited
component bound and hold for its jets on smaller domains and for
parameter differences.
After the change to polar coordinates, the required margin
$b_{\rm sp}(|j|_1+t)$ is covered by the reserve $a_{\rm sp}|j^+|_1$.

The preparation through total weight six has a common bound $C_t$ on a Cartesian
domain independent of $N$. For the larger domains fix the normal
radius $R$ inside this Cartesian domain and the ratios of the action and
central radii to $A$. Fix the polar constant $0<c_{\rm pol}<1/(2b_{\max})$
and the defect allowance $c_t>0$ as in
Corollary~\ref{cor:prep-opening-scales}.

\emph{Entry and inner thresholds.}
Allow for at most $J_{\rm sub}=10$ tests per step, including the
terminal update (Lemma~\ref{lem:iter-batch-primitives}), and allocate
the corresponding strip losses.
Choose $\gamma_{\rm ent},\gamma_*\in(0,1]$, independently of $a$ and $N$,
so that
\[
 2\mathfrak D_E C_1\gamma_{\rm ent}\le\Delta_{\rm ent},
 \qquad
 \tfrac12\mathfrak D_E C_1J_{\rm sub}\gamma_*\le\Delta_{\rm in}.
\]
Set $\gamma_\nu=\gamma_*2^{-\nu-2}$, so
$\sum_{\nu\ge0}\gamma_\nu=\gamma_*/2$, and fix
$\kappa=c_\kappa\gamma_*>0$ throughout the new inner iteration.
For both entry tests in Subsection~\ref{subsec:entry-primitives-cuts},
use $\gamma_{\rm sc}=\gamma_{\rm ent}$ and the old Fourier index $k$
as in Lemma~\ref{lem:cs-uniform-exclusion}. For $\xi=(k,\ell)$,
$(1+|k|_1)^{-\tau}\ge(1+|\xi|_1)^{-\tau}$, so the bounds also hold
with the full angular index.

\textbf{2. Uniform estimates and induction over the tests.}
Until we choose the stopping index, consider every sufficiently small
$r_0$ and every eligible $N\ge N_0$ with $\delta_N\le c_t r_0^3$.
We use the scales of Corollary~\ref{cor:prep-opening-scales}.
The smallness conditions on $r_0$ will be independent of $N$,
although the retained sets may depend on $N$.

\emph{Uniform estimates at entry.}
The defect satisfies the hypothesis of
Proposition~\ref{prop:restart-ordinary-entry} in the scalar, mixed-pair,
Sobolev field and signed ideal norms, including the prescribed derivatives.
By Theorem~\ref{thm:prep-finite} and
Proposition~\ref{prop:global-scalar-pullback}, the bounded part of the
prepared Cartesian Hamiltonian, including the transported defect,
satisfies the mixed Hessian bound of Lemma~\ref{lem:restart-primitive-entry}
with a common $M_{\rm ent}$. The bounds on the smaller Cartesian domains
are uniform in the remaining normal indices and eligible $N$, also for
the required derivatives and Lipschitz seminorms in the old parameters.
At entry, Lemma~\ref{lem:restart-primitive-entry} bounds the diagonal
primitives by $B_0$, the normal frequency corrections $g_{0,n}$ and hence
their means by $G_{\rm ent}$, and the reduced tangential frequencies
$\omega_0$ by $W_{\rm ent}$ in the norms of
\eqref{eq:restart-primitive-entry-bound} and \eqref{eq:restart-primitive-entry-data}.

The finite Cartesian preparation gives common bounds for the
coordinate maps and the Hamiltonian components on smaller domains.
The polar chart and the frozen
entry shears fix the remaining normal variables, and their finite
components are independent of these variables. The normal columns and
second normal derivatives are therefore those of the Cartesian maps evaluated
at the transformed point.
Proposition~\ref{prop:restart-ordinary-entry} and
\eqref{eq:restart-polar-central}--\eqref{eq:restart-polar-first-jet}
bound the normalized finite derivatives and the normal field from $h^s$ to $h^{s-1}$.
Thus the ordinary norm after both shears has a common bound
$O_0\ge1$ independent of $r_0$ and $N$.

For the strong norm we use the Cartesian bounds on the normalized
mixed Hessian remainder and the reflected signed remainder.
As shown in Subsection~\ref{subsec:restart-first-central}, the
selected-action derivative costs $O_t(a^{-1})$, including the
transported defect. In the chain rule for the unscaled central derivative,
$B_\Theta=O_t(a)$ multiplies the selected-action derivative.
After the first shear the action derivatives are still $O_t(a^{-1})$.
At the second shear they are multiplied by $C_\Theta=O_t(r_0)$.
The two contributions are $O_t(1)$ and $O_t(r_0^{4/7})$, respectively.
Thus we can choose $M_0\ge O_0$ uniformly over the same range of
$r_0,N$. Removing the full retained diagonal at the zero section is
a bounded projection in the mixed-pair and signed ideal norms,
giving a common bound $S_0$.

\emph{Bounds during the iteration.}
Use the bounds $2O_0$ for the ordinary norm, $B_0+1$ for the
primitives, and $W_{\rm ent}+1$ for
$\sup|\omega|_\infty+\operatorname{Lip}_{d_a}\omega$.
For the current normal means impose
$\sup_n\|\bar g_n\|^\kappa\le G_{\rm ent}+1$ and
$\sup_n\operatorname{Lip}_{d_a}\bar g_n\le\kappa^{-1}G_{\rm ent}+1$
as in Subsection~\ref{subsec:restart-coupled}.
These bounds and thresholds fix $C_*,P_{\log},c_*$ in
\eqref{eq:closure-envelope}. Since we shall take $C'_t\ge1$, we use
$\mu_0=1/C'_t\le1$ to bound $1+2O_0\mu_0$ by $1+2O_0$ independently
of the final choice of $C'_t$.

\emph{Divisor bounds for the prescribed vectors.}
If $\mathcal F\ne\varnothing$, write $\xi=(k,\ell)$ for its elements
and fix $M\ge\max_{\xi\in\mathcal F}(|k|_1+|\ell|)$. Since
$\xi\cdot j^+=0$, the full entry test at $\omega_{\rm ent}=\omega_0$
gives, on the labels it retains,
\[
 |\xi\cdot\omega_{\rm ent}|\ge\gamma_{\rm ent}(1+|k|_1)^{-\tau}
 \ge\beta_{\mathcal F}:=\gamma_{\rm ent}(1+M)^{-\tau}.
\]
For every subsequent reduced mean vector $\omega$, including the limit,
the triangle inequality on the surviving labels gives
\begin{equation}\label{eq:cs-completed-block}
 \min_{\xi\in\mathcal F}|\xi\cdot\omega|
 \ge \beta_{\mathcal F}-M\|\omega-\omega_{\rm ent}\|_\infty .
\end{equation}
It therefore suffices to keep the change from $\omega_{\rm ent}$
at most $\beta_{\mathcal F}/(4M)$.

\emph{Tolerances and choice of the amplitude.}
If the old family is nonempty, decrease $q$ if necessary so that
$q\le\min_k\frac{m_k-m'_k}{|k|_1}$. By compactness of the old image and
$H^s\hookrightarrow C^0$, we can also decrease $e$ so that
$H^s$ displacements of size $e$ keep the profiles in $U$ and their
real values in the interior of the interval of Remark~\ref{rem:uniform-mu}.
In \eqref{eq:cs-embedding-comparison} and \eqref{eq:cs-frequency-comparison}
reserve $e/2$ and $q/2$ for the errors $\eta_N^K$ and $\eta_N^\nu$,
respectively.

Under $\delta_N\le c_t r_0^3$, \eqref{eq:restart-repaired-entry}
gives a uniform bound for
$M_0^{\rm hi}=\mathcal E_{8r_0}^\kappa(R_0^{\rm hi})/(8r_0)$
after both shears. Following Corollary~\ref{cor:iter-majorants}, reserve
$M_{\rm hi}$ for finite sequences with $\sum_{\nu<n}C_\nu q_\nu\le1$,
using the product bound $(4/3)^3\exp(1)$ in \eqref{eq:iter-high-M}.
Choose $C'_t\ge\max\{1,16CM_{\rm hi}\}$ large enough to cover the
entry bounds per unit $r_0$ before and after the shears.
For $0<r_0\le a_{\max}^{7/3}$ set
\[
 a=r_0^{3/7},\qquad
 A=c_{\rm pol}a^2/t,\qquad R_\alpha\asymp_t A,
 \qquad \epsilon_0=C_t'r_0.
\]
Whenever $\delta_N\le c_t r_0^3$,
$C_t(2a^2+\delta_N)\le C_t(2r_0^{6/7}+c_t r_0^3)$.
The right side tends to zero independently of $N$, so we can impose the
strict bound in Table~\ref{tab:enlargement-order} before choosing $N$.

For the new iteration set $\epsilon_\nu=\epsilon_0^{(9/8)^\nu}$
and $r_\nu=r_0\epsilon_\nu/\epsilon_0$. The choice of $\epsilon_0$
now determines $C_\nu$ and the Fourier cutoffs. Use the right sides of
\eqref{eq:cs-majorant-O}--\eqref{eq:cs-majorant-M} recursively as
majorants with $D_\nu=C_\nu$, $K=\mathfrak D_A$ and $\mu=\mu_0$.
Then $M_\nu\ge M_0\ge O_0$.

The choice of $C_t^{\prime}$ gives $CM_{\rm hi}r_0/\epsilon_0\le1/16$ as required in
\eqref{eq:iter-majorants}. Applying the first estimate in
\eqref{eq:cs-series-bounds} to the square of \eqref{eq:closure-envelope}
with constants $C_*^2,2P_{\log},2c_*$, we can take $r_0$ so small that
\[
 \sum_{\nu\ge0}C_\nu^2\epsilon_\nu
 \le 2C_*^2(1+|\log\epsilon_0|)^{2P_{\log}}\epsilon_0\le1 .
\]
Before the flow of $F^2$, the running maximum $q_\nu$ includes
only the equations solved so far. The proof of
Theorem~\ref{thm:restart-nonlinear} gives
$C_\nu q_\nu\le C_\nu^2\epsilon_\nu\le1$ at that point, as required
for the propagator.
For each completed step, \eqref{eq:closure-q} gives
$q_\nu\le C_\nu\epsilon_\nu$. Hence $\sum_{\nu<n}C_\nu q_\nu\le1$
after any $n$ completed steps. This extends the product bound through
the current step before applying Corollary~\ref{cor:iter-majorants}
on the next working tube.

On the larger domains the old action radii are comparable to $A$ as in
Proposition~\ref{prop:restart-ordinary-entry}. This may restrict the
old input annuli while preserving their fixed target scales.
Let $b_{\rm tube}$ bound the finitely many ratios $r/r_0$ in
Corollary~\ref{cor:prep-opening-scales}, including $8$. Fix $c_{\rm sel}>0$
small enough for the selected pair to fit the reserved Cartesian margins
on the fixed angle strip. At fixed $t$, decrease $r_0$ so that $a\le a_0$ and, for all these radii,
\[
 \frac{tr^2}{a^2}\le t b_{\rm tube}^2 r_0^{8/7}\le t c_{\rm dom}(t)^2,\qquad
 a e^{a_{\rm sp}t}t^s=e^{a_{\rm sp}t}t^s r_0^{3/7}\le c_{\rm sel}.
\]
Then \eqref{eq:prep-radius} holds and $tB_{\rm ord}r^2\le a^2/2$
on all these tubes.
By Corollary~\ref{cor:prep-opening-scales} the ordinary error is
at most $\epsilon_0$ on the prescribed tubes, since
$a^7/r_0^2=r_0$ and $\delta_N/r_0^2\le c_t r_0$.

Take $\epsilon_0^{1/8}<1/4$. The cutoff of
Proposition~\ref{prop:iter-positive-strip} gives
$h_\nu\le\epsilon_\nu^2$. For $\chi=1/8$, the two terms
in \eqref{eq:iter-low-slack} are therefore bounded by
$C_\nu T_\nu\epsilon_\nu^{5/8}$ and $C_\nu\epsilon_\nu^{13/8}$.
Both are at most $1/16$ for all $\nu$ when $r_0$ is small, by
the growth estimate in the proof of Proposition~\ref{prop:iter-positive-strip}.
The same estimate with $u=1$ gives the working and auxiliary tube
margins for the maps constructed so far.

Since $\mathfrak D_A\epsilon_0=O_t(r_0^{-6/7}r_0)=O_t(r_0^{1/7})$,
the \hyperlink{bo-first-exit}{first-exit estimate} following
\eqref{eq:cs-opening-cost-dictionary}, with \eqref{eq:closure-domain-factor}
and \eqref{eq:cs-series-bounds}, gives $Q_\nu<1$ through the current
operation for sufficiently small $r_0$. The weights $(1+\nu)^2$ and
$2^\nu$ in that estimate control the radial and angular losses,
respectively, for both the forward and inverse maps on the larger domains.
For any finite sequence of completed steps, \eqref{eq:closure-q} and
\eqref{eq:cs-series-bounds} give
$\sum_{\nu<n} Q_\nu=O_t(r_0^{1/7}(1+|\log r_0|)^{P_{\log}})$
uniformly in its length $n$ and in eligible $N$ with $\delta_N\le c_tr_0^3$.
Corollary~\ref{cor:cs-majorant-scales} bounds the strong norm by a
fixed power of $1+|\log r_0|$.

Finally, the contributions to \eqref{eq:cs-embedding-comparison}
and \eqref{eq:cs-frequency-comparison} apart from $\eta_N^K,\eta_N^\nu$
are below $e/2$ and $q/2$, respectively, for sufficiently small
$r_0$. Indeed, $\epsilon_0/A=O_t(r_0^{1/7})$ in the embedding
estimate and $\epsilon_0=O_t(r_0)$ in the frequency estimate.
Both powers tend to zero even with the logarithmic factors.

\emph{Induction over the nonresonance tests.}
We verify the estimates through any finite sequence of tests on
the corresponding parameter sets of Lemma~\ref{lem:restart-primitive-entry}.
On $D_{\rm prep}=\omega_N(E_{t,N})\times I$, the first $d$ components
of $F$ differ from $\eta$ by $O_t(a^2+\delta_N)$ in supremum norm
and in Lipschitz seminorm at fixed $\rho$.
The selected frequency shift and the mean corrections for the remaining
normal modes have supremum at most
$B+O_t(a^2+\delta_N)$ and slice Lipschitz seminorm at most
$L+O_t(a^2+\delta_N)$ by Subsection~\ref{subsec:cs-chart-closure}.

These are the bounds before the scalar entry test. On the retained
set $D_{\rm sc}$, the two shears preserve the projected normal diagonal
and change the tangential mean in the direction $j^+$ by
$O_t(a\epsilon_0)$ in weighted norm, by \eqref{eq:cs-entry-chart-increment}.
Lemma~\ref{lem:restart-primitive-entry} gives the diagonal primitives
on $D_{\rm sc}$. The full signed test uses the updated means.
On the resulting set $D_{\rm ent}$ the restricted primitives satisfy
\eqref{eq:restart-primitive-entry-bound} with bound $B_0$.

Suppose that the preceding homological equations and primitive updates
satisfy their estimates. On the set $D^-$ entering the next inner test,
apply Theorem~\ref{thm:restart-nonlinear} only through the operations
already performed. Use \eqref{eq:restart-intermediate-source} for the
intermediate remainder and
\eqref{eq:restart-proved-batch-diagonal}--\eqref{eq:restart-proved-batch-frequency}
for the frequency changes, with \eqref{eq:iter-cotangent-frequency-mean}
for the cotangent change of the tangential mean.
Lemma~\ref{lem:iter-batch-primitives} then bounds the cumulative changes
of the tangential and normal means since the full entry test by
$\delta_{\rm mean}$ in weighted norm. Their Lipschitz seminorms in
$d_a$ are at most $\delta_{\rm mean}/\kappa$.
Taking $\delta_{\rm mean}<\tfrac12\min(1,\kappa)$ preserves the bounds
on both means in Subsection~\ref{subsec:restart-coupled}. For
$\mathcal F\ne\varnothing$ also require
$\delta_{\rm mean}\le\beta_{\mathcal F}/(4M)$.

On a fixed-$\rho$ slice, $d_a=|\Delta\eta|_\infty$. The errors
from preparation, the shears and the subsequent updates tend to
zero uniformly as $r_0\to0$, since $\delta_N\le c_tr_0^3$.
Choose $r_0$ so small that their combined supremum norm is below
$\tfrac12\min\{1,\Delta_B,B_{\rm ar}-B\}$ and their combined slice
seminorm is below $\tfrac12\min\{\delta_{\rm ar},L_{\rm ar}-L\}$.
Thus \eqref{eq:cs-arithmetic-input} holds on $D^-$ before the test.
The same margins apply to the two entry tests by omitting the
subsequent changes.

Lemma~\ref{lem:cs-uniform-exclusion} now bounds the loss through
this test. On the retained set $D^+\subseteq D^-$, update the primitives
by \eqref{eq:iter-batch-primitive}. Lemma~\ref{lem:iter-batch-primitives}
bounds the sum of their increments through this update by less than
$1/2$, so $B_{\nu,i}\le B_0+1/2$. Unless this is the terminal update
of the step, we can now solve the corresponding homological equation.
We use \eqref{eq:closure-S} only at the end of a complete step.

Two labels retained at the same test may have different values of $\rho$.
The bounds for $\delta_F,\delta_G$ at the end of
Subsection~\ref{subsec:cs-chart-closure} apply to every such pair.
By \eqref{eq:cs-chart-update} they give $L^+<L+\Delta_L$.
This completes the induction. All the smallness conditions on $r_0$
are independent of the length of the sequence and of the particular
eligible $N$ under consideration.

\textbf{3. Stopping index and verification of the new stage.}
With the thresholds, bounds and amplitude now fixed, choose one
eligible $N\ge N_0$ so large that
\[
 \delta_N\le c_tr_0^3,\qquad \eta_N<\tfrac12\min(e,q),
\]
and the smallness conditions of Subsection~\ref{subsec:cs-chart-closure}
hold. We impose both preparation tests at this index alone and follow
the last row of Table~\ref{tab:enlargement-order}. The bounds
$\delta_N,\eta_N$ hold on $E$, the transported defect estimate
on $E_{t,N}$ and the bounds for $F,G_n$ on $D_{\rm prep}$.

\emph{Finite charts and analytic bounds (items~2--4 of Definition~\ref{def:cs-stage}).}
At the chosen amplitude, Lemmas~\ref{lem:cs-majorants}
and~\ref{lem:iter-batch-primitives} give uniform ordinary, strong and
primitive bounds and summable map increments. As $r_\nu\to0$, the larger
products of Lemma~\ref{lem:uniform-companions} retain positive radial
and angular margins.

For the next enlargement we need a bound on the sum of the component
norms that is uniform in the number of new inner steps.
At the old stage Proposition~\ref{prop:uniform-labelled-history}
gives bounds $B_{i,N}$ with $\sup_N\sum_i B_{i,N}<\infty$.
Pull back each old bounded component, including its energy constant,
through the finite preparation, polar substitution and entry shears.
The estimates for its scalar, normal field, symbol and remainders,
including weighted parameter differences, are linear in $B_{i,N}$.
We take normalized finite-variable derivatives through order $m+1$
for the components and $m$ for their unscaled $\alpha$-derivatives.
With $a$ fixed, reserve a margin $h>0$ independent of $N$ around the
entrance $\alpha$-disk in the common domain of the pullbacks.
Cauchy's estimate, also applied to the weighted difference quotients,
bounds the sum of the unscaled $\alpha$-derivative norms by
$C(t,a)h^{-1}\sup_N\sum_i B_{i,N}$. This bound may depend on $a$.
The uniform bounds on $O_0,M_0,S_0$ used to choose $a$ came
from Cartesian differentiation before the polar substitution
and the estimates for the two entry shears.

For each inherited term $\mathcal Q c$, apply the
\hyperlink{inherited-multipliers}{estimate for inherited multipliers}
following Lemma~\ref{lem:ph-transported-quotient} to the Cartesian
preparation flows. The polar chart and frozen entry shears leave the
normal columns unchanged. Their normalized derivative estimates preserve
the uniform bound on the sum of the multiplier norms.

Restoring the defect under the same Cartesian preparation map gives
\[
 (H_N-E_N)\circ\chi_{\rm prep}+E_N\circ\chi_{\rm prep}
 =H_N\circ\chi_{\rm prep} .
\]
The substitutions $r_t=uv=\rho+tY_t$ and
$\alpha_{\rm old}=\rho+\alpha_{\rm new}$ give
$\mathcal Q_{\rm old}=\mathcal Q_{\rm new}$. In the reference
dispersion $tuv$ becomes $t\rho+t^2Y_t$, with the constant $t\rho$
retained. The flows contribute the new dispersion integrals and the
projection adds a multiple of $\mathcal Q_{\rm new}$. This gives
\eqref{eq:uniform-labelled-identity} at step zero. Including these
finitely many terms gives the initial bounds of
Proposition~\ref{prop:uniform-labelled-history}, which controls the
sums after each new inner step.

At entry $\mathcal P_M$ uses the spatial mean of the principal symbol
at $w=0$ for all admissible $y,\alpha$. After each ordinary generating
flow $\mathcal P_M$ restores \eqref{eq:central-full-section-invariant}
by Lemma~\ref{lem:restart-common-feed}. The central shears preserve it
by finite-variable substitution on that section.

Lemma~\ref{lem:cs-higher-sobolev} supplies the angular and spatial
margins for all partial forward and inverse maps. On the smaller
domains, \eqref{eq:cs-phase-step}--\eqref{eq:cs-phase-sum} and the
composition argument in Subsection~\ref{subsec:cs-physical-comparison} give uniform
convergence of the accumulated phases and bounds for their required
derivatives.

\emph{Retained labels and reduced frequencies (items~1 and~5).}
The tests impose non-strict lower bounds on continuous divisors,
so the retained sets are nested and compact. Their intersection $E^+$
in the original labels satisfies $|E^+|\ge(1-\delta)|E|>0$
by \eqref{eq:cs-uniform-exclusion}.

Restrict all finite approximations to $E^+$. By
Lemma~\ref{lem:iter-batch-primitives} the increments of the means
are summable. The reduced charts therefore converge uniformly to
$\omega_\infty^+$ and the normal means, after subtraction of $n^2$,
converge uniformly in $\ell^\infty$. Passing to the limit for each
pair preserves the two-sided chart bounds and $L^+\le L+\Delta_L$
from \eqref{eq:cs-chart-update}. The supremum bound gives $B^+\le B+\Delta_B$.
The common inverse Lipschitz bound at fixed $a$ transfers the primitive
estimates to the reduced frequency coordinates. Equation~\eqref{eq:iter-primitive-coefficient-cost}
then bounds the oscillatory parts on a smaller strip.

\emph{Physical torus and approximation errors (items~1 and~2).}
As shown after \eqref{eq:cs-physical-defect}, the embeddings converge
uniformly in $H^s$ on a common angle strip, their angle derivatives
converge on a smaller strip and the physical frequencies converge
uniformly. The limits $K^+,\nu^+$ are continuous.
By Proposition~\ref{prop:cs-physical-comparison} and our choice of $r_0$,
the two errors are at most $e/2+\eta_N^K$ and $q/2+\eta_N^\nu$,
respectively. Both meet the prescribed tolerances since
$\eta_N^K+\eta_N^\nu\le\eta_N<\tfrac12\min(e,q)$.

The real image of $K^+$ is compact in $U$, so all sufficiently late
real approximations lie in $U$. The residual in
\eqref{eq:cs-physical-defect} tends to zero in $H^{s-2}_0$.
Continuity of $X_H:U\to H^{s-2}_0$ gives the invariance equation
on real angles by the \hyperlink{finite-invariance}{limit argument}
of Subsection~\ref{subsec:finite-invariance}.
By Lemma~\ref{lem:cs-physical-inverse} the limiting inner map is injective.
Composition with the injective finite incoming chart preserves
injectivity in the angles as in Subsection~\ref{subsec:cs-physical-comparison}.

After $n$ new inner steps the comparison errors are bounded by
$\eta_n\to0$. Lemma~\ref{lem:cs-fixed-defect} gives
$\delta_n=C_{\rm stage}(\epsilon_n+S_n)\to0$ on the fixed Cartesian
domains. This verifies Definition~\ref{def:cs-stage} for $S^+$.

\emph{Prescribed divisors.}
For each prescribed old $k$ we obtain
$|(k,0)\cdot\nu^+|\ge m_k-|k|_1q\ge m'_k$ on $E^+$.
If $\mathcal F\ne\varnothing$, then for every $\xi\in\mathcal F$
the identity $\xi\cdot j^+=0$ cancels the common transport at each
finite step. Passing to the limit in \eqref{eq:cs-completed-block}
gives on the same set
\[
 |\xi\cdot\nu^+|=|\xi\cdot\omega_\infty^+|
 \ge\beta_{\mathcal F}-M\delta_{\rm mean}
 \ge 3\beta_{\mathcal F}/4\ge\beta_{\mathcal F}/2 .
 \qedhere
\]
\end{proof}

\subsection{Construction of the first invariant circle}

At the first site there are no preceding angles or parameters.
Theorem~\ref{thm:cs-enlargement} assumes $d\ge1$. We use the
analytic estimates from its proof and check the divisor conditions
directly.

\begin{lemma}[Initialization at a single high frequency]
\label{lem:canonical-seed}
For fixed $f,\varepsilon$ as in \eqref{eq:main-bo}, fixed
$s>5/2$, and any prescribed lower bound on the first site,
there is an admissible completed one-mode stage above that
bound with $E_1=[1,2]$. The supremum and Lipschitz
bounds on the mean corrections to the normal frequencies satisfy
$B_1,L_1<1/64$. With the site $J$ fixed, we can take $a$ in
$\rho=a^2p$ arbitrarily small and place the entire physical image
in any prescribed neighborhood of zero.
\end{lemma}

\begin{proof}
\emph{Quartic frequencies.}
In scaled Birkhoff coordinates the action part of the Hamiltonian
through degree four is
\[
 h_2-\sum_{i,k\ge1}\frac{r_i r_k}{\max(i,k)}
       +3\lambda\left(\sum_i r_i\right)^2
       -\frac{3\lambda}{2}\sum_i r_i^2.
\]
The integrable BO term is exact by \eqref{eq:coord-exact-bo}.
For the perturbation, put $u_{\rm lin}=d\Psi(0)v$, so that
$(u_{\rm lin})_i(u_{\rm lin})_{-i}=r_i$.
For $v$ of finite support, averaging
$(\lambda/4)\langle u_{\rm lin}^4\rangle$
over independent mode phases leaves six permutations of $(i,i,-i,-i)$
and twenty-four of $(i,-i,k,-k)$ for $i<k$. Thus its action part is
$(\lambda/4)(6\sum_i r_i^2+24\sum_{i<k}r_ir_k)$, which gives the
two terms proportional to $\lambda$ above. Both sums converge absolutely
for summable actions. This agrees with the contribution of the quartic
density in \cite[arXiv version, Theorem~2, (23)]{BGgBO} with coefficient
$\lambda/4$.

For a Hamiltonian $h$ depending only on the $r_n$, the angular
frequency at site $n$ is $n\partial_{r_n}h$. The common transport
velocity through this order is $c=6\lambda\sum_i r_i$.
For tangential sites $S=\{j_1,\ldots,j_d\}$, put $\rho_i=r_{j_i}$ and
let $\eta_{j_i}$ denote the reduced frequency at site $j_i$.
When the remaining actions vanish, the BO quartic contributes
$-2n\rho_k/\max(n,j_k)=-2\min(n,j_k)\rho_k/j_k$ from site $j_k$.
After subtracting $nc$, the reduced tangential frequencies
and the mean corrections to the normal frequencies through this order are
\begin{align}
 \eta_{j_i}&=j_i^2-3\lambda j_i\rho_i
         -2\sum_{k=1}^d\frac{\min(j_i,j_k)}{j_k}\rho_k,
                  \label{eq:canonical-seed-tangent}\\
 \bar g_n&=-2\sum_{k=1}^d\frac{\min(n,j_k)}{j_k}\rho_k,
                  \label{eq:canonical-seed-normal}
\end{align}
for each remaining normal index $n$. Since $\lambda\ne0$, choose an
integer $J\ge2$ above the prescribed lower bound with
$|2+3\lambda J|>512$. For $S=\{J\}$ and $\rho=r_J$, the quartic
approximation gives
\[
 \eta_J=J^2-(2+3\lambda J)\rho,
 \qquad
 \sup_n\operatorname{Lip}_{\eta_J}\bar g_n
       \le\frac2{|2+3\lambda J|}.
\]
We invert the reduced frequency map, whose slope at zero is
$-(2+3\lambda J)$. Thus the Lipschitz bound is less than $1/256$.
At this order the physical frequency is $\eta_J+Jc$. Since
$c'(0)=6\lambda$, its slope at zero is
$-(2+3\lambda J)+Jc'(0)=-2+3\lambda J$.

\emph{Cartesian preparation and integer gaps.}
At the origin, Theorems~\ref{thm:actual-initialization}
and~\ref{thm:actual-scalar}, \eqref{eq:seed-complete-Q} and
Proposition~\ref{prop:coord-one-loss} give the coordinate and scalar estimates
and the bounds on the normal field from $h^s$ to $h^{s-1}$
for the preparation through total weight six.

With no old angles, the momentum condition \eqref{eq:csinv-momentum}
reduces to $\ell J+\sum_a\sigma_a n_a=0$, with $n_a\ne J$.
Cancel opposite signs at a common index and omit the null tuple.
The equations to be solved involve at most two remaining normal
factors. The calculation for $k=0$ in the proof of
Proposition~\ref{prop:csinv-arithmetic} thus gives
\[
 \left|\ell J^2+\sum_a\sigma_a n_a^2\right|
 \ge
 \begin{cases}
  2 & \text{if }|\ell|\le6,\\
  2|\ell| & \text{if }|\ell|\ge7.
 \end{cases}
\]
The first bound suffices for the Cartesian preparation, which excludes
no parameters. We shall use both bounds after passing to polar coordinates.

In scaled Birkhoff coordinates the BO Hamiltonian has no cubic term
and the perturbation starts at degree four, so $P_3=F_3=0$.
The quartic change $\{h_2,F_4\}$ has zero action projection since
each action monomial has zero quadratic divisor. Thus the Lie flows
preserve the quartic action coefficients. For a fixed preparation map,
the transported multiples of $\alpha-M$ contribute zero to the reduced
frequencies and their derivatives along the momentum graph
(Lemma~\ref{lem:ph-physical-reduced} and the calculation following
Lemma~\ref{lem:ph-transported-quotient}).

\emph{Prepared frequencies on the momentum graph.}
As in Subsection~\ref{sec:physical-preparation}, let $P$ be the
bounded extension of $H^{\rm prep}-h_2$ from
$\mathcal A_0\cap h^{1/2}$ to the Wiener product and
$a_P$ the spatial mean of its principal Hessian symbol.
Form $d_n(P)=n(P''[e_{-n},e_n]-a_P)$ at fixed $\alpha_{\rm old}$.
At $w=0$, average $d_n(P)$, $H^{\rm prep}$ and $a_P$ over the
selected phase to obtain $D_n$, $h$ and $a_{\rm pr}$, respectively.
Only powers $(uv)^k=r^k$ survive, with $r$ and $\alpha_{\rm old}$
still independent. By
Corollary~\ref{cor:global-diagonal}, the family $(D_n)_{n\ne J}$
is bounded and holomorphic with values in $\ell^\infty$ on a
fixed smaller bidisk in $(r,\alpha_{\rm old})$. On the physical
section $r=\alpha_{\rm old}=\rho$, Lemma~\ref{lem:ph-physical-reduced}
identifies the mean frequency correction of mode $n$ with
$D_n(\rho,\rho)$. This correction vanishes at $\rho=0$ and has
the linear coefficient in \eqref{eq:canonical-seed-normal}.
By \eqref{eq:ph-future} and Cauchy's estimate, uniformly in $n\ne J$,
\[
 \frac{d}{d\rho}D_n(\rho,\rho)
 =(\partial_r+\partial_{\alpha_{\rm old}})D_n(\rho,\rho)
 =-2\frac{\min(n,J)}{J}+O_J(\rho).
\]
By \eqref{eq:ph-reduced-vector},
$F_J(\rho)=J(h_r-a_{\rm pr})(\rho,\rho)$ is the reduced selected
frequency, with $h_r$ taken at fixed $\alpha_{\rm old}$. Thus
$F_J(0)=J^2$, and \eqref{eq:canonical-seed-tangent} and
\eqref{eq:ph-self} give $F_J'(\rho)=-(2+3\lambda J)+O_J(\rho)$
near zero.

\emph{Estimates at entry.}
Introduce polar coordinates with $\rho=a^2p$, $p\in[1,2]$, using the
scales of Corollary~\ref{cor:prep-opening-scales}.
In the Cartesian domain of Theorem~\ref{thm:prep-finite},
fix the normal radius of the larger domains, the ratios of the action and central radii
to $A$, and the angular margins as in the proof of
Theorem~\ref{thm:cs-enlargement}. Take
$\gamma_{\rm sc}=\gamma_{\rm ent}\in(0,1]$ and fix the inner thresholds
and $\kappa$ by \eqref{eq:iter-geometric-gamma}.

In the estimates of Proposition~\ref{prop:restart-ordinary-entry}
and Lemma~\ref{lem:restart-primitive-entry}, the old parameter space
is a point, the incoming defect vanishes and
$d_a=a^{-2}|\rho-\rho'|=|p-p'|$ by \eqref{eq:restart-parameter-norm}.
A scalar harmonic of zero spatial charge satisfies $\ell J=0$,
hence $\ell=0$. The scalar test therefore retains all of $[1,2]$.
Both centered shear generators vanish, so the entry shears are the
identity. At every step the diagonal corrections have zero spatial
charge and are therefore constant in the angle. Their zero-mean
primitives vanish.
The projection $\mathcal P_M$ in \eqref{eq:iter-mass-projection}
gives the reduced frequencies computed above.
For the initial normal form $N_0$ and remainder $R_0=H_0-N_0$,
\eqref{eq:restart-repaired-entry} gives
\[
 \mathcal E^\kappa_{r_0}(R_0)+\mathcal E^\kappa_{8r_0}(R_0)
 \le C_Jr_0 .
\]
At fixed $J$, Proposition~\ref{prop:restart-ordinary-entry} and
the entry estimates in the proof of Theorem~\ref{thm:cs-enlargement}
bound $O_0,M_0,S_0$ uniformly for small $r_0$. The estimate at $8r_0$
bounds $M_0^{\rm hi}$. As in Corollary~\ref{cor:iter-majorants},
use the factor $(4/3)^3\exp(1)$ in \eqref{eq:iter-high-M} to fix
$M_{\rm hi}$. Choose $C'_J\ge\max\{1,C_J,16CM_{\rm hi}\}$ and set
$\epsilon_0=C'_Jr_0$. Take $r_0$ sufficiently small for the amplitude
estimates in the proof of Theorem~\ref{thm:cs-enlargement} at $t=J$.
In particular, $\sum_\nu C_\nu^2\epsilon_\nu\le1$ and
\eqref{eq:closure-q} give the required product bound through any
finite number of completed steps.
The \hyperlink{bo-first-exit}{first-exit estimate} following
\eqref{eq:cs-opening-cost-dictionary} applies
with $\mathfrak D_A\epsilon_0=O_J(r_0^{1/7})$.

\emph{All labels pass the divisor tests.}
At the first full test the change in the means from their entry
values is zero. At any subsequent test, including the terminal test
of each step, suppose all preceding tests retained $[1,2]$.
Using only the analytic estimates through the preceding operations,
Lemma~\ref{lem:iter-batch-primitives} bounds the cumulative change
in the tangential and normal means in the weighted Lipschitz norm
in $p$ by
\[
 C_J\epsilon_0(1+|\log\epsilon_0|)^{P'} .
\]

The quartic shifts are $O_J(a^2)$. Integrating the $O_J(\rho)$
derivative errors of the prepared means from zero gives $O_J(a^4)$
remainders uniformly in $n$. Adding the supremum bound on the
cumulative change, we see that the shift of the selected frequency
from $J^2$ and the mean corrections to the normal frequencies all
have magnitude below $1/128$ for sufficiently small $a$, uniformly
over the tests.

With at most two remaining normal factors, the correction to the
integer divisor has magnitude at most $(|\ell|+2)/128$. The two
gap bounds therefore give a divisor of magnitude at least
$2-8/128>1$ for $|\ell|\le6$ and at least
$2|\ell|-(|\ell|+2)/128>1$ for $|\ell|\ge7$.
Every threshold is at most one, so the current test also retains
$[1,2]$. This proves $E_1=[1,2]$ by induction.

\emph{Bounds for the reduced frequency charts.}
Divide the cumulative bound by $\kappa$ to estimate the Lipschitz
seminorm of the changes in $p$, then by $a^2$ to obtain the seminorm
in $\rho$. On $[a^2,2a^2]$ the derivative errors of
$F_J(\rho)$ and $D_n(\rho,\rho)$ are $O_J(a^2)$. Hence each
secant slope of the current means in $\rho$ differs
from its quartic value by at most
\[
 \zeta_J=C_J\bigl(a^2+\kappa^{-1}a^{-2}\epsilon_0
                  (1+|\log\epsilon_0|)^{P'}\bigr).
\]
Since $a=r_0^{3/7}$ and $\epsilon_0/a^2=C'_Jr_0^{1/7}$,
$\zeta_J$ tends to zero at fixed $J$ and $\kappa$. The absolute
secant slopes of the reduced tangential frequency in $p$ lie between
$a^2(|2+3\lambda J|-\zeta_J)$ and $a^2(|2+3\lambda J|+\zeta_J)$.
For each remaining normal mode the mean frequency correction has
Lipschitz constant at most $2+\zeta_J$ in $\rho$. Choose $a$ small
enough that $64(2+\zeta_J)<|2+3\lambda J|-\zeta_J$.

Dividing the normal Lipschitz bound in $\rho$ by the lower bound
for the absolute tangential slope in $\rho$ gives the estimate in
reduced frequency coordinates. Thus at every finite step we have
the two-sided chart bounds above and may take
\[
 B_1\le\frac1{128}<\frac1{64},\qquad
 L_1\le\frac{2+\zeta_J}{|2+3\lambda J|-\zeta_J}<\frac1{64}.
\]
By Lemma~\ref{lem:iter-batch-primitives}, the reduced frequencies
and the normal means converge uniformly. Passing to the limit for
each pair of labels preserves all these bounds.

\emph{Verification of the completed stage.}
The initial chart sends the origin to zero. At fixed $J$, its
restriction to the one-mode section has $H^s$ norm $O_J(a)$. The argument for
\eqref{eq:cs-embedding-comparison}, with zero initial profile and
zero incoming defect, bounds the completed embedding by
$C_J[a+(\epsilon_0/A)(1+|\log\epsilon_0|)^P]$ uniformly in $p$
and the real angle. Since $A\asymp_J a^2$ and
$\epsilon_0/A=O_J(r_0^{1/7})$, this bound tends to zero even
with the logarithmic factor.

At fixed amplitude, Lemma~\ref{lem:cs-higher-sobolev} gives the
angular and spatial margins for the partial forward and inverse maps.
Equations~\eqref{eq:cs-phase-step}--\eqref{eq:cs-phase-sum} and the
composition argument in Subsection~\ref{subsec:cs-physical-comparison}
give uniform convergence of the accumulated phases on the common
real tube and the smaller weighted Wiener product.
As in the proof of Theorem~\ref{thm:cs-enlargement}, the embeddings
and their angle derivatives converge uniformly on a smaller strip.
The physical frequencies, including the common transport, converge
uniformly in the labels.
Passing to the \hyperlink{finite-invariance}{limit} in
\eqref{eq:cs-physical-defect} gives invariance in $H^{s-2}_0$.
Lemma~\ref{lem:cs-physical-inverse} gives injectivity of the limiting
inner map, and composition with the finite chart preserves injectivity
in the angle as in Subsection~\ref{subsec:cs-physical-comparison}.

On the reserved domains, Proposition~\ref{prop:global-scalar-pullback}
and Corollary~\ref{cor:gen-ordinary-initialization} give the scalar
and field bounds after preparation. Theorem~\ref{thm:gen-dispersion-history}
controls the dispersion integrals, and \eqref{eq:global-to-exponential}--\eqref{eq:global-ideal}
give the localized estimates on the weighted Wiener domain. The multiplier
$b=a_R$ in \eqref{eq:iter-mass-projection} is computed at $w=0$ and
is independent of the normal variables at insertion, so $L(b)=0$
in the notation of Lemma~\ref{lem:ph-transported-quotient}.
Preparation and projection give only finitely many initial components.
With $a$ fixed, these bounds and Cauchy's estimates on the smaller
entrance products give finite sums for the components and their
unscaled $\alpha$-derivatives at $N=0$, including the normalized
derivatives through orders $m+1$ and $m$, respectively.
Lemma~\ref{lem:uniform-companions} and
Proposition~\ref{prop:uniform-labelled-history} give the common
domains and uniform bounds for the finite compositions and Hamiltonian
components at each $N$. By Lemma~\ref{lem:cs-fixed-defect}, the defects
tend to zero on the fixed domain. This verifies Definition~\ref{def:cs-stage}.
\end{proof}

\emph{Example (the restriction on the number of normal factors).}
For $t=J$, with $v$ the negative coordinate of the selected pair,
the monomial $v^2w_{3J}^{\,2}w_{-4J}$ has momentum
$(-2+6-4)J=0$ and quadratic divisor $(-2+18-16)J^2=0$.
Although its total degree is five, it has three remaining normal
factors. Thus the projection \eqref{eq:prep-jet-range} omits it
and, if present, it belongs to the higher-order remainder.


\subsection{Repeated enlargement for the BO Hamiltonian}
\label{subsec:actual-realization}

\begin{theorem}[Verification of the finite-stage hypotheses for BO]
\label{thm:actual-realization}
Let $f$ be real analytic on an interval $I_f$ about zero with
$f(u)=a_4u^4/4+O(u^5)$, and fix $s>5/2$ and $\varepsilon\in\mathbb R$
with $\varepsilon a_4\ne0$. For every sufficiently small open
neighborhood $U$ of zero in $H^s_0$, there is a class of admissible
completed stages for \eqref{eq:main-bo} satisfying items~1--3 of
Theorem~\ref{thm:outer-closure} with physical images in $U$.
The initial family of invariant circles can be arbitrarily small, with
$E_1=[1,2]$. At each stage one may prescribe a lower bound on the new
site and a positive upper bound on its scale. Each enlargement can meet
the prescribed bounds on the loss of measure and the changes in the
embedding and inherited physical frequencies.

Write $E_m$, $K_m$ and $\nu^{(m)}$ for the label set, physical
embedding and physical frequency map at stage $m$.
The same enlargement from $m$ to $m+1$ sites gives a constant
$b_{m+1}^{\rm lock}>0$ such that
\[
 |\xi\cdot\nu^{(m+1)}(p)|\ge b_{m+1}^{\rm lock}
 \qquad(p\in E_{m+1},\ \xi\in\mathcal F_{m+1}),
\]
where $j_{1:m+1}=(j_1,\ldots,j_{m+1})$ and
\[
 \mathcal F_{m+1}=
 \{0\ne\xi\in\Z^{m+1}:|\xi|_1\le m+1,\ \xi\cdot j_{1:m+1}=0\}.
\]
Constants may depend on the stage and on $\varepsilon a_4$.
\end{theorem}

\begin{proof}
\emph{Item~1. Stage data and the first circle.}
The initial chart in the proof of Lemma~\ref{lem:canonical-seed}
gives $H\circ\Psi-h_2=Q=B_4+\varepsilon\langle f(\Psi)\rangle$
on smooth real data. By \eqref{eq:seed-BO-ideal}--\eqref{eq:seed-complete-Q}
and the estimates following them, $Q$ extends holomorphically to a
small $\cA_0$ ball, with a uniform scalar bound there and the
required gradient and Hessian bounds on the weighted Wiener domain.
Initially $Q$ is independent of the central parameter and its mixed
Hessian has principal symbol $\varepsilon f''(\Psi(v))$.
Proposition~\ref{prop:coord-one-loss} gives the normal field bounds
from $h^s$ to $h^{s-1}$ and from $h^{s-1}$ to $h^{s-2}$.

Choose the initial complex Wiener ball $B_0(r_{\rm im})$ with
$0<r_{\rm im}<\min\{r_{\mathrm B},r_f,r_{f''}\}$ as in
Theorem~\ref{thm:actual-initialization}. At each completed stage the
\hyperlink{bo-finite-images}{domain inclusions} in
Subsection~\ref{subsec:finite-invariance} give
$\chi_N(\mathcal D)\subset B_0(r_{\rm im})$ before the next site is chosen. Thus Proposition~\ref{prop:history-local-diagonal} applies
to both $f$ and $f''$.

Since $f^{(4)}(0)=6a_4$, choose a closed interval $I\subset I_f$
with $0\in\operatorname{int}I$ and $|f^{(4)}-6a_4|\le3|a_4|$ on $I$.
By Sobolev embedding, for $U$ sufficiently small every $u\in U$
takes values in $\operatorname{int}I$. The physical
field is continuous from $U$ to $H^{s-2}_0$ by the estimates following
\eqref{eq:cs-physical-defect}. Consider the stages generated by the
construction with image in $U$ and $B,L<1/32$. Definition~\ref{def:cs-stage}
gives the required regularity, injectivity in the angles and invariance.
Remark~\ref{rem:uniform-mu} gives the sign bound for all sufficiently
large $N$ at each stage.
Lemma~\ref{lem:canonical-seed} gives $E_1=[1,2]$ and $B_1,L_1<1/64$.
After fixing $j_1$ above the prescribed bound, we can make both
$a^{(1)}$ and $\sup_{p,\theta}\|K_1(p,\theta)\|_{H^s}$ arbitrarily small.

\emph{Items~2 and~3. Enlargement and divisor bounds on the same set.}
Fix $T,a_{\max}>0$, tolerances $e,q>0$ for the embedding and inherited
physical frequencies, and a relative measure loss $\delta\in(0,1)$.
Since $\mathcal K_m=K_m(E_m\times\T^m)$ is compact in $U$ and
$B,L<1/32$, the following tolerances are positive.
\[
 e'=\min\{e,\tfrac12\operatorname{dist}_{H^s}(\mathcal K_m,H^s_0\setminus U)\},
 \quad \Delta_B=\tfrac12(1/32-B),\quad \Delta_L=\tfrac12(1/32-L).
\]
Take $\tau_0>m$ and $\tau_{m+1}=\tau>m+1$ in
Lemma~\ref{lem:cs-uniform-exclusion}. Apply
Theorem~\ref{thm:cs-enlargement} with $e',q,\Delta_B,\Delta_L$
and relative loss $\delta$. Follow Table~\ref{tab:enlargement-order}
through the choice of $j_{m+1}>\max\{T,j_m\}$.

With this site fixed, take $M=m+1$ and prescribe the finite set
$\mathcal F_{m+1}$ in the statement. Choose $\gamma_{\rm ent},\gamma_*$
within the allocated measure bounds. If $\mathcal F_{m+1}\ne\varnothing$, set
$\beta=\beta_{\mathcal F_{m+1}}=\gamma_{\rm ent}(1+M)^{-\tau_{m+1}}$
and require $\delta_{\rm mean}\le\beta/(4M)$.
Choose $0<a^{(m+1)}\le a_{\max}$ to meet all bounds, then select
one sufficiently late stopping index of the old stage.

Theorem~\ref{thm:cs-enlargement} retains all old sites and scales and gives
$E_{m+1}\subset E_m\times[1,2]$ with $|E_{m+1}|\ge(1-\delta)|E_m|$.
With $\pi$ as in that theorem, we have on $E_{m+1}$
\[
 \|K_{m+1}-K_m\circ\pi\|_{C^0(H^s)}<e'\le e,
 \qquad
 \|\nu^{(m+1)}_{1:m}-\nu^{(m)}\circ\pi\|_{C^0}<q .
\]
The first bound keeps the image of $K_{m+1}$ in $U$.
Since $B^+\le B+\Delta_B<1/32$ and $L^+\le L+\Delta_L<1/32$,
the new stage belongs to the same class.

If $\mathcal F_{m+1}\ne\varnothing$, the common transport cancels
in each divisor since $\xi\cdot j_{1:m+1}=0$.
By Theorem~\ref{thm:cs-enlargement} and \eqref{eq:cs-completed-block},
$|\xi\cdot\nu^{(m+1)}(p)|\ge\beta/2$ for every $p\in E_{m+1}$
and $\xi\in\mathcal F_{m+1}$. Take $b_{m+1}^{\rm lock}=\beta/2$
in this case and $b_{m+1}^{\rm lock}=1$ otherwise.
\end{proof}


\clearpage
\part{The infinite-dimensional limit and~the~choice~of~mean}
\section{Compatible parameters and resonances in the limit}
\label{sec:parameters-resonances}

A sequence of labels is \emph{compatible} if its projection at each stage
belongs to the retained set at that stage. For the stages supplied by
Theorem~\ref{thm:actual-realization}, we choose summable upper bounds
on the relative losses of measure, each less than one.
By Theorem~\ref{thm:outer-product}, the set $E_\infty$ of compatible
sequences is then compact and has positive product measure.

The frequency tolerances in Lemma~\ref{lem:outer-locks} ensure that
at each $p\in E_\infty$ the only resonance of zero spatial charge
in the limit is the zero vector. Thus spatial charge embeds the
resonance group in $\mathbb Z$. In Subsection~\ref{sec:outer-assembly}
we use Corollary~\ref{cor:outer-common-type} to choose a compact subset
$E\subseteq E_\infty$ of positive measure on which this group is constant.

\subsection{Product measure of the compatible parameter set}
\label{sec:outer-parameters}

Let $d_0\ge0$ be the number of initial sites and let
$E_0\subseteq\mathbb R^{d_0}$ be a compact set of labels of positive
Lebesgue measure. At stage $m\ge0$ there are $N_m=d_0+m$ sites.
Write
\[
 P_m=E_0\times[1,2]^m,\qquad
 P_\infty=E_0\times[1,2]^{\mathbb N},
\]
with product probability measures $\mu_m$ and $\mu_\infty$, respectively.
We use normalized Lebesgue measure on $E_0$ and Lebesgue measure on
each copy of $[1,2]$. Thus $\mu_m(A)=|A|/|E_0|$ for measurable $A\subseteq P_m$.
For $p=(\xi,p_{d_0+1},p_{d_0+2},\ldots)\in P_\infty$, write
$\pi_m p=(\xi,p_{d_0+1},\ldots,p_{N_m})$, with $\pi_0p=\xi$.
Use the same projection on $P_n$ for $n\ge m$.

\Needspace{6\baselineskip}
\begin{theorem}[Positive product measure of $E_\infty$]
\label{thm:outer-product}
Suppose the labels retained at each stage $m\ge1$ form a compact set
$E_m\subseteq E_{m-1}\times[1,2]$ with
\[
 \mu_m\bigl((E_{m-1}\times[1,2])\setminus E_m\bigr)
 \le\delta_m\mu_{m-1}(E_{m-1}),
 \qquad 0\le\delta_m<1,\quad \sum_m\delta_m<\infty.
\]
Then $E_\infty=\bigcap_{m\ge1}\pi_m^{-1}(E_m)$ is compact and
\[
 \mu_\infty(E_\infty)
 \ge\prod_{m\ge1}(1-\delta_m)>0.
\]
\end{theorem}

\begin{proof}
The cylinders $\pi_m^{-1}(E_m)$ are nested and compact in the product
topology. Each has measure $\mu_m(E_m)$ since its tail coordinates
are unrestricted. Starting with $\mu_0(E_0)=1$, the loss bound gives
$\mu_m(E_m)\ge\prod_{i=1}^m(1-\delta_i)$. Continuity of measure from
above gives the inequality for $E_\infty$. The product is positive
since every $\delta_i<1$ and $-\log(1-\delta_i)\le2\delta_i$ for all
sufficiently large $i$.
\end{proof}

In general $\pi_m(E_\infty)\subseteq E_m$. The inclusion can be strict,
since a label retained at stage $m$ may have no extension that survives
all later stages.

In the BO construction $d_0=0$, so $N_m=m$, $E_0=\mathbb R^0$ has unit
mass and $\mu_\infty=\mu$. Lemma~\ref{lem:canonical-seed} gives
$E_1=[1,2]$ for the first invariant circle, so we take $\delta_1=0$.
For $m\ge2$ we choose summable bounds $0<\delta_m<1$.
Theorem~\ref{thm:cs-enlargement} gives the required measure estimate
at each enlargement in the original labels.

\subsection{Divisor bounds for indices of zero spatial charge}
\label{sec:outer-locks}

Fix the initial integer sites $j_1,\ldots,j_{d_0}$. At stage $m\ge1$
we add an integer site $j_{N_m}$. Each choice is independent of the
labels and remains fixed at all later stages. Write
$j^{(m)}=(j_1,\ldots,j_{N_m})$.

Let $\mathbb Z^{(\mathbb N)}$ denote the group of finitely supported
integer sequences. The spatial charge of $k\in\mathbb Z^{(\mathbb N)}$
is $\operatorname{ch}(k)=\sum_i k_i j_i$. We extend finite vectors by
zeros, so $\operatorname{ch}(k)=k\cdot j^{(m)}$ for $k\in\mathbb Z^{N_m}$.
For $m\ge1$, set
\[
 \mathcal F_m=
 \left\{0\ne k\in\mathbb Z^{N_m}:
    |k|_1\le m,\quad k\cdot j^{(m)}=0\right\}.
\]

\begin{lemma}[Persistence of divisor bounds at subsequent stages]
\label{lem:outer-locks}
Let $E_m$ be as in Theorem~\ref{thm:outer-product}. For each $m\ge1$,
let $\nu^{(m)}:E_m\to\mathbb R^{N_m}$ be the physical frequency map
at the end of stage $m$. Fix numbers $b_m^{\rm lock}>0$ for $m\ge1$
and suppose that $|k\cdot\nu^{(m)}(p)|\ge b_m^{\rm lock}$ for every
$p\in E_m$ and $k\in\mathcal F_m$.
For $n\ge2$, assume that the change in the first
$N_{n-1}$ frequencies, measured in the original labels, satisfies
\[
 \sup_{E_n}
 \left|\nu^{(n)}_{1:N_{n-1}}
       -\nu^{(n-1)}\circ\pi_{n-1}\right|_\infty
 \le q_n,\qquad
 0\le q_n\le2^{-n-2}\min_{1\le m<n}\frac{b_m^{\rm lock}}{m}.
\]
For each fixed $i$, the functions $\nu_i^{(n)}\circ\pi_n$ with $n\ge1$
and $N_n\ge i$ converge uniformly on $E_\infty$ to a function
$\nu_i^\infty$. The limiting frequency sequence
$\nu^\infty=(\nu_i^\infty)_{i\ge1}$ satisfies
\[
 \inf_{p\in E_\infty}|k\cdot\nu^\infty(p)|\ge b_m^{\rm lock}/2
 \qquad (m\ge1,\ k\in\mathcal F_m).
\]
Consequently, if $0\ne k\in\mathbb Z^{(\mathbb N)}$ and
$\operatorname{ch}(k)=0$, then $k\cdot\nu^\infty(p)\ne0$ for all $p\in E_\infty$.
\end{lemma}

\begin{proof}
Fix $m\ge1$. For $p\in E_\infty$ and $n>m$, we have $\pi_n p\in E_n$
and $\pi_{n-1}(\pi_n p)=\pi_{n-1}p$. We can therefore sum the
successive frequency differences at these projections, restricting
each difference to the first $N_m$ components. Since the minimum in
the bound for $q_n$ includes the index $m$, for $\ell>s\ge m$ we obtain
\[
 \sup_{p\in E_\infty}
 \left|\nu^{(\ell)}_{1:N_m}(\pi_\ell p)
       -\nu^{(s)}_{1:N_m}(\pi_s p)\right|_\infty
 \le\sum_{n=s+1}^{\ell}q_n
 \le 2^{-s-2}\frac{b_m^{\rm lock}}{m}.
\]
Thus each fixed coordinate converges uniformly on $E_\infty$.

Taking $s=m$ and letting $\ell\to\infty$, we obtain for $p\in E_\infty$ and $k\in\mathcal F_m$
\[
 \big|k\cdot\nu^\infty(p)-k\cdot\nu^{(m)}(\pi_m p)\big|
 \le |k|_1\,2^{-m-2}\frac{b_m^{\rm lock}}{m}
 \le 2^{-m-2}b_m^{\rm lock}.
\]
Since $\pi_m p\in E_m$ and $2^{-m-2}<1/2$, subtracting this error
from the stage-$m$ bound gives the claimed estimate.

Finally, let $0\ne k\in\mathbb Z^{(\mathbb N)}$ have zero spatial charge.
Choose $m$ with $N_m\ge\max\operatorname{supp}k$ and $m\ge|k|_1$.
The restriction of $k$ to the first $N_m$ coordinates then belongs to
$\mathcal F_m$, so the estimate applies to $k$.
\end{proof}

In the BO construction $\mathcal F_1=\varnothing$ since $j_1>0$.
We take $b_m^{\rm lock}=1$ whenever $\mathcal F_m$ is empty.
At each enlargement, Theorem~\ref{thm:actual-realization} gives
the divisor bounds for the completed physical frequencies on the
same set $E_m$ as the embedding and frequency estimates.
Before stage $n\ge2$ we already know $b_m^{\rm lock}$ for every $m<n$.
We can therefore prescribe $q_n>0$ satisfying Lemma~\ref{lem:outer-locks}
when we apply Theorem~\ref{thm:cs-enlargement}.

\subsection{The resonance group and minimal invariant subtori}
\label{sec:outer-resonance}

For a real frequency sequence $\nu$, define its resonance group by
\[
 \mathcal R(\nu)=\{k\in\mathbb Z^{(\mathbb N)}:k\cdot\nu=0\}.
\]
By Lemma~\ref{lem:outer-locks}, the charge homomorphism is injective
on $\mathcal R(\nu^\infty(p))$ for every $p\in E_\infty$.
We call a nonzero integer vector \emph{primitive} if the greatest
common divisor of its nonzero entries is one.

\begin{lemma}[The resonance group has rank at most one]
\label{lem:outer-resonance}
If
\[
 \mathcal R(\nu)\cap\ker(\operatorname{ch})=\{0\},
\]
then either $\mathcal R(\nu)=\{0\}$ or
$\mathcal R(\nu)=\mathbb Z k_*$ for a unique primitive generator
$k_*$ with $\operatorname{ch}(k_*)>0$.
\end{lemma}

\begin{proof}
The charge homomorphism identifies $\mathcal R(\nu)$ with a subgroup
of $\mathbb Z$. If the image is zero, so is $\mathcal R(\nu)$.
Otherwise let $q$ be the least positive charge in the image.
The image is $q\mathbb Z$, so the unique
resonance $k_*$ of charge $q$ generates $\mathcal R(\nu)$. If
$k_*=rk$ for an integer $r>1$ and $k\in\mathbb Z^{(\mathbb N)}$,
then $k\cdot\nu=0$ and $0<\operatorname{ch}(k)=q/r<q$, a contradiction.
Hence $k_*$ is primitive.
\end{proof}

Baroni \cite[Theorem~A and Proposition~2.13]{Baroni} characterizes
minimality for Kronecker flows on the infinite torus and gives a normal
form when the resonance group has positive finite rank.
In the rank-one case we follow Bernier--Gr\'ebert--Robert
\cite[proof of Proposition~9.17, Step~2]{BGR}. We make a unimodular
change of finitely many angles and fix the first new angle at zero.

\begin{theorem}[Minimality on the full torus or on an invariant subtorus]
\label{thm:outer-minimal-subtorus}
Let $K:\mathbb T^{\mathbb N}\longrightarrow X$ be an embedding
and let $\nu\in\mathbb R^{\mathbb N}$. Suppose the flow $\Phi_t$ on
the image of $K$ satisfies $\Phi_t(K(\theta))=K(\theta+t\nu)$ for all
$\theta\in\mathbb T^{\mathbb N}$ and $t\in\mathbb R$. Assume
$\mathcal R(\nu)\cap\ker(\operatorname{ch})=\{0\}$.
If $\mathcal R(\nu)=\{0\}$, then $\nu$ is rationally independent
and $\Phi_t$ is minimal on $K(\mathbb T^{\mathbb N})$.

If $\mathcal R(\nu)=\mathbb Z k_*$ with $k_*$ primitive, choose
$A=U\oplus I$ with first row $k_*$, where $U$ is a finite unimodular
matrix. In the coordinates $\phi=A\theta$ we have $\phi_1=k_*\cdot\theta$.
Thus $A$ maps the subtorus
\[
 H_{k_*}=\{\theta\in\mathbb T^{\mathbb N}:k_*\cdot\theta=0\pmod{2\pi}\}
\]
onto $\{0\}\times\mathbb T^{\mathbb N}$. Index the remaining angles by
$\mathbb N$ and write $A\nu=(0,\eta)$. Then $\eta$ is rationally
independent and $\iota_0(\psi)=A^{-1}(0,\psi)$ parametrizes $H_{k_*}$.
The embedding $K\circ\iota_0$ conjugates
the minimal flow $\psi\mapsto\psi+t\eta$ on $\mathbb T^{\mathbb N}$
to $\Phi_t$ on $K(H_{k_*})$.
\end{theorem}

\begin{proof}
If $\mathcal R(\nu)=\{0\}$, no finite subvector admits a nonzero
integer relation, since it would extend by zeros. By the continuous-time
Kronecker criterion every orbit projects densely onto each finite
coordinate torus. Density in the product follows from the cylinder basis.

Otherwise Lemma~\ref{lem:outer-resonance} gives
$\mathcal R(\nu)=\mathbb Z k_*$. Choose $M$ so that
$\operatorname{supp} k_*\subset\{1,\ldots,M\}$. Since $k_*$
is primitive, its first $M$ entries form the first row of some
$U\in GL(M,\mathbb Z)$. Thus $A=U\oplus I$ defines a torus automorphism
and $(A\nu)_1=k_*\cdot\nu=0$.

Suppose $v\in\mathbb Z^{(\mathbb N)}$ satisfies $v\cdot\eta=0$ and put
$z=(0,v)$. Since $A^T$ acts as the identity outside the first $M$
coordinates, $A^Tz$ is a finitely supported integer vector.
The identity $(A^Tz)\cdot\nu=z\cdot A\nu=0$ gives
$A^Tz=nk_*=nA^Te_1$ for some $n\in\mathbb Z$. Thus $z=ne_1$,
and its first coordinate gives $n=0$. Hence $v=0$, proving rational
independence of $\eta$. As in the first case, every orbit of the
translation flow with frequency $\eta$ projects densely onto each
finite coordinate torus and is therefore dense in the product.

\Needspace{7\baselineskip}
For $s\in\mathbb T$, the map $\iota_s(\psi)=A^{-1}(s,\psi)$
parametrizes the coset $k_*\cdot\theta=s$ of $H_{k_*}$. The identity
\[
 \iota_s(\psi+t\eta)=\iota_s(\psi)+t\nu
\]
shows that $K\circ\iota_s$ conjugates the translation flow
$\psi\mapsto\psi+t\eta$ to $\Phi_t$ on the image of this coset.
In particular, the angular orbit through $\theta_0$ is dense in
$\theta_0+H_{k_*}$, the coset with $s=k_*\cdot\theta_0$.
Taking $s=0$ proves the claim.
\end{proof}

\Needspace{10\baselineskip}
In Subsection~\ref{sec:outer-assembly} we construct a continuous family
of embeddings. In the rank-one case we can use the same change of
angles throughout the family if we first restrict the parameters to
a set on which the resonance group is constant.

\begin{corollary}[A common resonance group on a set of positive measure]
\label{cor:outer-common-type}
Let $E_\infty\subseteq P_\infty$ be compact with $\mu_\infty(E_\infty)>0$,
and let $\nu:E_\infty\to\mathbb R^{\mathbb N}$ have continuous coordinates.
For each $p\in E_\infty$, assume that $K_p$, $\nu(p)$ and the flow on
$K_p(\mathbb T^{\mathbb N})$ satisfy the hypotheses of
Theorem~\ref{thm:outer-minimal-subtorus} with the same site sequence $j$.
There is a compact set $E\subseteq E_\infty$ of positive measure on which
the resonance group is constant. If it is trivial, the flow is minimal
on $K_p(\mathbb T^{\mathbb N})$ for every $p\in E$. If it is
$\mathbb Z k_*$ with $k_*$ primitive, the flow is minimal on
$K_p(H_{k_*})$ for every $p\in E$. In this case a single unimodular
change of finitely many angles identifies $H_{k_*}$ with the slice
$\phi_1=0$ for all $p\in E$.
\end{corollary}

\begin{proof}
For each primitive $k\in\mathbb Z^{(\mathbb N)}$ with
$\operatorname{ch}(k)>0$, put
$C_k=\{p\in E_\infty:k\cdot\nu(p)=0\}$. This set is closed because
$k$ has finite support and each coordinate of $\nu$ is continuous.
For $p\in C_k$, Lemma~\ref{lem:outer-resonance} gives $k=rk_*$ with
$\operatorname{ch}(k_*)>0$ and $r$ a positive integer. Primitivity
of $k$ gives $r=1$. Thus $C_k=\{p\in E_\infty:\mathcal R(\nu(p))=\mathbb Z k\}$.
By uniqueness of the primitive generator of positive charge, these sets
are disjoint and cover all resonant parameters. There are only countably
many such $k$, since each is the extension by zeros of a vector in
$\mathbb Z^M$ for some $M\ge1$.

If some $C_k$ has positive measure, take $E=C_k$, which is compact.
The generator is the same for every $p\in E$, so we can use a single
unimodular completion of $k$ in Theorem~\ref{thm:outer-minimal-subtorus}.

If every $C_k$ has measure zero, the Borel set
$E_\infty\setminus\bigcup_k C_k$ has full measure in $E_\infty$.
By inner regularity on the compact metric space $P_\infty$, this set
contains a compact subset $E$ of positive measure. The resonance group
is trivial throughout $E$.

Theorem~\ref{thm:outer-minimal-subtorus} gives minimality in both cases.
\end{proof}


\section{The limiting torus and the proof of the main theorem}
\label{sec:limiting-torus}

For BO we have $N_m=m$. We compare the maps
$(p,\theta)\mapsto K_m(\pi_m p,\theta_{1:m})$ on $E_\infty\times\T^\N$,
where $\theta_{1:m}=(\theta_1,\ldots,\theta_m)$. Summability of the successive
differences in the uniform $H^s$ norm gives a limit $K_\infty$. At stage
$m$, let $\sigma_m>0$ be the minimum distance between the images of
angles at least $2^{-m}$ apart, taken over all retained labels. To preserve injectivity, we keep the
total subsequent displacement of each point below $\sigma_m/2$.

For each $p\in E_\infty$ we call $K_\infty(p,\T^\N)$ the \emph{ambient torus}.
We show that the translation flow on this torus gives solutions of
\eqref{eq:main-bo}. In Subsection~\ref{sec:outer-assembly} we choose
a compact set $E\subseteq E_\infty$ of positive measure on which the
resonance group is constant. In rank one we restrict to the same subtorus
of the angle space for all $p\in E$ to obtain the dense orbits of
Theorem~\ref{thm:main}.

\subsection{Injectivity in the angle variables}
\label{sec:outer-embedding}

On $\mathbb T^{\mathbb N}$ and $\mathbb T^m$, respectively, use the metrics
\[
 d(\theta,\phi)=\sum_{j\ge1}2^{-j}
       |e^{i\theta_j}-e^{i\phi_j}|,
 \qquad
 d_m(\theta,\phi)=\sum_{j=1}^m2^{-j}
       |e^{i\theta_j}-e^{i\phi_j}|.
\]
The metric $d$ induces the product topology. For infinite sequences
we use $d_m$ for the distance between their first $m$ coordinates.
Then $0\le d(\theta,\phi)-d_m(\theta,\phi)\le 2^{1-m}$.

\begin{lemma}[A separation criterion for the limit of embeddings]
\label{lem:outer-separation}
Let $P$ be a nonempty compact parameter space and $X$ a Banach space.
For each $m$, let $K_m:P\times\mathbb T^m\to X$ be continuous and
suppose $K_m(p,\cdot)$ is injective for every $p$. To compare these maps
we identify $K_m$ with its pullback $(p,\theta)\mapsto K_m(p,\theta_{1:m})$
to $P\times\mathbb T^{\mathbb N}$. Write $\|\cdot\|_\infty$ for the
supremum norm on this common domain. Assume
\[
 \|K_m-K_{m-1}\|_\infty\le\epsilon_m \quad (m\ge2),
 \qquad \sum_{m\ge2}\epsilon_m<\infty.
\]
Then the pullbacks converge uniformly in $X$ on $P\times\T^\N$
to a continuous map $K$.
Let $\delta_m^\theta>0$ decrease to zero and define
\[
 \sigma_m=\inf_{\substack{p\in P,\ \theta,\phi\in\mathbb T^m\\
                         d_m(\theta,\phi)\ge\delta_m^\theta}}
             \|K_m(p,\theta)-K_m(p,\phi)\|_X,
 \qquad \inf\varnothing=+\infty.
\]
If
\[
             2\sum_{n>m}\epsilon_n<\sigma_m
             \quad\text{for every }m\ge1,
\]
then $K(p,\cdot)$ is a topological embedding of $\mathbb T^{\mathbb N}$
into $X$ for every $p\in P$.
\end{lemma}

\begin{proof}
By summability of the increments and completeness of $X$, the pullbacks
converge uniformly to a continuous map $K$ with
$\|K-K_m\|_\infty\le T_m:=\sum_{n>m}\epsilon_n$.
The set of triples defining $\sigma_m$ is compact. If it is nonempty,
injectivity of each $K_m(p,\cdot)$ gives $\sigma_m>0$.

Fix $p\in P$ and distinct $\theta,\phi\in\mathbb T^{\mathbb N}$. Since
$d_m(\theta,\phi)\uparrow d(\theta,\phi)>0$, we have
$d_m(\theta,\phi)\ge\delta_m^\theta$ for all sufficiently large $m$.
Fix one such $m$. Each of the two images moves by at most $T_m$
between stage $m$ and the limit. The triangle inequality gives
\[
 \|K(p,\theta)-K(p,\phi)\|_X
 \ge\sigma_m-2T_m>0.
\]
Since $\T^\N$ is compact and $X$ is Hausdorff, $K(p,\cdot)$ is a homeomorphism onto its image.
\end{proof}

To see why summability alone does not ensure injectivity, consider the
maps $K_m:\mathbb T^m\to\ell^2(\N;\C)$ given in the standard basis $(v_j)_{j\ge1}$ by
\[
 K_m(\theta)=2^{-m}e^{i\theta_1}v_1
                    +\sum_{j=2}^m2^{-j}e^{i\theta_j}v_j.
\]
Each $K_m$ embeds $\mathbb T^m$. For $m\ge2$, orthogonality of $v_1$ and
$v_m$ gives $\|K_m-K_{m-1}\|_\infty=\sqrt{2}\,2^{-m}$.
The limit $\sum_{j\ge2}2^{-j}e^{i\theta_j}v_j$ is independent of $\theta_1$.

\subsection{Invariance and dynamics on the limiting torus}
\label{subsec:outer-invariance}

Since $\partial_x|D|$ maps $H^s_0$ to $H^{s-2}_0$, we integrate the
equations along the finite-stage trajectories in $H^{s-2}_0$. We can
then pass to the limit without differentiating $K_\infty$ with respect
to the angles.

\subsubsection{The integral equation and uniqueness}

For BO, the next theorem uses the physical frequencies $\omega^{(m)}=\nu^{(m)}\circ\pi_m$ on
$E_\infty$. Each completed stage satisfies the invariance equation
exactly. More generally, the theorem allows a residual in the
invariance equation that tends uniformly to zero.

\begin{theorem}[Passage to the limit in the invariance equation]
\label{thm:outer-integral}
Let $X$ and $Y$ be Banach spaces with $X$ continuously embedded in $Y$.
Let $U\subset X$ be open, $F:U\to Y$ continuous and $P$ a nonempty compact parameter space.
Let $K_m:P\times\mathbb T^m\to U$ be continuous, with each
$K_m(p,\cdot)$ of class $C^1$ as a $Y$-valued map. Suppose that
$(p,\theta)\mapsto K_m(p,\theta_{1:m})$ converges uniformly in $X$
to a map $K:P\times\mathbb T^{\mathbb N}\to U$.
Let $\omega^{(m)}:P\to\mathbb R^m$ be continuous. For each fixed $j$,
suppose $\omega_j^{(m)}\to\omega_j$ uniformly on $P$ as $m\to\infty$,
and write $\omega(p)=(\omega_j(p))_{j\ge1}$. Define the residual
\[
 R_m=F\circ K_m-D_\theta K_m\,\omega^{(m)}
\]
and assume $\sup_{P\times\mathbb T^m}\|R_m(p,\theta)\|_Y\to0$.
Then for every $p\in P$, $\theta\in\mathbb T^{\mathbb N}$ and $t\in\mathbb R$,
\begin{equation}\label{eq:outer-integral-invariance}
 K(p,\theta+\omega(p)t)=K(p,\theta)
       +\int_0^tF(K(p,\theta+\omega(p)\tau))\,d\tau
       \quad\text{in }Y.
\end{equation}
Thus the curve $u(t)=K(p,\theta+t\omega(p))$ belongs to
$C^1(\mathbb R;Y)$ and satisfies $u'(t)=F(u(t))$.
\end{theorem}

\begin{proof}
For $p\in P$ and $\theta\in\mathbb T^{\mathbb N}$, put
$\Theta_m(t)=\theta_{1:m}+t\omega^{(m)}(p)$.
Suppressing the dependence on $p$, define the translations
\[
 \Phi_t^{(m)}\theta=(\Theta_m(t),\theta_{m+1},\theta_{m+2},\ldots),
 \qquad \Phi_t\theta=\theta+t\omega(p).
\]
Fix $T>0$. We have
\[
 \sup_{p,\theta,|t|\le T}d(\Phi_t^{(m)}\theta,\Phi_t\theta)
 \le\sum_{j\le m}2^{-j}
       \min\bigl(2,T\|\omega_j^{(m)}-\omega_j\|_{C^0(P)}\bigr)
                  +2\sum_{j>m}2^{-j}\longrightarrow0.
\]
For fixed $J$ and $m\ge J$, all terms with $j>J$ together
are bounded by $2^{1-J}$. The first $J$ terms tend to zero as $m\to\infty$.

As a uniform limit of continuous maps, $K$ is continuous. The maps
$K(p,\cdot)$ have a common modulus of continuity in the angles.
Indeed, for each $\epsilon>0$ the triples $(p,\alpha,\beta)$ for which
$\|K(p,\alpha)-K(p,\beta)\|_X\ge\epsilon$ form a compact set. If
this set is nonempty, $d(\alpha,\beta)$ has a positive minimum on it.

Set $u_m(t)=K_m(p,\Theta_m(t))$ and $u(t)=K(p,\Phi_t\theta)$. Then
\[
 \|u_m(t)-u(t)\|_X
 \le \|K_m-K\|_\infty
    +\|K(p,\Phi_t^{(m)}\theta)-K(p,\Phi_t\theta)\|_X .
\]
The first term tends to zero by hypothesis. The estimate for the
translations and the common modulus of continuity show that the second
tends to zero uniformly on $P\times\mathbb T^{\mathbb N}\times[-T,T]$.

The union of the images of $K$ and all the $K_m$ is compact in $U$.
Each image is compact, so it suffices to consider sequences
$x_j\in\operatorname{im}K_{m_j}$ with $m_j\to\infty$. Since
$\operatorname{dist}_X(x_j,\operatorname{im}K)\le\|K_{m_j}-K\|_\infty\to0$,
a subsequence converges to a point of $\operatorname{im}K$.
Uniform continuity of $F$ on this union gives $F(u_m)\to F(u)$ in $Y$
uniformly on the same domain.

Integrating along the trajectory $u_m$ gives
\[
 u_m(t)-u_m(0)=\int_0^t
 \bigl[F(u_m(\tau))-R_m(p,\Theta_m(\tau))\bigr]\,d\tau.
\]
The integral of the residual has $Y$-norm at most
$|t|\sup_{P\times\T^m}\|R_m\|_Y$, which tends to zero uniformly
for $|t|\le T$. Since
$X\hookrightarrow Y$, the endpoints converge in $Y$ as well.
Passing to the limit gives \eqref{eq:outer-integral-invariance}.
Continuity of the integrand gives $u'=F(u)$ in $Y$.
\end{proof}

\Needspace{13\baselineskip}
\begin{corollary}[Solutions on the limiting torus]
\label{cor:outer-bo-flow}
Let $s>5/2$, $X=H^s_0(\mathbb T;\mathbb R)$ and $Y=H^{s-2}_0$.
Fix $\varepsilon\in\R$ and let $f$ be real analytic on an open interval $I_f$ containing zero.
Choose an open ball $B$ about zero in $X$ small enough that each
$u\in B$ takes values in $I_f$. On $B$ define
\[
 F(u)=\partial_x\bigl(|D|u-u^2+\varepsilon f'(u)\bigr).
\]
With $U=B$ and this $F$, assume the hypotheses of
Theorem~\ref{thm:outer-integral} on $P$, the maps $K_m$ and $K$,
the frequencies and the residuals $R_m$. Assume also the hypotheses of
Lemma~\ref{lem:outer-separation} in $X$, including the separation inequality.
Write $K_p=K(p,\cdot)$. For every $p\in P$ and $\theta\in\T^\N$,
$u(t)=K_p(\theta+t\omega(p))$ solves the evolution equation in
\eqref{eq:main-bo} with $u(0)=K_p(\theta)$. It is the unique $I_f$-valued
solution with this initial value in $C^0(\mathbb R;H^s)\cap C^1(\mathbb R;H^{s-2})$.
Thus each embedded torus is invariant.
\end{corollary}

\begin{proof}
The separation inequality in Lemma~\ref{lem:outer-separation} ensures that
each $K_p$ is an embedding. The operator $\partial_x|D|$ is bounded
from $H^s$ to $H^{s-2}$.
Put $g(z)=-z^2+\varepsilon f'(z)$. By Sobolev embedding, all profiles
sufficiently close in $H^s$ to a given $u\in B$ take values in a common
compact subinterval of $I_f$. The Sobolev composition estimate therefore
makes $u\mapsto g(u)$ locally Lipschitz in $H^s$. Hence
$u\mapsto\partial_x g(u)$ is locally Lipschitz into $H^{s-1}$ and
$F:B\to H^{s-2}_0$ is continuous.
The map $t\mapsto\theta+t\omega(p)$ is continuous in the product topology,
so $u(t)=K_p(\theta+t\omega(p))$ depends continuously on $t$ in $H^s$.
Equation~\eqref{eq:outer-integral-invariance} gives $u'(t)=F(u(t))$
in $H^{s-2}$ for all $t\in\mathbb R$.

For uniqueness, take two $I_f$-valued solutions $u,v$ in this class
with $u(0)=v(0)$. Fix $T>0$. By continuity on $[-T,T]\times\mathbb T$,
the pointwise values of $u$ and $v$ lie in a compact interval $J\subset I_f$.
It also contains $(1-a)v(t,x)+a u(t,x)$ for $0\le a\le1$. Put $w=u-v$
and write
\[
 g(u)-g(v)=A w,\qquad
 A=\int_0^1g'\bigl((1-a)v+a u\bigr)\,da.
\]
Then $w_t=\partial_x|D|w+\partial_x(Aw)$. Since
$w\in C^0([-T,T];H^2)\cap C^1([-T,T];L^2)$, we may pair this equation
with $w$ in $L^2$. By skew-adjointness of $\partial_x|D|$ and the
identity $w(Aw)_x=\tfrac12(Aw^2)_x+\tfrac12 A_xw^2$, we obtain
\[
 \frac12\frac d{dt}\av{w^2}
    =\frac12\av{A_xw^2},\qquad
 \left|\frac d{dt}\av{w^2}\right|
    \le\|A_x\|_\infty\av{w^2}.
\]
Differentiating the formula for $A$ gives
$\|A_x\|_\infty\le\tfrac12\sup_J|g''|
(\|u_x\|_\infty+\|v_x\|_\infty)$, which is bounded on the time
interval by Sobolev embedding. Gronwall's inequality in both time
directions gives $w=0$ on $[-T,T]$. Since $T$ was arbitrary, uniqueness
follows.
\end{proof}

\subsubsection{Dynamics of the translation flow}
\label{subsubsec:translation-dynamics}
\BOProofTarget{orbit-averages}
The remaining dynamical conclusions depend only on the translation
flow on an embedded torus. Fix $p$, an embedding $K_p:\T^\N\to H^s(\T;\R)$
and a real frequency sequence $\omega(p)$. Consider the flow
$K_p(\theta)\mapsto K_p(\theta+t\omega(p))$.

The maps $\theta\mapsto K_p(\theta_{1:m},0,\ldots)$ converge uniformly
to $K_p$ by uniform continuity, since the omitted angles contribute at most
$2^{1-m}$ to $d$. For fixed $m$, convolution with product Fej\'er kernels
on $\T^m$ approximates the truncated map uniformly by $H^s$-valued
trigonometric polynomials. Along $\theta+t\omega(p)$ these polynomials
become finite trigonometric sums in $t$. The uniform error on the torus
bounds the error for all $t\in\mathbb R$. Thus every trajectory is
uniformly almost periodic, even for resonant frequencies.

Now suppose $\omega(p)$ is rationally independent. The flow is minimal by
Theorem~\ref{thm:outer-minimal-subtorus}. For every nonzero finitely supported
integer vector $\ell$, the time average of $e^{i\ell\cdot(\theta+t\omega(p))}$
over $[0,T]$ has modulus at most $2/(T|\ell\cdot\omega(p)|)$, uniformly
in $\theta$. The same truncation and Fej\'er approximation apply to
continuous scalar observables on $\T^\N$. Their time averages therefore
converge uniformly in $\theta$ to their integrals against normalized
Haar measure $m_{\rm H}$.

If $\mu'$ is an invariant probability measure on $K_p(\T^\N)$, then
$(K_p^{-1})_*\mu'$ is invariant under translation by $t\omega(p)$.
Integrating the time averages against this measure shows that it
agrees with $m_{\rm H}$ on every continuous observable. Thus
$(K_p)_*m_{\rm H}$ is the unique invariant probability measure on
$K_p(\T^\N)$. See also \cite[Theorems~A and~3.5]{Baroni}.

In the rank-one case of Theorem~\ref{thm:outer-minimal-subtorus},
apply this argument to $K_p\circ\iota_0$ and the rationally independent
frequencies $\eta$. The flow on $K_p(H_{k_*})$ is minimal and uniquely
ergodic, with invariant probability measure $(K_p\circ\iota_0)_*m_{\rm H}$.

\begin{proposition}[No representation on a finite-dimensional torus]
\label{prop:outer-infinite-frequencies}
Let $K:\T^\N\to H^s(\T;\R)$ be an embedding and let
$\nu\in\R^\N$ be rationally independent. For each $\theta\in\T^\N$,
the trajectory $t\mapsto K(\theta+t\nu)$ admits no representation
$t\mapsto Q(\phi+t\beta)$ with $d<\infty$, $\phi\in\T^d$,
$\beta\in\R^d$, and $Q:\T^d\to H^s(\T;\R)$ continuous.
\end{proposition}

\begin{proof}
For fixed $\theta$, apply Bernier--Gr\'ebert--Robert \cite[Lemma~10.2]{BGR}
to the homeomorphism $\alpha\mapsto K(\theta+\alpha)$ onto its image.
The coordinates of $\nu$ span an infinite-dimensional vector space over
$\mathbb Q$, as required. A phase $\phi$ in a finite representation
can be absorbed into $Q$ by translation.
\end{proof}


\Needspace{8\baselineskip}
\subsection{Choice of tolerances and proof of Theorem~\ref*{thm:main}}
\label{sec:outer-assembly}

Theorem~\ref{thm:actual-realization} supplies the finite-stage data for BO.
We now show that these data suffice for Theorem~\ref{thm:main}.
We control the displacement of each point to preserve injectivity.
We also limit changes in the inherited physical frequencies so that
at least half of each earlier divisor bound survives in the limit.

\begin{theorem}[Invariant tori obtained by adding one mode at a time]
\label{thm:outer-closure}
Fix $s>5/2$ and let $F$ denote the right-hand side of \eqref{eq:main-bo},
as in Corollary~\ref{cor:outer-bo-flow}. Let $U$ be an open
neighborhood of zero in $H^s_0$ such that each $u\in U$ takes values
in $I_f$, and assume $F:U\to H^{s-2}_0$ is continuous.
Suppose a class of completed stages has the following properties.
\begin{enumerate}
\item \emph{Stage data and the first circle.}
Each stage with $m$ sites has positive integers $j_1<\cdots<j_m$,
a compact set $E_m\subseteq[1,2]^m$ of positive measure, a jointly
continuous map $K_m:E_m\times\T^m\to U$, and a continuous physical
frequency map $\nu^{(m)}:E_m\to\R^m$. The label $p_i$ determines
the reference squared amplitude $\rho_i=(a^{(i)})^2p_i$ in the polar
chart \eqref{eq:prep-polar} in which mode $j_i$ is introduced.
The scale $a^{(i)}>0$ is retained at all later stages.
For each $p\in E_m$, $K_m(p,\cdot)$ is injective and $C^1$ as an
$H^{s-2}_0$-valued map, and $F\circ K_m=D_\theta K_m\,\nu^{(m)}$.

Given $r,T,a_{\max}>0$, one can choose a one-mode stage with image in
$B_{H^s_0}(0,r)$, site $j_1>T$, and scale $a^{(1)}\le a_{\max}$.
\item \emph{Enlargement.}
Given a stage, tolerances $e,q>0$, an upper bound $\delta\in(0,1)$
on the relative loss of measure, and bounds $T,a_{\max}>0$, one can retain
$j_1,\ldots,j_m$ and add a site $j_{m+1}>\max\{T,j_m\}$ with
$0<a^{(m+1)}\le a_{\max}$. The resulting stage belongs to the same
class and satisfies
\[
 E_{m+1}\subseteq E_m\times[1,2],\qquad
 |E_{m+1}|\ge(1-\delta)|E_m|.
\]
For $(p,\theta)\in E_{m+1}\times\T^{m+1}$,
\[
 \begin{aligned}
 \|K_{m+1}(p,\theta)-K_m(\pi_m p,\theta_{1:m})\|_{H^s}&<e,\\
 |\nu^{(m+1)}_{1:m}(p)-\nu^{(m)}(\pi_m p)|_\infty&<q.
 \end{aligned}
\]

\Needspace{10\baselineskip}
\item \emph{Divisor bounds for the same enlargement.}
The enlargement in item~2 can be chosen so that, for some
$b_{m+1}^{\rm lock}>0$,
$|k\cdot\nu^{(m+1)}(p)|\ge b_{m+1}^{\rm lock}$ for every
$p\in E_{m+1}$ and every $k$ in the finite set
\[
 \mathcal F_{m+1}
  =\{0\ne k\in\Z^{m+1}:|k|_1\le m+1,\ k\cdot j_{1:m+1}=0\}.
\]
The bound $b_{m+1}^{\rm lock}$ may depend on the stage but is uniform in $p$ and $k$.
\end{enumerate}
Then the conclusions of Theorem~\ref{thm:main} hold for this $s$, every
$r_*>0$, and every positive sequence $b_m\downarrow0$.
\end{theorem}

\begin{proof}
\emph{Choice of the stages.}
Fix $r_*>0$ and a positive sequence of upper bounds $b_m\downarrow0$
for the amplitude scales.
Take $0<R<r_*$ with $\overline B_{H^s_0}(0,R)\subset U$ and a summable
sequence $\delta_m\in(0,1)$ for $m\ge2$. By item~1 we can take
$j_1\ge2$ and $a^{(1)}\le b_1$ with the image of the first stage in
$B_{H^s_0}(0,R/4)$.

After stage $m$, let $\sigma_m$ be the minimum of
$\|K_m(p,\alpha)-K_m(p,\beta)\|_{H^s}$ over $p\in E_m$ and
$\alpha,\beta\in\T^m$ with $d_m(\alpha,\beta)\ge 2^{-m}$.
The set is nonempty since $\alpha_1-\beta_1=\pi$ gives $d_m\ge1$.
Compactness and injectivity give $\sigma_m>0$. We take the minimum
over all of $E_m$ since we have yet to choose the later stages.

If $\mathcal F_m$ is nonempty, let $b_m^{\rm lock}$ be the divisor
bound obtained at stage $m$ in item~3. Otherwise set $b_m^{\rm lock}=1$.
In particular, $\mathcal F_1=\varnothing$ since $j_1>0$.
Choose positive tolerances satisfying
\begin{align}
 e_{m+1}&\le 2^{-m-5}\min(R,1,\sigma_1,\ldots,\sigma_m),
 \label{eq:canonical-embedding-budget}\\
 q_{m+1}&\le2^{-m-5}
       \min_{1\le i\le m}\frac{b_i^{\rm lock}}{i}.
 \label{eq:canonical-frequency-budget}
\end{align}
These bounds use only data from stages $1,\ldots,m$.
Since $2^{-m-5}\le 2^{-(m+1)-2}$, \eqref{eq:canonical-frequency-budget}
meets the bound on $q_{m+1}$ in Lemma~\ref{lem:outer-locks}.
Apply items~2 and~3 with $e=e_{m+1}$, $q=q_{m+1}$,
$\delta=\delta_{m+1}$, $T=2^{m+1}$ and $a_{\max}=b_{m+1}$.
The new divisor bound $b_{m+1}^{\rm lock}$ first enters the choice of $q_{m+2}$.
This induction gives $j_i\ge2^i$ and $0<a^{(i)}\le b_i$ for every $i$.
By item~1 the reference squared amplitude in the chart that introduces
$j_i$ is $\rho_i=(a^{(i)})^2p_i$.

\emph{The parameter set.}
With $\delta_1=1-|E_1|$, Theorem~\ref{thm:outer-product} gives a
compact set of compatible labels
\[
 E_\infty=\bigcap_{m\ge1}\pi_m^{-1}(E_m),\qquad
 \mu(E_\infty)\ge |E_1|\prod_{m\ge2}(1-\delta_m)>0 .
\]

\emph{Convergence of the embeddings.}
Fix $p\in E_m$ and $\theta\in\T^m$. Since $\pi_i p\in E_i$ for
$1\le i\le m$, we can sum the estimates in item~2 along the projections
$(\pi_i p,\theta_{1:i})$. By \eqref{eq:canonical-embedding-budget},
\[
 \|K_m(p,\theta)\|_{H^s}
 \le \|K_1\|_{C^0(H^s)}+\sum_{i=2}^m e_i
 \le R/4+R/32<R/2 .
\]
Apply Lemma~\ref{lem:outer-separation} with $P=E_\infty$, $\delta_m^\theta=2^{-m}$,
$\epsilon_n=e_n$ for $n\ge2$ and the maps $(p,\alpha)\mapsto K_m(\pi_m p,\alpha)$.
Since $\pi_m(E_\infty)\subseteq E_m$, the infimum in the lemma
is at least the minimum $\sigma_m$ taken over $E_m$.
By \eqref{eq:canonical-embedding-budget},
\[
 2\sum_{n>m}e_n\le2^{-m-3}\min\{R,1,\sigma_m\}<\sigma_m .
\]
Thus the pullbacks converge uniformly on $E_\infty\times\T^\N$ to a jointly
continuous map $K_\infty$ with $\|K_\infty\|_{C^0(H^s)}\le 9R/32$.
Each $K_\infty(p,\cdot)$ is an embedding.

\Needspace{7\baselineskip}
\emph{Limiting frequencies.}
By \eqref{eq:canonical-frequency-budget} and items~2 and~3,
Lemma~\ref{lem:outer-locks} gives a limit $\nu^\infty(p)$ satisfying
$k\cdot\nu^\infty(p)\ne0$ for every $p\in E_\infty$ and every nonzero
$k\in\Z^{(\N)}$ of zero spatial charge.
Since $b_1^{\rm lock}=1$, the first $m$ frequencies change by at most
$\sum_{n>m}q_n\le 2^{-m-4}$ in the maximum norm from stage $m$ to the
limit, uniformly on $E_\infty$. Thus each $\nu_i^\infty$ is continuous
as the uniform limit of $\nu_i^{(m)}\circ\pi_m$ for $m\ge i$.

\Needspace{8\baselineskip}
\emph{Solutions on the ambient tori.}
For $p\in E_\infty$ and $\theta\in\T^\N$, compare
$u_m(t)=K_m(\pi_m p,\theta_{1:m}+t\nu^{(m)}(\pi_m p))$ with
$u(t)=K_\infty(p,\theta+t\nu^\infty(p))$.
As in the proof of Theorem~\ref{thm:outer-integral}, keep the angles
after the first $m$ fixed in the finite translation. For $|t|\le T$
the first $m$ angles then contribute at most $T\,2^{-m-4}$ to the
distance $d$ between the two angle sequences and the rest at most $2^{1-m}$.
With $\varpi$ a common modulus of continuity of $K_\infty(p,\cdot)$
in $H^s$, \eqref{eq:canonical-embedding-budget} gives
\[
 \sup_{\substack{p\in E_\infty,\ \theta\in\T^\N\\ |t|\le T}}
 \|u_m(t)-u(t)\|_{H^s}
 \le 2^{-m-4}\min\{R,1,\sigma_m\}
       +\varpi\bigl(T\,2^{-m-4}+2^{1-m}\bigr)
 \longrightarrow 0
\]
for every fixed $T>0$.

The images of $K_m$ and $K_\infty$ lie in $B=B_{H^s_0}(0,R)\subset U$,
and each $K_m$ satisfies the invariance equation exactly by item~1.
Theorem~\ref{thm:outer-integral} and Corollary~\ref{cor:outer-bo-flow}
with $F$ restricted to $B$ give \eqref{eq:outer-integral-invariance}
in $H^{s-2}_0$ and identify $u$ as the unique $I_f$-valued solution
of \eqref{eq:main-bo} in $C^0(\R;H^s_0)\cap C^1(\R;H^{s-2}_0)$
with initial value $K_\infty(p,\theta)$. Thus $K_\infty(p,\cdot)$
conjugates translation by $t\nu^\infty(p)$ to the BO flow on the ambient torus.

\emph{Restriction and dynamics.}
Corollary~\ref{cor:outer-common-type} gives a compact set
$E\subseteq E_\infty$ with $\mu(E)>0$ on which the resonance group
$\mathcal R(\nu^\infty(p))$ is constant. If this group is trivial,
restrict $K_\infty$ and $\nu^\infty$ to $E$ to obtain $K$ and the
rationally independent frequencies $\nu$.
Otherwise the group is $\Z k_*$ with $k_*$ primitive. For the common
change of angles $\phi=A\theta$ given by the corollary, write
$\iota_0(\psi)=A^{-1}(0,\psi)$ and set
\[
 A\nu^\infty(p)=(0,\eta(p)),\qquad
 K(p,\psi)=K_\infty\bigl(p,\iota_0(\psi)\bigr),\qquad
 \nu(p)=\eta(p).
\]
Since $A$ is fixed on $E$, $K$ is jointly continuous and each
coordinate of $\eta(p)$ is a finite integer combination of continuous
frequency coordinates. Each $K(p,\cdot)$ is an embedding.
By Theorem~\ref{thm:outer-minimal-subtorus}, this map conjugates the
rotation with rationally independent frequencies $\eta(p)$ to the flow
on $K_\infty(p,H_{k_*})$. Substituting $\theta=\iota_0(\psi)$ in
\eqref{eq:outer-integral-invariance} and using
$\iota_0(\psi+t\eta(p))=\iota_0(\psi)+t\nu^\infty(p)$ gives the integral
identity for the restricted embedding.

In both cases $t\mapsto K(p,\theta+t\nu(p))$ satisfies
\eqref{eq:main-integral} and is the unique $I_f$-valued solution
in the above class with initial value $K(p,\theta)$.
By \S\ref{subsubsec:translation-dynamics}, every trajectory on $K(p,\T^\N)$
is uniformly almost periodic in $H^s$ and dense in that torus.
The flow on the torus is uniquely ergodic.
Proposition~\ref{prop:outer-infinite-frequencies} rules out every
representation $Q(\phi+t\beta)$ as in Theorem~\ref{thm:main}(3).
\end{proof}

\begin{proof}[\BOProofTarget{proof-main}Proof of Theorem~\ref{thm:main}]
Fix $s>5/2$. On a sufficiently small ball $U$ about zero in $H^s_0$,
$F:U\to H^{s-2}_0$ is continuous as in the proof of Corollary~\ref{cor:outer-bo-flow}.
Theorem~\ref{thm:actual-realization} gives a family in $U$ satisfying
items~1--3 of Theorem~\ref{thm:outer-closure}, with
$E_1=[1,2]$. Apply Theorem~\ref{thm:outer-closure} with the prescribed
radius $r_*$ and scale bounds $b_m$.
\end{proof}

\Needspace{23\baselineskip}
\begin{remark}[Tori with distinct momenta]\label{rem:distinct-momenta}
Let $P(u)=\tfrac12\langle u^2\rangle$. For the family constructed in
Theorem~\ref{thm:main},
\[
 P(K(p,\theta))=\sum_{i\ge1}(a^{(i)})^2p_i=:L(p)
 \qquad(p\in E,\ \theta\in\T^\N).
\]
Indeed, by \eqref{eq:coord-exact-bo} the momentum in the initial
Birkhoff coordinates is $\sum_{n\ge1}r_n$. Each polar substitution
\eqref{eq:prep-polar} gives $M_{\rm old}=\rho_i+M$, where
$\rho_i=(a^{(i)})^2p_i$. The frozen flows preserve the centered
momentum, and the spatial translations in \eqref{eq:cs-physical-map}
preserve momentum as well. Thus at stage $d$ the pullback of $P$ by
each finite physical chart of Definition~\ref{def:cs-stage}(2) is
$\sum_{i=1}^d\rho_i+M$. On the zero section $M=0$.
Since $P$ is continuous in $H^s$, letting the number of inner steps
tend to infinity at fixed $d$ gives
$P(K_d(\pi_d p,\theta_{1:d}))=\sum_{i=1}^d\rho_i$ for $p\in E_\infty$.
The $H^s$ convergence in the proof of Theorem~\ref{thm:outer-closure}
then gives the identity on the ambient torus as $d\to\infty$.
Restricting the angles leaves the momentum unchanged.

Fix $p^*\in E$. Since $p_i^*\ge1$, we have
$\sum_{i\ge1}(a^{(i)})^2\le L(p^*)<\infty$.
As $p_i\le2$, the series for $L$ converges uniformly on $[1,2]^\N$
and defines a continuous function there.

For a fixed tail $q=(p_2,p_3,\ldots)$, the map $x\mapsto L(x,q)$
is affine with slope $(a^{(1)})^2$ on $E_q=\{x:(x,q)\in E\}$.
For a Borel set $B\subset\R$, the subset of $E_q$ on which $L(x,q)\in B$
therefore has length at most $|B|/(a^{(1)})^2$. By Fubini's theorem,
\[
 \mu\{p\in E:L(p)\in B\}\le \frac{|B|}{(a^{(1)})^2}.
\]
Since $E$ is compact, so is $L(E)$.
Taking $B=L(E)$ gives $|L(E)|\ge (a^{(1)})^2\mu(E)>0$.
By Fubini's theorem some section $E_q$ has positive length.
The corresponding tori have distinct momenta and hence are pairwise disjoint.
\end{remark}


\section{Invariant tori at fixed and nearby means}
\label{sec:mean-extension}

Let $s>5/2$ and let $g$ be real analytic on an open interval $I$.
We return to \eqref{eq:general-bo},
\begin{equation}\label{eq:mean-general}
 u_\tau=\partial_x\bigl(|D|u+g(u)\bigr).
\end{equation}
For non-affine $g$, Corollary~\ref{cor:general-analytic} gives invariant
tori near each prescribed constant $m_0\in I$. Their common spatial mean
$m$ may differ from $m_0$. We first fix $m\in I$ and write $H^s_m=m+H^s_0$.
When $g''(m)g'''(m)\ne0$, consider \eqref{eq:main-bo} with $\varepsilon=1$
and the density $P_m$ of Lemma~\ref{lem:mean-normalization}. Each sufficiently
small mean-zero solution $w$ then gives a solution of \eqref{eq:mean-general}
by the formula
\[
 u(\tau)=m+\kappa T_{b\tau}w(\tau),\qquad
 \kappa=-2/g''(m),\quad b=g'(m),\quad T_\sigma h(x)=h(x+\sigma).
\]
Bernier and Gr\'ebert also note the role of a moving frame in the
reduction to mean zero \cite[arXiv version, p.~3, footnote~1]{BGgBO}.
Returning to the original frame can change the integer relations among
the frequencies. We therefore study spatial translations first.

\subsection{Spatial translations and the transport term}

Let $j=(j_i)_{i\ge1}$ be the site sequence and write
$(\mathcal K,\Omega)=(K_\infty,\nu^\infty)$ for the ambient family on
$E_\infty$ in the proof of Theorem~\ref{thm:outer-closure}.
In the rank-one case on the selected set $E$, the subtorus is defined
by $k_*\cdot\theta=0$ in $\mathbb T$. As we show below, spatial translation
by $b\tau$ adds $b\tau j$ to the angles. Since $k_*\cdot\Omega(p)=0$ for
$p\in E$, the angle $k_*\cdot\theta$ then evolves at speed $b(k_*\cdot j)$.
By Lemma~\ref{lem:outer-resonance}, $k_*\cdot j\ne0$. Thus for $b\ne0$
this subtorus is no longer invariant. We therefore shift the ambient frequencies
before deciding whether to restrict to a subtorus.

\Needspace{10\baselineskip}
\begin{lemma}[Spatial translations on the ambient torus]
\label{lem:mean-ambient}
Assume the hypotheses of Theorem~\ref{thm:main} with prescribed radius
$r_*>0$ and scale bounds $b_i$. There exist sites $j=(j_i)_{i\ge1}$
and scales as in that theorem, a compact set
$E_\infty\subset[1,2]^{\mathbb N}$ of positive product measure, and a
jointly continuous map
\[
 \mathcal K:E_\infty\times\mathbb T^{\mathbb N}\longrightarrow H^s_0,
 \qquad \sup_{p,\theta}\|\mathcal K(p,\theta)\|_{H^s}<r_* .
\]
For each $p\in E_\infty$, $\mathcal K(p,\cdot)$ is an embedding.
There is a physical frequency map $\Omega:E_\infty\to\mathbb R^{\mathbb N}$
with continuous coordinates. For every $p\in E_\infty$ and
$\theta\in\mathbb T^{\mathbb N}$, the curve
$w(\tau)=\mathcal K(p,\theta+\tau\Omega(p))$ is an $I_f$-valued solution of
\eqref{eq:main-bo} in $C^0(\R;H^s_0)\cap C^1(\R;H^{s-2}_0)$ and satisfies
\eqref{eq:outer-integral-invariance}.
In these angles spatial translations act by
\begin{equation}\label{eq:mean-ambient-equivariance}
 T_\sigma\mathcal K(p,\theta)
      =\mathcal K(p,\theta+j\sigma),\qquad \sigma\in\mathbb R .
\end{equation}
For every $p\in E_\infty$,
\begin{equation}\label{eq:mean-zero-charge}
 k\cdot\Omega(p)\ne0
 \quad\text{if }0\ne k\in\mathbb Z^{(\mathbb N)}
       \text{ and } k\cdot j=0 .
\end{equation}
\end{lemma}

\begin{proof}
For the stages of Theorem~\ref{thm:actual-realization}, the proof of
Theorem~\ref{thm:outer-closure} gives all the stated properties of
$(K_\infty,\nu^\infty)$ on $E_\infty$ except for the translation identity
\eqref{eq:mean-ambient-equivariance}.

Spatial translation by $\sigma$ multiplies the $n$th BO Birkhoff coordinate
by $e^{in\sigma}$ \cite[arXiv version, proof of Proposition~B.1]{GK}.
The scaled coordinate $\sqrt n\,z_n$ has the same phase factor.
In the polar chart \eqref{eq:prep-polar} at site $t$, this sends
$\phi$ to $\phi+t\sigma$. For each generating Hamiltonian $F$, momentum
invariance at fixed $\alpha$ implies that the frozen flow commutes with
translations, as in the proof of Lemma~\ref{lem:cs-physical-reconstruction}.
Since $M$ and $\partial_\alpha F$ are translation invariant, the integral
in \eqref{eq:cs-physical-map} has the same value at $z$ and $T_\sigma z$.
Hence $\sigma_F(T_\sigma z)=\sigma_F(z)$, and the reconstructed maps
and their compositions commute with translations.

Let $K_{d,N}$ denote the map $K_N$ of Definition~\ref{def:cs-stage}(2)
at the stage with $d$ sites. On the zero section, translation sends
$(\vartheta,0,0)$ to $(\vartheta+j_{1:d}\sigma,0,0)$. Thus
\[
 T_\sigma K_{d,N}(q,\vartheta)
   =K_{d,N}(q,\vartheta+j_{1:d}\sigma)
 \qquad(q\in E_d,\ \vartheta\in\mathbb T^d).
\]
Write $\eta_{d,N}$ for $\eta_N$ in Definition~\ref{def:cs-stage}(2)
at stage $d$. For $p\in E_\infty$, the error in approximating
$\mathcal K(p,\theta)$ by $K_{d,N}(\pi_d p,\theta_{1:d})$ in $H^s$
is at most $\eta_{d,N}+\sum_{n>d}e_n$. Applying this estimate at both
angles and using the isometry of $T_\sigma$ gives
\[
 \sup_{\substack{p\in E_\infty,\ \theta\in\T^\N\\ \sigma\in\R}}
 \|T_\sigma\mathcal K(p,\theta)-\mathcal K(p,\theta+j\sigma)\|_{H^s}
 \le 2\eta_{d,N}+2\sum_{n>d}e_n .
\]
First let $N\to\infty$ at fixed $d$. Then \eqref{eq:canonical-embedding-budget}
gives \eqref{eq:mean-ambient-equivariance} as $d\to\infty$.
\end{proof}

\begin{proposition}[Frequency shift under a constant transport term]
\label{prop:mean-drift}
Assume the hypotheses of Theorem~\ref{thm:main} and fix $b\in\mathbb R$.
Consider the equation
\begin{equation}\label{eq:mean-drifted}
 v_\tau=\partial_x\bigl(|D|v-v^2+\varepsilon f'(v)+bv\bigr).
\end{equation}
The frequency vector on the ambient torus of Lemma~\ref{lem:mean-ambient}
is $\Omega_b(p)=\Omega(p)+bj$.
The conclusions of Theorem~\ref{thm:main} hold for \eqref{eq:mean-drifted},
with \eqref{eq:main-integral} replaced by the corresponding integral
identity in $H^{s-2}_0$. Write $E_b$ for the selected parameter set,
$K_b(p,\cdot)$ for the resulting embedding and $\nu_b(p)$ for its
rationally independent frequencies.
\end{proposition}

\begin{proof}
For any $w\in C^0(\R;H^s_0)\cap C^1(\R;H^{s-2}_0)$, the curve
$v(\tau)=T_{b\tau}w(\tau)$ belongs to the same class. Indeed, translations
form a strongly continuous group of isometries on both $H^s_0$ and
$H^{s-2}_0$. At fixed $\tau$,
$(T_{bh}-I)w(\tau)/h\to b\partial_x w(\tau)$ in $H^{s-1}_0$ as $h\to0$.
Taking the difference quotient of $v$ therefore gives
$v_\tau=T_{b\tau}w_\tau+b\partial_xv$ in $H^{s-2}_0$.

Now take $w(\tau)=\mathcal K(p,\theta+\tau\Omega(p))$ from
Lemma~\ref{lem:mean-ambient}. By \eqref{eq:mean-ambient-equivariance},
\[
 v(\tau)=T_{b\tau}w(\tau)
        =\mathcal K(p,\theta+\tau\Omega_b(p)).
\]
Translations commute with $|D|$, $\partial_x$ and the pointwise flux,
so \eqref{eq:main-bo} gives \eqref{eq:mean-drifted} for $v$.
Integration in $H^{s-2}_0$ gives the asserted identity.
Translations preserve the $H^s$ norm, the mean and the pointwise range.
Applying $T_{-b\tau}$ to any $I_f$-valued solution of \eqref{eq:mean-drifted}
in this class with the same initial datum gives $w$ by
Corollary~\ref{cor:outer-bo-flow}. Thus $\mathcal K(p,\cdot)$ conjugates
translation by $\tau\Omega_b(p)$ to the flow on this torus.

Fix $p\in E_\infty$. For $0\ne k\in\mathbb Z^{(\mathbb N)}$,
\[
 k\cdot\Omega_b(p)=k\cdot\Omega(p)+b(k\cdot j).
\]
If $k\cdot j=0$, the divisor is unchanged and is nonzero by
\eqref{eq:mean-zero-charge}. Otherwise it vanishes only at
$b=-k\cdot\Omega(p)/(k\cdot j)$. Thus for $b\ne0$ no nontrivial
relation for $\Omega(p)$ persists, although new relations may arise.

For each fixed $b$, the coordinates of $\Omega_b$ are continuous in $p$
and \eqref{eq:mean-zero-charge} holds with $\Omega_b$ in place of $\Omega$.
Corollary~\ref{cor:outer-common-type} gives a compact set
$E_b\subseteq E_\infty$ of positive product measure on which the
resonance group of $\Omega_b$ is constant.
For the trivial group take $(K_b,\nu_b)=(\mathcal K,\Omega_b)$ on $E_b$.
In rank one choose the common unimodular change of angles $A_b$
with $A_b\Omega_b=(0,\nu_b)$ and set
$K_b(p,\psi)=\mathcal K(p,A_b^{-1}(0,\psi))$.
Since $A_b^{-1}(0,\psi+\tau\nu_b(p))=A_b^{-1}(0,\psi)+\tau\Omega_b(p)$,
the shifted flow preserves this slice and the integral identity for
\eqref{eq:mean-drifted} restricts to it. In both cases, as in the proof
of Theorem~\ref{thm:outer-closure}, $K_b$ is jointly continuous, each
coordinate of $\nu_b$ is continuous and $\nu_b(p)$ is rationally
independent for every $p\in E_b$.
The argument in \S\ref{subsubsec:translation-dynamics} and
Proposition~\ref{prop:outer-infinite-frequencies} give the dynamical conclusions.
\end{proof}

\subsection{Normalization and invariant tori at a fixed mean}

The rescaling requires $g''(m)\ne0$. The resulting density has a
nonzero quartic term precisely when $g'''(m)\ne0$.

\begin{lemma}[Normalization at a fixed mean]
\label{lem:mean-normalization}
Let $J\subseteq I$ be an open interval containing $m$, and suppose
$g''(m)\ne0$. Set
\begin{equation}\label{eq:mean-normalization-data}
 \kappa=-\frac{2}{g''(m)},\qquad b=g'(m),
\end{equation}
and put $J_m=\{y\in\R:m+\kappa y\in J\}$. On $J_m$ define the real-analytic density
\begin{equation}\label{eq:mean-normalized-density}
 P_m(w)=\kappa^{-2}\int_0^{\kappa w}
  \left[g(m+z)-g(m)-g'(m)z-\frac{g''(m)}2z^2\right]\,dz.
\end{equation}
Then
\begin{equation}\label{eq:mean-normalized-quartic}
 P_m(w)=\frac{\kappa^2g'''(m)}{24}w^4+O(w^5).
\end{equation}
Let $u$ take values in $J$ and have spatial mean $m$. Then
$v=(u-m)/\kappa$ takes values in $J_m$ and has mean zero.
On any time interval on which $u$ is continuous in $H^s$ and
continuously differentiable in $H^{s-2}$, $u$ solves
\eqref{eq:mean-general} if and only if $v$ solves
\begin{equation}\label{eq:mean-normalized-drift}
 v_\tau=\partial_x\bigl(|D|v-v^2+P_m'(v)+bv\bigr).
\end{equation}
Both evolution equations are understood in $H^{s-2}_0$.
Suppose $w$ has the same regularity, takes values in $J_m$ and has
mean zero. If $w$ solves $w_\tau=\partial_x(|D|w-w^2+P_m'(w))$,
then $u(\tau)=m+\kappa T_{b\tau}w(\tau)$ solves \eqref{eq:mean-general}.
\end{lemma}

\begin{proof}
Since $\kappa g''(m)/2=-1$, differentiating \eqref{eq:mean-normalized-density} gives
\[
 \kappa^{-1}\bigl[g(m+\kappa v)-g(m)\bigr]=bv-v^2+P_m'(v).
\]
Substituting $u=m+\kappa v$ in \eqref{eq:mean-general} now gives
\eqref{eq:mean-normalized-drift}, since $|D|m=\partial_x g(m)=0$.
The integrand in \eqref{eq:mean-normalized-density} is
$g'''(m)z^3/6+O(z^4)$. Integrating to $\kappa w$ and multiplying by
$\kappa^{-2}$ gives \eqref{eq:mean-normalized-quartic}.
The formula for $u(\tau)$ follows from the translation calculation in
the proof of Proposition~\ref{prop:mean-drift}.
\end{proof}

\begin{theorem}[Infinite-dimensional invariant tori at a fixed mean]
\label{thm:mean-fixed}
Let $g$ be real analytic on an open interval $I$, let $m\in I$,
and assume
\begin{equation}\label{eq:mean-nondegenerate}
 g''(m)g'''(m)\ne0.
\end{equation}
For every $s>5/2$ and $r>0$, there exist a compact
set $E\subset[1,2]^{\mathbb N}$ of positive product measure, a jointly
continuous map $K:E\times\mathbb T^{\mathbb N}\to H^s_m$, and a frequency map
$\nu:E\to\mathbb R^{\mathbb N}$ with continuous coordinates. Each
$K(p,\cdot)$ is an embedding, $\sup_{p,\theta}\|K(p,\theta)-m\|_{H^s}<r$,
and each $\nu(p)$ is rationally independent.

For every $(p,\theta)\in E\times\mathbb T^{\mathbb N}$, the orbit
$u(\tau)=K(p,\theta+\tau\nu(p))$ is the unique $I$-valued solution of
\eqref{eq:mean-general} in $C^0(\mathbb R;H^s_m)\cap C^1(\mathbb R;H^{s-2})$
with $u(0)=K(p,\theta)$. For every $\tau\in\mathbb R$ it satisfies
\[
 u(\tau)-u(0)=\int_0^\tau
 \partial_x\bigl(|D|u(\sigma)+g(u(\sigma))\bigr)\,d\sigma
 \quad\text{in }H^{s-2}_0.
\]
The conclusions of Theorem~\ref{thm:main}(3) hold on each torus.
\end{theorem}

\begin{proof}
Choose $d>0$ with $[m-d,m+d]\subset I$ and take $J=(m-d,m+d)$ in
Lemma~\ref{lem:mean-normalization}. By \eqref{eq:mean-normalized-quartic},
the coefficient of $w^4/4$ in $P_m$ is
$\lambda_m=\kappa^2g'''(m)/6\ne0$.
Let $C_s$ be the norm of $H^s\hookrightarrow L^\infty$. For any prescribed
positive sequence $b_i\downarrow0$, we may require the scales for the
normalized equation to satisfy $a^{(i)}\le b_i$.
Apply Proposition~\ref{prop:mean-drift} with these bounds,
\[
 f=P_m,\qquad I_f=J_m=(-d/|\kappa|,d/|\kappa|),\qquad
 \varepsilon=1,\qquad b=g'(m)
\]
and radius $0<\rho<|\kappa|^{-1}\min\{r,d/C_s\}$.
Let $(E_b,K_b,\nu_b)$ be the resulting family. Set $E=E_b$ and, for $p\in E$,
\[
 K(p,\theta)=m+\kappa K_b(p,\theta),\qquad \nu(p)=\nu_b(p).
\]
The inequalities $|\kappa|\rho<r$ and $C_s|\kappa|\rho<d$ give
$\sup_{p,\theta}\|K(p,\theta)-m\|_{H^s}<r$ and ensure that every
profile takes values in $J$. Since
$v\mapsto m+\kappa v$ is a homeomorphism from $H^s_0$ onto $H^s_m$,
each $K(p,\cdot)$ is an embedding.

By Lemma~\ref{lem:mean-normalization}, the orbit
$u(\tau)=m+\kappa K_b(p,\theta+\tau\nu_b(p))$ solves \eqref{eq:mean-general}.
The affine change of variables gives the stated regularity and integral
identity. It conjugates the two flows, so density of orbits and unique
ergodicity follow from Proposition~\ref{prop:mean-drift}. It also preserves
uniform almost periodicity. If $u(\tau)=Q(\phi+\tau\beta)$ as in
Theorem~\ref{thm:main}(3), then $(Q-m)/\kappa$ would represent
$v=(u-m)/\kappa$ on the same finite-dimensional torus, contrary to
Proposition~\ref{prop:mean-drift}.

For uniqueness, on each compact time interval the ranges of two
$I$-valued solutions lie in a common compact subinterval of $I$.
There $g'$ and $g''$ are bounded, so the $L^2$ difference estimate
in the proof of Corollary~\ref{cor:outer-bo-flow} applies with flux $g$.
Gronwall's inequality in both time directions gives uniqueness.
\end{proof}

\begin{corollary}[Invariant tori at small nonzero means]
\label{cor:mean-higher-density}
Let $f$ be real analytic on an open interval $I$ containing zero,
with $f(u)=O(u^4)$ as $u\to0$ and $f\not\equiv0$ on $I$.
Fix $s>5/2$ and $\varepsilon\ne0$, and set $g(u)=-u^2+\varepsilon f'(u)$.
For every sufficiently small nonzero $m$ and every $r>0$, equation
\eqref{eq:mean-general} admits a family as in Theorem~\ref{thm:mean-fixed}
in the $H^s$-ball of radius $r$ about $m$.

Given $R>0$, one can choose such an $m$ and a family contained in the
open $H^s$-ball of radius $R$ about zero. If $f^{(4)}(0)\ne0$,
Theorem~\ref{thm:main} also gives such a family at mean zero.
\end{corollary}

\begin{proof}
We have
\[
 g''(m)=-2+\varepsilon f'''(m),\qquad
 g'''(m)=\varepsilon f^{(4)}(m).
\]
The first quantity tends to $-2$. If $c_q u^q$ is the first nonzero
Taylor term of $f$, then $q\ge4$ and
$f^{(4)}(m)=c_q q(q-1)(q-2)(q-3)m^{q-4}(1+O(m))$.
Thus \eqref{eq:mean-nondegenerate} holds for all sufficiently small nonzero
$m$, and Theorem~\ref{thm:mean-fixed} applies at each such mean.

Given $R>0$, choose one of these means with $|m|\|1\|_{H^s}<R/2$
and take $r=R/2$. Each resulting
profile $u$ satisfies
$\|u\|_{H^s}\le |m|\|1\|_{H^s}+\|u-m\|_{H^s}<R$.
At mean zero, $a_4=f^{(4)}(0)/6$, so Theorem~\ref{thm:main} applies
if $f^{(4)}(0)\ne0$.
\end{proof}

\emph{The quartic coefficient at nonzero mean.}
To keep the coupling in Corollary~\ref{cor:mean-higher-density} explicit,
write $P_m=\varepsilon f_m$.
Then $f_m(w)=a_{4,m}w^4/4+O(w^5)$ with $\lambda_m=\varepsilon a_{4,m}$.
Here
\[
 \kappa=\left(1-\frac{\varepsilon f'''(m)}2\right)^{-1},
 \qquad b=-2m+\varepsilon f''(m).
\]
Equation~\eqref{eq:mean-normalized-density} then gives
\begin{align}
 f_m(w)=\kappa^{-2}\bigl[&f(m+\kappa w)-f(m)
   -\kappa f'(m)w-\tfrac12\kappa^2f''(m)w^2\notag\\
   &-\tfrac16\kappa^3f'''(m)w^3\bigr],
 \qquad a_{4,m}=\frac{\kappa^2 f^{(4)}(m)}6.
 \label{eq:mean-density-original-coupling}
\end{align}
If the first nonzero Taylor term of $f$ has degree greater than four,
then $\lambda_m\to0$ as $m\to0$, since $\kappa\to1$.
For example, the quintic density $f(u)=a_5u^5/5$ with $a_5\ne0$ gives
$a_{4,m}=4a_5m\kappa^2\ne0$ for all sufficiently small $m\ne0$.

At mean zero this quintic density has $a_4=0$. We can evaluate the
expression for $\mu_N$ in \eqref{eq:uniform-actual-feedback} without
assuming that a KAM stage exists. For every $V\in H^s_0$,
\[
 \langle f^{(4)}(V)\rangle_x=24a_5\langle V\rangle_x=0.
\]
For a family of such profiles, the spatial average vanishes at every
angle, so the angular average also vanishes. With the coefficient of
$t$ equal to zero, the remainder estimate alone gives no positive
lower bound for $|d_{t,N}|$.

\subsection{Quadratic and affine fluxes}

For a quadratic flux, Lemma~\ref{lem:mean-normalization} reduces
\eqref{eq:mean-general} to BO with a constant transport term. We vary the
Birkhoff actions to obtain rationally independent frequencies after
the shift. For an affine flux $g(u)=bu+c$, all temporal frequencies
of the Fourier modes lie in $\mathbb Z+b\mathbb Z$.

\begin{proposition}[Invariant tori for quadratic fluxes]
\label{prop:mean-quadratic}
If $g$ is a polynomial of degree two on $I$, the conclusions of
Theorem~\ref{thm:mean-fixed} hold for every $m\in I$.
\end{proposition}

\begin{proof}
Fix $m\in I$, $s>5/2$ and $r>0$. Write $g(u)=au^2+cu+d$ with $a\ne0$.
Taking $J=I$ in Lemma~\ref{lem:mean-normalization} gives $\kappa=-1/a$,
$b=2am+c$ and $P_m=0$. Use the canonical BO Birkhoff map $\Phi$ of
Subsection~\ref{sec:initial-scope} \cite[arXiv version, Theorem~1.1]{GKT}.
Choose $\delta>0$ with $[m-\delta,m+\delta]\subset I$ and let $C_s$ be
the norm of $H^s\hookrightarrow L^\infty$. Since $\Phi^{-1}$ is continuous
at zero and $\Phi^{-1}(0)=0$, choose $A_n>0$ with
$\sum_{n\ge1}n^{2s+1}A_n$ so small that
\[
 \|\Phi^{-1}(z)\|_{H^s}<\frac{\min\{r,\delta/C_s\}}{2|\kappa|}
 \quad\text{whenever}\quad
 \sum_{n\ge1}n^{2s+1}|z_n|^2\le 2\sum_{n\ge1}n^{2s+1}A_n .
\]
For $p\in[1,2]^{\mathbb N}$ and $\theta\in\mathbb T^{\mathbb N}$, set
$z_n(p,\theta)=\sqrt{A_np_n}\,e^{i\theta_n}$ and
$K(p,\theta)=m+\kappa\Phi^{-1}(z(p,\theta))$.
The canonical actions are $I_n=|z_n|^2=A_np_n$.

\Needspace{7\baselineskip}
The bound $p_n\le2$ gives
\[
 \sup_{p,\theta}\sum_{n>N}n^{2s+1}|z_n(p,\theta)|^2
 \le 2\sum_{n>N}n^{2s+1}A_n\longrightarrow0 ,
\]
so the finite truncations of $z$ converge uniformly in the weighted
norm of the Birkhoff coordinates. Each truncation is continuous in
$(p,\theta)$, which gives joint continuity of $z$ and $K$.
Since $A_np_n>0$, each $z_n$ determines its angle. Thus $K(p,\cdot)$
is injective and hence an embedding by compactness. By the choice of $A_n$,
$\sup_{p,\theta}\|K(p,\theta)-m\|_{H^s}<r$ and all profiles take values in $I$.

Let $w$ be the BO solution with initial coordinates $z(p,\theta)$. Set
\[
 \omega_n(p)=n^2-2\sum_{k\ge1}\min(n,k)A_kp_k,\qquad
 \nu_n(p)=\omega_n(p)+bn.
\]
The BO flow rotates the $n$th coordinate through $\tau\omega_n(p)$
\cite[arXiv version, (8.4)--(8.5)]{GK}, and spatial translation by
$b\tau$ adds $nb\tau$ to the angle
\cite[arXiv version, proof of Proposition~B.1]{GK}. Hence
$\bigl[\Phi(T_{b\tau}w(\tau))\bigr]_n=e^{i\tau\nu_n(p)}z_n(p,\theta)$.
For fixed $n$, the tail in the formula for $\omega_n$ after $k=M$ is
bounded in absolute value by $4n\sum_{k>M}A_k$, uniformly in $p$.
Thus each $\nu_n$ is continuous on $[1,2]^{\mathbb N}$.

Fix $0\ne\ell\in\mathbb Z^{(\mathbb N)}$. The resonance set
$\{p:\ell\cdot\nu(p)=0\}$ is closed by coordinatewise continuity.
Since the shift $bn$ is independent of $p$, the coefficient of $p_k$
in $\ell\cdot\nu(p)$ is $-2A_kc_k$, where $c_k=\sum_n\ell_n\min(n,k)$.
Set $c_0=0$ and let $N$ be the largest
index in the support of $\ell$. Then $c_N-c_{N-1}=\ell_N\ne0$, so
$-2A_kc_k\ne0$ for some $1\le k\le N$. With the other labels fixed,
$\ell\cdot\nu(p)$ therefore vanishes for at most one value of $p_k$.
By Fubini's theorem the resonance set has product measure zero. Since
there are only countably many $\ell$, the nonresonant labels have full
measure and contain a compact set $E$ of positive measure by inner regularity.

For $p\in E$ and $\theta\in\mathbb T^{\mathbb N}$, set
$u(\tau)=K(p,\theta+\tau\nu(p))$. The formula for the Birkhoff coordinates
gives $u(\tau)=m+\kappa T_{b\tau}w(\tau)$.
For $k=1$, \cite[arXiv version, Addendum to Theorem~1.2(ii)]{GKT}
requires only $s>3/2$. Applying it on each bounded time interval gives
$w\in C^0(\R;H^s_0)\cap C^1(\R;H^{s-2}_0)$.
The translation calculation in the proof of
Proposition~\ref{prop:mean-drift} gives
$u\in C^0(\R;H^s_m)\cap C^1(\R;H^{s-2})$.
Since $u$ takes values in $I$ and $J=I$,
$w(\tau)=T_{-b\tau}((u(\tau)-m)/\kappa)$ takes values in $J_m$.
Lemma~\ref{lem:mean-normalization} now gives \eqref{eq:mean-general}.
Integration in $H^{s-2}_0$ gives the asserted integral identity.
The $L^2$ estimate in the proof of Theorem~\ref{thm:mean-fixed} gives
uniqueness among $I$-valued solutions in the stated class.
Since $\nu(p)$ is rationally independent,
the argument in \S\ref{subsubsec:translation-dynamics} and
Proposition~\ref{prop:outer-infinite-frequencies} give the dynamical
conclusions of Theorem~\ref{thm:main}(3).
\end{proof}

\begin{proposition}[A two-angle representation for affine fluxes]
\label{prop:mean-affine}
If $g(u)=bu+c$ on $I$, every global $I$-valued $H^s$ solution of
\eqref{eq:mean-general} has the form $u(\tau)=U(\tau,b\tau)$ for a
continuous map $U:\mathbb T^2\to H^s$ depending on $u(0)$.
Consequently the equation has no embedded infinite product torus on which the flow is
topologically conjugate to a translation flow on $\mathbb T^{\mathbb N}$
with rationally independent frequencies.
\end{proposition}

\begin{proof}
The $n$th Fourier coefficient satisfies
$\partial_\tau\widehat u_n=i(n|n|+bn)\widehat u_n$.
Write $u_n^0=\widehat u_n(0)$ and define
\[
 U(\alpha,\gamma)(x)=\sum_{n\in\mathbb Z}u_n^0
       e^{i(n|n|\alpha+n\gamma)}e^{inx},
       \qquad(\alpha,\gamma)\in\mathbb T^2 .
\]
Each phase factor is periodic in both angles. The finite sums over
$|n|\le N$ are continuous into $H^s$ and real-valued in $x$ by conjugate
symmetry. The $H^s$ norm of each Fourier tail equals that of the
corresponding tail of the initial datum, uniformly in the angles.
Thus $U$ is continuous, and the mode equation gives $u(\tau)=U(\tau,b\tau)$.
If $b=p/q$ with $p\in\mathbb Z$ and $q\ge1$ an integer, $2\pi q$ is a period.

Suppose $K$ conjugates a translation flow on $\mathbb T^{\mathbb N}$
with rationally independent frequencies $\nu$ to the flow on an embedded
torus. For fixed $\theta$, the solution $K(\theta+\tau\nu)$ has the form
$U(\tau,b\tau)$. This contradicts Proposition~\ref{prop:outer-infinite-frequencies}
with $Q=U$, $\phi=(0,0)$ and $\beta=(1,b)$.
\end{proof}

\Needspace{18\baselineskip}
\subsection{Tori near a prescribed constant}

\begin{proof}[\BOProofTarget{proof-general-analytic}Proof of Corollary~\ref{cor:general-analytic}]
Suppose first that $g'''\not\equiv0$ on $I$. Then $g''\not\equiv0$ as well.
By analyticity, the zeros of $g''$ and $g'''$ are isolated. Thus
\[
 \mathcal M_g=\{m\in I:g''(m)g'''(m)\ne0\}
\]
is open and dense in $I$. Given $m_0\in I$ and $r_*>0$, take $m=m_0$
if $m_0\in\mathcal M_g$. Otherwise choose $m\in\mathcal M_g$ with
$|m-m_0|\|1\|_{H^s}<r_*/2$. Apply Theorem~\ref{thm:mean-fixed} at $m$
with radius $r_*/2$. The resulting family has all the required properties,
since
\[
 \sup_{p,\theta}\|K(p,\theta)-m_0\|_{H^s}
 \le \sup_{p,\theta}\|K(p,\theta)-m\|_{H^s}
      +|m-m_0|\|1\|_{H^s}<r_* .
\]

If $g'''\equiv0$ on $I$, then $g$ is a polynomial of degree at most two.
If $g$ has degree two, Proposition~\ref{prop:mean-quadratic} gives the family
at $m=m_0$. For an affine flux, Proposition~\ref{prop:mean-affine} gives
the two-angle representation and the obstruction to conjugacy.
\end{proof}

\emph{Dependence on the mean.}
Suppose $g'''\not\equiv0$ on $I$ and $m_0\in I\setminus\mathcal M_g$.
The argument gives tori with common mean arbitrarily close to $m_0$. Existence at
$m_0$ itself requires a separate argument. If $g''(m_0)=0$, the
rescaling \eqref{eq:mean-normalization-data} is undefined. If
$g''(m_0)\ne0$ and $g'''(m_0)=0$, the quartic term in
\eqref{eq:mean-normalized-quartic} vanishes at $m_0$.

For $m\in\mathcal M_g$, the smallness conditions in the proof of
Theorem~\ref{thm:mean-fixed} depend on $\kappa=-2/g''(m)$ and on the
normalized density $P_m$, whose quartic term is $\lambda_m w^4/4$
with $\lambda_m=2g'''(m)/(3g''(m)^2)$. The proof gives no uniform
smallness threshold as $g''(m)g'''(m)\to0$.


\appendix
\section{Dispersion increments with zero limiting diagonal}
\label{app:dispersion}

The series for $h_2$ in \eqref{eq:coord-exact-bo} can diverge at points of
$\mathcal A_0$. For the finite preparation,
Theorem~\ref{thm:gen-dispersion-history} constructs a holomorphic extension
of $h_2\circ\chi-h_2$ and controls its entire mixed Hessian block.
This appendix gives an independent criterion for the diagonal estimate
\eqref{eq:gen-history-diagonal}, assuming an integral representation of
the increment on a dense set.
We retain a bound on the full Hessian of each $Q_\ell$ but require the
symbol expansion only for comparable indices $p/2\le q\le2p$.
The representation may contain countably many terms under the uniform
convergence assumption below.

Let $\mathcal N$ be the set of positive normal indices in the source
coordinates. As in Subsection~\ref{sec:finite-history-diagonal}, we write
$a_Q$ for the limiting diagonal, $d_n(Q)$ for the normalized diagonal
remainder and $\|\cdot\|^\kappa$ for the weighted Lipschitz norm
with respect to the labels.

\begin{proposition}[A criterion for the diagonal estimate]
\label{prop:history-dispersion-criterion}
Let $\mathcal D$ be a complex product domain with normal variables in
$\mathcal A_0$. On a dense subset $\mathcal D_{\rm reg}\subset\mathcal D$,
assume that $h_2\circ\chi$ and $h_2$ are defined and satisfy
\begin{equation}\label{eq:coord-dispersion-history}
 h_2\circ\chi-h_2
 =\sum_\ell\int_0^1 Q_\ell\circ\chi_{\ell,s}\,ds.
\end{equation}
The sum may be finite or countably infinite. On all of $\mathcal D$ set
$F_{\ell,s}=Q_\ell\circ\chi_{\ell,s}$. Assume that $s\mapsto F_{\ell,s}(z)$
is measurable for each $\ell$, each $z\in\mathcal D_{\rm reg}$ and each
fixed label.

For each $\ell$, let $U_\ell$ be the target domain of $\chi_{\ell,s}$.
Write $H_\ell\subset\mathbb Z$ for the finite set of modes omitted from
the target normal coordinates, including zero, and $P_\ell$ for the
projection onto the remaining modes. The set $H_\ell$ is independent
of $s$ and of the label. For fixed $\ell$ assume the following conditions
uniformly in $s\in[0,1]$.
\begin{enumerate}
\item The scalar $Q_\ell$ is bounded and holomorphic on $U_\ell$, with
bounded first and second Fr\'echet derivatives. There is a bounded
holomorphic symbol $c_\ell:U_\ell\to\mathcal A_0$ with
$\langle c_\ell(y)\rangle_x=0$ for every $y\in U_\ell$. For $p,q>0$
with $p,-q\notin H_\ell$ and $p/2\le q\le 2p$, assume
\begin{equation}\label{eq:coord-dh-pair}
 D^2Q_\ell(y)[e_p,e_{-q}]
 =\widehat c_\ell(y;q-p)+(p^{-1}+q^{-1})K_{\ell,pq}(y),
 \qquad y\in U_\ell,
\end{equation}
where the normalized remainders $K_{\ell,pq}$ are holomorphic on $U_\ell$
and uniformly bounded there over the indicated pairs $p,q$.
\item The maps $\chi_{\ell,s}:\mathcal D\to U_\ell$ are holomorphic.
Their images lie at distance at least $\delta_\ell>0$ from the boundary
of $U_\ell$ in the product norm of Subsection~\ref{sec:finite-history-diagonal}.
\item The profile $G=G_{\ell,s}$ and its pointwise reciprocal are bounded
holomorphic maps from $\mathcal D$ to $\mathcal A_1$. For $n\in\mathcal N$,
\[
 \begin{aligned}
 D\chi_{\ell,s}[e_{\pm n}]&=(0,P_\ell(G^{\pm1}e_{\pm n}))+E_{\pm n},\\
 \|E_{\pm n}\|+\|D^2\chi_{\ell,s}[e_n,e_{-n}]\|&\le C_\ell/n .
 \end{aligned}
\]
The zero denotes the finite components. The column errors and the paired
second derivative of $\chi_{\ell,s}$ are measured in the full target norm.
\end{enumerate}
For families indexed by $(P,d_P)$, take the same $\mathcal D$, $U_\ell$
and $\delta_\ell$ for all labels. On $\mathcal D$, assume
$\sup_{s\in[0,1]}\|\chi_{\ell,s}\|^\kappa<\infty$ for each $\ell$,
using compatible lifts for angles. Require the bounds in item~3
in $\|\cdot\|^\kappa$, including those for both profiles $G^{\pm1}$. On $U_\ell$, use this norm for
$Q_\ell,DQ_\ell,D^2Q_\ell,c_\ell,K_{\ell,pq}$. The $O_\ell(n^{-1})$
constants below depend only on these bounds, the target scales,
$H_\ell$ and, for families, $\delta_\ell^{-1}$.

Set
\[
 A_\ell(s)=\|F_{\ell,s}\|_{\mathcal D},\qquad
 B_\ell(s)=\sup_{n\in\mathcal N}n\|D^2F_{\ell,s}[e_n,e_{-n}]\|_{\mathcal D}.
\]
For families, use $\|\cdot\|^\kappa$ in both definitions. If the sum in
\eqref{eq:coord-dispersion-history} is infinite, assume in addition that
$\sum_\ell(A_\ell(s)+B_\ell(s))$ converges uniformly on $[0,1]$.

Then for each fixed $\ell$ the functions $A_\ell$ and $B_\ell$ are bounded
on $[0,1]$. The increment $(h_2\circ\chi-h_2)|_{\mathcal D_{\rm reg}}$
has a unique bounded holomorphic extension $S$ to $\mathcal D$.
Its limiting diagonal is $a_S=0$. Hence $d_n(S)=nD^2S[e_n,e_{-n}]$,
and the map $z\mapsto(d_n(S)(z))_{n\in\mathcal N}$ is bounded and holomorphic
from $\mathcal D$ to $\ell^\infty(\mathcal N)$. On smaller product domains
with positive margin, this map has bounded derivatives of each fixed order.
All these bounds hold in $\|\cdot\|^\kappa$ for families.
\end{proposition}

\begin{proof}
\emph{The diagonal estimate for one summand.}
At a fixed label, $\|F_{\ell,s}\|_{\mathcal D}\le\|Q_\ell\|_{U_\ell}$.
To estimate the diagonal, fix $\ell,s$ and $z\in\mathcal D$.
Write $y=\chi_{\ell,s}(z)$, $c=c_\ell(y)$ and
$u_\pm=D\chi_{\ell,s}(z)[e_{\pm n}]$. Evaluate $G,G^{-1}$ at $z$.
The chain rule gives
\[
 D^2F_{\ell,s}(z)[e_n,e_{-n}]
 =D^2Q_\ell(y)[u_+,u_-]+DQ_\ell(y)D^2\chi_{\ell,s}(z)[e_n,e_{-n}].
\]
The bounds on $DQ_\ell$ and $D^2Q_\ell$ give $O_\ell(n^{-1})$ for the
last term and for every contribution involving $E_n$ or $E_{-n}$.
Expanding the two leading columns in Fourier series gives
\[
 D^2F_{\ell,s}(z)[e_n,e_{-n}]
 =\sum_{\substack{a,b\in\mathbb Z\\ n+a,\,-n+b\notin H_\ell}}
 G_a(G^{-1})_b D^2Q_\ell(y)[e_{n+a},e_{-n+b}]+O_\ell(n^{-1}).
\]
The sum converges absolutely by the bound on $D^2Q_\ell$ and the
$\mathcal A_0$ bounds on the profiles.

For $g\in\{G,G^{-1}\}$, the first Fourier moment gives
\[
 \sum_{|a|>n/4}|g_a|\le\frac{4}{n}\|g\|_{\mathcal A_1},\qquad
 \sum_{j\in H_\ell}|g_{j\mp n}|
 \le\frac{1+\max_{j\in H_\ell}|j|}{n}\|g\|_{\mathcal A_1}.
\]
For the omitted modes we used $n\le(1+|j|)(1+|j\mp n|)$.
By the first inequality and the full operator bound on $D^2Q_\ell$,
the terms with $|a|>n/4$ or $|b|>n/4$ contribute $O_\ell(n^{-1})$.

For the remaining pairs, $p=n+a$ and $q=n-b$ lie in $[3n/4,5n/4]$.
Thus $3/5\le q/p\le5/3$ and $q-p=-a-b$. We may now apply
\eqref{eq:coord-dh-pair}. Since $p^{-1}+q^{-1}\le 8/(3n)$, the uniform
bound on $K_{\ell,pq}$ and the $\mathcal A_0$ bounds on the profiles
give a total remainder of $O_\ell(n^{-1})$.

Extend only the sum containing $\widehat c(-a-b)$ to all $a,b\in\mathbb Z$.
The two tail estimates and the $\mathcal A_0$ bound on $c$ show that
including the large shifts and the modes omitted by $P_\ell$ changes
this sum by $O_\ell(n^{-1})$. The resulting sum is
\[
 \sum_{a,b\in\mathbb Z}G_a(G^{-1})_b\widehat c(-a-b)
 =\langle cGG^{-1}\rangle_x=\langle c\rangle_x=0 .
\]
Hence $n|D^2F_{\ell,s}(z)[e_n,e_{-n}]|\le C_\ell$ uniformly in $z,s,n$.

\emph{Dependence on the labels.}
Let $y,y'$ be the images of the same point $z$ at two labels.
For each of $Q_\ell,DQ_\ell,D^2Q_\ell,c_\ell,K_{\ell,pq}$, first vary the
label at $y$, then compare the values at $y,y'$ with the label fixed.
Let $M_\ell$ bound the supremum norms of these quantities uniformly in
the admissible pairs $p,q$. If $\|y-y'\|<\delta_\ell/2$, the segment
between the images stays at distance at least $\delta_\ell/2$ from the
boundary. Cauchy's estimate bounds the difference at fixed label by
$(2M_\ell/\delta_\ell)\|y-y'\|$. Otherwise it is at most
$2M_\ell\le(4M_\ell/\delta_\ell)\|y-y'\|$.

Applied to $Q_\ell$, this comparison bounds $A_\ell(s)$ uniformly in $s$.
For the Hessian estimate, take differences one factor at a time.
The summation sets are the same for both labels, and both tail estimates
apply to differences of profiles. The completed sum vanishes at each
label. Thus the $O_\ell(n^{-1})$ estimate holds in $\|\cdot\|^\kappa$,
which bounds $B_\ell(s)$ uniformly in $s$.

\emph{Integration and summation.}
Fix a label. For $z\in\mathcal D$, choose $z_j\in\mathcal D_{\rm reg}$
with $z_j\to z$. Then $F_{\ell,s}(z)=\lim_j F_{\ell,s}(z_j)$ is measurable
in $s$. Difference quotients give the same conclusion for derivatives
in fixed directions. Set $S_\ell(z)=\int_0^1 F_{\ell,s}(z)\,ds$.
On each finite-dimensional affine slice, the uniform bound on
$F_{\ell,s}$ permits integration of Cauchy's formula and its differentiated
forms on interior polydisks. Thus $S_\ell$ is holomorphic on each slice and
we may differentiate under the integral. Local boundedness then gives
Fr\'echet holomorphy on $\mathcal D$.

For any finite block of summands put $S_{L,M}=\sum_{\ell=L+1}^M S_\ell$.
Then
\[
 \max\!\left\{\|S_{L,M}\|_{\mathcal D},\
   \sup_{n\in\mathcal N}n\|D^2S_{L,M}[e_n,e_{-n}]\|_{\mathcal D}\right\}
 \le\sup_{0\le s\le1}\sum_{\ell=L+1}^M\bigl(A_\ell(s)+B_\ell(s)\bigr).
\]
For families the same inequality holds with $\|\cdot\|^\kappa$ on the
left. Fix a point and a label for the absolute value. Independently,
fix a point and two distinct labels for the weighted difference quotient.
For each $s$, the sum of these two quantities for $F_{\ell,s}$ is at most
$A_\ell(s)$. For $nD^2F_{\ell,s}[e_n,e_{-n}]$ with $n$ fixed, it is at most
$B_\ell(s)$. Sum over the block and use the uniform bound on the right
before integrating in $s$. Taking the suprema last gives the claim.

Set $S=\sum_\ell S_\ell$. For finitely many summands, take the entire
sum as a single block. For an infinite series the right side tends to
zero as $L\to\infty$, uniformly in $M>L$. Hence the partial sums converge
uniformly on $\mathcal D$, and their scaled Hessian entries converge
uniformly in $z,n$. For families the same estimate gives convergence
in $\|\cdot\|^\kappa$. In either case $S$ is bounded and holomorphic on
$\mathcal D$. By \eqref{eq:coord-dispersion-history}, $S=h_2\circ\chi-h_2$
on $\mathcal D_{\rm reg}$. Continuity and density give uniqueness.

For each fixed $n$, Cauchy's formula on interior bidisks in the
directions $e_n,e_{-n}$ gives
$nD^2S[e_n,e_{-n}]=\sum_\ell nD^2S_\ell[e_n,e_{-n}]$.
The right side is uniformly bounded in $n$, so $a_S=0$.
As in the proof of Proposition~\ref{prop:seed-diagonal-family}, the Taylor
estimates for the holomorphic coordinates $d_n(S)$ are uniform in $n$.
The Taylor series therefore converges in $\ell^\infty(\mathcal N)$
on smaller balls, giving holomorphy of the sequence-valued map.
On smaller product domains with positive margin, Cauchy's estimates
bound its derivatives and their weighted label differences.
\end{proof}

\section*{Declaration of AI use}
\addcontentsline{toc}{part}{Declaration of AI use}
The author used ChatGPT (OpenAI), Gemini (Google), and Kimi K3.1 Pro
(Moonshot AI) in developing and reviewing mathematical arguments,
revising the exposition, and performing computational checks of selected
estimates.

\begingroup\small

\endgroup

\end{document}